\documentclass[11pt]{article}
\usepackage[margin=1in]{geometry}
\usepackage[T1]{fontenc}
\usepackage{lmodern}
\ifdefined\pdfglyphtounicode
  \begingroup
  \def\mapdelimiter#1#2{%
    \pdfglyphtounicode{#1big}{#2}\pdfglyphtounicode{#1Big}{#2}%
    \pdfglyphtounicode{#1bigg}{#2}\pdfglyphtounicode{#1Bigg}{#2}}
  \mapdelimiter{parenleft}{0028}\mapdelimiter{parenright}{0029}
  \mapdelimiter{bracketleft}{005B}\mapdelimiter{bracketright}{005D}
  \mapdelimiter{braceleft}{007B}\mapdelimiter{braceright}{007D}
  \mapdelimiter{floorleft}{230A}\mapdelimiter{floorright}{230B}
  \mapdelimiter{ceilingleft}{2308}\mapdelimiter{ceilingright}{2309}
  \mapdelimiter{angbracketleft}{27E8}\mapdelimiter{angbracketright}{27E9}
  \endgroup
\fi
\usepackage{amsmath,amssymb,amsthm,natbib,xcolor,graphicx,microtype,needspace}
\usepackage[font=small,labelfont=bf,labelsep=period]{caption}
\usepackage[bookmarksnumbered=true]{hyperref}
\newtheorem{theorem}{Theorem}
\newtheorem{lemma}[theorem]{Lemma}
\newtheorem*{dimensionlemma}{Lemma}
\newtheorem{proposition}[theorem]{Proposition}
\newcommand{\polylt}{\mathrel{\prec_{\mathrm{poly}}}}
\newcommand{\logeq}{\mathrel{\asymp_{\mathrm{log}}}}
\newtheorem{definition}[theorem]{Definition}
\newtheorem{remark}[theorem]{Remark}
\newenvironment{keywords}{\par\small\noindent\textbf{Keywords}\quad}{\par}
\title{Finding Stationary Points in Fixed Dimension:\\[3pt]
{\Large The Optimality of Gradient Descent and the Power of Randomization}}
\author{\parbox[b]{224pt}{\centering\small{\normalsize\textbf{Weiming Ou}}\\
  Shanghai University of Finance and Economics\\\href{mailto:ouweiming@163.sufe.edu.cn}{\color{black}\texttt{ouweiming@163.sufe.edu.cn}}}\hspace{12pt}%
  \parbox[b]{130pt}{\centering\small{\normalsize\textbf{Andrea Paudice}}\\
  Aarhus University\\\href{mailto:apaudice@cs.au.dk}{\color{black}\texttt{apaudice@cs.au.dk}}}\\[12pt]
  \normalsize\textbf{Xiao Wang}\\
  \small MoE Key Laboratory of Interdisciplinary Research of Computation and Economics\\
  \small Shanghai University of Finance and Economics\\
  \small\href{mailto:wangxiao@sufe.edu.cn}{\color{black}\texttt{wangxiao@sufe.edu.cn}}}\date{\vspace{-10pt}}
\usepackage{tikz,booktabs,placeins}
\usetikzlibrary{arrows.meta,calc,decorations.pathreplacing}
\definecolor{zteal}{HTML}{1D9E75}\definecolor{ztealdk}{HTML}{0F6E56}
\definecolor{zcoral}{HTML}{D85A30}\definecolor{zcoraldk}{HTML}{993C1D}
\definecolor{zcorallt}{HTML}{F0997B}\definecolor{zamber}{HTML}{BA7517}
\definecolor{zgray}{HTML}{878787}\definecolor{zgraydk}{HTML}{5E5E5E}
\definecolor{zgraylt}{HTML}{B3B3B3}
\tikzset{
 svg/.style={x=0.023cm,y=-0.023cm,>={Stealth[length=3.4pt,width=2.8pt]},
   line cap=round,line join=round},
 lb/.style={font=\scriptsize,inner sep=0pt,outer sep=0pt},
 lbb/.style={font=\footnotesize\bfseries,inner sep=0pt,outer sep=0pt},
 nbox/.style={draw=zgray,fill=zgray!8,line width=0.4pt,rounded corners=1.5pt},
 tbox/.style={draw=zteal,fill=zteal!14,line width=0.5pt,rounded corners=1.5pt},
 cbox/.style={draw=zcoral,fill=zcoral!12,line width=0.5pt,rounded corners=1.5pt},
 gbox/.style={draw=zgraydk,fill=zgray!16,line width=0.4pt,rounded corners=1.5pt},
 lead/.style={draw=zgray,dash pattern=on 2pt off 1.5pt,line width=0.3pt},
 dar/.style={<->,draw=zgraydk,line width=0.45pt},
 sar/.style={->,draw=zgraydk,line width=0.45pt},
 tube/.style={draw=zteal,opacity=0.25},
 cen/.style={draw=ztealdk,line width=0.6pt},
}
\newcommand{\proofof}[1]{Proof of #1}
\hypersetup{pdftitle={Finding Stationary Points in Fixed Dimension: The Optimality of Gradient Descent and the Power of Randomization},
pdfauthor={Weiming Ou, Andrea Paudice, Xiao Wang},pdfsubject={The dimension threshold for gradient descent and the effect of randomization and the domain on stationarity search},
 pdfkeywords={Gradient descent, nonconvex stationarity, query complexity, fixed dimension, randomization},
 colorlinks=true,linkcolor=blue!45!black,citecolor=blue!45!black,urlcolor=blue!45!black}
\newcommand{\R}{\mathbb R}
\newcommand{\E}{\mathbb E}
\newcommand{\eps}{\varepsilon}
\newcommand{\Lip}{\operatorname{Lip}}
\newcommand{\dist}{\operatorname{dist}}
\newcommand{\norm}[1]{\lVert #1\rVert}
\newcommand{\ip}[2]{\langle #1,#2\rangle}
\newcommand{\RR}{R_{\mathrm{rand}}}
\newcommand{\RD}{R_{\mathrm{det}}}
\newcommand{\cube}{[0,1]^d}
\newcommand{\RRc}{R_{\mathrm{rand}}^{\square}}
\newcommand{\RDc}{R_{\mathrm{det}}^{\square}}
\newcommand{\RRs}{R_{\mathrm{rand}}^{\mathrm{space}}}
\newcommand{\RSc}{R_{\mathrm{sure}}^{\square}}
\newcommand{\RDs}{R_{\mathrm{det}}^{\mathrm{space}}}
\newcommand{\Bball}{\overline{\mathbb B}}
\newcommand{\Hit}{\operatorname{Hit}}
\newcommand{\sabs}{\operatorname{abs}}
\newcommand{\bud}{\mathfrak b}
\newcommand{\ghit}{\gamma_{\mathrm{hit}}}
\newcommand{\linw}{\lambda_{\mathrm{in}}}
\newcommand{\loutw}{\lambda_{\mathrm{out}}}
\newcommand{\Gcell}{{G_{\mathrm{cell}}}}
\newcommand{\walkrho}{{\rho_{\mathrm{walk}}}}
\newcommand{\Dana}{{D_{\mathrm{ana}}}}
\newcommand{\riskloss}{\mathfrak h_d}
\makeatletter\@beginparpenalty=10000\makeatother
\makeatletter\renewcommand{\@maketitle}{\newpage\begingroup\centering
  {\LARGE\@title\par}\vspace{14pt}{\large\@author\par}\endgroup\vspace{6pt}}\makeatother

\begin{document}
\maketitle
\begin{abstract}
In which fixed dimensions is gradient descent optimal for finding an $\eps$-stationary point of a smooth nonconvex function on $\mathbb R^d$? We show that the optimal randomized query exponent first reaches two in dimension six. We count exact value-and-gradient queries in worst-case expectation and assume that both the gradient Lipschitz constant and the initial optimality gap are at most one. For each fixed $d\ge6$ we prove a $\widetilde\Omega(\eps^{-2})$ lower bound, matching gradient descent up to polylogarithmic factors. In dimensions three through five we obtain strictly smaller randomized exponents, with the sharp exponent $(\sqrt{13}-1)/2$ in dimension three. In dimensions four and five this improvement requires randomization. The deterministic exponent is two for every fixed $d\ge4$.

On the unit cube, randomization saves a polynomial factor in every fixed dimension $d\ge3$, even if every run must succeed. We determine the randomized query exponent for $d\ge3$ and the deterministic exponent for $d\ge4$. Even deterministic search on the cube uses polynomially fewer queries than randomized search on $\mathbb R^d$. This comparison completes the polynomial ordering of the four complexities. The bounds match up to polylogarithmic factors in all but four cases for $d\ge3$.
\end{abstract}

\section{Introduction and main results}\label{sec:results}
How much of a gradient descent trajectory must an algorithm follow to find a stationary point? Suppose that $f\colon\R^d\to\R$ has a $1$-Lipschitz gradient and that the initial optimality gap is at most one. As long as $\|\nabla f(x)\|>\eps$, the step $x\mapsto x-\nabla f(x)$ decreases $f$ by more than $\eps^2/2$. Thus $O(\eps^{-2})$ queries suffice in any dimension \citep{nesterov}. An algorithm with access to both function values and gradients, however, can query points far from this trajectory.

Whether this freedom helps depends on the dimension. When the dimension can grow with $1/\eps$, even a randomized algorithm that observes both the value and the gradient at each query may need $\Omega(\eps^{-2})$ queries \citep{cdhs}. In the plane, a deterministic algorithm can find a point with gradient norm at most $\eps$ using only $O(1/\eps)$ function values \citep{hz}. At what dimension does the quadratic exponent first become unavoidable when $d$ is held fixed as $\eps$ tends to zero?

The domain also changes what a query can tell us. On the unit cube, a point can be stationary because the boundary blocks every descent direction. For instance, $f(x)=x_1$ is stationary on the face $x_1=0$ despite having a nonzero gradient everywhere. The boundary also helps localize the search. If the value at a point is below every value on a cross section bisecting the cube, a path of nonincreasing values from that point cannot cross the section. \citet{bm} use such cuts to beat the quadratic exponent in every fixed dimension.

\Needspace{10\baselineskip}
We study the following questions for algorithms with access to exact function values and gradients.
\begingroup\setlength{\topsep}{4pt}\begin{enumerate}
\renewcommand{\labelenumi}{\textit{(\roman{enumi})}}
\setlength{\itemsep}{2pt}\setlength{\parsep}{0pt}\itshape
\item In which fixed dimensions does gradient descent have the optimal query exponent on $\R^d$, and how does the answer depend on randomization?
\item How much can randomization reduce the cost of finding a constrained stationary point on $[0,1]^d$?
\item Can randomization on $\R^d$ make search as cheap as deterministic search on the cube?
\end{enumerate}\endgroup

The change from five to six dimensions is particularly instructive. On $\R^5$, randomization allows a polynomial improvement over gradient descent, whereas the optimal deterministic exponent is two. On $\R^6$, even randomized algorithms need exponent two. Yet on $[0,1]^6$ randomization still lowers the exponent from $10/7$ to $6/5$. Our six-dimensional lower bound exploits the freedom to hide where a descending path leaves a region even when the algorithm knows how the path entered it.

\subsection{Oracle model and stationarity}\label{sec:model}
Let $C=\cube$ or $C=\R^d$. We use the Euclidean norm and its induced operator norm, and write $\Lip_C(g)$ for the least Lipschitz constant of $g$ on $C$. The function $f$ is differentiable on a neighborhood of $C$ and satisfies $\Lip_C(\nabla f)\le1$. Each query at $x\in C$ returns the exact pair $(f(x),\nabla f(x))$. We count only oracle calls \citep{ny}.

For $x\in C$ define the outward normal cone and the stationarity residual by
\[
 N_C(x)=\{v:\ip{v}{y-x}\le 0\text{ for every }y\in C\},\qquad
 \rho_f(x)=\dist(-\nabla f(x),N_C(x)).
\]
The task is to return an $x\in C$ with $\rho_f(x)\le\eps$. On the cube this condition accounts for every feasible direction, including at edges and corners. We impose no uniform bound on the range, the gradient norm or the initial gap on the cube. On $\R^d$ the residual is $\|\nabla f(x)\|$. We assume $\inf f>-\infty$ and are given a starting point $x_{\mathrm{in}}$ satisfying $f(x_{\mathrm{in}})-\inf f\le1$.\footnote{\label{fn:normalization}On $\R^d$ we may assume without loss of generality that the initial optimality gap and the Lipschitz constant of the gradient are both at most one. For positive bounds $\Delta$ and $\Gamma$, respectively, the function $g(u)=f(x_{\mathrm{in}}+\sqrt{\Delta/\Gamma}\,u)/\Delta$ satisfies $g(0)-\inf g\le1$ and $\Lip(\nabla g)\le1$. The new accuracy is $\eps/\sqrt{\Gamma\Delta}$. On the unit cube we normalize only the gradient Lipschitz constant, replacing $f$ by $f/\Gamma$ and $\eps$ by $\eps/\Gamma$. Both transformations preserve the query count.} The algorithm need not know $\inf f$.

A deterministic strategy may use arbitrary functions of the finite query history to choose the next query, decide when to stop and return any point of $C$, including an unqueried point. A randomized strategy also uses a seed independent of the input. Write $T_f$ for the number of queries up to termination, with $T_f=\infty$ for a nonterminating run. Success means termination with an $\eps$-stationary point. On each fixed input we require only $T_f$ and the indicator of success to be measurable in the seed.

Let $\RR(\eps)$ be the infimum of $\sup_f\E T_f$ over randomized algorithms with success probability at least $2/3$ on every input. Let $\RD(\eps)$ be the least worst-case query budget of a deterministic algorithm correct on every input. Superscripts $\square$ and $\mathrm{space}$ specify the domain. In the latter case the worst case includes the admissible starting point. A deterministic strategy is a randomized one with a one-point seed space, so $\RR(\eps)\le\RD(\eps)$ in either model.

On the cube we also write $\RSc(\eps)$ for the infimum of the worst-case expected cost over randomized algorithms that terminate with a correct answer on \emph{every} run. The guarantee applies to each seed. The cost is still measured in expectation. Thus $\RRc\le\RSc\le\RDc$.

\paragraph{Notation.}
Set $X=1/\eps$ and $t_+=\max\{t,0\}$. We use natural logarithms unless a base is indicated and write $\Bball(x,r)$ for the closed Euclidean ball. The dimension $d$ is fixed. Constants in $O_d,\Omega_d,\Theta_d,\asymp_d,\lesssim_d$ and $\gtrsim_d$ may depend on $d$. A tilde allows factors that are fixed powers of $\log(eX)$ in either direction, with exponents depending only on $d$. When a physical scale such as $D$ or $N$ is the asymptotic variable, the logarithms refer to that scale. We say that upper and lower bounds \emph{match} if they agree up to such factors. We omit the subscript when the dependence is clear. Generic constants $c_d,C_d$ may change between estimates. Constants fixed in a statement or construction retain their values there. Unless specified otherwise, construction constants depend only on $d$ and the bounds hold for all sufficiently small $\eps>0$.

For positive costs $A,B$ we write $A\polylt B$ if $B/A=\Omega_d(X^{\delta_d})$ for some $\delta_d>0$, and $A\logeq B$ if $B/A=\widetilde\Theta_d(1)$. In particular, a bound $B/A=\widetilde\Omega_d(X^\gamma)$ with $\gamma>0$ implies $A\polylt B$ by taking any $0<\delta_d<\gamma$. We suppress the common argument $\eps$ when comparing costs.

\Needspace{9\baselineskip}

\subsection{Our contributions}\label{sec:contributions}

\begin{itemize}
\item \textbf{Optimality of gradient descent on $\R^d$ for every fixed $\boldsymbol{d\ge6}$.}
We established that gradient descent attains the optimal query exponent even among randomized algorithms (Theorem~\ref{thm:space}). The decisive case is $d=6$. A finite family of smooth functions forces $\widetilde\Omega(X^2)$ exact value-and-gradient queries in worst-case expectation. A coordinate projection extends this bound to every higher dimension with the same constants and logarithmic power. Unit-step gradient descent uses at most $\lceil 2X^2\rceil$ queries.

\item \textbf{The transition from five to six dimensions.}
In dimension five we give a randomized algorithm with query exponent at most $1.89292$. Thus six is the smallest dimension in which the optimal randomized exponent is two. In dimension four we obtain an upper exponent of $1.60448$, and in dimension three we determine the exponent exactly as $(\sqrt{13}-1)/2$. Our deterministic lower bounds in dimensions four and five have exponent two. In both dimensions randomization therefore makes a polynomial improvement possible on the whole space (Theorem~\ref{thm:space}).
\item \textbf{Randomization on the cube.}
We determine the randomized exponent for every $d\ge3$ and the deterministic exponent for every $d\ge4$. In dimension three the randomized exponent is $(5-\sqrt{13})/2$. Randomization saves a polynomial factor for every $d\ge3$, even when each run must succeed. The largest dimension admitting an $O_d(X)$ bound is four for randomized algorithms and three for deterministic algorithms (Theorems~\ref{thm:cube}--\ref{thm:separation}).

\item \textbf{Ordering the four query complexities.}
For every fixed $d\ge3$, randomized search on $\R^d$ takes polynomially more queries than even deterministic search on the cube. All four costs are pairwise polynomially separated for $3\le d\le5$. For $d\ge6$ we determine the exponent of every pairwise ratio (Theorem~\ref{thm:domains}).

\item \textbf{Hiding a descent path from adaptive queries.}
We compare two paths that share a prefix of random length. In six dimensions, spreading the exits over a wall balances two competing requirements. An individual exit must be hard to locate, and the whole region through which the path may pass must be small enough to escape detection. Against deterministic algorithms we extend the path after each block of queries while preserving all earlier oracle replies.

\item \textbf{Using repeated visits to accelerate descent.}
In dimensions three through five we track iterates with similar function values. If they cluster, a local recursive search is cheap. If they spread across many cells, random sampling can find a lower point. We show how to select the regions to search using only the queries made so far.
\end{itemize}

Across all fixed dimensions $d\ge3$, our bounds match in \emph{all but four cases} (Table~\ref{tab:summary}). The remaining gaps concern deterministic search in dimension three on both domains and randomized search on $\R^4$ and $\R^5$. Thus eight of the twelve cases in dimensions three through five are settled up to polylogarithmic factors. Even in the four remaining cases we prove a polynomial advantage for randomization.

\subsection{The advantage of randomization on the cube}\label{sec:results-cube}
Balancing the cost of descent against the cost of sampling a box or covering a cross section gives the following exponents for the randomized and deterministic upper bounds, respectively,
\[
 q_d=\frac{2d}{d+4},\qquad p_d=\frac{2(d-1)}{d+1}\qquad(d\ge2).
\]
Randomized search improves on $q_d$ by using several scales when $3\le d\le5$. For these dimensions let
\begin{equation}\label{eq:det-small}
 \alpha_d=\frac{\sqrt{4d+1}-1}{4},\qquad
 \beta_3=\frac{\sqrt{17}-1}{4},\quad \beta_4=\beta_5=1,\qquad
 \sigma_d=\frac{2d\alpha_d}{d+4\alpha_d},\quad
 \pi_d=\frac{2(d-1)\beta_d}{d-1+2\beta_d}.
\end{equation}
At fixed accuracy, the randomized and deterministic lower bounds in these three dimensions scale with the available decrease $D$ as $D^{\alpha_d}$ and $D^{\beta_d}$ up to logarithms. On the cube, $\sigma_d=2d/(5+\sqrt{4d+1})$ and $(\pi_3,\pi_4,\pi_5)=(5-\sqrt{17},6/5,4/3)$.

\begin{table}[!htb]
\centering
\caption{\textbf{Query exponents for fixed $d\ge3$.} On $\R^d$ both exponents equal two for $d\ge6$, and the deterministic exponent is also two in dimensions four and five. The bounds match in eight of the twelve cases for $3\le d\le5$ and in every case for $d\ge6$. Theorem~\ref{thm:domains} compares the four columns.}
\label{tab:summary}
\small
\renewcommand{\arraystretch}{1.16}
\setlength{\tabcolsep}{5pt}
\begin{tabular*}{\linewidth}{@{\extracolsep{\fill}}cccccc@{}}
\toprule
& \multicolumn{2}{c}{Unit cube} & \multicolumn{2}{c}{Whole space} & Matched\\
\cmidrule(lr){2-3}\cmidrule(lr){4-5}
$d$ & Randomized & Deterministic & Randomized & Deterministic & cases\\
\midrule
$3$ & $\sigma_3$ & $[5-\sqrt{17},1]$ & $2\alpha_3$ & $[2\beta_3,2]$ & 2 of 4\\
$4$ & $\sigma_4$ & $6/5$ & $[2\alpha_4,1.60448]$ & $2$ & 3 of 4\\
$5$ & $\sigma_5$ & $4/3$ & $[2\alpha_5,1.89292]$ & $2$ & 3 of 4\\
\midrule
$6$ & $6/5$ & $10/7$ & $2$ & $2$ & 4 of 4\\
$\ge7$ & $2d/(d+4)$ & $2(d-1)/(d+1)$ & $2$ & $2$ & 4 of 4\\
\bottomrule
\end{tabular*}
\par\smallskip
\begin{minipage}{\linewidth}
\footnotesize
A single exponent $a$ denotes $\widetilde\Theta_d(X^a)$. An interval $[a,b]$ gives a lower bound $\widetilde\Omega_d(X^a)$ and an upper bound $\widetilde O_d(X^b)$. See \eqref{eq:det-small} for $\alpha_d,\beta_d,\sigma_d$. The randomized lower bounds for $3\le d\le5$ have no logarithmic loss.
\end{minipage}
\end{table}

\begin{theorem}\label{thm:cube}
For every fixed $d\ge2$ there is an algorithm that succeeds on every run and uses at most $C_d X^{q_d}$ queries in expectation on each input. For every fixed $d\ge6$ there are constants $c_d,\zeta_d>0$ such that
\[
 \frac{c_d X^{q_d}}{\log^{\zeta_d}(eX)}
 \le \RRc(\eps)\le C_d X^{q_d}.
\]
In dimensions $3\le d\le5$ there are positive constants $c_d,C_d,b_d$ such that
\[
 c_d X^{\sigma_d}\le \RRc(\eps)\le C_d X^{\sigma_d}\log^{b_d}(eX).
\]
The sharper upper bounds in dimensions three through five also hold for $\RSc(\eps)$.
\end{theorem}

For deterministic search the exponent $p_d$ is sharp from dimension four onward.

\begin{theorem}\label{thm:det}
For every fixed $d\ge2$ a deterministic algorithm uses at most $C_d X^{p_d}$ queries on every input. For every fixed $d\ge3$ there are constants $c_d,\zeta_d>0$ such that
\[
 \frac{c_d X^{r_d}}{\log^{\zeta_d}(eX)}
 \le \RDc(\eps)\le C_d X^{p_d},\qquad
 r_d=\begin{cases}5-\sqrt{17},& d=3,\\p_d,&d\ge4.\end{cases}
\]
The lower bound holds for arbitrary adaptive deterministic strategies without a measurability assumption.
\end{theorem}

Even in dimension three the lower bound $5-\sqrt{17}>\sigma_3$ separates the two classes.

\begin{theorem}\label{thm:separation}
For every fixed $d\ge3$, randomization reduces the query complexity on the cube by a polynomial factor. More precisely,
\begin{align*}
 d=3:\quad& \frac{\RDc(\eps)}{\RRc(\eps)}
 =\widetilde\Omega(X^{5-\sqrt{17}-\sigma_3}),\\
 d=4,5:\quad& \frac{\RDc(\eps)}{\RRc(\eps)}
 =\widetilde\Theta_d(X^{p_d-\sigma_d}),\\
 d\ge6:\quad& \frac{\RDc(\eps)}{\RRc(\eps)}
 =\widetilde\Theta_d(X^{4(d-2)/((d+1)(d+4))}).
\end{align*}
All three comparisons remain valid with $\RSc$ in place of $\RRc$.
\end{theorem}
\begin{proof}
The polynomial separation already follows from the single-grid algorithm of Section~\ref{sec:upper-cube}. Indeed, the lower bound in Theorem~\ref{thm:det} has exponent $r_d$, and $r_3-q_3=5-\sqrt{17}-6/7>0$. For $d\ge4$, $r_d=p_d$ and
\[
 p_d-q_d
 =\frac{2(d-1)}{d+1}-\frac{2d}{d+4}
 =\frac{4(d-2)}{(d+1)(d+4)}>0 .
\]
For the stated ratios, divide the deterministic lower bounds by the sharper randomized upper bounds of Theorem~\ref{thm:cube}. In dimension three this replaces $6/7$ by $\sigma_3<6/7$. In dimensions four and five, $\sigma_d<q_d$ because $\alpha_d<1$. In every dimension $d\ge4$ the reverse comparison follows by dividing the deterministic upper bound by the randomized lower bound. Since $\RSc\ge\RRc$ and Theorem~\ref{thm:cube} gives the same upper bounds for $\RSc$, the argument applies to both success requirements.
\end{proof}

In dimension six the ratio grows as $\widetilde\Theta(\eps^{-8/35})$. The improvement comes from the choice of queries even when a correct answer is required on every run.

\subsection{When gradient descent is optimal on the whole space}\label{sec:results-space}
Rescaling the problem on $\R^d$ to accuracy one gives an initial gap of at most $X^2$. A lower bound linear in this gap, up to logarithms, therefore suffices to establish the optimality of the gradient descent exponent. We prove such a bound against randomized algorithms in every fixed dimension $d\ge6$.

\begin{theorem}\label{thm:space}
For every fixed $d\ge6$ and all sufficiently small $\eps$,
\[
 \frac{c_d X^2}{\log^{\zeta_d}(eX)}
 \le \RRs(\eps)\le\RDs(\eps)\le\lceil 2X^2\rceil .
\]
For $3\le d\le5$ put $t_3=\alpha_3$, $t_4=0.80224$ and $t_5=0.94646$. For all sufficiently small $\eps$,
\begin{align*}
 c_d X^{2\alpha_d}&\le\RRs(\eps)\le C_d X^{2t_d}\log^{b_d}(eX),\\
 \frac{c_d X^{2\beta_d}}{\log^{\zeta_d}(eX)}&\le\RDs(\eps)\le\lceil 2X^2\rceil .
\end{align*}
In these dimensions randomization reduces the whole-space query complexity by a polynomial factor, with $\RDs(\eps)/\RRs(\eps)=\widetilde\Omega_d(X^{2(\beta_d-t_d)})$.
All constants $c_d,C_d,b_d,\zeta_d$ are positive. Unit-step gradient descent uses at most $\lceil 2X^2\rceil$ queries.
\end{theorem}

To see why two adjacent dimensions suffice to locate the transition, we make the dimension explicit in the next lemma. For $\mathcal A\in\{\mathrm{rand},\mathrm{det}\}$ write $R^{\mathrm{space}}_{\mathcal A,k}$ for the cost in dimension $k$.

\begin{dimensionlemma}
\hypertarget{dimension-monotonicity}{For every} $1\le k\le d$, every $\eps>0$ and either algorithm class,
\[
 R^{\mathrm{space}}_{\mathcal A,k}(\eps)
 \le R^{\mathrm{space}}_{\mathcal A,d}(\eps).
\]
\end{dimensionlemma}
\begin{proof}
Let $\pi\colon\R^d\to\R^k$ be projection onto the first $k$ coordinates. Given an input $(f,x_{\rm in})$ in dimension $k$, run the $d$-dimensional algorithm on $F=f\circ\pi$ from $\pi^{\mathsf T}x_{\rm in}$. Surjectivity gives $\inf F=\inf f$, so the initial gap is unchanged. Since $\nabla F(z)=\pi^{\mathsf T}\nabla f(\pi z)$ and $\pi^{\mathsf T}$ is an isometry, the gradient Lipschitz constant is at most one and $\|\nabla F(z)\|=\|\nabla f(\pi z)\|$. Simulate a query at $z$ with one query at $\pi z$ and project the output. For each seed this preserves termination, the query count and the success indicator, even for an unqueried output. The measurability requirements are therefore preserved as well. Taking worst cases and then infima proves the claim.
\end{proof}

\paragraph{Why six is the threshold.}
It suffices to combine the six-dimensional lower bound of Section~\ref{sec:space-thm} with the preliminary five-dimensional algorithm of Proposition~\ref{i:weak}. The latter, through Section~\ref{sec:lowup}, costs $\widetilde O(X^{1.987})$ since $2(0.9935)=1.987<2$. The lemma extends this upper bound to every lower dimension and the six-dimensional lower bound to every higher one. In particular $c_d,\zeta_d$ and the accuracy threshold in the first display of Theorem~\ref{thm:space} can be chosen uniformly for $d\ge6$. The preliminary four-dimensional exponent is $1.658$. Propositions~\ref{iw:four} and~\ref{iw:five} sharpen the two upper exponents to $1.60448$ and $1.89292$ without affecting the threshold.

For $d=3,4,5$ the respective lower exponents $2(\beta_d-t_d)$ for the advantage of randomization are $(\sqrt{17}-\sqrt{13})/2$, $0.39552$ and $0.10708$. For deterministic search, the four-dimensional lower bound extends to all $d\ge4$ by the same lemma. Whether the deterministic exponent is already two in dimension three remains open.

The distinction between the lower bounds is important. In dimensions four and five, we construct a hard input for each deterministic strategy by observing successive blocks of queries before fixing the rest of the objective. Applying this construction separately to each random seed could produce a different input for each seed. For $d\ge6$, a single distribution over inputs chosen independently of the seed gives the quadratic lower exponent for both algorithm classes.

\subsection{The ordering of the four query complexities}\label{sec:ordering}
The key comparison is between deterministic search on the cube and randomized search on $\R^d$. It follows from the deterministic cutting algorithm and the baseline whole-space lower bound. Combining it with the effect of randomization on each domain gives all six pairwise comparisons, even in dimensions where some individual exponents remain open.

\begin{theorem}\label{thm:domains}
Under the normalizations of Section~\ref{sec:model}, the four optimal query complexities satisfy
\begin{equation}\label{eq:ordering}
\begin{aligned}
 3\le d\le5:\quad &\RRc\polylt\RDc\polylt\RRs\polylt\RDs,\\
 d\ge6:\quad &\RRc\polylt\RDc\polylt\RRs\logeq\RDs .
\end{aligned}
\end{equation}
In particular, $\RRc\polylt\RRs$ and $\RDc\polylt\RDs$ for every fixed $d\ge3$.

For $3\le d\le5$ the cross-domain ratios satisfy
\begin{equation}\label{eq:low-ratios}
 \frac{\RRs}{\RDc}\gtrsim_d X^{2\alpha_d-p_d},\qquad
 \frac{\RRs}{\RRc}=\widetilde\Omega_d(X^{2\alpha_d-\sigma_d}),\qquad
 \frac{\RDs}{\RDc}=\widetilde\Omega_d(X^{2\beta_d-p_d}).
\end{equation}
The second bound is sharp up to polylogarithmic factors for $d=3$, and the third is sharp up to such factors for $d=4,5$.
For $d\ge6$,
\begin{equation}\label{eq:high-ratios}
 \frac{\RRs}{\RRc}=\widetilde\Theta_d(X^{8/(d+4)}),\qquad
 \frac{\RRs}{\RDc}=\widetilde\Theta_d(X^{4/(d+1)}).
\end{equation}
Both estimates in \eqref{eq:high-ratios} also hold with $\RDs$ in the numerator.
\end{theorem}
\begin{proof}
The lower bounds in Theorems~\ref{thm:cube}, \ref{thm:det} and~\ref{thm:space} ensure that the four costs are positive for sufficiently small $\eps$.

The baseline construction in Section~\ref{sec:lower-space} already gives $\RDc\polylt\RRs$. Indeed, comparing \eqref{eq:whole-powers} with the deterministic cube upper bound gives
\[
  \tfrac87>1,\qquad \sqrt2>\tfrac65,\qquad
  \tfrac{\sqrt{61}-1}{4}>\tfrac43,\qquad 2>p_d\quad(d\ge6).
\]
All gaps are strict and hence absorb fixed logarithmic losses. As $\RRc\le\RDc$ and $\RRs\le\RDs$, this proves every cross-domain separation independently of Appendices~\ref{app:smallrandom} and~\ref{app:companion}.

We now quantify the middle comparison in \eqref{eq:ordering}. Divide the randomized whole-space lower bound in Theorem~\ref{thm:space} by the deterministic cube upper bound in Theorem~\ref{thm:det}. For $d=3,4,5$ neither estimate loses a logarithm, and the respective differences $2\alpha_d-p_d$ are
\[
 \frac{\sqrt{13}-3}{2},\qquad \frac{5\sqrt{17}-17}{10},\qquad \frac{3\sqrt{21}-11}{6}.
\]
Each is positive. For $d\ge6$ the corresponding difference is $2-p_d=4/(d+1)>0$. This gives the stated bounds for that ratio.

Theorem~\ref{thm:separation} gives the first strict comparison in each row. For the last comparison in dimensions three through five, Theorem~\ref{thm:space} gives the positive differences $2(\beta_d-t_d)$ computed above. For every $d\ge6$, both whole-space costs are $\widetilde\Theta_d(X^2)$. This proves \eqref{eq:ordering}. Strict polynomial comparisons compose by multiplication of ratios.

For the remaining bounds in \eqref{eq:low-ratios}, divide each whole-space lower bound by the cube upper bound for the same algorithm class. In dimension three the randomized exponents match on both domains, with difference $2\alpha_3-\sigma_3=\sqrt{13}-3$. The deterministic ratio in this dimension has lower exponent $2\beta_3-p_3=(\sqrt{17}-3)/2$. In dimensions four and five the deterministic exponents match on both domains, with difference $2\beta_d-p_d=4/(d+1)$. For $d\ge6$ all four exponents match their respective lower bounds, so subtracting $q_d$ and $p_d$ from two gives \eqref{eq:high-ratios}.
\end{proof}

The qualitative ordering uses only the preliminary upper bounds in dimensions four and five, as observed after Theorem~\ref{thm:space}. For a further quantitative comparison, the matching bounds for deterministic search on the whole space and randomized search on the cube yield
\[
\frac{\RDs}{\RRc}=\widetilde\Theta_d(X^{2-\sigma_d})
\qquad(d=4,5).
\]

The comparison is between two problem classes. The cube has fixed side length and permits boundary solutions, with no initial gap bound. On $\R^d$ the initial gap is bounded and a small gradient norm is required.

\subsection{Relation to prior work}\label{sec:comparison}

\paragraph{Constrained stationarity.}
\citet{vavasis} studied the black-box complexity of local minimization. \citet{bm} introduced gradient flow trapping, obtained a randomized lower bound in the plane and gave the deterministic exponent $p_d$ by cut and flow. We use projected steps and sum the costs over shrinking boxes to remove a logarithmic factor from this last upper bound. The lower bound in Theorem~\ref{thm:det} establishes the optimality of that exponent for every $d\ge4$.

Two questions in Section~7 of the preprint by \citet{bm} concern the cube. Can one improve on the $\widetilde O(X)$ cost of gradient flow trapping in dimension three? Is $O_d(X)$ possible in every fixed dimension? Theorem~\ref{thm:cube} gives the sharp randomized exponent $\sigma_3=(5-\sqrt{13})/2$ up to logarithmic factors. The largest dimension admitting $O_d(X)$ queries is four for randomized algorithms and three for deterministic algorithms. Indeed $\sigma_4<1$, $p_3=1$, $\sigma_5>1$, $q_d>1$ for $d\ge6$ and $p_d>1$ for $d\ge4$. The same thresholds hold with exact values alone by Section~\ref{sec:values}.

\paragraph{Unconstrained stationarity.}
The lower bound of \citet{cdhs} allows the dimension to grow as the required accuracy increases. In one dimension, \citet{cbs} characterized the complexity of both gradient and value-and-gradient queries. In two dimensions, \citet{hz} gave a deterministic $O(1/\eps)$ algorithm using function values. Their planar lower bound and the randomized extension discussed in their Theorem~3.2 and Remark~1 also apply in higher dimensions by taking the objective independent of the added coordinates. Our three-dimensional construction gives the larger randomized lower exponent $(\sqrt{13}-1)/2$.

Our three-dimensional upper bound matches the lower exponent. Together with the one- and two-dimensional algorithms, the results in Theorem~\ref{thm:space} describe how the improvement over gradient descent changes with dimension. The four- and five-dimensional algorithms must control the cost of achieving a prescribed decrease in a large region. A bound in terms of the volume of the unit cube alone would not suffice.

\paragraph{General whole-space parameters.}
For $\Gamma,\Delta>0$, write $\RRs(\eps;\Gamma,\Delta)$ and $\RDs(\eps;\Gamma,\Delta)$ for the costs with $\Lip(\nabla f)\le\Gamma$ and initial gap at most $\Delta$. The change of variables in footnote~\ref{fn:normalization} is reversible and simulates each oracle call with one call in the other model. Thus, for every $\eps>0$,
\[
 \RRs(\eps;\Gamma,\Delta)=\RRs\bigl(\eps/\sqrt{\Gamma\Delta};1,1\bigr),\qquad
 \RDs(\eps;\Gamma,\Delta)=\RDs\bigl(\eps/\sqrt{\Gamma\Delta};1,1\bigr).
\]
Write $U=\Gamma\Delta/\eps^2$. As $U\to\infty$ both costs are $\widetilde\Theta_d(U)$ for every fixed $d\ge6$. For $3\le d\le5$, randomized complexity lies between $\Omega_d(U^{\alpha_d})$ and $\widetilde O_d(U^{t_d})$, while deterministic complexity lies between $\widetilde\Omega_d(U^{\beta_d})$ and $O_d(U)$.

\subsection{How the bounds arise}\label{sec:ideas}
\paragraph{Sampling a volume or covering a section.}
Rescale the cube to side $N=X$ and the target residual to one. For $1\le D\le N^2$, a grid of spacing comparable to $\sqrt D$ has $K\asymp_d(N/\sqrt D)^d$ vertices. The least value at the vertices of a cell approximates its minimum to within $O_d(D)$. The single-grid algorithm samples $\lceil D\rceil$ vertices independently and uniformly. The expected number of vertices with value below the best sample is $O(K/D)$. A short descent either succeeds or finds a component of low vertices. Exploring just that component produces a region in which only $O_d(D)$ decrease remains. Balancing the costs gives $(N/\sqrt D)^d\asymp_d D^2$, or $D\asymp_d N^{q_d}$.

A deterministic cut instead covers a whole cross section before descending. At the largest scale, balancing its grid cost with the descent cost gives $(N/\sqrt D)^{d-1}\asymp_d D$, or $D\asymp_d N^{p_d}$. The lower bounds recover the first balance for $d\ge6$ and the second for $d\ge4$, even for algorithms free to query points off the grid.

\paragraph{Using repeated visits to accelerate descent.}
A single grid becomes too expensive in low dimensions. Suppose many trials of a decreasing search have source values in a narrow interval. If these visits lie in a small region, a recursive search there is cheap. If they spread across many grid cells, an earlier trial can sample a later, lower point. The proof must account for the cost of finding the right cells without knowing the future trajectory. We test the number of low vertices at successive spatial scales and keep a random subset of the boxes for closer inspection. Reusing the answers to earlier tests limits the cost of checking which cells qualify on finer grids.

\paragraph{Hiding a path from adaptive queries.}
We hide the stationary points near the end of a descending path. A query chosen after seeing part of the path may be much more informative than a point fixed in advance. To handle this adaptivity, we draw a random breakpoint and couple two paths that share the prefix up to that point. Once we fix the first path and the algorithm's seed, its queries and output are fixed points. We bound the probability that any of them lies in the part of the second construction that can change. Exchangeability controls the reverse event. Outside these regions the two oracles must agree exactly, including the additive offsets in their function values.

\paragraph{Why the exit matters in dimension six.}
At a node with available decrease of order $D$, the path visits $\Theta(D^{1/4})$ rooms. A hidden subpath in a room ends with five random transverse coordinates spread over width $W\asymp D^{3/5}$. Testing them directly at resolution $H=D^{1/2}$ would give an area ratio $(H/W)^5\asymp D^{-1/2}$. We encode one coordinate along the wall over length $S\asymp D^{3/4}$ and stretch the other four to width $Y\asymp D^{5/8}$. The ratio becomes
\[
 \frac{H^5}{SY^4}\asymp D^{-3/4}.
\]
Averaging over the selected room contributes another factor $D^{-1/4}$. A wider wall would make the exit still harder to locate, but its thickened neighborhood would make a later room easier to detect. In dimension six these two constraints force the same exponent for $Y$ in our construction (Section~\ref{sec:space-construction}).

\paragraph{Smaller dimensions and logarithmic losses.}
The initial construction spaces the gates on the scale of the decrease allowed to a child. In dimensions three through five we improve the bound by choosing these scales separately. In dimension three a return can extend much farther than the child itself. The smoothing width grows along this return so that the gradient stays uniformly Lipschitz. The probability calculation sums over lags without a logarithmic cost. With suitable constants its rescaled recursion contracts in dimensions three through five.

\paragraph{Extending the path after observing a block of queries.}
For a deterministic strategy, earlier answers determine the next query. We choose the route one block at a time and mask new pieces near old queries to reproduce the old replies exactly. In dimensions three through five, we repeat this choice inside each room. The child grid retains many possible final columns even after it has answered its query budget. Each column prescribes a different return through the parent room. We show that the restrictions inherited from an earlier generation can be satisfied without propagating them through all subsequent generations.

\paragraph{Organization.}
Section~\ref{sec:upper} proves the general upper bounds and derives the sharper randomized bounds for $3\le d\le5$ from the searches in Appendix~\ref{app:companion}. Section~\ref{sec:lower} proves the lower bounds in order of dependence. The whole-space construction supplies the common building blocks. We then arrange them inside a cube and finally choose the outer path adaptively for deterministic search. Appendix~\ref{app:upper} proves the auxiliary algorithmic estimates. Appendices~\ref{app:spec}--\ref{app:analytic} specify the paths and construct the smooth objective. Appendices~\ref{app:adversary} and~\ref{app:det-smooth} treat the deterministic construction. Appendix~\ref{app:folded} nests the online construction for the low-dimensional deterministic bounds. Appendix~\ref{app:smallrandom} proves the sharper randomized bounds on both domains by separating the height and spacing scales. In Appendix~\ref{app:companion}, Proposition~\ref{i3:prescribed} gives the three-dimensional search, Proposition~\ref{ic:volume} yields the four- and five-dimensional cube bounds, and Propositions~\ref{iw:four} and~\ref{iw:five} give the corresponding whole-space bounds.

\FloatBarrier
\Needspace{9\baselineskip}
\paragraph{Independent work.}
As we were completing this manuscript, we learned of the concurrent work of Zhou, Liu, and Suzuki.\footnote{Huanjian Zhou, Chengchang Liu, and Taiji Suzuki, \emph{Gradient Descent is Optimal for Nonconvex Optimization when $d\ge7$}, \href{https://arxiv.org/abs/2612.39689v1}{arXiv:2612.39689v1}, 2026.}
The two groups independently established the optimality of the quadratic exponent for $d\ge7$. Their Theorem~7 gives a lower bound without logarithmic losses in this range. Our lower bound holds down to $d=6$ up to polylogarithmic factors. 

\section{Upper bounds}\label{sec:upper}
We first give the single-grid randomized method and the deterministic method on the cube, followed by the whole-space gradient descent bound. Section~\ref{sec:lowup} reduces the sharper low-dimensional estimates to search problems at fixed accuracy. Appendix~\ref{app:upper} supplies the elementary estimates and Appendix~\ref{app:companion} proves the search bounds.

\subsection{Projected steps and grid notation}\label{sec:upper-concepts}
\paragraph{Projected gradient steps.}
Let $C$ be closed and convex, and let $F$ be differentiable on a
neighborhood of $C$ with $\Lip_C(\nabla F)\le1$. Let $\Pi_C$ denote Euclidean projection onto $C$. For $x\in C$ the
\emph{projected gradient step} is $y=\Pi_C(x-\nabla F(x))$, and
$n=x-y-\nabla F(x)$ is its \emph{normal correction}, the part of the
gradient step that the projection removes. The variational
characterization of the projection gives $n\in N_C(y)$. On $\R^d$ the
projected step is the ordinary gradient step and $n=0$.

For the box $C_N=[0,N]^d$ with $N>0$, put $g=\nabla F(y)$. The normal cone is a product of one-dimensional cones, so
\[
 \rho_F(y)^2=\sum_{0<y_j<N}g_j^2+
             \sum_{y_j=0}(-g_j)_+^2+\sum_{y_j=N}(g_j)_+^2 .
\]
Indeed, the outward normal component is zero at an interior coordinate, nonpositive at a lower endpoint and nonnegative at an upper endpoint. Thus a query at $y$ suffices to test the residual, even where several faces meet.

\paragraph{Grids, faces and randomized rounding.}
Let $m_0$ be a positive integer and put
$h_0=N/m_0$. The grid of spacing $h_0$
on $C_N=[0,N]^d$ has vertex set $(h_0\mathbb Z)^d\cap C_N$. Its
\emph{cells} are the closed cubes $h_0(z+[0,1]^d)$, $z\in\mathbb Z^d$,
that are contained in $C_N$. Its \emph{faces} are the faces of the cells,
including the vertices and the cells themselves. Every $u\in C_N$ lies in
the relative interior of exactly one face, the \emph{smallest face
containing $u$}. Its free coordinates are the indices $a$ with
$u_a\notin h_0\mathbb Z$. A cell contains $u$ if and only if it contains
this face. The \emph{randomized rounding} of $u$ is the random vertex $V$
obtained by rounding every free coordinate of $u$, independently, to one
of its two neighboring grid values with mean $u_a$, and by keeping the
other coordinates fixed. Thus $\E V=u$ and $V$ is a vertex of the smallest face containing $u$. For a grid face $G$ write
\[
 \operatorname{Vert}(G)=\{\text{vertices of }G\},\qquad
 m(G)=\min_{v\in\operatorname{Vert}(G)} F(v).
\]
The minimum over all points of the closed face may be strictly smaller than $m(G)$.

\paragraph{Ranks and active components.}
Order the vertices by increasing value of $F$, breaking ties by a fixed
enumeration of the grid. The \emph{rank} of a vertex is its position in
this order. Two distinct vertices are \emph{adjacent} if they are vertices
of a common cell, so that every vertex has at most $3^d-1$ neighbors. For
a threshold $\theta$, a vertex is \emph{active} if its value is at most
$\theta$. The \emph{active component} of an active vertex is its connected
component in the adjacency graph restricted to the active vertices.

\subsection{Randomized search on the cube (Theorem~\ref{thm:cube})}\label{sec:upper-cube}

\paragraph{Overview.}
Work on the rescaled cube $C_N=[0,N]^d$, with $N=X$ and $F(u)=N^2f(u/N)$. The target residual is now one. Although the initial gap can be arbitrarily large, a single projected step gives a uniform bound on the remaining gap. Indeed, let $z\in\arg\min_{C_N}F$ and set
\[
 Q_x(v)=F(x)+\ip{\nabla F(x)}{v-x}+\tfrac12\norm{v-x}^2.
\]
The projected step $y=\Pi_{C_N}(x-\nabla F(x))$ minimizes $Q_x$ on $C_N$. The two sides of the smoothness inequality give
\[
 F(y)\le Q_x(y)\le Q_x(z)\le F(z)+\norm{x-z}^2\le F(z)+dN^2.
\]
By Lemma~\ref{lem:projstep}, each subsequent step whose endpoint fails the test decreases $F$ by more than $1/8$. This gives the standard $O_d(N^2)$ bound.

Choose a parameter $1\le D\le N^2$, to be fixed by balancing two costs. We seek a closed region, called a \emph{basin}, with a known point $u$ and at most $D/8$ of remaining decrease. Specifically, $F\ge F(u)-D/8$ throughout the basin, and $F>F(u)$ on its boundary relative to $C_N$. By Lemma~\ref{lem:projstep}, $F$ is nonincreasing along each projected step segment. Thus descent from $u$ stays in the basin and reaches unit residual within $O(D)$ steps.

Choose $m_0=\lceil dN/\sqrt D\rceil$ equal subdivisions in each direction. The spacing is $h_0=N/m_0\asymp_d\sqrt D$ for $1\le D\le N^2$. The grid has $K=(m_0+1)^d\asymp_d N^dD^{-d/2}$ vertices. Randomized rounding bounds the minimum over the vertices of the smallest face containing any point $p$ by $F(p)+D/8$. We use this fact twice, first to enter a low component and then to control the values between its vertices.

\emph{Sampling.} Draw $k_0=\lceil D\rceil$ vertices uniformly with replacement and choose the lowest sampled vertex $x_0$. In expectation at most $K/(k_0+1)$ grid vertices have strictly smaller value. This rank estimate is independent of the range of $F$.

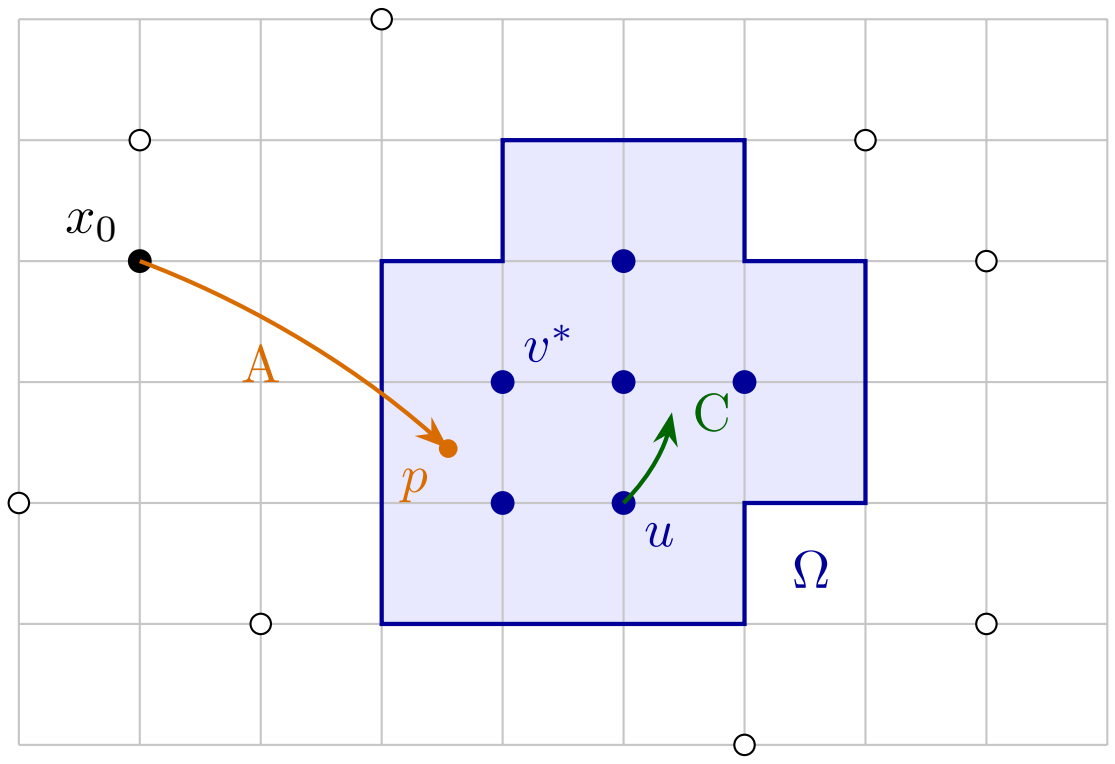
\begin{figure}[htbp]
\centering
\begin{tikzpicture}[scale=0.8,font=\small]
 \foreach \x/\y in {3/1,4/1,5/1,3/2,4/2,5/2,6/2,3/3,4/3,5/3,6/3,4/4,5/4}
   {\fill[blue!9] (\x,\y) rectangle ++(1,1);}
 \draw[gray!45] (0,0) grid (9,6);
 \draw[blue!60!black,thick] (3,1)--(6,1)--(6,2)--(7,2)--(7,4)--(6,4)
   --(6,5)--(4,5)--(4,4)--(3,4)--cycle;
 \foreach \x/\y in {4/2,5/2,4/3,5/3,6/3,5/4}
   {\fill[blue!60!black] (\x,\y) circle[radius=2.8pt];}
 \foreach \x/\y in {1/5,7/5,2/1,8/1,6/0,0/2,8/4,3/6}
   {\draw[black,fill=white] (\x,\y) circle[radius=2.4pt];}
 \fill[black] (1,4) circle[radius=2.8pt];
 \node[above left] at (1,4) {$x_0$};
 \draw[-{Stealth[length=2.2mm]},thick,orange!85!black]
   (1,4) .. controls (1.8,3.7) and (2.7,3.2) .. (3.55,2.45);
 \fill[orange!85!black] (3.55,2.45) circle[radius=2.2pt];
 \node[orange!85!black,below left] at (3.55,2.45) {$p$};
 \node[orange!85!black] at (2.0,3.15) {A};
 \node[blue!60!black,above right] at (4,3) {$v^*$};
 \node[blue!60!black,below right] at (5,2) {$u$};
 \draw[-{Stealth[length=2.2mm]},thick,green!40!black]
   (5,2) .. controls (5.25,2.25) and (5.35,2.5) .. (5.4,2.75);
 \node[green!40!black,right] at (5.4,2.75) {C};
 \node[blue!60!black] at (6.55,1.45) {$\Omega$};
\end{tikzpicture}
\caption{Search on the cube. The black dot $x_0$ is the lowest sampled vertex. Open circles mark the other samples. Phase~A descends to $p$. Phase~B explores the active component of $v^*$ (blue dots). Phase~C starts at its minimum $u$ and stays in the shaded union $\Omega$ of incident cells.}
\label{fig:basin}
\end{figure}

\emph{Descent and exploration.} Figure~\ref{fig:basin} shows the three phases. In Phase~A, descend from $x_0$ until the residual test succeeds or the value has decreased by at least $D$. In the latter case rounding gives a vertex $v^*$ at least $7D/8$ below $x_0$. In Phase~B, explore its connected component among vertices of value at most $F(x_0)-D/2$. Every active vertex reached has value strictly below $F(x_0)$. Testing its neighbors costs at most $3^d-1$ additional queries, including tests of inactive neighbors. No exploration is needed when Phase~A succeeds.

\emph{Confinement.} Let $u$ minimize $F$ over the component and let $\Omega$ be the union of the cells incident to it. A vertex of these cells with value below $F(u)$ would itself belong to the component. At any boundary point relative to $C_N$, all vertices of its smallest face are inactive. Otherwise every incident cell would belong to $\Omega$. Applying the rounding bound in these two cases gives the required basin properties. Phase~C descends from $u$ within $\Omega$.

Sampling and descent cost $O_d(D)$ queries, while exploration costs $O_d(K/D)$ in expectation. Balancing the terms gives
\[
 K\asymp_d D^2,\qquad N^dD^{-d/2}\asymp_d D^2,\qquad D=N^{2d/(d+4)}.
\]
The number of grid cells is comparable to $K$. The lower bound in Section~\ref{sec:lower-cube} uses the same relation between resolution and volume.

\begin{proof}[\proofof{the $O_d(X^{q_d})$ bound in Theorem~\ref{thm:cube}}]
We describe the algorithm in rescaled coordinates and count every oracle call.

\textbf{Step 1. Rescaling.}
Put $N=X$, $C_N=[0,N]^d$ and $F(u)=N^2f(u/N)$. Then $\nabla
F(u)=N\nabla f(u/N)$, so $\Lip_{C_N}(\nabla F)=\Lip_C(\nabla f)\le1$.
Since $N_{C_N}(u)=N_C(u/N)$ is a cone, $\rho_F(u)=N\rho_f(u/N)$. A query
of $F$ at $u$ is a query of $f$ at $u/N$, so it suffices to find
$u\in C_N$ with $\rho_F(u)\le1$ and to return $u/N$. Steps~2--6 work in the rescaled coordinates. Whenever a phase returns a point, the algorithm divides it by $N$ before output.

\textbf{Step 2. The grid.}
Put $D=N^{q_d}$, $m_0=\lceil dN/\sqrt D\rceil$ and $h_0=N/m_0$, so that
$h_0\le\sqrt D/d$ and $dh_0^2/8\le D/8$. By Lemma~\ref{lem:rounding}, for
every $u\in C_N$, with $G(u)$ the smallest face containing $u$,
\begin{equation}\label{eq:rounding}
  m(G(u))\le F(u)+D/8 .
\end{equation}
This inequality is used in two directions. It produces a low vertex next
to a low point, and it shows that a point is at most $D/8$ below the
lowest vertex of its face. For small $\eps$ we have $dN/\sqrt D\ge1$, so $m_0+1\le dN/\sqrt D+2\le
3dN/\sqrt D$, and the number of vertices is
$K=(m_0+1)^d\le(3dN/\sqrt D)^d=(3d)^dD^2$, because
$D^{(d+4)/2}=N^d$.

\textbf{Step 3. Rank sampling.}
Query $k_0=\lceil D\rceil$ vertices drawn independently and uniformly with
replacement, and let $x_0$ be the sampled vertex of least rank. Comparing sampled values and breaking ties by the fixed enumeration determines $x_0$ without computing its global rank. Let
$Z$ be the number of vertices $v$ with $F(v)<F(x_0)$. By
Lemma~\ref{lem:rank},
\[
 \E Z\le\frac{K}{k_0+1}\le(3d)^dD .
\]

\textbf{Step 4. Phase A.}
If $\rho_F(x_0)\le1$, return $x_0$. Otherwise take projected gradient
steps $x\mapsto\Pi_{C_N}(x-\nabla F(x))$ from $x_0$, querying each new
point, until the new point $p$ satisfies $\rho_F(p)\le1$ or
$F(p)\le F(x_0)-D$. By Lemma~\ref{lem:projstep}, every step that ends at
residual greater than one decreases $F$ by more than $1/8$. If $s\ge1$ steps
are taken without stopping and $x_s$ is the resulting point, then $F(x_0)-D<F(x_s)<F(x_0)-s/8$, so $s<8D$.
Phase~A therefore uses at most $\lceil8D\rceil$ queries. If it stops with
$\rho_F(p)\le1$, return $p$.

\textbf{Step 5. Phase B.}
Otherwise $F(p)\le F(x_0)-D$. Query the at most $2^d$ vertices of the
smallest face containing $p$, and let $v^*$ be one of least value. By
\eqref{eq:rounding}, $F(v^*)\le F(x_0)-7D/8$. Put $\theta=F(x_0)-D/2$, so
that $v^*$ is active. Explore the active component $\mathcal K$ of $v^*$
by breadth-first search. Process each newly found active vertex once, testing it
and its neighbors and caching their values. This costs
at most $3^d|\mathcal K|$ queries. Each active vertex has value at most $\theta<F(x_0)$, so $|\mathcal K|\le Z$. On runs that end in Phase~A, set the exploration cost to zero. The bound $3^d Z$ then holds on every run, and the unconditional expected exploration cost is at most $3^d\E Z$.

\textbf{Step 6. The basin and Phase C.}
Let $u$ be a vertex of $\mathcal K$ of least value, and let $\Omega$ be the
union of the cells that have a vertex in $\mathcal K$. By
Lemma~\ref{lem:basin}, $F\ge F(u)-D/8$ on $\Omega$, and every projected
gradient step taken from a point $x\in\Omega$ with $F(x)\le F(u)$ ends in
$\Omega$ at a point whose value is at most $F(x)$. Take projected steps from
$u$ until the new point $y$ satisfies $\rho_F(y)\le1$, and return $y$. All
iterates lie in $\Omega$ and have values in $[F(u)-D/8,F(u)]$. Each step
that ends at residual greater than one decreases $F$ by more than $1/8$, by
Lemma~\ref{lem:projstep}, so fewer than $D$ such steps occur. Phase~C uses
at most $\lceil D\rceil$ queries.

\textbf{Step 7. Cost and correctness.}
Every sample sequence yields a rescaled point $y$ with $\rho_F(y)\le1$, so $\rho_f(y/N)\le
1/N=\eps$ for the output. The expected number of queries is at
most
\[
 k_0+\lceil8D\rceil+2^d+3^d\E Z+\lceil D\rceil\le C_dD=C_dX^{q_d}.
\]
This holds for every admissible $f$, without any bound on its range, its
gradient or its gap, and proves $\RRc(\eps)=O_d(X^{q_d})$ with a correct output
on every run.
\end{proof}

\subsection{Deterministic cuts on the cube (Theorem~\ref{thm:det})}\label{sec:upper-det}
We adapt the cut-and-flow approach of \citet{bm} to projected gradient steps. Only the analysis uses randomized rounding. Every oracle query is deterministic.

\paragraph{Overview.}
Use the same scaling $N=X$ and $F(u)=N^2f(u/N)$ as in Section~\ref{sec:upper-cube}. We maintain a box $B$ and a reference point $u\in B$. On every facet created by a cut, $F$ is strictly greater than $F(u)$. A projected gradient path starting in $B$ at value at most $F(u)$ cannot cross a cut facet, since the objective is nonincreasing along each step segment. The remaining facets lie on the boundary of $C_N$, which projection keeps the path from crossing.

Bisect $B$ perpendicular to a longest side of length $r$. A grid on the new cross section with spacing at most $h$ gives a vertex $v$ within $dh^2/8$ in value of the section minimum. Starting at the lower of $u$ and $v$, we either succeed within $O_d(h^2)$ projected steps or reach a point strictly below the entire section. Keeping the half that contains this point preserves the invariant. The choice $h=r^{(d-1)/(d+1)}$ balances the cost of covering the section and the cost of descent. Each cut costs $O_d(r^{p_d})$ queries, and after at most $d$ cuts the longest side is at most half as long.

\begin{figure}[htbp]
\centering
\begin{tikzpicture}[svg]
 \fill[zcoral!12] (60,60) rectangle (72,260);
 \draw[zcoral,line width=1pt] (72,60)--(72,260);
 \node[lb,anchor=base west] at (40,280) {old cut face: $F>F(u)$};
 \draw[zgraydk,line width=0.6pt] (72,60) rectangle (560,260);
 \draw[zteal,line width=1pt] (316,60)--(316,260);
 \foreach \y in {60,100,140,180,220,260} \fill[ztealdk] (316,\y) circle[radius=0.07cm];
 \fill[zcoral] (316,180) circle[radius=0.1cm];
 \node[lb,anchor=base east] at (306,184) {$v$};
 \draw[dar] (330,140)--(330,180);
 \node[lb,anchor=base west] at (336,164) {$h$};
 \node[lb,anchor=base] at (316,50) {mid-section $P$};
 \draw[dar] (72,300)--(560,300);
 \node[lb,anchor=base] at (316,318) {longest edge $r$};
 \fill[zgraydk] (150,210) circle[radius=0.08cm];
 \node[lb,anchor=base east] at (144,214) {$u$};
 \draw[->,ztealdk,line width=0.7pt] (316,180)--(360,200)--(400,215)--(440,222)--(470,226);
 \fill[ztealdk] (470,226) circle[radius=0.08cm];
 \node[lb,anchor=base] at (470,250) {$w$: below all of $P$};
 \fill[zteal!10] (316,62) rectangle (558,92);
 \node[lb,anchor=base] at (437,82) {keep the half-box containing $w$};
\end{tikzpicture}
\caption{One cut in two dimensions. The left facet comes from an earlier cut. Query the grid on the central section $P$, start projected descent at the lower of $u$ and the best grid point $v$, and retain the half-box containing the final point $w$.}
\label{fig:cutflow}
\end{figure}
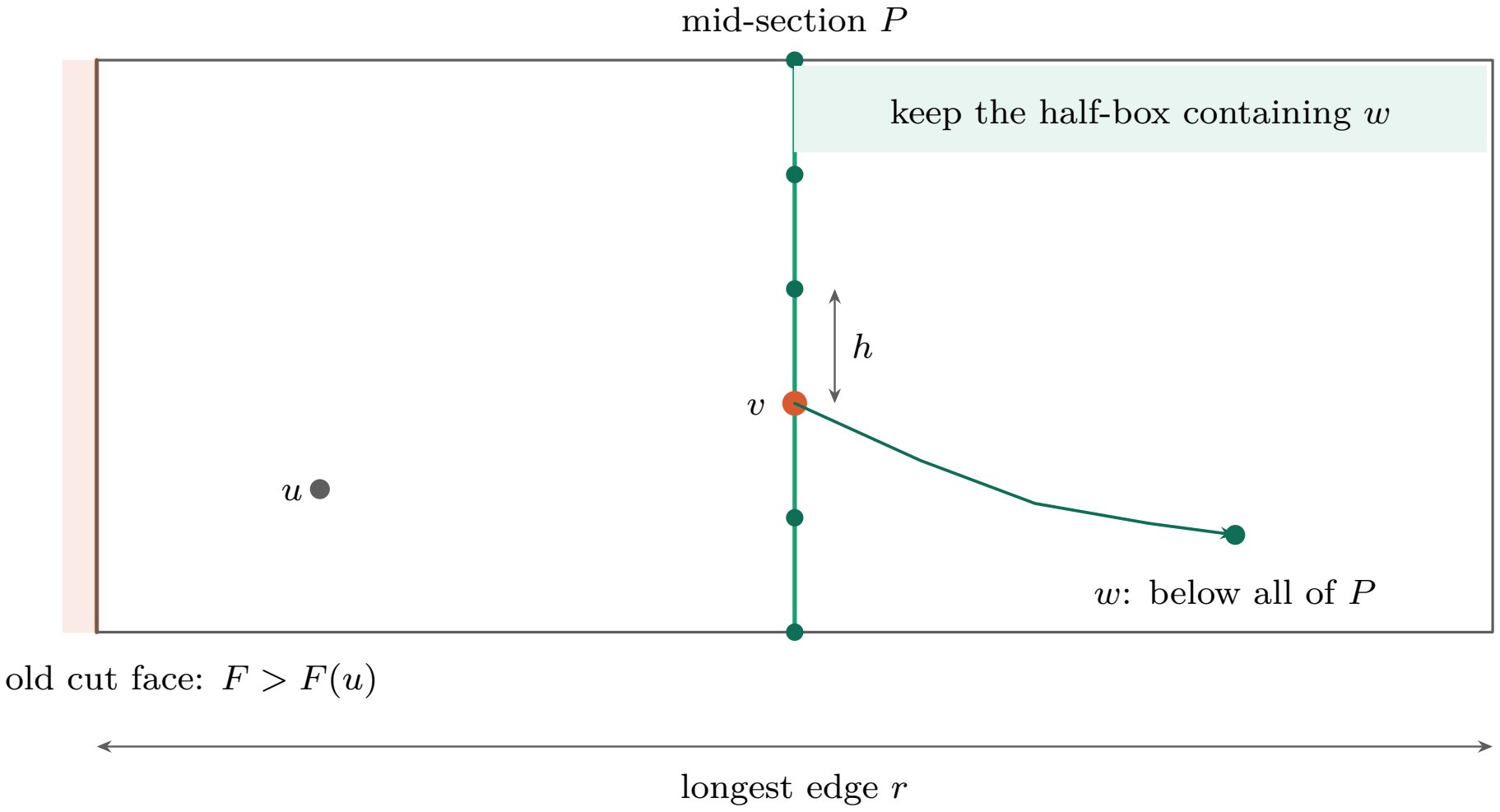

Once all side lengths are at most one, the same rounding estimate gives a vertex within $d/8$ of the minimum on the entire box. Confinement then allows only $O_d(1)$ further unsuccessful steps. Figure~\ref{fig:cutflow} illustrates a cut.

\begin{proof}[\proofof{the upper bound in Theorem~\ref{thm:det}}]
\textbf{Step 1. Rescaling.}
Take $N=X$, $C_N=[0,N]^d$ and $F(u)=N^2f(u/N)$. Then $\Lip_{C_N}(\nabla F)\le1$, $N_{C_N}(u)=N_{\cube}(u/N)$ and $\rho_F(u)=N\rho_f(u/N)$. Hence $\rho_F(u)\le1$ if and only if $\rho_f(u/N)\le\eps$, and a query to $F$ is a query to $f$. Resolve all ties by the natural coordinate order or lexicographic order, as appropriate. Whenever we query a point $y$ below, we test whether $\rho_F(y)\le1$ and, if so, output $y/N$. For $x\in C_N$ write a projected step as $x\mapsto y=\Pi_{C_N}(x-\nabla F(x))$. By Lemma~\ref{lem:projstep}, $F\le F(x)$ on the segment $[x,y]$, and $\rho_F(y)>1$ implies $F(y)<F(x)-1/8$.

\textbf{Step 2. The invariant.}
The algorithm maintains a closed axis-parallel box $B\subseteq C_N$ and a reference point $u\in B$. Each facet (a face of codimension one) either lies on $\partial C_N$ or comes from an earlier cut. On every such \emph{cut facet} we require $F>F(u)$. Initially $B=C_N$ and we query the center $u$ of $C_N$. The invariant holds because there are no cut facets.

We claim that every projected gradient path starting at $x_0\in B$ with $F(x_0)\le F(u)$ stays in $B$. Suppose a segment $[x,y]$ is the first to leave $B$. Both endpoints lie in $C_N$. At the last point of the segment in $B$, some coordinate reaches an endpoint of its interval in $B$ and subsequently leaves that interval. Since the segment stays in $C_N$, the corresponding facet must be a cut facet. There $F>F(u)$, contradicting $F\le F(x)\le F(x_0)\le F(u)$ along the segment.

\textbf{Step 3. One cut.}
Let $r>1$ be the longest side length of $B$. Bisect $B$ perpendicular to a side of length $r$ and denote the central section by $P$. Set $h=r^{(d-1)/(d+1)}$. For each of the $d-1$ coordinate intervals of $P$, of length $\ell_j$, use $\lceil\ell_j/h\rceil$ equal subintervals and include both endpoints. The product grid has spacing at most $h$ in every direction and at most $(r/h+2)^{d-1}$ points. Query the grid and let $v$ be a minimizer of $F$ on it.

Every $z\in P$ lies in a grid cell, a box in $P$ with all edges of length at most $h$. As in the proof of Lemma~\ref{lem:rounding}, round each coordinate of $z$ independently to one of the two endpoints of the corresponding edge of the cell so that $\E V=z$. The cell is a convex subset of $C_N$, and Taylor's formula with the Lipschitz bound gives $\E F(V)\le F(z)+\tfrac12\E\norm{V-z}^2\le F(z)+(d-1)h^2/8$. Since $V$ is always a grid point,
\begin{equation}\label{eq:cutgrid}
 F(v)\le F(z)+dh^2/8\qquad\text{for all }z\in P .
\end{equation}

Choose $w_0\in\arg\min_{x\in\{u,v\}}F(x)$. Then $w_0\in B$ and $F(w_0)\le F(u)$. Take at most $K=\lceil dh^2\rceil+1$ projected steps $w_0,w_1,\ldots$ from $w_0$. If one of them succeeds, the algorithm stops. Otherwise Step~1 gives $F(w_K)<F(w_0)-K/8\le F(v)-K/8$, and by \eqref{eq:cutgrid}
\[
 F(w_K)<\min_PF+\frac{dh^2}8-\frac K8<\min_PF .
\]
Step~2 gives $w_K\in B$, and $F(w_K)<\min_PF$ implies $w_K\notin P$. Retain the closed half-box $B'$ containing $w_K$ and set $u'=w_K$. The old cut facets that remain satisfy $F>F(u)\ge F(w_0)>F(w_K)$. The new facet $P$ satisfies $F\ge\min_PF>F(w_K)$. Hence the invariant holds for $(B',u')$. The cut costs at most
\[
 (r/h+2)^{d-1}+K\le 3^{d-1}(r/h)^{d-1}+(d+2)h^2
 = (3^{d-1}+d+2)\,r^{p_d},
\]
where we used $r>1$, $r/h=r^{2/(d+1)}$ and $h^2=r^{2(d-1)/(d+1)}$.

\textbf{Step 4. The last box.}
If the longest edge of $B$ is at most one, query all $2^d$ vertices of $B$ and let $v$ be the lowest. As in Step~3, rounding an arbitrary $z\in B$ randomly to the vertices of $B$ gives $F(v)\le F(z)+d/8$ for all $z\in B$. Take at most $d+1$ projected steps from the lower of $u$ and $v$. If none succeeds, the final point $w$ satisfies $F(w)<F(v)-(d+1)/8<\min_BF$, contradicting $w\in B$ from Step~2. Thus the algorithm succeeds in this phase after at most $2^d+d+1$ queries.

\textbf{Step 5. Total cost.}
If the current longest side has length $r$, at most $d$ coordinate intervals have length greater than $r/2$. While any such interval remains, a cut halves one of them and leaves the others unchanged. Thus at most $d$ cuts occur with longest side length in $(N2^{-k-1},N2^{-k}]$. Each costs at most $C'_d(N2^{-k})^{p_d}$, where $C'_d=3^{d-1}+d+2$. Summing over $k\ge0$ gives
\[
 \sum_{k\ge0}dC'_d\,(N2^{-k})^{p_d}\le\frac{dC'_d}{1-2^{-p_d}}\,N^{p_d}.
\]
Adding the query at the initial point and the $O_d(1)$ queries of Step~4, the total number of queries is $O_d(N^{p_d})=O_d(X^{p_d})$. The bound holds for every admissible $f$, with no restriction on the range, the gradient or the gap, and the algorithm always succeeds. This proves $\RDc(\eps)\le C_dX^{p_d}$.
\end{proof}

\subsection{Implementation on the cube with values alone}\label{sec:values}
The cube bounds also apply in the sequential value model of \citet[Sections~1.1--1.2 of the preprint]{bm}. Their local variational condition says that for each $\eps'>\eps$, nearby feasible $y$ satisfy $f(y)\ge f(x)-\eps'\|y-x\|$. On a box this is equivalent to $\rho_f(x)\le\eps$. Indeed the maximum of $-\ip{\nabla f(x)}v$ over unit-ball directions $v$ pointing into the box is $\rho_f(x)$, by coordinatewise projection onto the normal cone. Taking directional derivatives proves necessity and the first-order expansion proves sufficiency.

The lower bounds remain valid since a value query discards information. For the upper bounds we give a step that certifies the residual using only values. On $C_N$ estimate each partial derivative by a signed one-sided difference of length $1/(16\sqrt d)$ in a feasible direction. For $N\ge1$ one such direction always exists. By smoothness, the resulting vector $\widehat g$ satisfies $\|\widehat g-\nabla F(x)\|\le\eta=1/32$. Set
\[
 y=\Pi_{C_N}(x-\widehat g/2),\qquad r=\|y-x\|.
\]
Since $2(x-y)-\widehat g\in N_{C_N}(y)$, we have $\rho_F(y)\le3r+\eta$. Return $y$ if $r\le31/96$. Otherwise the projection inequality gives $\ip{\widehat g}{y-x}\le-2r^2$, so for $0\le t\le1$,
\[
 \frac{d}{dt}F(x+t(y-x))\le -(2-t)r^2+\eta r<0,\qquad
 F(x)-F(y)\ge\tfrac32r^2-\eta r>1/8.
\]
Use this step in each descent phase and omit the optional residual checks at sampled or grid vertices. On a short step the algorithm terminates. Every other step preserves confinement and supplies the decrease used in both proofs. Grid comparisons still use exact values. The overhead per step is $O(d)$, and the single-grid algorithm still succeeds for every sample sequence. For the sharper randomized bounds see Section~\ref{i3:cube} and the value implementation following the proof of Proposition~\ref{ic:volume}. Those searches must also account for the artificial boundaries of intermediate regions.

\subsection{Gradient descent on the whole space (Theorem~\ref{thm:space})}\label{sec:upper-space}
\paragraph{Overview.}
A unit gradient step decreases the objective by more than $\eps^2/2$ whenever the current point fails the stationarity test. Since the initial gap is at most one, fewer than $2X^2$ queries can fail. The argument uses no information about the dimension. Section~\ref{sec:lower-space} shows that for every fixed $d\ge6$, even randomized algorithms allowed to query arbitrary points can improve this bound by at most a polylogarithmic factor.

\begin{proof}[\proofof{the gradient descent bound in Theorem~\ref{thm:space}}]
Put $x_1=x_{\mathrm{in}}$. For $t=1,2,\ldots$ query $x_t$. If
$\|\nabla f(x_t)\|\le\eps$, return $x_t$. Otherwise set
$x_{t+1}=x_t-\nabla f(x_t)$. Since $\nabla f$ is $1$-Lipschitz,
\[
 f(x_{t+1})\le f(x_t)-\|\nabla f(x_t)\|^2+\tfrac12\|\nabla f(x_t)\|^2
 =f(x_t)-\tfrac12\|\nabla f(x_t)\|^2 .
\]
Suppose that the first $T$ queries are unsuccessful for some integer $T\ge1$. Summing this
inequality over $t\le T$ gives
\[
 \frac{T\eps^2}{2}<f(x_{\mathrm{in}})-f(x_{T+1})\le
 f(x_{\mathrm{in}})-\inf f\le1 ,
\]
so $T<2X^2$. Since $T$ is an integer, the successful query occurs by query $\lceil 2X^2\rceil$.
\end{proof}

The quadratic dependence is intrinsic to unit-step gradient descent even in one dimension. For $0<\eps\le1/2$ and any $d\ge1$, let $e_1$ be the first coordinate vector and take
\[
 f(z)=\tfrac12(z_1)_+^2-\tfrac12(z_1-2\eps)_+^2,\qquad x_{\mathrm{in}}=e_1/(2\eps).
\]
The gradient $\nabla f(z)=\min\{(z_1)_+,2\eps\}e_1$ is $1$-Lipschitz and the initial gap is $1-2\eps^2$. While the first coordinate is at least $2\eps$, each step reduces it by exactly $2\eps$ and the stationarity test fails. Thus at least $\lfloor 1/(4\eps^2)\rfloor$ queries fail. The algorithms below improve on this worst-case exponent by querying points off the gradient descent trajectory.

\subsection{Randomized upper bounds in dimensions three through five}\label{sec:lowup}
The searches in Appendix~\ref{app:companion} have bounded numbers of trials. Whenever a trial uses a geometric stopping time, sample its length by inverse transformation of a fresh uniform variable on $[0,1)$. This length is finite for every seed. A trial may stop earlier on success.
\paragraph{The cube.}
As before set $N=X$, $C_N=[0,N]^d$ and $F(z)=N^2f(z/N)$. Take $D$ such that $N^d=D^{d/2+2\alpha_d}$. The search of Section~\ref{i3:cube} for $d=3$ and Proposition~\ref{ic:volume} for $d=4,5$ gives a unit-residual point on $C_N$ at expected cost
\[
 \widetilde O_d(D^{\alpha_d})
 =\widetilde O_d(N^{2d\alpha_d/(d+4\alpha_d)})=\widetilde O_d(X^{\sigma_d}).
\]
There is no artificial boundary. For the volume search the entire cube is one cell of side $N\ge\sqrt D$. Here is a common restart rule for both constructions. In three dimensions a single attempt succeeds with probability at least $1/4$, so group up to three independent attempts into a round, stopping at the first success. Its failure probability is at most $(3/4)^3<1/2$. In dimensions four and five one attempt suffices per round. Verify the output and after $\lceil 4\log_2(eX)\rceil$ unsuccessful rounds use the deterministic search of Section~\ref{sec:upper-det}. Its expected contribution is $O_d(X^{p_d-4})$. Each round uses fresh randomness, so the expected total cost of the rounds is at most twice the unconditional expected cost of the first round, including failures. This proves the low-dimensional upper bound in Theorem~\ref{thm:cube}.

\paragraph{The whole space.}
Take $a=\eps/3$, $D=a^{-2}$. On the cube $[-8D,8D]^d$ use
\[
 G(z)=\tfrac12\big(a^{-2}f(x_{\rm in}+az)+\sqrt{1+\|z\|^2}-1\big)
\]
with source $0$. Each term inside the parentheses has gradient Lipschitz constant at most one. The initial gap implies
\[
 G(z)-G(0)\ge\tfrac12(-D+\sqrt{1+\|z\|^2}-1).
\]
Translate the cube to $C_{16D}$ and apply Proposition~\ref{i3:prescribed}, \ref{iw:four} or \ref{iw:five} according to the dimension. The side lies between $\sqrt D$ and $D^2$ for sufficiently large $D$ and the diameter is below $4D^2$. There is no relative boundary. The last inequality precludes a decrease of $D$ and puts the entire initial sublevel set in the interior. Hence on success $\|\nabla G(z)\|\le1$ and
\[
 \|\nabla f(x_{\rm in}+az)\|\le a(2\|\nabla G(z)\|+1)\le\eps.
\]
One query simulates each search query. In each dimension one attempt succeeds with probability at least $1/2$. Use one attempt per round. With the preceding cutoff, the expected cost of the gradient descent fallback is at most $(eX)^{-4}\lceil 2X^2\rceil$. Thus the entire search costs $\widetilde O_d(D^{t_d})=\widetilde O_d(X^{2t_d})$ in expectation. This proves the remaining upper bounds in Theorem~\ref{thm:space}.

\FloatBarrier

\section{Lower bounds}\label{sec:lower}
We begin with a counting argument for adaptive queries. Section~\ref{sec:lower-space} constructs a finite family of smooth functions on $\R^d$ and proves the lower bound in Theorem~\ref{thm:space} for every fixed $d\ge6$. This construction isolates the parts of the argument common to both domains. For Theorem~\ref{thm:cube}, Section~\ref{sec:lower-cube} folds the outermost path into a grid. For Theorem~\ref{thm:det}, Section~\ref{sec:lower-det} chooses that path online while preserving the exact replies to all earlier queries. Section~\ref{sec:lower-small} explains how the two constructions change in dimensions three through five.

\subsection{A counting lemma for adaptive queries}\label{sec:count}
Each oracle reply can rule out continuations of a hidden path. A probability bound for a fixed query under the original input distribution may therefore fail for an adaptive query conditioned on past replies. We compare two runs of the algorithm on inputs that share part of their construction. After fixing the entire first run, we estimate the probability that any given point of this run lies in a specified region of the second input.

Let $\omega$ denote the random input parameter. Independently choose a \emph{breakpoint} $\mathfrak c$ that specifies which data to retain. Resampling the remaining data gives a second parameter $\omega'$. Each realization has a \emph{hidden set} $\mathcal U_{\mathfrak c}(\omega)$. The union of the two hidden sets must cover every point at which the two oracles differ.

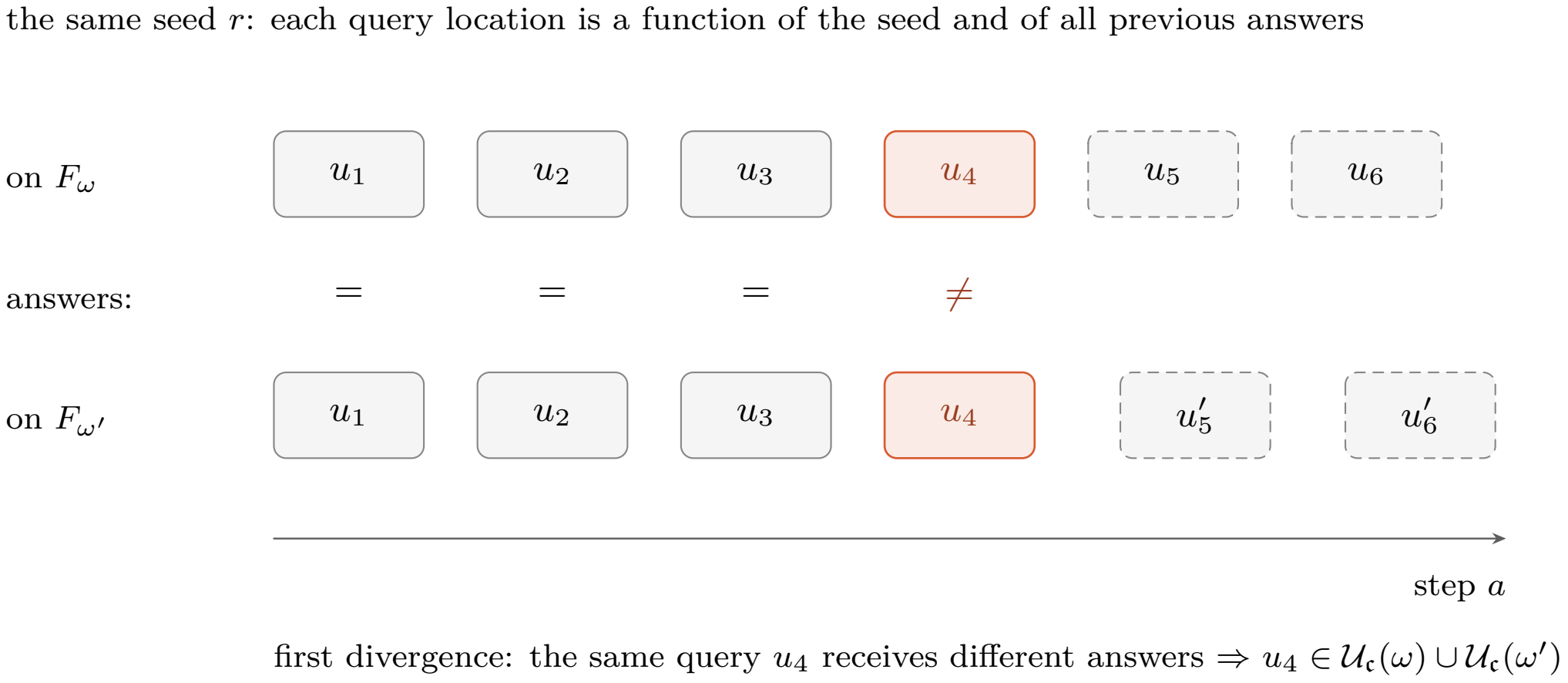
\begin{figure}[!htb]
\centering
\begin{tikzpicture}[svg]
 \tikzset{qn/.style={font=\footnotesize,anchor=center,inner sep=0pt}}
 \node[lb,anchor=base west] at (60,36) {the same seed $r$: each query location is a function of the seed and of all previous answers};
 \node[lb,anchor=base west] at (60,95) {on $F_\omega$};
 \node[lb,anchor=base west] at (60,185) {on $F_{\omega'}$};
 \node[lb,anchor=base west] at (60,140) {answers:};
 \foreach \y in {74,164} {
   \foreach \x/\k in {160/1,236/2,312/3} {\draw[nbox,rounded corners=3pt] (\x,\y) rectangle ++(56,32);
     \node[qn] at (\x+28,\y+16) {$u_\k$};}
   \draw[cbox,rounded corners=3pt] (388,\y) rectangle ++(56,32);
   \node[qn,text=zcoraldk] at (416,\y+16) {$u_4$};}
 \draw[nbox,rounded corners=3pt,dash pattern=on 2.5pt off 2pt] (464,74) rectangle ++(56,32);
 \draw[nbox,rounded corners=3pt,dash pattern=on 2.5pt off 2pt] (540,74) rectangle ++(56,32);
 \node[qn] at (492,90) {$u_5$};
 \node[qn] at (568,90) {$u_6$};
 \draw[nbox,rounded corners=3pt,dash pattern=on 2.5pt off 2pt] (476,164) rectangle ++(56,32);
 \draw[nbox,rounded corners=3pt,dash pattern=on 2.5pt off 2pt] (560,164) rectangle ++(56,32);
 \node[qn] at (504,180) {$u_5'$};
 \node[qn] at (588,180) {$u_6'$};
 \foreach \x in {188,264,340} \node[qn] at (\x,135) {$=$};
 \node[qn,text=zcoraldk] at (416,135) {$\neq$};
 \draw[sar] (160,226)--(620,226);
 \node[lb,anchor=base east] at (620,247) {step $a$};
 \node[lb,anchor=base west] at (160,274) {first divergence: the same query $u_4$ receives different answers $\Rightarrow$ $u_4\in \mathcal U_{\mathfrak c}(\omega)\cup \mathcal U_{\mathfrak c}(\omega')$};
\end{tikzpicture}
\caption{Two runs with a common seed. The first three queries and replies coincide. At the fourth query the two functions give different replies at the common location $u_4$, which must therefore lie in the union of the hidden sets. Subsequent queries may differ (dashed boxes).}
\label{fig:pf-transcript}
\end{figure}

\begin{lemma}\label{lem:count}
Let $(\mathfrak c,\omega,\omega')$ have finite support. Assume that $\mathfrak c$ is independent of $\omega$ and that the joint law is invariant under interchanging $\omega$ and $\omega'$. For each $\omega$, let $F_\omega$ be differentiable on a neighborhood of a common domain $C$ and let $\mathcal Z_\omega\subseteq C$ be the Borel set of acceptable outputs. The only information about $\omega$ available to the algorithm comes from the oracle replies. For each pair $(\mathfrak c,\omega)$, let $\mathcal U_{\mathfrak c}(\omega)\subseteq C$ be a Borel set. All quantifiers over random parameters in this lemma range over their respective supports. Suppose that the following conditions hold for some $p>0$.
\begin{enumerate}
\item[(U1)] For every possible triple $(\mathfrak c,\omega,\omega')$, the function values and gradients of $F_\omega$ and $F_{\omega'}$ agree throughout $C\setminus(\mathcal U_{\mathfrak c}(\omega)\cup\mathcal U_{\mathfrak c}(\omega'))$.
\item[(U2)] For every $\mathfrak c$ and $\omega$, we have $\mathcal Z_\omega\subseteq\mathcal U_{\mathfrak c}(\omega)$.
\item[(U3)] For every $u\in C$ and $\omega$, we have $\E_{\mathfrak c}\Pr\{u\in\mathcal U_{\mathfrak c}(\omega')\mid\omega,\mathfrak c\}\le p$.
\end{enumerate}
Let $T_\omega$ be the query count of a randomized algorithm on $F_\omega$. If the algorithm returns a point in $\mathcal Z_\omega$ with probability at least $\theta\in(0,1]$ on each input, then
\begin{equation}\label{eq:count}
 \max_\omega\E_r T_\omega(r)\ \ge\ \E_\omega\E_r T_\omega(r)\ \ge\ \frac{\theta}{2p}-1 .
\end{equation}
Here $r$ is the independent seed. For each fixed input, only the query count and the success indicator need to be measurable in $r$. A one-point seed space covers arbitrary deterministic strategies.
\end{lemma}
\begin{proof}
Assume $\max_\omega\E T_\omega<\infty$, since otherwise the bound is immediate. Finiteness of the input family gives a single set of seeds of probability one on which all runs terminate. Fix a seed $r$ in this set. For now, all probabilities refer to the finite coupling. Run the resulting deterministic strategy on both $F_\omega$ and $F_{\omega'}$. In each \emph{transcript}, the sequence of queries and replies, include the output as one additional query followed by its reply. On $F_\omega$ the resulting locations are $u_1,\ldots,u_{T+1}$, where $T=T_\omega(r)$.

Let $\mathcal H$ denote the event that the list on $F_\omega$ meets $\mathcal U_{\mathfrak c}(\omega')$, and let $\mathcal H'$ denote the event with the two inputs interchanged. We claim that success on $F_\omega$ implies $\mathcal H\cup\mathcal H'$. Indeed, once the seed is fixed, the preceding replies determine the next query, the stopping decision and the output.
\begin{itemize}
\item If the two transcripts are identical, both runs return the same point $\hat q$. Success on $F_\omega$ means $\hat q\in\mathcal Z_\omega$, so $\hat q\in\mathcal U_{\mathfrak c}(\omega)$ by (U2). The query appended to the run on $F_{\omega'}$ is $\hat q$, so $\mathcal H'$ occurs.
\item Otherwise let $a$ be the first index at which the transcripts differ (Figure~\ref{fig:pf-transcript}). Identical histories give identical stopping decisions, so both lists have an $a$-th entry at the same location $u_a$. The replies there must differ. By (U1), $u_a\in\mathcal U_{\mathfrak c}(\omega)\cup\mathcal U_{\mathfrak c}(\omega')$, which implies $\mathcal H$ or $\mathcal H'$.
\end{itemize}
Write $I_\omega(r)$ for the indicator of success on $F_\omega$ with seed $r$. Exchangeability gives $\Pr(\mathcal H)=\Pr(\mathcal H')$. A union bound over the first list yields
\[
\begin{aligned}
 \E_\omega I_\omega(r)
 &\le 2\Pr(\mathcal H)\\
 &\le 2\,\E_\omega\sum_{a=1}^{T_\omega(r)+1}
 \E_{\mathfrak c}\Pr\{u_a\in\mathcal U_{\mathfrak c}(\omega')\mid\omega,\mathfrak c\}\\
 &\le 2p\,\E_\omega(T_\omega(r)+1).
\end{aligned}
\]
The last inequality follows from (U3). Given $\omega$ and $r$, every $u_a$ is fixed and $\mathfrak c$ retains its original law. We integrate only the first and last expressions over $r$. The expectation of the first is at least $\theta$ and that of the last is $2p(1+\E_\omega\E_r T_\omega(r))$, proving \eqref{eq:count}. This requires no measurability of the intermediate events as functions of the seed.
\end{proof}

Three features of this comparison will be used repeatedly.
\begin{itemize}
\item \textbf{Common seed.} Coupling the seeds preserves the marginal law of each run and ensures that the first difference is an oracle reply. Independent seeds could produce different initial queries even on identical inputs.
\item \textbf{Exchangeability.} The queries in $\mathcal H'$ depend on the resampled parameter $\omega'$, so (U3) does not directly bound $\Pr(\mathcal H')$. Exchanging the inputs reduces the estimate to the list determined by $\omega$ and the seed.
\item \textbf{Averaging over the breakpoint.} The algorithm never observes $\mathfrak c$. Each query may depend on the entire first realization through previous answers. Once that realization and the seed are fixed, however, the query is the \emph{same point} for every breakpoint. A point chosen after seeing $\mathfrak c$ could hit with probability one, as Section~\ref{sec:space-toy} illustrates.
\end{itemize}

To see the order of the quantifiers, fix $\omega$ and put
$b_{\mathfrak c}(u)=\Pr\{u\in\mathcal U_{\mathfrak c}(\omega')\mid\omega,\mathfrak c\}$.
The two quantities
\[
 \underbrace{\sup_u\E_{\mathfrak c} b_{\mathfrak c}(u)}_{\text{required by (U3)}}
 \ \le\
 \underbrace{\E_{\mathfrak c}\sup_u b_{\mathfrak c}(u)}_{\text{point may depend on the breakpoint}}
\]
can be far apart. The right-hand side can equal one even when the left-hand side tends to zero.

Theorems~\ref{thm:space} and~\ref{thm:cube} use this lemma with $\theta=2/3$. The same family on $\R^d$ gives a deterministic bound by taking $\theta=1$. For $d\ge6$ the stronger deterministic lower bound on the cube in Theorem~\ref{thm:det} requires an online choice of the outer path. We use the two-sided comparison within each block of queries and prove that the entire record is realized by a single function.
\FloatBarrier

\subsection{Whole-space lower bound (Theorem~\ref{thm:space})}
\label{sec:lower-space}
Fix $d\ge3$. We construct a finite family satisfying (U1)--(U3). The same local formulas work throughout this range. The spacing of successive rooms and the cost of the probability recursion change at dimension six. We first keep the height of a child proportional to the gate spacing. Denote the resulting baseline exponents by $a_d$,
\begin{equation}\label{eq:whole-powers}
 2a_3=\tfrac87,\quad 2a_4=\sqrt2,\quad
 2a_5=\tfrac{\sqrt{61}-1}{4},\quad 2a_d=2\quad(d\ge6).
\end{equation}
For $3\le d\le5$ these are intermediate bounds only. Appendix~\ref{app:smallrandom} increases $a_d$ to $\alpha_d$ and Appendix~\ref{app:folded} obtains the deterministic exponent $\beta_d$ up to logarithms.

\subsubsection{The physical lower bound and proof strategy}\label{sec:space-skeleton}
We work initially in \emph{physical units}. The target gradient norm $c_{\mathrm{res}}/2$ and the gradient Lipschitz bound $M$ are fixed, while the initial gap may be as large as $MD$. Each unsuccessful gradient step of size $1/M$ decreases the objective by at least $c_{\mathrm{res}}^2/(8M)$, giving an $O_d(D)$ upper bound. Our aim is a lower bound of order $D^{a_d}$ with $a_d$ from \eqref{eq:whole-powers}, allowing a logarithmic loss when $a_d=1$. Throughout Section~\ref{sec:lower} the height $D$ is a scale in a hard instance. The parameter of the upper-bound algorithms plays no role here.

\begin{proposition}\label{prop:phys-space}
Fix $d\ge3$. There exist $M\ge1$, $0<c_{\mathrm{res}}\le1$, $K_{\rm hit}\ge1$ and $\ghit>0$, depending only on $d$, such that for every sufficiently large $D$ there is a finite family of differentiable functions $F_\omega:\R^d\to\R$ satisfying $\Lip(\nabla F_\omega)\le M$ and $F_\omega(0)-\inf F_\omega\le MD$. For every $0<\theta\le1$, any algorithm that returns a point $\hat q$ with $\norm{\nabla F_\omega(\hat q)}\le c_{\mathrm{res}}/2$ with probability at least $\theta$ on each input has query counts $T_\omega$ satisfying
\begin{equation}\label{eq:phys-space}
 \max_\omega\E T_\omega\ \ge\ \frac{\theta D^{a_d}}{2\riskloss(D)}-1,\qquad
 \riskloss(D)=
 \begin{cases}
 K_{\rm hit},&3\le d\le5,\\
 \log^{\ghit}(2D),&d\ge6 .
 \end{cases}
\end{equation}
The bound applies to arbitrary deterministic strategies without a measurability assumption.
\end{proposition}
Taking $D=c_{\mathrm{res}}^2/(4M^2\eps^2)$ and $f(x)=F(\sqrt D\,x)/(MD)$ gives the required normalization. We verify the oracle simulation in Section~\ref{sec:space-thm}.

\paragraph{What must be hidden?}
All acceptable outputs will lie near the end of a descending path. An algorithm may query that region immediately or return a point it has never queried. We therefore fix the entire run on $\omega$, including its output, and draw a coupled completion $\omega'$. For each point on the fixed list we seek an upper bound on the probability that it belongs to the hidden set of $\omega'$.

A \emph{node} is one copy of the path construction, including the smaller copies nested inside it. Its \emph{height} $D$ sets the scale of the available decrease. We call the outermost node the \emph{root}. For a node $v$ with fixed origin, orientation and exterior field (the background potential), define
\begin{equation}\label{eq:hit-def}
 \Hit(v;D_{\mathrm{root}})=\sup_{u,\omega}\E_{\mathfrak c}\Pr\big\{u\in \mathcal U_{\mathfrak c}(\omega')\mid\omega,\mathfrak c\big\}.
\end{equation}
The point $u$ and first realization $\omega$ are fixed before averaging over the node's address and the resampling. Write $\Hit_D$ for a uniform supremum of \eqref{eq:hit-def} over nodes of height $D$ in the given construction, including their possible placements and frames. The root height is held fixed. In a child the address starts afresh in its own frame. The terminal ball is included only at the root. We write $\Lambda=\log(2D_{\mathrm{root}})$ throughout the tree and use $\ghit$ for the fixed exponent of \eqref{eq:phys-space}.

\begin{figure}[!htb]
\centering
\begin{tikzpicture}[x=1cm,y=1cm,>=Stealth,
 goal/.style={rounded corners=2pt,draw=zgray!80,align=center,font=\small,minimum height=1.53cm,text width=4.55cm,inner sep=3pt},
 result/.style={goal,text width=11.5cm,minimum height=0.95cm,fill=zgray!6},
 proofarrow/.style={->,draw=zgraydk,line width=0.55pt}]
\node[goal,draw=ztealdk,fill=zteal!7] (a) at (-5.15,0)
 {\textbf{(U1) Equal replies}\\Lemma~\ref{lem:hidden}\\Comparison in Lemma~\ref{lem:compare}};
\node[goal,draw=ztealdk,fill=zteal!7] (b) at (0,0)
 {\textbf{(U2) Localized outputs}\\Proposition~\ref{prop:realization}\\Smoothness and descent};
\node[goal,draw=ztealdk,fill=zteal!7] (c) at (5.15,0)
 {\textbf{(U3) Rare hits}\\Lemma~\ref{lem:risk}\\Estimates in Lemmas~\ref{lem:discrete}--\ref{lem:departure}};
\node[result] (d) at (0,-1.94)
 {Lemma~\ref{lem:count} applied with $p=\Hit_D$ gives $\theta\le 2\Hit_D(\E T+1)$.};
\draw[proofarrow] (a.south) -- ++(0,-0.28) -| ([xshift=-3.6cm]d.north);
\draw[proofarrow] (b.south) -- (d.north);
\draw[proofarrow] (c.south) -- ++(0,-0.28) -| ([xshift=3.6cm]d.north);
\node[result,draw=zcoraldk,fill=zcoral!6] (e) at (0,-3.34)
 {Proposition~\ref{prop:phys-space} gives $\max_\omega \E T_\omega\ge\theta D^{a_d}/(2\riskloss(D))-1$.};
\draw[proofarrow] (d)--(e);
\node[result] (f) at (0,-4.74)
 {$D\asymp_d\eps^{-2}$ gives exponent $2a_d$ for $\theta=2/3$ (randomized) and $\theta=1$ (deterministic).};
\draw[proofarrow] (e)--(f);
\end{tikzpicture}
\caption{Dependencies of the whole-space lower bounds. The two left branches concern exact function values and gradients. The right branch is a probability calculation for a fixed point. The expectation in the first inequality averages over the first instance and the seed.}
\label{fig:proof-map}
\end{figure}
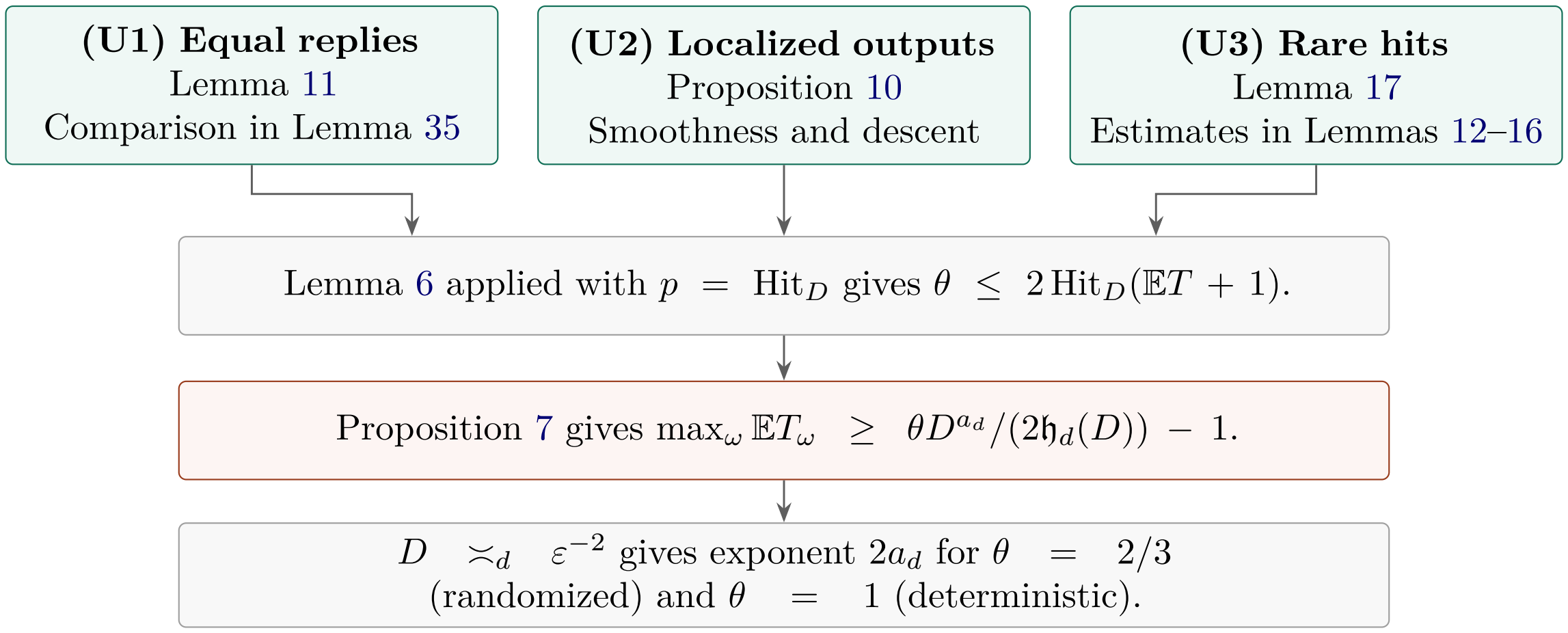

\paragraph{Three proof obligations.}
For (U1) we must identify every piece of the construction that can change under resampling, including additive offsets in the function values. For (U2) we must exclude small gradients outside a ball around the final point, even where two formulas meet. For (U3) we will prove $\Hit_D\le\riskloss(D)/D^{a_d}$ at the root of height $D$. With an exchangeable coupling, these three estimates yield Proposition~\ref{prop:phys-space} by Lemma~\ref{lem:count}. Figure~\ref{fig:proof-map} summarizes the dependencies.

\subsubsection{A discrete example with unrestricted queries}\label{sec:space-toy}
Let $a_0=1$ and let $a_1,\ldots,a_J$ be independent uniform elements of $[K]=\{1,\ldots,K\}$. A query $(s,z)\in\{0,\ldots,J\}\times[K]$ receives a blank if $z\ne a_s$. A match returns $a_{s+1}$ for $s<J$ and a terminal symbol for $s=J$. The unique acceptable output is $(J,a_J)$. One can follow the sequence from $(0,1)$ in $J$ queries, but any slot may be queried at any time.

Choose $i$ uniformly from $\{0,\ldots,J-1\}$. Keep $a_0,\ldots,a_i$ and independently redraw $a_{i+1},\ldots,a_J$. Conditional on $i$ and the retained values, the two suffixes have the same product law and are independent. For $\omega=(a_0,\ldots,a_J)$ set
\[
 \mathcal U_i(\omega)=\{(s,a_s):i\le s\le J\}.
\]
The set includes $(i,a_i)$ because its \emph{reply} may change even though its address is retained. For $s<i$ the two replies coincide, and for $s\ge i$ both are blank outside the union of the two sets. This gives (U1) for this oracle. The terminal belongs to every hidden set, giving (U2).

For (U3), fix the first sequence and a point $(s,z)$, which may depend on that entire sequence. If $i>s$ there is no hit. If $i=s<J$ a hit occurs exactly when $z=a_s$. For each of the $s$ choices $i<s$ the resampled address matches $z$ with probability $1/K$. Thus
\[
 \E_i\Pr\{(s,z)\in\mathcal U_i(\omega')\mid\omega,i\}
 =\frac{\mathbf 1_{\{s<J,\ z=a_s\}}}{J}+\frac{s}{JK}
 \le \frac1J+\frac1K .
\]
For $K\ge J$ the transcript argument of Lemma~\ref{lem:count}, which only uses equality of replies, gives $\max_\omega\E T_\omega\ge\theta J/4-1$. A point selected \emph{after} learning $i$ could always hit by taking $(i,a_i)$. This explains the order of the supremum and expectation in \eqref{eq:hit-def}.

In the smooth problem a blank is replaced by a common value and gradient. Each address becomes a region of positive width. The current address can reveal a continuation, just as $(i,a_i)$ did here. To reduce the chance of seeing that continuation, we place a smaller random path inside each such region.
\subsubsection{From a descending tube to recursive rooms}\label{sec:space-tube}
A zero-chain construction in high dimension can hide directions that an algorithm has yet to discover \citep{nesterov,cdhs}. In fixed dimension we hide \emph{positions}. Along a regular segment of a curve a known background potential, the \emph{public field} $\ell$, increases. Our objective decreases along the center of a tube around that curve and agrees with $\ell$ in both value and gradient outside the tube. The probability estimates must account for queries arbitrarily far ahead, including queries in the transition between the two formulas.

\paragraph{Why introduce several scales?}
Suppose $G=\ell-F$ has Lipschitz gradient with constant $K_0$ and $G(q)\ge cD$ at a point on the center line. At any point $q'$ where both oracles agree, $G(q')=0$ and $\nabla G(q')=0$. The smoothness inequality gives
\[
 cD\le G(q)\le (K_0/2)\|q-q'\|^2 .
\]
A depth of order $D$ thus requires a width of at least order $H=\sqrt D$ when $K_0$ is fixed. A path of length $O(D)$ contains only $O(\sqrt D)$ disjoint intervals of length $H$. This count motivates adding structure within each long stretch of the path. It does not by itself give an algorithm for tracing the path. For example, the flat profile in \eqref{an:link} can give identical replies at different radii in one straight cross section.

\textbf{A differentiable minimum.} For a constant $a>0$ let
\begin{equation}\label{eq:softmin}
 \sabs_a(t)=
 \begin{cases}
 |t| & |t|\ge a,\\
 (t^2+a^2)/(2a)& |t|\le a,
 \end{cases}
 \qquad
 s_a(u,v)=\tfrac12\big(u+v-\sabs_a(u-v)\big).
\end{equation}
The function $s_a$ is a $C^{1,1}$ approximation to the minimum. It equals $\min(u,v)$ whenever $|u-v|\ge a$ and satisfies $\min(u,v)-a/4\le s_a(u,v)\le\min(u,v)$ everywhere. For differentiable functions $u,v$,
\begin{equation}\label{eq:softgrad}
 \nabla s_a(u,v)=(1-\loutw)\nabla u+\loutw\nabla v ,\qquad 0\le\loutw\le1 ,
\end{equation}
where $\loutw$, the \emph{weight} of $v$, lies strictly between zero and one only in the \emph{transition band} $|u-v|<a$. At points of twice differentiability the Hessian is the same weighted average of the two Hessians, plus a correction of norm at most $\norm{\nabla u-\nabla v}^2/(2a)$ in the transition band. For variable $a$ the gradient acquires an extra term given in \eqref{an:minimum}.

\begin{figure}[htbp]
\centering
\begin{tikzpicture}[svg]
 \node[lbb,anchor=base west] at (60,30) {Along the path};
 \node[lbb,anchor=base west] at (420,30) {Across the tube (solid: $F$)};
 \node[lb,anchor=base west] at (70,60) {$\ell$: public field, increases along the path};
 \draw[zgray,line width=1.1pt] (70,140)--(350,80);
 \draw[zteal,line width=1.7pt] (70,175)--(350,235);
 \foreach \x/\y in {80/177,150/192,220/207} \fill[ztealdk] (\x,\y) circle[radius=0.08cm];
 \draw[zamber,fill=zamber!30,line width=0.4pt] (340,233) circle[radius=0.18cm];
\node[lb,anchor=base west] at (70,234) {descending center levels};
 \draw[dar] (290,99)--(290,216);
 \node[lb,anchor=base west] at (298,160) {$\Theta(D)$};
 \draw[sar] (60,262)--(372,262);
 \foreach \x in {80,150,220,340} \draw[zgray,line width=0.4pt] (\x,258)--(\x,266);
 \node[lb,anchor=base] at (80,284) {$p_0$};
 \node[lb,anchor=base] at (150,284) {$p_1$};
 \node[lb,anchor=base] at (220,284) {$p_2$};
 \node[lb,anchor=base] at (285,284) {$\cdots$};
 \node[lb,anchor=base] at (340,284) {$p_J$};
 \node[lb,anchor=base west] at (60,314) {outside $\Bball(p_J,MH)$: residual bounded below};

 \draw[zgray,dash pattern=on 3pt off 3pt,line width=0.5pt] (420,95)--(640,95);
 \node[lb,anchor=base east] at (636,86) {$\ell$};
 \begin{scope}\clip (420,46) rectangle (640,330);
 \draw[zcoral,dash pattern=on 3pt off 2pt,line width=0.5pt]
   (445,40) .. controls (501.7,280) and (558.3,280) .. (615,40);
 \end{scope}
 \draw[zteal,line width=1.1pt] (420,95)--(459,95)
   .. controls (506.3,261.7) and (553.7,261.7) .. (601,95)--(640,95);
 \node[lb,anchor=base] at (530,62) {$U=$ center level $+\,\alpha r^2$};
 \draw[dar] (530,100)--(530,214);
 \node[lb,anchor=base west] at (538,165) {$\Theta(D)$};
 \draw[dar] (461,245)--(599,245);
 \node[lb,anchor=base] at (530,266) {width $H\asymp\sqrt D$};
 \node[lb,anchor=base] at (530,290) {$F=s_D(U,\ell)$ (differentiable minimum)};
 \node[lb,anchor=base] at (530,312) {height $\Theta(D)\Rightarrow$ distance $\gtrsim\sqrt D$};
\end{tikzpicture}
\caption{A descending path and its transverse profile. The left panel compares the public field with the center level. At a room entrance $p_i$ the installed private path has center value $A_i-d_0S$, below the reference level $A_i$ of \eqref{eq:levels}. The end $p_J$ has a separate cap. The right panel shows the quadratic profile $\vartheta=1$ and its smooth minimum with the public field.}
\label{fig:ov-function}
\end{figure}
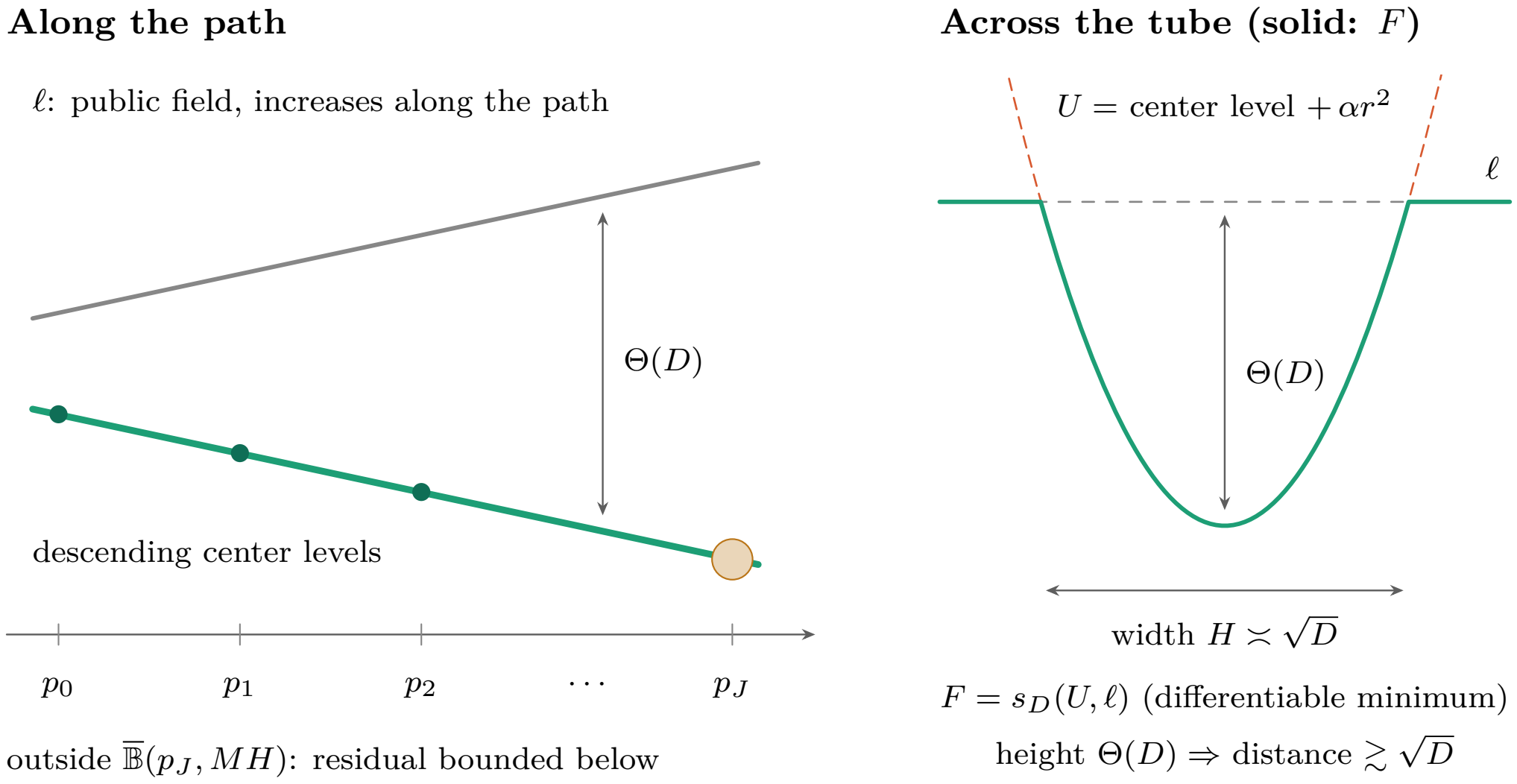

\textbf{A potential on a tube.} Throughout, $s$ on a unit-speed arc denotes arc length to the nearest point, measured from the origin specified for that arc. The deterministic times used to round and cover a reference polygon are separate parameters. Let $\Gamma$ be a unit-speed $C^3$ arc with tangent $t=\Gamma'$. Wherever $s$ is the unique parameter minimizing $\|q-\Gamma(s)\|$ and is interior to the parameter interval, set $\nu=q-\Gamma(s)$ and $r=\norm\nu$. The pair $(s,\nu)$ gives \emph{normal coordinates} for $q$. Let $a_0$ denote a decreasing center level and $\vartheta$ a profile parameter taking values in $[0,1]$. With $H=\sqrt D$ and $\alpha\ge1$, define
\begin{equation}\label{an:link}
 U=a_0(s)+\mathcal J(s,r),\qquad \mathcal J(s,r)=(1-\vartheta(s))(r-H)_+^2+\vartheta(s)\alpha r^2,
 \qquad F=s_D(U,\ell).
\end{equation}
The inner potential $U$ adds a radial penalty $\mathcal J$ to the level $a_0$ (Figure~\ref{fig:ov-function}). The choice $\vartheta=1$ gives the quadratic profile $\alpha r^2$. The flat core of the profile at $\vartheta=0$ allows us to match the walls of a wider region, called a \emph{room}, exactly. The smooth minimum with $\ell$ confines the change to a tube of radius $O(H)$. We refer to this operation as \emph{clipping} against $\ell$.

The two profiles and the transition between the potentials play different roles in controlling the gradient.

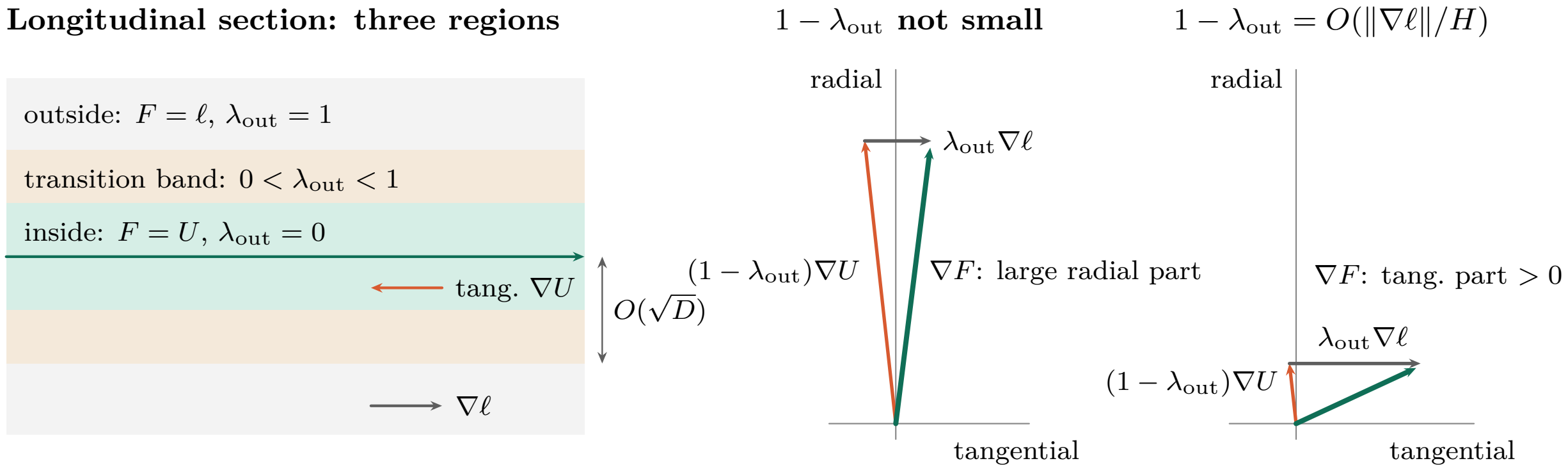
\begin{figure}[!htb]
\centering
\begin{tikzpicture}[svg]

 \node[lbb,anchor=base west] at (40,28) {Longitudinal section: three regions};
 \fill[zgray!10] (40,50) rectangle (300,210);
 \fill[zamber!16] (40,82) rectangle (300,178);
 \fill[zteal!18] (40,106) rectangle (300,154);
 \draw[cen,->,line width=0.8pt] (40,130)--(300,130);
 \node[lb,anchor=base west] at (48,70) {outside: $F=\ell$, $\loutw=1$};
 \node[lb,anchor=base west] at (48,99) {transition band: $0<\loutw<1$};
 \node[lb,anchor=base west] at (48,123) {inside: $F=U$, $\loutw=0$};
 \draw[->,zcoral,line width=0.8pt] (236,144)--(204,144); \node[lb,anchor=base west] at (242,148) {tang.\ $\nabla U$};
 \draw[->,zgraydk,line width=0.8pt] (204,197)--(236,197); \node[lb,anchor=base west] at (242,201) {$\nabla\ell$};
 \draw[dar] (308,130)--(308,178); \node[lb,anchor=base west] at (313,158) {$O(\sqrt D)$};

 \node[lbb,anchor=base] at (446,28) {$1-\loutw$ not small};
 \draw[zgray,line width=0.4pt] (410,205)--(500,205); \draw[zgray,line width=0.4pt] (440,212)--(440,46);
 \node[lb,anchor=base east] at (434,54) {radial};\node[lb,anchor=base west] at (466,221) {tangential};
 \draw[->,zcoral,line width=1pt] (440,205)--(426,78);
 \node[lb,anchor=base east] at (424,140) {$(1-\loutw)\nabla U$};
 \draw[->,zgraydk,line width=1pt] (426,78)--(456,78); \node[lb,anchor=base west] at (461,82) {$\loutw\nabla\ell$};
 \draw[->,ztealdk,line width=1.5pt] (440,205)--(455.5,81); \node[lb,anchor=base west] at (455,140) {$\nabla F$: large radial part};

 \node[lbb,anchor=base] at (636,28) {$1-\loutw=O(\|\nabla\ell\|/H)$};
 \draw[zgray,line width=0.4pt] (590,205)--(700,205); \draw[zgray,line width=0.4pt] (620,212)--(620,46);
 \node[lb,anchor=base east] at (614,54) {radial};\node[lb,anchor=base west] at (662,221) {tangential};
 \draw[->,zcoral,line width=1pt] (620,205)--(617,178); \node[lb,anchor=base east] at (612,190) {$(1-\loutw)\nabla U$};
 \draw[->,zgraydk,line width=1pt] (617,178)--(676,178); \node[lb,anchor=base] at (650,170) {$\loutw\nabla\ell$};
 \draw[->,ztealdk,line width=1.5pt] (620,205)--(674,180); \node[lb,anchor=base west] at (628,142) {$\nabla F$: tang.\ part $>0$};
\end{tikzpicture}
\caption{The transition band in a longitudinal section of the tube (left). A small gradient forces a small radial component (middle), hence $1-\loutw\le 2C_6\|\nabla\ell\|/H$ by \eqref{eq:tube-radial}. With this bound the tangential component is positive and bounded away from zero (right).}
\label{fig:transition}
\end{figure}

\textbf{Why the gradient cannot vanish in the transition band.} On a regular tube the tangential derivatives of $U$ and $\ell$ have opposite signs. The radial derivative prevents cancellation in $\nabla F=(1-\loutw)\nabla U+\loutw\nabla\ell$ (Figure~\ref{fig:transition}). In the transition band $U$ exceeds its center level by at least a constant times $D$ at distance $O(H)$ from the curve. Convexity of $\mathcal J$ in $r$ forces the radial derivative of $U$ to be at least of order $H$. Thus a small $\nabla F$ would force $1-\loutw=O(\|\nabla\ell\|/H)$. Since the tangential derivative of $U$ is a sufficiently small fraction of $H$ in magnitude, its weighted contribution cannot offset the positive tangential component of $\loutw\nabla\ell$.

\FloatBarrier

We first show how the direction of descent is preserved where a single tube meets the surrounding field.

\begin{lemma}\label{lem:tube}
Fix $\alpha\ge1$, $K,K_*\ge1$, $0<c_\angle\le1$ and $C_6\ge1+\sqrt{K_*+1}$. There exist $\eta_{\rm geo,0}>0$ and $C>0$, depending only on these five constants, with the following property. Let $0<\eta_{\rm geo}\le\eta_{\rm geo,0}$ and $H=\sqrt D$. Take a unit-speed $C^3$ arc $\Gamma$ on a compact parameter interval, including extensions past any artificial cuts. Consider an open tube \emph{chart} with $r<2C_6H$ on which the nearest parameter $s$ on this extended arc is unique and interior. Assume the following bounds throughout the chart.
\begin{enumerate}
\item[(T1)] \textbf{Curvature.} For some $b_1\ge H/\eta_{\rm geo}$, we have $\norm{\Gamma''}\le K/b_1$ and $\norm{\Gamma'''}\le K/b_1^2$.
\item[(T2)] \textbf{Level and profile.} The functions $a_0,\vartheta$ are twice continuously differentiable and satisfy
\[
 -\eta_{\rm geo} H\le a_0'\le-1,\quad |a_0''|\le K,\quad 0\le\vartheta\le1,\quad
 -K/b_1\le\vartheta'\le0,\quad |\vartheta''|\le K/b_1^2.
\]
\item[(T3)] \textbf{Exterior field.} We have $\Lip(\nabla\ell)\le K$ and
\[
 c_\angle\le\norm{\nabla\ell}\le\eta_{\rm geo}H,\qquad
 \ip{\nabla\ell}{t}\ge c_\angle\norm{\nabla\ell},\qquad
 3D\le\ell-a_0(s)\le K_*D .
\]
\end{enumerate}
Then $F$ in \eqref{an:link} satisfies the following conclusions on the chart.
\begin{enumerate}
\item[(a)] $F=\ell$ wherever $r\ge C_6H$;
\item[(b)] near every point of the chart, $\nabla F$ is $C$-Lipschitz;
\item[(c)] $\norm{\nabla F}\ge c_\angle^2/4$ everywhere on the chart.
\end{enumerate}
\end{lemma}
Appendix~\ref{app:tube-proof} uses compactness and uniqueness to obtain continuity of the nearest parameter, then bounds the derivatives and carries out the two projections. The threshold $\eta_{\rm geo,0}$ is independent of $\eps$. For the links in Section~\ref{app:match}, the parameter $\eta_{\rm geo}$ tends to zero as $D$ increases. Appendix~\ref{app:root-cap} treats the genuine root endpoints separately.

\paragraph{A room provides a new exterior field.}
Consider a stretch of length comparable to $L$ with $H\ll L\ll D$. In Sections~3.2--3.4 and Appendices~B--F and~H, $a\ll b$ means $a/b=O(D^{-\xi})$ for some $\xi>0$. In a widened section of the tube we introduce a local field $A_i+x$, where $A_i$ is a reference level and $x$ measures distance along the forward axis. This field rises with slope one, so it can serve as the exterior for a smaller descending path. For a small fixed $\delta>0$, the smaller path has height $S=\delta L$ and width of order $h=\sqrt S$.
\textbf{Nodes and recursion.} A node has an ordered array of \emph{gates} $p_0,\ldots,p_J$. Each index $i<J$ is a \emph{site} with a room at $p_i$. A \emph{link} joins the exit of each room to the next gate. The last gate $p_J$ has no room. The public field $\ell$ of a node is fixed before its own random choices are made. For the root on $\R^d$ we use the Huber-type field
\begin{equation}\label{eq:huber-field}
 R(q)=\psi(q_1)+\delta_0\sum_{a=2}^d\psi(q_a),\qquad \psi(0)=0,\quad \psi'(t)=\max(-1,\min(t,1)),
\end{equation}
where $\delta_0>0$ is a small fixed constant. This field is nonnegative with $1$-Lipschitz gradient. For $q_1\ge1$ its gradient differs from $e=e_1$ by $O_d(\delta_0)$. Its unique critical point $q_{\mathrm{in}}=0$ lies on the descending \emph{root entrance}, the initial path to $p_0$. Fix a sufficiently large threshold $D_*$. If $S\ge D_*$, each room contains a \emph{child}, a new node of height $S$. Otherwise the node is a \emph{leaf} and its rooms have no children.

\begin{figure}[p]
\centering
\begin{tikzpicture}[svg,y=-0.0218cm]

 \node[lbb,anchor=base west] at (40,30) {Root of height $D$ with available decrease of order $D$};
 \draw[zgray,dash pattern=on 3pt off 2.5pt,line width=0.45pt,rounded corners=3pt] (60,100) rectangle (590,200);
 \foreach \x in {135,225,315,405,495,585}
   \draw[zgraylt,dash pattern=on 1pt off 2.5pt,line width=0.45pt] (\x,101)--(\x,199);
 \draw[dar] (80,92)--(170,92);
 \node[lb,anchor=base] at (125,82) {spacing $1000L$};
 \foreach \p in {{(120,150) .. controls (145,150) and (150,120) .. (176,120)},
                 {(216,120) .. controls (235,120) and (236,176) .. (254,176)},
                 {(294,176) .. controls (320,176) and (328,124) .. (354,124)},
                 {(394,124) .. controls (414,124) and (416,164) .. (436,164)},
                 {(476,164) .. controls (500,164) and (510,140) .. (534,140)}}
   {\draw[tube,line width=5.6pt] \p; \draw[cen] \p;}
 \draw[nbox] (84,142) rectangle ++(36,16);
 \draw[nbox] (180,112) rectangle ++(36,16);
 \draw[tbox,line width=0.7pt] (258,168) rectangle ++(36,16);
 \draw[nbox] (358,116) rectangle ++(36,16);
 \draw[nbox] (440,156) rectangle ++(36,16);
 \foreach \x in {80,170,260,350,440,530}
   \draw[zgraydk,line width=0.45pt] (\x,150) circle[radius=0.115cm];
 \draw[->,zcoral,line width=0.6pt] (170,146)--(175,126);
 \draw[->,zcoral,line width=0.6pt] (260,154)--(255,170);
 \draw[->,zcoral,line width=0.6pt] (350,146)--(353,130);
 \node[lb,anchor=base west] at (182,147) {$\Delta_1$};
 \node[lb,anchor=base west] at (270,160) {$\Delta_2$};
 \foreach \x/\y in {80/150,176/120,254/176,354/124,436/164}
   \fill[ztealdk] (\x,\y) circle[radius=0.08cm];
 \fill[zteal,opacity=0.25] (534,140) circle[radius=0.23cm];
 \fill[ztealdk] (534,140) circle[radius=0.08cm];
 \draw[lead] (376,94)--(376,115);
 \node[lb,anchor=base] at (376,88) {room (length $2S$)};
 \draw[lead] (534,94)--(534,129);
 \node[lb,anchor=base] at (534,88) {terminal $p_J$};
 \draw[dar] (604,102)--(604,198);
 \node[lb,anchor=base west] at (611,154) {$B$};
 \node[lb,anchor=base west] at (60,220) {vertical guides mark constant axial position, with $\nabla\ell=e+O_d(\delta_0)$ along the array};
 \draw[sar] (565,215)--(620,215);
 \node[lb,anchor=base west] at (626,219) {$e$};
 \draw[zgraydk,line width=0.45pt] (48,238) circle[radius=0.092cm];
 \node[lb,anchor=base west] at (58,242) {nominal $g_i$};
 \fill[ztealdk] (150,238) circle[radius=0.092cm];
 \node[lb,anchor=base west] at (160,242) {gate $p_i=g_i+\Delta_i$};
 \draw[->,zcoral,line width=0.6pt] (288,238)--(308,238);
 \node[lb,anchor=base west] at (316,242) {displacement $\Delta_i$};
 \draw[tube,line width=5.6pt] (420,238)--(444,238);
 \draw[cen] (420,238)--(444,238);
 \node[lb,anchor=base west] at (452,242) {link = tube of width $H=\sqrt D$};

 \draw[ztealdk,line width=0.45pt,rounded corners=6pt] (40,262) rectangle (640,520);
 \node[lbb,anchor=base west] at (56,284) {The room at $p_2$ (enlarged top view)};
 \node[lb,anchor=base east] at (630,298) {room (length $2S$)};
 \draw[zgray,line width=0.55pt] (80,400)--(104,400)--(128,364)--(320,364)--(380,312)--(560,312)
   --(560,488)--(380,488)--(320,436)--(128,436)--(104,400);
 \draw[tube,line width=5.6pt] (44,400)--(76,400);
 \draw[cen] (44,400)--(76,400);
 \fill[ztealdk] (80,400) circle[radius=0.092cm];
 \node[lb,anchor=base] at (80,382) {gate $p_2$};
 \draw[ztealdk,line width=0.5pt] (84,400)--(156,400);
 \draw[zgraydk,dash pattern=on 2.5pt off 2pt,line width=0.45pt,rounded corners=4pt] (146,378) rectangle (304,422);
 \draw[lead] (225,355)--(225,377);
 \node[lb,anchor=base] at (225,350) {child of height $S=\delta L$ and extent $\lesssim W$};
 \draw[cen,line width=0.5pt] (173,400) .. controls (182,400) and (186,394) .. (195,394);
 \draw[cen,line width=0.5pt] (208,394) .. controls (216,394) and (222,406) .. (230,406);
 \draw[cen,line width=0.5pt] (243,406) .. controls (252,406) and (257,396) .. (265,396);
 \draw[cen,line width=0.5pt] (278,396)--(298,396);
 \foreach \x/\y in {163/396,198/390,233/402,268/392} \draw[nbox] (\x,\y) rectangle ++(10,8);
 \fill[zcoral] (298,396) circle[radius=0.08cm];
 \draw[lead] (296,401)--(286,446);
 \node[lb,anchor=base east] at (300,460) {virtual gate $(x_f,y_f,z_f)$};
 \draw[tube,line width=3pt,opacity=0.35] (298,396)--(320,396) .. controls (350,396) and (350,390) .. (380,390)--(488,390);
 \draw[cen,line width=0.5pt] (298,396)--(320,396) .. controls (350,396) and (350,390) .. (380,390)--(488,390);
 \node[lb,anchor=base west] at (330,440) {private return (thin tube, width $h=\sqrt S$)};
 \draw[dar] (312,400)--(312,367);
 \node[lb,anchor=base west] at (316,386) {$W$};
 \draw[dar] (400,400)--(400,315);
 \node[lb,anchor=base west] at (406,358) {$Y$};
 \draw[zcoral,dash pattern=on 2pt off 1.5pt,line width=0.45pt] (464,378) rectangle (512,422);
 \node[lb,anchor=base] at (488,371) {stop $P$};
 \draw[zteal,opacity=0.2,line width=8.5pt] (488,390)--(560,368)--(630,350);
 \draw[->,ztealdk,line width=0.6pt] (488,390)--(560,368)--(625,351);
 \fill[ztealdk] (488,390) circle[radius=0.08cm];
 \draw[lead] (600,360)--(600,492);
 \node[lb,anchor=base east] at (630,508) {outgoing link (width $H=\sqrt D$) to the next gate $p_3$};
 \node[lb,anchor=base west] at (60,508) {child's public field $A_i+x$};

 \draw[zgraydk,line width=0.45pt,rounded corners=6pt] (40,535) rectangle (640,762);
 \node[lbb,anchor=base west] at (56,557) {The child repeats the construction with $S$ in place of $D$};
 \node[lb,anchor=base west] at (62,596) {extent $\lesssim W$ ($W$ is the child's $B$)};
 \draw[zgray,dash pattern=on 3pt off 2.5pt,line width=0.45pt,rounded corners=3pt] (62,604) rectangle (392,664);
 \foreach \p in {{(108,634) .. controls (125,634) and (135,622) .. (152,622)},
                 {(178,622) .. controls (195,622) and (200,646) .. (218,646)},
                 {(244,646) .. controls (262,646) and (272,624) .. (292,624)},
                 {(318,624) .. controls (335,624) and (342,640) .. (360,640)}}
   {\draw[tube,line width=3pt,opacity=0.35] \p; \draw[cen,line width=0.5pt] \p;}
 \foreach \x/\y in {86/629,156/617,222/641,296/619} \draw[nbox] (\x,\y) rectangle ++(22,10);
 \foreach \x in {80,150,220,290,360}
   \draw[zgraydk,line width=0.4pt] (\x,634) circle[radius=0.092cm];
 \draw[zcoral,line width=0.5pt] (150,631)--(151,626) (220,637)--(219,642) (290,631)--(291,628);
 \foreach \x/\y in {82/634,152/622,218/646,292/624} \fill[ztealdk] (\x,\y) circle[radius=0.07cm];
 \fill[zcoral] (360,640) circle[radius=0.08cm];
 \draw[lead] (370,601)--(362,636);
 \node[lb,anchor=base] at (372,596) {virtual gate};
 \draw[dar] (80,676)--(150,676);
 \node[lb,anchor=base] at (115,695) {spacing $1000L'$, $L'=S^k$};
 \node[lb,anchor=base] at (290,695) {link width $\sqrt S=h$};
 \node[lb,anchor=base west] at (60,724) {the construction repeats inside each nonleaf room to depth $O(\log\log D)$};
 \draw[zgray,dash pattern=on 3pt off 2.5pt,line width=0.45pt,rounded corners=4pt] (430,590) rectangle (630,706);
 \node[lbb,anchor=base] at (530,614) {room at a leaf};
 \draw[zgray,line width=0.55pt] (445,665)--(455,665)--(465,647)--(615,647)--(615,683)--(465,683)--(455,665);
 \draw[ztealdk,line width=0.8pt] (445,665)--(590,665);
 \fill[ztealdk] (445,665) circle[radius=0.08cm];
 \fill[ztealdk] (590,665) circle[radius=0.08cm];
 \draw[->,ztealdk,line width=0.6pt] (590,665)--(612,640);
 \node[lb,anchor=base] at (530,700) {straight to the stop $x_*=1.7S$};
 \node[lb,anchor=base west] at (56,750) {$L=D^k,\ H=\sqrt D,\ B=D^w,\ S=\delta L,\ h=\sqrt S,\ W=S^w$ with $Y$ from \eqref{eq:scales} or \eqref{eq:low-scales}};
\end{tikzpicture}
\caption{Three scales of a straight array. At the root (top), open and filled circles indicate nominal gates $g_i$ and displaced gates $p_i$. The vertical guides show the axial coordinate alone. The field in \eqref{eq:huber-field} also varies in the transverse directions. One room (middle) contains a child, whose final gate leads to the parent's return. The child (bottom) has link width $h$ and transverse extent $W$, corresponding to $H$ and $B$ at the parent scale.}
\label{fig:ov-panorama}
\end{figure}
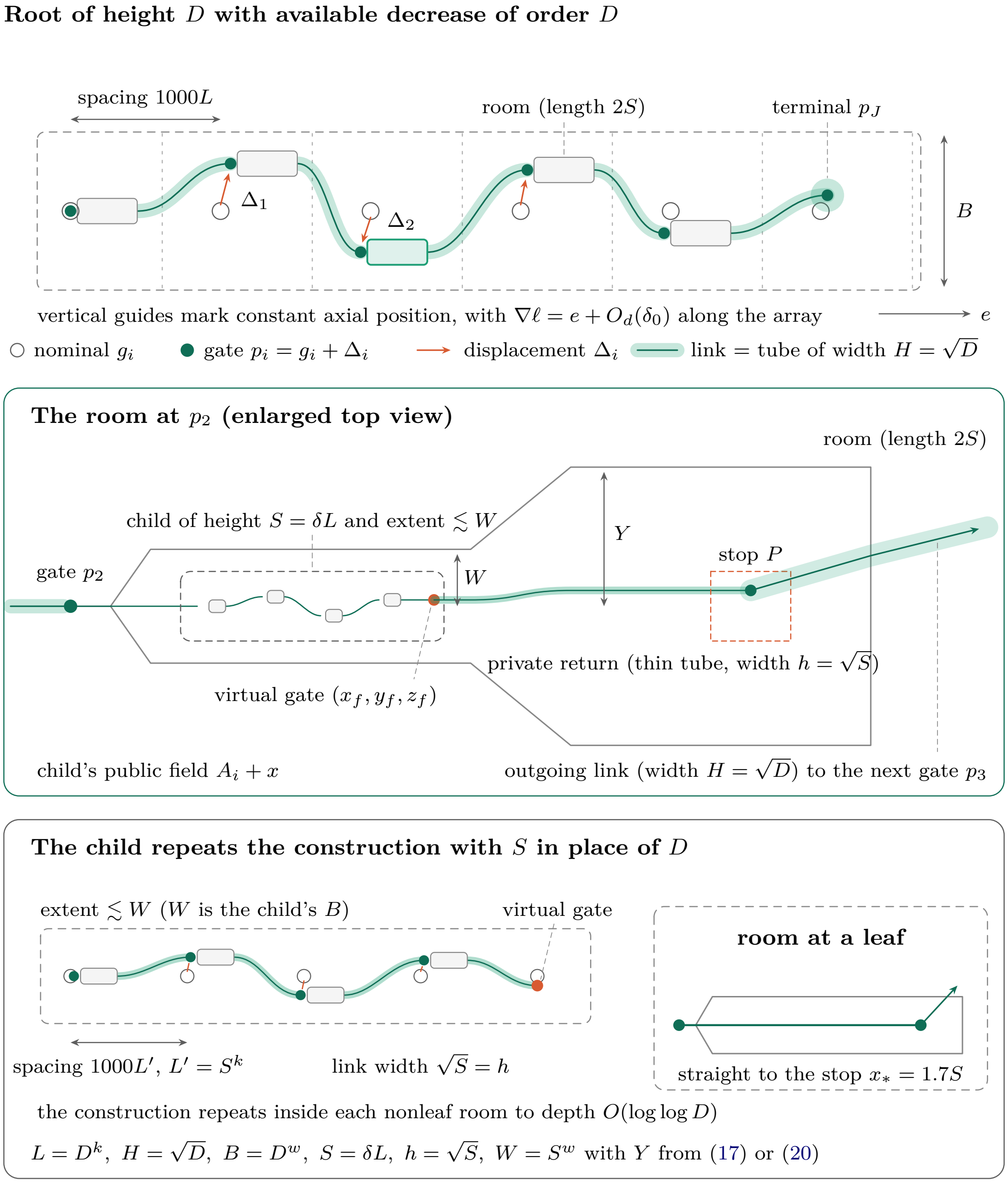

\paragraph{How the paths join.}
In Figure~\ref{fig:ov-panorama}, a narrow \emph{private entrance} leads from the gate of a room into its child. The child's final gate is a \emph{virtual gate}. The path continues through it along a narrow \emph{private return} to the \emph{stop} $P$, a point on the wall of the room. A short \emph{turn} leads into the outgoing link through an \emph{exit cone}, a widening neighborhood of the departing line. Consecutive formulas agree on open overlaps called \emph{collars}. Only the last gate of the root has a \emph{terminal cap}, the region in which the descent ends. This allows a child to hide an exit without creating an additional target for the algorithm. The order of these pieces describes the geometry of the curve. Queries remain unrestricted.

\subsubsection{The hidden set and the key recurrence}\label{sec:space-hidden}
\paragraph{What is retained?}
A node has $J\asymp_d D/L$ rooms. Independently of the first realization, choose $i$ uniformly among the $J_*$ integers in $[J/8,J/4]$, so $J_*\asymp_d D/L$. Repeat the choice independently in the child of room $i$ until a leaf is reached. The resulting address $\mathfrak c=(i,\mathfrak c')$ is the breakpoint, with $\mathfrak c'$ empty at a leaf. Restricting the choices to early indices leaves a long interval between the breakpoint of a child and its virtual gate. This interval supplies the randomness used in Lemma~\ref{lem:departure}.

Retain the data determining the gates through $p_i$ and the entire interiors of all earlier rooms. In room $i$ retain the prefix selected recursively by $\mathfrak c'$ if there is a child. Redraw the remaining independent variables as specified in Section~\ref{sec:space-random}. This fixes the selected gate, its local coordinate frame and the \emph{broad formula}, the potential of the room before the narrow private path is inserted. The unrevealed part of the child and the exit may move.

\paragraph{Which regions can change?}
We describe the sets first by their geometric roles. Section~\ref{sec:space-realization} specifies closed enclosures, including the collars. For $i<s<J$ let $\mathsf{Later}_s$ cover room $s$ and its outgoing link. At the root let $\mathsf{Later}_J$ be the terminal ball. Let $\mathsf{Exit}_i$ cover the private return from the child's virtual gate, the turn, the exit cone and the outgoing link of the selected room. In a leaf include that room's entire private path. Define
\begin{equation}\label{eq:hidden-decomp}
 \mathcal U_{\mathfrak c}(\omega)=\bigcup_{s>i}\mathsf{Later}_s(\omega)\ \cup\ \mathsf{Exit}_i(\omega)\ \cup\ \mathcal U_{\mathfrak c'}(\omega|_i),
\end{equation}
where $\omega|_i$ denotes the realization of the selected child in its actual position. Omit the last term at a leaf. At a nonroot node the union over later indices stops at $J-1$. Its last link reaches the virtual gate, whose continuation is included in the parent's return.

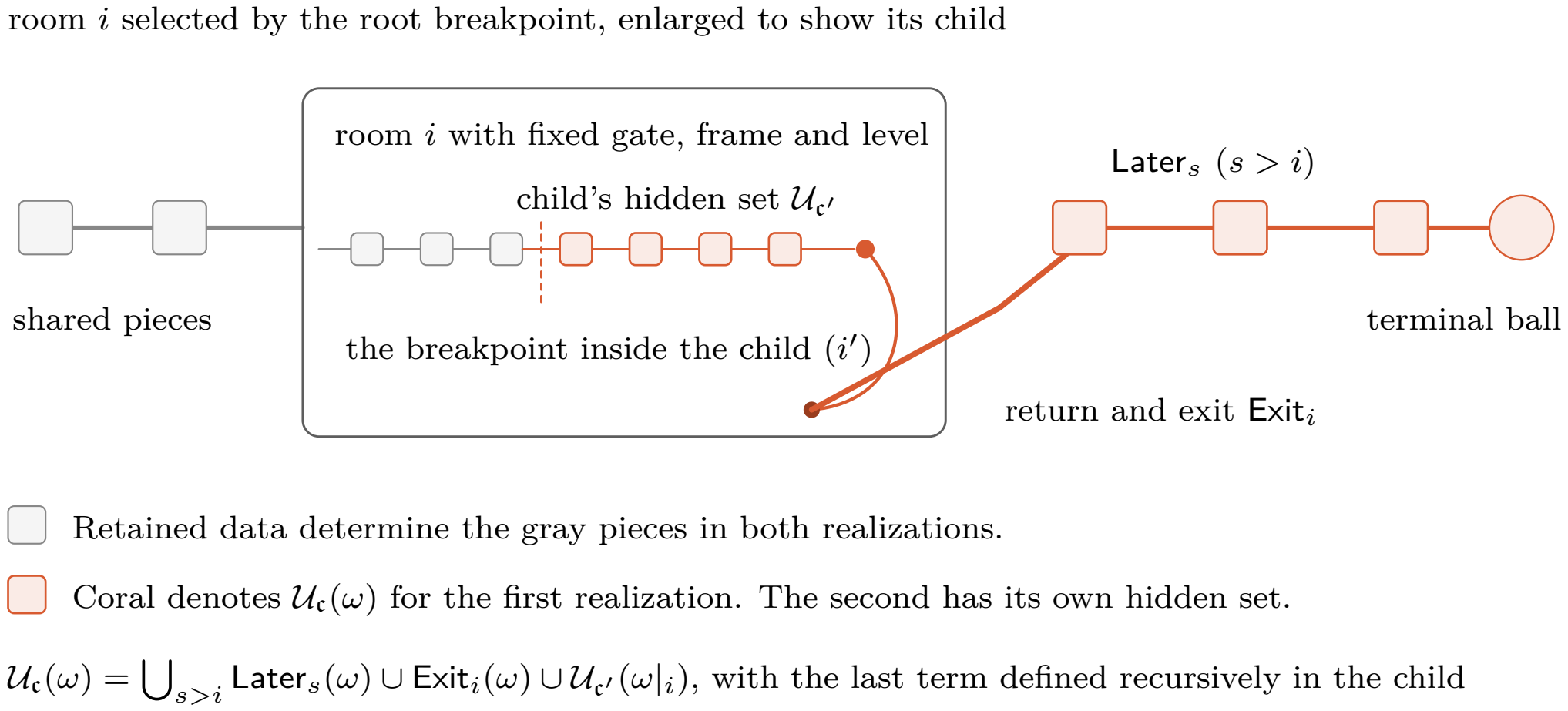
\begin{figure}[htbp]
\centering
\begin{tikzpicture}[svg]
 \node[lb,anchor=base west] at (60,36) {room $i$ selected by the root breakpoint, enlarged to show its child};
 \draw[zgray,line width=1pt] (84,110)--(114,110) (134,110)--(170,110);
 \draw[nbox] (64,100) rectangle ++(20,20);
 \draw[nbox] (114,100) rectangle ++(20,20);
 \node[lb,anchor=base] at (99,148) {shared pieces};
 \draw[zgraydk,line width=0.55pt,rounded corners=4pt] (170,58) rectangle (410,188);
 \node[lb,anchor=base west] at (182,79) {room $i$ with fixed gate, frame and level};
 \node[lb,anchor=base] at (310,103) {child's hidden set $\mathcal U_{\mathfrak c'}$};
 \draw[zgray,line width=0.5pt] (176,118)--(240,118);
 \draw[nbox] (188,112) rectangle ++(12,12);
 \draw[nbox] (214,112) rectangle ++(12,12);
 \draw[nbox] (240,112) rectangle ++(12,12);
 \draw[zcoral,dash pattern=on 1.5pt off 1.5pt,line width=0.5pt] (259,108)--(259,138);
 \draw[zcoral,line width=0.5pt] (252,118)--(376,118);
 \foreach \x in {266,292,318,344} \draw[cbox] (\x,112) rectangle ++(12,12);
 \fill[zcoral] (380,118) circle[radius=0.08cm];
 \node[lb,anchor=base west] at (186,159) {the breakpoint inside the child ($i'$)};
 \draw[zcoral,line width=0.8pt] (380,118) .. controls (400,140) and (395,175) .. (360,178);
 \fill[zcoraldk] (360,178) circle[radius=0.07cm];
 \draw[zcoral,line width=1.4pt] (360,178)--(430,140)--(455,120);
 \draw[zcoral,line width=1pt] (470,110)--(510,110) (530,110)--(570,110) (590,110)--(613,110);
 \foreach \x in {450,510,570} \draw[cbox] (\x,100) rectangle ++(20,20);
 \draw[zcoral,fill=zcoral!12,line width=0.45pt] (625,110) circle[radius=0.276cm];
 \node[lb,anchor=base] at (510,89) {$\mathsf{Later}_s$ ($s>i$)};
 \node[lb,anchor=base east] at (640,148) {terminal ball};
 \node[lb,anchor=base west] at (432,182) {return and exit $\mathsf{Exit}_i$};
 \draw[nbox] (60,214) rectangle ++(14,14);
 \node[lb,anchor=base west] at (84,226) {Retained data determine the gray pieces in both realizations.};
 \draw[cbox] (60,240) rectangle ++(14,14);
 \node[lb,anchor=base west] at (84,252) {Coral denotes $\mathcal U_{\mathfrak c}(\omega)$ for the first realization. The second has its own hidden set.};
 \node[lb,anchor=base west] at (60,282) {$\mathcal U_{\mathfrak c}(\omega)=\bigcup_{s>i}\mathsf{Later}_s(\omega)\cup\mathsf{Exit}_i(\omega)\cup \mathcal U_{\mathfrak c'}(\omega|_i)$, with the last term defined recursively in the child};
\end{tikzpicture}
\caption{The breakpoint selects room $i$ at the root, then room $i'$ in its child, and so on down to a leaf. The prefix is a set of retained coefficients. The hidden set is a region of the query domain enclosing the pieces that may change. Its collars can overlap shared pieces. The two oracles agree outside the union of their hidden sets.}
\label{fig:ov-cut}
\end{figure}

\paragraph{What estimates are needed?}
Fix $u$ and the first realization $\omega$. From the nominal layout we can list at most $C_d$ indices $\mathcal N(u)$ whose pieces could possibly cover $u$ for \emph{some} allowed displacement. This is (R3) below. The list is fixed before we draw the breakpoint or the second realization. For each such index $s$, Table~\ref{tab:three-ways} gives the bounds we will prove.

Write $L=D^k$ for the spacing scale, with $1/2<k<1$. The choices in Section~\ref{sec:space-construction} give
\begin{equation}\label{eq:node-powers}
 \nu_d=\frac d2(k-1/2),\qquad a_d=1-k+\nu_d .
\end{equation}
Here $D^{-\nu_d}$ is the probability scale for one exit and $D^{-a_d}$ is the corresponding scale after choosing one of $J_*\asymp_d D^{1-k}$ indices. For a later index $s>i$ there is a further gain from the spread of the displacements over the lag $\chi=s-i$. We denote this gain by $P_\chi\ge1$. The essential property is $\sum_{\chi=1}^J P_\chi^{-1}=O_d(1)$, proved in \eqref{eq:lag-sum}.

\begin{table}[!htb]
\centering\small
\setlength{\tabcolsep}{5pt}
\renewcommand{\arraystretch}{1.22}
\begin{tabular}{@{}llll@{}}
\toprule
Region tested & Given the index $i$ & Averaged over $i$ & Proof\\
\midrule
$\mathsf{Later}_s$, $s-i=\chi>0$ & $D^{-\nu_d}/P_\chi$ & $D^{-a_d}$ & Lemma~\ref{lem:later}\\
$\mathsf{Exit}_s$, $i=s$ & $D^{-\nu_d}$ & $D^{-a_d}$ & Lemma~\ref{lem:departure}\\
Child of room $s$, $i=s$ & $\Hit_S$ & $(L/D)\Hit_S$ & Lemma~\ref{lem:risk}\\
\bottomrule
\end{tabular}
\caption{Upper bounds for one candidate index, up to constants depending on $d$. Each contribution is zero unless the index condition in its row holds. The child entry already averages over $\mathfrak c'$. The three events may overlap.}
\label{tab:three-ways}
\end{table}

For fixed $s$, the lags $s-i>0$ are distinct as $i$ varies. The other two rows contribute only when $i=s$. A union bound over the bounded number of candidate indices will give
\[
 \Hit_D\lesssim_d \frac1{J_*}\left(D^{-\nu_d}
 \sum_{\chi=1}^J P_\chi^{-1}+ D^{-\nu_d}+\Hit_S\right)
 \lesssim_d D^{-a_d}+D^{-(1-k)}\Hit_S .
\]
Here $S=\delta D^k$ is the child height, and the child term is omitted at a leaf. Rescaling yields
\[
 \boxed{D^{a_d}\Hit_D\le C'_d+C'_d D^{-(1-k)(1-a_d)}S^{a_d}\Hit_S.}
\]
For $a_d<1$ the second coefficient tends to zero. At $a_d=1$ the recursion runs for $O_d(\log\log D_{\rm root})$ generations and costs a power of $\Lambda$. Lemma~\ref{lem:risk} proves both assertions. We next choose the geometry for the first two rows of Table~\ref{tab:three-ways}.

\FloatBarrier
\subsubsection{Designing the geometry and choosing the scales}\label{sec:space-construction}
We first derive the scales that give $a_d=1$ in dimensions at least six. We then vary the spacing to make the same geometry work in dimensions three through five.

\paragraph{Two competing requirements.}
The links have radius of order $H=\sqrt D$. Let $L$ set the spacing between consecutive gates, and reserve length $2S=2\delta L$ for each room. The private return places the stop in a rectangle with one axial side of order $S$ and $d-2$ transverse sides of order $Y$. Write $\mathcal A=SY^{d-2}$ for its area scale.
\begin{itemize}
\item \emph{Hiding the exit.} A ball of radius $O(H)$ intersects at most $O(H^{d-1})$ units of area on this rectangle. To obtain a probability of order $1/L$ by comparing areas, we seek $\mathcal A\gtrsim LH^{d-1}$.
\item \emph{Hiding later rooms.} At lag $\chi$ we will bound the probability of hitting a box by a constant times its volume divided by $L^d P_\chi$. To obtain $O_d(1/(L P_\chi))$ it suffices that the room envelope have volume $O_d(L^{d-1})$. Thickening the rectangle by $H$ gives volume of order $\mathcal A H$, so we seek $\mathcal A H\lesssim L^{d-1}$.
\end{itemize}
Balancing these constraints suggests taking $LH^d\asymp L^{d-1}$. We choose
\[
 H^d=L^{d-2},\qquad L=D^{d/(2(d-2))}.
\]
Since $S\asymp_d L$, the area condition gives $Y^{d-2}\asymp_d H^{d-1}$. For the body of the room take $SW^{d-1}\asymp_d L^{d-1}$. The child must fit in width $W$, so we choose the transverse extent $B$ of a general array by the same power law, with $B(S)=W$. These choices yield
\begin{equation}\label{eq:scales}
 \begin{gathered}
 k=\frac d{2(d-2)},\quad w=\frac{d-2}{d-1},\quad L=D^k,\quad H=\sqrt D,\quad B=D^w,\\
 S=\delta L,\quad h=\sqrt S,\quad W=S^w,\quad Y=S^{1-1/d}.
 \end{gathered}
\end{equation}
The child's scales $(H,B)$ are the parent's $(h,W)$. The private return also has width of order $h$. The following ordering holds for every $d\ge6$, with the powers for $d=6$ shown underneath.
\[
 \underset{D^{3/8}}{h}\ \ll\ \underset{D^{1/2}}{H}\ \ll\ \underset{D^{3/5}}{W}\ \ll\ \underset{D^{5/8}}{Y}\ \ll\ \underset{D^{3/4}}{S\asymp L}\ \ll\ \underset{D^{4/5}}{B}\ \ll\ D .
\]
Substituting \eqref{eq:scales} gives
\begin{align}
 SW^{d-1}\asymp_d SY^{d-2}H\asymp_d H^dL=L^{d-1},\qquad
 &\frac{H^{d-1}}{SY^{d-2}}\asymp_d L^{-1},\label{eq:volume}\\
 \frac{(B/L)^{d-1}}{D/L}=D^{(d-6)/2}\ge1,\qquad
 &(h/W)^{d-2}=S^{-\frac{(d-2)(d-3)}{2(d-1)}}=O_d(L^{-1}).
 \label{eq:capacity}
\end{align}
\paragraph{Where dimension enters.}
The number of possible lags is of order $D/L$. A transverse box of side $B$ contains $\Theta_d((B/L)^{d-1})$ cells at resolution $L$. The first relation in \eqref{eq:capacity} compares these powers, which coincide at six. The second controls the narrow return. A child fits since $w>k$, equivalently $d^2-7d+8>0$ for $d>2$. For these choices $\nu_d=k$ and $a_d=1$.

\paragraph{The two constraints at the threshold.}
In dimension six we average over $\Theta(D^{1/4})$ possible breakpoint indices. To obtain a contribution of order $D^{-1}$ by this argument, we target $O(D^{-3/4})$ both for the conditional exit probability and for the volume of a later room divided by $L^6$. With all other scales fixed, put $Y=D^y$ up to constant factors. The two terms involving the wall impose opposite inequalities on $y$,
\[
 \frac{H^5}{SY^4}\asymp D^{7/4-4y}\lesssim D^{-3/4}
       \ \Longrightarrow\ y\ge\frac58,\qquad
 \frac{SY^4H}{L^6}\asymp D^{4y-13/4}\lesssim D^{-3/4}
       \ \Longrightarrow\ y\le\frac58 .
\]
Thus the two estimates agree at exactly one power of $D$. At this power, \eqref{eq:volume} gives
\[
  \frac{H^5}{SY^4}\asymp D^{-3/4},
  \qquad
  \frac{SW^5+SY^4H}{L^6}\asymp D^{-3/4}.
\]
At the same time, $(B/L)^5=D/L$ by \eqref{eq:capacity}. Thus the transverse space available for the later rooms is just sufficient at the level of powers. These equalities explain why the six-dimensional case requires control of both the exit and the entire room under the same conditional law.

\Needspace{10\baselineskip}
\noindent\textbf{Root scales for $d\ge6$.} The two cube constructions use the following scales, with the second column also applying to a straight array at any height in these dimensions.
\begin{center}
\small
\begin{tabular}{@{}lll@{}}
\toprule
Scale and role & Straight or randomized cube root & Deterministic cube root\\
\midrule
$H$ (wide link) & $\sqrt D$ & $\sqrt D$\\
$L$ (gate spacing scale) & $D^{d/(2(d-2))}$ & $D^{(d-1)/(2(d-2))}$\\
$S,h$ (child height and width) & $\delta L,\sqrt S$ & $\delta L,\sqrt S$\\
$W$ (child transverse extent) & $S^w\gg H$ & $S^w=\delta^wH$\\
$Y$ (width at exit) & $S^{1-1/d}$ & $\eta S$\\
\bottomrule
\end{tabular}
\end{center}
In the table, $\eta$ denotes a small constant for the deterministic root in Section~\ref{sec:det-construction}. In every layout, each child uses the straight-array scales at its own height.

\paragraph{A different spacing in dimensions three through five.}
Here the first constraint in \eqref{eq:capacity} would fail under \eqref{eq:scales}. We can afford larger individual hit probabilities if we place the gates closer together. Let $L=D^k$ and use the same pair $(k,w)$ at every height. Balance the volume of the widened exit region divided by $L^d$ against the probability of hitting the stop. In terms of the area $\mathcal A$, this requires
\[
 \frac{\mathcal A H}{L^d}\asymp_d\frac{H^{d-1}}{\mathcal A},
 \qquad \mathcal A=SY^{d-2}.
\]
The choice $Y\asymp_d\sqrt{LH}$ makes both sides of order $D^{-\nu_d}$. We therefore set
\begin{equation}\label{eq:low-scales}
\begin{gathered}
 L=D^k,\quad H=\sqrt D,\quad B=D^w,\quad S=\delta L,\quad h=\sqrt S,\\
 W=S^w,\quad Y=S^{y_*},\qquad y_*=\tfrac12+\tfrac1{4k}.
\end{gathered}
\end{equation}
Two further constraints come from the body of the room and from the narrow return. Their probability costs are of orders $SW^{d-1}/L^d$ and $(h/W)^{d-2}$, respectively. The former increases with $w$ and the latter decreases. We choose $w$ to balance the body with the exit, subject to enough displacement capacity for all lags. The resulting parameters are
\begin{center}
\renewcommand{\arraystretch}{1.28}
\begin{tabular}{@{}ccccc@{}}
\toprule
$d$ & $k$ & $w$ & $\nu_d$ & $a_d$\\
\midrule
$3$ & $9/14$ & $5/6$ & $3/14$ & $4/7$\\
$4$ & $1/\sqrt2$ & $(2k+1)/3$ & $\sqrt2-1$ & $1/\sqrt2$\\
$5$ & $(1+\sqrt{61})/12$ & $(3k+1)/4$ & $5(k-1/2)/2$ & $(\sqrt{61}-1)/8$\\
\bottomrule
\end{tabular}
\end{center}
For $d=3$ we match both exponents to the exit exponent. Solving $2k(1-w)=k(w-1/2)=\tfrac32(k-1/2)$ gives $w=5/6$ and $k=9/14$, with $2(w-k)-(1-k)=1/42$ to spare in the capacity bound. For $d=4,5$ we use the capacity equality $(d-1)(w-k)=1-k$ and solve $(d-2)k(1-k)=\nu_d$. Direct substitution in all three rows gives
\begin{equation}\label{eq:low-check}
\begin{aligned}
 (d-1)(w-k)&\ge1-k,& (d-1)k(1-w)&=\nu_d,\\
 (d-2)k(w-1/2)&\ge\nu_d,& 1/2&<kw<ky_*<k.
\end{aligned}
\end{equation}
In each row $1/2<k<w<y_*<1$. Thus $S^k=o(W)$ and $h\ll H\ll W\ll Y\ll S\asymp_d L\ll B\ll D$. The analytic construction uses this ordering and the derivative bounds on the wall profiles. The estimates of volumes enter only in counting hits.

\paragraph{Common estimates.}
In either range of dimensions, \eqref{eq:scales} or \eqref{eq:low-scales} gives \eqref{eq:node-powers} with the exponents in \eqref{eq:whole-powers}. The probability argument uses the following estimates.
\begin{equation}\label{eq:cost-scales}
\begin{aligned}
 & (B/L)^{d-1}\ge D/L,\qquad
 \frac{SW^{d-1}}{L^d}\asymp_d
 \frac{SY^{d-2}H}{L^d}\asymp_d
 \frac{H^{d-1}}{SY^{d-2}}\asymp_d D^{-\nu_d},\\
 & (h/W)^{d-2}\lesssim_d D^{-\nu_d},\qquad
 (H/L)^{d-1}\le D^{-\nu_d}.
\end{aligned}
\end{equation}
For $d\ge6$ these follow from \eqref{eq:volume}--\eqref{eq:capacity}. For $3\le d\le5$ the body and return estimates follow from \eqref{eq:low-check}, and the exit estimates use $ky_*=k/2+1/4$. The last inequality follows in both cases from $d-1\ge d/2$. The deterministic cube root will be treated separately in Section~\ref{sec:lower-det}.

\paragraph{The path in a straight array.}
\textbf{Gates and levels.} The root on $\R^d$ is a \emph{straight array} along $e$ with \emph{nominal gates}
\begin{equation}\label{eq:gates}
 g_i=(0.30D+1000iL)\,e,\qquad 0\le i\le J=\lfloor D/(10^4L)\rfloor\asymp D/L .
\end{equation}
The nominal gates are public. The actual gates are $p_i=g_i+\Delta_i$, where $\Delta_i$ is the random displacement defined below and $\Delta_0=0$. A child is also a straight array, given by the same formulas in the coordinates of the room that contains it, with $D$ replaced by $S$. In each array the displacement coordinates use one fixed basis, independent of the random gates. We associate with each gate a \emph{reference level}
\begin{equation}\label{eq:levels}
 A_i=\ell_0-M_0D-M_1\bud_{0i},
\end{equation}
where $M_0,M_1$ are fixed positive constants. The additive budget $\bud_{0i}$ counts nominal edges, each of cost $L$ in a straight array, so $\bud_{0i}=iL$ and $\bud_{0J}\le D$. A child's last edge ends at its virtual gate for this accounting. Its subsequent straight extension belongs to the parent's return. The offset $\ell_0$ is zero at the root and equals the enclosing room's reference level in a child. All reference levels are thus determined by nominal data. Once the private entrance is installed at $p_i$ for $i<J$, the actual value there is $A_i-d_0S$ for a fixed constant $d_0>0$, as verified in Section~\ref{sec:space-realization}. The last gate $p_J$ has no room and uses level $A_J$.
\paragraph{Why reshape the return? A calculation in dimension six.}
The child ends at a \emph{virtual gate} with $d-1$ transverse coordinates $(y_f,z_f)$ lying in a box of side $O(W)$. We want the outgoing link to leave from a flat wall $z=0$. Projecting onto the wall would discard $z_f$. Instead we encode it in the forward coordinate of the stop, over a length of order $S$, and multiply the other coordinates by $Y/W$. This injective change of variables is the reason for the shape of the room below.
Here $J\asymp D^{1/4}$, $H=D^{1/2}$, $W\asymp D^{3/5}$, $Y\asymp D^{5/8}$ and $S\asymp L=D^{3/4}$. At the virtual gate the direct transverse volume ratio at resolution $H$ would be
\[
 (H/W)^5\asymp D^{-1/2}.
\]
At the stop the corresponding ratio is
\[
 \frac{H^5}{SY^4}\asymp\frac{D^{5/2}}{D^{3/4}D^{5/2}}
 =D^{-3/4}=\frac1L .
\]
The improvement by $D^{1/4}$ is exactly the factor needed by this estimate. Averaging over the index contributes another $1/J_*\asymp D^{-1/4}$, giving a contribution of order $D^{-1}$. These ratios explain the design. A probability estimate also needs control of the distribution conditional on the retained data.

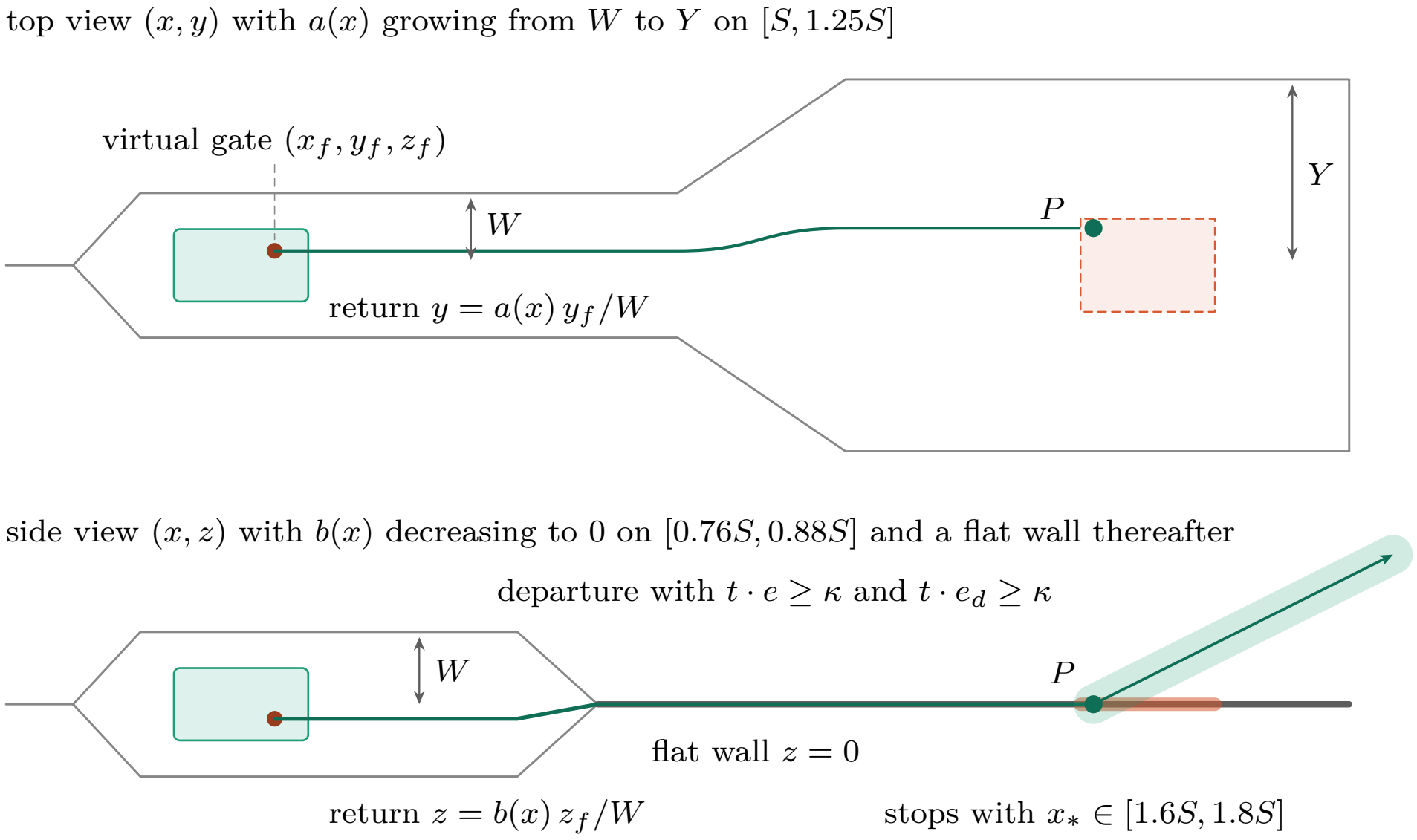
\begin{figure}[htbp]
\centering
\begin{tikzpicture}[svg]

 \node[lb,anchor=base west] at (80,24) {top view $(x,y)$ with $a(x)$ growing from $W$ to $Y$ on $[S,1.25S]$};
 \draw[zgray,line width=0.55pt] (80,115)--(106,115)--(132,87)--(340,87)--(405,43)--(600,43)--(600,187)
   --(405,187)--(340,143)--(132,143)--(106,115);
 \draw[tbox] (145,101) rectangle ++(52,28);
 \fill[zcoraldk] (184,109.4) circle[radius=0.07cm];
 \draw[lead] (184,76)--(184,105);
 \node[lb,anchor=base] at (184,70) {virtual gate $(x_f,y_f,z_f)$};
 \draw[ztealdk,line width=0.8pt] (184,109.4)--(340,109.4) .. controls (372,109.4) and (372,100.6) .. (405,100.6)--(501,100.6);
 \node[lb,anchor=base west] at (205,135) {return $y=a(x)\,y_f/W$};
 \draw[zcoral,fill=zcoral!10,dash pattern=on 2pt off 1.5pt,line width=0.45pt] (496,97) rectangle (548,133);
 \fill[ztealdk] (501,100.6) circle[radius=0.08cm];
 \node[lb,anchor=base east] at (490,97) {$P$};
 \draw[dar] (260,113)--(260,89);
 \node[lb,anchor=base west] at (266,103) {$W$};
 \draw[dar] (578,113)--(578,45);
 \node[lb,anchor=base west] at (584,84) {$Y$};

 \node[lb,anchor=base west] at (80,222) {side view $(x,z)$ with $b(x)$ decreasing to $0$ on $[0.76S,0.88S]$ and a flat wall thereafter};
 \draw[zgray,line width=0.55pt] (80,285)--(106,285)--(132,257)--(278,257)--(309,285)--(278,313)--(132,313)--(106,285);
 \draw[zgraydk,line width=1.6pt] (309,285)--(600,285);
 \draw[tbox] (145,271) rectangle ++(52,28);
 \fill[zcoraldk] (184,290.6) circle[radius=0.07cm];
 \draw[dar] (240,285)--(240,259);
 \node[lb,anchor=base west] at (246,276) {$W$};
 \draw[zcoral,opacity=0.55,line width=3.4pt] (496,285)--(548,285);
 \draw[ztealdk,line width=1pt] (184,290.6)--(278,290.6)--(309,285)--(501,285);
 \draw[zteal,opacity=0.2,line width=10pt] (501,285)--(617,227);
 \draw[->,ztealdk,line width=0.7pt] (501,285)--(617,227);
 \fill[ztealdk] (501,285) circle[radius=0.08cm];
 \node[lb,anchor=base east] at (494,277) {$P$};
 \node[lb,anchor=base east] at (485,245) {departure with $t\cdot e\ge\kappa$ and $t\cdot e_d\ge\kappa$};
 \node[lb,anchor=base west] at (330,307) {flat wall $z=0$};
 \node[lb,anchor=base west] at (205,331) {return $z=b(x)\,z_f/W$};
 \node[lb,anchor=base west] at (420,331) {stops with $x_*\in[1.6S,1.8S]$};
\end{tikzpicture}
\caption{Top and side projections of the exit of room $i$. The dashed rectangle and thick segment show the projections of a box in the wall $z=0$ containing all stops $P$. It has $(d-1)$-dimensional measure of order $SY^{d-2}$. The initial unit tangent $t$ of the reference link points both forward and through the wall.}
\label{fig:ov-exit}
\end{figure}

\textbf{Rooms and exits.} Use local orthonormal coordinates $(x,y,z)$ based at $p_i$, with $x$ along the forward axis $e$, intermediate coordinates $y\in\R^{d-2}$ and $z$ along the \emph{escape axis} $e_d$. The room occupies $0\le x\le2S$. Its cross section is $\mathcal P(x)=[-a(x),a(x)]^{d-2}\times[-b(x),b(x)]$, with the following changes in half-width (Figure~\ref{fig:ov-exit}).
\begin{itemize}
\item On $[0.10S,0.20S]$ both $a$ and $b$ rise from zero to $W$.
\item On $[0.76S,0.88S]$ the half-width $b$ drops to zero, leaving a flat wall in the plane $z=0$.
\item On $[S,1.25S]$ the half-width $a$ rises from $W$ to $Y$, widening the room in the $y$-directions.
\end{itemize}
Elsewhere the half-widths are constant. On the chart extensions past the two end planes we keep the adjacent constant values, namely $(a,b)=(0,0)$ for $x<0$ and $(Y,0)$ for $x>2S$. Each transition uses a fixed smooth monotone profile rescaled to its interval (Appendix~\ref{sec:room}). When a child is present, the path traverses the following pieces.
\begin{itemize}
\item \textbf{Private entrance.} A straight segment leads from $p_i$ along the $x$-axis into the child.
\item \textbf{Child.} The child lies in the central part of the room, where its public field is $A_i+x$. Its virtual gate has coordinates $(x_f,y_f,z_f)$ in the room frame, with $x_f=0.40S+O(S^k)$ and $\max(\|y_f\|_\infty,|z_f|)\le W/4$.
\item \textbf{Private return.} From the virtual gate the curve follows
\begin{equation}\label{eq:stop}
 y(x)=a(x)\,y_f/W,\qquad z(x)=b(x)\,z_f/W,\qquad x_f\le x\le x_*=1.7S+0.4S\,z_f/W,
\end{equation}
ending at the stop $P=(x_*,Yy_f/W,0)$. We identify $P$ with its ambient position when specifying the link.
\item \textbf{Outgoing link.} In ambient coordinates the reference polygon runs from $P$ through
\begin{equation}\label{eq:bend}
 V_1=g_i+40Le+20Le_d+\Delta_{i+1},\qquad V_2=g_i+80Le+\Delta_{i+1},
\end{equation}
to $p_{i+1}$. Each segment takes one unit of parameter time. The first segment moves both forward and in the direction $+e_d$, carrying the path through the wall. An even smoothing kernel rounds the intermediate corners on a scale proportional to $L$. We call the resulting curve from $P$ to $p_{i+1}$ the \emph{reference link}. A separate turn of size $O(h)$ connects the private return to the first segment near $P$ (Appendices~\ref{app:layout} and~\ref{app:private}).
\end{itemize}
In a leaf there is no child, and the path runs straight along the axis to the stop at $x_*=1.7S$.

Thus \eqref{eq:stop} implements the volume calculation above. The fixed value $P_z=0$ has another purpose. The height of a query restricts how far along the departing segment the query could be, independently of the random position on the wall (Lemma~\ref{lem:segment}).

\subsubsection{Random displacements and resampling}\label{sec:space-random}
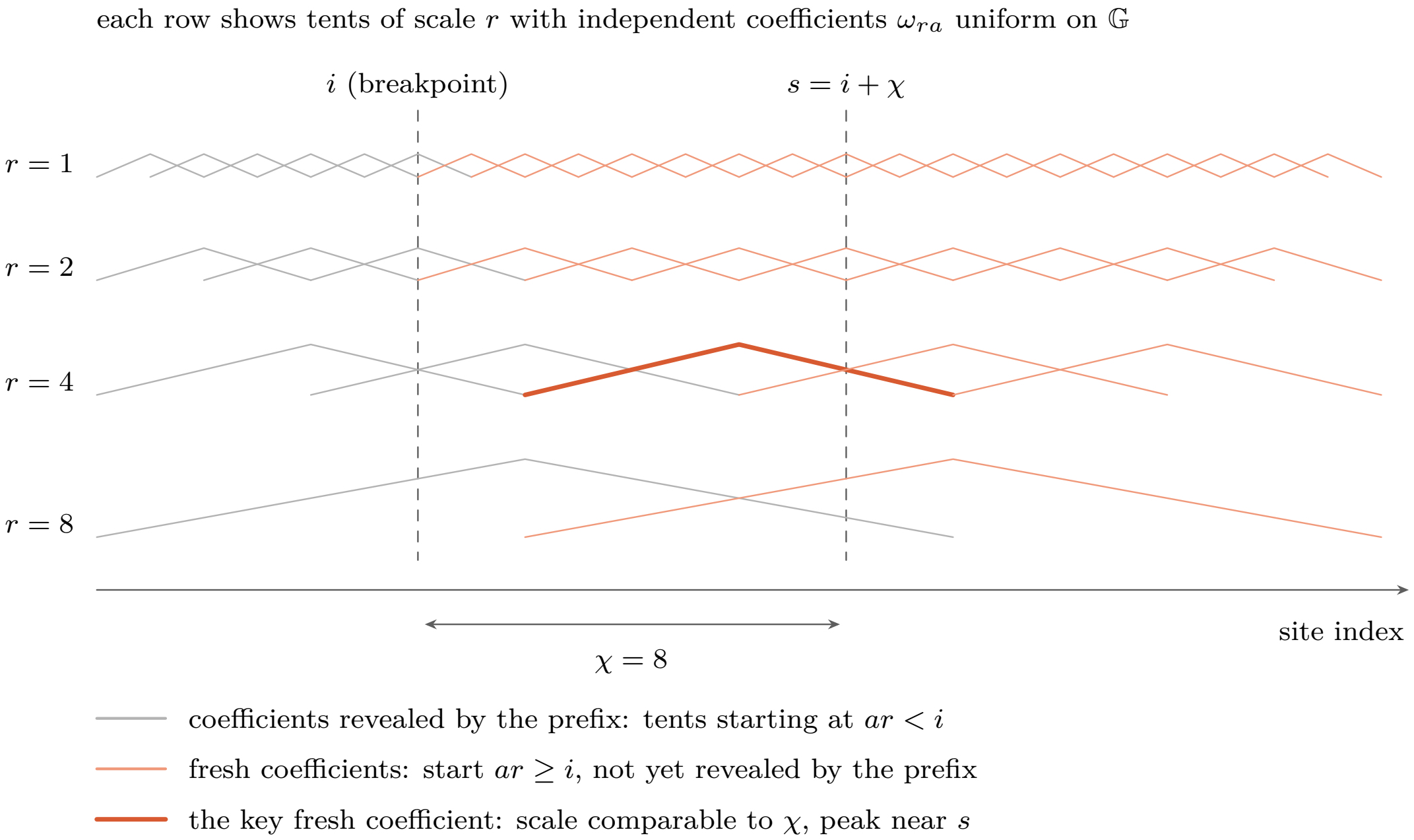
\begin{figure}[!htb]
\centering
\begin{tikzpicture}[svg]
 \node[lb,anchor=base west] at (70,30) {each row shows tents of scale $r$ with independent coefficients $\omega_{ra}$ uniform on $\mathbb G$};
 \draw[zgraydk,dash pattern=on 3pt off 3pt,line width=0.45pt] (210,66)--(210,262);
 \draw[zgraydk,dash pattern=on 3pt off 3pt,line width=0.45pt] (396.7,66)--(396.7,262);
 \node[lb,anchor=base] at (210,58) {$i$ (breakpoint)};
 \node[lb,anchor=base] at (396.7,58) {$s=i+\chi$};
 \draw[zgraylt,line width=0.45pt] (70.0,95)--(93.3,85)--(116.7,95);
 \draw[zgraylt,line width=0.45pt] (93.3,95)--(116.7,85)--(140.0,95);
 \draw[zgraylt,line width=0.45pt] (116.7,95)--(140.0,85)--(163.3,95);
 \draw[zgraylt,line width=0.45pt] (140.0,95)--(163.3,85)--(186.7,95);
 \draw[zgraylt,line width=0.45pt] (163.3,95)--(186.7,85)--(210.0,95);
 \draw[zgraylt,line width=0.45pt] (186.7,95)--(210.0,85)--(233.3,95);
 \draw[zcorallt,line width=0.45pt] (210.0,95)--(233.3,85)--(256.7,95);
 \draw[zcorallt,line width=0.45pt] (233.3,95)--(256.7,85)--(280.0,95);
 \draw[zcorallt,line width=0.45pt] (256.7,95)--(280.0,85)--(303.3,95);
 \draw[zcorallt,line width=0.45pt] (280.0,95)--(303.3,85)--(326.7,95);
 \draw[zcorallt,line width=0.45pt] (303.3,95)--(326.7,85)--(350.0,95);
 \draw[zcorallt,line width=0.45pt] (326.7,95)--(350.0,85)--(373.3,95);
 \draw[zcorallt,line width=0.45pt] (350.0,95)--(373.3,85)--(396.7,95);
 \draw[zcorallt,line width=0.45pt] (373.3,95)--(396.7,85)--(420.0,95);
 \draw[zcorallt,line width=0.45pt] (396.7,95)--(420.0,85)--(443.3,95);
 \draw[zcorallt,line width=0.45pt] (420.0,95)--(443.3,85)--(466.7,95);
 \draw[zcorallt,line width=0.45pt] (443.3,95)--(466.7,85)--(490.0,95);
 \draw[zcorallt,line width=0.45pt] (466.7,95)--(490.0,85)--(513.3,95);
 \draw[zcorallt,line width=0.45pt] (490.0,95)--(513.3,85)--(536.7,95);
 \draw[zcorallt,line width=0.45pt] (513.3,95)--(536.7,85)--(560.0,95);
 \draw[zcorallt,line width=0.45pt] (536.7,95)--(560.0,85)--(583.3,95);
 \draw[zcorallt,line width=0.45pt] (560.0,95)--(583.3,85)--(606.7,95);
 \draw[zcorallt,line width=0.45pt] (583.3,95)--(606.7,85)--(630.0,95);
 \node[lb,anchor=base west] at (30,93) {$r=1$};
 \draw[zgraylt,line width=0.45pt] (70.0,140)--(116.7,126)--(163.3,140);
 \draw[zgraylt,line width=0.45pt] (116.7,140)--(163.3,126)--(210.0,140);
 \draw[zgraylt,line width=0.45pt] (163.3,140)--(210.0,126)--(256.7,140);
 \draw[zcorallt,line width=0.45pt] (210.0,140)--(256.7,126)--(303.3,140);
 \draw[zcorallt,line width=0.45pt] (256.7,140)--(303.3,126)--(350.0,140);
 \draw[zcorallt,line width=0.45pt] (303.3,140)--(350.0,126)--(396.7,140);
 \draw[zcorallt,line width=0.45pt] (350.0,140)--(396.7,126)--(443.3,140);
 \draw[zcorallt,line width=0.45pt] (396.7,140)--(443.3,126)--(490.0,140);
 \draw[zcorallt,line width=0.45pt] (443.3,140)--(490.0,126)--(536.7,140);
 \draw[zcorallt,line width=0.45pt] (490.0,140)--(536.7,126)--(583.3,140);
 \draw[zcorallt,line width=0.45pt] (536.7,140)--(583.3,126)--(630.0,140);
 \node[lb,anchor=base west] at (30,138) {$r=2$};
 \draw[zgraylt,line width=0.45pt] (70.0,190)--(163.3,168)--(256.7,190);
 \draw[zgraylt,line width=0.45pt] (163.3,190)--(256.7,168)--(350.0,190);
 \draw[zcoral,line width=1.3pt] (256.7,190)--(350.0,168)--(443.3,190);
 \draw[zcorallt,line width=0.45pt] (350.0,190)--(443.3,168)--(536.7,190);
 \draw[zcorallt,line width=0.45pt] (443.3,190)--(536.7,168)--(630.0,190);
 \node[lb,anchor=base west] at (30,188) {$r=4$};
 \draw[zgraylt,line width=0.45pt] (70.0,252)--(256.7,218)--(443.3,252);
 \draw[zcorallt,line width=0.45pt] (256.7,252)--(443.3,218)--(630.0,252);
 \node[lb,anchor=base west] at (30,250) {$r=8$};
 \draw[sar] (70,275)--(642,275);
 \node[lb,anchor=base east] at (640,297) {site index};
 \draw[dar] (213,290)--(394,290);
 \node[lb,anchor=base] at (303,309) {$\chi=8$};
 \draw[zgraylt,line width=0.8pt] (70,331)--(100,331);
 \node[lb,anchor=base west] at (110,335) {coefficients revealed by the prefix: tents starting at $ar<i$};
 \draw[zcorallt,line width=0.8pt] (70,353)--(100,353);
 \node[lb,anchor=base west] at (110,357) {fresh coefficients: start $ar\ge i$, not yet revealed by the prefix};
 \draw[zcoral,line width=1.3pt] (70,375)--(100,375);
 \node[lb,anchor=base west] at (110,379) {the key fresh coefficient: scale comparable to $\chi$, peak near $s$};
\end{tikzpicture}
\caption{One coordinate of the tent process with $\Xi\ge8$. The breakpoint at $i=6$ retains all coefficients with $ar<i$ (gray), fixing every position through $i$. Coefficients with $ar\ge i$ remain fresh (coral). At $s=i+8$ the bold tent of scale $4$ with peak at $12$ still contributes a fresh term. At general lag $\chi$ a fresh coefficient has multiplier at least $c\,m_\Xi(\chi)$ (Lemma~\ref{lem:fresh}).}
\label{fig:ov-tents}
\end{figure}

Independent large displacements can make adjacent links too long. Small independent displacements leave distant rooms easy to locate. We use random tents on dyadic scales, with one part of the weight ensuring spread at short lags and another ensuring spread comparable to the full horizon at long lags.
\textbf{Random displacements.} At each node $v$ we draw independent coordinate processes $Z_{\Xi_j}^{(v,j)}$. In the next display and thereafter, we suppress the superscripts $(v,j)$ on the processes. In a straight array set
\begin{equation}\label{eq:displacement}
 \Delta_i=\sigma L\,\big(Z_{\Xi_1}(i),\ldots,Z_{\Xi_d}(i)\big),\qquad (\Xi_1,\ldots,\Xi_d)=(1,B/L,\ldots,B/L),
\end{equation}
where $\sigma>0$ is small. The \emph{horizon} $\Xi_j$ bounds the absolute displacement in coordinate $j$ in units of $\sigma L$. For a horizon $\Xi$, put $\mathcal R=\{1,2,4,\ldots\}\cap[1,\Xi]$. In coordinate $j$ of node $v$, write $\omega_{ra}=\omega^{(v,j)}_{r,a}$ for the coefficient of scale $r$ and index $a$. Define
\begin{equation}\label{eq:tents}
 \pi_{\Xi,r}=\frac{r^{-1/4}+r/\Xi}{\sum_{t\in\mathcal R}(t^{-1/4}+t/\Xi)},\qquad
 Z_\Xi(i)=\sum_{r\in\mathcal R}\pi_{\Xi,r}\,r
 \sum_{\substack{a\ge0\\ar<J}}\omega_{ra}\big(1-|i/r-a-1|\big)_+ .
\end{equation}
Each coefficient multiplies a tent supported on $[ar,(a+2)r]$ with peak at $(a+1)r$ (Figure~\ref{fig:ov-tents}). Since the last gate has index $J$, only $a\in\mathbb Z_{\ge0}$ with $ar<J$ are active. Set all omitted coefficients to zero. Across all nodes, coordinates, scales and active indices, the coefficients are independent and uniform on the common finite set
\begin{equation}\label{eq:coef-grid}
 \mathbb G=\bigl\{-1+(2j+1)/K_{\rm root}:\ j\in\mathbb Z,\ 0\le j<K_{\rm root}\bigr\},\qquad K_{\rm root}=\lceil D_{\mathrm{root}}^3\rceil .
\end{equation}
The same $K_{\rm root}$ is used at every node. The tree is finite and each node has only finitely many active indices, so the input family is finite. Lemma~\ref{lem:discrete} gives a direct probability estimate for this grid.

At any time the unweighted tent heights at one scale sum to at most one. The weighted combination at that scale, including the factor $r$ and the coefficients in $[-1,1]$ but before averaging scales, has absolute value at most $r$ and slopes of magnitude at most two. The scale weights sum to one. Hence $Z_\Xi(0)=0$, $|Z_\Xi|\le\Xi$ and $|Z_\Xi(i+1)-Z_\Xi(i)|\le2$. Taking $\sigma$ sufficiently small gives $\|\Delta_{i+1}-\Delta_i\|\le L/10$. The horizon is only an upper bound. The conditional probability estimates below rely on the fresh coefficients of Lemma~\ref{lem:fresh}.

For each positive integer lag $\chi$, define
\begin{equation}\label{eq:lag-product}
 m_\Xi(\chi)=
 \begin{cases}
  \chi^{3/4},&\chi\le\Xi,\\
  \Xi,&\chi>\Xi,
 \end{cases}
 \qquad P_\chi=\prod_{j=1}^d m_{\Xi_j}(\chi).
\end{equation}
The function $m_\Xi$ is nondecreasing. The factor $r$ in \eqref{eq:tents} turns the two components of the weight into terms proportional to $r^{3/4}$ and $r^2/\Xi$. A fresh tent with $r$ comparable to $\min(\chi,\Xi)$ therefore gives at least the scale in \eqref{eq:lag-product}, as we prove in Lemma~\ref{lem:fresh}. At the unit horizon $m_1(\chi)=1$ and the unit tent has weight one.

\paragraph{The prefix as a set of coefficients.}
At each node visited by $\mathfrak c$, let $i$ be the selected index. Retain every displacement coefficient with $ar<i$ in each coordinate of this node, all data internal to rooms $s<i$, and recursively the selected prefix inside room $i$ if it has a child. A tent with $ar\ge i$ vanishes at every index through $i$, and also vanishes at its left endpoint. Consequently $p_0,\ldots,p_i$ are fixed. The prefix may contain more information than the locations of those gates.

The tree of indices, the heights and the address law are fixed before any coefficient is drawn. For a fixed address the set of retained coefficient indices is therefore deterministic. Keep those coefficients and redraw every other coefficient independently with its original law. Given the address and the retained values, the two collections of remaining coefficients are independent copies. Thus $(\mathfrak c,\omega,\omega')$ is exchangeable in its last two entries and $\mathfrak c$ is independent of $\omega$. Given the full first realization and the address, only the fresh draws in $\omega'$ are random. This latter conditioning is used in \eqref{eq:hit-def}.

\subsubsection{Realization by smooth functions and equality of replies}\label{sec:space-realization}
The geometry and the resampling rule identify the pieces of the path that may change. We now realize the path as a single smooth objective. Its gradient must have a Lipschitz constant independent of recursion depth, every approximate stationary point must lie near the final gate, and resampling must preserve both values and gradients outside the union of the two hidden sets. Proposition~\ref{prop:realization} addresses the first two requirements and Lemma~\ref{lem:hidden} the third.

\paragraph{The potential in a room.}
The base potential $\mathcal C_0$ equals $A_i+x$ throughout the central strip used by the child. Quadratic penalties form the walls. In the room frame, set
\begin{equation}\label{eq:room-base}
 \mathcal C_0=A_i+\varphi+(r_{\mathcal P}-H)_+^2+(x-2S)_+^2 ,\qquad r_{\mathcal P}=\dist\big((y,z),\mathcal P(x)\big),
\end{equation}
where $u=(y,z)$ and $\varphi=\sabs_{\sqrt{1+\|u\|^2}}(x)$. We set $\mathcal C=\mathcal C_0+\mathcal M$ with $\mathcal M=0$ throughout both randomized constructions. Among the constructions of Sections~3.2--3.4, only the deterministic cube root uses a nonzero mask $\mathcal M$. Write $V=(r_{\mathcal P}-H)_+^2+(x-2S)_+^2$ for the wall penalty. In the central strip we have $\sqrt{1+\|u\|^2}<x$ and $V=0$. The broad formula $s_D(\mathcal C,\ell)$ depends only on the gate, frame, reference level, exterior field and fixed profiles. The private data enter through the narrower path.

\begin{definition}\label{def:family}
Let $\omega$ collect the coefficients $\omega^{(v,j)}_{r,a}$ of the entire tree. The following steps define $F_\omega$.
\begin{enumerate}
\item[1.] \textbf{Root.} The height is $D_{\mathrm{root}}$, the public field is $\ell=R$, the offset is $\ell_0=0$, and the nominal gates are \eqref{eq:gates}. The root entrance runs from $q_{\mathrm{in}}=0$ toward $p_0$ in direction $e$ and joins the rear collar of the first room as in Appendix~\ref{app:root-cap}.
\item[2.] \textbf{One node.} Given its height $D$, public field $\ell$, offset $\ell_0$ and frame, \eqref{eq:gates} and \eqref{eq:displacement} determine the gates $p_i=g_i+\Delta_i$, and \eqref{eq:levels} determines the levels $A_i$.
\item[3.] \textbf{Recursion.} If $S\ge D_*$, put into every room $i<J$ a child of height $S$ with public field $A_i+x$ and offset $A_i$, and repeat Step~2 for it. The terminal of the child is the virtual gate, and \eqref{eq:stop} determines the return and the stop. If $S<D_*$, the path runs straight to the stop.
\item[4.] \textbf{Room formulas.} Work from leaves to root. Use $\mathcal C$ as the background for the inner function $I_{\mathrm{room}}$. In the private entrance, return, turn and exit cone use
\[
 U_{\mathrm p}=\mathcal L+\alpha r^2,\qquad
 I=s_{S+V/2}(U_{\mathrm p},\mathcal C).
\]
Here $r$ measures distance to the private curve and $\mathcal L$ is its center level, specified in \eqref{an:private} and the paragraph following it. Use the child's own formulas on its charts. Glue these inner formulas on their overlaps as in Lemma~\ref{lem:assembly}, and apply the exterior clip once to obtain $s_D(I_{\mathrm{room}},\ell)$. The inner transition width is $S$ wherever $V=0$. At the wall its variation contributes $-\linw(1-\linw)\nabla V/2$ to $\nabla I$ in \eqref{an:minimum}, where $\linw$ is the weight of $U_{\mathrm p}$.
\item[5.] \textbf{Links.} Use \eqref{an:link} on regular link charts. The departure level continues the arc-length level of the private curve. On arrival at a room $j$, the incoming collar uses $A_j-x$ in that room's coordinates. The private entrance then descends to a lower level. The last link reaches $A_J$ at $p_J$. At a virtual gate continue with slope $-1$ along the parent's return (Appendix~\ref{app:match}). At the final gate of the root use the terminal cap of Appendix~\ref{app:root-cap}. Fix the profiles, interpolation intervals and collar cuts once and for all from the stated local geometric data, independently of the rest of the realization.
\item[6.] \textbf{Everywhere else} the function equals $\ell$. The function obtained at the root is $F_\omega$.
\end{enumerate}
\end{definition}

\paragraph{A one-dimensional check at a gate.}
The incoming collar extrapolates to $A_i$, yet the installed private entrance gives the lower value $A_i-d_0S$ at the gate. We verify the transition explicitly. Follow the axis $u=0$ of a straight room from $-r_\alpha$ to $0$, where $r_\alpha=\sqrt{(C_a+1)S/\alpha}$ and $C_a=M_0+M_1+d_0+5$. Here $V=0$. The exterior clip acts as the identity by \eqref{an:depth}, and the rear cap of the private entrance gives
\[
 F(x,0)=s_S\big(A_i-d_0S-x+\alpha(-x)_+^2,\ A_i+\sabs_1(x)\big).
\]
At $-r_\alpha$ the second input is smaller by more than $S$, giving exactly the incoming formula $A_i-x$. On $[-r_\alpha,-1]$ the derivative is $-1+2\alpha\linw x\le-1$, where $\linw$ is the weight of the first input. On $[-1,0]$ the first input is smaller by at least $d_0S-\alpha-1>S$, so the derivative is still at most $-1$. At the gate the value is $A_i-d_0S$ and the slope is $-1$, matching the forward private line. The transition is therefore confined to a fixed part of the room and reveals no information about the child. Section~\ref{app:private} treats the transverse derivatives.
Table~\ref{tab:atlas} in Appendix~\ref{app:analytic} specifies the local formulas and their domains. The following proposition also applies to the randomized cube construction in Section~\ref{sec:lower-cube}. On $\R^d$ the residual $\rho_F$ reduces to $\norm{\nabla F}$.

\begin{proposition}\label{prop:realization}
Let the root be the straight root on $\R^d$ described above ($C=\R^d$, $q_{\mathrm{in}}=0$) or the cube root of Section~\ref{sec:lower-cube} ($C=[0,N]^d$, $q_{\mathrm{in}}=c$). There are constants $M\ge1$, $0<c_{\mathrm{res}}\le1$ and $D_*$, depending only on $d$, such that for every sufficiently large $D=D_{\mathrm{root}}$ and for all values of the coefficients in $[-1,1]$, the function $F_\omega$ is differentiable on a neighborhood of $C$ and
\begin{equation}\label{eq:physical}
 \Lip_C(\nabla F_\omega)\le M,\qquad F_\omega(q_{\mathrm{in}})-\inf_C F_\omega\le MD,\qquad
 \rho_{F_\omega}(q)\ge c_{\mathrm{res}}\quad\text{if }\|q-p_J(\omega)\|>MH .
\end{equation}
The constants do not depend on the depth of the recursion.
\end{proposition}
\paragraph{Why the recursion works.}
Appendix~\ref{app:analytic} proves the proposition. Three details are useful before turning to the probabilities.
\begin{enumerate}
\item \emph{The child has no cap.} In the straight overlap beyond its virtual gate the child and the parent's return both use the level $A'_J-(x-x_f)$, with $A'_J$ the child's final reference level. The derivative along the center line remains $-1$. Only the root ends in a cap. By \eqref{eq:physical}, residual below $c_{\mathrm{res}}$ requires membership in the terminal ball $\Bball(p_J,MH)$, where $\Bball(q,\varrho)$ denotes a closed ball.
\item \emph{Matching holds on open sets.} On the entrance overlap $0.10S<x<0.15S$ the two inner formulas are both
\[
 s_S(A_i-d_0S-x+\alpha r^2,A_i+x).
\]
On the outgoing overlap $0.48S<x<0.52S$ replace the first center level by $A'_J-(x-x_f)$. Both formulas extend laterally to the same exterior. Thus the values and gradients agree, including in the smoothing bands.
\item \emph{There is no loss of smoothness with depth.} On each child chart, $I_{\mathrm{room}}\le A_i+x\le\ell-D$. Hence $s_D(I_{\mathrm{room}},\ell)=I_{\mathrm{room}}$ there. The outer operation acts as the identity on this whole chart. The induction in Lemma~\ref{lem:assembly} takes a maximum of uniform local bounds, without multiplying them along a branch.
\end{enumerate}

\begin{figure}[htbp]
\centering
\begin{tikzpicture}[svg]
 \path[use as bounding box] (0,0) rectangle (676,222);
 \begin{scope}[font=\footnotesize]
 \draw[zgray!80,line width=0.5pt,fill=zgray!6]
   (116,121) .. controls (140,121) and (137,74) .. (163,74)
   --(341,74) .. controls (375,74) and (368,121) .. (401,121)
   .. controls (368,121) and (375,168) .. (341,168)
   --(163,168) .. controls (137,168) and (140,121) .. (116,121);
 \draw[zgraydk,dash pattern=on 2pt off 1.6pt,line width=0.4pt] (120,121)--(401,121);
 \draw[zgray!60,line width=13pt] (401,121)--(570,121);
 \draw[zgray!10,line width=12.2pt] (401,121)--(570,121);
 \draw[zteal!18!white,line width=13pt] (8,121)--(91,121);
 \draw[ztealdk,->,line width=0.9pt] (8,121)--(68,121);
 \draw[ztealdk,line width=0.9pt] (68,121)--(93,121);
 \draw[zteal!36!white,line width=4.2pt] (93,121)--(198,121);
 \draw[ztealdk,->,line width=0.9pt] (93,121)--(165,121);
 \draw[ztealdk,line width=0.9pt] (165,121)--(198,121);
 \fill[ztealdk] (93,121) circle[radius=0.081cm];
 \draw[rounded corners=2pt,fill=zteal!8,draw=ztealdk,dashed,line width=0.5pt]
    (183,91) rectangle (280,151);
 \draw[ztealdk,line width=1pt] (183,121)--(194,121)
    .. controls (205,121) and (203,106) .. (217,106)
    .. controls (228,106) and (231,128) .. (243,128)
    .. controls (253,128) and (259,131) .. (271,131)--(280,131);
 \foreach \xx/\yy in {194/121,217/106,243/128}
   \draw[draw=ztealdk,fill=white,line width=0.5pt] (\xx,\yy) circle[radius=0.065cm];
 \draw[zcoral!22!white,line width=4.5pt] (280,131)--(341,131)
    .. controls (374,131) and (373,121) .. (401,121)--(497,121);
 \draw[zcoraldk,line width=1pt] (280,131)--(341,131)
    .. controls (374,131) and (373,121) .. (401,121)--(489,121);
 \draw[zcoraldk,->,line width=1pt] (404,121)--(448,121);
 \fill[zcoraldk] (280,131) circle[radius=0.083cm];
 \draw[zcoral!24!white,line width=13pt] (554,92.5)--(664,37.5);
 \draw[zcoral!85,fill=zcoral!12,line width=0.65pt]
    (515,107)--(573,63)--(589,95)--(519,115)--cycle;
 \draw[zcoraldk,->,line width=1pt] (489,121)
    .. controls (493,121) and (494,122.5) .. (497,121)--(664,37.5);
 \fill[zcoraldk] (497,121) circle[radius=0.08cm];
 \draw[lead] (93,129)--(93,151);
 \node[anchor=north,text=ztealdk] at (93,152) {Gate $p_i$};
 \node[anchor=south,text=ztealdk] at (47,106) {Incoming link};
 \draw[lead] (148,115)--(148,63);
 \node[anchor=south,text=ztealdk] at (148,62) {Private entrance};
 \draw[lead] (230,88)--(230,63);
 \node[anchor=south,text=ztealdk] at (230,62) {Child};
 \draw[lead] (280,138)--(280,177);
 \node[anchor=north,text=zcoraldk] at (280,177) {Virtual gate at $x_f$};
 \draw[lead] (352,124)--(352,63);
 \node[anchor=south,text=zcoraldk] at (352,62) {Private return};
 \draw[lead] (501,113)--(475,68);
 \node[anchor=south,text=zcoraldk] at (473,68) {Short turn};
 \draw[lead] (544,78)--(532,40);
 \node[anchor=south,text=zcoraldk] at (532,39) {Exit cone};
 \draw[lead] (497,128)--(497,151);
 \node[anchor=north,text=zcoraldk] at (497,152) {Stop $P$};
 \draw[lead] (617,75)--(631,110);
 \node[anchor=north,text=zcoraldk] at (628,110) {Outgoing link};
 \draw[lead] (420,135)--(420,151);
 \node[anchor=north] at (420,152) {Wall $z=0$};
 \draw[->,zgraydk] (28,200)--(28,165) node[above] {$z$};
 \draw[->,zgraydk] (28,200)--(79,200) node[right] {$x$};
 \draw[dar,zcoraldk] (281,207)--(497,207);
 \node[anchor=base,fill=white,text=zcoraldk,inner sep=2pt] at (389,211) {Return enclosure};
 \end{scope}
\end{tikzpicture}
\caption{A complete room in the $(x,z)$ plane (schematic). The return enclosure starts at the virtual gate and covers the child's final straight extension. Near $P$ the narrow path turns through the wall into the wider outgoing link. The turn and cone are enlarged.}
\label{fig:room-full}
\end{figure}
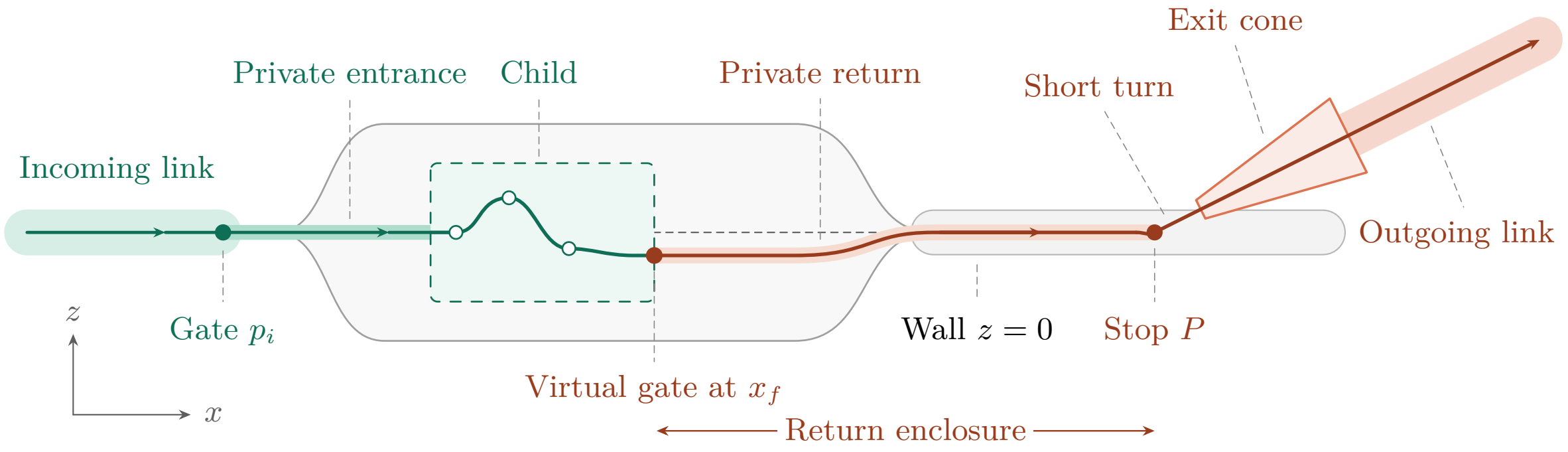

\paragraph{Actual modifications and their enclosures.}
For gluing, the modified region of a piece is the closure of the part of its chart on which it changes its background. For probability estimates we use a closed \emph{enclosure} containing that region. It can include points where the two formulas agree. The last column of Table~\ref{tab:atlas} gives the bounds used to choose these enclosures. In the hidden sets we always use the larger sets, including their matching collars.
\begin{itemize}
\item \textbf{Room.} Use the closed \emph{envelope} of \eqref{an:envelope}, an $O_d(H)$ enlargement of the room. It is a fixed set translated to the gate. It is contained in the union of two axis-parallel boxes whose side lengths are, in order,
\begin{equation}\label{eq:envelope-boxes}
 \begin{aligned}
 \text{for }x\le S:&\quad O(S),\,O(W),\ldots,O(W);\\
 \text{for }x\ge S:&\quad O(S),\,O(Y),\ldots,O(Y),\,O(H).
 \end{aligned}
\end{equation}
Their total volume is $O_d(SW^{d-1}+SY^{d-2}H)=O_d(L^dD^{-\nu_d})$ by \eqref{eq:cost-scales}.
\item \textbf{Link.} Use the closed $C_{\rm stop}H$-neighborhood of the reference link from $P$ to the next gate, with $C_{\rm stop}=8\Upsilon$ as in Appendix~\ref{app:constants}. This includes the $C_6H$ tube of the regular link and its end collars. At a virtual arrival we assign the extension beyond the gate to the parent's return.
\item \textbf{Private return.} Use the closed $C_6h$-neighborhood of the graph \eqref{eq:stop}, starting at $x_f$. The child's final straight continuation from $x_f$ to $0.52S$ lies on this graph since $a=b=W$ there. Its modified region has radius at most $C_6h$. Along the return up to the turn the private change has radius at most $r_\alpha<C_6h$. In a leaf take the same neighborhood of the entire axial segment from the gate to the stop, including the shared part of the entrance.
\item \textbf{Turn and exit cone.} Use $\Bball(P,C_{\rm stop}H)$, which covers both changes by Appendix~\ref{app:wall}. This ball is also the initial ball of the link enclosure.
\end{itemize}
Figure~\ref{fig:room-full} shows how the enclosures meet in a room with a child.
The stop $P$ marks the turn towards the next link. Only the terminal
gate of the root carries a cap.

\paragraph{Properties needed from a layout.}
For the fixed room, displacement process and profiles above, the probability estimates use the following layout properties. All constants are uniform over the choices of coefficients.
\begin{list}{}{\setlength{\leftmargin}{3.6em}\setlength{\labelwidth}{3em}\setlength{\labelsep}{0.6em}}
\item[(R1)] \textbf{Displacement capacity.} $J\asymp_dD/L$, every $\Xi_j\ge1$, and $\prod_{j=1}^d\Xi_j\gtrsim_d J$. The horizons must also satisfy the lag bound
\begin{equation}\label{eq:lag-sum}
 \sum_{\chi=1}^J P_\chi^{-1}\le C_d .
\end{equation}
\item[(R2a)] \textbf{Initial direction.} In the frame of room $i$ the reference segment $(1-\lambda)P+\lambda V_1$, $0\le\lambda\le1/2$, has $P_z=0$ and $(V_1)_z\ge19L$. Its speed is $O_d(L)$. Conditional on the retained gate and $\Delta_{i+1}$, the vertex $V_1$ is fixed independently of the child's fresh data. The initial turn lies in the stop ball above.
\item[(R2b)] \textbf{Link positions and covering.} Fix the room's internal data relative to its gate. At every fixed time in the rounding parameter, the reference link position is a fixed vector plus a convex combination of $\Delta_i,\Delta_{i+1}$ with deterministic weights. From the midpoint of the first segment onwards the weight of $\Delta_{i+1}$ is at least $1/2$. Balls of radius $O_d(H)$ at deterministic times cover the link enclosure, with summed volume $O_d(L^dD^{-\nu_d})$. For either portion cut at the midpoint, the covering times can be taken in that portion.
\item[(R3)] \textbf{Locality.} For each point $u$ there is a set $\mathcal N(u)$ of at most $C_d$ indices determined by $u$ and the nominal layout. If $u$ lies in a room envelope, a private enclosure or an outgoing link enclosure of index $s$ for any allowed coefficients, then $s\in\mathcal N(u)$. At the root count the terminal ball as index $J$.
\end{list}
For a straight array, $\Xi=B/L$ and $P_\chi=m_\Xi(\chi)^{d-1}$. By \eqref{eq:cost-scales} we have $\Xi^{d-1}\ge D/L\gtrsim_d J$, and
\[
 \sum_{\chi=1}^J P_\chi^{-1}
 \le \sum_{\chi=1}^{\infty}\chi^{-3(d-1)/4}+\frac{J}{\Xi^{d-1}}
 =O_d(1)
\]
because $d\ge3$. Thus (R1) holds even in dimension three. Section~\ref{sec:lower-cube} checks the anisotropic horizons separately.

\noindent In the gate frame $(V_1)_z=20L+(\Delta_{i+1}-\Delta_i)_z\ge19L$. Rounding preserves the first half of the initial reference segment. The separate turn within $O(h)$ of $P$ is covered by the first ball. This gives (R2a). For (R2b), the even kernel reproduces the affine initial segment up to the midpoint. Near the first corner every averaged time is past that midpoint, so nonnegative averaging preserves the lower bound on the second weight. Use a uniform mesh of spacing comparable to $H/L$ and include the endpoints and the midpoint of the first segment. The speed bound $O_d(L)$ gives a cover by $O_d(L/H)$ balls with summed volume $O_d(LH^{d-1})=O_d(L^dD^{-\nu_d})$ by \eqref{eq:cost-scales}. The axial projection of any piece stays within $O_d(L)$ of its nominal interval. These intervals have spacing $1000L$, giving (R3). Appendix~\ref{app:layout} verifies the clearances.
\FloatBarrier

\paragraph{Exact hidden regions.}
In \eqref{eq:hidden-decomp} we take $\mathsf{Later}_s$ for $s<J$ to be the closed room envelope together with the enclosure of its outgoing link. At the root $\mathsf{Later}_J=\Bball(p_J,MH)$, with $M$ enlarged if needed to cover the cap. We take $\mathsf{Exit}_i$ to be the union of the enclosures of the private return, the turn, the exit cone and the outgoing link, including the whole private path in a leaf. All these sets are closed and the unions are finite. We define them in ambient coordinates. When applying Lemma~\ref{lem:count} we intersect the root hidden sets with the query domain $C$.

Every child's hidden set is contained in the envelope of its enclosing room. Indeed, \eqref{geo:interior} at height $S$ puts the child's array, with all fixed $O_d(h)$ enlargements of its rooms and links, in $0.25S<x<0.45S$ and $\|(y,z)\|_\infty<W/2$. There both half-widths equal $W$. The child has no terminal ball, and the extension after its virtual gate is counted separately in the parent's return. Starting at the leaves, \eqref{eq:hidden-decomp} now gives the inclusion at every generation.
\paragraph{What determines an exact reply?}
Fix the node's profiles, budgets and exterior field. Two coincident curves can still give different function values if their levels differ. The following data fix both the curve and the level for each piece.
\begin{center}\small
\begin{tabular}{@{}p{0.29\linewidth}p{0.65\linewidth}@{}}
\toprule
Piece & Data determining its formula\\
\midrule
Broad room and entrance & Gate, frame and $A_i$. The child starts in the fixed entrance overlap.\\
Incoming link & Preceding room data including the preceding stop, the arrival gate and the two end levels.\\
Return before the turn & Virtual gate, virtual level and arc length from that gate along the prescribed return.\\
Turn and outgoing link & Return data, next gate and routing vertices. The departure level includes the arc length of the turn.\\
Terminal cap & Terminal gate, last tangent and prescribed level.\\
\bottomrule
\end{tabular}
\end{center}
In particular, the arrival gate fixes the \emph{end} of the incoming link before any private choices are made inside the arriving room.

\begin{lemma}\label{lem:hidden}
Let $\omega$ be a realization, let $\mathfrak c$ be a breakpoint, and let $\omega'$ be a completion of $\omega$ with respect to this breakpoint. Then
\begin{equation}\label{eq:same-answers}
 F_\omega(u)=F_{\omega'}(u),\quad \nabla F_\omega(u)=\nabla F_{\omega'}(u)
 \qquad\text{for }u\in C\setminus\big(\mathcal U_{\mathfrak c}(\omega)\cup \mathcal U_{\mathfrak c}(\omega')\big).
\end{equation}
\end{lemma}
\begin{proof}
To apply Lemma~\ref{lem:compare} we must check that every piece we treat as shared has the same defining data in both realizations. In particular, matching the curves alone would leave the values of the oracle undetermined. We check the levels as we descend the address $\mathfrak c$.

At a node with selected index $i$, the retained coefficients fix $p_0,\ldots,p_i$. For each $s<i$ they also fix \emph{all} internal data of room $s$. In particular the position of its virtual gate, its reference level, the return curve and its arc length to departure are fixed. Together with $p_{s+1}$ these determine the turn, the departure level and the outgoing curve. The target collar, nominal budget and fixed interpolation profile \eqref{eq:link-profile} then determine the level on the entire link. The same reasoning uses the entrance in a leaf. Thus the incoming link to $p_i$ agrees even when the interior of room $i$ changes. The root entrance is common as well.

At $p_i$ the shared gate, frame and reference level fix the broad formula.
In a leaf the whole private path lies in $\mathsf{Exit}_i$. If we compare its entrance separately, we subdivide the straight part before the turn using the same two fixed transverse cuts in both realizations, as permitted in Appendix~\ref{app:comparison}. The entrance then has identical end sections and level, and the entire path still counts toward the exit bound. In a room with a child the entrance up to that child is shared. Denote the
child's last index by $J_c$ and its last link's closed modified region
by $M_{\rm last}^{\rm child}$. Let $\mathsf{Return}_i$ be the closed
return enclosure in $\mathsf{Exit}_i$. In each realization we have
\[
 M_{\rm last}^{\rm child}
 \ \subseteq\ \mathsf{Later}^{\rm child}_{J_c-1}\ \cup\
                \mathsf{Return}_i .
\]
Indeed, the child breakpoint lies in the first quarter, so the
$\mathsf{Later}$ term covers the link through the virtual gate.
From $x_f$ to $0.52S$ we have $a=b=W$. The final straight therefore
lies on the return graph, and its $O_d(h)$ tube is covered from $x_f$
onwards, including the matching collars (Figure~\ref{fig:room-full}).
Both enclosures include the section at $x_f$.

Descending through the selected children now covers every unshared
piece up to its virtual gate. At each level $\mathsf{Exit}_i$ covers
the continuation, return, turn, exit cone and the entire departing link.
At a leaf it covers the whole private path. The $\mathsf{Later}_s$
terms cover the later rooms and links and, at the root, the terminal
cap. If the gates of two later rooms happen to coincide, the enclosure of each such room still covers its inner changes, including all descendant room envelopes by \eqref{geo:interior}. Thus the union in \eqref{eq:same-answers} contains all unshared
modified regions and all unshared room envelopes, as required by
Lemma~\ref{lem:compare}.
\end{proof}
This is a pairwise statement. If a point lies outside the first hidden set but inside the second, its answer may change. Even a reply that agrees with the public field can rule out some continuations. Lemma~\ref{lem:count} only uses equality outside the \emph{union}, which is why both directions of the coupling appear in its proof.

\subsubsection{Bounding the hit probability}\label{sec:space-proof}
We now prove the estimates in Table~\ref{tab:three-ways} under (R1)--(R3) of Section~\ref{sec:space-realization}. Work at a fixed node with local scales $D,L,S$ and root height $D_{\rm root}$. We first derive box probabilities from fresh randomness. We then estimate the contributions of later rooms and the selected exit, isolating the first segment for reuse on the cube. Finally we average over the address and solve the recurrence.

\textbf{Box probabilities at scale one.} The random positions have finite support. In what follows a \emph{density bound at scale one} of $\varrho$ for a random vector $\mathbf X\in\R^m$ means that
\[
 \Pr\{\mathbf X\in\mathbf Q\}\le\varrho\,|\mathbf Q|
\]
for every axis-parallel box $\mathbf Q$ with each side of length at least one, where $|\mathbf Q|$ denotes volume. We abbreviate this by saying that the density is at most $\varrho$. This convention applies also to conditional laws. A uniform conditional bound remains valid after averaging over the conditioning variables.

\begin{lemma}\label{lem:discrete}
Let $\omega_1,\ldots,\omega_m$ be independent and uniformly distributed on $\mathbb G$, and let $\mathbf X_j=c_{0j}+c_{1j}\omega_j$ with $0<|c_{1j}|\le D_{\mathrm{root}}$ and $D_{\mathrm{root}}\ge2$. Then the density at scale one of $\mathbf X=(\mathbf X_1,\ldots,\mathbf X_m)$ is at most $\prod_{j=1}^m1/|c_{1j}|$.
\end{lemma}
\begin{proof}
By independence it suffices to treat $m=1$. We drop the index $j=1$ from the constants. Neighboring points of $\mathbb G$ are $2/K_{\rm root}$ apart, so an interval $I$ of length $|I|\ge1$ contains at most $|I|K_{\rm root}/(2|c_1|)+1$ values of $c_0+c_1\omega_1$. Each value has probability $1/K_{\rm root}\le D_{\mathrm{root}}^{-3}\le1/(2D_{\mathrm{root}})\le|I|/(2|c_1|)$, so $\Pr\{c_0+c_1\omega_1\in I\}\le|I|/(2|c_1|)+1/K_{\rm root}\le|I|/|c_1|$.
\end{proof}

To apply Lemma~\ref{lem:discrete} after fixing the prefix, we need a coefficient that remains random and has a sufficiently large multiplier.

\begin{lemma}\label{lem:fresh}
For every $1\le\chi\le J-i$ a coefficient with $ar\ge i$ has multiplier at least $c\,m_\Xi(\chi)$ in $Z_\Xi(i+\chi)$, where $c>0$ is absolute. In a convex combination of process values, its multiplier is at least $c\,m_\Xi(\chi)$ times the weight on $Z_\Xi(i+\chi)$, since all tent functions are nonnegative. The choice of coefficient is deterministic given $i,\chi,\Xi$.
\end{lemma}
\begin{proof}
Let $b'=\min(\chi,\Xi)$. If $b'\ge4$, choose a dyadic number $r\in[b'/4,b'/2]$. It belongs to $\mathcal R$. The peak $(a+1)r$ nearest to $i+\chi$ is at distance at most $r/2$, and since $\chi\ge b'\ge2r$ we have
\[
 i\le i+\chi-3r/2\le ar\le i+\chi-r/2<J.
\]
Thus $\omega_{ra}$ is active even at $i+\chi=J$, and its tent has height at least $1/2$. The denominator of $\pi_{\Xi,r}$ lies between $1$ and $(1-2^{-1/4})^{-1}+2$. Hence the multiplier is at least $c_0(r^{3/4}+r^2/\Xi)$ for an absolute $c_0>0$. Use the first term if $\chi\le\Xi$ and the second if $\chi>\Xi$. When $b'<4$, the unit tent peaking at $i+\chi$ has $a=i+\chi-1\ge i$ and weight bounded below, while $m_\Xi(\chi)\le4$. Finally all tent multipliers are nonnegative, which proves the convex-combination assertion.
\end{proof}
We call coefficients with $ar\ge i$ at a visited node \emph{fresh}. To apply Lemma~\ref{lem:discrete} we choose one such coefficient for each tested coordinate. Conditional on the address, the first realization and all other draws, the chosen coefficients in the completion are independent and uniform on $\mathbb G$. The choices below use only the lag, the horizons and deterministic interpolation weights. At a gate or a point of a reference link the multipliers are bounded by $O_d(\max_j L\Xi_j)$, which is $O_d(B)$ in a straight array and $O_d(N)$ at a cube root. For a stop they are $O_d(S+Y)$ by \eqref{eq:stop}. All these bounds are $o(D)$, so after enlarging $D_*$ the multipliers are at most $D_{\mathrm{root}}$. Nonnegative interpolation prevents cancellation even when the same coefficient contributes at several times.

\begin{lemma}\label{lem:later}
Fix a node, a first realization $\omega$, a breakpoint $\mathfrak c$ selecting index $i$ at this node, and a point $u$. For every $s=i+\chi$ with $\chi\ge1$ and $s<J$ (and, at the root, also for $s=J$),
\begin{equation}\label{eq:later}
 \Pr\big\{u\in\mathsf{Later}_s(\omega')\mid\omega,\mathfrak c\big\}
 \le C_d D^{-\nu_d}/P_\chi.
\end{equation}
Moreover, if $s\notin\mathcal N(u)$, then $u\notin\mathsf{Later}_s$ for every realization.
\end{lemma}
\begin{proof}
The second statement is (R3). For the first statement, work in the fixed basis of the displacement process. The $j$-th coordinate of $p_s$ is a fixed number plus $\sigma LZ_{\Xi_j}(s)$. By Lemma~\ref{lem:fresh}, each coordinate contains a distinct fresh coefficient with a multiplier of at least $c\sigma L m_{\Xi_j}(\chi)$. Hence by Lemma~\ref{lem:discrete} the density of $p_s$ is at most
\begin{equation}\label{eq:density}
 \prod_{j=1}^d\frac{1}{c\sigma L m_{\Xi_j}(\chi)}
 \ \le\ \frac{C_d}{L^d P_\chi}.
\end{equation}
Here and in the estimates below, the random gates and exits are those of $\omega'$. We omit the prime on their coordinates. The full product in \eqref{eq:density} is what makes the lag sum bounded.

\textbf{The envelope of room $s$.} The point $u$ lies in the envelope if and only if $p_s$ lies in a certain fixed set. By \eqref{eq:envelope-boxes} this set is contained in the union of two boxes, whose side lengths are at least one and whose total volume is $O_d(L^dD^{-\nu_d})$. Multiplying by \eqref{eq:density} shows that the probability is at most $C_dD^{-\nu_d}/P_\chi$.

\textbf{The outgoing link of room $s$.} Condition on the internal coefficients of room $s$, independently of the displacement process of the node. This fixes $P-p_s$. At a fixed time in the rounding parameter, (R2b) writes the position on the reference link as a fixed vector plus a convex combination of $\Delta_s,\Delta_{s+1}$. Use Lemma~\ref{lem:fresh} at the endpoint with weight at least $1/2$, with lag $\chi$ or $\chi+1$. The factor $P_\chi$ is nondecreasing in $\chi$ and the other endpoint has nonnegative multipliers, so the density bound \eqref{eq:density} loses at most a factor $2^d$. The covering times in (R2b) are deterministic in this parameter, even though the arc lengths used to prescribe levels can depend on the displacements. Testing a box of side $O_d(H)$ around $u$ at each covering time costs $O_d(L^dD^{-\nu_d})$ in total volume. This gives the same probability bound and includes the turn near $P$.

\textbf{The terminal ball.} For $s=J$ at the root, $p_J$ must lie in the box of side $2MH$ centered at $u$. Its volume is $O_d(H^d)=O_d(L^dD^{-\nu_d})$ by \eqref{eq:cost-scales}, so \eqref{eq:density} gives the required bound as well.
\end{proof}

The current exit requires a different estimate. A mesh along its first
segment would cost a factor of order $L/H$ if we applied the stop
estimate at each mesh point. Instead, fix the far vertex and use the
escape coordinate of the query to locate its possible position along
the segment. One box then tests all possible stops at once. On the
second half we can fix the stop and use the fresh randomness of the
next gate, whose weight is now at least $1/2$.

\begin{lemma}\label{lem:segment}
In a fixed frame let $P_z=0$, $V_z\ge19L$ and $\|P-V\|\le K L$. Fix $u,V$ and $A>0$. If for some $\lambda\in[0,1/2]$
\[
 \|(1-\lambda)P+\lambda V-u\|\le AH ,
\]
then the first $d-1$ coordinates of $P$ lie in a single box of side $C_{A,K}H$ determined by $u,V$ alone (with $A,K,H,L$ fixed).
\end{lemma}
\begin{proof}
Project $u_z/V_z$ onto $[0,1/2]$ and denote the result by $\lambda_0$. Any admissible $\lambda$ has $|\lambda-\lambda_0|\le AH/(19L)$. Replacing $\lambda$ by $\lambda_0$ therefore increases the distance by at most $KAH/19$. Divide by $1-\lambda_0\ge1/2$ to obtain a ball centered at $(u-\lambda_0 V)/(1-\lambda_0)$. Project this ball onto the first $d-1$ coordinates and take its bounding box.
\end{proof}

We now estimate the probability of hitting the exit from the room selected by the breakpoint.

\begin{lemma}\label{lem:departure}
Fix a node, a first realization $\omega$, a breakpoint $\mathfrak c$ selecting index $i$ at this node, and a point $u$. Then
\[
 \Pr\big\{u\in\mathsf{Exit}_i(\omega')\mid\omega,\mathfrak c\big\}\le C_dD^{-\nu_d} .
\]
Moreover, if $i\notin\mathcal N(u)$, then $u\notin\mathsf{Exit}_i$ for every realization.
\end{lemma}
\begin{proof}
The second statement is (R3). In a leaf, $D$ has an upper bound that depends only on $d$, and it suffices to enlarge the constant. Henceforth let room $i$ have a child. The gate $p_i$ belongs to the prefix and is therefore fixed. We work in the frame of the room.

\textbf{The spread of the virtual gate.} The index of the breakpoint in the child lies in the first quarter of the child array, so its lag to the last gate is $\asymp S/S^k$. The transverse horizon of the child is $W/S^k$, and since $W/S\to0$, the lag exceeds the horizon once $D_*$ is large enough. By Lemma~\ref{lem:fresh}, every coordinate of the transverse position $(y_f,z_f)$ of the virtual gate contains a fresh coefficient with a multiplier of at least $c\,S^k\cdot(W/S^k)=cW$, and different coordinates have different coefficients.

\textbf{The private return.} Suppose that $u$ lies in the $O(h)$-neighborhood of the curve \eqref{eq:stop}. The abscissa $x$ of $u$ is within $O_d(h)$ of some parameter of the curve. Even at the two ends, $a(x)\ge W$, since $x_f=0.40S+O(S^k)$, $x_*\le1.8S$ and $h=o(S)$. The bounded slope of $a(x)y_f/W$ then gives $\|a(x)y_f/W-u_y\|_\infty=O_d(h)$, where $u_y$ is the intermediate coordinate of $u$. Thus $y_f$ lies in a fixed box of side $C_d h\ge1$ in each of $d-2$ coordinates. By Lemma~\ref{lem:discrete} and \eqref{eq:cost-scales}, the probability is at most $C_d(h/W)^{d-2}\lesssim_d D^{-\nu_d}$. No sum over the length of the curve is needed, because only one abscissa has been tested.

\textbf{Near the stop.} The coordinates of the stop are $P_x=1.7S+0.4Sz_f/W$, $P_y=Yy_f/W$ and $P_z=0$. The multipliers of their fresh coefficients are at least $cS$ and $cY$, respectively, so the density of $(P_x,P_y)$ is at most $C_d/(SY^{d-2})$. The turn and the exit cone are contained in $\Bball(P,O_d(H))$. By \eqref{eq:cost-scales}, the probability of hitting this ball is at most
\begin{equation}\label{eq:stop-hit}
 C_d\,\frac{H^{d-1}}{SY^{d-2}}\ \le\ C'_dD^{-\nu_d}.
\end{equation}

\textbf{First half of the outgoing segment.} Condition on $\Delta_{i+1}$, fixing $V_1$ independently of the fresh child coefficients. By (R2a) and Lemma~\ref{lem:segment}, a hit forces $(P_x,P_y)$ into one fixed box of side $O_d(H)$. Its probability is bounded by \eqref{eq:stop-hit} with an enlarged constant. This is why there is no factor $L/H$ for the number of possible positions along the segment. The separate short turn is already in the stop ball.\par
\textbf{The rest of the outgoing link.} Return to conditioning on $\omega,\mathfrak c$ and now fix the resampled child, leaving the fresh coefficients of the current node random. This fixes $P$. By (R2b) the position at each fixed parameter time in this portion equals a fixed vector plus $\lambda\Delta_{i+1}$ with $\lambda\ge1/2$. In each coordinate the unit-scale coefficient with $a=i$ has multiplier at least $c\sigma L/2$ by Lemma~\ref{lem:fresh}. Thus the density is $O_d(L^{-d})$, without a logarithmic loss. By (R2b) the boxes covering this portion have total volume $O_d(L^dD^{-\nu_d})$, so the probability is at most $C_dD^{-\nu_d}$. Summing the estimates proves the claim.
\end{proof}

Averaging over the breakpoint leaves one recursive term, the probability of a hit inside the selected child.

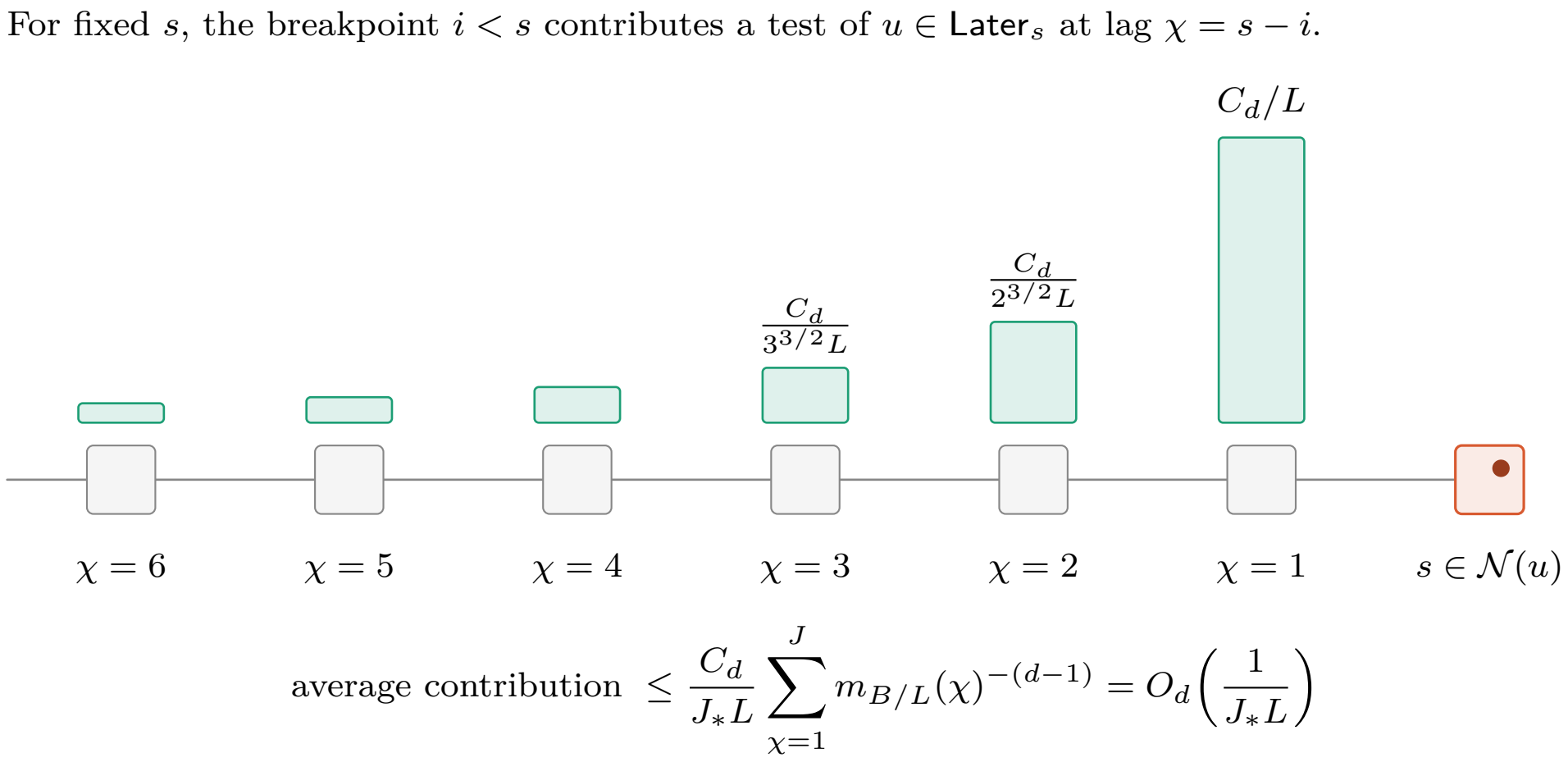
\begin{figure}[!htb]
\centering
\begin{tikzpicture}[svg]
 \node[lb,anchor=base west] at (60,44) {For fixed $s$, the breakpoint $i<s$ contributes a test of $u\in\mathsf{Later}_s$ at lag $\chi=s-i$.};
 \foreach \x/\y/\h in {485/80/100,405/144.64/35.36,325/160.75/19.25,245/167.5/12.5,165/171.06/8.94,85/173.2/6.8}
   \draw[tbox,rounded corners=1pt] (\x,\y) rectangle ++(30,\h);
 \node[lb,anchor=base] at (500,71) {$C_d/L$};
 \node[lb,anchor=base] at (420,133) {$\frac{C_d}{2^{3/2}L}$};
 \node[lb,anchor=base] at (340,149) {$\frac{C_d}{3^{3/2}L}$};
 \draw[zgray,line width=0.5pt] (60,200)--(88,200) (112,200)--(168,200) (192,200)--(248,200)
   (272,200)--(328,200) (352,200)--(408,200) (432,200)--(488,200) (512,200)--(568,200);
 \foreach \x in {88,168,248,328,408,488} \draw[nbox] (\x,188) rectangle ++(24,24);
 \draw[cbox,line width=0.6pt] (568,188) rectangle ++(24,24);
 \fill[zcoraldk] (584,196) circle[radius=0.07cm];
 \foreach \x/\c in {100/6,180/5,260/4,340/3,420/2,500/1}
   \node[lb,anchor=base] at (\x,234) {$\chi=\c$};
\node[lb,anchor=base] at (580,234) {$s\in\mathcal N(u)$};
 \node[lb,anchor=base] at (340,276) {average contribution $\displaystyle{}\le\frac{C_d}{J_*L}\sum_{\chi=1}^{J}m_{B/L}(\chi)^{-(d-1)}=O_d\!\left(\frac{1}{J_*L}\right)$};
\end{tikzpicture}
\caption{Lag summation for a later index $s$ in a straight array with $d\ge6$ and $B/L\ge6$. For the first six lags the bars show the relaxed bound $C_d/(L\chi^{3/2})$ on the conditional probability of hitting $\mathsf{Later}_s$. Each admissible breakpoint has probability $1/J_*$. The display below the bars uses the full lag bound over all lags through $J$.}
\label{fig:pf-harmonic}
\end{figure}

\begin{lemma}\label{lem:risk}
There is a constant $A\ge2$ depending only on $d$ such that at every height
\begin{equation}\label{eq:rec}
 D^{a_d}\Hit_D\le A+A D^{-(1-k)(1-a_d)}S^{a_d}\Hit_S ,
\end{equation}
with the child term omitted at a leaf. Consequently for all sufficiently large root heights and all nodes,
\begin{equation}\label{eq:hit-root}
 \Hit_D\le \frac{\riskloss(D_{\rm root})}{D^{a_d}},
\end{equation}
where $\riskloss$ is as in \eqref{eq:phys-space} with fixed constants $K_{\rm hit},\ghit$ independent of the height and placement of the node.
\end{lemma}
\begin{proof}
\textbf{The recursion.} Fix a point $u$ and a first realization $\omega$, and let $i$ be the index of the breakpoint at this node, which is uniform over $J_*$ values. By (R3), only pieces with index in $\mathcal N(u)$ can contain $u$, and there are at most $C_d$ such indices. We estimate the three parts of \eqref{eq:hidden-decomp} one by one.
\begin{itemize}
\item \textbf{Later rooms.} Fix $s\in\mathcal N(u)$. As $i<s$ varies, each lag $\chi=s-i$ occurs at most once (Figure~\ref{fig:pf-harmonic}). Lemma~\ref{lem:later} holds uniformly in the remaining address. Average over that address and then over $i$. By \eqref{eq:lag-sum}, the result is at most
\[
 \frac{C_dD^{-\nu_d}}{J_*}\sum_{\chi=1}^J P_\chi^{-1}
 \lesssim_d D^{-\nu_d-(1-k)}=D^{-a_d}.
\]
\item \textbf{Exit of the current room.} A hit requires $i\in\mathcal N(u)$. Each such index is chosen with probability at most $1/J_*$. Its contribution is at most $C_dD^{-\nu_d}/J_*$ by Lemma~\ref{lem:departure}.
\item \textbf{Child of the current room.} The child's hidden set lies inside the room envelope, so again only $i\in\mathcal N(u)$ can contribute. Given $i$ and $\omega$, the retained gate fixes the child's frame and the coordinates of $u$ in it. The original child realization is fixed as well. The remaining address $\mathfrak c'$ is an independent child address and the resampled child has exactly the law used in \eqref{eq:hit-def}. Averaging over $\mathfrak c'$ therefore gives a bound of $\Hit_S$ for this conditional probability. Multiplication by $1/J_*$ gives the asserted contribution. This uses no independence between the exit event and the child event.
\end{itemize}
Adding the bounds over $\mathcal N(u)$ and taking the supremum gives
\[
 \Hit_D\le C_d\left(D^{-a_d}+D^{-(1-k)}\Hit_S\right).
\]
Multiply by $D^{a_d}$ and use $S=\delta D^k$. Absorbing $\delta^{-a_d}$ in $A$ gives \eqref{eq:rec}.

\textbf{Strict contraction for $3\le d\le5$.}
Here $a_d<1$. Fix $D^\dagger\ge(D_*/\delta)^{1/k}$ so that $A D^{-(1-k)(1-a_d)}\le1/2$ for $D>D^\dagger$. This cutoff contains all leaves. Below it, $\Hit_D\le1$ gives $D^{a_d}\Hit_D\le(D^\dagger)^{a_d}$. Induction up the tree proves \eqref{eq:hit-root} with $K_{\rm hit}=\max\{(D^\dagger)^{a_d},2A\}$, independently of $D_{\rm root}$.

\textbf{Iteration for $d\ge6$.}
Now $a_d=1$. Starting at a node of height $D$, the successive heights $D_0=D$, $D_{j+1}=\delta D_j^k$ satisfy $\log D_j\le k^j\log D$. A node exists only if $D_j\ge D_*\ge e$. Thus $j\le\tau=\log\Lambda/\log(1/k)$. This also holds for a straight subtree below the deterministic cube root since its starting height is at most $D_{\rm root}$. Iterating \eqref{eq:rec} gives
\[
 D\Hit_D\le A\sum_{j=0}^{\lfloor\tau\rfloor}A^j
 \le A^2\Lambda^{\log A/\log(1/k)} .
\]
For $\Lambda\ge A^2$ take $\ghit=1+\log A/\log(1/k)$ in \eqref{eq:hit-root}. The entire logarithmic loss in this estimate comes from the recursion. In particular no harmonic sum or logarithmic factor from a single displacement coefficient is needed.
\end{proof}

\FloatBarrier
\subsubsection{The baseline bound and the case of dimension six and above}\label{sec:space-thm}
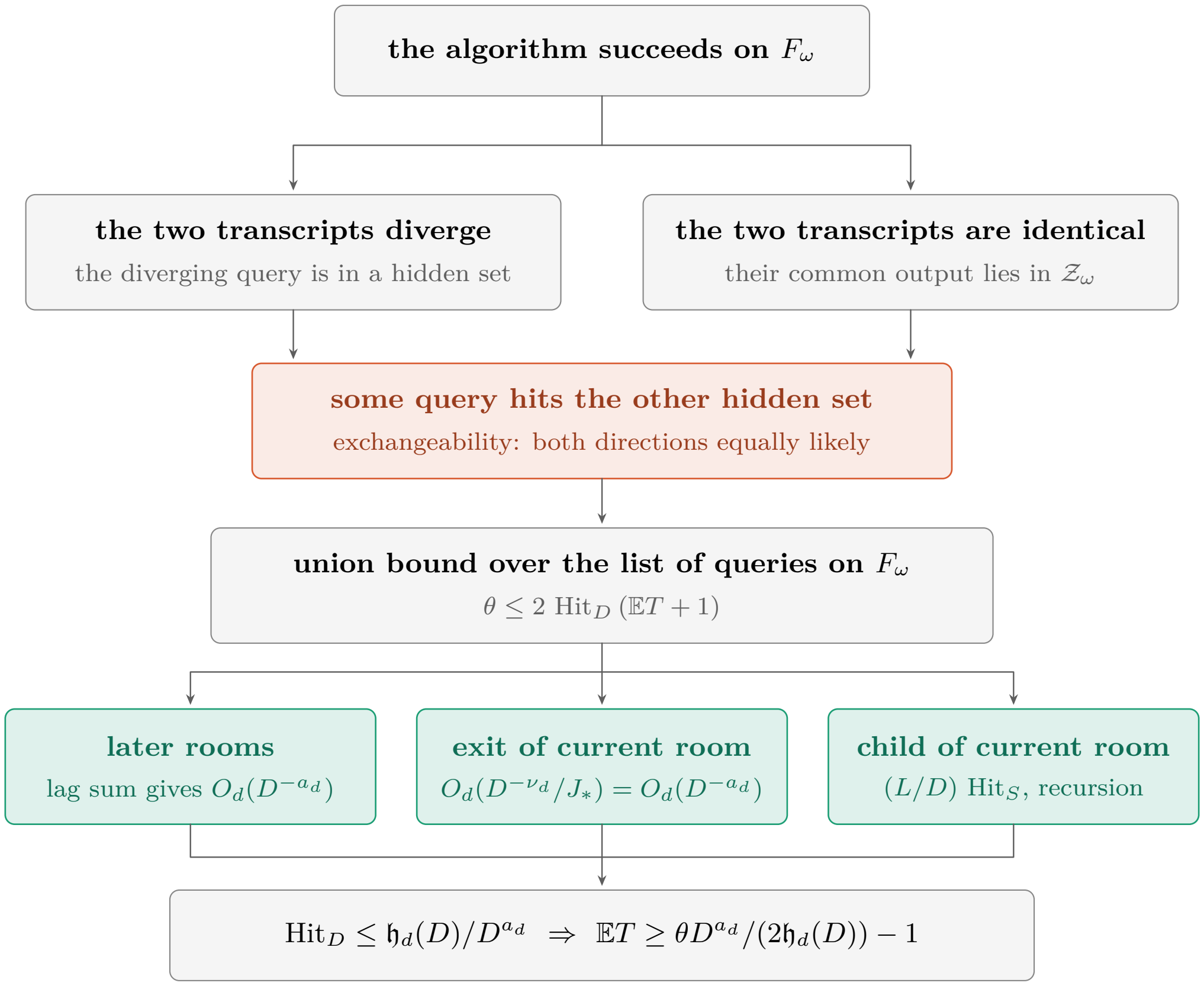
\begin{figure}[!htb]
\centering
\begin{tikzpicture}[svg]
 \tikzset{tt/.style={font=\footnotesize\bfseries,anchor=center,inner sep=0pt},
          st/.style={font=\scriptsize,anchor=center,inner sep=0pt,text=zgraydk}}
 \draw[nbox,rounded corners=3pt] (210,38) rectangle ++(260,44);
 \node[tt] at (340,60) {the algorithm succeeds on $F_\omega$};
 \draw[sar] (340,82)--(340,106)--(190,106)--(190,128);
 \draw[sar] (340,106)--(490,106)--(490,128);
 \draw[nbox,rounded corners=3pt] (60,130) rectangle ++(260,56);
 \node[tt] at (190,148) {the two transcripts diverge};
 \node[st] at (190,169) {the diverging query is in a hidden set};
 \draw[nbox,rounded corners=3pt] (360,130) rectangle ++(260,56);
 \node[tt] at (490,148) {the two transcripts are identical};
 \node[st] at (490,169) {their common output lies in $\mathcal Z_\omega$};
 \draw[sar] (190,186)--(190,210);
 \draw[sar] (490,186)--(490,210);
 \draw[cbox,rounded corners=3pt] (170,212) rectangle ++(340,56);
 \node[tt,text=zcoraldk] at (340,230) {some query hits the other hidden set};
 \node[st,text=zcoraldk] at (340,251) {exchangeability: both directions equally likely};
 \draw[sar] (340,268)--(340,290);
 \draw[nbox,rounded corners=3pt] (150,292) rectangle ++(380,56);
 \node[tt] at (340,310) {union bound over the list of queries on $F_\omega$};
 \node[st] at (340,331) {$\theta\le2\,\Hit_D\,(\E T+1)$};
 \draw[sar] (340,348)--(340,362)--(140,362)--(140,378);
 \draw[sar] (340,362)--(340,378);
 \draw[sar] (340,362)--(540,362)--(540,378);
 \draw[tbox,rounded corners=3pt] (50,380) rectangle ++(180,56);
 \node[tt,text=ztealdk] at (140,398) {later rooms};
 \node[st,text=ztealdk] at (140,419) {lag sum gives $O_d(D^{-a_d})$};
 \draw[tbox,rounded corners=3pt] (250,380) rectangle ++(180,56);
 \node[tt,text=ztealdk] at (340,398) {exit of current room};
 \node[st,text=ztealdk] at (340,419) {$O_d(D^{-\nu_d}/J_*)=O_d(D^{-a_d})$};
 \draw[tbox,rounded corners=3pt] (450,380) rectangle ++(180,56);
 \node[tt,text=ztealdk] at (540,398) {child of current room};
 \node[st,text=ztealdk] at (540,419) {$(L/D)\,\Hit_S$, recursion};
 \draw[zgraydk,line width=0.45pt] (140,436)--(140,452)--(540,452)--(540,436);
 \draw[sar] (340,436)--(340,466);
 \draw[nbox,rounded corners=3pt] (130,468) rectangle ++(420,44);
 \node[tt] at (340,490) {$\Hit_D\le\riskloss(D)/D^{a_d}\ \Rightarrow\ \E T\ge\theta D^{a_d}/(2\riskloss(D))-1$};
\end{tikzpicture}
\caption{From a successful run to a bound on expected queries. The upper part uses the common seed and exchangeability. The lower part applies the three bounds in Table~\ref{tab:three-ways}. The expectation includes the first realization and the seed.}
\label{fig:ov-flow}
\end{figure}

Figure~\ref{fig:ov-flow} combines the counting argument with the three contributions just estimated.

\begin{proof}[\proofof{Proposition~\ref{prop:phys-space}}]
Let $D=D_{\mathrm{root}}$ be sufficiently large and $\Lambda=\log(2D)$. Take the finite family $F_\omega$ of Definition~\ref{def:family}, with the breakpoint of Section~\ref{sec:space-hidden} and the resampling rule of Section~\ref{sec:space-random}. By Proposition~\ref{prop:realization},
\begin{equation}\label{eq:step1-space}
 \Lip(\nabla F_\omega)\le M,\qquad F_\omega(0)-\inf F_\omega\le MD,\qquad
 \|\nabla F_\omega(q)\|\ge c_{\mathrm{res}}\ \text{if}\
 \|q-p_J(\omega)\|>MH .
\end{equation}
Let $\mathcal Z_\omega=\{q:\|\nabla F_\omega(q)\|\le c_{\mathrm{res}}/2\}$. This is a closed set by continuity of $\nabla F_\omega$. The breakpoint is independent of $\omega$, and $(\mathfrak c,\omega,\omega')$ is exchangeable in its last two entries. We verify the three conditions of Lemma~\ref{lem:count}.
\begin{itemize}
\item \textbf{(U1)} is Lemma~\ref{lem:hidden}.
\item \textbf{(U2)} By \eqref{eq:step1-space}, $\mathcal Z_\omega\subseteq\Bball(p_J(\omega),MH)=\mathsf{Later}_J(\omega)$. Proximity to $p_J$ is necessary for success. Since the root index is always less than $J$, \eqref{eq:hidden-decomp} includes this entire ball for every address.
\item \textbf{(U3)} holds with $p=\riskloss(D)/D^{a_d}$ by Lemma~\ref{lem:risk}.
\end{itemize}
Now \eqref{eq:count} gives $\max_\omega\E T_\omega\ge\theta D^{a_d}/(2\riskloss(D))-1$, which is \eqref{eq:phys-space}. For deterministic algorithms, Lemma~\ref{lem:count} needs no measurability.
\end{proof}

\begin{proof}[Normalization and proof of the lower bound in Theorem~\ref{thm:space} for $d\ge6$]
Given $\eps$, let
\begin{equation}\label{eq:normalize-space}
 D=\frac{c_{\mathrm{res}}^2}{4M^2\eps^2},\qquad
 f_\omega(x)=\frac{F_\omega(\sqrt D\,x)}{MD},\qquad x_{\mathrm{in}}=0 ,
\end{equation}
so that $D$ is sufficiently large when $\eps$ is sufficiently small. Then $\nabla f_\omega(x)=\nabla F_\omega(\sqrt D\,x)/(M\sqrt D)$. By \eqref{eq:step1-space}, the gradient of $f_\omega$ is $1$-Lipschitz and $f_\omega(0)-\inf f_\omega\le1$, so every $f_\omega$ is admissible in Theorem~\ref{thm:space}.

To simulate a query at $x$ to $f_\omega$, query $F_\omega$ at $\sqrt D\,x$ and divide the returned value by $MD$ and the gradient by $M\sqrt D$. The simulation preserves the query count and termination for each seed. Return $\sqrt D\,\hat x$ when the original algorithm returns $\hat x$. Since $M\sqrt D\,\eps=c_{\mathrm{res}}/2$,
\[
 \|\nabla f_\omega(\hat x)\|\le\eps
 \quad\Longleftrightarrow\quad
 \|\nabla F_\omega(\sqrt D\,\hat x)\|\le c_{\mathrm{res}}/2 .
\]
Thus the two success indicators coincide for each seed, which also gives measurability on each physical input. Proposition~\ref{prop:phys-space} with $\theta=2/3$ yields
\[
 \RRs(\eps)\ge\frac{D^{a_d}}{3\riskloss(D)}-1,\qquad D\asymp_d X^2.
\]
For every fixed $d\ge6$ we have $a_d=1$ and $\riskloss(D)=\log^{\ghit}(2D)$. Since $D\asymp_d X^2$, we have $\log(2D)\asymp_d\log(eX)$. Absorbing the additive constant into the lower bound for sufficiently large $X$ gives
\[
  \RRs(\eps)\ge \frac{c_d X^2}{\log^{\zeta_d}(eX)},\qquad \zeta_d=\ghit .
\]
Alternatively, apply this estimate at $d=6$ and use the \hyperlink{dimension-monotonicity}{dimension lemma} in Section~\ref{sec:results-space}. This gives the same lower bound with $c_6,\zeta_6$ for every $d\ge6$. The construction in general dimension will also supply the local estimates for the cube.

For $3\le d\le5$ the same calculation with $\riskloss(D)=K_{\rm hit}$ gives the baseline exponent $2a_d$ in \eqref{eq:whole-powers}. Appendix~\ref{app:smallrandom} applies the same normalization to a different family to obtain $2\alpha_d$. A prescribed starting point is handled by translating the input to $f_\omega(x-x_{\rm in})$.

For $d\ge6$ the deterministic bounds follow since $\RDs(\eps)\ge\RRs(\eps)$. The stronger deterministic exponent in dimensions three through five is proved separately in Appendix~\ref{app:folded}. Section~\ref{sec:upper-space} gives the gradient descent bound. Section~\ref{sec:lowup} improves it for randomized algorithms when $3\le d\le5$.
\end{proof}
\FloatBarrier

\paragraph{The role of the domain.}
The initial gap sets $D\asymp_d X^2$ on the whole space. On the cube, the available space for the path and its displacements determines how large a decrease can be hidden. The next two proofs quantify this geometric constraint.

\subsection{Randomized lower bound on the cube (Theorem~\ref{thm:cube})}
\label{sec:lower-cube}
Throughout the two cube lower bounds fix $d\ge6$ and use \eqref{eq:scales} in all straight subtrees. Only the root must be redesigned to fit in $[0,N]^d$. Table~\ref{tab:random-roots} compares the three layouts. For randomized search the children, private returns and resampling rule are those of the whole-space construction. We describe how to arrange the gates and allow sufficient displacement while keeping the normal-cone residual bounded away from zero near the boundary.

\begin{table}[!htb]
\centering\small
\renewcommand{\arraystretch}{1.13}
\setlength{\tabcolsep}{4pt}
\begin{tabular}{@{}llll@{}}
\toprule
 & Whole space & Randomized cube & Deterministic cube\\
\midrule
Outermost path & Straight array & Serpentine grid & Online oriented path\\
Root choices & Random shifts & Random shifts & Adaptive extensions\\
Child paths & Straight arrays & Straight arrays & Straight arrays\\
Root masks & None & None & Preserve old replies\\
Counting & Lemma~\ref{lem:count} & Lemma~\ref{lem:count} & Lemma~\ref{t3:blocklem}\\
Height $D$ & $\asymp_d X^2$ & $\asymp_d X^{q_d}$ & $\asymp_d X^{p_d}$\\
\bottomrule
\end{tabular}
\caption{Root layouts for $d\ge6$. The two randomized constructions use Table~\ref{tab:three-ways} throughout. The deterministic cube construction uses it inside the children.}
\label{tab:random-roots}
\end{table}

\paragraph{Overview.}
\textbf{The constraint on the root.}
Under the rescaling $f(x)=F(Nx)/(MN^2)$ the normal-cone residual is divided by $MN$, including on the boundary. To match a fixed physical tolerance $c_{\mathrm{res}}/2$ with $\eps$, we therefore take $N\asymp X$. On the cube the domain constrains how large a decrease $D$ the path can accommodate. We consider the three terms in Table~\ref{tab:three-ways}.
\begin{itemize}
\item \textbf{The child.} The child estimate is unchanged once the room and the straight array inside it fit at each of the $J\asymp_d D/L$ sites.
\item \textbf{Later rooms.} At lag $\chi$ the density in \eqref{eq:density} is bounded by $C_d/(L^dP_\chi)$. We allocate a displacement box of volume comparable to $JL^d$ and ensure that the inverse products $1/P_\chi$ have bounded sum.
\item \textbf{The exit.} The transfer to the stop is local to the room. We check that every new link still leaves in the prescribed direction.
\end{itemize}

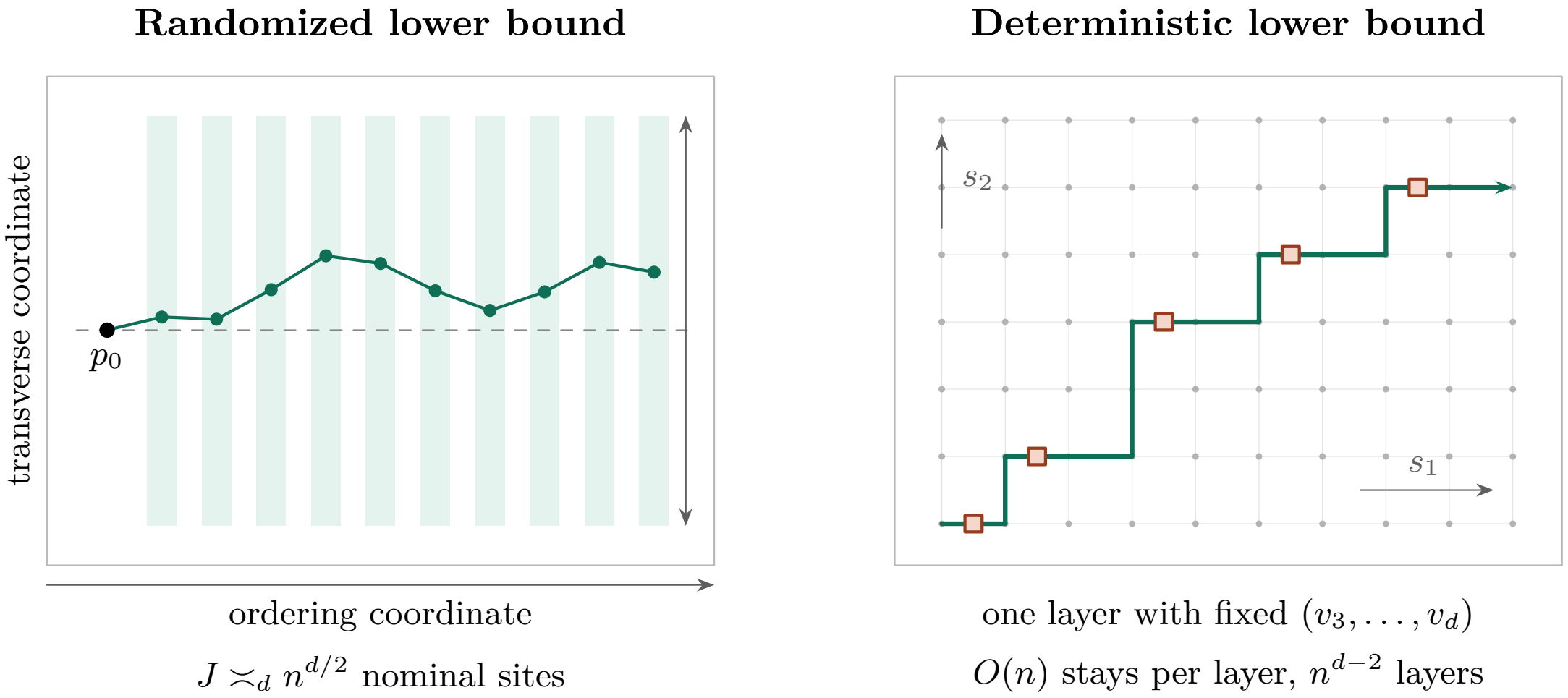
\begin{figure}[htbp]
\centering
\begin{tikzpicture}[x=1cm,y=1cm,font=\small,>={Stealth[length=1.6mm]},line cap=round,line join=round]
 \node[font=\small\bfseries] at (3.05,4.97) {Randomized lower bound};
 \node[font=\small\bfseries] at (10.8,4.97) {Deterministic lower bound};
 \draw[gray!55,thin] (0,0) rectangle (6.1,4.47);
 \foreach \j in {1,...,10}{
   \fill[zteal!12] ({0.55+0.5*\j-0.135},0.36) rectangle ({0.55+0.5*\j+0.135},4.11);
 }
 \draw[zgray,dashed] (0.27,2.15)--(5.85,2.15);
 \draw[thick,ztealdk] (0.55,2.15)--(1.05,2.27)--(1.55,2.25)--(2.05,2.52)--(2.55,2.83)--(3.05,2.76)--(3.55,2.51)--(4.05,2.33)--(4.55,2.50)--(5.05,2.77)--(5.55,2.68);
 \foreach \j/\yy in {1/2.27,2/2.25,3/2.52,4/2.83,5/2.76,6/2.51,7/2.33,8/2.50,9/2.77,10/2.68}
  {\fill[ztealdk] ({0.55+0.5*\j},\yy) circle (1.7pt);}
 \fill[black] (0.55,2.15) circle (2pt);
 \node[below,font=\footnotesize] at (0.55,2.11) {$p_0$};
 \draw[<->,zgraydk] (5.84,0.36)--(5.84,4.11);
 \node[rotate=90,font=\footnotesize] at (-0.27,2.24) {transverse coordinate};
 \draw[->,zgraydk] (0,-0.18)--(6.1,-0.18);
 \node[font=\footnotesize] at (3.05,-0.46) {ordering coordinate};
 \node[font=\footnotesize] at (3.05,-0.98) {$J\asymp_d n^{d/2}$ nominal sites};
 \begin{scope}[shift={(7.75,0)}]
   \draw[gray!55,thin] (0,0) rectangle (6.1,4.47);
   \begin{scope}[shift={(0.43,0.38)},x=0.58cm,y=0.615cm]
     \foreach \i in {0,...,9}{\draw[gray!24,very thin] (\i,0)--(\i,6);}
     \foreach \j in {0,...,6}{\draw[gray!24,very thin] (0,\j)--(9,\j);}
     \foreach \i in {0,...,9}{\foreach \j in {0,...,6}{\fill[zgraylt] (\i,\j) circle (0.84pt);}}
     \draw[ztealdk,very thick,->] (0,0)--(1,0)--(1,1)--(3,1)--(3,3)--(5,3)--(5,4)--(7,4)--(7,5)--(9,5);
     \foreach \xx/\yy in {0.5/0,1.5/1,3.5/3,5.5/4,7.5/5}
       {\draw[zcoraldk,fill=zcoral!25,thick] (\xx,\yy) ++(-0.135,-0.122) rectangle ++(0.27,0.244);}
     \draw[->,zgraydk] (0,4.4)--(0,5.8);
     \node[right,zgraydk,font=\footnotesize] at (0.08,5.1) {$s_2$};
     \draw[->,zgraydk] (6.6,0.5)--(8.7,0.5);
     \node[above,zgraydk,font=\footnotesize] at (7.6,0.5) {$s_1$};
   \end{scope}
   \node[font=\footnotesize] at (3.05,-0.46) {one layer with fixed $(v_3,\ldots,v_d)$};
   \node[font=\footnotesize] at (3.05,-0.98) {$O(n)$ stays per layer, $n^{d-2}$ layers};
 \end{scope}
\end{tikzpicture}
\caption{How the two cube constructions use space. Left, the shaded strips represent nominal displacement ranges along one transverse coordinate. The dots show one schematic realization with a fixed initial gate. Right, within a two-dimensional layer the path advances monotonically in oriented coordinates. Squares mark stays at horizontal edge midpoints. The route is chosen online, and local translations are chosen from finite sets. The panels use different scales.}
\label{fig:layouts}
\end{figure}

\textbf{Balancing order and displacement.}
At resolution $L$, we allocate a factor of order $J$ to the ordering of the gates and another factor of order $J$ to the product of their displacement horizons. This is a capacity calculation. The first gate is fixed, and the law of a later gate depends on its lag from the breakpoint. The proof uses the conditional probability estimate \eqref{eq:density}, without assuming a uniform distribution over the displacement box. Since $J\asymp_d D/L$, this choice gives $N^d\asymp_d J^2L^d$. We set
\[
 N=L(D/L)^{2/d}=D^{1/2+2/d},\qquad\text{and after normalization}\quad D\asymp X^{q_d}.
\]
The grid in \eqref{eq:grid} realizes this balance (Figure~\ref{fig:layouts}).
\begin{itemize}
\item \textbf{Ordering.} The first $m=\lceil d/2\rceil$ axes order the gates along a serpentine path. The other $d-m$ axes allow displacements across the full nominal range. For odd $d$, the $m$-th axis contributes to both roles.
\item \textbf{Displacements.} Let $n=(D/L)^{2/d}$, $N=nL$ and $v=n^{m-d/2}$. The horizons are
\[
 (\Xi_1,\ldots,\Xi_d)=(1,\ldots,1,v,n,\ldots,n),\qquad
 \prod_{j=1}^d\Xi_j=vn^{d-m}=n^{d/2}=\frac DL ,
\]
where $v$ sits in coordinate $m$. The product of the horizons is of the same order as the number of sites $J$, exactly as (R1) requires.
\item \textbf{Odd dimensions.} Here $v=\sqrt n$. Spacing the rows along the last ordering axis by $1000vL$ allows a displacement horizon $v$ along that axis, while leaving room for order $n/v$ positions. The other $m-1$ ordering axes and the $d-m$ transverse axes each contribute a full factor $n$. Since $v\le H$, the longer links still admit covers of total volume $O_d(L^{d-1})$.
\end{itemize}

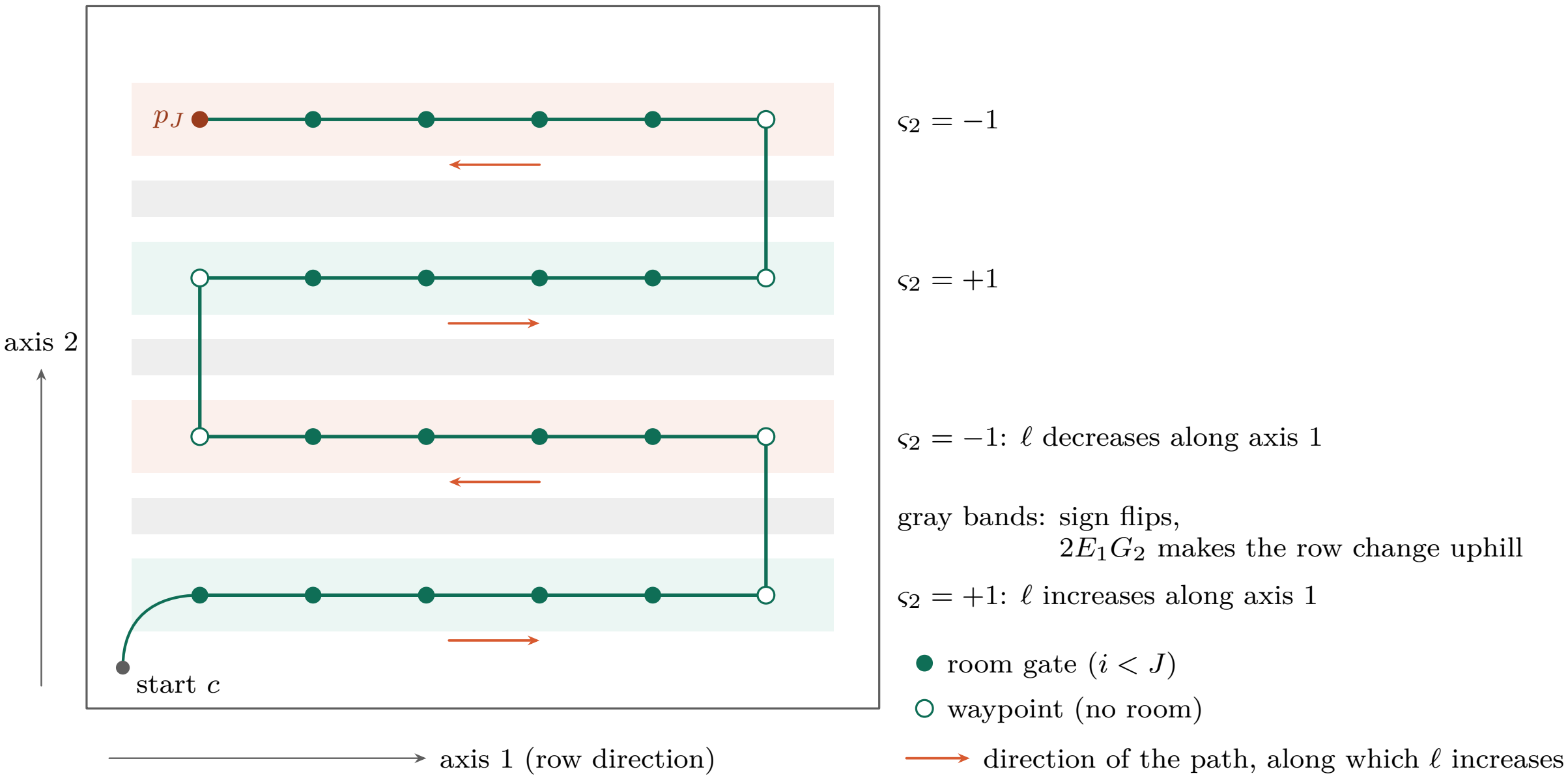
\begin{figure}[htbp]
\centering
\begin{tikzpicture}[svg]
 \fill[zteal!9] (70,284) rectangle (380,316);
 \fill[zcoral!9] (70,214) rectangle (380,246);
 \fill[zteal!9] (70,144) rectangle (380,176);
 \fill[zcoral!9] (70,74) rectangle (380,106);
 \fill[zgray!14] (70,257) rectangle (380,273);
 \fill[zgray!14] (70,187) rectangle (380,203);
 \fill[zgray!14] (70,117) rectangle (380,133);
 \draw[zgraydk,line width=0.6pt] (50,40) rectangle (400,350);
 \draw[ztealdk,line width=1pt] (100,300)--(350,300)--(350,230)--(100,230)--(100,160)--(350,160)--(350,90)--(100,90);
 \draw[ztealdk,line width=0.8pt] (66,332) .. controls (66,310) and (80,300) .. (100,300);
 \fill[zgraydk] (66,332) circle[radius=0.07cm];
 \node[lb,anchor=base west] at (72,343) {start $c$};
 \foreach \y in {300,230,160,90}{\foreach \x in {150,200,250,300}{\fill[ztealdk] (\x,\y) circle[radius=0.085cm];}}
 \fill[ztealdk] (100,300) circle[radius=0.085cm];
 \fill[zcoraldk] (100,90) circle[radius=0.085cm];
 \node[lb,anchor=east,zcoraldk] at (94,90) {$p_J$};
 \foreach \p in {(350,300),(350,230),(100,230),(100,160),(350,160),(350,90)}
   {\draw[ztealdk,fill=white,line width=0.6pt] \p circle[radius=0.085cm];}
 \draw[->,zcoral,line width=0.7pt] (210,320)--(250,320);
 \draw[->,zcoral,line width=0.7pt] (250,250)--(210,250);
 \draw[->,zcoral,line width=0.7pt] (210,180)--(250,180);
 \draw[->,zcoral,line width=0.7pt] (250,110)--(210,110);
 \node[lb,anchor=base west] at (408,304) {$\varsigma_2=+1$: $\ell$ increases along axis 1};
 \node[lb,anchor=base west] at (408,234) {$\varsigma_2=-1$: $\ell$ decreases along axis 1};
 \node[lb,anchor=base west] at (408,164) {$\varsigma_2=+1$};
 \node[lb,anchor=base west] at (408,94) {$\varsigma_2=-1$};
 \node[lb,anchor=base west] at (408,269) {gray bands: sign flips,};
 \node[lb,anchor=base west] at (408,283) {\phantom{gray bands: }$2E_1G_2$ makes the row change uphill};
 \draw[sar] (60,372)--(200,372);
 \node[lb,anchor=base west] at (206,376) {axis 1 (row direction)};
 \draw[sar] (30,340)--(30,200);
 \node[lb,anchor=base] at (30,192) {axis 2};
 \fill[ztealdk] (420,330) circle[radius=0.085cm];
 \node[lb,anchor=base west] at (430,334) {room gate ($i<J$)};
 \draw[ztealdk,fill=white,line width=0.6pt] (420,350) circle[radius=0.085cm];
 \node[lb,anchor=base west] at (430,354) {waypoint (no room)};
 \draw[->,zcoral,line width=0.7pt] (412,372)--(440,372);
 \node[lb,anchor=base west] at (446,376) {direction of the path, along which $\ell$ increases};
\end{tikzpicture}
\caption{The public field on two ordering axes. Interior row vertices and the first vertex carry rooms. The final gate $p_J$ (red) has a terminal cap. Other row ends are waypoints. The profile $\varsigma_2$ changes sign only in the gray bands, so the public field increases along the oriented path.}
\label{fig:ov-cube}
\end{figure}

\textbf{A public field adapted to the route.}
The path reverses direction on successive rows. The public field must increase along each regular link and admit a uniform feasible descent direction outside a fixed neighborhood of the start $c$, including on the boundary. Its gradient vanishes at $c$, where the root entrance replaces the public field. Appendix~\ref{app:layout} implements the row reversals by nested sign changes (Figure~\ref{fig:ov-cube}). Set
\[
\begin{gathered}
 \Phi_1=\psi(q_1-c_1),\qquad
 \Phi_j=\varsigma_j(q_j)\Phi_{j-1}+\delta_0\psi(q_j-c_j)+2E_{j-1}G_j(q_j)\quad(2\le j\le m),\\
 \ell=\Phi_m+\delta_0\sum_{a>m}\psi(q_a-c_a),
\end{gathered}
\]
where $c=(0.06N,0.08N,\ldots,0.08N)$ and $\delta_0>0$ is a small constant. Here $\psi$ is the Huber function in \eqref{eq:huber-field} and $\varsigma_j$ is a smooth sign profile taking values in $[-1,1]$. We take $E_{j-1}=N+\sup_{[-1,N+1]^d}|\Phi_{j-1}|$, $G_j(0)=0$ and $G_j'=|\varsigma_j'|$.
\begin{itemize}
\item \textbf{Within a row.} On successive plateaus along axis $j$, $\varsigma_j$ alternates between $+1$ and $-1$. The gradient components of $\Phi_j$ along the first $j-1$ axes thus reverse with the orientation of the path.
\item \textbf{Between rows.} The sign changes only in the middle third of a gap. There the possibly negative term $\varsigma_j'\Phi_{j-1}$ has magnitude at most $E_{j-1}|\varsigma_j'|$. The derivative of $2E_{j-1}G_j$ compensates for it.
\item \textbf{Range.} Write $v_j=1$ for $j<m$ and $v_m=v$. Level $j$ has $O_d(n/v_j)$ transitions, each contributing $O(E_{j-1})$ to the range. Iteration gives $\norm{\ell}_\infty=O_d(N\prod_{a=2}^m(n/v_a))=O_d(LJ)=O_d(D)$.
\item \textbf{Boundary.} The field has a feasible unit descent direction of slope at most $-\delta_0$ outside the unit ball about $c$. All modifications lie at distance at least a fixed fraction of $N$ from the boundary.
\end{itemize}

\textbf{Relation to the upper bound.}
The sampling algorithm of Section~\ref{sec:upper-cube} uses spacing comparable to the link width $H=\sqrt D$. In the lower-bound construction, $H^d=L^{d-2}$ and
\[
 (N/H)^d=(D/L)^2 L^d/H^d=D^2.
\]
Thus the number of grid cells at this resolution is quadratic in the physical height $D$. The upper bound samples order $D$ vertices. The next proof shows that any randomized algorithm requires order $D$ queries up to polylogarithmic factors.

\FloatBarrier
\begin{proof}[\proofof{the lower bound in Theorem~\ref{thm:cube} for $d\ge6$}]
Let $D=D_{\mathrm{root}}$ be sufficiently large and $\Lambda=\log(2D)$. We follow Section~\ref{sec:lower-space} and detail the changes needed on the cube.

\textbf{Step 1. The hard family.}
Replace the straight root of Definition~\ref{def:family} by the grid of \eqref{eq:grid} with the gates, waypoints and budgets of Appendix~\ref{sec:layouts}. Use the public field $\ell$ with sign changes and the entrance from $c$ of Appendix~\ref{app:layout}. Take $\Delta_i=\sigma L(Z_{\Xi_1}(i),\ldots,Z_{\Xi_d}(i))$ in the fixed ambient basis with the horizons specified above. The room frame changes only the sign of the first axis to match the nominal row direction. The escape axis remains $e_d$. All descendants use straight arrays in their enclosing frames. For each realization $\omega$, Proposition~\ref{prop:realization} gives $F_\omega$ on a neighborhood of $[0,N]^d$ with
\begin{equation}\label{eq:step1-cube}
 \Lip_{[0,N]^d}(\nabla F_\omega)\le M,\qquad
 F_\omega(c)-\inf_{[0,N]^d} F_\omega\le MD,\qquad
 \rho_{F_\omega}(q)\ge c_{\mathrm{res}}\ \text{if}\ \|q-p_J(\omega)\|>MH .
\end{equation}
The last estimate uses the normal cone of $[0,N]^d$. We spell out the boundary argument because a large gradient norm alone does not imply a large residual.

\textbf{Step 2. The boundary residual.}
All modifications lie a fixed fraction of $N$ away from the boundary, so $F_\omega=\ell$ near it. At any boundary point $q$, Lemma~\ref{lem:cube-field} gives a feasible unit direction $u$ satisfying $\ip{\nabla\ell(q)}{u}\le-\delta_0$. Every $\mathsf n\in N_{[0,N]^d}(q)$ satisfies $\ip{\mathsf n}u\le0$, hence
\[
 \norm{-\nabla F_\omega(q)-\mathsf n}\ \ge\ \ip{-\nabla F_\omega(q)-\mathsf n}{u}\ \ge\ -\ip{\nabla F_\omega(q)}{u}\ \ge\ \delta_0 .
\]
Choose $c_{\mathrm{res}}\le\delta_0$. In the interior the normal cone is $\{0\}$, and the estimates of Proposition~\ref{prop:realization} apply directly. The unit ball around $c$ is covered by the \emph{root entrance}, the initial piece of the path from $c$ to the first gate, and there $F_\omega$ equals the descending inner formula. Every point with residual at most $c_{\mathrm{res}}/2$ thus lies in $\Bball(p_J(\omega),MH)$, faces and corners included.

\textbf{Step 3. Verifying the hypotheses of Lemma~\ref{lem:count}.}
At every node choose the breakpoint uniformly among the integers in $[J/8,J/4]$. At the root we need only $J_*\asymp_d J$ and $i<J$. In a child the early breakpoint ensures a long lag to its virtual gate. The retained coefficients and their resampling rule are unchanged, so exchangeability follows as in Section~\ref{sec:space-random}. Set $\mathcal Z_\omega=\{q\in[0,N]^d:\rho_{F_\omega}(q)\le c_{\mathrm{res}}/2\}$. This set is Borel. Indeed, the normal cone is constant on the relative interior of each face of the cube, including the full cube, so the residual is continuous on each of finitely many Borel strata.

We first verify that the cube root satisfies (R1)--(R3).
\begin{itemize}
\item \textbf{(R1)} All horizons are at least one, and their product is $vn^{d-m}=D/L\asymp_dJ$. If $\chi\le n$, the $d-m$ full transverse horizons give $P_\chi\ge\chi^{3(d-m)/4}$. If $\chi>n$, all factors have saturated and $P_\chi=vn^{d-m}$. Hence
\[
 \sum_{\chi=1}^J P_\chi^{-1}
 \le\sum_{\chi\ge1}\chi^{-3(d-m)/4}+\frac{JL}{D}=O_d(1)
\]
since $d-m=\lfloor d/2\rfloor\ge3$. This proves \eqref{eq:lag-sum} also for odd $d$.
\item \textbf{(R2a)} In the signed row frame $P_z=0$ and $(V_1)_z=20L+(\Delta_{i+1}-\Delta_i)_z\ge19L$ by the increment bound. The escape axis is distinct from the row axis. The first half of the reference segment is straight with speed $O_d(L)$ and lies before the first rounded corner. The vertex $V_1$ and the next gate are independent of the child's fresh coefficients given the prefix.
\item \textbf{(R2b)} A link uses at most three grid edges. All intermediate vertices after $P$ carry the same shift $\Delta_{i+1}$. As in the straight case, rounding preserves the convex weights and the lower bound $1/2$ from the midpoint on. The speed is $O_d(L)$ in the edge times of Appendix~\ref{sec:layouts}, with total time $O_d(v)$. A deterministic mesh with spacing comparable to $H/L$, augmented by the midpoint of the first segment and both endpoints, gives $O_d(vL/H)$ balls of radius $O_d(H)$. Their summed volume is $O_d(vLH^{d-1})=O_d(L^{d-1})=O_d(L^dD^{-\nu_d})$ since $v\le\sqrt n=(D/L)^{1/d}\le H$.
\item \textbf{(R3)} Project onto the first $m$ coordinates and divide the last of them by $v$. The nominal edges become edges of a lattice with spacing $1000L$. The locations of the projected pieces are within $100L$ of their nominal vertices or edges, and only $O_d(1)$ such vertices or edges lie within that distance of a fixed projected point (Appendix~\ref{app:layout}).
\end{itemize}
Below the root, Section~\ref{sec:space-realization} verifies (R1)--(R3) for the straight arrays. Apply Lemma~\ref{lem:count} with the hidden sets restricted to $C=[0,N]^d$. The retained gates fix all earlier routing vertices and nominal budgets, and the entrance at $c$ is common. Hence the comparison in Lemma~\ref{lem:hidden} gives (U1). By Step~2, $\mathcal Z_\omega\subseteq C\cap\Bball(p_J(\omega),MH)$, and every breakpoint at the root has $i<J$, giving (U2). Lemma~\ref{lem:risk} gives (U3) with $p=\Lambda^{\ghit}/D$ since intersecting with $C$ can only decrease the hit probability.
By Lemma~\ref{lem:count} with $\theta=2/3$, every algorithm that succeeds with probability at least $2/3$ on every $F_\omega$ satisfies
\[
 \max_\omega\E T_\omega\ge\frac{D}{3\Lambda^{\ghit}}-1 .
\]

\textbf{Step 4. Normalization.}
The target accuracy fixes the side length of the physical cube. Set $N=c_{\mathrm{res}}/(2M\eps)$ and choose $D$ so that the layout of Step~1 has side $N$. From
\[
 N=nL=(D/L)^{2/d}D^k=D^{k+2(1-k)/d}=D^{(d+4)/(2d)}
\]
we get $D=N^{q_d}$. Set $f_\omega(x)=F_\omega(Nx)/(MN^2)$. Then $\Lip_{[0,1]^d}(\nabla f_\omega)\le1$. Theorem~\ref{thm:cube} places no restriction on the range or the gap, so every $f_\omega$ is admissible. The normal cones satisfy $N_{[0,1]^d}(x)=N_{[0,N]^d}(Nx)$ even where faces meet. By homogeneity of distance to a cone,
\[
 \rho_{f_\omega}(x)=\frac{\rho_{F_\omega}(Nx)}{MN},
 \qquad
 \rho_{f_\omega}(\hat x)\le\eps
 \quad\Longleftrightarrow\quad
 \rho_{F_\omega}(N\hat x)\le c_{\mathrm{res}}/2 .
\]
Simulate each query at $x$ by one query at $Nx$, dividing its value by $MN^2$ and its gradient by $MN$. Return $N\hat x$ upon termination. The physical run has the same query count and the same success indicator for every seed. Both therefore remain measurable on each fixed input. By Step~3,
\[
 \RRc(\eps)\ge\frac{D}{3\Lambda^{\ghit}}-1,\qquad D\asymp_dX^{q_d},
 \qquad \Lambda\lesssim_d\log(eX),
\]
that is, $\RRc(\eps)=\widetilde\Omega_d(X^{q_d})$. Together with Section~\ref{sec:upper-cube}, this proves Theorem~\ref{thm:cube} for $d\ge6$.
\end{proof}

\subsection{Deterministic lower bound on the cube (Theorem~\ref{thm:det})}\label{sec:lower-det}
Fix $d\ge6$ throughout this subsection. Appendix~\ref{app:folded} treats the deterministic lower bounds for $3\le d\le5$ separately. The randomized construction on the cube reserves space in advance for the possible locations of future gates. Against a deterministic algorithm we can use that space more efficiently. Once a block of replies has been fixed, the corresponding queries are determined. The adversary can then choose the next part of the path in response to those queries, provided it preserves every value and gradient already returned. We will show that a single admissible function realizes the entire record. This flexibility increases the decrease $D$ that can be hidden in a cube of side $N$ and yields the exponent $p_d$.

Section~\ref{sec:det-game} isolates the argument in a finite game. We construct the root in Section~\ref{sec:det-construction}, prove that the adversary can extend the record by one block in Section~\ref{sec:det-block}, and iterate the extension in Section~\ref{sec:det-proof}. Appendices~\ref{app:adversary} and~\ref{app:det-smooth} establish the geometric and analytic estimates.

\subsubsection{Overview}\label{sec:det-overview}
We first examine how the choice of the route affects the three contributions in Table~\ref{tab:three-ways}.
\begin{itemize}
\item \textbf{The child.} The random child and a coupled completion allow the adversary to fix a block of $\Omega_d(L/\Lambda^{\ghit})$ replies while keeping the exit unobserved. Here $\Lambda=\log(2D)$ and $\ghit>0$ is the fixed exponent in Lemma~\ref{lem:risk}.
\item \textbf{Later rooms.} The adversary places each new room where earlier queries are sparse. It restores the public field near any such queries covered by the room. This allows the nominal path to use one coordinate for detours and the remaining $d-1$ for progress through the grid (Figure~\ref{fig:layouts}, right).
\item \textbf{The current exit.} We still need the probability of hitting the exit at a fixed point to be $O_d(1/L)$. The wider region available for the stop allows a different choice of $L$.
\end{itemize}
The gain requires three additional arguments. We must find an online route, make the new rooms agree with old replies, and use random choices to certify a deterministic extension of the record.

\textbf{Choosing the root scales.} The balance $H^d=L^{d-2}$ in Section~\ref{sec:lower-space} reflects two constraints on the randomized construction for $d\ge6$. We need room for order $L$ possible stops at resolution $H$. To bound the probability of hitting a later room by its volume, we also require the room and its tubes to occupy volume $O_d(L^{d-1})$. Choosing the route online and restoring old replies removes the latter constraint. We can now distribute the stop over a wall of $(d-1)$-dimensional measure $\asymp_d L^{d-1}$. A ball of radius $O_d(H)$ probes a fraction $O_d((H/L)^{d-1})$ of this measure. Balancing this fraction with $1/L$ gives $H^{d-1}=L^{d-2}$. We thus take
\[
 H=\sqrt D,\qquad L=D^{(d-1)/(2(d-2))},\qquad n\asymp(D/L)^{1/(d-1)},\qquad N=10^5nL ,
\]
where $n$ is the number of grid vertices in each coordinate direction. A \emph{stay} occurs when the path pauses at the midpoint of an edge parallel to axis~1 to open a room. We construct $\asymp_d n^{d-1}$ stays and certify $\widetilde\Omega_d(L)$ queries at each. Since $Ln^{d-1}\asymp_d D$ and $N\asymp_d nL$, we have $N\asymp_d D^{(d+1)/(2(d-1))}$. Normalization then gives $D\asymp_d X^{p_d}$.

\textbf{The online path.} Embed $G=\{0,\ldots,n-1\}^d$ with spacing $1000L$. At a vertex $v$ the orientation of an edge parallel to axis~$j$ is
\[
 \varsigma_j(v)e_j,\qquad
 \varsigma_j(v)=(-1)^{\sum_{k>j,\,k\ge3}v_k}.
\]
This sign is the same at both endpoints. Each vertex carries a weight proportional to the number of nearby queries. A vertex of weight at least one is \emph{heavy}, and all others are \emph{light}. We choose the normalization in Section~\ref{sec:det-construction} so that each block increases the total weight by at most a sufficiently small constant $\nu_*>0$. The increase may be distributed arbitrarily.

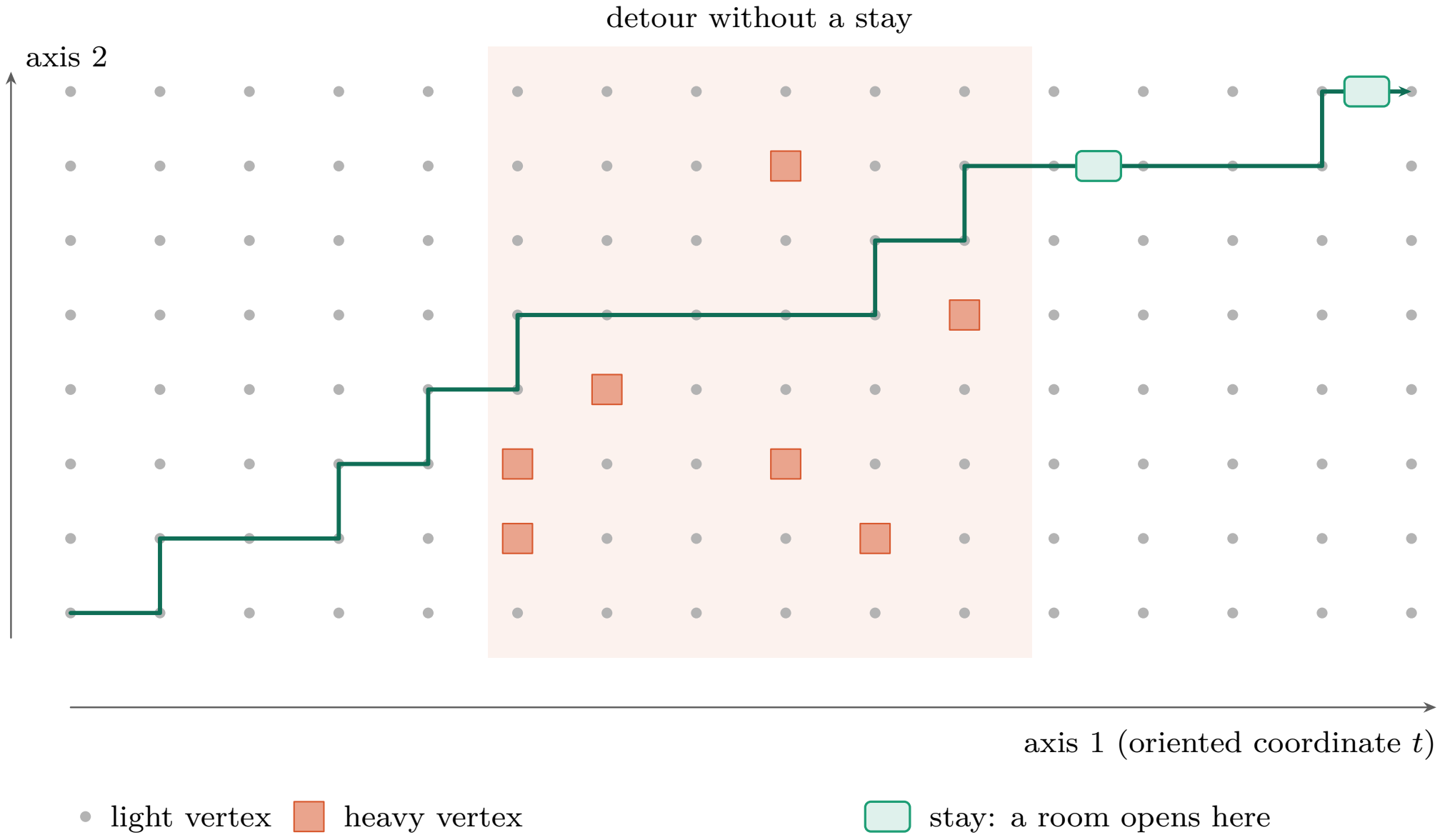
\begin{figure}[htbp]
\centering
\begin{tikzpicture}[svg]
\fill[zcoral!8] (228,52) rectangle (447,298);
  \node[lb,anchor=base] at (337.5,44) {detour without a stay};
 \foreach \t in {0,...,15}{\foreach \y in {0,...,7}{\fill[zgraylt] (60+36*\t,280-30*\y) circle[radius=0.05cm];}}
 \foreach \t/\y in {5/1,5/2,6/3,10/4,8/6,8/2,9/1}
   {\draw[zcoral,fill=zcoral!55,line width=0.4pt] (54+36*\t,274-30*\y) rectangle ++(12,12);}
 \draw[ztealdk,line width=1.1pt,->] (60,280)--(96,280)--(96,250)--(132,250)--(168,250)--(168,220)--(204,220)--(204,190)
   --(240,190)--(240,160)--(276,160)--(312,160)--(348,160)--(384,160)--(384,130)--(420,130)--(420,100)--(456,100)
   --(492,100)--(528,100)--(564,100)--(564,70)--(600,70);
 \foreach \x/\y in {474/100,582/70}
   {\draw[tbox,line width=0.6pt] (\x-9,\y-6) rectangle (\x+9,\y+6);}
 \draw[sar] (60,318)--(610,318);
 \node[lb,anchor=base east] at (610,336) {axis 1 (oriented coordinate $t$)};
 \draw[sar] (36,290)--(36,62);
 \node[lb,anchor=base west] at (42,60) {axis 2};
 \fill[zgraylt] (66,362) circle[radius=0.05cm];
 \node[lb,anchor=base west] at (76,366) {light vertex};
 \draw[zcoral,fill=zcoral!55,line width=0.4pt] (150,356) rectangle ++(12,12);
 \node[lb,anchor=base west] at (170,366) {heavy vertex};
 \draw[tbox,line width=0.6pt] (380,356) rectangle ++(18,12);
 \node[lb,anchor=base west] at (406,366) {stay: a room opens here};
\end{tikzpicture}
\caption{Local geometry of a detour in oriented coordinates. The path takes at most two upward steps after each rightward step. It may cross a column with heavy vertices by passing through light vertices in that column. Stays occur only at horizontal midpoints. Only the local moves and two possible stay locations are shown. The sequence of stays in Lemma~\ref{t3:planar} also depends on the interval weights in \eqref{t3:safe}.}
\label{fig:det-route}
\end{figure}

Lemma~\ref{t3:route} guarantees $\asymp_d n^{d-1}$ stays along a simple oriented path of $O_d(n^{d-1})$ edges. Every new portion of the path uses vertices that are light when chosen. Both endpoints of a stay edge remain light through its update, which allows the adversary to choose the next portion after seeing the block. In two dimensions, each horizontal step is followed by zero, one or two vertical steps, and the path crosses congested columns without stopping (Figure~\ref{fig:det-route}). In higher dimensions we join lower-dimensional paths in successive layers, reversing directions according to the orientation rule. Moving along axis~2 leaves the sign of axis~1 unchanged. This saves a factor of $n$ in the public field estimate and gives $\norm{\ell}_\infty=O_d(Nn^{d-2})=O_d(D)$.

\textbf{Counting stays.} The orientation rule explains the exponent $d-1$. Fix a layer by specifying $(v_3,\ldots,v_d)$. Once the path leaves that layer, it cannot return. Indeed, if it did, let $j\ge3$ be the largest coordinate index changed during the excursion. All higher coordinates would be fixed, so $\varsigma_j$ would be constant. Every change in $v_j$ would then have the same sign, precluding a return. Within a layer the sign of axis~1 is fixed as well. Each layer therefore admits at most $n-1$ horizontal steps and hence at most $n-1$ stays. The upper bound $(n-1)n^{d-2}$ for this orientation matches the order guaranteed by Lemma~\ref{t3:route}.

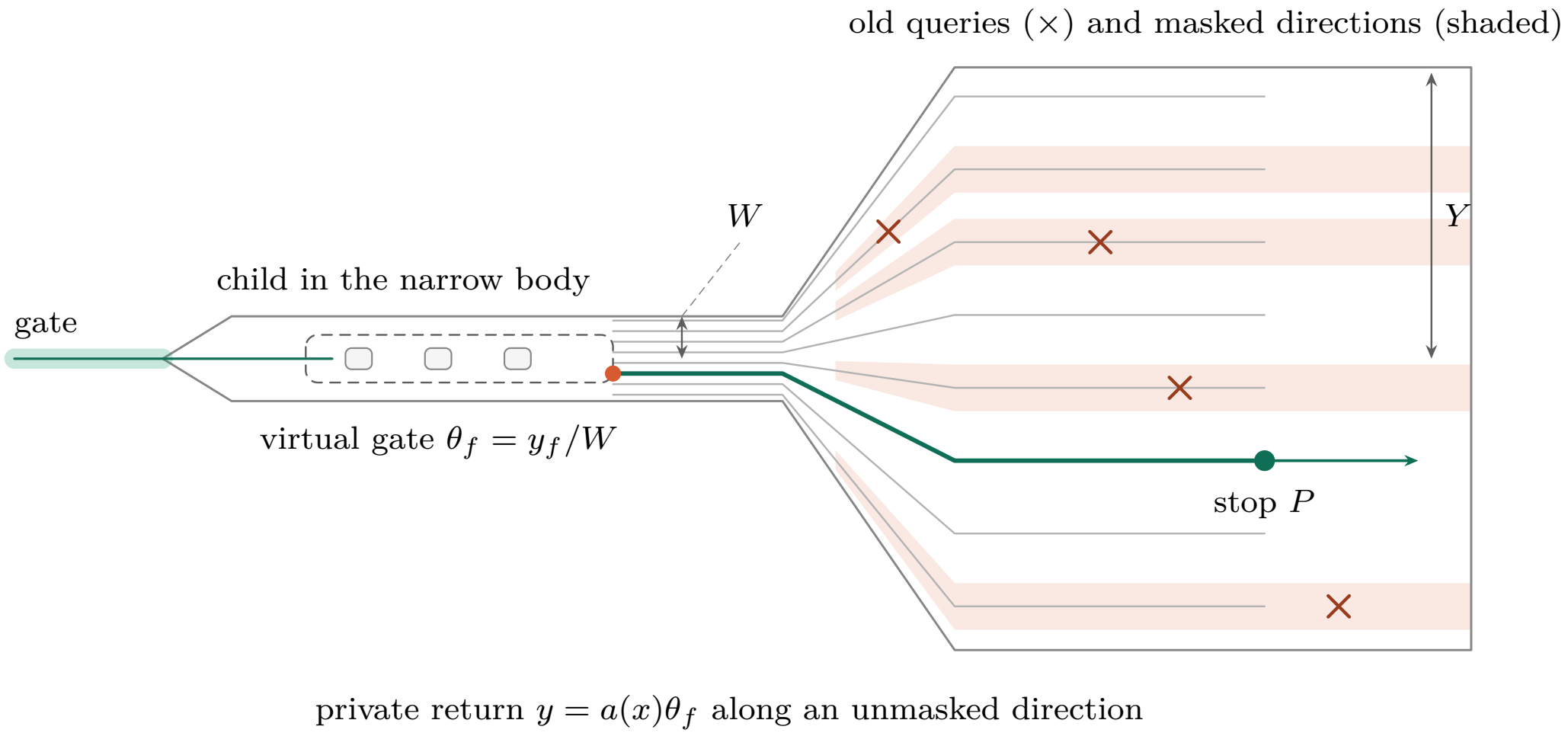
\begin{figure}[htbp]
\centering
\begin{tikzpicture}[svg]
 \foreach \th/\dd in {0.4/0.08,-0.1/0.08,0.65/0.08,-0.85/0.08}{
   \fill[zcoral!14] (340,{200-44.9*(\th+\dd)})--(385,{200-110*(\th+\dd)})--(580,{200-110*(\th+\dd)})
     --(580,{200-110*(\th-\dd)})--(385,{200-110*(\th-\dd)})--(340,{200-44.9*(\th-\dd)})--cycle;}
 \draw[zgray,line width=0.55pt] (86,200)--(112,184)--(320,184)--(385,90)--(580,90)--(580,310)--(385,310)--(320,216)--(112,216)--cycle;
 \draw[tube,line width=5pt] (30,200)--(86,200);
 \draw[cen] (30,200)--(150,200);
 \foreach \th in {-0.85,-0.6,-0.1,0.15,0.4,0.65,0.9}
   {\draw[zgraylt,line width=0.45pt] (256,{200-16*\th})--(320,{200-16*\th})--(385,{200-110*\th})--(502,{200-110*\th});}
 \draw[zgraydk,dash pattern=on 2.5pt off 2pt,line width=0.45pt,rounded corners=3pt] (140,191) rectangle (256,209);
 \foreach \x in {155,185,215} \draw[nbox] (\x,196) rectangle ++(10,8);
 \draw[ztealdk,line width=1.1pt] (256,205.6)--(320,205.6)--(385,238.5)--(502,238.5);
 \fill[zcoral] (256,205.6) circle[radius=0.07cm];
 \fill[ztealdk] (502,238.5) circle[radius=0.09cm];
 \draw[->,ztealdk,line width=0.7pt] (502,238.5)--(560,238.5);
 \foreach \x/\y in {440/156,470/211,360/152,530/293.5}
   {\draw[zcoraldk,line width=0.8pt] (\x-4,\y-4)--(\x+4,\y+4) (\x-4,\y+4)--(\x+4,\y-4);}
 \draw[dar] (282,200)--(282,184);
 \draw[lead] (282,184)--(304,156);
 \node[lb,anchor=base] at (306,150) {$W$};
 \draw[dar] (565,200)--(565,92);
 \node[lb,anchor=base west] at (570,150) {$Y$};
 \node[lb,anchor=base] at (177,174) {child in the narrow body};
 \node[lb,anchor=base east] at (258,234) {virtual gate $\theta_f=y_f/W$};
 \node[lb,anchor=base] at (502,258) {stop $P$};
 \node[lb,anchor=base] at (480,77) {old queries ($\times$) and masked directions (shaded)};
 \node[lb,anchor=base] at (300,336) {private return $y=a(x)\theta_f$ along an unmasked direction};
 \node[lb,anchor=base west] at (30,190) {gate};
\end{tikzpicture}
\caption{A fan-shaped room in the $(x,y)$ projection, with one intermediate coordinate shown. The thin lines represent candidate directions. Each old query excludes a band of directions. If $\theta_f$ lies outside all excluded bands, the private return (thick line) reaches $P$. The arrow shows the projection of the outgoing link, which also rises in the escape coordinate $z$.}
\label{fig:det-fan}
\end{figure}

\textbf{Fan-shaped rooms and masks.} The root uses the room profile of Appendix~\ref{sec:room} with $S=\delta L$, $W=\delta^w H$ and $Y=\eta S$, where $w=(d-2)/(d-1)$ and $\eta$ is a small constant. The child lies in the narrow body of the room. The wider part opens into a fan. The virtual gate of the child selects the angular coordinate $\theta_f=y_f/W$ of the private return $y=a(x)\theta_f$ (Figure~\ref{fig:det-fan}).

Old queries may lie in the fan. To see the limitation of a direct volume argument, consider translating the room over a region of volume $\asymp_d L^d$. To bound the hit probability per old query by $O_d(1/L)$ using the ratio of volumes, we would impose a room volume of $O_d(L^{d-1})$. Combining this constraint with the need to hide the stop leads back to $H^d=L^{d-2}$ at the balance of Section~\ref{sec:space-construction}. Even the optimistic count $D/L\asymp n^d$ at that balance would yield only the exponent $2d(d-2)/(d^2+d-4)<p_d$. This calculation concerns the volume estimate alone.

We keep the entrance and narrow body free of old queries. In the wider part, each old query excludes a thin bundle of directions. A nonnegative \emph{mask} raises the room potential there until the exterior clip reproduces the public field $\ell$ on a neighborhood of the query. We choose a gate translation for which the union $\mathcal B$ of excluded angular neighborhoods is small enough that $\theta_f$ avoids it with high probability. Along each curve with fixed $\theta=y/a(x)$ and fixed $z$, the mask is nondecreasing as $x$ increases. This property gives a common direction of increase for the room potential and the public field on the support of the mask, preventing new approximate stationary points there.

\textbf{Two coupled executions.}
At a fixed gate the adversary compares two provisional inputs. They share a prefix of the child and have separately sampled short departures. Each trial is run from the beginning. All new root translations are sampled from a finite lattice. The straight child already has finite support. Each trial list is therefore a function on a finite set, and the remaining route is chosen only after the lists are fixed. We require the list produced on each input to miss the other input's hidden set. The single-point estimate and exchangeability give a pair satisfying these conditions. Determinism then forces both trials to give the same record. A second test ensures that after this record is fixed, an alternative departure can still be chosen to connect to the next room. Iteration for $T_d\asymp_d n^{d-1}$ stays, each with $b\asymp_d L/\Lambda^{\ghit}$ queries, gives a single final input with a record of length $T_db$.

\textbf{Relation to the upper bound.} On the first cut in Section~\ref{sec:upper-det}, the grid spacing is of order $N^{(d-1)/(d+1)}\asymp_d H$. The grid therefore contains $\asymp_d (N/H)^{d-1}\asymp_d D$ points. This agrees, up to logarithmic factors, with the lower bound $T_db\asymp_d D/\Lambda^{\ghit}$ in \eqref{t3:lower}, for the block length in \eqref{t3:block}. The comparison explains the scales of the two constructions. At resolution $\sqrt D$, one cross section contains a number of cells of the order of the deterministic cost. In Section~\ref{sec:lower-cube} the square root of the number of cells in the entire cube gives the randomized cost. Each comparison uses the value of $D$ for its own construction and suppresses logarithmic factors. The lower bound itself will follow from the block argument, without requiring an algorithm to query any particular cross section.

\FloatBarrier
\subsubsection{The room game in blocks}\label{sec:det-game}
The following finite game isolates two issues. The adversary must commit to a single input after using random choices to select a block of replies, and it must place the next room without changing any of those replies. The proof of Theorem~\ref{thm:det} is independent of this example. Table~\ref{tab:det-map} identifies the corresponding steps in the two arguments.

\textbf{Rules.} Let $\mathcal V$, $\mathcal X$ and $\mathcal K$ be finite sets of \emph{sites}, \emph{cells} and \emph{contents}, respectively. A content $\omega\in\mathcal K$ specifies an answer $\omega(x)$ for each cell $x$ and a nonempty \emph{key set} $\mathrm{Key}(\omega)\subseteq\mathcal X$. An input specifies a path $v_0,\ldots,v_{t-1}$ of distinct sites, $1\le t\le T$, starting at a public site $v_0$. Each site $v_i$ on the path has a content $\omega_i$ and a set of \emph{masked} cells $B_i\subseteq\mathcal X$ disjoint from $\mathrm{Key}(\omega_i)$. The reply to a query $(v,x)$ is defined as follows.
\begin{itemize}
\item If $v$ is not on the path, or if $v=v_i$ and $x\in B_i$, the answer is ``empty''.
\item If $v=v_i$ and $x\notin B_i$, the answer is $i$ and $\omega_i(x)$. If in addition $x\in\mathrm{Key}(\omega_i)$, the answer also reveals $v_{i+1}$ or, for $i=t-1$, says ``terminal reached''.
\end{itemize}
The algorithm succeeds when it receives the terminal reply. The following assumption on a single room is the finite analogue of the hypotheses in Lemma~\ref{lem:count}.
\begin{enumerate}
\item[(B)] A finitely supported triple $(\mathfrak c,\omega,\omega')$ and sets $\mathcal U_{\mathfrak c}(\omega)\subseteq\mathcal X$ have the following properties. The breakpoint $\mathfrak c$ is independent of $\omega$, and the joint law is invariant under exchanging $\omega$ and $\omega'$. For each triple in the support, $\omega(x)=\omega'(x)$ outside $\mathcal U_{\mathfrak c}(\omega)\cup\mathcal U_{\mathfrak c}(\omega')$, and $\mathrm{Key}(\omega)\subseteq\mathcal U_{\mathfrak c}(\omega)$. For every $x$ and every $\omega$ in the support,
\[
 \E_{\mathfrak c}\Pr\{x\in\mathcal U_{\mathfrak c}(\omega')\mid\omega,\mathfrak c\}\le p.
\]
\end{enumerate}
In the simplest example the content is a single key, placed uniformly at random in one of the $|\mathcal X|$ cells. The answer is ``key'' in its cell and ``nothing'' in every other cell. Draw the two keys independently and take a trivial breakpoint, $\mathcal U_{\mathfrak c}(\omega)=\mathrm{Key}(\omega)$ and $p=1/|\mathcal X|$. In the formal proof the content is a random child, and $p=\widetilde O(1/L)$.

\begin{proposition}\label{prop:det-game}
Let (B) hold, let $b=\lfloor1/(8p)\rfloor\ge1$ and let $|\mathcal V|\ge2T$. Then for every deterministic algorithm there is an input on which its first $Tb$ queries do not reach the terminal.
\end{proposition}
Thus each additional block gives a further $\lfloor1/(8p)\rfloor$ queries on the eventual input. We can extend a strategy arbitrarily after it stops, since only a query reaching the terminal counts as success in this game.
\begin{proof}
The adversary constructs the input one block at a time. After $i$ blocks it has a record $\mathcal Q$ of the first $ib$ queries and replies, a path $v_0,\ldots,v_i$, fixed contents at $v_0,\ldots,v_{i-1}$, and masked sets $B_0,\ldots,B_i$. Here $B_i$ consists of all cells queried at $v_i$ in $\mathcal Q$, with $|B_i|\le b$. The content at $v_i$ is still undetermined. We call $\omega$ \emph{valid} if $\mathrm{Key}(\omega)\cap B_i=\varnothing$. Assigning any such content to $v_i$ and ending the path there gives a \emph{provisional input} $F_\omega$. Our invariant is that every valid $F_\omega$ reproduces $\mathcal Q$ through query $ib$. Initially $i=0$ and both $\mathcal Q$ and $B_0$ are empty.

\textbf{Step 1. The two-sided check.} For each valid $\omega$, run the algorithm on $F_\omega$ and let $\mathcal Q_\omega$ consist of queries $ib+1$ through $(i+1)b$. For an invalid $\omega$ take any fixed list of $b$ queries. Draw $(\mathfrak c,\omega,\omega')$ according to (B). Declare a pair unsuitable if either content is invalid or if either list queries a cell at $v_i$ in the other content's hidden set.

For a fixed cell $x$, averaging (B) over $\omega$ gives $\Pr\{x\in\mathrm{Key}(\omega')\}\le\Pr\{x\in\mathcal U_{\mathfrak c}(\omega')\}\le p$. Since $|B_i|\le b$, the probability that $\omega'$ is invalid is at most $bp$. Given $\omega$, the list $\mathcal Q_\omega$ is fixed. Applying (B) to each query at $v_i$ and summing bounds the probability of hitting $\mathcal U_{\mathfrak c}(\omega')$ by $bp$. Exchangeability gives the same two bounds in the reverse direction. The four probabilities sum to at most $4bp\le1/2$. Fix a triple for which none of these events occurs.

\textbf{Step 2. The two runs give the same list.} By the invariant, the first $ib$ queries and answers of both runs are $\mathcal Q$. Suppose they agree up to some step of the next block. Their next query is the same, say $(v,x)$, and it belongs to both $\mathcal Q_\omega$ and $\mathcal Q_{\omega'}$. If $v\ne v_i$ or $x\in B_i$, the two inputs give the same answer. If $v=v_i$ and $x\notin B_i$, then $x\notin\mathcal U_{\mathfrak c}(\omega)\cup\mathcal U_{\mathfrak c}(\omega')$ because the bad events do not occur. By (B) the answers again agree, and $x$ lies in neither key set. By induction $\mathcal Q_\omega=\mathcal Q_{\omega'}$, and all queries of this block at $v_i$ avoid $\mathcal U_{\mathfrak c}(\omega)\supset\mathrm{Key}(\omega)$.

The two lists may each depend strongly on their own content. The two contents can also be correlated through the retained prefix. The cross checks in Step~1 use only the conditional bound in (B). Equality of the lists in Step~2 converts those checks into avoidance of each input's own keys.

\textbf{Step 3. Extending the path.} Fix the content of room $i$ to be $\omega$ and append $\mathcal Q_\omega$ and its replies to $\mathcal Q$. This gives $(i+1)b$ queries. On $F_\omega$ none of them reaches the terminal. Among the first $ib$ queries those at $v_i$ are all masked, and the last $b$ queries avoid the keys. If $i+1=T$, the proposition is proved. Otherwise, fewer than $i+1$ sites have been queried more than $b$ times, and $i+1$ sites are already on the path, together fewer than $2T\le|\mathcal V|$. So we can choose as $v_{i+1}$ a site that is not on the path and has been queried at most $b$ times, and we mask all cells queried there. They form $B_{i+1}$.

We verify the invariant. Compare a new provisional input with $F_\omega$. The two differ in only two places. At $v_{i+1}$, old queries used to receive the answer ``empty'', and now they are masked and still receive ``empty''. At $v_i$, the answer changes only on $\mathrm{Key}(\omega)$, which the record avoids at that site. So the existing $(i+1)b$ queries and answers remain unchanged, for every valid content at $v_{i+1}$.
\end{proof}

\begin{table}[!htb]
\centering\small
\renewcommand{\arraystretch}{1.12}
\begin{tabular}{@{}p{0.38\textwidth}p{0.56\textwidth}@{}}
\toprule
Room game in blocks & Construction for Theorem~\ref{thm:det}\\
\midrule
content $\omega_i$, assumption (B) & random child of height $S=\delta L$, Lemma~\ref{t3:hitlem}\\
choose a lightly queried $v_{i+1}$ & reach the next room along a grid path through light vertices (Lemma~\ref{t3:route})\\
mask previously queried cells & exclude thin bundles of directions in the fan, \eqref{t3:cost}--\eqref{t3:mask}\\
invariant & conditions (Z1)--(Z5) of a state, Definition~\ref{t3:state}\\
two-sided check (Steps 1 and 2) & Steps 1 and 2 of the proof of Lemma~\ref{t3:blocklem}\\
path extension (Step 3) & Steps 3 and 4 of the proof of Lemma~\ref{t3:blocklem}\\
no counterpart & use the local lemma to choose translations so that the connecting tubes avoid all old queries\\
\bottomrule
\end{tabular}
\caption{The room game in blocks and the proof of Theorem~\ref{thm:det}.}
\label{tab:det-map}
\end{table}
\FloatBarrier

\subsubsection{Construction of the root}\label{sec:det-construction}
\textbf{Scales.} We first work in physical units and normalize only at the end. The parameters of the root are
\begin{equation}\label{t3:sc}
 H=\sqrt D,\qquad L=D^{(d-1)/(2(d-2))},\quad
 n=\left\lfloor c_0(D/L)^{1/(d-1)}\right\rfloor,\quad N=10^5nL ,
\end{equation}
where $c_0>0$ is a sufficiently small fixed constant. Put $\Lambda=\log(2D)$. The physical domain is $C_N=[0,N]^d$. A direct computation gives
\begin{equation}\label{t3:bal}
 (H/L)^{d-1}=1/L,\quad Ln^{d-1}\asymp_d D,\quad
 N\asymp_d D^{(d+1)/(2(d-1))}.
\end{equation}
We take $D$ large enough that $S=\delta L\ge D_*$.
Thus every root room has a straight child of height $S$ once it opens.
We set
\begin{equation}\label{t3:sc2}
 w=(d-2)/(d-1),\quad h=\sqrt S,\quad W=S^w=\delta^w H,\quad Y=\eta S ,
\end{equation}
with small constants $\delta,\eta>0$. Since $W\asymp H$ and $Y\asymp S$, the strict separation of the scales of \eqref{eq:scales} by powers no longer holds at the root. The argument of Appendix~\ref{app:analytic} uses only weaker margins, and Appendix~\ref{app:det-smooth} verifies that the root satisfies them. The child uses $k=d/(2(d-2))$, and for $d\ge6$ we have $w-k=(d^2-7d+8)/(2(d-1)(d-2))>0$, so $S^k=o(W)$. Below the root all nodes are the straight arrays of Appendix~\ref{sec:layouts}, with the scales \eqref{eq:scales} at their own heights, so the probability estimates of Section~\ref{sec:space-proof} apply there. All coefficient grids in the children use the common root height $D$ in \eqref{eq:coef-grid}.

\textbf{Grid and weights.} Orient the edges of $G=\{0,\ldots,n-1\}^d$ by \eqref{t3:orient}, and place the vertex $v$ at the point
\[
 g(v)=(0.20N,0.12N,\ldots,0.12N)+1000Lv
\]
of the cube. Take two constants $0<c_{\rm q},c_{\rm b}\le 1$ and set
\begin{equation}\label{t3:block}
 Q_0=c_{\rm q}L/\Lambda^{\ghit},\qquad b=\lfloor c_{\rm b}Q_0\rfloor.
\end{equation}
Each block contains $b$ queries. The weight of $v$ is the number of recorded queries in $\Bball(g(v),4000L)$, counted with multiplicity and divided by $Q_0$. Vertices of weight at least one are heavy and the rest are light. By the grid spacing, a query contributes to at most $C_{\rm grid}$ vertices, with $C_{\rm grid}$ depending only on $d$. A block thus adds total weight at most $C_{\rm grid} b/Q_0\le C_{\rm grid}c_{\rm b}$. Choose $c_{\rm b}$ so that this is at most the constant $\nu_*$ from Lemma~\ref{t3:route}. We choose $c_{\rm q}$ after Lemma~\ref{t3:hitlem}, whose estimates are uniform in both constants. Since $L$ is a positive power of $D$, we have $b\asymp_d L/\Lambda^{\ghit}$ for all sufficiently large $D$.

\textbf{Online path.} Fix a strategy guaranteed by Lemma~\ref{t3:route} for the origin of $G$ with all weights zero. It chooses each new portion of the path after observing the latest weight update. It makes $T_d\asymp_d n^{d-1}$ stays along a simple path of $O_d(n^{d-1})$ edges. Each new portion traverses only vertices that are light when chosen. The two endpoints of every stay edge are light on arrival and remain light after the update. For $0\le i<T_d$, let $g_i$ be the image of the midpoint of the edge of stay $i$. The actual gate is $p_i=g_i+\Delta_i$ with $\norm{\Delta_i}\le\sigma L$ and $\Delta_0=0$. The forward axis is $e=\varsigma_1(v)e_1$ for either endpoint $v$ of this edge, and the escape axis is $e_d$.

\textbf{Public field, links and levels.} The field $\ell$ in \eqref{t3:field} satisfies $\norm{\ell}_\infty=O_d(D)$, $\norm{\nabla\ell}_\infty=o(H)$ and $\Lip(\nabla\ell)=O_d(1)$. Outside the unit ball about the starting point $c$, its residual is bounded below by a positive constant. It satisfies the angle condition \eqref{t3:angle} along every oriented edge and its small perturbations.

The reference curve of a link begins with a \emph{short departure} from the stop $P$ through two auxiliary points to $p_{\rm end}=g_i+120Le+\xi$, where $\xi$ is a fresh translation (Appendix~\ref{t3:geom}). It then follows the grid route to the next gate. For a provisional termination we instead cap the short departure at $p_{\rm end}$. The budget $\bud_{0i}$ accumulated on arrival fixes the reference level $A_i=-M_0D-M_1\bud_{0i}$. A provisional terminal receives level $A_i-M_1L$. Each link uses \eqref{an:link}. Extending the route preserves the levels on all earlier completed links. The link replacing a provisional departure may have a different level throughout, a point we address in Step~4 of Lemma~\ref{t3:blocklem}.

\textbf{Fan-shaped rooms and masks.} Let $\mathcal Q$ contain the queries recorded before the gate $p_i$ opens. For each candidate translation $\Delta_i$, express $\mathcal Q$ in the resulting gate frame. The masking weight $\lambda(q)$ in \eqref{t3:cost} vanishes outside the enlarged envelope. Within it the weight is one at the entrance, throughout the narrow body and wherever $a(x)<K_0H$, for a fixed large $K_0$. Elsewhere it is $(H/a(x))^{d-2}$. We accept a translation only if $\sum_{q\in\mathcal Q}\lambda(q)\le\tau_{\rm m}$ for a constant $0<\tau_{\rm m}<1$ fixed after Lemma~\ref{t3:hitlem}. This excludes every old query from the entrance and narrow body.

Under a uniform lattice translation, \eqref{t3:debt} bounds the expected masking weight of each fixed query by $C/L$. Only $O_d(Q_0)$ queries are close enough to contribute because the stay edge has light endpoints. Markov's inequality bounds the rejection probability by $O_d(Q_0/(\tau_{\rm m}L))=o(1)$, since $\ghit>0$. For an accepted translation we add a nonnegative mask $\mathcal M$ to the unmasked base function $\mathcal C_0$ in \eqref{eq:room-base}, obtaining $\mathcal C$ as in \eqref{an:room}. The broad formula is $s_D(\mathcal C,\ell)$. Appendix~\ref{t3:masksec} establishes the following properties.
\begin{itemize}
\item The broad formula equals $\ell$ in a neighborhood of every old query in the enlarged envelope.
\item The mask preserves the uniform Lipschitz bound on the gradient. On the support of the mask in the room chart the broad formula has gradient norm at least $1/4$.
\item The excluded angular set $\mathcal B$ has a box cover satisfying \eqref{t3:angles}. If the child's virtual gate has $\theta_f=y_f/W\notin\mathcal B$, the mask vanishes near the private return, the short turn and the exit cone.
\end{itemize}

\textbf{Smooth realization.} By Lemma~\ref{t3:assembly} (Appendix~\ref{app:det-smooth}), for every admissible completed path the construction gives a differentiable function $F$ on a neighborhood of the cube satisfying \eqref{t3:valid}. In particular, $\Lip_{C_N}(\nabla F)\le M$, and $\rho_F\ge c_{\mathrm{res}}$ outside the terminal ball $\Bball(p_{\rm end},C_{\rm end}H)$, with a constant $C_{\rm end}$ depending only on $d$. Two realizations have the same values and gradients outside the union of the closed changes of their unshared pieces and the closed envelopes of their unshared rooms.

\subsubsection{Advancing by one block}\label{sec:det-block}
Fix an arbitrary deterministic algorithm $\mathcal A$ on $C_N$ with the exact value and gradient oracle. After it stops, append its output as one additional query, followed by repetitions of a fixed point. We call this the augmented algorithm. A \emph{record} is a finite initial sequence of queries and exact replies. We use the same symbol for its list of locations, counting repetitions in sums and ignoring them in intersections.

\paragraph{Finite sampling with exact replies.}
Fix the entire history at the beginning of a block. We will select a continuation from a finite set of candidates that can depend on this history and thus on $\mathcal A$. The child's coefficients belong to \eqref{eq:coef-grid}. For the short departure, a grid vertex or the target gate, sample each new translation uniformly from
\begin{equation}\label{t3:lattice}
 \mathcal D_L=\mathbb Z^d\cap\Bball(0,\sigma L).
\end{equation}
Only the construction parameters are discretized. Queries may be
arbitrary points of $C_N$ and replies are exact. With the history fixed,
the list produced by $\mathcal A$ on each provisional input is a function on a
finite sample space equipped with its full power set. Every event
defined by these lists is therefore measurable, irrespective of how $\mathcal A$ acts on
histories of real-valued replies. The lattice estimate below controls tube hits, and the
section count in \eqref{t3:debt} controls the masking weight.

We record a bound that covers both stages. Let $U$ be uniform on $\mathcal D_L$. For a fixed vector $v$, a fixed coefficient $\alpha\ge1/4$ and any fixed $A>0$,
\begin{equation}\label{t3:small-ball}
 \sup_{q\in\R^d}\Pr\{\|v+\alpha U-q\|\le AH\}
 \le C_{d,A,\sigma}(H/L)^d.
\end{equation}
Indeed, the preimage is contained in a ball of radius $4AH$. It contains at most $(1+8AH)^d$ lattice points, while the cube of half-side $\sigma L/\sqrt d$ centered at zero gives $|\mathcal D_L|\gtrsim_{d,\sigma}L^d$. This proves the discrete bound since $H\ge1$. The same argument applies conditionally when $v,\alpha$ are fixed by variables independent of $U$.

\textbf{Provisional inputs and hidden sets.} Fix the current gate $p_i$ and its mask. Draw a straight child $\omega_c$ of height $S$ and an independent uniform translation $\xi\in\mathcal D_L$ of the short departure. Write $\omega=(\omega_c,\xi)$. We call $\omega$ \emph{valid} if $\theta_f\notin\mathcal B$. For a valid sample, complete the room, attach the short departure and cap it at $p_{\rm end}$. The resulting \emph{provisional input} $F_\omega$ is a completed function satisfying \eqref{t3:valid}.

Draw a breakpoint $\mathfrak c$ in the child as in Section~\ref{sec:space-hidden}. Retain the prefix, resample the remaining data and draw $\xi'$ independently from the same lattice law to obtain $\omega'=(\omega_c',\xi')$. Both samples use the same previously fixed state. Whether each function reproduces the recorded replies will be proved in Step~2 of Lemma~\ref{t3:blocklem}. The breakpoint is independent of $\omega$ and $(\mathfrak c,\omega,\omega')$ is exchangeable in its last two entries. Define $\mathcal W_{\mathfrak c}(\omega)$ as the union of the following four sets.
\begin{itemize}
\item the child's hidden set $\mathcal U_{\mathfrak c}(\omega_c)$,
\item the closed tube of radius $2C_6h$ around the return graph from the virtual gate to $P$,
\item the closed ball of radius $C_{\rm stop}H$ centered at the stop and containing the turn and the exit cone,
\item the closed tube $\mathcal T(\omega_c,\xi)$ of radius $C_TH$ around the short reference curve, rounded by convolution in unit segment times and extended affinely for this convolution at both ends. This curve starts at $P$ and precedes the insertion of the $O_d(h)$ turn.
Take $C_T$ large enough to include the closed change of the departure, that turn, the cap and the whole terminal ball in \eqref{t3:valid}.
\end{itemize}
Define these geometric sets also on invalid samples, without constructing a provisional function for them. This allows unconditional averaging before checking validity. The last three sets cover the analogue of $\mathsf{Exit}_i$. No later rooms are present. Increase $C_T$ once, if necessary, so that a tube of radius $C_T H$ about any admissible continuation contains its modified region. This choice precedes all sampling and is uniform in link length and levels.

\begin{lemma}\label{t3:hitlem}
Fix any $0<\tau_{\rm m}<1$ and any current mask constructed by \eqref{t3:mask} from a translation satisfying \eqref{t3:accept}. There exist constants $C_{\rm hit},C_{\rm inv}\ge1$ depending only on $d$ for which the following statements hold for all sufficiently large $D$, uniformly in $\tau_{\rm m}$ and the block parameters in \eqref{t3:block}.
\begin{enumerate}
\item[(a)] For each triple $(\mathfrak c,\omega,\omega')$ in the support of the coupling with both samples valid, $F_\omega$ and $F_{\omega'}$ have the same values and gradients outside $\mathcal W_{\mathfrak c}(\omega)\cup\mathcal W_{\mathfrak c}(\omega')$.
\item[(b)] The hit probability satisfies
\begin{equation}\label{t3:hit}
 \sup_{q,\omega}\E_{\mathfrak c}\Pr\bigl\{q\in\mathcal W_{\mathfrak c}(\omega')\mid\omega,\mathfrak c\bigr\}
 \ \le\ C_{\rm hit}\Lambda^{\ghit}/L .
\end{equation}
\item[(c)] Each of $\omega$ and $\omega'$ is invalid with probability at most $C_{\rm inv}\tau_{\rm m}$.
\item[(d)] Every $\mathcal W_{\mathfrak c}(\omega)$ is contained in the ball of radius $4000L$ around the image of either endpoint of the edge of the current stay.
\end{enumerate}
\end{lemma}
\begin{proof}
(a) The two provisional inputs share the previously fixed construction data, including the gate, level, frame, mask and private entrance. Agreement with all past oracle replies will be proved separately when the block is committed. Apply the argument of Lemma~\ref{lem:hidden} to the child with exterior $A_i+x$. The child's hidden sets cover the unshared pieces up to the virtual gate. The last link continues along the return graph from $x_f$ to $0.52S$, including the matching overlap. The closed change there has transverse radius at most $C_6h$, and the private return changes the field only within radius $r_\alpha<C_6h$ by Appendix~\ref{app:constants}. The return tube therefore covers both, including the section at $x_f$. All remaining differences are covered by the two return tubes, stop balls and capped departures. Lemma~\ref{t3:assembly} now gives the claim.

(b) The estimate parallels Lemma~\ref{lem:departure}. We account for the different root scales ($W\asymp H$, $Y\asymp S$) and for the short departure. The transverse position $(y_f',z_f')$ determines the stop and the return graph, apart from the initial abscissa $x_f'$. The breakpoint lies in the first quarter of the top level of the child, and its lag to the end, $\asymp S/S^k$, exceeds the transverse horizon $W/S^k$. By Lemma~\ref{lem:fresh}, each transverse coordinate contains a distinct fresh coefficient with multiplier of magnitude at least $cS^k(W/S^k)=cW$. Conditional on $\omega$ and $\mathfrak c$, the box probability bounds of Lemma~\ref{lem:discrete} for $(y_f',z_f')$ and $y_f'$ therefore have density factors at most $C/W^{d-1}$ and $C/W^{d-2}$, respectively, for sides of length at least one. For a fixed point $q$ we estimate the parts one by one.
\begin{itemize}
\item \textbf{The child.} By Lemma~\ref{lem:risk}, applied to the straight subtree of height $S$ with the same coefficient grid and $\Lambda$, the hit probability averaged over the breakpoint is $O_d(\Lambda^{\ghit}/S)$. The depth estimate applies from this child downwards since $\log S\le\log D$.
\item \textbf{The return.} If $q$ is in the $O_d(h)$ tube, its abscissa is within $O_d(h)$ of a point on the graph. Since $x_f'=0.40S+O_d(S^k)$ and $h=o(S)$, this forces $x_q\ge0.20S$, hence $a(x_q)\ge W$. The slope bound gives $\|a(x_q)y_f'/W-y_q\|_\infty=O_d(h)$. Thus a box centered at $Wy_q/a(x_q)$ with sides $C_d h\ge1$ suffices, regardless of $x_f'$. Writing $P_{\rm ret}$ for this conditional probability, we obtain
\begin{equation}\label{t3:return}
 P_{\rm ret}\le C(h/W)^{d-2}\le C'/L ,
\end{equation}
since $(h/W)^{d-2}=S^{-(d-2)(d-3)/(2(d-1))}$, with $(d-2)(d-3)\ge2(d-1)$ for $d\ge6$.
\item \textbf{The ball around the stop.} The first $d-1$ coordinates of the stop are $(x_*',Yy_f'/W)$, with box bound $C/(SY^{d-2})$. Indeed, keep a fresh coefficient supplied by Lemma~\ref{lem:fresh} in each transverse coordinate and condition on all others. In $x_*'=1.7S+0.4S z_f'/W$ its multiplier has magnitude at least $cS$, and in each coordinate of $Yy_f'/W$ the corresponding lower bound is $cY$. All these magnitudes are $O_d(S)\le D$. Apply Lemma~\ref{lem:discrete} to these scaled coordinates directly, using a box of side $2C_{\rm stop}H\ge1$. The conditional hit probability $P_{\rm stop}$ therefore satisfies
\begin{equation}\label{t3:stop}
  P_{\rm stop}\le CH^{d-1}/(SY^{d-2})\le C'(H/L)^{d-1}=C'/L .
\end{equation}
Here the relation $(H/L)^{d-1}=1/L$ of \eqref{t3:bal} replaces \eqref{eq:volume}.
\item \textbf{The short departure.} Denote the first two vertices by $P'$ and $V'$. On the first half of $P'V'$ the rounded reference curve is affine by the even kernel and affine extension in Appendix~\ref{t3:geom}. Condition on $\xi'$, which fixes $V'$ independently of the resampled child. In the frame of the gate we have $P'_z=0$ and $V'_z\ge19L$. Lemma~\ref{lem:segment} now reduces a hit on this half to a single stop box of side $O_d(H)$. For this box \eqref{t3:stop} applies with an enlarged constant.

For the remaining portion condition instead on the child. Each point is a fixed vector plus $\alpha\xi'$, with $\alpha\ge1/2$. Indeed, the coefficient before rounding is the time on the first unit segment and one thereafter. Averaging leaves the affine part unchanged away from the corner, and all times averaged near the corner are greater than $1/2$. The speed is $O_d(L)$, so a mesh of spacing at most $H/L$ with $O_d(L/H)$ points suffices after increasing the test radius by $O_d(H)$. Summing \eqref{t3:small-ball} over this mesh gives $O_d((H/L)^{d-1})=O_d(1/L)$.
\end{itemize}
Adding the four estimates and using $S=\delta L$ gives \eqref{t3:hit}. Only the child term carries the factor $\Lambda^{\ghit}$.

(c) We use the bound on the \emph{sum} of box volumes in
\eqref{t3:angles}. Under the map $\theta\mapsto W\theta=y_f'$, the
covering box for $\theta\in\Theta_r$ has side
\[
 2C_*HW/r\ \ge\ 2C_*HW/Y\ \asymp_d\ D/L\ \longrightarrow\infty
\]
by \eqref{t3:sc2}. In particular, every side is at least one for
large $D$. Thus the box estimate in (b) applies
to each box separately. Summing and cancelling $W^{d-2}$ gives
\[
\begin{aligned}
 \Pr\{\theta_f'\in\mathcal B\}
 &\le \frac{C}{W^{d-2}}
      \sum_r\sum_{\theta\in\Theta_r}
              \left(\frac{2C_*HW}{r}\right)^{d-2}\\
 &\le C_{\rm inv}\tau_{\rm m}.
\end{aligned}
\]
The bound is uniform in the first realization and the breakpoint. Averaging gives (c) for $\omega'$ and exchangeability gives it for $\omega$.

(d) All these sets lie within distance $1000L$ of the current gate, the current gate differs from the midpoint of its edge by at most $\sigma L$, and the distance from the midpoint to an endpoint is $500L$. So their distance to an endpoint is less than $2000L$, which also leaves room for the widths of the tubes.
\end{proof}
\paragraph{Choosing the constants.}
Fix $\tau_{\rm p}=10^{-3}$ and choose
\[
 0<\tau_{\rm m}\le (16 C_{\rm inv})^{-1},\qquad
 0<c_{\rm q}\le \tau_{\rm p}/(32 C_{\rm hit}).
\]
The first choice bounds the probability of an invalid sample by $1/16$. The second controls both the trial run and the risk of replacing its capped departure. The route needs only a small constant bound on the weight of a block, so \eqref{t3:block} costs no additional power of $\Lambda$.

\begin{figure}[!htb]
\centering
\begin{tikzpicture}[font=\footnotesize,
  box/.style={draw,rounded corners=3pt,align=center,text width=4.2cm,
  minimum height=1.35cm,fill=gray!6},
  arr/.style={-{Stealth[length=2.3mm]},thick}]
\node[box] (a) at (0,0) {record $\mathcal Q_{\mathrm{old}}$ of length $t$\\path and mask through $p_i$};
\node[box] (b) at (4.6,0) {provisional input $F_\omega$\\child $\omega_c$ and capped\\short departure $\xi$};
\node[box] (c) at (9.2,0) {rerun for $B_\omega$ ($b$ queries)\\$\mathcal Q_\omega=\mathcal Q_{\mathrm{old}}\Vert B_\omega$\\($t+b$ points)};
\node[box] (d) at (9.2,-2.3) {couple with $\omega'$\\check both directions\\keep a common record};
\node[box] (e) at (4.6,-2.3) {update weights\\choose next stay and shifts\\using the local lemma};
\node[box] (f) at (0,-2.3) {fix a link avoiding $\mathcal Q$\\construct the next room's\\mask from $\mathcal Q$};
 \draw[arr] (a)--(b); \draw[arr] (b)--(c); \draw[arr] (c)--(d);
 \draw[arr] (d)--(e); \draw[arr] (e)--(f);
 \draw[arr] (f.west) -- ++(-0.4,0) |- (a.west);
 \node[left,align=right] at (-2.75,-1.15) {next block};
\end{tikzpicture}
\caption{One block of the adversary. The symbol $\Vert$ denotes concatenation. The trial lists have length $t+b$. They become an actual common record only after Step~2. At the final stay the proof ends there.}
\label{fig:det-block}
\end{figure}
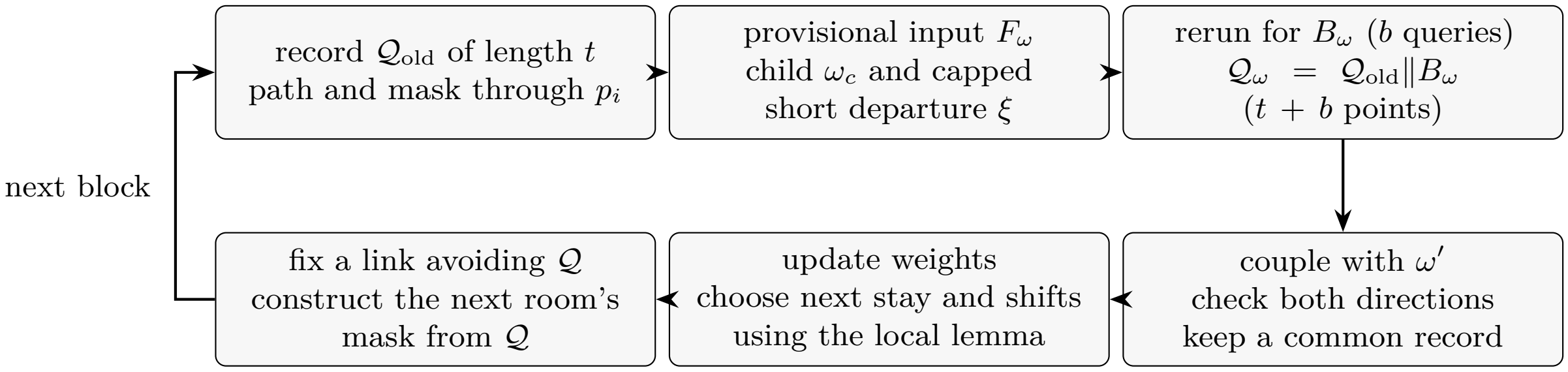

\paragraph{What must survive a block?}
The adversary uses two functions at each stay. A \emph{stopped realization} has only the broad formula in the current room. It certifies all earlier replies and leaves the private path unspecified. At its current gate the value is $A_i+1/2$ and the gradient vanishes by \eqref{an:room}. A \emph{completed realization} fills the room and caps a short departure. For this function, \eqref{t3:valid} rules out small residuals away from the cap. The block lemma first obtains a longer record on such a completion. Unless the stay is the last one, it then replaces the cap by a link and stops at the next room, preserving every value and gradient in the longer record.
\begin{definition}\label{t3:state}
At gate $p_i$ a state consists of a record $\mathcal Q$ of length $ib$, the history of the online route through stay $i$, the fixed gates, levels and links through $p_i$, the completed rooms before $i$, and the current mask. The private child of room $i$ and the subsequent path are undetermined. Write $\mathcal Q^{(j)}$ for the first $jb$ entries, $0\le j\le i$. We require the following invariants.
\begin{enumerate}
\item[(Z1)] The recorded route is exactly the prefix produced by the fixed strategy of Section~\ref{sec:det-construction} from zero weights under the recorded updates. After each stay $j<i$ the increment comes from entries $jb+1,\ldots,(j+1)b$ alone. At arrival at $p_i$ both endpoints of its edge are light for the weights of $\mathcal Q$.
\item[(Z2)] The current translation satisfies \eqref{t3:accept} for $\mathcal Q$ and the current mask is given by \eqref{t3:mask} for this list.
\item[(Z3)] The algorithm selects each recorded location from the preceding replies. The partial function stopped at $p_i$, with the current broad formula and the public field elsewhere outside the fixed pieces, gives the recorded value and gradient at each location.
\item[(Z4)] All fixed pieces satisfy the geometric and level conditions of Appendix~\ref{t3:geom}. For every $j<i$ the translation and mask satisfy (Z2) with $\mathcal Q^{(j)}$, and the chosen child has $\theta_f$ outside the corresponding excluded set. These masks and choices stay fixed when more queries arrive.
\item[(Z5)] The residual computed from each recorded location and gradient is at least $c_{\mathrm{res}}$.
\end{enumerate}
\end{definition}
Start the route of Lemma~\ref{t3:route} with zero weights. At $p_0$ we use $\Delta_0=0$. The empty record passes \eqref{t3:accept} and gives the zero mask. Together with the root entrance this gives the \emph{initial state}. Figure~\ref{fig:det-block} outlines the transition. In passing from a completion back to a stopped realization, (Z5) transfers pointwise through equality of replies. It requires no residual bound at any unqueried point of the stopped realization.

\begin{lemma}\label{t3:blocklem}
Let $D$ be sufficiently large and $0\le i<T_d$. Let a state at $p_i$ be given whose record $\mathcal Q_{\mathrm{old}}$ contains $t=ib$ queries. There exist a valid sample $\omega$ and a record $\mathcal Q$ of length $t+b$ extending $\mathcal Q_{\mathrm{old}}$ such that both of the following hold.
\begin{enumerate}
\item[(a)] $\mathcal Q$ consists of the first $t+b$ queries and answers of the augmented algorithm on the provisional input $F_\omega$, and $\rho_{F_\omega}(q)\ge c_{\mathrm{res}}$ at every point $q$ of $\mathcal Q$.
\item[(b)] If $i+1<T_d$, there is a state at some gate $p_{i+1}$ whose record is $\mathcal Q$.
\end{enumerate}
\end{lemma}

\begin{proof}
\textbf{Step 1. The two-sided check.}
For a valid $\omega$, run the augmented algorithm from the beginning on $F_\omega$ and let $B_\omega$ be the list of locations numbered $t+1$ through $t+b$. For an invalid $\omega$ use any fixed $b$ locations. Form the trial list
\[
 \mathcal Q_\omega=\mathcal Q_{\mathrm{old}}\Vert B_\omega,\qquad
 |\mathcal Q_\omega|=t+b.
\]
The first $t$ locations here come from the old record, with multiplicity. At this point we do not know that the run on $F_\omega$ reproduces them. Given $\omega$, the entire list is fixed before the breakpoint and the resampled data are drawn. By \eqref{eq:coef-grid} and \eqref{t3:lattice} all averages involving such runs are finite sums, regardless of the algorithm's dependence on exact real replies.

For a list of locations $\mathcal Q$ and a child $\omega_c'$ let
$p(\mathcal Q,\omega_c')=\Pr_{\widehat\xi}\{\mathcal Q\cap\mathcal T(\omega_c',\widehat\xi)\ne\varnothing\}$,
where $\widehat\xi$ is a fresh independent uniform draw from $\mathcal D_L$. This is the probability that a short departure chosen afresh after the list has been fixed hits the list. Consider the two bad events
\begin{equation}\label{t3:pair}
 \mathcal Q_\omega\cap\mathcal W_{\mathfrak c}(\omega')\ne\varnothing,
 \qquad p(\mathcal Q_\omega,\omega_c')>\tau_{\rm p}.
\end{equation}
Fix an endpoint of the current stay and restrict the list to its $4000L$ ball. This ball is determined by the state alone. By (Z1) and Lemma~\ref{t3:hitlem}(d), the remaining points cannot contribute and the restricted list has at most $Q_0+b$ entries. Given $\omega$, apply \eqref{t3:hit} to each such point and sum. The first event has probability at most
\[
  \delta_{\rm hit}=C_{\rm hit}(Q_0+b)\Lambda^{\ghit}/L
  \le 2C_{\rm hit}c_{\rm q}\le \tau_{\rm p}/16 .
\]
Replacing $\xi'$ by an independent $\widehat\xi$ leaves its joint law with $(\omega,\mathfrak c,\omega_c')$ unchanged. Since $\mathcal T$ is included in $\mathcal W$, the conditional expectation of $p(\mathcal Q_\omega,\omega_c')$ given $\omega$ is at most $\delta_{\rm hit}$. Markov's inequality bounds the probability of the second event by $\delta_{\rm hit}/\tau_{\rm p}$. By exchangeability these two bounds hold in the reverse direction as well. Including both invalidity events from Lemma~\ref{t3:hitlem}(c), the total failure probability is at most
\[
 2\delta_{\rm hit}(1+\tau_{\rm p}^{-1})+2C_{\rm inv}\tau_{\rm m}
 \le \frac{1+\tau_{\rm p}}8+\frac18<1.
\]
Fix a valid pair and breakpoint that pass all four tests.

\textbf{Step 2. The two runs give the same record.}
First we recover the old record. Its locations occur in both trial lists. The two directions of \eqref{t3:pair} therefore exclude every old point from both hidden sets, including both capped departures. In each run the newly inserted child and private entrance lie in the query-free part of the room by (Z2). The remaining new pieces avoid the old queries by the cross checks. Thus opening the private path preserves the previous replies, including any masked replies in the fan. All previous rooms retain their original masks by (Z4). By (Z3) both functions therefore give every prescribed old answer. Induction on query number, using determinism, now gives the prescribed first $t$ locations as well.

For $t<a\le t+b$, suppose the runs agree through query $a-1$. They choose the same next point $u$, which belongs to both trial lists by the definition of $B_\omega$ and $B_{\omega'}$. The two cross checks exclude $u$ from both hidden sets, so Lemma~\ref{t3:hitlem}(a) gives equal replies. This proves agreement through $t+b$. Write $\mathcal Q$ for the common record. In particular,
\begin{equation}\label{t3:fresh}
 \mathcal Q\cap\mathcal W_{\mathfrak c}(\omega)=\varnothing,\qquad
 p(\mathcal Q,\omega_c)\le\tau_{\rm p}.
\end{equation}
Both relations use the tests with $\mathcal Q_{\omega'}=\mathcal Q$ against $\omega$. The first excludes the terminal ball of the present provisional input, because that ball lies in $\mathcal T(\omega_c,\xi)\subseteq\mathcal W_{\mathfrak c}(\omega)$. Equation~\eqref{t3:valid} gives part~(a). The second controls a \emph{new} departure sampled after the common record has been fixed. It will allow us to replace the provisional cap by a link.

\textbf{Step 3. Choosing the next piece by the local lemma.}
Suppose $i+1<T_d$. Add to the weights exactly the contributions of the last $b$ locations of $\mathcal Q$. The total increment is at most $C_{\rm grid}c_{\rm b}\le\nu_*$. Lemma~\ref{t3:route} keeps the current endpoints light and selects a route to the next stay through light vertices. Fix this route, $\mathcal Q$ and $\omega_c$.

From $\mathcal D_L$ draw independently a new shift $\widehat\xi$ for the short departure, one shift for each newly traversed grid vertex and one for the target gate. Use the gate shift also at its approach point $120L$ before the gate. All tests in this step concern the fixed list $\mathcal Q$. No further run is made on a random continuation.

Let $u_0,\ldots,u_m$ be the nominal vertices from the $120L$ departure point to the new gate, with $u_{-1}$ the preceding $80L$ point. Denote the shift of $u_k$ by $U_k$. Thus $U_{-1}=U_0=\widehat\xi$ and $U_{m-1}=U_m=\Delta_{i+1}$. Number the unit time intervals by $j=0,\ldots,m-1$, starting at $u_0$. For the first interval include also the preceding $10^{-4}$ units of time, since convolution can already change the curve there. In the table a tube hit means intersection with $\mathcal Q$ at radius $C_TH$. Omit nonexistent indices. The last interval uses the affine extension at $u_m$ for rounding.
\begin{center}
\small
\begin{tabular}{@{}p{0.44\linewidth}p{0.29\linewidth}l@{}}
\hline
Bad event & Shifts used & Probability bound\\
\hline
$E_{\rm dep}$: capped short tube hit & $\widehat\xi$ & $\tau_{\rm p}$\\
$E_j$: rounded interval $j$ tube hit & $U_{j-1},U_j,U_{j+1},U_{j+2}$ & $O_d(Q_0/L)$\\
$E_{\rm gate}$: failure of \eqref{t3:accept} & $\Delta_{i+1}$ & $O_d(Q_0/(\tau_{\rm m}L))$\\
\hline
\end{tabular}
\end{center}
The departure bound is exactly \eqref{t3:fresh}. The capped and continued reference curves coincide up to time $-10^{-4}$ relative to the $120L$ vertex. Thus their tubes up to that time and the intervals in the table cover the entire new link, regardless of the new level profile. For the gate bound, only queries in the $4000L$ ball of one chosen target endpoint can contribute for any allowed shift. There are at most $Q_0$ such queries. Apply \eqref{t3:debt} and Markov's inequality with threshold $\tau_{\rm m}$.

To verify the middle row, the kernel in Appendix~\ref{t3:geom} sees only the indicated vertices. At each fixed time the position is a deterministic vector plus a convex combination of their shifts. For times in $[-10^{-4},0]$ the kernel samples only the two segments incident to $u_0$. The extension beyond $u_m$ carries the single shift $U_m$ because $U_{m-1}=U_m$. Thus even at the endpoints the shifts enter with nonnegative weights. After combining occurrences of the same random variable, the coefficients are deterministic, sum to one and include one of size at least $1/4$. At each mesh time choose a largest coefficient before drawing the shifts, then condition on all variables except the associated shift. The same mesh as in Lemma~\ref{t3:hitlem}(b) and \eqref{t3:small-ball} give a bound $C_d(L/H)(H/L)^d=C_d/L$ per query. For each interval choose a light grid endpoint of its nominal edge. The whole rounded tube lies in the $4000L$ ball of this endpoint for every choice of shifts, by the $1000L$ edge length and the offsets in Appendix~\ref{t3:geom}. A union bound over at most $Q_0$ locations proves the row.

Join two events when they share a shift in the table. This is a dependency graph because disjoint families of shifts are independent. A nominal vertex occurs in at most four interval rows. Simplicity of the route makes each ordinary shift occur at just one vertex. A single random variable can translate at most three vertices and can enter at most one further test ($E_{\rm dep}$ or $E_{\rm gate}$). Distinct independent draws count as different variables even if their realized vectors coincide. Thus each shift enters at most $3\cdot4+1=13$ events and the maximum degree is at most $4(13-1)=48$. By \eqref{t3:block}, $Q_0/L=c_{\rm q}\Lambda^{-\ghit}=o(1)$. With $\tau_{\rm m}$ fixed, the last two bounds in the table are therefore at most $\tau_{\rm p}$ for large $D$. Thus the maximum probability $\varrho$ satisfies $49\exp(1)\varrho\le49\exp(1)\tau_{\rm p}<1$, so the symmetric Lov\'asz local lemma gives a choice avoiding all events, uniformly in route length. Fix one such choice.

For completeness, here is the short form of the local lemma used in this step. Put $x=1/49$. Then $\varrho\le x(1-x)^{48}$ because $(1+1/48)^{48}\le\exp(1)$. For any bad event $E$ and set $B$ of other events, write $A_B$ for avoidance of all events in $B$. We claim $\Pr(E\mid A_B)\le x$. Induct on $|B|$, starting with the unconditional bound. The induction hypothesis and the chain rule first give $\Pr(A_B)>0$. Partition $B$ into the neighbors $B_1$ of $E$ and the remaining events $B_0$. Independence from the entire family $B_0$ gives
\[
 \Pr(E\mid A_B)
 \le \frac{\Pr(E\mid A_{B_0})}{\Pr(A_{B_1}\mid A_{B_0})}
 \le \frac{\varrho}{(1-x)^{|B_1|}}\le x .
\]
For the denominator expose the events in $B_1$ successively, using the induction hypothesis at each exposure. An empty product equals one. Multiplying the conditional avoidance probabilities now gives positive probability of avoiding every event.

\textbf{Step 4. Verifying the new state.}
Keep the selected child and its return, connect to $p_{i+1}$ using the translations of Step~3 and construct the new mask from $\mathcal Q$. The route and the acceptance test give (Z1) and (Z2). Write $F^+$ for the resulting partial function stopped at the new room. We compare $F^+$ with $F_\omega$.

The initial part of the return is shared. Its level is measured by arc length from the same virtual gate. Split it in the common straight band $x_*-4h<x<x_*-2h$ as allowed after Lemma~\ref{lem:compare}. Both new cuts and the entire changed part of the private path through the exit cone lie in the stop ball avoided by \eqref{t3:fresh}. Indeed the cuts are within $O_d(h)$ of $P$ and the whole cone is covered by Lemma~\ref{lem:cone}. The old short departure, cap included, is avoided by that same relation. Step~3 keeps all new link tubes away from $\mathcal Q$, including the portion affected by smoothing at $120L$. Excluding the entire changed link is essential because the level can change even along a common center curve.

Let $\mathcal E_{i+1}$ be the closed envelope of the new room in \eqref{an:envelope}. For each recorded point $q$ there are two cases.
\begin{itemize}
\item \emph{Outside $\mathcal E_{i+1}$.} The only unshared room is the new one. Take the union of its envelope, the stop ball and the closed tubes just listed. It covers the unshared pieces of both realizations and misses $q$. Lemma~\ref{t3:assembly} gives equality of both replies there.
\item \emph{Inside $\mathcal E_{i+1}$, including its boundary.} The comparison lemma alone makes no assertion here. The new stay is on a distinct edge. By the separation in Appendix~\ref{t3:geom}, the envelope at its midpoint is disjoint from earlier nonincident pieces. Even for edges sharing a vertex the midpoint is $500L$ from that vertex, while the room and its collars occupy $O_d(S+H)$ around the gate, with $\delta,\sigma$ chosen small. The root entrance reaches only the first horizontal midpoint and also stays clear of the new gate. The old capped departure is avoided as above. Thus $F_\omega=\ell$ near $q$. Now $\mathcal E_{i+1}\subseteq\mathcal E^+$, and acceptance in \eqref{t3:accept} excludes queries in the narrow part and the entrance. At each remaining query \eqref{t3:mask} makes $\mathcal C>\ell+D$ strictly. The broad formula therefore equals $\ell$ on a neighborhood of $q$. The new room has no private pieces yet and the incoming link tube misses $q$. Consequently $F^+=\ell$ near $q$ as well.
\end{itemize}
In both cases
\[
 (F^+(q),\nabla F^+(q))=(F_\omega(q),\nabla F_\omega(q)).
\]
The old and new replies therefore give the same deterministic query sequence, proving (Z3). For (Z4), the newly completed room used the mask of the first $ib$ queries and a valid child. Its new link obeys Appendix~\ref{t3:geom} by the allowed shifts and the prescribed budget, and all earlier pieces remain fixed. Finally the unchanged gradients give (Z5) by part~(a), including the last $b$ entries. This proves part~(b).
\end{proof}

\subsubsection{Proof of the theorem}\label{sec:det-proof}
\begin{proof}[\proofof{the lower bound in Theorem~\ref{thm:det} for $d\ge6$}]
\textbf{Step 1. Induction over the blocks.}
Suppose that $\mathcal A$ returns a point with residual at most $c_{\mathrm{res}}/2$ on every admissible physical input. Starting from the initial state, apply Lemma~\ref{t3:blocklem}(b) $T_d-1$ times. The record at $p_{T_d-1}$ now contains $(T_d-1)b$ queries. Part~(a) of the same lemma gives an input $F$ satisfying \eqref{t3:valid} on which all of the first $T_db$ queries of the augmented algorithm have residual at least $c_{\mathrm{res}}$. If $\mathcal A$ stopped after fewer than $T_db$ queries, its output would be among those locations and could not meet the required threshold. Hence the worst-case query count is at least
\begin{equation}\label{t3:lower}
 T_d b\ \gtrsim_d\ \frac{n^{d-1}L}{\Lambda^{\ghit}}
 \ \asymp_d\ \frac{D}{\Lambda^{\ghit}} .
\end{equation}
The order of choices is important. For each fixed strategy $\mathcal A$, each
application of Lemma~\ref{t3:blocklem} starts from one fixed state and
selects one witness from a finite set. After $T_d$ blocks this gives
a single completed input $F_{\mathcal A}$ on which $\mathcal A$ needs at least $T_db$
queries. We never need a probability law on the set of histories or a
measurable choice of a continuation as a function of the history. The masks
depend on actual real queries, so the argument does not require a
single finite family that works simultaneously for every strategy.

\textbf{Step 2. Normalization.}
Set $D=c_{\rm sc} X^{p_d}$. By \eqref{t3:bal}, $N\le C_dD^{1/p_d}$, so a sufficiently small fixed $c_{\rm sc}>0$ ensures $MN\eps\le c_{\mathrm{res}}/2$ even with the rounding in \eqref{t3:sc}. Define $f(x)=F(Nx)/(MN^2)$ on the unit cube. Then $\Lip(\nabla f)\le1$ and $\rho_f(x)=\rho_F(Nx)/(MN)$, since $N_{\cube}(x)=N_{C_N}(Nx)$ and distance to a cone is positively homogeneous. A physical strategy simulates any deterministic strategy for the unit cube by querying $Nx$, dividing the value by $MN^2$ and the gradient by $MN$. Any output with $\rho_f(x)\le\eps$ gives $\rho_F(Nx)\le c_{\mathrm{res}}/2$. Thus \eqref{t3:lower} gives the lower bound with $\zeta_d=\ghit$. Section~\ref{sec:upper-det} gives the matching exponent $p_d$. This completes the proof of Theorem~\ref{thm:det} for $d\ge6$.
\end{proof}

\FloatBarrier

\begin{remark}\label{rem:constants}
For $d\ge6$ the lower bounds from our construction on both domains use the common factor $\Lambda^{-\ghit}$, where $\Lambda=\log(2D)$ at the root and $\ghit$ is the fixed exponent in Lemma~\ref{lem:risk}. The deterministic root introduces no further power of $\Lambda$. The coefficient grid, lag sum and exit estimates are all uniform in height. For $3\le d\le5$ the contraction in \eqref{eq:rec} removes the remaining loss in the randomized whole-space lower bound for the straight arrays. In every case $D$ is proportional to a fixed power of $X$. The parameters of the construction, such as the deterministic grid spacing $1000L$, $c_{\mathrm{gr}}<4\cdot10^{-5}$, and the constants $\alpha$, $\Upsilon$ and $D_*$ of Appendix~\ref{app:analytic}, are chosen to simplify the proofs. The resulting thresholds for $\eps$ can be very small. For instance, the randomized cube grid needs at least four positions along every axis, that is, $n/v\ge4/c_{\mathrm{gr}}>10^5$. In the deterministic layout for $d=6$ the side of the grid is $n\asymp(D/L)^{1/5}=D^{3/40}$, and the online path lemma requires $n$ to be much larger than $32$.
\end{remark}

\subsection{Why the low-dimensional bounds are stronger}\label{sec:lower-small}
We give the reductions here and prove their two inputs separately in Appendices~\ref{app:folded} and~\ref{app:smallrandom}. In each case $D$ measures the available decrease. A physical cost $D^t$ yields the whole-space exponent $2t$. On the cube, if the side needed is of order $D^b$, the exponent is $t/b$. The difficulty is to control both the cost and the side length at once.

\paragraph{Deterministic strategies.}
In Section~\ref{sec:lower-det} the outer path is chosen online, but each child uses a straight random array. In small dimensions that child does not force enough queries per stay. Appendix~\ref{app:folded} instead folds a new oriented grid into \emph{every} stay. With $m=d-1$ and height exponent $\beta=\beta_d$, choose spacing $L$ and child height $S$ so that
\[
 (L/\sqrt D)^m\asymp S^\beta,\qquad (D/L)S^\beta\asymp D^\beta .
\]
The left side of the first relation measures how many possible transverse exits are distinguishable at tube resolution. Each of the $D/L$ stays can now consume a child's budget. The potential obstruction is that queries made before the stay opened might already reveal most of the child. We shield these queries by a mask on the parent. On the child grid its support is covered by cylinders. A second mask restores the public field along these cylinders, and its support misses the next grid. This last fact prevents a growing list of inherited constraints. The construction retains a fixed fraction of the possible terminal volume at every level.

By \eqref{g:budget} and Appendix~\ref{g:finish}, the cost is at least $\widetilde\Omega_d(D^\beta)$ with side of order $D^{1/2+\beta/m}$. Thus the deterministic exponents in the lower bounds are $2\beta$ and $\beta/(1/2+\beta/m)=\pi_d$. The upper bounds in Sections~\ref{sec:upper-det} and~\ref{sec:upper-space} match these powers for $d=4,5$.

\paragraph{Randomized strategies.}
The adaptive choice above cannot be made separately for each seed. We instead prescribe a finite distribution and use the coupling of Section~\ref{sec:count}. Let $p=\alpha_d$ and let $K$ be the reciprocal probability scale for finding a single exit. Ignoring constant multipliers, the design equations are
\[
 \frac{D}{L}K=D^p,\qquad K=S^p,\qquad
 \frac{L^d}{K}=D^{d/2}K=S^{d/2+2p}.
\]
A later room must occupy at most a $1/K$ fraction of a displacement box of side $L$. Its thickened exit must be large enough to contain $K$ distinguishable stops at resolution $\sqrt D$. The child must fit in the same allowance. These equations lead to $2p^2+p=d/2$. The proof in Appendix~\ref{app:smallrandom} chooses the constants to make the rescaled recursion contract. In dimension three the return has to extend beyond the scale $S$. Keeping the two transverse widths distinct and increasing the smoothing width along the return makes this possible.

Equation~\eqref{h:rec} gives a physical lower bound of order $D^p$. For the cube we need side $N\asymp D^{1/2+2p/d}$. Thus the exponents are $2p$ in the whole space and $p/(1/2+2p/d)=\sigma_d$ on the cube. This completes the remaining lower bounds in Theorems~\ref{thm:cube}, \ref{thm:det} and~\ref{thm:space}.

\section{Concluding remarks}
The query exponent of gradient descent is optimal on $\R^d$ for every fixed $d\ge6$, even for randomized algorithms. Six is the smallest dimension in which randomized algorithms cannot improve the exponent. For deterministic algorithms the quadratic exponent is already optimal in dimension four. On the cube, randomization yields a polynomial improvement in every fixed dimension $d\ge3$.

The four open cases in Table~\ref{tab:summary} concern the size of the savings. In dimension three the lower and upper bounds on deterministic query complexity have exponents $5-\sqrt{17}$ and $1$ on the cube and $(\sqrt{17}-1)/2$ and $2$ on $\R^3$, respectively. The constraint $W^2\lesssim LH$ in \eqref{g:powers} limits the present entrance construction.

On $\R^4$ and $\R^5$ the randomized exponent gaps are less than $0.043$ and $0.102$, respectively. Even after a radial penalty, a region containing the starting sublevel set can be too large for Proposition~\ref{ic:volume}. Closing these gaps would determine the precise exponent of the savings over gradient descent.

Can one remove the logarithmic loss in dimension six? In \eqref{eq:rec} with $a_d=1$, a fixed factor at each of $O_d(\log\log D)$ levels produces a polylogarithmic factor in the final bound. Removing it at $d=6$ would establish the optimality of gradient descent up to constant factors at the threshold itself. A related loss occurs in the deterministic construction in dimensions three through five in \eqref{g:budget}. The recurrence \eqref{h:rec} contracts at the improved randomized exponents $\alpha_d$ in those dimensions.

\paragraph{Further Statement.} This is a preliminary version and the authors are working on a refined version in the meanwhile.

\paragraph{AI Usage.} The construction of the lower bound $d\ge 6$ and the results for $d=3,4,5$ were derived through an iterative process of interaction between the authors and ChatGPT Astra 6.3. The authors verified the proofs and reorganized the structure of the paper. The authors take full responsibility for the paper.

\Needspace{30\baselineskip}

\clearpage
\appendix
\section{Lemmas for the upper bounds}\label{app:upper}
We use the notation of Section~\ref{sec:upper-concepts}. For the grid lemmas, $F$ is differentiable on a neighborhood of $C_N=[0,N]^d$ with $\Lip_{C_N}(\nabla F)\le1$. Recall that $m(G)$ denotes the least value of $F$ among the vertices of a face $G$.

\begin{lemma}\label{lem:projstep}
Let $C$ be closed and convex, let $F$ be differentiable on a neighborhood of
$C$ with $\Lip_C(\nabla F)\le1$, let $x\in C$, $y=\Pi_C(x-\nabla F(x))$ and
$n=x-y-\nabla F(x)$. Then $n\in N_C(y)$ and, for $0\le t\le1$,
\begin{equation}\label{eq:descent}
 F(x+t(y-x))\le F(x)-t(1-t/2)\|x-y\|^2,\qquad
 \rho_F(y)\le\|-\nabla F(y)-n\|\le2\|x-y\|.
\end{equation}
In particular, $F$ is nonincreasing along $[x,y]$ from $x$ to $y$. If $\rho_F(y)>1$, then $F(y)<F(x)-1/8$.
\end{lemma}
\begin{proof}
The projection is characterized by
$\ip{x-\nabla F(x)-y}{z-y}\le0$ for every $z\in C$, that is,
$n\in N_C(y)$. Testing this inclusion against $z=x$ gives
$\|x-y\|^2-\ip{\nabla F(x)}{x-y}\le0$, that is,
$\ip{\nabla F(x)}{y-x}\le-\|x-y\|^2$. By convexity of $C$ and Lipschitz continuity of $\nabla F$, the function $\phi(t)=F(x+t(y-x))$ satisfies
\[
 \phi'(t)\le\ip{\nabla F(x)}{y-x}+t\|x-y\|^2
 \le -(1-t)\|x-y\|^2,\qquad 0\le t\le1.
\]
This proves monotonicity. Integrating from $0$ to $t$ gives the first inequality in \eqref{eq:descent}. Since $n\in
N_C(y)$, the residual satisfies $\rho_F(y)\le\|-\nabla F(y)-n\|=
\|(\nabla F(x)-\nabla F(y))-(x-y)\|\le2\|x-y\|$. If $\rho_F(y)>1$, then $\|x-y\|>1/2$, and $t=1$ gives
$F(y)\le F(x)-\|x-y\|^2/2<F(x)-1/8$.
\end{proof}

\begin{lemma}\label{lem:rounding}
Consider a grid of spacing $h_0$ on $C_N$, let $u\in C_N$, let $G(u)$ be the
smallest face containing $u$, and let $V$ be the randomized rounding of
$u$. Then
\[
 |\E F(V)-F(u)|\le\tfrac12\E\|V-u\|^2\le dh_0^2/8 .
\]
Consequently $m(G(u))\le F(u)+dh_0^2/8$.
\end{lemma}
\begin{proof}
The vertex $V$ lies in $G(u)$, which is contained in a cell, and every cell
is a convex subset of $C_N$. Taylor's formula with the Lipschitz bound, as in
the proof of Lemma~\ref{lem:projstep}, gives
$|F(V)-F(u)-\ip{\nabla F(u)}{V-u}|\le\frac12\|V-u\|^2$. Since $\E V=u$,
taking expectations removes the linear term. Each free coordinate $V_a$
takes two values at distance $h_0$ with mean $u_a$, so its variance is at
most $h_0^2/4$. The other coordinates of $V-u$ vanish. Hence
$\E\|V-u\|^2\le dh_0^2/4$. Finally, $V$ takes values among the vertices of
$G(u)$, so the minimum over these vertices is at most $\E F(V)\le
F(u)+dh_0^2/8$.
\end{proof}

\begin{lemma}\label{lem:rank}
Order $K$ vertices by nondecreasing value of $F$, breaking ties by a fixed enumeration. Draw $k_0\ge1$ vertices independently and uniformly with replacement, and let $x_0$ be the sampled vertex of least rank. The number $Z$ of vertices $v$ with $F(v)<F(x_0)$ satisfies $\E Z\le K/(k_0+1)$.
\end{lemma}
\begin{proof}
Every vertex with a strictly smaller value precedes $x_0$ in the order, so
$Z\le\operatorname{rank}(x_0)-1$. For $1\le j\le K-1$, the event
$\operatorname{rank}(x_0)-1\ge j$ means that no sample has one of the $j$
smallest ranks, and it has probability $(1-j/K)^{k_0}$. Since
$s\mapsto(1-s/K)^{k_0}$ is nonincreasing on $[0,K]$,
\[
 \E Z\le\sum_{j=1}^{K-1}\Big(1-\frac jK\Big)^{k_0}
 \le\int_0^K\Big(1-\frac sK\Big)^{k_0}ds=\frac{K}{k_0+1}.
\]
\end{proof}

We next show that projected descent from a lowest vertex of the explored component stays in the cells incident to that component.

\begin{lemma}\label{lem:basin}
Consider a grid of spacing $h_0$ on $C_N$ with $dh_0^2\le D$. Let $x_0$ be
a vertex, $\theta=F(x_0)-D/2$, and let $v^*$ be a vertex with
$F(v^*)\le F(x_0)-7D/8$. Let $\mathcal K$ be the active component of $v^*$
for the threshold $\theta$, let $u$ be a vertex of $\mathcal K$ of least
value, and let $\Omega$ be the union of the cells that have a vertex in
$\mathcal K$. Then the following hold.
\begin{enumerate}
\item[(a)] Every vertex of every cell of $\Omega$ has value at least
$F(u)$.
\item[(b)] $F\ge F(u)-D/8$ on $\Omega$.
\item[(c)] $F>F(u)+D/4$ at every point of $\Omega$ that lies in the closure
of $C_N\setminus\Omega$.
\item[(d)] If $x\in\Omega$ and $F(x)\le F(u)$, then
$y=\Pi_{C_N}(x-\nabla F(x))\in\Omega$ and $F(y)\le F(x)$.
\end{enumerate}
\end{lemma}
\begin{proof}
(a) Every cell in the defining union of $\Omega$ has a vertex in $\mathcal K$. If a vertex $w$ of this cell satisfied $F(w)<F(u)$, it would be active. It either belongs to $\mathcal K$ already or is adjacent to a vertex of $\mathcal K$. In either case $w\in\mathcal K$, contradicting the choice of $u$.

(b) For $p\in\Omega$, choose a cell in the defining union that contains $p$. Its vertices include every vertex of the smallest face $G(p)$ containing $p$. Part~(a) and Lemma~\ref{lem:rounding} imply
\[
 F(u)\le m(G(p))\le F(p)+dh_0^2/8\le F(p)+D/8.
\]
Thus $F(p)\ge F(u)-D/8$.

(c) Let $p\in\Omega$ lie in the closure of $C_N\setminus\Omega$, and let
$G=G(p)$. Suppose that some vertex $w$ of $G$ is active. Choose a cell
$Q$ in the defining union of $\Omega$ that contains $p$. Then $G$ is a face of $Q$, so $w$ is one of its vertices.
The cell $Q$ also has a vertex in $\mathcal K$, so $w\in\mathcal K$. Every
cell containing $G$ then has the vertex $w\in\mathcal K$ and belongs to
$\Omega$. The cells that contain $p$ are exactly the cells that contain
$G$, and since the finitely many other cells are closed and miss $p$, the
cells containing $p$ cover a neighborhood of $p$ in $C_N$. Thus $\Omega$
contains a neighborhood of $p$ in $C_N$, which contradicts the choice of
$p$. Hence all vertices of $G$ are inactive, so $m(G)>\theta$. By
Lemma~\ref{lem:rounding},
\[
 F(p)\ge m(G)-\frac D8>\theta-\frac D8=F(x_0)-\frac{5D}8
 =\Big(F(x_0)-\frac{7D}8\Big)+\frac D4\ge F(v^*)+\frac D4\ge F(u)+\frac D4,
\]
where the last inequality holds because $v^*\in\mathcal K$.

(d) By Lemma~\ref{lem:projstep}, $F\le F(x)\le F(u)$ on the segment
$[x,y]\subset C_N$. Suppose that $y\notin\Omega$, and let $t^*$ be the
supremum of those $t\in[0,1]$ for which $x+s(y-x)\in\Omega$ for every $0\le s\le t$.
Since $\Omega$ is a finite union of closed cells, it is closed, so the
point $p=x+t^*(y-x)$ belongs to $\Omega$, and $t^*<1$. Points $x+s(y-x)$
outside $\Omega$ with $s\downarrow t^*$ exist by the definition of $t^*$, so $p$ lies in the closure
of $C_N\setminus\Omega$. Then $F(p)>F(u)$ by (c), contradicting $F(p)\le
F(u)$. Hence $y\in\Omega$, and $F(y)\le F(x)$ by Lemma~\ref{lem:projstep}.
\end{proof}

\clearpage
\section{Precise specification of the lower-bound construction}\label{app:spec}
We specify the straight arrays on $\R^d$ for $d\ge3$, the randomized cube layout for $d\ge6$ and the straight arrays inside the deterministic construction. The deterministic cube root uses the layout and masks of Appendices~\ref{app:adversary} and~\ref{app:det-smooth}. The following table gives the principal symbols and points to their definitions.

\begin{center}
\small
\renewcommand{\arraystretch}{1.15}
\begin{tabular}{@{}p{0.235\linewidth}p{0.481\linewidth}p{0.225\linewidth}@{}}
\toprule
Symbols & Meaning and scope & Definition\\
\midrule
$F,f,M,c_{\rm res}$ & Physical and normalized objectives, smoothness bound and residual threshold & \S\ref{sec:space-skeleton}, \eqref{eq:physical}, \eqref{eq:normalize-space}\\
$D_{\rm root},D,D_*,S$ & Root height, node height, recursion cutoff and child scale & \S\ref{sec:space-tube}, \S\ref{app:spec-node}\\
$H,L,B,h,W,Y$ & Tube width, gate spacing scale, transverse extent, child width and extent, and exit width & \eqref{eq:scales}, \eqref{eq:low-scales}, \S\ref{sec:det-construction}\\
$g_i,p_i,\Delta_i$ & Nominal gate, actual gate and displacement $p_i-g_i$ & \eqref{eq:gates}, \eqref{eq:displacement}\\
$\ell,\ell_0,A_i,\bud_{ij}$ & Exterior field, offset, gate reference level and additive budget & \eqref{eq:levels}, \S\ref{sec:layouts}\\
$P,P_0,V_1$ & Stop, end of the short turn and first intermediate vertex of the reference link & \eqref{eq:stop}, \eqref{eq:bend}, \S\ref{app:private}\\
$\mathcal C_0,\mathcal C,\mathcal M$ & Unmasked base, base with mask, and mask (zero outside the deterministic root in Sections~3.2--3.4) & \eqref{eq:room-base}, \S\ref{app:broad}\\
$C_6,\Upsilon,C_{\rm stop}$ & Radius factor for a clipped link, collar length factor and radius factor for the stop ball & \S\ref{app:constants}\\
\midrule
$k,w,\nu_d,a_d$ & Spacing, displacement, exit and rescaled hit exponents & \eqref{eq:node-powers}, \eqref{eq:scales}, \eqref{eq:low-scales}\\
$m_\Xi,P_\chi,\ghit$ & Spread in one coordinate, product across coordinates and fixed logarithmic exponent & \eqref{eq:lag-product}, Lemma~\ref{lem:risk}\\
$\linw,\loutw$ & Weights on the private potential and the exterior field in the two smooth minima & \S\ref{app:smooth-min}, \S\ref{app:wall}\\
$J,J_*,i,\chi$ & Final gate index, count of eligible sites, selected site and lag $s-i$ & \S\ref{sec:space-hidden}\\
$\Xi_j,Z_{\Xi_j},\omega$ & Coordinate horizon, tent process and collection of coefficients & \eqref{eq:displacement}--\eqref{eq:coef-grid}\\
$\mathfrak c,\mathcal U_{\mathfrak c},\Hit_D$ & Address, hidden region and worst average hit probability for a fixed point & \eqref{eq:hidden-decomp}, \eqref{eq:hit-def}\\
$m,n,v$ & Number of ordering axes, size parameter and last-axis multiplier at the randomized cube root & \eqref{eq:grid}\\
\bottomrule
\end{tabular}
\end{center}

\subsection{Public data, nodes and leaves}\label{app:spec-node}
Fix the position and frame of a node. Its \emph{public data} are the nominal layout, exterior field $\ell$, prescribed reference levels and fixed profiles in this frame. These data are independent of the node's own private random choices. The position or level inherited from the parent may depend on choices made in earlier generations. At the root of either randomized construction, $\ell$ is the field of Appendix~\ref{app:layout}. It increases along the regular links and admits a uniform descent direction outside the unit ball about the start. For a child occupying the central strip of room $i$, the exterior field is $A_i+x$ in the room frame. Appendix~\ref{app:analytic} specifies the domains of the local formulas and how they are joined.

A leaf in a straight array satisfies $S<D_*$, hence $D_*\le D<(D_*/\delta)^{1/k}$. Its $L$ is bounded independently of $D_{\rm root}$. Iterating $\log S=k\log D+\log\delta$ gives depth $O_d(\log\log D_{\rm root})$ since $0<k<1$. When used, $\Lambda=\log(2D_{\rm root})$ is the same at all heights. For $d\ge6$ the identities $(d-1)w=d-2$ and $(d-2)k=d/2$ in \eqref{eq:scales} give
\[
\begin{gathered}
 w-k=\frac{d^2-7d+8}{2(d-1)(d-2)}>0,\qquad
 (d-1)(w-k)-(1-k)=\frac{d-6}2,\\
 (d-2)\Bigl(w-\frac12\Bigr)=\frac{(d-2)(d-3)}{2(d-1)} .
\end{gathered}
\]
Thus the first inequality in \eqref{eq:capacity} is tight at $d=6$. The exponent of $1/S$ in its second bound is at least $6/5$, and $S\asymp L$. In dimensions three through five we use \eqref{eq:low-scales} instead. Here $k<w<1$, $(d-1)(w-k)\ge1-k$ and $kw>1/2$, so $L=o(B)$, $(B/L)^{d-1}\ge D/L$ and $H=o(W)$ still hold. For these dimensions we keep the two box volumes in Section~\ref{sec:room} separate. Constants may depend on $d$ and the fixed parameters of the construction.

At a site $i<J$ with its private entrance installed the gate value is $A_i-d_0S$. An unopened room at the deterministic root retains only the broad formula. Its gate has value $A_i+1/2$ and is stationary. The stopped realization certifies past replies. Only completed inputs must satisfy the residual guarantee (Sections~\ref{sec:det-block} and~\ref{app:coverage}).

\subsection{Rooms}\label{sec:room}
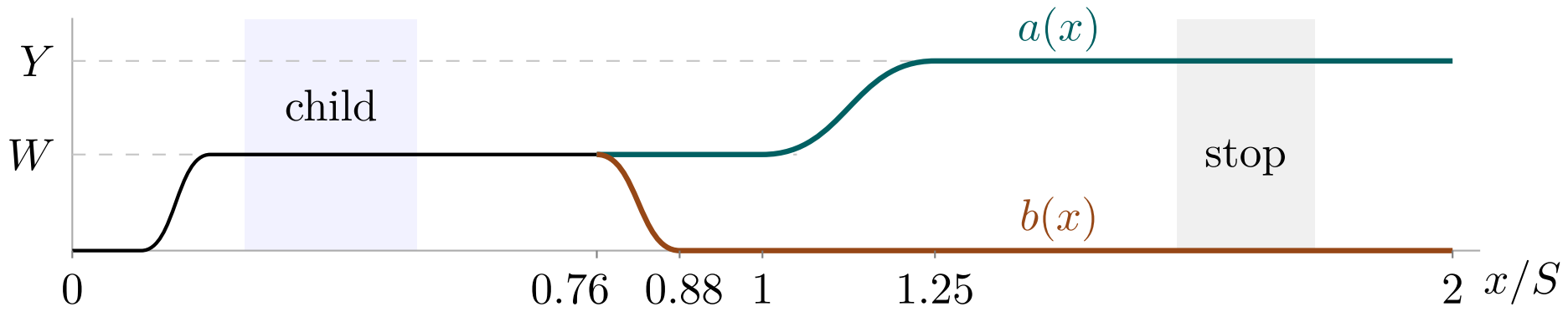
\begin{figure}[htbp]
\centering
\begin{tikzpicture}[x=5.45cm,y=1cm,font=\small]
 \definecolor{sea}{RGB}{0,96,98}
 \definecolor{umber}{RGB}{150,71,22}
 \fill[blue!5] (0.25,0) rectangle (0.50,1.83);
 \fill[black!6] (1.60,0) rectangle (1.80,1.83);
 \draw[gray!65,thin] (0,0)--(2.04,0) (0,0)--(0,1.84);
 \draw[gray!45,thin,dashed] (0,0.76)--(1.05,0.76) (0,1.5)--(2,1.5);
 \draw[black,thick] (0,0)--(0.1,0) ..controls (0.15,0) and (0.15,0.76)..(0.2,0.76)--(0.76,0.76);
 \draw[sea,very thick] (0.76,0.76)--(1,0.76) ..controls (1.12,0.76) and (1.13,1.5)..(1.25,1.5)--(2,1.5);
 \draw[umber,very thick] (0.76,0.76) ..controls (0.82,0.76) and (0.82,0)..(0.88,0)--(2,0);
 \foreach \x in {0,1,1.25,2} {\draw[gray] (\x,0)--(\x,-0.06) node[below,black] {$\x$};}
 \draw[gray] (0.76,0)--(0.76,-0.06) node[below,black,xshift=-6pt] {$0.76$};
 \draw[gray] (0.88,0)--(0.88,-0.06) node[below,black,xshift=1pt] {$0.88$};
 \node[left] at (0,0.76) {$W$}; \node[left] at (0,1.5) {$Y$};
 \node[right] at (2.02,-0.25) {$x/S$};
 \node at (0.375,1.15) {child}; \node at (1.7,0.74) {stop};
 \node[sea] at (1.43,1.75) {$a(x)$}; \node[umber] at (1.43,0.25) {$b(x)$};
\end{tikzpicture}
\caption{Half-widths of a room, with the transverse scale exaggerated. The child array and the possible stop locations are shaded. At the stop the last half-width is zero, so the outgoing link crosses a flat wall.}
\label{fig:room}
\end{figure}

Figure~\ref{fig:room} shows the half-widths $a(x),b(x)$ of the cross section $\mathcal P(x)$ defined in Section~\ref{sec:space-construction}. Each transition rescales a fixed smooth nondecreasing function that is zero before the transition interval and one after it. Both profiles have derivatives of orders $j=1,2,3$ bounded by $O(Y/S^j)$. The profile $b$ reaches zero before $a$ increases from $W$ to $Y$. An $O(H)$ enlargement of the portion $x\le S$ fits inside a box of volume $O_d(SW^{d-1})$, since $H=O_d(W)$. For $x\ge S$ the last half-width vanishes, giving an enlarged volume $O_d(SY^{d-2}H)$. These are the boxes in \eqref{eq:envelope-boxes}. At the deterministic root $W\asymp_d H$ and the same box dimensions apply, but the second volume is larger and calls for the weighted estimate \eqref{t3:debt}. The child occupies the portion of transverse width $2W$. The virtual gate bounds and \eqref{eq:stop} give $1.6S\le x_*\le1.8S$.

\subsection{Layouts, links and levels}\label{sec:layouts}
At a node of either randomized construction, the gates are $p_i=g_i+\Delta_i$ for $0\le i\le J$, where $J\asymp_dD/L$ and $\Delta_0=0$. The sites are precisely $0,\ldots,J-1$. At the root the final gate $p_J$ has no room. The gradient at $p_J$ has norm one by the terminal formula in Appendix~\ref{app:root-cap}. The terminal cap places a stationary point a distance $1/(2\alpha)$ farther along the final tangent. At a nonroot node $p_J$ is a virtual gate, and the path continues into the parent's return.

\paragraph{Straight arrays.}
Below the root, and at the root on $\R^d$, the nominal gates are given by \eqref{eq:gates}. All descendants use the same dimension-dependent powers as a straight array, evaluated at their own heights. Appendix~\ref{app:layout} verifies containment and clearance inside the parent.

\paragraph{Randomized root on the cube.}
Here $N=nL$. Let $m$ be the number of ordering axes and $v$ the spacing multiplier of the last one. Choose
\begin{equation}\label{eq:grid}
 m=\lceil d/2\rceil,\qquad n=(D/L)^{2/d},\qquad v=n^{m-d/2}.
\end{equation}
Set $v_j=1$ for $j<m$ and $v_m=v$. Starting at $(0.20N,0.12N,\ldots,0.12N)$, use spacing $1000v_jL$ on the first $m$ axes and $\lfloor c_{\mathrm{gr}}n/v_j\rfloor$ positions on axis $j$, with $0<c_{\mathrm{gr}}<4\cdot10^{-5}$. Traverse each row along the first axis. At each higher axis stack copies of the preceding order, reversing the second, fourth and all subsequent even-numbered copies. Retain the initial vertex, every strict row-interior vertex and the final vertex as gates. The other row endpoints are waypoints. Only retained gates receive indices $0,\ldots,J$ in this order. Thus $J\asymp_d n^m/v=D/L$. Consecutive gates are joined by at most three grid edges, with first and last edges parallel to the row direction. Section~\ref{sec:lower-cube} explains the choice of $m,n,v$. The deterministic root instead uses the grid of \eqref{t3:sc}.

\paragraph{Geometry of one link.}
Let $e$ be the signed forward direction at site $i$. To reach gate $j=i+1$, start from the stop $P$, pass through $V_1,V_2$ of \eqref{eq:bend}, and follow the subsequent nominal vertices up to $g_j$, translating all of them by $\Delta_j$. We require $\|\Delta_j-\Delta_i\|\le L/10$. The first segment has a unit tangent with uniformly positive projections on $e$ and $e_d$. Give each ordinary segment unit duration and give an edge of length $1000vL$ on axis $m$ duration $v$. Extend both end segments affinely. The \emph{reference link} is the curve obtained by convolution in this deterministic polygon parameter with a fixed nonnegative even kernel of mass one and radius $10^{-4}$. The actual path joins the private return to this curve by a separate turn within $O_d(h)$ of $P$. Affine dependence on displacements is asserted for the reference link at fixed parameter times. The stop ball covers the adjustment. At the root the initial curve joins the starting point $c$ to $p_0$ as specified in Appendix~\ref{app:layout}, with $c=0$ on $\R^d$.

\paragraph{Budgets and levels.}
Assign budget $v_jL$ to a nominal grid edge on axis $j$ and $L$ to an edge of a straight array. The budgets $\bud_{ij}$ add over all traversed edges, including those incident to waypoints, and $\bud_{0J}\le D$. The length of a link \emph{up to its arrival gate} is comparable to its assigned budget. The straight extension beyond a virtual gate belongs to the parent's return for this accounting. Its level continues affinely, as verified in Section~\ref{app:match}. The gate reference levels in \eqref{eq:levels} are public in the local frame. The departure level also depends on the private return in the departing room. Once these data, the arrival gate and the profiles are fixed, the link is independent of the interiors of later rooms.

\subsection{Supplement on random displacements, breakpoints and modified regions}\label{sec:random}
Section~\ref{sec:space-hidden} defines the address and hidden set. Section~\ref{sec:space-random} defines the displacements, retained coefficients and completion. Section~\ref{sec:space-realization} specifies the enclosures. In both randomized lower bounds the law of the full realization is fixed independently of the algorithm.

\paragraph{Displacements.}
At each scale the tent values sum to at most one. Before multiplication by $r$, the interpolated coefficient has slope at most $2/r$ in absolute value. The weights of the scales sum to one, so $Z_\Xi(0)=0$, $|Z_\Xi(i)|\le\Xi$ and $|Z_\Xi(i+1)-Z_\Xi(i)|\le2$. We take independent copies in each coordinate of each node. The horizons are $(1,B/L,\ldots,B/L)$ for straight arrays and $(1,\ldots,1,v,n,\ldots,n)$ for the randomized root on the cube, with $v$ in position $m$. A sufficiently small fixed $\sigma$ ensures the increment bound for \eqref{eq:bend}.

\paragraph{Choice of the breakpoint.}
At every node visited by the breakpoint we choose uniformly from the integers in $[J/8,J/4]$. Their number is a positive fraction of $J$ for sufficiently large $D_*$, so $J_*\asymp_d D/L$ uniformly.

Only coefficients with $ar<J$ are sampled at a node. The product over all nodes of the tree of finite depth is finite. The hidden sets are finite unions of closed enclosures, and for any fixed seed the comparisons in Lemma~\ref{lem:count} are finite sums. Only the success indicator and the query count on each fixed input enter the final integration over the seed.

\paragraph{Convention for modified regions.}
In \eqref{eq:hidden-decomp} use closed enclosures for the modified regions, taking closures also at collar endpoints. The actual modified region in Appendix~\ref{app:analytic} is defined by the closure of disagreement with the background and can be smaller. We may enlarge it for a hit estimate by Table~\ref{tab:atlas}. At a child's virtual gate assign the straight continuation to the parent's return as in Section~\ref{sec:space-realization}. This convention covers the whole overlap. The set $\mathsf{Later}_J$ at the root contains the terminal cap.

\section{Geometry and public fields}\label{app:layout}

We verify the geometry required by Proposition~\ref{prop:realization} and the layout conditions (R2a), (R2b) and (R3) in Section~\ref{sec:space-realization}. A straight array at height $D$ uses \eqref{eq:scales} for $d\ge6$ and \eqref{eq:low-scales} for $3\le d\le5$. The cube layout here is the randomized root in dimension $d\ge6$, with scales \eqref{eq:scales}. All bounds are uniform in the allowed displacements.

We take the displacement constant $\sigma$ sufficiently
small depending on $d$. We can require that the norm of every increment
between successive gates be at most $L/10$ for the displacement process
$\Delta_i$. We take $\delta\le 10^{-3}$ in $S=\delta L$.
In what follows, any fixed enlargement by $O(H)$ can be accommodated
by increasing the common minimum height of the nodes after fixing the
constants in the enlargement.

\paragraph{Straight arrays and containment in the parent.}
Use the coordinate axes of the surrounding room, with forward axis $e$,
or the standard axes with $e=e_1$ at the root in $\R^d$.
The nominal gates are given by \eqref{eq:gates} with $e_1$ replaced by $e$.
The gate $p_i=g_i+\Delta_i$ receives a room for $i<J$. The last
gate $p_J$ carries no room. At a nonroot node it is the virtual gate. We have $\Delta_0=0$, axial displacements bounded by
$\sigma L$, and transverse displacements bounded coordinatewise by
$\sigma B$, where $B=D^w$. The last gate therefore has abscissa
$0.40D+O(L)$. Every gate has transverse maximum norm at most $B/4$.
The rooms, the links between consecutive gates and their $O(H)$
enlargements lie in
\begin{equation}\label{geo:interior}
 0.25D<x<0.45D,\qquad \max\{\norm{y}_\infty,|z|\}<B/2 .
\end{equation}
Indeed, all the offsets from the displaced segments used to form a link
are $O_d(L)$, as are the diameters of the rooms, and
$L=o(B)$, $B=o(D)$. In particular $x$ ranges from $0.30D-O_d(L)$ to $0.40D+O_d(L)$, and the transverse coordinates are bounded by $\sigma B+O_d(L)$. The incoming and outgoing continuations are
straight along $e$ at the first and last gates. The bound \eqref{geo:interior} concerns the array between those gates. The initial approach and the extension beyond a virtual gate are treated separately.

To make the change of scale explicit, write $D_{\rm par}$ and $D_{\rm ch}$ for the heights of a parent and its child. In \eqref{geo:interior} for the child,
\[
 D_{\rm ch}=S_{\rm par},\qquad B_{\rm ch}=W_{\rm par},\qquad H_{\rm ch}=h_{\rm par}.
\]
We now use unadorned symbols for the parent. On $0.25S<x<0.45S$ both half-widths equal $W$. Hence the child array has transverse clearance at least $W/2$, uniformly over its realizations. The approach from the parent axis has tube radius $O(h)=o(H)$ and fits even where the section starts to open. After the virtual gate the continuation in
\eqref{eq:stop} stays within one quarter of each prescribed half-width.
Its slopes are $O_d(Y/S)$ and its second derivatives are
$O_d(Y/S^2)$, by the bounds on the two profiles. It ends at an
abscissa in $[1.6S,1.8S]$, with $z=0$.
In particular, at every fixed multiple of $H$ from the stop the
half-widths are $Y,0$, with clearance at least $Y/2$ from the
lateral sides in $y$ and distance at least $0.1S$ from the front
plane $x=2S$. These properties also hold for the axial stop at a leaf.

\paragraph{Ordering the cube grid.}
We verify the geometric properties of the ordered grid and gates specified in Appendix~\ref{sec:layouts}.
All coordinates after the first $m$ stay fixed at their initial
values in the nominal grid. Since $n/v\in\{n,\sqrt n\}$ tends to infinity,
each axis has at least four positions for sufficiently large
root height.

The last vertex of one copy and the first of the next have identical
lower coordinates. Induction shows that the path visits each vertex
once and that consecutive vertices differ by one grid step on a single
axis. With positions on each axis numbered from zero, the direction of
travel on an edge along axis $j$ is
\begin{equation}\label{geo:sign}
 (-1)^{k_{j+1}+\cdots+k_m}e_j ,
\end{equation}
where $k_a$ is the common index of its endpoints on axis $a>j$.
Indeed, the next stacking operation reverses every edge in exactly
the copies whose new index is odd. In particular, the row direction
changes sign at each switch.

The fraction of the vertices that are not gates is
$O(1/n)$, so
\[
 J\asymp n^m/v=D/L .
\]
Successive retained gates are separated by at most three edges. The first and last edges are row edges. This last property also holds for the chain between any retained gates $g_i,g_j$ with $i<j$.

\paragraph{Length budgets.}
The budgets of Appendix~\ref{sec:layouts} satisfy
$\bud_{ij}\ge L$ for $i<j$ and $\bud_{0J}\le D$.
For a straight array this follows from the definition of $J$.
On the cube, counting all edges first at cost $L$ gives at most
$c_{\mathrm{gr}}^m n^m L/v=c_{\mathrm{gr}}^mD$. The last axis is traversed only between
successive copies of the lower grid, so the additional cost is at most
$(c_{\mathrm{gr}}n/v)vL=c_{\mathrm{gr}}N$, with $N=o(D)$.
This proves the claim upon fixing $c_{\mathrm{gr}}$ sufficiently small.

\paragraph{Departures, bends and straight ends.}
Consider the reference link from $i$ to the next gate $j=i+1$.
Write $e$ for the signed row direction at $i$ or the forward
axis of the straight array, and $e_d$ for the escape axis in
the local frame. The first two intermediate vertices are those
of \eqref{eq:bend}. After them, follow the nominal chain all the way
to $g_j$, using $\Delta_j$ for the translation of every vertex.
Only the stop $P$ at the start of this polygon uses $\Delta_i$.
By \eqref{eq:stop}, the vector $P-p_i$ has forward component at
most $1.8S$, middle components of norm $O_d(Y)=o(L)$ and last
component zero. Therefore the first displacement is
\[
 40Le+20Le_d+(\Delta_j-\Delta_i)-(P-p_i).
\]
It has forward component at least $39L$, last component at least
$19L$, and length at most $46L$. Its unit direction has projections
at least $\kappa=1/3$ on both $e$ and $e_d$. The second
displacement is $40Le-20Le_d$. The remainder of the first grid
edge has length $920L$ in direction $e$, and the other
edges have their full lengths. The bounds on individual segment lengths
are uniform in the number of waypoints the link passes.

Use one unit of parameter time per segment, except for an edge of
pitch $1000vL$ on the last ordered axis, which uses time $v$.
Extend both end segments affinely and convolve in this parameter
with a fixed even, nonnegative smooth kernel of mass one and support
in $[-10^{-4},10^{-4}]$. Write $\bar\Gamma(\tau)$ for the resulting reference curve before reparametrization by arc length. The polygon has speed at most $1000L$,
so the rounding affects only portions within $0.11L$ of each
corner. Indeed, outside the window of radius $10^{-4}$ the convolution reproduces the affine piece. Inside the window, evenness and convexity of absolute value bound the mean absolute parameter offset from the corner by $10^{-4}$, so the averaged point lies within $0.1L$ of that corner. At each bend the incident unit directions have nonnegative
inner product. Projection onto their unit bisector gives speed at
least a fixed multiple of $L$ before and after averaging.
The first three parameter derivatives of the smoothed path are
$O_d(L)$, by convolving the velocity with the kernel and its first
two derivatives. Thus in arc length the curvature and its derivative
are $O_d(1/L)$ and $O_d(1/L^2)$. Up to the arrival gate the parameter duration is
$\bud_{ij}/L+2$ and the length is comparable to $\bud_{ij}$. This excludes the affine continuation beyond a virtual gate.
The first and last straight pieces of $\bar\Gamma$ each have length at least $30L$.
This leaves room for the short turn at the stop and for matching
collars of length $4\Upsilon H$, where $\Upsilon$ is the collar constant
fixed in Appendix~\ref{app:analytic}.

To verify (R2b), fix the data of room $i$ in its gate frame, so $P-p_i$ is fixed. Every subsequent vertex is translated by $\Delta_j$. Before convolution the coefficient of $\Delta_j$ is $\min\{\tau,1\}$, with $\tau=0$ at $P$. For the even smoothing kernel $\varpi$ we therefore have
\[
\begin{aligned}
 \bar\Gamma(\tau)&=b_0(\tau)+(1-\lambda(\tau))\Delta_i+\lambda(\tau)\Delta_j,\\
 \lambda(\tau)&=\int\min\{\tau-u,1\}\,\varpi(u)\,du ,
\end{aligned}
\]
where $b_0(\tau)$ is fixed. The affine extension handles the left endpoint. Evenness gives $\lambda(\tau)=\tau$ on $0\le\tau\le1/2$, and monotonicity gives $1/2\le\lambda(\tau)\le1$ thereafter. On the first half the last coordinate increases at rate at least $19L$, as required in (R2a). The mesh times are chosen before observing the displacements. Fixing arc length instead could make the coefficients depend on them.

\paragraph{Separation and the number of possible hits.}
On the cube consider the contraction
\[
 \pi(q)=(q_1,\ldots,q_{m-1},q_m/v).
\]
The projected nominal edges are edges of a rectangular lattice of
pitch $1000L$. Nonincident edges are at distance at least $1000L$,
since two unit lattice edges with no common endpoint have distance
at least one. Each projected displacement has norm $O_d(\sigma L)$
also in odd dimension, where $v>1$. Each room, its collars
and its $O(H)$ enlargement project within $100L$ of its vertex.
Each portion of the link projects within $100L$ of the corresponding
edge, assigning the two extra bends to the first edge and assigning
a rounded grid corner to either incident edge. These bounds follow
from \eqref{eq:bend}, the rounding radius and $H=o(L)$.
Thus nonincident portions are separated by a fixed multiple of
$L$ in physical space. In a straight array, axial projection gives
the same separation between nonincident portions.

For incident edges there are only two local cases. At a retained
room the incoming straight approaches from behind, and the departure
starts at abscissa at least $1.6S$. After traveling distance $s$
on the first straight from the stop, the last coordinate relative
to the gate is at least $\kappa s$. In this range the room has
last half-width zero. Hence the departing tube leaves the enlarged
room within $O(H)$ of the stop. This remains true with the
$O(h)$ adjustment for the short turn. By the second segment the
forward displacement is already greater than $30L$. At a grid
vertex with no room, the two edges either continue straight or
turn at a right angle, with a common translation. The projection
on their bisector separates parameters on both sides of the bend.
The extra bends near departure have the same local projection
property, and distinct bends are separated along the polygon by
at least $39L$. In particular, points on the same link at distance
$O(H)$ of each other lie on a common local piece with a uniform
forward projection, including the adjoining straight collars.
These are the separation properties needed for the normal coordinates
in Appendix~\ref{app:analytic}.

Fix a query $q$, allowing all displacements to vary. Only $O_d(1)$
nominal edges have distance at most $100L$ from $\pi(q)$, as their
endpoints lie in a ball of radius $1100L$ in the projected
lattice. The corresponding assertion for a straight array follows
by counting axial intervals. Since a link has at most three nominal
edges, only $O_d(1)$ rooms and only $O_d(1)$ starting indices of links
can contribute to a hit.

More generally, on any candidate edge a mesh in reference time with gaps at most $H/(1000L)$ gives a cover
of the enlarged link by $O_d(vL/H)$ balls of radius $O_d(H)$
at deterministic parameter times, taking $v=1$ for straight arrays.
Include $0$ and $1/2$ among the mesh times on the first segment. The initial ball covers the entire short turn by $h=o(H)$. The estimate from the midpoint onward uses only times at least $1/2$.
The total covering volume is $O_d(vLH^{d-1})$. For $d\ge6$, $H^d=L^{d-2}$ by \eqref{eq:scales}, and $v\le H$ since the only nonunit choice is $v=(D/L)^{1/d}$. Thus the total volume is $O_d(L^{d-1})$ for $d\ge6$ in both layouts. In dimensions three through five the straight-array estimate $O_d(LH^{d-1})$ is used directly. The terminal cap at the root requires
only one further ball. All the counts above are uniform over
resamplings of the unfixed data.

\paragraph{Public fields.}
Fix a small constant $\delta_0>0$, independent of the scale
multiplier $\delta$, and put
\[
 \psi(t)=
 \begin{cases}
 t^2/2 & |t|\le1,\\
 |t|-1/2 & |t|\ge1,
 \end{cases}
 \qquad
 R(q)=\psi(q_1-c_1)+\delta_0\sum_{a=2}^d\psi(q_a-c_a).
\]
The derivative of $\psi$ is the projection onto $[-1,1]$.
The function $R$ has its unique critical point at $c$, and
$\norm{\nabla R}\ge\delta_0$ if $\norm{q-c}\ge1$, since
$\sum_a\min\{1,(q_a-c_a)^2\}\ge\min\{1,\norm{q-c}^2\}$.
At the root in $\R^d$ take $c=0$ and $\ell=R$.
The field is nonnegative, has bounded gradient and has
$1$-Lipschitz gradient. For $q_1\ge1$ its gradient is
$e_1+O_d(\delta_0)$. On the local charts of the straight
array and its entrance, $\ell=O_d(D)$, by their location
and \eqref{geo:interior}. The field outside these charts need
not be bounded above. In a nonroot node the public field
is $\ell=\ell_0+x$ in the enclosing frame, where $\ell_0$
is the parent's room level. Thus $|\ell-\ell_0|=O(D)$
on its charts and the gradient is exactly the forward axis.
For both roots take $\ell_0=0$.

On the cube the public field must also supply a feasible descent direction at the boundary.

\begin{lemma}\label{lem:cube-field}
For sufficiently small fixed $\delta_0>0$ the field constructed below is $C^{1,1}$ on a neighborhood of the cube and satisfies \eqref{geo:bounds} on the cube. At every boundary point and throughout the cube outside the unit ball about $c$ there is a feasible unit descent direction of slope at most $-\delta_0$. In the room charts $\nabla\ell=e+O_d(\delta_0)$, and on the inter-room links the uniform angle estimate \eqref{geo:angle} holds.
\end{lemma}
\begin{proof}
\textbf{Sign changes.}
Take $c=(0.06N,0.08N,\ldots,0.08N)$. For $2\le j\le m$, let
$\varsigma_j$ take the constant values $+1,-1,+1,\ldots$ near
successive nominal positions on axis $j$. Interpolate monotonically
in the middle third of each gap, with a fixed rescaled smooth profile
flat at the ends. Continue the first and last plateaus constantly.
Set $G_j(0)=0$, $G_j'=|\varsigma_j'|$. With the supremum taken
on the cube enlarged by one unit in every coordinate, define
\begin{align*}
 \Phi_1(q)&=\psi(q_1-c_1),\qquad E_j=N+\sup|\Phi_j|,\\
 \Phi_j(q)&=\varsigma_j(q_j)\Phi_{j-1}(q)
       +\delta_0\psi(q_j-c_j)+2E_{j-1}G_j(q_j)
       \qquad (2\le j\le m),\\
 \ell(q)&=\Phi_m(q)+\delta_0\sum_{a=m+1}^d\psi(q_a-c_a).
\end{align*}
The first line defines $E_j$ as soon as $\Phi_j$ is known.
Where all the signs are on their initial plateaus we have $\ell=R$.
Otherwise take the largest $j$ that has left its initial plateau.
All higher multipliers are $+1$, and $q_j-c_j>1$. Consequently
\begin{equation}\label{geo:oriented}
 \partial_j\ell=\varsigma_j'\Phi_{j-1}+\delta_0+2E_{j-1}|\varsigma_j'|
 \ge \delta_0+E_{j-1}|\varsigma_j'|.
\end{equation}
Here $-e_j$ is feasible even at a boundary point. In the initial plateaus, where $\ell=R$, the vector $-\nabla R$ points into the cube in every active boundary coordinate. Whenever $\|q-c\|\ge1$, it has norm at least $\delta_0$, so normalizing it gives the desired feasible direction. These cases cover the entire cube outside the unit ball about $c$, including its boundary.

Each flip adds two to $G_j$, and there are $O(n/v_j)$ flips.
Induction gives
\[
 E_j=O_d\left(N\prod_{a=2}^j(n/v_a)\right),\qquad
 E_m=O_d(D),\qquad
 \max_{2\le j\le m}\frac{E_{j-1}}{v_jL}=O_d(D/N).
\]
Indeed $N\prod_{a=2}^m(n/v_a)=L n^m/v=D$, and all factors
$n/v_a$ exceed one. The first and second derivatives of a sign
profile are $O((v_jL)^{-1})$ and $O((v_jL)^{-2})$, respectively.
The same bounds apply to $G_j$ since the sign changes are monotone
and flat at their ends. The gradient estimate follows by differentiation.
For second derivatives, in addition to the preceding Hessian and the
bounded Huber term one incurs at most
\[
 O_d\left(\frac{E_{j-1}}{(v_jL)^2}
       +\frac{\sup\norm{\nabla\Phi_{j-1}}}{v_jL}\right).
\]
The second term controls the mixed derivatives. Equivalently these
are Lipschitz bounds for the first derivatives, valid also at the
kinks of $\psi'$. We obtain
\begin{equation}\label{geo:bounds}
 |\ell|=O_d(D),\qquad
 \norm{\nabla\ell}=O_d(D/N)=o(H),\qquad
 \Lip(\nabla\ell)=O_d(1+D/(NL))=O_d(1),
\end{equation}
using $H=o(L)$ and $N\ge L$.

\paragraph{Angles on rooms and links.}
For each ordering axis $2\le j\le m$ of the randomized cube,
the nearest transition of $\varsigma_j$ is at least $1000v_jL/3$
from a nominal position on that axis. Near a room or a row edge the
offset along this axis, including the departure and its $O(H)$ tube,
is less than $100v_jL$ for large $D$. Thus all the signs are on
their prescribed plateaus. The coordinates $j>m$ enter only through
Huber terms. For every $j\ge2$ the nominal coordinate exceeds $c_j$
by at least $0.04N$, whereas the displacement is $O_d(\sigma N)$
and the remaining offsets are $O_d(L)=o(N)$. Hence $q_j-c_j>1$
there for sufficiently small fixed $\sigma$ and large $D$.
By \eqref{geo:sign} we have $\nabla\ell=e+O_d(\delta_0)$
throughout each room and its collars. This holds along row edges
as well. The forward projections at the two extra bends and the
choice of small $\delta_0$ give a fixed positive angle bound there.

On an edge crossing an ordering axis $2\le j\le m$, all other sign profiles are on
plateaus. The product of the higher signs now equals the direction
sign in \eqref{geo:sign}. The derivative along the oriented edge
is therefore at least $\delta_0+E_{j-1}|\varsigma_j'|$, by the
calculation in \eqref{geo:oriented} before multiplication by the
higher signs. All perpendicular components are $O_d(1)$.
At a rounded grid corner both incident axes are on plateaus and
the two oriented derivatives are at least $\delta_0$. A positive
combination of the two velocities preserves this lower bound upon
normalization. In the straight arrays it suffices to use the forward
projection and the gradient estimates for those arrays. Hence, for
the unit tangent $t$ of any regular inter-gate link and for points $q$
in its normal tube of radius $O(H)$,
\begin{equation}\label{geo:angle}
 \ip{\nabla\ell(q)}{t}\ \gtrsim_d\ \norm{\nabla\ell(q)}
 \ \gtrsim_d\ 1 .
\end{equation}

\end{proof}

\paragraph{The root entrances.}
In $\R^d$ we go straight from $0$ along $e_1$ to $g_0$.
On the cube the initial polygon runs from $c$ to
$(0.12N,0.08N,\ldots,0.08N)$, then to $(0.12N,\ldots,0.12N)$,
then to $g_0$. Parameterize it at unit speed, extend the end
segments and convolve as above with a kernel of radius $10^{-4}N$.
Both corners have orthogonal incident directions, so the curvature
and its arc length derivative are $O_d(1/N)$ and $O_d(1/N^2)$.
The entire entrance has a uniform forward projection onto the
unit vector parallel to $(1,\ldots,1)$. It remains in the first
plateaus, including its $O(H)$ tube. Up to the last straight
piece its first coordinate is less than $0.13N$, whereas the
grid starts at $0.20N$. In the projection used for (R3), the last straight lies on the extension of the first row. Any edge outside this row is at projected distance at least $1000L$ from the extension up to $g_0$. Indeed, the only edge leaving this row starts at its far end, and all subsequent rows are separated from the first by at least one grid spacing in a projected coordinate. The $100L$ perturbation bounds therefore leave clearance of order $L$. The final straight piece approaches
the first room from behind on its own row. All modified regions
on the cube, including the initial and final caps, have distance
at least a fixed positive multiple of $N$ from the physical
boundary, since $c_{\mathrm{gr}}<4\cdot10^{-5}$, the displacements are small and
$H=o(L)=o(N)$.

We give the angle check at the smoothed entrance because some
coordinates start to move only at the first corner. Off the initial
straight, write $\Gamma(s)$ for the curve in arc length from $c$
and $t=\Gamma'(s)$. Every component of $t$ is nonnegative.
For the fixed constant $\eta_0=\delta_0/(4d)$, if $t_a\ge\eta_0$ then
$\Gamma_a(s)-c_a\gtrsim_d N$. Indeed, $s$ is bounded below by
a positive multiple of $N$ and $\norm{\Gamma''}=O_d(1/N)$,
so that $t_a\ge\eta_0/2$ on a preceding interval of length
comparable to $N$. In the entire $O(H)$ tube such a component
therefore has $\partial_a R\ge\delta_0$. The other components
of $t$ have sum at most $d\eta_0$, and $|\partial_a R|\le1$.
It follows that $\ip{\nabla R}{t}\ge\delta_0(1-d\eta_0)-d\eta_0
\ge\delta_0/2$. On the first straight of either entrance the
axial derivative of $R$ is one once $q_1-c_1\ge1$.

Near $c$ use the ray $c+\R_+e_1$. If $\nu$ is the difference
between a point and its projection onto this ray, $r=\norm{\nu}$,
then
\begin{equation}\label{geo:initial}
 \ip{\nabla R(q)}{\nu}\ge\delta_0(r-d/4),
 \qquad \ip{-e_1}{\nu}\ge0 .
\end{equation}
In fact each nonzero component of $\nu$ equals $q_a-c_a$, and
$u\psi'(u)\ge |u|-1/4$. This supplies the estimate at the initial
cap where the public gradient can vanish. Both entrances have room
for a smooth change of the center level on an interior subarc of
length comparable to $N$ on the cube or $D$ in the whole space.
The initial cap and the last straight matching collar can thus
retain their prescribed slopes.

\FloatBarrier

\section{Realizing the path by a smooth potential}\label{app:analytic}

We prove Proposition~\ref{prop:realization} in the physical coordinates of
Appendix~\ref{app:layout}. All changes of frame are Euclidean isometries.
A child of height $S$ occupies part of its parent's domain in the same
units. This convention makes it possible to match both the values and
the gradients of the two potentials on an open overlap.

We divide the path into \emph{pieces}. Each piece has a formula on an open
\emph{chart} and a closed \emph{modified region} outside which the formula
agrees with its background field. Table~\ref{tab:atlas} specifies these
data. Sections~\ref{app:smooth-min}--\ref{app:root-cap} establish uniform
smoothness estimates and locate all possible exceptions to the gradient
lower bound. Section~\ref{app:coverage} verifies compatibility on overlaps
and coverage at the ends of the charts. Lemma~\ref{lem:assembly} then
assembles the potential from the innermost rooms outwards, with the same
constants at every depth. Lemma~\ref{lem:compare} identifies the regions
on which two realizations give identical oracle replies.

The argument covers both scale choices for the straight root on $\R^d$
and the two cube layouts. At the deterministic cube root we take
$D_{\rm root}$ so large that $S_{\rm root}\ge D_*$ and every completed
room has a child. Among the nodes treated in this appendix, only that root uses masks.
We prove the assembly statement conditionally on the scale, field, geometry and mask hypotheses below. Appendix~\ref{app:adversary} supplies the route and mask estimates, and Appendix~\ref{app:det-smooth} checks the hypotheses before applying the assembly statement. The nested construction in Appendix~\ref{app:folded} has its own mask conditions at several heights.

\paragraph{The three functions in a room.}
A query can detect even a constant shift in the potential. We must
therefore locate every change in value as well as exclude unintended
stationary points. For a room at level $A_i$ with exterior field $\ell$,
we construct three functions on its open chart $\Omega_i$.
\begin{enumerate}
\item The base $\mathcal C=\mathcal C_0+\mathcal M$ fixes the shape
of the room. In $\mathcal C_0=A_i+\varphi+V$, the term $\varphi$ controls
the axial slope and $V$ penalizes leaving the cross sections or crossing
the front wall. The optional mask $\mathcal M$ protects earlier queries.
\item The inner function $I_{\mathrm{room}}$ inserts the private path
and, when present, the child. Away from these changes it equals
$\mathcal C$. In the child region the common background is $A_i+x$.
\item The room formula $\Phi_{\mathrm{room}}=s_D(I_{\mathrm{room}},\ell)$
joins the result to $\ell$. It is this formula that the enclosing node
uses.
\end{enumerate}
The induction in Lemma~\ref{lem:assembly} will give
\[
 A_i-K_FS\le I_{\mathrm{room}}\le\mathcal C,\qquad
 \Lip_{\mathrm{loc}}(\nabla\Phi_{\mathrm{room}})\le M_\flat,\qquad
 \norm{\nabla\Phi_{\mathrm{room}}}\ge c_\flat
   \quad\text{in a complete room}.
\]
The middle bound holds on a neighborhood of each point. The first two
bounds also hold in a room stopped before completion. All three
constants are independent of depth. On every child chart,
$I_{\mathrm{room}}\le A_i+x<\ell-D$, so the parent's exterior clip
acts as the identity there. Consequently, the gradient and its local
Lipschitz bound pass from the child to the parent unchanged.

For comparison of two inputs we also record where each formula can
differ from its background. Equality on an open overlap requires the
same level along the curve, even when the two center curves coincide.
Lemma~\ref{lem:compare} uses these facts to obtain identical values
and gradients off the closed regions affected by the unshared pieces.

\subsection{Standing assumptions and order of choices}\label{app:constants}
For each $d$ we choose the constants once, in the order below. The length
of the portion between consecutive gates is at most a fixed multiple of
its budget, uniformly for small $\delta$. We can therefore fix the level
parameters before choosing $\delta$. The continuation beyond a virtual
gate is treated separately in Section~\ref{app:match}.
\begin{center}
\small
\renewcommand{\arraystretch}{1.16}
\begin{tabular}{@{}p{0.29\linewidth}p{0.67\linewidth}@{}}
\toprule
Parameters & Choice and purpose\\
\midrule
Layout and profiles &
Fix the basic spacing $1000L$, $\kappa=1/3$, the grid constants
$c_{\mathrm{gr}},c_0$, the smoothing kernels and the step profiles.
Take $\eta$ small enough for (S2) and the fan in
Appendix~\ref{t3:masksec}.\\
$\delta_0,\sigma$ &
Choose the tilt and then the displacement bound small enough for
the angles and clearances in all three layouts.\\
$K_\ell,c_\angle$ &
Fix the bounds in (X1)--(X3), with $K_\ell\ge1$ and $0<c_\angle\le1$.
For the cube roots bound $|\ell|$ by $K_\ell D$ on the whole cube.\\
$d_0,M_0,M_1,\delta$ &
Set the level margins and the decrease per budget unit in
\eqref{an:levels}. Then choose $\delta$ small enough for the room
clearances and the link budget in Section~\ref{app:match}.\\
$C_6,\eta_1,\kappa_1$ &
Fix the outer radius below and the uniform normal radius factor
and forward projection bound for the turn
(Sections~\ref{app:smooth-min} and~\ref{app:private}).\\
$\gamma,\alpha,\Upsilon$ &
Choose the aperture as in Lemma~\ref{lem:cone}. Choose $\alpha\ge3$
large enough for that lemma and for
$2\sqrt{(C_a+1)/\alpha}<\gamma$, with $C_a$ from
\eqref{an:gap}. Then choose the collar length $\Upsilon$ and set
$\Upsilon_1=9\Upsilon/8$.\\
$C_{\rm stop},C_T,C_E$ &
Set $C_{\rm stop}=8\Upsilon$. For the deterministic root choose the
link tube radius factor $C_T$ and the enlarged envelope factor $C_E$
to include the prescribed collars and changes.\\
$K_0,C_*,K$ &
Take $K_0\ge4(C_E+2)$, then $C_*$ large enough to protect every private
exit chart as in Appendix~\ref{t3:masksec}. Take the mask amplitude
$K>K_\ell+M_0+M_1+1$.\\
$D_*$ &
Increase the minimum height to satisfy the scale inequalities and
all uniform large-height estimates below.\\
\bottomrule
\end{tabular}
\end{center}
Here $K$ denotes the mask amplitude. In Lemmas~\ref{lem:normal}
and~\ref{lem:tube}, $K$ denotes a local derivative bound chosen
independently of the mask. We write $C$ for positive constants depending
only on $d$ and the choices preceding $D_*$. All large-height estimates hold for
$D\ge D_*$ after finitely many increases of this threshold.
The choices are uniform in the realization, layout and depth.

\paragraph{Scales and public data.}
At a node of height $D$ set $S=\delta L$, $H=\sqrt D$ and $h=\sqrt S$.
For its child we thus have $D_{\rm ch}=S$, $H_{\rm ch}=h$ and
$B_{\rm ch}=W$. Throughout a calculation involving both generations,
unsubscripted scales refer to the enclosing node unless specified otherwise.
The estimates below use the following scale conditions.
\begin{enumerate}
\item[(S1)] As $D\to\infty$, we have $h=o(H)$, $H=o(L)$, $H=o(Y)$, $L=o(D)$, $h=o(W)$, $H=O(W)$ and $S^k=o(W)$.
\item[(S2)] $W\le Y\le\eta S$, where $\eta>0$ is a small constant depending only on $d$ with $\sqrt{d-2}\,\eta<0.02$, and the vector $\bar a=(a,\ldots,a,b)$ of half-widths satisfies $\norm{\bar a'}\le1/10$ and $\norm{\bar a''}=O(1/S)$.
\end{enumerate}
For \eqref{eq:scales} these relations follow by comparing exponents
and differentiating the fixed profiles. The same checks hold for the
straight arrays in \eqref{eq:low-scales}. Indeed, $1/2<k<w<1$ gives
$h=o(H)$, $H=o(L)$, $L=o(D)$ and $h,S^k=o(W)$. Since $kw>1/2$ and
$W\le Y=o(S)$, we have $H=o(W)$ and hence $H=o(Y)$. The two derivatives of the vector
of half-widths have norms $O_d(Y/S)$ and $O_d(Y/S^2)$, respectively.
The estimates also apply to leaves, where $S$ is a scale parameter
even though no child is inserted. At the deterministic root, where
$Y=\eta S$, see Appendix~\ref{app:det-smooth}.

A node of height $D\ge D_*$ comes with an exterior field $\ell$ and an
offset $\ell_0$, equal to zero at the root. On the charts and their
matching neighborhoods, we require the following bounds.
\begin{enumerate}
\item[(X1)] $|\ell-\ell_0|\le K_\ell D$.
\item[(X2)] $\norm{\nabla\ell}\le\eta_{\rm ext}(D)H$ with $\eta_{\rm ext}(D)\to0$ as
$D\to\infty$, and $\Lip(\nabla\ell)\le K_\ell$.
\item[(X3)] At a room with forward unit vector $e$ we have
$\norm{\nabla\ell-e}\le\kappa/4$ throughout its chart and collars.
On a link, let $t$ denote the unit tangent at the nearest point of
the regular center curve. Throughout the $O(H)$ tube about this part
of the link we require
\begin{equation}\label{an:angle}
 \ip{\nabla\ell}{t}\ge c_\angle\norm{\nabla\ell},\qquad
 \norm{\nabla\ell}\ge c_\angle .
\end{equation}
\end{enumerate}
The regular part uses interior nearest points. The root entrance and the
terminal cap have separate estimates in Section~\ref{app:root-cap} and
are excluded from the link condition in (X3). For the straight and the
randomized cube roots, the stated bounds follow from
\eqref{geo:interior}, \eqref{geo:bounds} and \eqref{geo:angle} for small
$\delta_0$. In the whole space we only require (X1) near the construction.
For both straight-array scale choices the root has $B=o(D)$ and the
same axial interval in \eqref{geo:interior}. The Huber field has bounded
gradient, and throughout the regular root charts its axial derivative
is one. The transverse gradient has norm at most $\delta_0\sqrt{d-1}$.
The forward projection bound below thus gives \eqref{an:angle} also
for the lower-dimensional arrays.
The exterior of a child is exactly $\ell_0+x$ in the enclosing frame, with
$\ell_0$ equal to the reference level of the enclosing room. Its charts
lie in $0<x<0.52D_{\rm ch}$, giving (X1). The constant gradient $e$
gives (X2) and the room condition in (X3). For the link condition, by
Appendix~\ref{app:layout} the segments of a link in a straight array have
forward projection at least $39/46$, and the tangent of the rounded curve
is a normalized average of two such velocities.

Use the nominal budgets $\bud_{ij}$ of Appendix~\ref{app:layout}, with
$\bud_{ii}=0$. They are additive along the order, $\bud_{ij}\ge L$ for
$i<j$, and $\bud_{0J}\le D$. For $j=i+1$ the length charged to
$\bud_{ij}$ is the length from the departure section to the arrival
section, including any intervening waypoints. At a virtual gate the
charge ends at the gate itself. The charged length is comparable to
$\bud_{ij}$. At the deterministic root the last, provisional or final,
departure is charged to its separate budget $L$. Prescribe all reference
levels, including the one at a virtual gate, by
\begin{equation}\label{an:levels}
 A_i=\ell_0-M_0D-M_1\bud_{0i}.
\end{equation}
Choose $d_0>K_\ell+10$, $M_0>d_0+10$ and $M_1>10$ greater than ten
times a uniform upper bound on the ratio of charged length to budget.
For this upper bound one can include the full uncut link from stop to
gate and an additional $L$ for the short turn. This avoids any dependence
on the later choice of collar length. Require also
$\delta(M_0+M_1+d_0+5)<1/4$ when choosing $\delta$.
By (X1) and the bound on the total budget,
\begin{equation}\label{an:depth}
 4D\le\ell-A_i\le(K_\ell+M_0+M_1)D
\end{equation}
on the local charts. These reference levels are available before specifying any
private path. The offset for the child in room $i$ is $A_i$. We fix
\[
 C_6\ge 2+\sqrt{3(K_\ell+M_0+M_1+2)} .
\]

\subsection{Smooth minimum and normal coordinates}\label{app:smooth-min}
The differentiable minimum from Section~\ref{sec:space-tube} admits the
representation
\[
 s_a(u,v)=\frac1{2a}\int_{-a}^{a}\min(u,v+\xi)\,d\xi
 \ \ge\ \min(u,v-a).
\]
We also use it for $C^{1,1}$ inputs $u,v$ with a positive,
spatially varying $C^{1,1}$ width $a$. Writing
$\linw=\max(0,\min(1,(a+v-u)/(2a)))$, differentiation gives
\begin{equation}\label{an:minimum}
 \nabla s_a=\linw\nabla u+(1-\linw)\nabla v
                   -\linw(1-\linw)\nabla a .
\end{equation}
Here $\linw$ is the weight of the first argument. We use it for the inner minimum. For the exterior clip, $\loutw$ denotes the weight of the second argument $\ell$ in that separate operation. Almost
everywhere the Hessian is the sum of
$\linw\nabla^2u+(1-\linw)\nabla^2v-\linw(1-\linw)\nabla^2a$
and a remainder. In the open band $|u-v|<a$ the remainder is exactly
\[
 -\frac{\xi\xi^{\mathsf T}}{2a},\qquad
 \xi=\nabla u-\nabla v-(1-2\linw)\nabla a ,
\]
since $\nabla\linw=-\xi/(2a)$ there. Thus its norm is at most
$(\|\nabla u-\nabla v\|^2+\|\nabla a\|^2)/a$.
Off the open band the remainder vanishes wherever $\linw$ is
differentiable, since there $\linw$ attains an extremal value.
We call $s_D(\cdot,\ell)$ the \emph{exterior clip}. The weights in
\eqref{an:minimum} are locally Lipschitz. A uniform almost-everywhere
Hessian bound on a ball gives the same Lipschitz bound for the gradient
on smaller balls, by mollification and passage to the limit. This
argument covers both edges of the band.
\paragraph{Curve coordinates.}
In this appendix $s$ is an arc-length coordinate of the nearest point
on a specified curve. We state its origin at each change of curve.
The deterministic times used to round and cover the reference polygons
are separate parameters and need not be proportional to arc length.
\begin{lemma}\label{lem:normal}
Let $\Gamma$ be a unit-speed $C^3$ arc on a compact interval with $\norm{\Gamma''}\le K/b_1$, $\norm{\Gamma'''}\le K/b_1^2$ and tangent projection at least $c>0$ on a fixed axis. For some $\eta_1=\eta_1(K,c)>0$, every point at distance $r<\eta_1b_1$ has a unique nearest point (foot) on the arc. Its parameter is locally $2$-Lipschitz, $r^2$ has a locally Lipschitz gradient with a uniform constant, and \eqref{an:normal} holds at interior feet.
\end{lemma}
\begin{proof}
Existence follows from compactness, or from the projection bound for an
arc extended by a ray. If $s,s'$ both minimize the distance from $q$, then
$c|s-s'|\le2r$. For each parameter $a$ between them,
$\|q-\Gamma(a)\|\le(1+2/c)\eta_1 b_1$. Choose $\eta_1$ small enough that
$K(1+2/c)\eta_1<1/3$. On this interval the function
$g_q(a)=\|q-\Gamma(a)\|^2/2$ satisfies
\[
 g_q''(a)=1-\ip{\Gamma''(a)}{q-\Gamma(a)}\ge 2/3.
\]
Strict convexity gives uniqueness, also at an endpoint. More generally,
if $\|q-\Gamma(s)\|<\eta_1 b_1$ and $s$ is an interior parameter with
$g'_q(s)=0$, then it is the foot. Indeed, the same distance and
convexity estimates apply between $s$ and any minimizer.
For nearby
$q,q'$ with respective feet $s,s'$, the same argument applies because
$c|s-s'|\le 2\eta_1 b_1+\|q-q'\|$ and the choice above is strict.
The two minimizing inequalities give
$g'_q(s)(s'-s)\ge0$ and $g'_{q'}(s')(s-s')\ge0$. Hence
\[
 \tfrac23|s'-s|^2
 \le (g'_q(s')-g'_q(s))(s'-s)
 \le \|q-q'\|\,|s'-s|,
\]
which implies the claimed local Lipschitz estimate.

Write $t=\Gamma'(s)$ and $\nu=q-\Gamma(s)$. Comparison with the
old foot and then the new foot gives $\nabla r^2=2\nu$, including
at an endpoint. In the interior, differentiation of
$\ip{t}{\nu}=0$ gives
\begin{equation}\label{an:normal}
 \nabla s=\frac{t}{1-\ip{\Gamma''}{\nu}},
 \qquad \norm{\nabla^2s}=O(1/b_1).
\end{equation}
The formula $\nabla r^2=2(q-\Gamma(s))$ gives a local Lipschitz constant of at most six for $\nabla r^2$. For the Hessian estimate put $b=1-\ip{\Gamma''}{\nu}$. Then
\[
 \nabla b=-\Gamma''-\ip{\Gamma'''}{\nu}\nabla s,\qquad
 \nabla^2s=\frac{\Gamma''(\nabla s)^{\mathsf T}}{b}
       -\frac{t(\nabla b)^{\mathsf T}}{b^2}.
\]
Both terms are $O(1/b_1)$ since $\Gamma''\perp t$, $b\ge 2/3$ and
$\|\nu\|<\eta_1 b_1$.
Choose $\eta_1$ small enough that $|\ip{\Gamma''}{\nu}|\le1/3$
throughout the chart. At an interior foot, \eqref{an:normal} then gives
$3/4\le\norm{\nabla s}\le3/2$. On an open region projecting to a fixed
endpoint, $s$ is constant. The identity $\nabla r^2=2\nu$ and the
Lipschitz bounds above hold across the interface as well.

\end{proof}
For a path with several turns apply this argument on the local arcs
with the axis supplied by the layout. Their common straight collars
give identical coordinates. Separation excludes competing feet on
nonincident pieces. We will use $b_1=L$ on ordinary links, $b_1=N$
on the rounded cube entrance, and $b_1=h$ on the short turn. At an artificial cut we extend the curve first and take an open interval of the foot parameter. Thus the nearest point stays in the interior at the cut. Half-ray distances occur at the genuine root endpoints and at the rear cap of each private entrance. There the level continues affinely along the axis even past the endpoint.

\subsection{Proof of the single-tube estimate}\label{app:tube-proof}
\begin{proof}[\proofof{Lemma~\ref{lem:tube}}]
The unique minimizing parameter varies continuously by compactness of
the extended arc. By (T1) the derivative in the foot equation
$\ip t\nu=0$ is bounded away from zero. Implicit differentiation gives
\begin{equation}\label{eq:normal-basic}
 \nabla s=\frac{t}{1-\ip{\Gamma''}{\nu}},\qquad \nabla r^2=2\nu .
\end{equation}
By (T1), $|\ip{\Gamma''}\nu|\le2KC_6\eta_{\rm geo}\le1/3$, so $3/4\le\norm{\nabla s}\le3/2$. One more differentiation gives $\norm{\nabla^2s}=O(1/b_1)$. In this proof the constants in $O(\cdot)$ depend only on $\alpha,K,C_6$.

(a) If $F\ne\ell$, then $U<\ell+D$, and hence $\mathcal J<\ell-a_0+D\le(K_*+1)D$. Since $\alpha r^2\ge(r-H)_+^2$, we always have $\mathcal J\ge(r-H)_+^2$. So $r<H+\sqrt{K_*+1}\,H\le C_6H$.

(b) By \eqref{eq:normal-basic},
\begin{equation}\label{eq:tube-grad}
 \nabla U=(a_0'+\partial_s\mathcal J)\nabla s+\partial_r\mathcal J\,\frac\nu r ,\qquad
 \partial_s\mathcal J=\vartheta'\big(\alpha r^2-(r-H)_+^2\big).
\end{equation}
At $r=0$ the radial term in \eqref{eq:tube-grad} is understood by continuity. The radial Hessian includes the term with coefficient $\partial_r\mathcal J/r$, bounded by $2\alpha$ since $(r-H)_+\le r$. The squared distance is twice continuously differentiable in these normal coordinates, and $(r-H)_+^2$ is constant near zero and $C^{1,1}$ across $r=H$. All second-derivative bounds below hold almost everywhere. The first derivatives are locally Lipschitz by the formulas on each chart, so the resulting uniform bounds hold for their Lipschitz constants on small balls (equivalently, mollify on a slightly larger ball and pass to the limit).
On the chart $r=O(H)$ and $H/b_1\le\eta_{\rm geo}$. Thus
$|\partial_s\mathcal J|=O(H^2/b_1)=O(\eta_{\rm geo}H)$ and
$|\partial_r\mathcal J|=O(H)$, so $\norm{\nabla U}=O(H)$. Differentiating
again, $a_0''$ and $\partial_{rr}\mathcal J$ contribute $O(1)$, while
$\partial_{ss}\mathcal J$ and $\partial_{sr}\mathcal J$ contribute
$O(H^2/b_1^2+H/b_1)$. The term $(a_0'+\partial_s\mathcal J)\nabla^2s$ has norm
$O(\eta_{\rm geo}H/b_1)$. The derivatives of the radial direction
contribute at most a constant times $\partial_r\mathcal J/r$, since
$\nu=q-\Gamma(s)$ has bounded derivative. This proves the uniform Hessian
bound for $U$. The additional term from the clip in the transition band
has norm at most $\norm{\nabla U-\nabla\ell}^2/(2D)=O(H^2/D)=O(1)$.

(c) By \eqref{eq:tube-grad} and $\nu\perp t$, the tangential derivative satisfies
\[
 -\ip{\nabla U}t=\frac{-a_0'-\partial_s\mathcal J}{1-\ip{\Gamma''}\nu}=:\tau_U ,\qquad
 \tfrac34\le\tau_U\le C\eta_{\rm geo} H ,
\]
where we used $\vartheta'\le0$, so that $\partial_s\mathcal J\le0$. If $\loutw=0$, then $\norm{\nabla F}\ge\tau_U\ge3/4$. If $\loutw=1$, then $\norm{\nabla F}=\norm{\nabla\ell}\ge c_\angle$.

Let $0<\loutw<1$ and suppose that $\norm{\nabla F}<c_\angle^2/4$. Consider first the radial direction. In the transition band $U>\ell-D$, so $\mathcal J>\ell-a_0-D\ge2D$. For fixed $s$, $\mathcal J$ is a convex function of $r$ that vanishes at $r=0$, so $\partial_r\mathcal J\ge \mathcal J/r\ge2D/(2C_6H)=H/C_6$. Projecting $\nabla F=(1-\loutw)\nabla U+\loutw\nabla\ell$ onto $\nu/r$ and using $\norm{\nabla F}<c_\angle\le\norm{\nabla\ell}$, we obtain
\begin{equation}\label{eq:tube-radial}
 (1-\loutw)\frac H{C_6}\ \le\ \norm{\nabla F}+\loutw\norm{\nabla\ell}\ \le\ 2\norm{\nabla\ell},
 \qquad\text{that is,}\quad 1-\loutw\le\frac{2C_6\norm{\nabla\ell}}H\le2C_6\eta_{\rm geo} .
\end{equation}
For the tangential projection, choose $\eta_{\rm geo,0}$ small enough that
$\loutw\ge1/2$. By (T3) and \eqref{eq:tube-radial},
\[
\begin{aligned}
 \ip{\nabla F}t
 &=\loutw\ip{\nabla\ell}t-(1-\loutw)\tau_U\\
 &\ge\norm{\nabla\ell}\Big(\frac{c_\angle}2-\frac{2C_6\tau_U}H\Big)
 \ge\norm{\nabla\ell}\Big(\frac{c_\angle}2-2C_6C\eta_{\rm geo}\Big)\\
 &\ge\frac{c_\angle}3\norm{\nabla\ell}\ge\frac{c_\angle^2}3,
\end{aligned}
\]
which contradicts the assumption.
\end{proof}

\subsection{The broad room and the mask}\label{app:broad}
We write \eqref{eq:room-base} in a more explicit form and allow an additional mask. In coordinates $q=(x,u)$ relative to its gate, $u=(y,z)$, let
$\mathcal P(x)$ be the rectangle from the layout and
$r_{\mathcal P}=\dist(u,\mathcal P(x))$. Define
\begin{equation}\label{an:room}
 \begin{aligned}
 R_u&=\sqrt{1+\norm{u}^2},\qquad \varphi=\sabs_{R_u}(x),\\
 V&=(r_{\mathcal P}-H)_+^2+(x-2S)_+^2,\\
 \mathcal C_0&=A_i+\varphi+V,\qquad \mathcal C=\mathcal C_0+\mathcal M .
 \end{aligned}
\end{equation}
The \emph{mask} $\mathcal M\ge0$ is a public function. In this appendix only the rooms
of the deterministic root use a nonzero mask. In every other room
$\mathcal M=0$. The following conditions hold on the room chart
$\Omega_i$ in \eqref{an:envelope}, including the indicated overlaps.
\begin{enumerate}
\item[(M1)] $\mathcal M=0$ for $x\le S$ and in a neighborhood of the charts of the return, the turn and the exit cone introduced below.
\item[(M2)] $\norm{\nabla\mathcal M}=O(H)$ and $\Lip(\nabla\mathcal M)=O(1)$.
\item[(M3)] at every point of $\Omega_i\cap\operatorname{supp}\mathcal M$ there is a vector $v$ with $\norm v\le2$, $\ip{\nabla\mathcal C}v\ge1$ and $\ip{\nabla\ell}v\ge1/2$.
\end{enumerate}
The function $\mathcal C$ is defined for all $(x,u)$. The broad potential is
$s_D(\mathcal C,\ell)$. We use it at the rear only as
far as an incoming collar at axial distance between $\Upsilon H$ and
$2\Upsilon H$, with $\Upsilon$ a large fixed constant. The chart and the
closed envelope of the room are the fixed sets
\begin{equation}\label{an:envelope}
\begin{aligned}
 \Omega_i&=\{-2\Upsilon H<x<2S+2C_6H,\ r_{\mathcal P}<\Upsilon_1H\},\\
 \mathcal E_i&=\{-2\Upsilon H\le x\le2S+2C_6H,\
       r_{\mathcal P}\le\Upsilon_1H\},
\end{aligned}
\end{equation}
translated to the gate. For both \eqref{eq:scales} and
\eqref{eq:low-scales}, the two boxes in \eqref{eq:envelope-boxes}
enclose the portions with $x\le S$ and $x\ge S$, respectively. The
corresponding volume bounds are $O_d(SW^{d-1})$ and $O_d(SY^{d-2}H)$.
For the first bound the thickened transverse widths are $O(W+H)=O(W)$ by (S1). For the second, $d-2$ widths are $O(Y+H)$ and the last is $O(H)$.
Only \eqref{eq:scales} uses the simplification to $O_d(L^{d-1})$ in
\eqref{eq:volume}. These volumes enter the probability estimates alone.
The analytic estimates below use the widths and their derivatives.
\begin{lemma}\label{lem:broad}
On $\Omega_i$ the gradient of $s_D(\mathcal C,\ell)$ is locally Lipschitz with a uniform constant. The formula equals $\ell$ unless $r_{\mathcal P}\le C_6H$ and $x\le 2S+C_6H$. Within the chart its gradient has norm at least $1/4$ outside the open unit ball centered at the gate.
\end{lemma}
\begin{proof}
By \eqref{an:depth} and $\varphi\ge0$, the broad formula differs from $\ell$
only if $V<(K_\ell+M_0+M_1+1)D$. This requires
$r_{\mathcal P}\le C_6H$ and $x\le 2S+C_6H$.
In the exterior transition $|\mathcal C-\ell|\le D$ we have $\varphi=O(S+\Upsilon H)=o(D)$. Subtracting $A_i+\varphi$ and using \eqref{an:depth} gives
\[
 2D\le V+\mathcal M\le (K_\ell+M_0+M_1+1)D .
\]
We will use the lower bound for $V$ alone only where the mask vanishes locally. The upper bound for $V$ holds throughout the transition because the mask is nonnegative.

For the transverse components put $r_j=(|u_j|-\bar a_j)_+$,
$j=1,\ldots,d-1$. Then $r_{\mathcal P}^2=\sum_j r_j^2$ and
\[
\begin{aligned}
 \nabla_u V&=2(1-H/r_{\mathcal P})_+(\operatorname{sgn}(u_j)r_j)_j,\\
 \partial_xV&=2(x-2S)_+-2(1-H/r_{\mathcal P})_+\sum_j r_j\bar a_j'.
\end{aligned}
\]
Take the factors involving $1/r_{\mathcal P}$ to be zero when
$r_{\mathcal P}=0$. In particular
\begin{equation}\label{an:wall}
 |\partial_xV-2(x-2S)_+|\le\norm{\bar a'}\norm{\nabla_u V}.
\end{equation}
On $r_{\mathcal P}=O(H)$ the local Lipschitz constant of $\nabla V$ is
bounded by a constant times $1+\norm{\bar a'}^2+H\norm{\bar a''}=O(1)$.
Indeed,
\[
 r_{\mathcal P}^2
 =\sum_j\big((u_j-\bar a_j)_+^2+(-u_j-\bar a_j)_+^2\big)
\]
even when a half-width vanishes. The derivative of $t_+^2$ is
$2t_+$, a Lipschitz function. The chain rule gives the stated bound
for the gradient of $r_{\mathcal P}^2$, whose norm is $O(r_{\mathcal P})$. For
$r_{\mathcal P}>H$, differentiating the extra factor
$(1-H/r_{\mathcal P})_+$ contributes $O(H/r_{\mathcal P})$ to the Hessian.
The transverse wall has zero gradient for $r_{\mathcal P}\le H$, with
matching limits at equality. These estimates also cover intersections of faces. The
derivatives of $\varphi$ through order two are bounded on its two
branches, with matching first derivatives. Together with (M2),
$\norm{\nabla \mathcal C}=O(H)$ in the exterior transition
and \eqref{an:minimum} gives a uniform smoothness bound after clipping.

We verify that the broad formula $F=s_D(\mathcal C,\ell)$ satisfies
\begin{equation}\label{an:broadgrad}
 \norm{\nabla F(q)}\ge 1/4\qquad\text{for }q\in\Omega_i,\ \norm q\ge1 .
\end{equation}
Let $\loutw$ be the weight of $\ell$, so that
$\nabla F=(1-\loutw)\nabla \mathcal C+\loutw\nabla\ell$.
On $\operatorname{supp}\mathcal M$, (M3) gives $\ip{\nabla F}v\ge1/2$
and hence $\norm{\nabla F}\ge1/4$. We may therefore assume that
$\mathcal M$ vanishes near the point under consideration.
If $x\ge 0.10S$, then $\varphi=x$ on $\Omega_i$. Indeed,
$R_u\le 1+\sqrt{d-1}\,Y+\Upsilon_1H<0.10S$ by (S1)--(S2).
Take the inner product with $\mathsf w=(1,\nabla_u V/\norm{\nabla_u V})$,
using $\mathsf w=e$ when the transverse gradient vanishes. By
\eqref{an:wall} and $\norm{\bar a'}\le1/10$, the inner product with
$\nabla \mathcal C$ is at least one. That with $\nabla\ell$ is at least
$1-\kappa/2\ge1/2$ by (X3). Since $\norm{\mathsf w}\le\sqrt2$ we get
$\norm{\nabla F}\ge1/(2\sqrt2)$.

For $x\le 0.10S$ the wall is $(\norm{u}-H)_+^2$. On the branch
$|x|\le R_u$ we have
\[
 \partial_x \varphi=x/R_u,\qquad
 \nabla_u \varphi=(1-x^2/R_u^2)u/(2R_u),\qquad
 \ip{q}{\nabla \varphi}\ge\norm q^2/(2R_u).
\]
On the other branch $\varphi=|x|$ and $|x|\ge\norm q/\sqrt2$.
Hence the outward radial derivative of $\varphi$, and of $\mathcal C$, is at least
$1/(2\sqrt2)$ for $\norm q\ge1$. This proves \eqref{an:broadgrad} where
$\loutw=0$. In the exterior transition, if $\loutw\ge 3/4$, use the axial
projection, $\partial_x \mathcal C=\partial_x \varphi\ge-1$ and
$\partial_x\ell\ge1-\kappa/4$, to get
$\ip{\nabla F}{e}\ge-1/4+(3/4)(11/12)>1/4$. Otherwise $1-\loutw>1/4$ and the
projection on $u/\norm u$ in the transverse space is at least
$(1/2)(\norm u-H)-1$, a positive multiple of $H$ since $V\ge2D$ in the
transition. Where $\loutw=1$ we have $\nabla F=\nabla\ell$, of norm at least
$1-\kappa/4$. The exceptional unit ball is covered by the private entrance whenever it is installed.

\end{proof}

\subsection{Private entrance, return and turn}\label{app:private}
The private curve starts along the positive $x$-axis. With $r$ the
distance to this curve and $\mathcal L$ the level along it, put
\begin{equation}\label{an:private}
 U_{\mathrm{p}}=\mathcal L+\alpha r^2,\qquad
 I=s_{S+V/2}(U_{\mathrm{p}},\mathcal C),\qquad F=s_D(I,\ell).
\end{equation}
Here $\alpha\ge 3$ will be large. At the entrance use
$\mathcal L=A_i-d_0 S-x$ and $r^2=\norm u^2+(-x)_+^2$, keeping the affine
level also behind the endpoint. At a leaf the straight line continues
to the neighborhood of the stop. In a room with a child we match its
incoming formula on $0.10S<x<0.15S$.

Let $(x_f,y_f,z_f)$ be the child's virtual gate and $A'_J$ its
prescribed level. The incoming path at this gate is straight in the
positive $x$ direction. Use \eqref{eq:stop} for the continuation and
put $\mathcal L=A'_J-s$, with $s$ the arc length of the foot from the gate.
On the straight overlap $s=x-x_f$. For a leaf continue its entrance
level by the same arc length rule measured from the room gate, so
$\mathcal L=A_i-d_0S-s$ through the turn as well. The entrance and
turn in a leaf form one narrow chart with a rear cap.
Thus the level decreases by one per unit length on the center line.

We specify the short turn at the stop $P$. The private graph there is
horizontal. The first outgoing segment in \eqref{eq:bend}, or its
counterpart in Appendix~\ref{t3:geom}, has unit tangent
$t$ satisfying $t\cdot e\ge\kappa$ and $t\cdot e_d\ge\kappa$.
In the $x$ coordinate interpolate the transverse graphs of the two
extended lines by a fixed smooth step, rescaled from $[-1,1]$ to
$[x_*-h,x_*+h]$. On this interval the graphs differ by $O(h)$ and
their slopes are bounded. The first three derivatives of the interpolant
are $O(1)$, $O(1/h)$ and $O(1/h^2)$, respectively. Reparametrization
by arc length retains the last two bounds and a uniformly positive
forward projection. The original return graph has these bounds as
well by the fixed smooth profiles in \eqref{eq:stop}. The turn changes
the path only in an $O(h)$ ball at the stop. In particular its end is
$P_0=P+h t/(t\cdot e)$, so $\|P_0-P\|\le h/\kappa$. Let $\kappa_1\in(0,1]$ be a
lower bound for $t\cdot e$ on the return and on the turn. It depends only
on $\kappa$ and on the fixed step.

We first analyze the narrow portion, through the turn and a short
straight extension. The center lies in the prescribed sections up
to a distance $O(h)$, including on the turn. On a tube of any fixed
multiple of $h$ there, $V=0$. Indeed the widths have bounded slopes,
the transverse distance to the section is $O(h)=o(H)$ and the front
wall is still at distance comparable to $S$. On the rear cap use
$\norm q=O(h)$. Throughout these charts
\begin{equation}\label{an:gap}
 3S\le A_i+\varphi-\mathcal L\le C_a S,\qquad C_a=M_0+M_1+d_0+5 .
\end{equation}
On the entrance, $\varphi+x\ge0$ and $\varphi+x\le4S+o(S)$, since the
center has abscissa at most $1.8S$ and the transverse distance is $O(h)$.
On the return, $M_0S\le A_i-A'_J\le(M_0+M_1)S$. The transverse
derivative in \eqref{eq:stop} has norm at most
$\|\bar a'\|/4\le1/40$. Thus the return graph has length at most
$1.8S\sqrt{1+40^{-2}}<2S$. The turn adds $O(h)$, and $\varphi\le2S+o(S)$.
The same estimates give \eqref{an:gap} throughout the outgoing cone
within $O(\Upsilon H)$ of the stop. There $\varphi=x$, and moving
from the foot to a point of its normal section changes $\varphi$ by
$O(\Upsilon H)=o(S)$ while leaving $\mathcal L$ fixed.
Since $\varphi\ge0$, they also give $\mathcal L\ge A_i-C_aS$.

In the narrow portion a change from $\mathcal C$ requires
$\alpha r^2\le(C_a+1)S$, that is,
\[
 r\le r_\alpha=\sqrt{(C_a+1)S/\alpha}.
\]
Choose $\alpha$ large enough that $2r_\alpha<\gamma h<\eta_1h$ even on
the turn. We use the open chart $r<2r_\alpha$. On its outer collar
$r_\alpha<r<2r_\alpha$ we have $I=\mathcal C$. Throughout the narrow
portion the exterior clip acts as the identity on values at most
$\mathcal C$, by \eqref{an:depth}, (M1) and $\varphi=O(S)$. In the band of the inner
minimum the gradient difference is $O(h)$, so \eqref{an:minimum} gives a
bounded Hessian. The individual inputs have bounded Hessians by
\eqref{an:normal} and the affine extension at the rear.

\begin{lemma}\label{lem:private}
On the entrance, return and turn, up to the straight overlap before the wall, the two estimates \eqref{an:entrancegrad} and \eqref{an:returngrad} hold where the private weight is positive. The entrance covers the unit ball omitted in Lemma~\ref{lem:broad} with private weight one.
\end{lemma}
\begin{proof}

We bound the gradient $g$ of \eqref{an:private} from below in the narrow
portion. Let $\linw$ be the weight of $U_{\mathrm{p}}$ in the inner
minimum. Where $\linw=0$ the formula is the broad one. If $\linw<1$,
\eqref{an:gap} gives $\alpha r^2\ge 2S$, so
$r\ge r_{\min}=\sqrt{2S/\alpha}$, and $r_{\min}\ge4$ for large $D$.

On the entrance $g=\linw\nabla U_{\mathrm p}+(1-\linw)\nabla\varphi$.
First let the foot lie on the positive axis. Then $\nu=(0,u)$,
$\nabla U_{\mathrm p}=-e+2\alpha(0,u)$, and $\nabla_u\varphi$ is a
nonnegative multiple of $u$. If $\linw=1$, then $\ip ge=-1$. Let
$\linw<1$ and suppose that $\norm g<1/10$. The transverse part of $g$ is a
multiple of $u$ of norm
$2\alpha\linw r+(1-\linw)\norm{\nabla_u\varphi}$. Hence
$\linw<1/(20\alpha r_{\min})\le1/40$ and
$(1-\linw)\norm{\nabla_u\varphi}<1/10$. The axial part
$-\linw+(1-\linw)\partial_x\varphi$ then gives
$(1-\linw)|\partial_x\varphi|<1/10+1/40$. Therefore
$(1-\linw)\norm{\nabla\varphi}<9/40$. But
$(1-\linw)\norm{\nabla\varphi}\ge(39/40)/(2\sqrt2)>9/40$ by the radial
estimate for $\varphi$, as $\norm q\ge r\ge1$. This contradiction shows
$\norm g\ge1/10$. On the rear cap $\nu=q$ and $-e\cdot q\ge0$. For
$\linw<1$ the radial component of $g$ is at least
$(1-\linw)/(2\sqrt2)+2\alpha\linw r\ge1/(2\sqrt2)$. For $\linw=1$ the
axial component $-1+2\alpha x$ is at most $-1$. Since $r_{\min}\ge4$, the entrance covers the entire unit ball
at the gate, where $\linw=1$. Altogether
\begin{equation}\label{an:entrancegrad}
 \norm g\ge1/10\qquad\text{on the entrance wherever }\linw>0 .
\end{equation}

On the return and through the turn, including the turn of a leaf,
$x>0.10S$ and $\nabla \varphi=e$, so
$g=\linw(\nabla \mathcal L+2\alpha\nu)+(1-\linw)e$. By \eqref{an:normal},
$\nabla \mathcal L=-\tau t$ with $3/4\le\tau\le3/2$. If $\linw=1$, then
$\ip gt=-\tau\le-3/4$. Let $0<\linw<1$ and suppose that $\norm g\le1$.
Projection on $\nu/r$ gives $2\alpha\linw r-1\le1$, so
$\linw\le1/(\alpha r_{\min})$. Then
\[
 \ip gt=-\linw\tau+(1-\linw)\,t\cdot e\ge\kappa_1-3\linw\ge\kappa_1/2
\]
for large $D$. In all cases
\begin{equation}\label{an:returngrad}
 \norm g\ge\kappa_1/2\qquad
 \text{on the return and the turn wherever }\linw>0 .
\end{equation}

\end{proof}

\subsection{Leaving through the wall}\label{app:wall}
In an $O(\Upsilon H)$ neighborhood of the stop the formula reduces to
$\varphi=x$ and $V=(|z|-H)_+^2$. Indeed $x_*\in[1.6S,1.8S]$,
$\norm{y(P)}_\infty\le Y/4$, and the widths there are $Y$ and zero.
Starting at the end $P_0$ of the short turn, write
$q=P_0+s t+\nu$, where $\nu\perp t$, $r=\norm\nu$ and
$0\le s\le 4\Upsilon H$. Here $s=s_{\rm wall}$ measures distance from
$P_0$. We use \eqref{an:private} with
$\mathcal L(q)=\mathcal L(P_0)-s_{\rm wall}$, so the gradient of the level
is $-t$ and its value at the join includes the length of the turn.

\paragraph{Why the wall cannot create a stationary point.}
The private gradient can oppose the room gradient. For the two to
nearly cancel, the weight of the private gradient must be bounded
away from zero. Its radial penalty would then force the point to lie within a
bounded distance of the center line. Yet both smoothing bands begin at
distances that grow with the scale. Close to the center line the private
formula alone applies, with tangential derivative $-1$.

We distinguish the geometric cone from the part used in the room.
The open chart of the exit cone within the room is
\[
 \mathcal K_i=\Omega_i\cap
 \{P_0+st+\nu:\ 0<s<4\Upsilon H,\ \nu\perp t,\
                       \norm{\nu}<2\gamma(h+s)\}.
\]
We use the full cone in the ambient space only to locate the collar
and to check coverage at the boundary of $\Omega_i$. By (M1) the mask
vanishes near the working chart.
\begin{lemma}\label{lem:cone}
Let $\eta_1$ be the uniform normal radius factor for the turn in Lemma~\ref{lem:normal} at scale $h$. Choose $0<\gamma<\min\{\kappa/8,\eta_1/4\}$, then $\alpha$ sufficiently large and finally $\Upsilon$ sufficiently large. On $\mathcal K_i$ the gradient is locally Lipschitz with a uniform constant and obeys \eqref{an:conegrad} where the private weight is positive. The inner change from $\mathcal C$ is confined to $r\le\gamma(h+s)$. After the exterior clip the change from the broad formula is confined also to $r\le C_6H$. The room and link formulas agree exactly on the common part of the outgoing collar.
\end{lemma}
\begin{proof}
Let $\linw$ be the weight of $U_{\mathrm p}$ in the inner minimum
and $\loutw$ the weight of $\ell$ in the exterior clip. If $\linw>0$, then
\[
  \alpha r^2\le(C_a+1)S+3V/2,\qquad
  V\le(3h+s+r)^2
\]
since $|z(P_0)|\le h/\kappa=3h$. Hence
$(\alpha-3)r^2\le(C_a+1)h^2+3(3h+s)^2\le(C_a+28)(h+s)^2$.
Taking $(\alpha-3)\gamma^2>C_a+28$ and $2r_\alpha<\gamma h$ gives
\begin{equation}\label{an:cone}
 r\le\gamma(h+s)
\end{equation}
on the private change. Thus $I=\mathcal C$ on an open collar of the
lateral boundary $r=2\gamma(h+s)$.

Use the same straight extension beyond $P_0$ to compute the foot for the
narrow chart before cutting that chart at $s=h$. If $0<s<h$, the cone
chart has $r<4\gamma h<\eta_1 h$. The point $P_0+st$ is stationary for
the squared distance to the extended curve, hence is its unique foot
by Lemma~\ref{lem:normal}. For $s\ge h$ the normal displacement is
at most $4\gamma s$. Every point on the preceding graph has axial
coordinate at most that of $P_0$, hence distance from $q$ at least
$(\kappa-4\gamma)s>4\gamma s$. The foot is again on the straight.
Consequently the two charts agree on their overlap, and no other
part of the narrow chart can meet the cone.

In the active cone,
$z\ge-O(h)+\kappa s-\gamma(h+s)>-H$. Consequently whenever $V>0$
there we have $z>H$ and
$\ip{\nabla V}{t}\ge\kappa\norm{\nabla V}$.

Here $\nabla U_{\mathrm p}=-t+2\alpha\nu$,
$\nabla \mathcal C=e+\nabla V$ and $\nabla(S+V/2)=\nabla V/2$.
Thus the coefficient of $\nabla V$ before the exterior clip is
$(1-\linw)-\linw(1-\linw)/2$ by \eqref{an:minimum}. The full gradient is
\[
 g=\loutw\nabla\ell+(1-\loutw)
 \big((1-\linw)e+(1-\linw)(1-\linw/2)\nabla V
                         -\linw t+2\alpha\linw\nu\big).
\]
At a point of $\mathcal K_i$ with $\linw=0$, $g$ is the gradient of
the broad formula. The point belongs to $\Omega_i$ and has
$x=x_*+O(\Upsilon H)>1$, so \eqref{an:broadgrad} applies.
For the remaining points of $\mathcal K_i$ we claim that
\begin{equation}\label{an:conegrad}
 \norm g\ge\kappa/32\qquad\text{on $\mathcal K_i$ wherever }\linw>0 .
\end{equation}
Put
\[
 b_*=(1-\loutw)\linw,\qquad
 G=\loutw\norm{\nabla\ell}
    +(1-\loutw)(1-\linw)(1+\norm{\nabla V}).
\]
By (X3) and $t\cdot e\ge\kappa$ we have
$1/2\le\norm{\nabla\ell}\le2$ and
$\ip{\nabla\ell}{t}\ge3\kappa/4\ge(\kappa/4)\norm{\nabla\ell}$. Together
with the sign of the wall derivative and $\nu\perp t$ this gives
\[
 \ip gt\ge\frac\kappa4\,G-b_*,\qquad
 G+b_*\ge\frac{\loutw}{2}+(1-\loutw)\ge\frac12 .
\]
Suppose that $\norm g\le\kappa/32$. The first inequality gives
$G\le4(b_*+\kappa/32)/\kappa$. Inserting this in the second one gives
$b_*(1+4/\kappa)\ge3/8$, so that $b_*\ge3\kappa/40$, and also
$G\le8/\kappa$. The component of $g$ orthogonal to $t$ consists of
$2\alpha b_*\nu$ and of terms of total norm at most $G$. Hence
$2\alpha b_*r\le G+\kappa/32\le9/\kappa$ and
$r\le60/(\alpha\kappa^2)$. If $\linw<1$, then
$\alpha r^2\ge 2S+V/2$ by \eqref{an:gap}, which is impossible for large
$D$. If $\linw=1$ and $\loutw>0$, then $\mathcal L+\alpha r^2\ge\ell-D$, hence
$\alpha r^2\ge3D$ because $\mathcal L\le A_i\le\ell-4D$. This is again impossible.
In the remaining case $\linw=1$, $\loutw=0$ we have $g=-t+2\alpha\nu$, of
norm at least one. This contradiction proves \eqref{an:conegrad}.
For the Hessian bound, in the inner transition we have
$\alpha r^2=O(S+V)$ and $\norm{\nabla V}^2=4V$, so the numerator
in the bound following \eqref{an:minimum} is $O(S+V)$. In the outer
transition the input gradients are $O(H)$ for fixed $\Upsilon,\alpha$.

We next bound the modified region. For $\linw>0$ set $a=S+V/2$. By
\eqref{an:gap}, $\mathcal C-\mathcal L\ge2a$ and
$\alpha r^2\le \mathcal C-\mathcal L+a$. Hence
\[
 I\ge\min(\mathcal L+\alpha r^2,\mathcal C-a)\ge \mathcal L+\alpha r^2/3.
\]
To change the exterior we need $I\le\ell+D$. Since
$\ell-\mathcal L\le(K_\ell+M_0+M_1+1)D$ for large $D$ by \eqref{an:depth} and
\eqref{an:gap}, all private changes
after clipping lie within $C_6H$ of the straight, for the constant $C_6$
fixed above, which does not depend on $\alpha\ge3$ or on $\Upsilon$. Off
this tube the clipped formula agrees with the broad one, as $I\le \mathcal C$.

For the outgoing collar take $\Upsilon H\le s\le4\Upsilon H$,
$r\le2C_6H$. There $z\ge\kappa \Upsilon H-2C_6H-O(h)$.
Take $\Upsilon$ large enough after $\alpha$ that
$2C_6<\gamma\Upsilon$ and
$(\kappa\Upsilon-2C_6-2)>\sqrt{2(4\alpha C_6^2+M_0+M_1+K_\ell+2)}$.
The collar then fits laterally inside the geometric cone, and
\[
 V/2>\alpha r^2+(M_0+M_1+K_\ell+2)D.
\]
On its intersection with $\Omega_i$ this gives
$\mathcal C-(\mathcal L+\alpha r^2)>S+V/2$ and
$\mathcal C>\ell+D$ by \eqref{an:gap} and \eqref{an:depth}.
Thus $I=\mathcal L+\alpha r^2$ exactly and the broad formula alone has
already become $\ell$. We also take $5\Upsilon/24\ge2C_6+2$. Then the tube
$r\le2C_6H$ has left the chart $\Omega_i$ at $s=4\Upsilon H$, because
there $z\ge(4\kappa\Upsilon-2C_6-1)H\ge\Upsilon_1H$. The whole cone
$r\le\gamma(h+s)$ has left it as well, because
$z\ge(4\kappa-4\gamma)\Upsilon H-O(h)>\Upsilon_1H$ for $\gamma<\kappa/8$.
For $s\le\Upsilon H$ the tube $r\le C_6H$ lies in
$|z|\le(\Upsilon+C_6+1)H<\Upsilon_1H$, inside $\Omega_i$.
Thus if a limit point of the clipped private change reaches
$\partial\Omega_i$, it has $\Upsilon H<s<4\Upsilon H$ and
$r\le C_6H<2C_6H$. The outgoing link covers it. This argument uses
only the position of the tube outside $\Omega_i$.

Finally, $\|P_0-P\|=O(h)$, so even the larger of the two bounds on the inner modification gives
\[
 \|q-P\|\le O(h)+4\Upsilon H+\gamma(h+4\Upsilon H)<C_{\rm stop}H,
 \qquad C_{\rm stop}=8\Upsilon .
\]
This ball covers the turn and the closed modified region of the cone before either formula is compared with another realization.
\end{proof}

On the incoming collar of the next real room
$j$, in its own coordinates, $\Upsilon H\le -x\le2\Upsilon H$,
$r=\norm u\le2C_6H$. For $\Upsilon>2C_6+1$ we have $\varphi=-x$, and the
unclipped expression there is exactly $A_j-x+(r-H)_+^2$. The rear cap of
the private entrance of room $j$ has radius $O(h)$ and does not reach
this collar. The layout separates the rest of the link from both rooms.

\subsection{Child overlaps and link levels}\label{app:match}
\begin{figure}[!htb]
\centering
\begin{tikzpicture}[x=1cm,y=1cm,font=\small,>={Stealth[length=4pt]}]
 \fill[zteal!10] (2.3,-0.1) rectangle (4,2.25);
 \fill[zteal!10] (9,-0.1) rectangle (10.7,2.25);
 \draw[->,zgraydk] (0,0)--(13.6,0) node[right] {$x/S$};
 \foreach \x/\lab in {2.3/0.10,4/0.15,9/0.48,10.7/0.52}{
  \draw[dashed,zgray] (\x,2.25)--(\x,0);
  \node[below] at (\x,-0.03) {$\lab$};}
 \draw[ztealdk,line width=1.25pt] (0,1.65)--(4,1.65);
 \draw[ztealdk,line width=1.25pt] (9,1.65)--(13,1.65);
 \draw[zcoraldk,line width=1.25pt] (2.3,0.65)--(10.7,0.65);
 \foreach \x/\y/\cl in {4/1.65/ztealdk,9/1.65/ztealdk,2.3/0.65/zcoraldk,10.7/0.65/zcoraldk}{
   \draw[draw=\cl,fill=white,line width=1pt] (\x,\y) circle (2.4pt);}
 \foreach \x/\y/\cl in {2.3/1.65/ztealdk,10.7/1.65/ztealdk,4/0.65/zcoraldk,9/0.65/zcoraldk}{
   \fill[\cl] (\x,\y) circle (2.5pt);}
 \node[above,ztealdk] at (1.95,1.75) {Private entrance};
 \node[above,ztealdk] at (11,1.75) {Private return};
 \node[above,zcoraldk] at (6.5,0.76) {Child};
 \node[font=\footnotesize] at (3.15,1.13) {same $I$};
 \node[font=\footnotesize] at (9.85,1.13) {same $I$};
\end{tikzpicture}
\caption{Open cuts in the parent and child, with overlaps enlarged. Each open circle marks an excluded end section. The filled point directly above or below it identifies the chart that covers the limiting changes there. The shaded intervals use identical inner formulas. Only the straight ends of the child are shown in detail.}
\label{fig:overlap-cuts}
\end{figure}
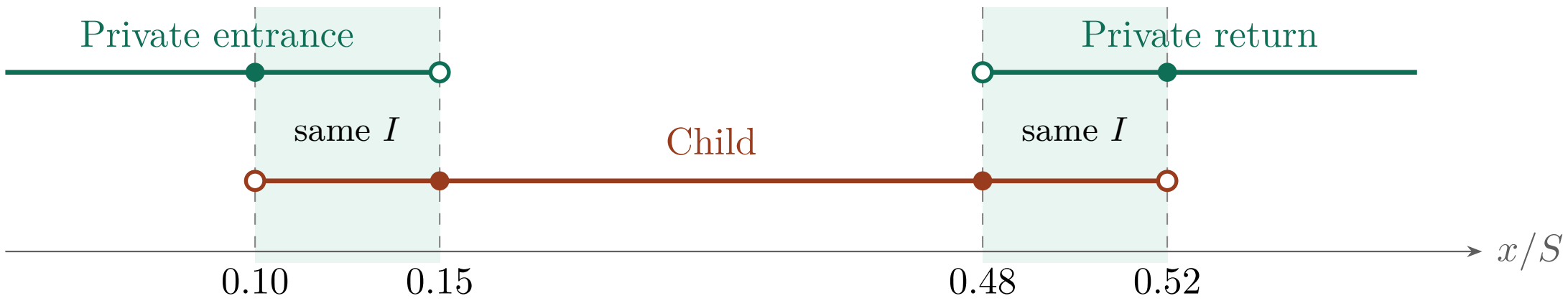

Figure~\ref{fig:overlap-cuts} locates the four cuts in the parent frame.
In this paragraph $D$ is the parent height and $D_{\rm ch}=S$. The child's
exterior is $\ell_{\rm ch}=A_i+x$ and its clip has width $S$. Its array,
including its link neighborhoods, lies in the central region where
$\mathcal C=A_i+x$, by the clearance estimate in Appendix~\ref{app:layout}.
The initial axis up to the array has the same equality from $0.10S$
on in a tube of width $O(h)$, even where the widths are still growing.
The final straight has the equality up to the start of the transverse
transfer. On the entrance overlap the parent's formula is precisely
\[
 s_S(A_i-d_0S-x+\alpha r^2,A_i+x).
\]
On a straight overlap after the virtual gate, for instance
$0.48S<x<0.52S$, it is
\[
 s_S(A'_J-(x-x_f)+\alpha r^2,A_i+x).
\]
These are the initial and final link formulas of the child, verified
below. To check the lateral extent of the second identity, evaluate the
displayed expression for every $r<2C_6h$ on the final straight,
including radii beyond the narrow return chart. Here $V=\mathcal M=0$
and $\varphi=x$. A difference from $A_i+x$ requires
\[
 \alpha r^2<A_i-A'_J+2x-x_f+S
       \le (M_0+M_1+3)S\le (C_a+1)S,
\]
since $x_f>0$, $x<0.52S$ and $A_i-A'_J\le(M_0+M_1)S$.
The closed change is therefore contained in $r\le r_\alpha<C_6h$.
On the annulus $r_\alpha<r<2r_\alpha$ both formulas already equal
$A_i+x$, and the child's formula continues to equal this background
up to $2C_6h$. At the entrance the same conclusion follows from
\eqref{an:gap}. Thus the identities hold on the entire open overlaps,
including the smoothing bands. Differentiation gives equality of
gradients there. At each excluded end section the other chart covers
the limiting changes, as verified in Lemma~\ref{lem:assembly}.

Every child formula ends in a minimum with $A_i+x$. On every child
chart the bound \eqref{an:depth} therefore gives
\begin{equation}\label{an:inactive}
 I_{\mathrm{room}}\le A_i+x\le\ell-4D+0.52S<\ell-D.
\end{equation}
The parent's exterior clip is the identity on these charts, including
an open neighborhood of each point of the two overlaps.

\paragraph{Interpolation between consecutive gates.}
On the regular part of a link use the single-tube formula \eqref{an:link}.
Take the departure section at $P_0+\Upsilon Ht$ and, for a real room,
the arrival section at $x=-\Upsilon H$ in its frame. For a virtual
or terminal gate take the gate itself. These sections are on straight
parts of the path. In \eqref{eq:link-profile}, $s=s_{\rm link}$
measures arc length from the departure section. Thus
$s_{\rm link}=s_{\rm wall}-\Upsilon H$ on the first straight.
At the outgoing collar choose $a_0=\mathcal L$ on the center line and
$\vartheta=1$. At an incoming collar of a real room choose
$a_0=A_j-x$ on the line and $\vartheta=0$. At a virtual or terminal gate use
$\vartheta=1$ throughout the link and require level $A_J$ at the gate.
All end slopes are $-1$. The prescribed formulas are affine on the
end collars. The use of arc length for the private return makes its
level constant on each normal section, as required by \eqref{an:link}.

At the departure section, \eqref{an:gap} and $\mathcal L\le A_i$ give
\[
 0\le A_i-\mathcal L\le C_aS=C_a\delta L<L/4
\]
by the choice of $\delta$. The arrival discrepancy is $\Upsilon H=o(L)$
at a real room and zero at a virtual or terminal gate. Denote the two
end levels by $A_-,A_+$ and the intervening length by $T$. Then
\[
 \big|(A_--A_+)-M_1\bud_{ij}\big|\le L,\qquad
 T\asymp\bud_{ij},\qquad T\le M_1\bud_{ij}/10 .
\]
Since $\bud_{ij}\ge L$ and $M_1>10$, these estimates give
$0<A_--A_+-T=O(T)$. Fix a smooth nondecreasing step $\chi_*$ equal
to zero on $(-\infty,1/3]$ and one on $[2/3,\infty)$. In arc length $s$
measured from the departure section, set
\begin{equation}\label{eq:link-profile}
 \begin{aligned}
  a_0(s)&=A_--s-(A_--A_+-T)\chi_*(s/T),\\
  \vartheta(s)&=\vartheta_-+(\vartheta_+-\vartheta_-)\chi_*(s/T).
 \end{aligned}
\end{equation}
Here $\vartheta_-=1$ and $\vartheta_+\in\{0,1\}$ is the prescribed
arrival profile. Differentiation gives
\[
 -C'\le a_0'\le-1,\qquad |a_0''|\le C'/L,\qquad
 -C'/L\le\vartheta'\le0,\qquad |\vartheta''|\le C'/L^2.
\]
The outgoing overlap extends at most $3\Upsilon H$ from departure and
the incoming one at most $\Upsilon H$ from arrival. Both distances are
less than $T/3$. Hence the prescribed affine
ends and constant profiles hold throughout the matching collars.
If the link passes
through waypoints, use its total charged length and budget. Neither the
interpolation nor its end conditions depend on private data of the
receiving room. For a provisional or final departure at the deterministic
root, use $L$ for the budget and $A_{\rm end}$ for the arrival level.
For the last link at any root, Section~\ref{app:root-cap}
extends the affine level across the terminal cap.

By monotonicity, $a_0$ lies between the end levels. Each end level
differs from the corresponding reference level by $O(L)$, including the
collar corrections. Since $L=o(D)$, \eqref{an:depth} yields throughout
the interpolated part and its collars
\begin{equation}\label{an:linkdepth}
 3D\le\ell-a_0\le(K_\ell+M_0+M_1+1)D .
\end{equation}
Apply Lemma~\ref{lem:tube} with $b_1=L$,
$K_*=K_\ell+M_0+M_1+1$ and
$\eta_{\rm geo}=\max\{\eta_{\rm ext}(D),H/L,C'/H\}\to0$.
The curvature estimates of Appendix~\ref{app:layout} give (T1), and
the derivative estimates above give (T2). Condition (T3) follows from
(X2), \eqref{an:angle} and \eqref{an:linkdepth}. By construction
$C_6\ge1+\sqrt{K_*+1}$. Hence the modification is confined to $r\le C_6H$
and $\nabla F$ is locally Lipschitz with a uniform constant on the
regular chart $r<2C_6H$. In particular,
\begin{equation}\label{an:linkgrad}
 \norm{\nabla F(q)}\ge c_\angle^2/4
 \qquad\text{at points of the link chart with an interior foot.}
\end{equation}
On the last root link this bound extends by continuity to the terminal
cross section. The forward cap is excluded from \eqref{an:linkgrad}.

\paragraph{Child entry and continuation beyond the virtual gate.}
Return to the parent frame. Write $D_{\rm ch}=S$, $L_{\rm ch}=S^k$,
$H_{\rm ch}=h$, and use primes for the child's reference levels and
budgets. The child entry is a straight chart with
$0.10S<x<0.30S-\Upsilon h$ and $r<2C_6h$. Put
\[
\begin{aligned}
  \lambda(x)&=\chi_*\big((x-0.15S)/(0.10S)\big),\qquad
  \vartheta=1-\lambda(x),\\
  a_0&=A_i-d_0S-x-(M_0-d_0-0.30)S\,\lambda(x).
\end{aligned}
\]
Thus $a_0=A_i-d_0S-x$ through $0.15S$ and
$a_0=A'_0-(x-0.30S)$ near the first room. The extra decrease is
positive, $-C\le a_0'\le-1$, $|a_0''|=O(1/S)$, and
$\vartheta$ is nonincreasing with derivatives of orders $j=1,2$
bounded by $O(S^{-j})$. These give the regular link estimates at
height $S$ with exterior $\ell_{\rm ch}=A_i+x$. In particular the
level stays between $A_i-M_0S$ and $A_i-d_0S$ up to the arrival collar,
so \eqref{an:linkdepth} holds there at the child scale.

The interpolation on the child's last link ends at its virtual gate
$x_f=0.40S+O(L_{\rm ch})$. The straight continuation to $0.52S$ has
length of order $S$ and belongs to the parent's return for the hidden-set
comparison in Lemma~\ref{lem:hidden}. We charge no part of it to the last
edge budget $L_{\rm ch}$. Instead we prescribe
$a_0=A'_J-(x-x_f)$ and $\vartheta=1$ for $x_f\le x\le0.52S$.
Since $A'_J=A_i-M_0S-M_1\bud'_{0J}$, the depth is exactly
\[
 \ell_{\rm ch}-a_0
 = M_0S+M_1\bud'_{0J}+2x-x_f .
\]
Here $0\le\bud'_{0J}\le S$ and $0<2x-x_f\le1.04S$. As $K_\ell\ge1$,
the depth lies between $3S$ and $(K_\ell+M_0+M_1+1)S$, as required
by \eqref{an:linkdepth}. The curvature vanishes and the level has
derivative $-1$, so \eqref{an:linkgrad} applies on this continuation
as well. There is no cap at $x_f$. In particular the level continues
to decrease even beyond the virtual gate. The two affine portions
reproduce the parent's inner formulas on $0.10S<x<0.15S$ and
$0.48S<x<0.52S$, with the same clip width $S$. The return enclosure
begins at $x_f$ and covers the entire extension of radius $C_6h$ up
to $0.52S$, even though the parent's return chart starts at $0.48S$.
This distinction allows us to charge a change in the extension to
the return when comparing two realizations.

\subsection{Root entrance and terminal cap}\label{app:root-cap}
\paragraph{The start at the root.}
At the root $\ell_0=0$. Let $c=q_{\rm in}$, so $c=0$ in the
whole-space construction. Near $c$ the public field is
\[
 R(q)=\psi(q_1-c_1)+\delta_0\sum_{j=2}^d\psi(q_j-c_j),
 \qquad \psi'(\tau)=\max(-1,\min(1,\tau)),\quad \psi(0)=0.
\]
The root entrance is one piece, from $c$ to the incoming collar of the
first room. It uses \eqref{an:link} with $\vartheta\equiv0$. Near $c$ use the
distance $r$ to the forward ray from $c$ in direction $e_1$,
including its rear cap, and put
\[
 U=-d_0D-\ip{q-c}{e_1}+(r-H)_+^2,\qquad F=s_D(U,R).
\]
The \emph{pure tube}, the region where $F=U$, contains the entire box $\norm{q-c}_\infty\le1$.
Indeed, $r\le\sqrt d<H$ there, $U\le-d_0D+1$ and $R\ge0$.
For the displacement $\nu$ from the foot we have
$-e_1\cdot\nu\ge0$. Every nonzero coordinate $\nu_j$ equals
$q_j-c_j$. Consequently
\[
 \ip{\nabla R}{\nu}
 \ge\delta_0\sum_j\min(\nu_j^2,|\nu_j|)
 \ge\delta_0(r-d/4).
\]
In the transition band, $r-H\gtrsim H$. Indeed, the center level is at
most $-d_0D$ on the forward ray. On the rear hemisphere of the chart
its affine continuation adds at most $2C_6H=o(D)$. In both cases
$U\ge R-D\ge-D$ gives the claimed lower bound on the radial penalty.
The contribution of the affine level to the outward radial projection
is nonnegative on the rear hemisphere and vanishes on the forward ray,
where $\nu\perp e_1$. Thus throughout this part of the transition,
\begin{equation}\label{an:startgrad}
 \ip{\nabla F}{\nu/r}\ge\min\big(2(r-H),\delta_0(1-d/(4r))\big)
 \ge\delta_0/2 .
\end{equation}
In the pure tube $\partial_1 U\le-1$. The squared distance to the
ray is $\sum_{j>1}(q_j-c_j)^2+(c_1-q_1)_+^2$, so the Hessian and
clip estimates hold also at the cap.

For every root let $T_{\rm in}$ be the arc length from $c$ to the
arrival section at $x=-\Upsilon H$ in the first room. For interior
feet use arc length $s$ from $c$ and set
\[
 a_0(s)=-d_0D-s-\big((M_0-d_0)D-\Upsilon H-T_{\rm in}\big)
                    \chi_*(s/T_{\rm in}).
\]
This choice reproduces the ray level at the start and the required
level $-M_0D-x$ on the arrival collar, with $\vartheta\equiv0$.
In the whole space the entrance runs straight along $e_1$ and
$T_{\rm in}=0.30D-\Upsilon H$. Thus $-C\le a_0'\le-1$ and
$|a_0''|=O(1/D)$. Its derivative contributes zero in the radial
projection at every interior foot. Hence \eqref{an:startgrad} still
holds in the transition, and the Hessian bounds are those of a link.

For either cube layout the entrance first proceeds along $e_1$ to
$q_1=0.12N$, then advances the remaining coordinates together to $0.12N$,
and finally follows $e_1$ to the first gate. Round both bends on a small
fixed fraction of $N$, retaining straight ends. All velocity components
are nonnegative, and the entrance lies on the initial plateaus where
$\ell=R$. By Appendix~\ref{app:layout}, outside an initial straight portion one
has $\ip{\nabla R}{t}\ge\delta_0/2$ even in the $O(H)$ tube.

For both cube roots $T_{\rm in}\asymp_d N=o(D)$. The coefficient of
$\chi_*$ in the extra decrease is positive and of order $D$, so
\[
 -C(1+D/N)\le a_0'\le-1,\qquad |a_0''|\le CD/N^2 ,
\]
and by \eqref{eq:grid} (for the deterministic root by \eqref{t3:bal}) both $D/N^2$ and $D/(NH)=\sqrt D/N$ tend to zero.
We separate the cap from the interior of the entrance curve.
On the rear cap the nearest foot is $c$, and the level is extended
affinely in $q_1$. The radial penalty can contribute to the derivative
along $e_1$. Indeed, at $q=c-re_1$ with $H<r<2C_6H$ we have
$-\partial_1U=1+2(r-H)$. Here the ray formula gives
$\norm{\nabla U}=O(H)$ and a uniform Lipschitz bound for $\nabla U$,
also across the plane $q_1=c_1$ where the nearest foot leaves the endpoint.
Thus \eqref{an:minimum} gives a uniform bound for the clip. In the pure
tube we use $\partial_1U\le-1$, and in the transition we use
\eqref{an:startgrad}.

At an interior foot, $\nu\perp t$. Applying \eqref{an:normal} with
$b_1=N$ and recalling that $\vartheta=0$, we obtain
\[
 \tfrac34\le\tau_U=-\ip{\nabla U}{t}
 =\frac{-a_0'}{1-\ip{\Gamma''}{\nu}}\le C(1+D/N)=o(H).
\]
The Hessian of $a_0(s)$ has norm at most
$|a_0''|\norm{\nabla s}^2+|a_0'|\norm{\nabla^2s}
\le C\big(D/N^2+(1+D/N)/N\big)$, which is bounded. The radial penalty
has bounded Hessian almost everywhere as in Lemma~\ref{lem:tube}.
In the exterior transition $\norm{\nabla U}\le C(H+D/N)\le CH$,
so \eqref{an:minimum} applies here too.

To bound the gradient in the transition, use \eqref{an:startgrad} on
the first straight. At the remaining interior feet,
$\ip{\nabla R}{t}\ge\delta_0/2$ and $\norm{\nabla R}\le\sqrt d$.
Here $(r-H)_+^2\ge R-D-a_0\ge(d_0-1)D$, so
$2(r-H)_+\ge H/C_6$. If $\norm{\nabla F}\le\delta_0/8$, the radial
projection gives $(1-\loutw)H/C_6\le\delta_0/8+\sqrt d$. It follows that
\[
 \ip{\nabla F}{t}\ge\loutw\,\delta_0/2-(1-\loutw)\tau_U
 \ge\delta_0/2-C(1+D/N)/H\ge\delta_0/4
\]
for large $D$, a contradiction. In the pure tube with an interior foot,
$\ip{\nabla F}{t}=-\tau_U\le-3/4$. Wherever $\loutw=1$, the unit ball
about $c$ is excluded, so $\norm{\nabla F}=\norm{\nabla R}\ge\delta_0$.
Combining these cases yields
\begin{equation}\label{an:entrgrad}
 \norm{\nabla F}\ge\delta_0/8\qquad\text{on the chart of a root entrance,}
\end{equation}
for all three layouts. In each cube layout the modified entrance is strictly interior.

The same radius constant works for the whole entrance. The level decreases from $-d_0D$ to the incoming level $-M_0D+O(\Upsilon H)$, with a positive collar correction, and increases backwards on the rear extension. Thus $a_0\ge-M_0D$. A change requires $(r-H)_+^2\le \ell+D-a_0\le(K_\ell+M_0+1)D$ by (X1), hence $r\le C_6H$.

\paragraph{Closing the path.}
Only at the root do we close the final gate. Let $p_J$ be its
position and $e$ the final tangent. In the last straight collar
extend the center level as $A_J-\ip{q-p_J}{e}$ and use $\alpha$
times the squared distance to the ray $\{p_J-se:s\ge0\}$ for the
radial term. On the rear side of the terminal cross section,
$\ip{q-p_J}{e}\le0$, the formula in this collar is the regular link
formula with $\vartheta=1$. The two expressions agree to first order at
$\ip{q-p_J}{e}=0$. We include the cap in the final link chart for
purposes of coverage and comparison. Its distance $r$ is measured to
the curve including the endpoint $p_J$. On the forward side of the
terminal collar the foot is $p_J$, so $r=\varrho=\norm{q-p_J}$ and
$U=A_J-\ip{q-p_J}{e}+\alpha\varrho^2$. There $U\le\ell+D$ requires
$\alpha\varrho^2-\varrho\le(K_\ell+M_0+M_1+1)D$ by \eqref{an:depth},
hence $\varrho\le C_6H$ for large $D$, for every
$\alpha\ge3$. Thus the cap
changes the field only inside $\Bball(p_J,C_6H)$. The squared distance
to the ray has Lipschitz gradient even at the terminal cross section,
and both input gradients in the transition are $O(H)$. Thus the
exterior clip has the same uniform regularity bound across the join.
At $q_*=p_J+e/(2\alpha)$ we have
$U(q_*)=A_J-1/(4\alpha)<\ell(q_*)-D$ by \eqref{an:depth}. Consequently
$F=U$ near $q_*$ and $\nabla F(q_*)=0$. This is precisely why
\eqref{an:linkgrad} excludes the forward cap. The localization required
in \eqref{eq:physical} holds there for any $M\ge C_6$. For the deterministic
root, the same argument uses $p_{\rm end},A_{\rm end}$ for the provisional
or final terminal.

\subsection{Coverage and compatibility of local charts}\label{app:coverage}
There are two checks at a join. The formulas must agree on the intersection of their open charts. In addition, every limit point of a change must lie in some open chart. The second requirement rules out a gap exactly at an artificial end section.
\begin{lemma}\label{lem:patch}
Let $\mathcal O\subset\R^d$ be open and $\underline\Phi:\mathcal O\to\R$.
For $1\le k\le K$ let $\Omega_k\subset\mathcal O$ be open,
$\Phi_k:\Omega_k\to\R$, and let $\Sigma_k$ be a relatively closed subset of
$\mathcal O$. Suppose that
\begin{enumerate}
\item[(i)] $\Phi_k=\Phi_{k'}$ on $\Omega_k\cap\Omega_{k'}$ for all $k,k'$,
\item[(ii)] $\Phi_k=\underline\Phi$ on $\Omega_k\setminus\Sigma_k$,
\item[(iii)] $\Sigma_k\subset\bigcup_{k'}\Omega_{k'}$.
\end{enumerate}
Then the function $F$ equal to $\Phi_k$ on each $\Omega_k$ and to
$\underline\Phi$ on $\mathcal O\setminus\bigcup_k\Omega_k$ is well defined,
$F=\underline\Phi$ outside $\bigcup_k\Sigma_k$, and every point of
$\mathcal O$ has a neighborhood on which $F$ coincides with
$\underline\Phi$ or with one of the $\Phi_k$. Suppose in addition that
each of these functions is differentiable and its gradient is locally
$M$-Lipschitz on its own domain, with the same $M$ for all functions.
Then $\nabla F$ is $M$-Lipschitz on every convex subset of $\mathcal O$.
\end{lemma}
\begin{proof}
The definition is consistent by (i). Let $q\notin\bigcup_k\Sigma_k$.
If $q\in\Omega_k$ for some $k$, then $F(q)=\Phi_k(q)=\underline\Phi(q)$ by
(ii). Otherwise $F(q)=\underline\Phi(q)$ by definition. For the local
statement, a point of $\Omega_k$ has the neighborhood $\Omega_k$, on which
$F=\Phi_k$. A point $q$ outside all $\Omega_k$ lies outside all
$\Sigma_k$ by (iii). The union of the $\Sigma_k$ is relatively closed, so
$q$ has a neighborhood disjoint from it, on which $F=\underline\Phi$.
For the last assertion, let $p,p'$ lie in a convex subset. By compactness
the segment from $p$ to $p'$ can be divided by points
$p=p_0,p_1,\ldots,p_n=p'$ so that consecutive points lie in a common
neighborhood on which $\nabla F$ is $M$-Lipschitz. Summing gives
$\norm{\nabla F(p)-\nabla F(p')}\le M\sum_j\norm{p_j-p_{j+1}}
=M\norm{p-p'}$.
\end{proof}

Table~\ref{tab:atlas} lists the pieces and their charts. The
\emph{modified region} of a piece is the closure, relative to the
ambient open set $\mathcal O$, of the points in its chart where its
formula differs from its background. The last column gives closed
enclosures for these regions, with the indicated cuts included.

We apply Lemma~\ref{lem:patch} inside a room with
$\mathcal O=\Omega_i$ and $\underline\Phi=\mathcal C$, intersecting all
inner charts with $\Omega_i$. The private pieces contribute the
\emph{inner} formula $I$ of \eqref{an:private}. Each child link or room
contributes its own formula with exterior $A_i+x$ and clip width $S$.
The resulting function is $I_{\mathrm{room}}$. We then apply the
parent's exterior clip once, giving
$\Phi_{\mathrm{room}}=s_D(I_{\mathrm{room}},\ell)$ on $\Omega_i$.

\paragraph{Complete and stopped rooms.}
A \emph{complete} room contains all the required private pieces and,
precisely when $S\ge D_*$, a complete child array. A complete child ends
at an uncapped virtual gate. Its last link continues through the overlap
with the parent's return. Only the last link at the root receives a
terminal cap.

A \emph{stopped} room has no return, turn or exit cone. It contains
either no inner piece or a private entrance followed by a child that
ends in a stopped room. A realization is stopped at a room if that room
is stopped and is the last piece of its node, while every earlier room
is complete. In this case no outgoing link has been installed at that
room.

An \emph{unopened} room is the first type of stopped room. It retains
$I_{\mathrm{room}}=\mathcal C$ throughout its chart. At its gate $p_i$,
$V=\mathcal M=0$ and $\varphi=\sabs_1(0)=1/2$. By \eqref{an:depth}
the exterior clip is inactive near the gate, and
\[
 \Phi_{\mathrm{room}}(p_i)=A_i+\tfrac12,\qquad
 \nabla\Phi_{\mathrm{room}}(p_i)=0.
\]
Once the private entrance is present, \eqref{an:private} gives gate value
$A_i-d_0S$ and gradient $-e$. A stopped realization certifies the
recorded replies. A completed root path, including a provisional path
closed by a terminal cap, must also exclude small residuals away from
that cap. This is the reason for the completeness hypothesis in
Lemma~\ref{lem:assembly}(c).

\begin{table}[htbp]
\centering\small
\begin{tabular}{@{}llll@{}}
\toprule
Piece & Formula & Chart & Modified region lies in\\
\midrule
\multicolumn{4}{@{}l}{\emph{Pieces of a node, modifying its exterior field $\ell$}}\\
root entrance & \eqref{an:link}, $\vartheta\equiv0$ & $r<2C_6H$ & $r\le C_6H$\\
link and root cap & \eqref{an:link}, Sec.~\ref{app:root-cap} & $r<2C_6H$ & $r\le C_6H$\\
room & $s_D(I_{\mathrm{room}},\ell)$ & $\Omega_i$ & $\mathcal E_i$\\
\midrule
\multicolumn{4}{@{}l}{\emph{Inner pieces of a room, modifying $\mathcal C$}}\\
private entrance & $I$ in \eqref{an:private} & $r<2r_\alpha$ & $r\le r_\alpha$\\
child links and rooms & child formula at $S$ & as above & as above\\
return with turn & $I$ in \eqref{an:private} & $r<2r_\alpha$ & $r\le r_\alpha$\\
exit cone, $0<s<4\Upsilon H$ & $I$ in \eqref{an:private} &
 $r<2\gamma(h+s)$ & $r\le\gamma(h+s)$\\
\bottomrule
\end{tabular}
\caption{Local formulas and enclosures. Here $r$ is distance to the center
curve of the piece. All artificial end sections are excluded from the
open charts. A link between rooms starts $\Upsilon H$ beyond the turn
and ends at $x=-\Upsilon H$ in the arrival frame. With a child, the
private entrance ends at $0.15S$ and the return starts at $0.48S$.
The child's charts run from $0.10S$ to $0.52S$ in a completed room.
The narrow chart extends a distance $h$ beyond the turn. In a leaf
this chart includes the private entrance.}
\label{tab:atlas}
\end{table}

Define a closed subset of the room envelope by
\begin{equation}\label{eq:room-support}
 \Sigma_i=\mathcal E_i\cap\big(\{r_{\mathcal P}\le C_6H,\ x\le2S+C_6H\}
 \cup\{0\le s\le4\Upsilon H,\ r\le C_6H\}\big).
\end{equation}
In the second set let $P_0$ be the origin of the outgoing straight in Section~\ref{app:wall} and $t_0$ its unit tangent. On the whole ambient space put
\[
 s=(q-P_0)\cdot t_0,\qquad r=\|(I-t_0t_0^\top)(q-P_0)\|.
\]
These continuous functions agree with the wall coordinates on that straight. Thus the set is closed without extending a nearest-point chart. Omit this set for a stopped room.
The set $\Sigma_i$ bounds changes \emph{after} the exterior clip.
We apply the following geometric implication once the inclusion is
proved at a given height.

\begin{lemma}\label{lem:coverage}
Suppose closed changes of a room are contained in $\Sigma_i$ and closed changes of its incident links in their tubes $r\le C_6H$. At their common ends every point of these changes belongs to at least one of the open charts. This includes the initial link into the first room and the departure of the last link.
\end{lemma}
\begin{proof}
Consider a point of $\Sigma_i\setminus\Omega_i$. In the first part of \eqref{eq:room-support}, both the lateral and front inequalities are strict relative to the chart limits. Only the plane $x=-2\Upsilon H$ remains. There $\mathcal P(x)=\{0\}$, so $\|u\|\le C_6H$ and the point lies strictly inside the incoming chart. In the second part, $1.6S\le x_*\le1.8S$ and the entire $O(\Upsilon H)$ neighborhood of the stop stays away from the axial ends and lateral edges in $y$. Section~\ref{app:wall} puts the tube $r\le C_6H$ strictly inside $\Omega_i$ for $s\le\Upsilon H$ and strictly outside $\mathcal E_i$ at $s=4\Upsilon H$. Any remaining point thus has $\Upsilon H<s<4\Upsilon H$ and belongs to the outgoing chart.

Conversely a link change cannot reach the lateral boundary $r=2C_6H$. Its cut at $s=\Upsilon H$ lies strictly inside the departing room by the same estimate, and its cut at $x=-\Upsilon H$ lies strictly inside the receiving room since $r_{\mathcal P}\le C_6H<\Upsilon_1H$. At genuine endpoints the chart uses distance to a curve including its endpoint, so the closed cap of radius $C_6H$ lies in its own chart. The argument holds also in the relative topology of a parent room.
\end{proof}

Table~\ref{tab:compatibility} records the common expressions used in
the induction. Each equality is an identity on an open intersection.
Lemma~\ref{lem:coverage} and the checks in the next proof account
separately for limiting points at the excluded end sections.
\begin{table}[!htb]
\centering\small
\renewcommand{\arraystretch}{1.14}
\begin{tabular}{@{}p{0.265\linewidth}@{\hspace{0.019\linewidth}}p{0.274\linewidth}@{\hspace{0.019\linewidth}}p{0.42\linewidth}@{}}
\toprule
Pieces & Location & Common expression\\
\midrule
\multicolumn{3}{@{}l}{\emph{Inner formulas in a room, before the parent's exterior clip}}\\
Entrance and child entry &
$0.10S<x<0.15S$ &
$s_S(A_i-d_0S-x+\alpha r^2,A_i+x)$\\
Child continuation and return &
$0.48S<x<0.52S$ &
$s_S(A'_J-(x-x_f)+\alpha r^2,A_i+x)$\\
Turn and exit cone &
$0<s_{\rm wall}<h$ &
$s_S(\mathcal L+\alpha r^2,\mathcal C)$ since $V=0$\\
\midrule
\multicolumn{3}{@{}l}{\emph{Formulas after the exterior clip}}\\
Incoming link and room &
$-2\Upsilon H<x<-\Upsilon H$ &
$s_D(A_i-x+(r-H)_+^2,\ell)$\\
Room and outgoing link &
$\Upsilon H<s_{\rm wall}<4\Upsilon H$ &
$s_D(\mathcal L+\alpha r^2,\ell)$\\
Child and parent &
Every child chart &
Child formula by \eqref{an:inactive}\\
\bottomrule
\end{tabular}
\caption{Identities on the common charts of Table~\ref{tab:atlas}.
The location column gives the longitudinal range within which the
charts intersect. The radial restrictions of both charts still apply.}
\label{tab:compatibility}
\end{table}

\subsection{Recursive assembly with uniform constants}\label{app:assembly}
\begin{lemma}\label{lem:assembly}
There are constants $M_\flat\ge1$, $c_\flat>0$ and $K_F\ge1$ depending
only on $d$ with the following property. Consider a room, complete or
stopped, of a node of height $D\ge D_*$ whose exterior field satisfies
(X1)--(X3), at any depth, in one of the three root layouts or in a straight array below the root, and for any
admissible displacements and private data.
\begin{enumerate}
\item[(a)] The functions $I_{\mathrm{room}}$ and $\Phi_{\mathrm{room}}$
are well defined. We have $I_{\mathrm{room}}=\mathcal C$ outside the modified regions of
the inner pieces and $A_i-K_FS\le I_{\mathrm{room}}\le \mathcal C$. Moreover
$\Phi_{\mathrm{room}}=\ell$ on $\Omega_i\setminus\Sigma_i$, where $\Sigma_i$ is defined in \eqref{eq:room-support}.
\item[(b)] Every point of $\Omega_i$ has a neighborhood on which
$\nabla\Phi_{\mathrm{room}}$ is $M_\flat$-Lipschitz.
\item[(c)] If the room is complete, then
$\norm{\nabla\Phi_{\mathrm{room}}}\ge c_\flat$ on $\Omega_i$.
\item[(d)] On the rear collar $\Phi_{\mathrm{room}}$ coincides with the
formula \eqref{an:link} of the incoming link. If the room is complete,
then $\Phi_{\mathrm{room}}$ coincides with the formula \eqref{an:link} of
the outgoing link on the intersection of $\Omega_i$ with the chart of
that link.
\end{enumerate}
\end{lemma}
\begin{proof}
We induct on the number of generations below a room. If there is no
child the arguments below use only the local formulas. Otherwise the
child has height $D_{\rm ch}=S$, width $H_{\rm ch}=h$, offset $A_i$
and exterior $A_i+x$, which satisfies (X1)--(X3). Apply the induction
hypothesis to all its rooms with these data. All estimates below use
the same constants for every generation.

\emph{The hypotheses of Lemma~\ref{lem:patch}.}
All charts of the child lie in the central region of the room where
$V=\mathcal M=0$ and $\varphi=x$, that is, where $\mathcal C=A_i+x$. For its array this is
\eqref{geo:interior} and the clearance $W/2$. For its first and last
links it was shown in Section~\ref{app:match}. Hence the formulas of the links and rooms of the
child, which modify $A_i+x$, modify $\mathcal C$. Hypothesis (ii) with
$\underline\Phi=\mathcal C$ then holds by the definition of the modified regions. The sets
in the last column of Table~\ref{tab:atlas} contain them, by the bound for the modified region of a
link, by part (a) of the induction hypothesis for a room of the child, and
by the definitions of $r_\alpha$ and of the cone \eqref{an:cone} for the
private pieces.

For (i), consecutive pieces of the child meet in their collars.
Their formulas agree by part (d) of the induction hypothesis.
The first three rows of Table~\ref{tab:compatibility} give the other
inner intersections. The two straight overlaps use the identities
from Section~\ref{app:match}. At the join of the turn and the cone,
both charts use \eqref{an:private} in the same normal coordinates by
Lemma~\ref{lem:cone}. Their intersection lies in $0<s_{\rm wall}<h$,
where $V=0$ since $|z|=O(h)=o(H)$.
To exclude any further intersections, note that nonconsecutive pieces
of the child are separated by a fixed multiple of $S^k$, by
Appendix~\ref{app:layout}. The rooms and the portions of links between
the child's gates lie in $0.25S<x<0.45S$. Indeed, the first and last
gates are at $0.30S$ and $0.40S+O(S^k)$, and all axial offsets from
the nominal array are $O_d(S^k)=o(S)$. The transverse displacements
can be of order $W$ and are covered by \eqref{geo:interior}.
Only the axial approach to the first gate and the continuation after
the virtual gate extend beyond this interval. They meet the parent's
entrance and return, respectively, in the two straight overlaps above.

For (iii) we check relative closures. For tubes the radius bound is at
most half the chart radius, so only the end sections require attention.
On $0.10S<x<0.15S$ the common formula differs from $A_i+x$ only for
$r\le r_\alpha$, by \eqref{an:gap}. The private entrance covers the
cut at $0.10S$, and the child entry covers the one at $0.15S$.
On $0.48S<x<0.52S$ the estimate in Section~\ref{app:match} puts the
closed changes on both sides in $r\le r_\alpha$. At $0.48S$ this lies
strictly inside the child's final straight chart ($r<2C_6h$). At
$0.52S$ it lies strictly inside the return chart ($r<2r_\alpha$).
These inclusions hold at the cuts by continuity of the bounds.

At each joint internal to the child, part (a) of the induction
hypothesis bounds its room changes by \eqref{eq:room-support} at the
child scale. Lemma~\ref{lem:coverage} gives coverage in both directions,
including for a stopped last room with no departure. Part (d) provides
equality on the overlaps.
At the join with the cone the narrow chart continues past $s=0$.
In the cone for $0<s<h$ we have
$V=0$ on the modified region, since $|z|=O(h)=o(H)$. Hence
$\alpha r^2\le(C_a+1)S$ there. By continuity its closure at $s=0$
satisfies $r\le r_\alpha<2r_\alpha$ and lies in the chart of the turn.
At $s=h$ the entire closed narrow section satisfies
$r\le2r_\alpha<\gamma h<2\gamma(h+s)$ and lies inside the cone chart.
At the far end, the set $r\le\gamma(h+s)$ leaves
$\Omega_i$ before $s=4\Upsilon H$, as shown in the wall calculation.
Thus the relative closures are covered by the \emph{union} of the charts.
In a stopped room the last inner piece is a stopped room of the child,
or there is no inner piece.

\emph{Proof of (a).}
Lemma~\ref{lem:patch} shows that $I_{\mathrm{room}}$ is well defined and
equals $\mathcal C$ outside the inner modified regions. Each inner formula is at most $\mathcal C$,
being of the form $s_a(\cdot,\mathcal C)$ or, for the child, at most its exterior.
Let $q\in\Omega_i$ with $\Phi_{\mathrm{room}}(q)\ne\ell(q)$, so that
$I_{\mathrm{room}}(q)<\ell(q)+D$. If $I_{\mathrm{room}}(q)=\mathcal C(q)$, then
$r_{\mathcal P}\le C_6H$ and $x\le2S+C_6H$. Otherwise $q$ lies in an
inner modified region. The modified regions of the entrance, of the child and of the
return with the turn lie within $O(h)$ of the sections, where
$r_{\mathcal P}\le H$. In the cone, $I_{\mathrm{room}}\ne\mathcal C$ forces $\linw>0$. Together with $I_{\mathrm{room}}<\ell+D$, the post-clip estimate of Lemma~\ref{lem:cone} gives $r\le C_6H$. In all cases $q\in\Sigma_i$, since
$\Omega_i\subset\mathcal E_i$.

For the lower bound set $K_F=2(M_0+M_1+C_a+2)$. On the private
pieces, $\mathcal L\ge A_i-C_aS$ by \eqref{an:gap}, and
$\mathcal C-a\ge A_i-S$ for $a=S+V/2$. Hence
\[
 s_a(U_{\mathrm p},\mathcal C)\ge\min(\mathcal L,\mathcal C-a)
 \ge A_i-C_aS.
\]
On a link of the child, $a_0\le A_i+x$ and
$a_0\ge A_i-(M_0+M_1+1)S$, including the straight extension by
Section~\ref{app:match}. Thus
$s_S(U,A_i+x)\ge a_0-S/4\ge A_i-(M_0+M_1+2)S$.
For a room $j$ of the child, write $S'=\delta S^k$ for its next
height parameter. We have $S'\le S/2$ even when it is a leaf.
By induction its inner value is at least $A'_j-K_FS'$ and its
exterior $A_i+x$ is at least $A'_j$. Its clipped value is consequently
bounded below by
\[
 A'_j-K_FS'-S/4
 \ \ge\ A_i-(M_0+M_1+K_F/2+1/4)S
 \ \ge\ A_i-K_FS .
\]
The same lower bound holds in all the preceding cases and for the
background $\mathcal C\ge A_i$.

\emph{Proof of (b).}
By Lemma~\ref{lem:patch} every point has a neighborhood on which
$I_{\mathrm{room}}$ is $\mathcal C$ or one inner formula. For $\mathcal C$ and for the
private pieces, the paragraphs on the broad room, on the narrow portion
and on the exit cone bound the variation of the gradient of the clipped
formula. On each child chart \eqref{an:inactive} makes
$\Phi_{\mathrm{room}}$ identical to the child's formula on a neighborhood.
There the local Lipschitz bound for the gradient is either the bound
for a link or the bound from the induction hypothesis. To make the
uniformity explicit, let $M_{\rm loc}$ be the maximum of $1$, $K_\ell$
and the finitely many bounds for the broad room, the narrow portion,
the exit cone, regular links, the root entrance and the terminal cap.
A room with no child has bound $M_{\rm loc}$. If all child rooms have
bound $M_\flat=M_{\rm loc}$, the parent needs only
$\max\{M_{\rm loc},M_\flat\}=M_\flat$. This proves (b) at every depth.

\emph{Proof of (c).}
At a point of $\Omega_i$ consider the neighborhood from (b). If
$I_{\mathrm{room}}=\mathcal C$ near the point, \eqref{an:broadgrad} applies when
$\norm q\ge1$, and the unit ball at the gate lies in the modified region of the
entrance, where $I_{\mathrm{room}}\ne \mathcal C$. On the private pieces use
\eqref{an:entrancegrad}, \eqref{an:returngrad} and \eqref{an:conegrad}
where the weight of $U_{\mathrm p}$ is positive, and \eqref{an:broadgrad}
where it vanishes. For a complete room all the rooms of its child
are complete, and the last link of that child continues without a cap.
Thus on each child chart we may use \eqref{an:linkgrad} or the induction
hypothesis, with no exception at the virtual gate. This gives (c) with
\[
 c_\flat=\min\big(1/10,\ \kappa_1/2,\ \kappa/32,\ c_\angle^2/4\big).
\]

\emph{Proof of (d).}
On the rear overlap $-2\Upsilon H<x<-\Upsilon H$, $r=\|u\|<2C_6H$, no inner piece is present, and
$\mathcal C=A_i-x+(r-H)_+^2$ there, as shown above for an incoming collar. This is
the expression in \eqref{an:link} with $\vartheta=0$ and $a_0=A_i-x$.
For a complete room, the separation estimates in Appendix~\ref{app:layout}
(and Section~\ref{t3:geom} at the deterministic root) restrict any overlap
with the outgoing link to its first straight segment. On this segment use the
coordinate $s=s_{\rm wall}$ of Section~\ref{app:wall}, measured from $P_0$.
The link chart starts at $s=\Upsilon H$ and has $r<2C_6H$. It lies outside $\Omega_i$ for
$s\ge4\Upsilon H$. The overlap therefore lies in the collar
$\Upsilon H<s<4\Upsilon H$,
where $I_{\mathrm{room}}=\mathcal L+\alpha r^2$. This is \eqref{an:link} with
$\vartheta=1$ and $a_0=\mathcal L$.
\end{proof}

The constants in Lemma~\ref{lem:assembly} are uniform for two different
reasons. The value estimate absorbs the child's contribution through
$S'\le S/2$. For the derivative estimates, \eqref{an:inactive} makes
the parent clip inactive on every child chart. At a point on several
such charts one may use any of the agreeing local formulas, by
Lemma~\ref{lem:patch}. Going up one generation therefore takes a
maximum of smoothness bounds and a minimum of positive gradient
bounds in complete rooms. Neither operation incurs a factor depending
on the depth.

\subsection{Comparing exact replies on two realizations}\label{app:comparison}

\begin{lemma}\label{lem:compare}
Consider two realizations with the same root domain, scales, public
field and local construction rules, each complete or stopped at a room.
Their routes and numbers of rooms may differ. Mark all root pieces.
Pair root pieces with root pieces. At later stages pair inner pieces
only within a pair of shared rooms. In each case require the same
piece type, scale and background.
An entrance, link, return with its turn, or exit cone is \emph{shared}
if its counterpart has the same center curve, level along that curve,
end sections, cap type and profile $\vartheta$ whenever applicable. A
room is shared if its counterpart has the same gate, frame, level and
mask. Recursively mark and compare the inner pieces of each shared
room. Stop descending at unshared rooms.

Let $\Sigma$ be a closed set containing, for both realizations, the
modified regions of all marked unshared pieces and the envelopes of
all marked unshared rooms. One may use the union of the corresponding
enclosures in Table~\ref{tab:atlas}. Then the two
functions $F$ and $F'$ satisfy $F=F'$ and $\nabla F=\nabla F'$ on the
complement of $\Sigma$.
\end{lemma}
\begin{proof}
The set $\Sigma$ is closed, so it
suffices to prove $F(q)=F'(q)$ for $q\notin\Sigma$. A shared piece other
than a room has the same chart and the same formula in both realizations,
since these are determined by its curve, its level, its profile, the
standing constants and the field it modifies. A shared room has the same
function $\mathcal C$ and the same chart.

We first prove, by induction on the number of generations below a shared
room, that its two inner functions satisfy $I(q)=I'(q)$ for every
$q\notin\Sigma$ in its chart. By Lemma~\ref{lem:patch}, $I(q)$ is the
value at $q$ of the formula of any inner piece of the first realization
whose chart contains $q$, and $I(q)=\mathcal C(q)$ if there is none. Suppose that
some shared inner piece has $q$ in its chart. If it is not a room, its
formula has the same value at $q$ in both realizations. If it is a room
of the child, its formulas are $s_S(I_1(q),A_i+x)$ and
$s_S(I_1'(q),A_i+x)$ with $I_1(q)=I_1'(q)$ by the induction hypothesis.
In both cases $I(q)=I'(q)$. Suppose now that no shared inner piece has
$q$ in its chart. Every inner piece whose chart contains $q$, in either
realization, is then not shared, so $q$ is outside its modified region and its
formula equals $\mathcal C(q)$ at $q$, by Lemma~\ref{lem:assembly}(a) in the case
of a room of the child. Hence $I(q)=\mathcal C(q)=I'(q)$.

The same argument at the root, with $\ell$ as the background and
$s_D(I,\ell)$ as the formula of a shared room, gives $F(q)=F'(q)$.
An unshared room cannot affect $q$ because its envelope is in $\Sigma$.
The complement of $\Sigma$ is open in the common ambient neighborhood,
so equality of the functions there also gives equality of their gradients.
\end{proof}

One may subdivide a straight stretch at two distinct transverse cuts,
keeping the original level and arc-length origin on the overlapping
subcharts. For example, fix the return and change only the outgoing
direction at $P$. End the early chart at $x_*-2h$ and begin the late
chart at $x_*-4h$, using cuts in the foot parameter. Both cuts lie on
the horizontal part before the turn, which starts at $x_*-h$.
The early chart is identical for both directions. Its normal sections
have radius $2r_\alpha<h/4$, and Lemma~\ref{lem:normal} identifies the
same feet on either extension. The late chart ends $h$ past $P_0$, so
it lies within $O(h)$ of $P$. Both late charts and both cone changes
are therefore covered by the same ball $\Bball(P,C_{\rm stop}H)$.
An interpolated link level can change along the entire link, which
then counts as unshared even where its center curve stays fixed.

\subsection{Proof of the realization proposition}\label{app:conclude}
\begin{proof}
We now prove Proposition~\ref{prop:realization}.
Consider a root with its public field $\ell$, which satisfies
(X1)--(X3) by Appendix~\ref{app:layout} (for the deterministic root by Appendix~\ref{app:det-smooth}). Its pieces are the entrance, the
rooms and the links, the last link carrying the cap. We apply
Lemma~\ref{lem:patch} with $\underline\Phi=\ell$ on a neighborhood
$\mathcal O$ of the domain. Hypothesis (ii) holds by the definition of the
modified regions. Two charts meet only if
the pieces are consecutive, by the separation property of the
layout. A room and an adjacent link have equal
formulas on the intersection of their charts by
Lemma~\ref{lem:assembly}(d), and this covers the entrance, which is
\eqref{an:link} with $\vartheta\equiv0$. For (iii), define the closed room change as the closure in $\mathcal O$ of $\{q\in\Omega_i:\Phi_{\mathrm{room}}(q)\ne\ell(q)\}$. By Lemma~\ref{lem:assembly}(a) and closedness it lies in $\Sigma_i$. The link and entrance estimates bound their closed changes by $r\le C_6H$. Lemma~\ref{lem:coverage} therefore applies. Only the arrival cut of the entrance and the departure cut of the capped last link require neighboring rooms at the two ends of the path. Thus $F$ is well defined and equals $\ell$ outside the modified regions. Locally it is always $\ell$ or one of the formulas.

\emph{Regularity.} The gradients of $\ell$ and of all formulas are
locally Lipschitz with a constant $M_\flat$ independent of the depth, by
(X2), Lemma~\ref{lem:assembly}(b) and the estimates for the entrance, the
links and the cap. The domain is convex. By Lemma~\ref{lem:patch},
$\Lip_C(\nabla F)\le M_\flat$.

\emph{Values.} Every formula is an exterior clip, so $F\le\ell$, and
$\ell(q_{\mathrm{in}})=R(c)=0$. On a through-link, \eqref{an:linkdepth} and the nonnegative radial term give $U\ge\ell-(K_\ell+M_0+M_1+1)D$. The entrance satisfies the same bound because its level is at least $-M_0D$ even on its rear cap. On the terminal cap, completing the square gives $U\ge A_J-1/(4\alpha)$, which suffices by \eqref{an:depth}. The same argument uses $A_{\rm end}$ for a provisional terminal. In each case $F\ge\min(U,\ell)-D/4\ge\ell-(K_\ell+M_0+M_1+2)D$. On a room,
$F\ge\min(A_i-K_FS,\ell)-D/4$ by Lemma~\ref{lem:assembly}(a), and
$A_i\ge\ell-(K_\ell+M_0+M_1)D$ by \eqref{an:depth}. Elsewhere
$F=\ell$. The public field is nonnegative in the whole space and at least
$-K_\ell D$ on the cube by \eqref{geo:bounds}. Hence
$F(q_{\mathrm{in}})-\inf_CF\le(2K_\ell+M_0+M_1+K_F+2)D$.

\emph{Residual.} The modified regions lie in the interior of the domain,
with clearance at least a fixed multiple of $N$ on the cube. Consequently
$\rho_F=\norm{\nabla F}$ there. Every room of a completed path has
gradient norm at least $c_\flat$ by Lemma~\ref{lem:assembly}(c).
The regular link charts have lower bound $c_\angle^2/4$ by
\eqref{an:linkgrad}, and the root entrance has lower bound
$\delta_0/8$ by \eqref{an:entrgrad}. The modified part of the forward
cap is contained in $\Bball(p_J,C_6H)$. Outside the closed modified
regions, $F=\ell$ locally. The public field has a feasible unit direction
of descent of slope at most $-\delta_0$ outside the unit ball about $c$,
by Appendix~\ref{app:layout}, and for every feasible unit direction $v$
one has $\rho_F(q)\ge-\ip{\nabla F(q)}{v}$. In the interior the residual
equals the gradient norm. The unit ball about $c$ lies in the pure tube of
the entrance. This proves \eqref{eq:physical} with
\[
 M=\max\big(M_\flat,\ C_6,\ 2K_\ell+M_0+M_1+K_F+2\big),\qquad
 c_{\mathrm{res}}=\min\big(c_\flat,\ \delta_0/8\big),
\]
where $D,H$ denote root scales.

\emph{Modified regions and dependence.} A room is enclosed by
\eqref{an:envelope}. Its broad formula and its straight private entrance,
when installed, are fixed by the gate, frame, level and public data,
including any prescribed mask. In a leaf we count the entire narrow
chart, including the turn, in the private enclosure. The return and
turn change the inner field only within $r_\alpha=O(h)$. The cone
changes it only where $0\le s\le4\Upsilon H$ and $r\le\gamma(h+s)$.
This cone change, including its closure, lies in
$\Bball(P,C_{\rm stop}H)$ by Lemma~\ref{lem:cone}. After clipping,
the cone change from the broad formula also requires $r\le C_6H$.
Each link modifies the exterior only for $r\le C_6H$. Its level
\eqref{eq:link-profile} uses the departure level determined by the
private arc length, the route to the next gate and the prescribed
arrival data. No private data of the arriving room enter. Finally,
for a realization stopped at a room the same patching argument applies
with the outgoing set of that room omitted. This proves well-definedness
also in that case, without asserting a residual bound at the unfinished gate.
\end{proof}

\FloatBarrier

\section{Oriented paths and masked rooms for the deterministic lower bound}\label{app:adversary}
We use the root scales \eqref{t3:sc}--\eqref{t3:sc2} of Section~\ref{sec:det-construction}. The online path argument in Section~\ref{app:det-route} uses only the distribution of weights on the grid. Section~\ref{app:det-field} constructs the public field and the connecting links. Section~\ref{t3:masksec} constructs the rooms and shows how the masks preserve earlier oracle replies.

\subsection{Oriented grid paths that avoid dense queries}\label{app:det-route}
On $G=\{0,\ldots,n-1\}^d$, orient the edges parallel to the $i$-th axis by
\begin{equation}\label{t3:orient}
 \varsigma_i(v)e_i,\qquad \varsigma_i(v)=(-1)^{\sum_{k>i,\ k\ge3}v_k}.
\end{equation}
The sign $\varsigma_i$ is constant along such an edge. In particular, the first two axes have the same sign. Fixing all coordinates above $j$, we call the remaining grid a $j$-box. Let the oriented coordinate $s_i(v)$ be $v_i$ if $\varsigma_i=1$ and $n-1-v_i$ otherwise. The entrance set $E_j$ is defined by $s_i<n/8$ for all $i\le j$, and the exit set $X_j$ by $s_i\ge 7n/8$ for all $i\le j$.

Each vertex has a nonnegative, nondecreasing weight. A vertex is \emph{heavy} if its weight is at least one and \emph{light} otherwise. The path may pause at the midpoint of an edge parallel to axis~1. At each such \emph{stay}, an arbitrary update may distribute weight anywhere on the grid, with total increment at most $\nu$, where $\nu$ is a sufficiently small positive constant. We choose the next portion of the path after observing the update. No updates occur between stays.

The main difficulty in joining paths in successive layers is that a future update could block the column we intend to use. We therefore postpone the choice of a layer's exit until its last update. The following assertion quantifies the freedom we need. Put
\[
 T_2=\lfloor n/32\rfloor,\qquad T_j=\lfloor n/16\rfloor T_{j-1}\quad(j\ge3).
\]
\paragraph{Induction assertion $\mathcal P_j$.}
There exists $\xi_j>0$ depending only on $j$ such that for every $\epsilon_j>0$ one can choose $c_j,\upsilon_j>0$ such that the following holds for $0<\nu\le\upsilon_j$ and all sufficiently large $n$. If a $j$-box initially has total weight at most $c_j n^{j-1}$, all but at most $\epsilon_j n^j$ of its entrances admit a strategy with the following guarantees for every sequence of updates, including updates chosen in response to the path so far. When the initial weight is zero, every entrance admits it.
\begin{enumerate}
\item Starting at the entrance, make the first stay on the very first edge and make $T_j$ stays in total. Every new piece uses only vertices that are light when chosen. Both endpoints of each stay edge are light on arrival and remain light through that update.
\item After the last update, at least $\xi_j n^j$ distinct exits are each reachable by a light continuation of length $O_j(n)$ from the \emph{same} last midpoint. With any one of these continuations, the whole path is simple, follows \eqref{t3:orient}, and uses $O_j(n^{j-1})$ edges. All stay edges are distinct.
\end{enumerate}
Each choice uses only the current weights and the path so far. If several paths satisfy a test, one can take the first in a fixed ordering. A stay merely interrupts the traversal of one edge. We count that edge once. Earlier pieces need not remain light. We always take $\upsilon_j\le c_j$. Throughout a run in a $j$-box, the total weight in it is then at most $2c_j n^{j-1}$, since $T_j\le n^{j-1}$ and $T_j\nu\le c_j n^{j-1}$. This bound allows all updates to concentrate in that box.

We start in the plane, where the path can change its second coordinate before crossing an unsafe column.

\begin{lemma}\label{t3:planar}
Assertion $\mathcal P_2$ holds with $\xi_2=1/256$.
\end{lemma}
\begin{proof}
Use oriented coordinates $(t,y)=(s_1,s_2)$. A step goes right by one edge and then up by zero, one or two edges. We may stay halfway along the horizontal edge. Write $a_s$ for the current total weight of columns $s$ and $s+1$, extending the weights by zero outside the box. With $\tau=1/100$, call a column index $t\ge0$ \emph{safe} if
\begin{equation}\label{t3:safe}
 \sum_{s=t}^{t+r-1}a_s\le\tau r\qquad\text{for every integer }r\ge1.
\end{equation}
The case $r=1$ protects the stay edge. The longer intervals allow us to cross unsafe columns after the update, as illustrated in Figure~\ref{fig:t3-safe}.

\begin{figure}[htbp]
\centering
\begin{tikzpicture}[x=1cm,y=0.5cm,font=\footnotesize, line cap=round,line join=round]
 \foreach \x in {0,6.8} {
  \fill[zteal!13,rounded corners=2pt] (\x-0.43,-0.45) rectangle (\x+0.43,4.45);
  \node[ztealdk] at (\x,5.05) {safe};
 }
 \fill[zcoral!10,rounded corners=2pt] (0.67,-0.45) rectangle (6.13,4.45);
 \node[zcoraldk] at (3.4,5.05) {skipped for stays};
 \foreach \x in {0,1.2,4.4,5.6,6.8,8} {
  \draw[zgraylt,thin] (\x,0)--(\x,4);
  \foreach \y in {0,...,4} {\fill[zgray] (\x,\y) circle (1pt);}
 }
 \foreach \y in {0,...,4} {
  \draw[zgraylt,thin] (0,\y)--(1.9,\y) (3.7,\y)--(8,\y);
  \node[zgraydk,left] at (-0.5,\y) {$\y$};
 }
 \node at (2.8,2.7) {$\cdots$};
 \draw[ztealdk,line width=1.15pt] (0,0)--(1.2,0)--(1.2,1)--(1.9,1)
    (3.7,1)--(7.4,1);
 \draw[ztealdk,densely dashed,line width=1pt] (1.9,1)--(3.7,1);
 \foreach \x/\y in {0/0,1.2/0,1.2/1,1.2/2,5.6/0,5.6/1,5.6/3,5.6/4}
    {\fill[ztealdk] (\x,\y) circle (2pt);}
 \foreach \x in {4.4,6.8} {\foreach \y in {0,...,4}
    {\fill[ztealdk] (\x,\y) circle (2pt);}}
 \foreach \x/\y in {0.6/0,7.4/1} {
   \draw[draw=black,fill=white,line width=0.9pt] (\x,\y) circle (3pt);}
 \draw[zcoraldk,line width=1.5pt] (5.49,1.78)--(5.71,2.22) (5.49,2.22)--(5.71,1.78);
 \foreach \x/\lab in {0/t,1.2/t+1,4.4/k-1,5.6/k,6.8/{t'=k+1}}
   {\node at (\x,-1) {$\lab$};}
 \fill[ztealdk] (8.85,3.4) circle (2pt);
 \node[right] at (9.05,3.4) {reachable endpoint};
 \draw[zcoraldk,line width=1.5pt] (8.74,1.78)--(8.96,2.22) (8.74,2.22)--(8.96,1.78);
 \node[right] at (9.05,2) {heavy vertex};
 \draw[black,fill=white,line width=0.9pt] (8.85,0.6) circle (3pt);
 \node[right] at (9.05,0.6) {stay};
\end{tikzpicture}
\caption{Crossing unsafe columns. Start at $(t,0)$, put weight one at $(k,2)$ with $k=t+199$, and put zero elsewhere. With no update, $t$ is safe, but $t+1,\ldots,k$ are unsafe because the heavy vertex contributes to both $a_{k-1}$ and $a_k$ (only $a_k$ for a start at $k$). The path shown in green stays at $t$ and $k+1$. Dots show alternative endpoints in the displayed rows before committing to that path.}
\label{fig:t3-safe}
\end{figure}
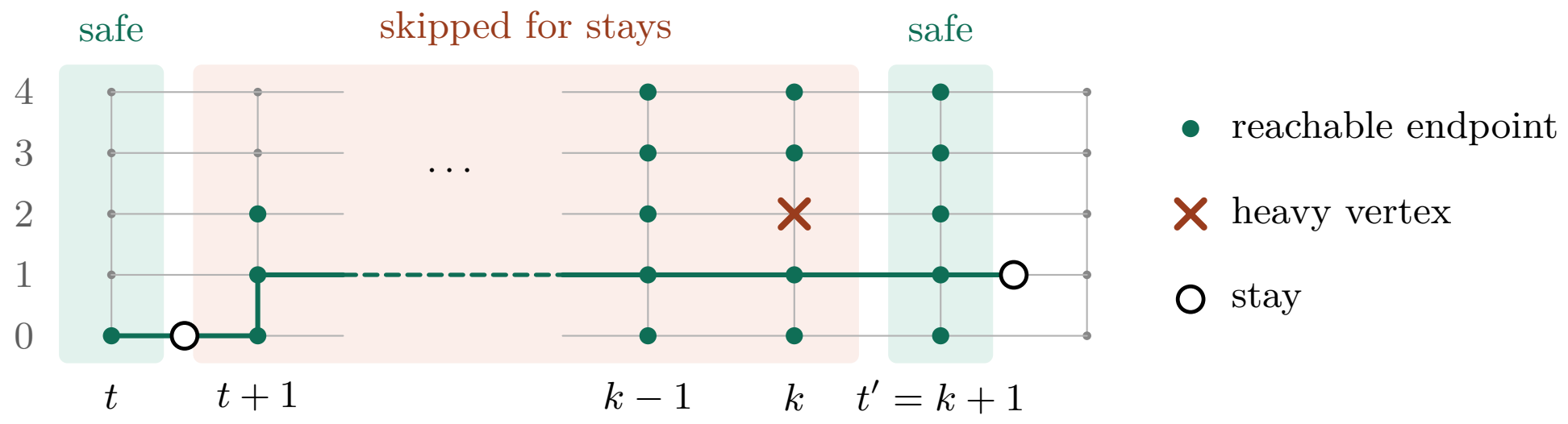

\emph{Finding the next safe column.}
Scan from the left. At each unsafe index take a witnessing interval from \eqref{t3:safe} on which the inequality fails, and resume the scan just beyond that interval. The disjoint intervals cover all unsafe indices. Initially the sum of their lengths is at most $2c_2n/\tau$, since each column contributes to at most two $a_s$. This excludes at most $2c_2n^2/\tau$ entrances and none at zero weight. Choose $c_2$ so that $2c_2/\tau\le\epsilon_2$ and $1/32+4c_2/\tau<1/8$. Take $\upsilon_2=\min\{c_2,\tau/4\}$.

Start at any remaining entrance. Whenever we stay at a safe $t$, the two incident columns have total weight at most $\tau+\nu<1$ even after the update. If another stay is required, let $t'>t$ be the first safe index for the updated weights. Such an index exists because the extended columns beyond the box have zero weight. In the scan of $[t+1,t')$, a witness extending past $t'$ can be truncated there, since its suffix starting at $t'$ satisfies \eqref{t3:safe}. Thus, with $a_s^+$ denoting the updated sums,
\[
 t'-t\le1+\tau^{-1}\sum_{s=t+1}^{t'-1}a_s^+ .
\]
The skipped intervals of column indices in successive transitions are disjoint, although their column pairs may overlap. By monotonicity we can bound all their sums using the weights at the most recent update. Hence the cumulative advance, including the proposed transition, is at most $T_2+4c_2 n/\tau<n/8$. Every proposed stay is therefore at $t'<n/4$, and any path following the step rule to that column has height below $3n/8$.

\emph{Reaching the selected column.}
Freeze the updated weights and temporarily allow all integer heights, assigning weight zero outside the box. From the left endpoint $(t,y)$ of the current stay edge, let $U_r$ be the attainable heights in column $t+r$ after $r$ light steps, with $U_0=\{y\}$. The first half of the first horizontal edge is already fixed, as required by the step rule. If $U_r$ is nonempty, $U_r+\{0,1,2\}$ contains $U_r$ and the two integers immediately above its maximum. Choose one extension to each candidate height in this sumset. If a heavy vertex of height $z$ in the new column blocks such an extension, the endpoint must be at $z,z+1$ or $z+2$, since all vertical moves are upward in that column and there are at most two. Thus if $h_s$ counts heavy vertices in column $s$ after the update,
\[
 |U_{r+1}|\ge |U_r|+2-3h_{t+r+1}.
\]
For every $r\ge1$, safety \emph{before} the update implies
\[
 \sum_{i=1}^r h_{t+i}\le\sum_{s=t}^{t+r-1}a_s^+\le \tau r+2\nu,
\]
because each unit of added weight enters at most two sums. Induction now gives
\[
 U_r\subseteq [y,y+2r]\cap\mathbb Z,\qquad
 |U_r|\ge 1+2r-3(\tau r+2\nu)>0.
\]
In particular the recurrence never encounters an empty set. At $r=t'-t$ choose any witnessing path and advance to the next stay. The preceding height bound keeps the entire path inside the box.

\emph{Keeping many exits.}
After the last update, use the same argument for each integer $u\in[7n/8,n)$ with $r=u-t$. Since $t<n/4$ and $y<3n/8$, the interval $[y,y+2r]$ contains $[7n/8,n-1]$. Fewer than $n/16$ integers of the larger interval are missing from $U_r$, since $3(\tau r+2\nu)<n/16$. Monotonicity in height keeps each path to an in-box endpoint inside the box. There are at least $(n/8-1)(n/16-1)\ge n^2/256$ exits for large $n$. All choices share the path up to the last stay. Both coordinates are nondecreasing and every edge increases one of them, giving simplicity, distinct stay edges and length at most $2(n-1)$.
\end{proof}

To pass from $j-1$ to $j$ dimensions, we join paths in successive layers while keeping several exits available until the last update.

\begin{lemma}\label{t3:layers}
For $3\le j\le d$, assertion $\mathcal P_{j-1}$ implies $\mathcal P_j$ with $\xi_j=\xi_{j-1}/40$.
\end{lemma}
\begin{proof}
Fix $\epsilon_j>0$. Choose $\epsilon_{j-1}<\min\{\epsilon_j/2,\xi_{j-1}/4\}$, take $c_{j-1}$ from $\mathcal P_{j-1}$, and then choose $c_j>0$ so small that
\[
 \frac{c_j}{c_{j-1}}+\epsilon_{j-1}\le\epsilon_j,\qquad
 \frac18+\frac1{16}+\frac{4c_j}{c_{j-1}}<\frac12,\qquad
 2c_j+\epsilon_{j-1}<\frac{\xi_{j-1}}2.
\]
Set $\upsilon_j=\min\{c_j,\upsilon_{j-1}\}$, so that the lower-dimensional guarantee is available on every selected layer. Order the $(j-1)$-dimensional layers by $s_j$. A layer is \emph{usable} if its current total weight is at most $c_{j-1}n^{j-2}$. At the start at most $c_j n/c_{j-1}$ layers fail this test. In each usable layer at most $\epsilon_{j-1}n^{j-1}$ entrances fail the induction assertion. Together these exclusions remove at most $\epsilon_j n^j$ entrances from $E_j$, and none when all weights vanish.

\emph{Selecting layers.}
Run the lower-dimensional strategy to its last update in the starting layer. Repeat in a total of $\lfloor n/16\rfloor$ layers, each time taking the first later usable layer of opposite index parity. Test usability only before starting a layer. Subsequent updates are covered by the strategy in that layer. By monotonicity and the total weight bound, at most $2c_j n/c_{j-1}$ layers have ever failed the weight test at any stage. For each transition the candidate distances are $1,3,5,\ldots$, and each rejection adds two to the distance. Rejected indices in different transitions are disjoint. Thus even if we extend the list by fictitious empty layers, every selected index is below
\[
 n/8+\lfloor n/16\rfloor+4c_j n/c_{j-1}<n/2.
\]
All selected layers are real.

\emph{Connecting two runs.}
After the last update of a run, at least $\xi_{j-1}n^{j-1}$ lower-dimensional exits remain available. Project each along axis $j$ to the new layer, holding the lower physical coordinates fixed. By \eqref{t3:orient}, the odd change in $v_j$ flips every lower sign. Each lower exit coordinate $s_i\ge7n/8$ becomes $n-1-s_i<n/8$, so the projected points are distinct entrances. Discard every exit whose axis-$j$ column contains a heavy vertex anywhere in the box. At most $2c_j n^{j-1}$ columns are lost, since each contains at least one unit of weight. Discard at most $\epsilon_{j-1}n^{j-1}$ further exits whose projections fail the next layer's induction guarantee. The choice of $c_j$ leaves at least one exit. Only now choose the tail to that exit. Follow it, cross along the light column and begin the next run. There is no update until the first stay of that run.

\emph{Finishing the path.}
After the final run discard only the columns containing a heavy vertex. More than $(\xi_{j-1}/2)n^{j-1}$ columns remain. Each reaches every layer with $s_j\ge7n/8$ of the same parity as the last run. There are at least $n/20$ such layers for large $n$. The lower signs are unchanged at each destination, giving at least $\xi_j n^j$ distinct exits in $X_j$ with a common prefix and tails of length $O_j(n)$. The total length is $O_j(n(n^{j-2}+n))=O_j(n^{j-1})$. Each run is simple by induction. The connecting segments increase $s_j$ strictly, and each intervening layer is crossed only once, so no vertex or stay edge repeats. The first stay is on the first edge of the initial run and every edge has the prescribed orientation.
\end{proof}

At the root, the path starts at the origin and all initial weights are zero. We record the resulting guarantee.

\begin{lemma}\label{t3:route}
There is a constant $\nu_*>0$, depending only on $d$, with the following property for sufficiently large $n$ and updates of total weight at most $\nu_*$ each. Starting at the origin with all weights zero, one can make $T_d\asymp_d n^{d-1}$ stays in $G$ in succession, the first at the midpoint of the edge from $0$ to $e_1$. The total number of edges is $O_d(n^{d-1})$, and the path has no repeated vertices. The edge of each stay has light endpoints on arrival, and they remain light after the added weight. All grid vertices of each newly chosen piece are light when the piece is chosen. Every edge is traversed in the direction given by \eqref{t3:orient}, two consecutive edges never point in opposite directions, and the edges of different stays are distinct.
\end{lemma}
\begin{proof}
Lemmas~\ref{t3:planar} and~\ref{t3:layers} give $\mathcal P_d$. Fix $\epsilon_d=1/2$ and use the resulting $\nu_*=\upsilon_d$. At the origin every sign in \eqref{t3:orient} is positive, so the zero-weight clause permits this start. One may use any one of the final continuations, or truncate the route at the last midpoint for the capped departure. The recurrence gives $T_d\asymp_d n^{d-1}$. Two consecutive opposite edges would immediately revisit a vertex, contrary to simplicity.
\end{proof}

\FloatBarrier
\subsection{Geometry and public field of the oriented path}\label{app:det-field}
\subsubsection{The public field and the budget of the path}
Place the grid vertices at $g(v)=(0.20N,0.12N,\ldots,0.12N)+1000Lv$. The nominal gate $g_i$ of a stay is the image of the midpoint of its edge, at distance $500L$ from both endpoints, and the actual gate is $p_i=g_i+\Delta_i$ with $\norm{\Delta_i}\le\sigma L$, where $\sigma$ is a small constant. Set $\Delta_0=0$. The forward axis of a gate is $e=\varsigma_1(v)e_1$ for either endpoint $v$ of the stay edge, and its escape axis is $e_d$. Let $c=(0.06N,0.08N,\ldots,0.08N)$. From $c$, go first along axis 1 to $q_1=0.12N$, then move all other coordinates together to $0.12N$ while keeping the first coordinate fixed, and finally go along axis 1 to the first gate. Smooth the polygonal line by convolution in arc length with a nonnegative even smooth kernel of radius $10^{-4}N$, keeping the straight lines at both ends. This arc before the first gate is called the root entrance.

Let $\psi$ be the Huber function, with $\psi(0)=0$ and $\psi'(u)=\max(-1,\min(1,u))$, and put
$$
 \Phi_2(q)=\psi(q_1-c_1)+\delta_0\psi(q_2-c_2).
$$
For $j\ge3$, let $\bar\varsigma_j$ (the analogue of the sign profile $\varsigma_j$ of Appendix~\ref{app:layout}) equal $(-1)^{v_j}$ on the plateau about $g(v)_j$, change monotonically by a fixed smooth step in the middle third of each gap, and extend the first and last plateaus constantly beyond the boundary. Let $G_j(0)=0$ and $G_j'=|\bar\varsigma_j'|$, and put
\begin{equation}\label{t3:field}
 E_i^*=N+\sup|\Phi_i|,\qquad
 \Phi_j=\bar\varsigma_j(q_j)\Phi_{j-1}+\delta_0\psi(q_j-c_j)+2E_{j-1}^*G_j(q_j),
 \qquad \ell=\Phi_d ,
\end{equation}
where the supremum is taken over $[-1,N+1]^d$. Compared with the public field of the cube in Appendix~\ref{app:layout}, the second coordinate no longer flips the first, which saves a factor $n$. Indeed $E_2^*=O(N)$ and $E_j^*=O(n E_{j-1}^*)$, so
$$
 \norm{\ell}_\infty=O(Nn^{d-2})=O(D),\quad
 \norm{\nabla\ell}_\infty=O(1+D/N)=o(H),\quad
 \Lip(\nabla\ell)=O(1+D/(NL))=O(1).
$$
Indeed, the profile and $G_j$ both have first derivative $O(1/L)$ and second derivative $O(1/L^2)$. On each transition $G_j'$ equals one fixed sign times $\bar\varsigma_j'$, with flat joins. At each stage the first derivative increases in norm by at most $O_d(1+E_{j-1}^*/L)$ and the second derivative by at most $O_d(1+E_{j-1}^*/L^2+\norm{\nabla\Phi_{j-1}}_\infty/L)$ almost everywhere. All first derivatives are locally Lipschitz by the product rule and the Lipschitz property of $\psi'$, so the bounds also apply across the Huber joins. Summing over the $d-2$ stages and using $E_{d-1}^*=O_d(Nn^{d-3})$ gives the two derivative bounds, since $N=10^5nL$ and $D\asymp_d Ln^{d-1}$.

If some coordinate $j\ge3$ has left its initial plateau, choose the largest such $j$. Then the signs of all higher axes are $+1$ and $q_j-c_j>1$, and $|\Phi_{j-1}|\le E_{j-1}^*-N$ gives $\partial_j\ell\ge\delta_0+E_{j-1}^*|\bar\varsigma_j'|$, while $-e_j$ is a feasible direction. Otherwise $\ell$ equals the Huber field $\psi(q_1-c_1)+\delta_0\sum_{j\ge2}\psi(q_j-c_j)$ centered at $c$. In this latter case, outside the open unit ball about $c$, the gradient norm is at least $\delta_0$. The negative gradient points into the cube at each active face, so its normalization gives a feasible unit descent direction. Thus in both cases the normal-cone residual is at least $\delta_0$ outside that ball, including on the boundary. The root entrance covers the ball (Appendix~\ref{app:root-cap}).

In the $30L$-neighborhood of the grid path all $q_j-c_j$ exceed one. On a plateau about a vertex $v$ the gradient has components
\[
 \partial_1\ell=\varsigma_1(v),\qquad
 \partial_i\ell=\delta_0\varsigma_i(v)\quad(2\le i\le d).
\]
This gives $\nabla\ell=e+O_d(\delta_0)$ near each room. Along an edge parallel to axis $j\ge3$ the other sign profiles are constant. The product of the higher signs equals $\varsigma_j(v)$, so throughout its $30L$-neighborhood
\[
 \varsigma_j(v)\partial_j\ell
 =\delta_0+\bar\varsigma_j'(q_j)\Phi_{j-1}+2E_{j-1}^*|\bar\varsigma_j'(q_j)|
 \ge\delta_0+E_{j-1}^*|\bar\varsigma_j'(q_j)|.
\]
The orthogonal component is $O_d(1)$ there. Edges on axes 1 and 2 lie entirely on plateaus. Thus on oriented edges and their small perturbations,
\begin{equation}\label{t3:angle}
 \langle\nabla\ell,t\rangle\ge c_\angle\norm{\nabla\ell},\qquad
 \norm{\nabla\ell}\ge c_\angle>0 ,
\end{equation}
where $t$ is the unit tangent. Take $\delta_0$ small enough for the conditions of the rooms and of the departures, and then $\sigma$ small enough to preserve \eqref{t3:angle}. At a corner both oriented unit directions have uniformly positive projection on the normalized gradient. By the triangle inequality this lower bound persists for the normalized positive combinations of the two velocities produced by smoothing.

\subsubsection{Geometry and locality of the links}\label{t3:geom}
Translate each traversed grid vertex independently by a vector of norm at most $\sigma L$. Near the nominal gate $g_i$ we insert the following points.
\begin{itemize}
\item On the approach to a gate other than $p_0$, insert $g_i-120Le+\Delta_i$. After smoothing, the last $119L$ leading to the gate are straight.
\item From the stop $P$ of the room, pass in turn through
$$
 g_i+40Le+20Le_d+\xi,\qquad g_i+80Le+\xi,\qquad g_i+120Le+\xi ,
$$
where $\xi$ is a fresh translation on the finite lattice in \eqref{t3:lattice}. Then go to the translated vertex at the end of the current horizontal edge and continue along the chosen grid route. A provisional termination may cap the link directly at $120L$. The part from $P$ to this point is called the short departure below.
\end{itemize}
To form the reference curve, give each segment one unit of time and convolve with an even kernel of radius $10^{-4}$, nonnegative with integral one, after extending the first and last segments affinely. The short reference curve for a cap uses this rule on the three segments from $P$ through the $120L$ point. Only after convolution do we insert the turn of size $O(h)$ at $P$, as in Appendix~\ref{app:private}. The first velocity is $40Le+20Le_d+O_d((\sigma+\delta)L)$, so both forward and escape projections of its unit direction are at least $\kappa=1/3$ for small $\sigma,\delta$. The next segment has vector $40Le-20Le_d$, with normalized forward projection $2/\sqrt5$, and the third is parallel to $e$. Both additional turns lie on plateaus where $\nabla\ell=e+O_d(\delta_0)$. The remaining grid segments deviate from their prescribed directions by $O_d(\sigma)$. This geometry therefore satisfies \eqref{t3:angle}, also in its $O(H)$-neighborhood.

Each ordinary segment stays within $O(\sigma L)$ of its nominal edge. Convolution moves it by at most another $0.11L$. The short departure has transverse offset below $25L$ and lies more than $300L$ from the nearest grid vertex. Nonadjacent grid edges are at distance at least $1000L$ from each other. Simplicity implies that two traversed edges meeting at a vertex are consecutive and that no edge is immediately reversed. At a grid corner the two nominal velocities are parallel or orthogonal. Both perturbed velocities have projection $\gtrsim L$ on the nominal unit bisector. The same bound holds at the extra bends using $e$ in place of the bisector. Distinct bends are separated by $\gtrsim L$. Since the velocities are $O_d(L)$, convolution preserves a lower speed bound $\gtrsim_d L$ and a uniform positive tangent projection through each bend. This separates the two incident parts except in a common arc near their join. More explicitly, points of such an arc at mutual distance $O(H)$ are at arc length distance $O_d(H)$ by integrating the projection. The same argument applies along the whole short departure. Together with the clearance of nonadjacent edges, this rules out distant competing feet in an $O(H)$ tube. The first three time derivatives of the rounded reference curve are $O_d(L)$ by the fixed smoothing kernel. After reparametrization by arc length the curvature of a regular link and its derivative are $O(1/L)$ and $O(1/L^2)$, respectively. Lemma~\ref{lem:normal} thus applies to its normal coordinates. The straight pieces on both sides of a gate leave enough room for the matching collars of Appendix~\ref{app:analytic}.

We charge the nominal distance traveled along the grid from the first stay, divided by $1000$. A full edge thus contributes $L$ and a half edge contributes $L/2$. Reserve an additional $L$ for the final capped departure. By Lemma~\ref{t3:route} and \eqref{t3:sc}, the total budget is at most $C_dn^{d-1}L+L\le D$ for sufficiently small fixed $c_0$ and sufficiently large $D$. Assign the reference level
$$
 A_i=-M_0D-M_1 \bud_{0i},
$$
to gate $i$, where $\bud_{0i}$ is the cumulative budget from the first gate, fixed on arrival. If two successive stays are separated by $a$ nominal edge lengths, then $a\ge1$ and the intervening link has $a+O(1)$ segments. Each takes unit time at speed comparable to $L$ even after rounding. The two partial edges alone give length $\gtrsim L$, and for large $a$ the full edges give $\gtrsim aL$. Removing the room and matching collars costs $O_d(S+H)$, so the charged length is comparable to the budget $aL$. For the capped short departure the length is comparable to $L$. Both comparisons are uniform over the shifts and all sufficiently small $\delta$. The level of the provisional terminal $p_{\rm end}=g_i+120Le+\xi$ is set to $A_{\rm end}=A_i-M_1 L$. We first choose $M_0,M_1$ large enough and then decrease $\delta$, so that the departure level differs from $A_i$ by less than $L/2$ as in Appendix~\ref{app:match}. Along a link use the formula \eqref{an:link} of a single tube. At the departure $\vartheta=1$, at a genuine arrival $\vartheta=0$, and at a cap $\vartheta$ stays $1$. At both ends $a_0$ has slope $-1$. In the middle \eqref{eq:link-profile} supplies the remaining decrease, so that $-C\le a_0'\le-1$ and $|a_0''|\le C/L$. The function $\vartheta$ is nonincreasing, with first two derivatives $O(L^{-1})$ and $O(L^{-2})$. The matching conditions of Appendix~\ref{app:analytic} confine each link modification to a tube of radius $O_d(H)$. Appendix~\ref{app:det-smooth} gives uniform smoothness and residual bounds for every completed realization. Changing the destination can affect $a_0$ and $\vartheta$ along the entire link, so we keep the entire tube disjoint from earlier queries.

\subsection{Masks for preserving earlier replies in fan-shaped rooms}\label{t3:masksec}
\subsubsection{The room and the directions excluded by old queries}
Take the actual gate as the origin and use the local coordinates $q=(x,y,z)$, $y\in\R^{d-2}$, with forward axis $e=\pm e_1$, intermediate axes $e_2,\ldots,e_{d-1}$ and escape axis $e_d$. The half-widths $a(x),b(x)$ of the cross section use the parameters \eqref{t3:sc2}. Both rise from zero to $W$ on $[0.10S,0.20S]$. Later $b$ drops to zero on $[0.76S,0.88S]$ and $a$ rises to $Y$ on $[S,1.25S]$. Each is constant outside its two transition intervals. All changes use a fixed smooth monotone step, rescaled to the given interval, with all derivatives vanishing at both ends. The definitions of $\mathcal P(x)$, $r_{\mathcal P}$, $V$ and $\varphi$ are the same as in \eqref{an:room}. Choose $\eta$ so small that $\varphi=x$ on the whole chart for $x\ge 0.10S$, that the first derivative of the vector of half-widths has norm at most $1/10$, and that its second derivative is $O(1/S)$. Concretely, one may take $\sqrt{d-2}\,\eta<0.02$ and then decrease $\eta$ further according to the derivative bounds of the fixed step function.

The open chart $\Omega_i$ used for the smooth gluing is $-2\Upsilon H<x<2S+2C_6H$, $r_{\mathcal P}<9\Upsilon H/8$, with constants chosen in Appendix~\ref{app:analytic}. To test old queries we enlarge the closed envelope to
$$
 \mathcal E^+=\{-C_E H\le x\le 2S+C_E H,\quad r_{\mathcal P}\le C_E H\},
$$
where $C_E$ is a fixed constant large enough to include the closed room envelope, the matching collars and the exit cone. Such a choice exists since the latter pieces stay within $O_d(H)$ of the sections and the half-widths have bounded slope. We treat the part of the outgoing tube outside the room separately. Take $K_0\ge4(C_E+2)$ and define the \emph{masking weight} of an old query $q$ by
\begin{equation}\label{t3:cost}
 \lambda(q)=
 \begin{cases}
 0,& q\notin\mathcal E^+,\\
 1,&q\in\mathcal E^+\ \text{and}\ (x\le S\text{ or }a(x)<K_0H),\\
 (H/a(x))^{d-2},&\text{otherwise}.
 \end{cases}
\end{equation}
\begin{lemma}\label{lem:lattice-debt}
For a fixed query $q$ and nominal gate $g_i$, take $\Delta_i$ uniform on $\mathcal D_L$ from \eqref{t3:lattice}. Write $R_i$ for the orthogonal map from ambient vectors to the gate frame. Then
\begin{equation}\label{t3:debt}
 \sum_{\Delta\in\mathcal D_L}\lambda\big(R_i(q-g_i-\Delta)\big)
 \le C L H^{d-1},\qquad
 \E_{\Delta_i}\lambda\big(R_i(q-g_i-\Delta_i)\big)\le C'/L .
\end{equation}
\end{lemma}
\begin{proof}
The gate frame uses signed coordinate axes, so $R_i\mathbb Z^d=\mathbb Z^d$. For any $q$, including a nonlattice query, the local points in the sum belong to a translate of the unit lattice. Dropping the constraint $\|\Delta\|\le\sigma L$ only enlarges the sum. The enlarged envelope meets $O(S+H+1)=O(L)$ distinct axial slices of this translated lattice.

Fix such an $x$. If $x\le S$ or $a(x)<K_0H$, then $a(x),b(x)=O(H)$ since $W=\delta^wH$. The section lies in a box of side $O(H)$ in every transverse coordinate. Its total weight is $O(H^{d-1})$ because $H\ge1$. Otherwise $b(x)=0$ and $a(x)\ge K_0H$. The $z$ interval has length $2C_EH$ and each $y$ interval has length at most $2(a(x)+C_EH)$. An interval of length $t$ contains at most $t+1$ points of a translated unit lattice, including both endpoints. The weighted count is therefore at most
\[
 C H a(x)^{d-2}\big(H/a(x)\big)^{d-2}=C H^{d-1}.
\]
Summing the slices gives the first inequality. Divide by $|\mathcal D_L|\gtrsim_d L^d$ and use $(H/L)^{d-1}=1/L$ from \eqref{t3:bal}. The estimate is uniform in the translation of the lattice, so it also applies to each entry of any list fixed before the draw.
\end{proof}
Let $\mathcal Q$ be the list of all queries made before the gate opens, written in its local coordinates below. Only translations with
\begin{equation}\label{t3:accept}
  \sum_{q\in\mathcal Q}\lambda(q)\le \tau_{\rm m},\qquad 0<\tau_{\rm m}<1,
\end{equation}
are accepted. The geometric estimates below are uniform in $\tau_{\rm m}$. In particular, the narrow body and the entrance contain no old queries.

\subsubsection{Restoring the public field near old queries}
Group the remaining old queries in $\mathcal E^+$ by $r\le a(x_q)<2r$, where $r=2^m K_0H$, $m=0,1,\ldots$, and let $\Theta_r=\{y_q/a(x_q)\}$ be the set of angular coordinates of a group. Take a smooth function $0\le g_r\le1$ that equals one on the $H/(2r)$-neighborhood of $\Theta_r$ and vanishes outside its $2H/r$-neighborhood, with $\norm{\nabla^j g_r}\le C_j(r/H)^j$ for $j=1,2$. For example, convolve the indicator of the union of the radius-$H/r$ balls with a smooth nonnegative kernel of mass one and radius $H/(2r)$. The $L^1$ norms of its derivatives give the asserted bounds regardless of the number of points. For an empty group set $g_r=0$. Take a smooth nondecreasing function $\chi_0$ that vanishes on $(-\infty,1/2]$ and equals one on $[1,\infty)$. Set $\mathcal C=\mathcal C_0+\mathcal M$ with $\mathcal C_0=A_i+\varphi+V$ and take the mask
\begin{equation}\label{t3:mask}
 \mathcal M(x,y,z)=K D\sum_r\chi_0(a(x)/r)\,g_r(y/a(x))\quad(x>S),
 \qquad \mathcal M=0\quad(x\le S).
\end{equation}
At each such query its own group has $\chi_0=g_r=1$, including when $a(x_q)=r$. Hence
$\mathcal C\ge A_i+KD\ge(K-M_0-M_1)D>\ell+D$
by the choice of $K$ in Appendix~\ref{app:constants} and the global
bound on the public field in Appendix~\ref{app:det-field}. Then the broad formula $s_D(\mathcal C,\ell)$ equals $\ell$ exactly in a neighborhood of the query. Moreover $\mathcal M\ge0$, so the modified region does not grow.

\paragraph{Smoothness.}
The contributing scales satisfy $r\le 2a$, and on the corresponding supports $\norm{y}_\infty/a\le1+(C_E+2)H/r\le5/4$. With $\theta=y/a$ we have $\norm{\nabla\theta}\lesssim1/a$ and $\norm{\nabla^2\theta}\lesssim1/a^2$. The first and second derivatives of each $g_r(\theta)$ are bounded by $C r/(Ha)$ and $C((r/(Ha))^2+r/(Ha^2))$, respectively, and the terms with derivatives of $\chi_0$ come only from $a\le r\le2a$. On these latter scales the first and second derivatives of $\chi_0(a/r)$ are $O(1/r)$ and $O(1/r^2+1/(Sr))$, respectively, and at most two such scales occur at a point. Since $r\ge K_0H$, $S\gg H$ and the dyadic sum of $(r/a)^j$ over $r\le2a$ is bounded for $j=1,2$, the product rule gives
$$
 \norm{\nabla\mathcal M}=O(D/H)=O(H),\qquad \norm{\nabla^2\mathcal M}=O(D/H^2)=O(1).
$$
Even when $\mathcal M$ reaches values of order $D\log D$, the additional second-order term of the exterior clip remains $O(1)$, since it involves only derivatives and the clipping scale. Near $x=S$ the mask vanishes identically since $a(S)=W<K_0H/2$. Thus the bounds extend across this section.

\paragraph{No additional stationary points.}
Within the chart $\Omega_i$, wherever the mask can be active, $b=0$, $a$ is nondecreasing, and $x>S$. For fixed $\theta$ and $z$, the curve $x\mapsto (x,a(x)\theta,z)$ has tangent
$$
 v=(1,a'(x)y/a(x),0).
$$
Along this curve $r_{\mathcal P}^2=a^2\sum_j(|\theta_j|-1)_+^2+z^2$ is nondecreasing, and so is every term of $\mathcal M$. Hence $\langle v,\nabla\mathcal C\rangle\ge1$. The bounds $\norm{\theta}_\infty\le5/4$ and $\sqrt{d-2}\,|a'|\le1/10$ give $\norm v\le2$. On the plateau, $\norm{\nabla\ell-e}\le\kappa/4$, so $\langle v,\nabla\ell\rangle\ge1-\kappa/2\ge1/2$. The gradient of the exterior clip is a convex combination of the two, so its norm is at least $1/4$.

\subsubsection{Keeping enough private exits}
Let $(x_f,y_f,z_f)$ be the virtual gate of the straight child, and let $\theta_f=y_f/W$. Take the private return
$$
 y(x)=a(x)\theta_f,\qquad z(x)=b(x)z_f/W,\qquad
 x_f\le x\le x_* = 1.7S+0.4S z_f/W .
$$
The stop is $P=(x_*,Y\theta_f,0)$. For each nonempty group
$\Theta_r$, exclude the closed $C_*H/r$-neighborhood of each of its
points, with $C_*$ a sufficiently large fixed constant. Denote the union
by $\mathcal B$. Each such neighborhood lies in an axis-parallel box of
side $2C_*H/r$. We bound the sum of their volumes, counting overlaps,
because a discrete law can charge a set of zero volume. For each
$\theta\in\Theta_r$ choose one query giving that direction. Its abscissa
satisfies $r\le a(x_q)<2r$, so $H/r\le 2H/a(x_q)$. The representatives
are distinct entries of $\mathcal Q$. By \eqref{t3:cost} and
\eqref{t3:accept},
\begin{equation}\label{t3:angles}
\begin{aligned}
 |\mathcal B|
 &\le \sum_r\sum_{\theta\in\Theta_r}
                   \left(\frac{2C_*H}{r}\right)^{d-2}\\
 &\le (4C_*)^{d-2}\sum_{q\in\mathcal Q}\lambda(q)
 \le C\tau_{\rm m} .
\end{aligned}
\end{equation}
If $\theta_f\notin\mathcal B$, then $\mathcal M$ vanishes identically on the closures of all open charts of the private return, the short turn and the exit cone, and on a neighborhood of them. Indeed, if the support of the mask met these closures, then $x>S$, some $r\le2a(x)$ would have the point in the closure of its support, and $\norm{y-a(x)\theta_f}\le C'H$. For the return, the last estimate follows by comparing with the graph at the nearest foot, using its bounded slope and the $O_d(h)$ chart radius. The turn and the entire cone chart lie within $O_d(H)$ of the stop, where $a=Y$. Thus $\theta_f$ would be within $(2+2C')H/r$ of $\Theta_r$, contradicting the exclusion. Here we take $C_*>2+2C'$ after fixing the cone and tube radii, $C_E$ and $K_0$, as in Appendix~\ref{app:constants}.

This also verifies that the old answers are exact. At each old query in $\mathcal E^+$ the mask is at least $KD>0$ and the broad formula equals $\ell$ on a neighborhood. The preceding separation keeps the return, turn and cone charts away from this point. In the body, which no old query has entered, the child and the private entrance use the original formulas. For the chosen translations and mask, this holds simultaneously for all private exits that are not excluded. The outgoing tube outside the room is kept away from the queries separately, in the proof of Lemma~\ref{t3:blocklem}.

A comparison with \eqref{t3:debt} shows that the proof uses a weighted count of lattice points in the root room. The front part of the fan alone has volume of order $S Y^{d-2}H\asymp L^{d-1}H$, and the estimate based on an ordinary volume of $O(L^{d-1})$ would no longer apply.

\FloatBarrier
\Needspace{10\baselineskip}
\section{Smooth realization at the deterministic root}\label{app:det-smooth}\label{t3:applocal}
We verify the hypotheses of Appendix~\ref{app:analytic} for the deterministic root of Section~\ref{sec:det-construction}. All descendants are unmasked straight arrays with the scales of \eqref{eq:scales} for $d\ge6$.

\textbf{Scales.} By \eqref{t3:sc}--\eqref{t3:sc2}, $H=o(L)$, $L=o(D)$ and $S=\delta L$. Take $D$ sufficiently large that $S\ge D_*$. Hence every completed masked room contains a straight child, and the leaf rule applies only below the root. We have $h=o(H)$, $W=S^w=\delta^wH$, $h=o(W)$ and $H=o(Y)$ because $Y=\eta S$. Also $S^k=o(W)$ since $k<w$. In particular $H=\delta^{-w}W$, with $\delta$ fixed, completing (S1). For (S2) use $W\le Y$ for large $D$ and the profile bounds in Appendix~\ref{t3:masksec}. These checks allow $W\asymp H$ and $Y\asymp S$.

\textbf{Public field.} Appendix~\ref{app:det-field} gives (X1)--(X2) with $\ell_0=0$ and $\|\nabla\ell\|_\infty=O(1+D/N)=o(H)$. The rooms and collars lie on plateaus, where $\nabla\ell=e+O_d(\delta_0)$. Take $\sqrt{d-1}\,\delta_0\le\kappa/4$ and then $\sigma$ sufficiently small. The plateau formula and \eqref{t3:angle} give (X3) on the room charts, collars and regular links. We treat the entrance and cap separately below.

\textbf{Budgets and levels.} Lemma~\ref{t3:route} puts successive stays on distinct edges, at least two half edges apart. Thus $\bud_{ij}\ge L$ for $i<j$. The provisional cap costs $L$ and has level $A_i-M_1L$. With $c_0$ small, the total budget including this cap is at most $D$. Hence \eqref{an:levels} gives \eqref{an:depth} and the link estimate \eqref{an:linkdepth}.

\textbf{Geometry of the links.} Appendix~\ref{t3:geom} gives curvature and derivative bounds $O(1/L)$ and $O(1/L^2)$, length comparable to budget between consecutive gates, separation of nonadjacent pieces, a common positive projection at bends and straight collars at gates. Each traversed grid vertex has its own shift. The three departure points share one shift, and the approach and target share another. The bounds are uniform for shifts of norm at most $\sigma L$.

\textbf{Mask.} Appendix~\ref{t3:masksec} verifies (M1)--(M3). In particular, $\theta_f\notin\mathcal B$ keeps the mask zero near the entire private return, turn and exit cone. The vector in (M3) is $(1,a'(x)y/a(x),0)$ on the relevant part of $\Omega_i$.

\textbf{Entrance and cap.} The entrance follows the same three directions as for the randomized cube and stays on the initial plateaus, where $\ell$ equals the Huber field centered at $c$. The entrance estimate in Appendix~\ref{app:layout} applies to both rounded bends. Before the last straight segment the first coordinate is below $0.13N$. The last segment approaches the initial midpoint along the line of the first edge. On the nominal grid the next traversed edge, if present, is at least $500L$ from the initial half-edge. Every later edge is at least $1000L$ away by simplicity and grid spacing. The same bounds hold for the backward extension of that half-edge along the final entrance line, since the grid lies ahead of its initial vertex in the first coordinate. These distances refer to the nominal edges. Shifts, departure offsets and rounding move the corresponding pieces by at most $30L$ from those edges by Appendix~\ref{t3:geom}, and the $O_d(H)$ enlargements cost $o(L)$. Thus separated pieces retain clearance $\gtrsim L$. At the first gate, the incoming collar gives the prescribed overlap with the room. The outgoing link leaves from the forward side of the room. All grid, entrance and cap modifications are at distance $\gtrsim N$ from the cube boundary. By \eqref{t3:bal}, $D/N=o(H)$ and $D/N^2\to0$. Section~\ref{app:root-cap} therefore applies with $p_{\rm end},A_{\rm end}$ in place of $p_J,A_J$ at the cap.

\Needspace{24\baselineskip}
\begin{lemma}\label{t3:assembly}
For every admissible completed path the construction gives a differentiable function on a neighborhood of the cube, and there are $M,c_{\mathrm{res}},C_{\rm end}>0$, independent of the depth and of the realization, such that
\begin{equation}\label{t3:valid}
 \Lip_{C_N}(\nabla F)\le M,\qquad
 \rho_F(q)\ge c_{\mathrm{res}}\quad\text{if }\norm{q-p_{\rm end}}>C_{\rm end} H .
\end{equation}
Consider two realizations on the same oriented grid with the same scales, public field and local construction rules. Their routes, numbers of stays and terminal data may differ. If a closed set contains the modified regions of all pieces that are not shared and the envelopes of all rooms that are not shared, then the two functions have the same values and gradients outside this set. Here ``shared'' has the meaning of Lemma~\ref{lem:compare}. In particular, shared rooms must have the same mask. The comparison of replies also holds if either realization stops at an unopened room. Only completed paths are subject to the residual estimate in \eqref{t3:valid}.
\end{lemma}
\begin{proof}
The verifications above allow us to apply Lemma~\ref{lem:assembly} to every room. The proof of Proposition~\ref{prop:realization} at the end of Appendix~\ref{app:analytic} gives \eqref{t3:valid} with $p_{\rm end}$ in place of $p_J$ and $C_{\rm end}=C_6$. The Lipschitz constant $M$ is uniform by Lemma~\ref{lem:patch} and convexity of $C_N$. In the interior we may take $c_{\mathrm{res}}=\min\{c_\flat,c_\angle^2/4,\delta_0/8\}$ from the room, regular link and entrance estimates. Where the function is locally $\ell$, the public descent estimate applies because the unit ball at $c$ lies in the pure entrance tube. This includes the boundary, where any feasible unit direction $v$ gives $\rho_F(q)\ge-\ip{\nabla F(q)}v$.

For comparison, mark pieces in both paths as in Lemma~\ref{lem:compare}, pairing only pieces with identical defining data. At a point outside the specified closed set, a shared chart gives the same value by the inner induction of that lemma, which uses the common mask at each shared root room. If there is no shared root chart there, every chart present gives the public value $\ell$. This reasoning also covers a path stopped at an unopened room, whose inner function is its masked base function. Its gate may have zero gradient, so the residual estimate is used only for completed realizations. Equality holds on the open complement of the closed set, hence it includes equality of gradients. The argument requires no pairing of the unshared tails.
\end{proof}

\section{Deterministic lower bounds by nesting oriented grids}\label{app:folded}
This appendix proves the deterministic lower bounds of Theorems~\ref{thm:det} and~\ref{thm:space} for $3\le d\le5$. Unlike Section~\ref{sec:lower-det}, we choose the path online \emph{at every depth}. The extension to the whole space uses a range bound on the hard instance that the cube problem does not require.

\subsection{The induction and its scales}\label{g:setup}
Write $m=d-1$, and use local exponents
\[
 \beta=\beta_d,\qquad b=\tfrac12+\beta/m,\qquad
 k=\tfrac12+\frac{\beta-1/2}{m-1},\qquad s=\frac{m(k-1/2)}{\beta}.
\]
Here $\beta_d$ is the deterministic height exponent from \eqref{eq:det-small}. The last axis of a child grid points along the oriented edge of the parent containing that child. From a large set of possible last columns in the child we choose one \emph{after} the current block of queries. It determines a private return to the front face of the parent room. The cost of protecting earlier queries without excluding too many columns dictates the dimensions of the room.

At a node of height $T$ (root height $D$), put
\begin{equation}\label{g:scales}
 \begin{gathered}
 H=\sqrt T,\quad L=C_L T^k,\quad S=C_S T^s,\quad
 W=S^b,\quad h=\sqrt S,\quad l=C_L S^k,\quad R=\delta L,\\
 M_T=(L/H)^m,\qquad W_{\rm next}=(C_S S^s)^b .
 \end{gathered}
\end{equation}
Here $H,L$ set the tube radius and grid spacing, $S$ is the height of a child, and $h,l$ are its corresponding scales. Its grid occupies a box of side comparable to $W$. The forward extent of the surrounding room is $2R$. We use $l$ for a length and $\ell$ for the local public field.

\begin{center}
\renewcommand{\arraystretch}{1.24}
\begin{tabular}{@{}ccccccc@{}}
\toprule
$d$ & $k$ & $s$ & $b$ & $sb$ & $s^2b$ & $\beta/b$\\
\midrule
$3$ & $\beta$ & $2-1/\beta$ & $(1+\beta)/2$ & $(\beta+1/2)/2$ & $<0.461$ & $5-\sqrt{17}$\\
$4$ & $3/4$ & $3/4$ & $5/6$ & $5/8$ & $15/32$ & $6/5$\\
$5$ & $2/3$ & $2/3$ & $3/4$ & $1/2$ & $1/3$ & $4/3$\\
\bottomrule
\end{tabular}
\end{center}
In dimension three, $\beta=(\sqrt{17}-1)/4$ solves $2\beta^2+\beta=2$, which makes $2sb=k+1/2$. Substitution gives
\begin{equation}\label{g:powers}
\begin{gathered}
 1/2<k<b<1,\quad s\le k,\quad m(b-k)=1-k,\quad
 m(k-1/2)=s\beta,\quad 1-k+s\beta=\beta,\\
 M_T\asymp S^\beta=(W/h)^m,\qquad
 (T/L)M_T\asymp T^\beta,\qquad W^2\lesssim LH.
\end{gathered}
\end{equation}
The first line balances the number of stays with the number of queries per stay. The last inequality pays for shielding the child entrance. For any prescribed small $c_W>0$ we have
\begin{equation}\label{g:clear}
 h=o(H),\quad H\le c_W W,\quad W=o(S),\quad 10S\le R,\quad W_{\rm next}=o(H).
\end{equation}
Choose $C_S$ large for the comparison of $W$ and $H$ in dimension five. With $\delta$ small and fixed, choose $C_L$ sufficiently large for the comparison of $S$ and $R$. The other comparisons follow from strict powers at a sufficiently large threshold. The last estimate limits to one generation the effect of the obstacles passed down by a parent.
More explicitly, after fixing the dimension-dependent profile, level and collar constants below, fix $\delta$ and choose $C_S\ge1$ so that $C_S^{-b}\le c_W$ in dimension five. Then increase $C_L$ to meet all fixed clearance requirements. This is possible since
\[
 \frac{S}{L}\le\frac{C_S}{C_L},\qquad
 \frac{W^2}{LH}\le\frac{C_S^{2b}}{C_L}.
\]
Here $s\le k$ and $2sb\le k+1/2$. The field bounds in \eqref{g:field} are uniform for $C_L\ge1$. Only after these choices do we impose the large-height threshold.

\paragraph{The grid.}
Let $A=1000$ and $n=\lfloor c_gT^b/(AL)\rfloor$ with a small fixed $c_g>0$. Place the grid of Appendix~\ref{app:det-route} at pitch $AL$. Then $n^m\asymp T/L$. The last coordinate is $z$ and the transverse coordinates are $u=(u_1,\ldots,u_m)$. The signs are \eqref{t3:orient}. A stay is the midpoint of an oriented edge along the first coordinate. Each new translation of a vertex, gate or auxiliary point is chosen in the axis-parallel cube inscribed in a ball of radius $\sigma L$ for a small fixed $\sigma>0$. When proving existence we use independent uniform draws on this cube unless a translation is explicitly shared. The transverse coordinates remain independent uniforms after fixing the axial coordinate. No distribution on the algorithm's responses is used.

Throughout this appendix an \emph{even entrance} is a vertex of $E_d$ from Section~\ref{app:det-route} with all indices even. At such a vertex all signs in \eqref{t3:orient} are positive. Thus each index ranges over the even integers in $[0,n/8)$, giving $\asymp_d n^d$ choices.

\begin{lemma}\label{g:route}
Given any fixed small fraction of exceptions, there are constants $c,\nu,c'>0$ such that the following holds for all sufficiently large $n$. Suppose the initial vertex weights are nonnegative with sum at most $cn^m$. After each stay they may increase anywhere by a total of at most $\nu$. From all but the prescribed fraction of the even entrances, a simple online path can make $J_T=T_d\asymp n^m$ stays, the first on its first edge. Each new piece uses light vertices, and the stay endpoints remain light after that update. After the last update at least $c'n^m$ different transverse columns are still available. Each can be reached by a light tail and extended vertically out of the grid in the positive last coordinate, with $O(n^m)$ edges in total. With zero initial weights the origin is an allowed entrance.
\end{lemma}
\begin{proof}
Use $\mathcal P_d$ in Appendix~\ref{app:det-route} with an exceptional count below the prescribed fraction times the number of even entrances, which is $\gtrsim_d n^d$. In the proof of Lemma~\ref{t3:layers}, the last $(d-1)$-dimensional run has at least $\xi_{d-1}n^{d-1}$ exits. Discard the at most $2cn^m$ columns containing a heavy vertex. The higher layers beyond that run have not been traversed. Every remaining column extends straight out without a repeated vertex. We may decrease $c$ after fixing $\xi_{d-1}$. The starting and length assertions follow from the same induction and Lemma~\ref{t3:route}.
\end{proof}

In the root we take $N=100AnL$ and the position, public field and entrance from Appendix~\ref{app:det-field}, with the first gate fixed. The following subsections show how each stay admits a smaller copy. We use \eqref{g:scales} afresh at each node. All little-$o$ bounds are imposed as uniform inequalities by increasing the minimum height of an actual grid.

\subsection{Smooth realization of a folded grid}\label{g:geometry}

Consider a room of a node of height $T$. In coordinates $q=(u,z)$
centered at its actual gate, $e_z$ is the forward direction of the
stay edge and the last axis of the child grid. The remaining axes
come from the transverse coordinate directions. We change frames at
each new gate. We write $\ell$ for the public field of the node of
height $T$, including its offset. The room first replaces $\ell$ by
a broad field that agrees exactly with the public field needed for
the child on the central part. We describe the construction before
adding the masks of Section~\ref{g:masks}.

\subsubsection{Public field and levels}

Place the child grid with each of its first $m$ coordinates in
$[W/8,W/4]$ and its last coordinate in $[PW,PW+W/8]$, where $P$ is a
large constant. Its side length is $c_gW+O(Al)$, so we can leave a
margin comparable to $W$ at either end. Write $n_c$ for its number
of vertices per axis. In the formula below $q_d=z$. Use the Huber
function $\psi(0)=0$, $\psi'(t)=\max(-1,\min(1,t))$. For $j\ge3$ let
$b_j$ equal $(-1)^v$ on the plateau about grid index $v$ of axis $j$,
with monotone smooth transitions in the middle thirds of the gaps
and constant extensions at either end. Let $G_j(0)=0$, $G_j'=|b_j'|$,
and set
\[
 \Phi_2=\psi(u_1)+\delta_0\psi(u_2),\qquad
 \Phi_j=b_j(q_j)\Phi_{j-1}+\delta_0\psi(q_j)+2E^*_{j-1}G_j(q_j)
 \quad (3\le j\le d).
\]
Here $E^*_{j-1}=W+\sup|\Phi_{j-1}|$ on
$\|u\|_\infty\le3W$, $|z|\le(P+10)W$. We choose $\delta_0>0$ small
before fixing $P$. On this box $\Phi=\Phi_d$ satisfies
\begin{equation}\label{g:field}
 |\Phi|\le C_\Phi S,\qquad
 \|\nabla\Phi\|\lesssim 1+S/W=o(h),\qquad
 \Lip(\nabla\Phi)\lesssim 1+S/(Wl)=O(1).
\end{equation}
Indeed $E^*_2=O(W)$ and each further index costs a factor $O(n_c)$.
We have $W n_c^{d-2}=O(S)$ by \eqref{g:powers}. As in
\eqref{t3:field}, the first and second derivatives of the profiles cost
$O(1/l)$ and $O(1/l^2)$, respectively. The largest coefficient
differentiated in this way is $O(W n_c^{d-3})$ and $n_c l\asymp W$.
The upper bounds hold uniformly for $C_L\ge1$ by using $n_c\lesssim W/l$
and $l\ge S^k$ before simplifying the powers.

For $z\ge1$ we have $\partial_z\Phi\ge\delta_0$. On a grid edge
parallel to axis $j\ge3$ the signed derivative in its direction is at
least $\delta_0+E^*_{j-1}|b'_j|$, since all higher multipliers are
constant and give the sign of the edge. The other derivatives are
bounded there. On the plateaus every outgoing grid direction has
derivative at least $\delta_0$. Thus as in \eqref{t3:angle}, on the
perturbed edges and in their $O(h)$ tubes the unit tangent $t$ satisfies
\[
 \ip{\nabla\Phi}t\ge c_\angle\|\nabla\Phi\|,\qquad
 \|\nabla\Phi\|\ge c_\angle>0 .
\]
At a rounded corner this follows by taking a positive combination of
the incident velocities. The perturbations are small compared with
$\delta_0$.

Write $A_i=A_{\rm off}-M_0T-M_1\bud_{0i}$ for the reference level of
gate $i$. Here $\bud_{0i}$ is the nominal length from the first stay
divided by $A$, and $A_{\rm off}$ is zero at the root. The child in
this room has offset $A_i-KS$, where $K>C_\Phi+10$. The budget is at
most $T$ with room to spare since $O(n^m L)$ can be made at most
$T/2$ by the choice of $c_g$ and $C_L$. In the room and its collars
the sign profiles of the current grid are on plateaus. Thus for large
fixed $M_0,M_1$ we have
\begin{equation}\label{g:parent}
 4T\le\ell-A_i\le C_0T,\qquad \|\nabla\ell-e_z\|\le1/20 .
\end{equation}
The level bounds hold also between gates by the uniform bound on the
public field after subtraction of its offset.

\subsubsection{The broad field}

Let $a(z)$ start at zero up to $2W$, increase smoothly to $W$ by
$PW/2$, and stay there through $(P+5)W$. Over the next interval of
length $W$ raise its slope smoothly to a fixed $\eta>0$, retain this
slope up to $R$, and lower it to zero on $[R,3R/2]$. Its final value
is $Y\asymp R$. Use flat smooth steps, taking $P$ large and $\eta$
small so that $0\le a'\le\delta_0/(40d)$ and $|a''|\lesssim1/W$.
For $d=5$ only, divide the first expansion into four consecutive
subintervals, expanding $u_1,\ldots,u_4$ in this order from zero to
$W$ with the same derivative bounds. Write $a_j=a$ except in this
staggered expansion. Put
\[
 r_P^2=\sum_{j=1}^m (|u_j|-a_j(z))_+^2,\qquad
 V=(r_P-H)_+^2+(z-2R)_+^2 .
\]
Let $\Gamma=\Phi-KS$ for $-W\le z\le(P+2)W$. Interpolate from
$-z$ to $\Phi-KS$ on $[-2W,-W]$ and from $\Phi-KS$ to $z$ on
$[(P+2)W,(P+3)W]$, using a nondecreasing flat smooth step as the
weight of the second function. Continue by $-z$ on the left and $z$
on the right. The room chart and the formula before inserting the
child are
\begin{equation}\label{g:broad}
 \begin{gathered}
 -3W<z<2R+2UH,\qquad r_P<2UH,\\
 \mathcal C=A_i+\Gamma+V,\qquad F_{\rm wide}=s_T(\mathcal C,\ell).
 \end{gathered}
\end{equation}
Here $U$ is a sufficiently large fixed number and $c_W$ is chosen with $2Uc_W\le1/32$ and as small
as needed by \eqref{g:clear}. Thus $\Phi$ is used only in the box of
\eqref{g:field}. Recall from \eqref{an:minimum} that for a positive
width $\lambda$, with $\omega=\max(0,\min(1,(\lambda+g-f)/(2\lambda)))$,
\begin{equation}\label{g:grad}
 \nabla s_\lambda(f,g)=\omega\nabla f+(1-\omega)\nabla g
                         -\omega(1-\omega)\nabla\lambda .
\end{equation}
The extra Hessian term in the band has norm at most
$(\|\nabla f-\nabla g\|^2+\|\nabla\lambda\|^2)/\lambda$.

The transitions of $\Gamma$ have gradient $O(1+S/W)=o(h)$ and
uniformly bounded second derivatives almost everywhere, since the
additional terms are $O(S/W^2)$. The function $r_P^2$ has locally
Lipschitz first derivatives and Hessian $O(1+H/W)$ on the chart.
Indeed each positive part in its definition is $O(H)$ and its square
has matching first derivatives at zero, also when $a_j=0$.
For $r_P>H$, differentiating $(r_P-H)^2$ uses
$\|\nabla r_P^2\|=O(r_P)$ and gives the same Hessian bound.
Thus $\|\nabla V\|=O(H)$ and \eqref{g:grad} gives a uniform local
Lipschitz bound on $\nabla F_{\rm wide}$.

For $z\ge1$ we exhibit a bounded direction $v$ in which both arguments
of the exterior clip increase at a uniform positive rate. Its axial
component is one. With a common positive width and $\|u\|_\infty\le2a$
use $v=(a'u/a,1)$. Otherwise take transverse components
$a_j'\operatorname{sgn}(u_j)$, including in the staggered expansion.
In either case $D_v V\ge0$ and $D_v\ell\ge1/2$. In the first expansion
the top profile has not switched yet. The first two transverse
partials have absolute value at most one. For $d=4$, the third
partial has the sign of $u_3$ because all higher multipliers are one.
For $d=5$ each expanding coordinate $j\ge3$ has all higher coordinates
on their initial plateaus, since their widths are still zero and
$2UH\le W/32<W/8$. Its partial again has the sign of $u_j$. Thus
$D_v\Phi\ge\delta_0/2$ throughout this expansion. Where the widths
are constant, $\partial_z\Gamma\ge\delta_0$ for $z\ge1$, including
the forward interpolation since $z>\Phi-KS$. During the second
expansion $\Gamma=z$.

For $z\le1$ all transverse coordinates are on their initial plateaus.
On $-W\le z\le1$, $\Gamma$ is a weighted Huber field plus a constant.
Outside the unit ball its outward radial derivative is at least
$\delta_0/\sqrt d$, and that of $V$ is nonnegative. For $z\le-W$,
$\partial_z\Gamma\le-\delta_0$, including in the rear interpolation.
In either region exterior mixing requires $V\gtrsim T$ by
\eqref{g:parent}. Then $\|\nabla_u\mathcal C\|\gtrsim H$ since
$\nabla_u\Gamma$ is bounded here. A small gradient after clipping
would force the weight of $\mathcal C$ to be $O(1/H)$. Its axial
derivative is $o(H)$, so the axial derivative after clipping is at
least $1/2$, a contradiction. The child entrance below covers the
unit ball. On $-3W<z<-2W$ the exact formula before clipping is
$A_i-z+(\|u\|-H)_+^2$, as required for the incoming link.

\subsubsection{Entering and leaving the child grid}

Choose an entrance with all indices even as in Lemma~\ref{g:route}.
Let $v$ be its translated position, and let $g$ be the first
midpoint with its own translation. The first edge points along
$+e_1$. From the room origin first go along $+z$ to $v_d$, then
set $u_m,\ldots,u_1$ successively to the corresponding coordinates
of $v$, keeping the coordinates still to be set at zero.
The higher coordinates already reached are on positive plateaus.

Parametrize this staircase by arc length before rounding. At each
of its right angles convolve with the even kernel of
Section~\ref{t3:geom} rescaled to radius $10^{-4}l$, extending
the two incident lines affinely. The turns are separated by
$\gtrsim W\gg l$. Off the rounding intervals convolution preserves
each straight segment. At a turn the velocity is a convex
combination of orthogonal unit vectors, of norm at least $1/\sqrt2$.
The next two derivatives are $O(1/l)$ and $O(1/l^2)$ by rescaling.

To join the last arm to the first grid edge, use the polygon
\[
 v-40l e_1,\qquad v,\qquad g-120l e_1,\qquad g .
\]
Give each segment one unit of time and convolve as in
Section~\ref{t3:geom}, with radius $10^{-4}$ and affine extensions
at the ends. The first two points share the entrance translation
and the last two share the gate translation. In particular the
bend at $v$ caused by their difference is rounded entirely by
this second rule. On $v-\tau e_1$ for $10l<\tau<30l$ both rules
give the same oriented straight line. Join at $\tau=20l$, measuring
arc length continuously from the origin. The unit tangents agree
throughout the overlap and all higher arc-length derivatives
vanish there. The three velocities before convolution have
$e_1$ components comparable to $l$ and transverse components
$O(\sigma l)$. Thus the speed remains comparable to $l$ and the
next two time derivatives are $O(l)$. In arc length this gives
the same $O(1/l)$ and $O(1/l^2)$ bounds on the second and third
derivatives as on the staircase. Both bends lie on plateaus,
with displacement from rounding below $0.11l$. The final $119l$
are straight. Use a single level and radial profile along the
joined arc, including the overlap.

On a staircase segment
traversing a sign change the moving coordinate therefore has the
required positive derivative and the other derivatives are bounded. On the
straight arms the higher coordinates are on the chosen even
plateaus and the lower coordinates are still at zero. These
bounds persist in the $O(h)$ tube since $h=o(l)$ and the
Huber derivatives are bounded.
At a bend the new coordinate starts at zero. Where the new tangential
component exceeds a fixed small threshold the new coordinate has
already advanced by at least $cl$ for some $c>0$, by scaling the
rounded right angle with a fixed smooth kernel. Thus even in an
$O(h)$ tube its Huber derivative is positive and saturated. Below
this threshold the previous coordinate gives the positive projection,
since the other partials at the bend are bounded. This proves the
angle estimate on the staircase beyond its initial straight part.
From the overlap to $g$ the tangent differs from $e_1$ by
$O(\sigma)$ and the first partial is one throughout the $O(h)$
tube, so the same estimate holds there.

The entrance cannot meet a later nonincident edge. For the incoming
segment on axis $j$, later vertices either differ from the entrance
in a higher coordinate by at least one mesh, or remain in the same
higher layers. In those layers the $j$-coordinate is nondecreasing
from its entrance value, by the layer construction and the planar
step rule of Section~\ref{app:det-route}. In addition, for $j>1$
the incoming segment has all lower coordinates zero, whereas the
grid has those coordinates at least $W/8$ before perturbation.
For $j=1$ the first edge continues forward and the same layer
argument applies. In particular, while the higher coordinates
remain in their entrance layers, the path beyond the first
edge has advanced by at least one mesh in the first coordinate.
If a higher layer changes, the highest changed coordinate
separates the corresponding vertices by at least one mesh.
An edge leaving the initial layers starts beyond the first
midpoint. Thus the shifts, the rounding by less than $0.11l$
and the $O(h)$ tube leave clearance of order $l$ from nonincident
pieces. Through the join the positive $e_1$ projection bounds
arc-length separation by a constant times Euclidean separation.
The entrance lies in $V=0$ with its $O(h)$ tube, even
before the first expansion, since the axial part has $u=0$ and
$h=o(H)$. On all child charts, including the final column through
$z_f=(P+1)W$ and a short continuation, we have
$\mathcal C=A_i-KS+\Phi$.

Use $s_S(U_c,\mathcal C)$ at the start, with
\[
 U_c=A_i-(K+d_0)S-z+\alpha(\|u\|^2+(-z)_+^2).
\]
Here $\alpha$ is a sufficiently large fixed constant,
$d_0>C_\Phi+10$ and $M_0>d_0+10$. The rear modification extends
only $O(h)$ backwards and the pure branch contains the unit ball.
In the mixing band at $z<0$, the distance to the origin is at least
$ch$ and both outward radial derivatives are bounded below by a
positive constant. At $0\le z\le1$ in the band, $\|u\|\ge ch$, and
the same assertion holds for the transverse radial derivatives.
On the pure branch $\partial_z U_c\le-1$. On the forward straight
continue the displayed level to $W/2$. Between $W/2$ and $W$ make
the remaining level adjustment to the first gate, using slope $-1$
elsewhere. The total entrance length is $O(PW)=o(S)$, so a smooth
nonnegative bump subtracted from the slope suffices. The slope has
magnitude $O(1+S/W)=o(h)$ and its derivative is $O(S/W^2)$. Switch
the radial term to the incoming form only on approach to the first
real room. The tube estimate below therefore applies from $z\ge1$.

For the exit, choose a free last column from Lemma~\ref{g:route}.
After the last turn continue along $+z$ using the translation of
the turning vertex. First use a straight segment of length $Al$
with the same shift at both ends for the local rounding rule. Extend
this straight line at the resulting transverse position $u_f$ up
to $z_f$. All traversed higher layers beyond the turn are unused.
The transverse coordinates remain on their plateaus, and the positive
$z$ derivative dominates through each remaining transition. Charge
an extra $W$ for the final straight of length $O(W)$, retaining the
budget bound $\bud_f\le S$. Set
\[
 A'_f=A_i-(K+M_0)S-M_1\bud_f,\qquad
 \theta_f=u_f/W,\qquad m_-(z)=a(z)\theta_f .
\]
In the terminal collar $a=W$ and $\|\theta_f\|_\infty<1/2$. Preserve
a straight overlap of length at least $10l$ just before $z_f$ on
which the level is $B=A'_f-(z-z_f)$ and the radial penalty is
$\alpha r^2$ with $r=\|u-m_-(z)\|$. Use these same expressions on the
return from that collar to the front of the room. Take $\mu=0$ for
$z\le S$ and $\mu'(z)=\zeta((z-S)/S)/4$, where $\zeta$ is a smooth
step increasing from zero to one on $[0,1]$. Define
\begin{equation}\label{g:priv}
 \begin{gathered}
 U_p=B+\alpha r^2,\qquad \lambda=S+\mu(z)+V/2,\\
 I=s_\lambda(U_p,\mathcal C),\qquad F_0=s_T(I,\ell).
 \end{gathered}
\end{equation}
In the overlap the active part has $V=\mu=0$, and both descriptions
use the identical $s_S$. Elsewhere $I$ denotes the realized child
field on child charts and $\mathcal C$ where there is no insertion.
At every actual child modification $I\le\mathcal C<\ell-T$ by
\eqref{g:parent}, so the outer clip is exactly the identity there.
This fact prevents an accumulation of derivative bounds over levels.

\paragraph{The two clips on the return.}
Write $z_{\rm tail}=(z-2R)_+$ through the front collar and $P_0=S+z$. On the return,
\[
 cP_0\le A_i+\Gamma-B-S-\mu\le C P_0,\qquad
 \mathcal C-B\ge2\lambda,\qquad V\le(r-H)_+^2+z_{\rm tail}^2 .
\]
The two-sided bound follows from $\Gamma\ge-(C_\Phi+K)S$,
$z_f=o(S)$, $0\le\mu'\le1/4$ and the choice of $M_0$.
For the middle inequality, $V$ cancels and $2\mu(z)\le z/2$, so
\[
 \mathcal C-B-2\lambda
 =\Gamma+(K+M_0-2)S+M_1\bud_f+z-z_f-2\mu(z)
 \ge (M_0-C_\Phi-2)S+z/2-z_f\ge0 .
\]
The last bound on $V$ follows because $m_-(z)$ belongs to the
cross section. Let $\omega$ be the weight
of $U_p$. Where $\omega>0$,
\[
 \alpha r^2\le \mathcal C-B+\lambda\le C P_0+3V/2,\qquad
 r\le C'\alpha^{-1/2}(\sqrt{P_0}+z_{\rm tail}).
\]
Before the front face $\sqrt{P_0}=o(H)$, so $V=0$. Beyond the face
$r=O(UH)=o(Y)$, hence $V=z_{\rm tail}^2$. In particular the preceding assertion
about the terminal overlap holds. The Hessian of $r^2$ is bounded by
$O(1+r\|m_-''\|)=O(1)$ on the active part, using $H=O(W)$.
Here $\lambda\asymp P_0+V$ and the squared gradients of the three
inputs to the inner minimum are $O(P_0+V)$ by \eqref{g:field} and
the support bound. The outer minimum has width $T$ and input
gradients $O(H)$. Thus \eqref{g:grad} gives uniform Hessian bounds
at both clips. Where $\omega=0$ the first derivative is that of the
broad field after exterior clipping.

Suppose then $\omega>0$. Until the interpolation to $\Gamma=z$
is over, $a=W$, $\mu=V=0$ and the outer clip is the identity.
A small gradient would imply that
$-\omega+(1-\omega)\partial_z\Gamma$ is small, forcing $\omega$
to be bounded below since $\partial_z\Gamma\ge\delta_0$.
On the mixed branch $\alpha r^2\gtrsim S$ whereas
$\|\nabla_u\Gamma\|=o(h)$, contradicting smallness of the transverse
gradient. On the pure private branch the axial derivative is $-1$.

After the interpolation put $v=(m_-',1)$. Then $D_v U_p=-1$ and
$D_v\ell\ge1/2$. With $\nu$ the weight of $\ell$ in the outer clip
and $b_*=(1-\nu)\omega$, differentiation gives
\[
 D_v I=-\omega+(1-\omega)
      \big(1-\omega\mu'+2z_{\rm tail}(1-\omega/2)\big),\qquad
 D_v F_0\ge (1-b_*)/2-b_* .
\]
A sufficiently small gradient implies $b_*\ge1/4$. Its transverse
part is $2\alpha b_*(u-m_-)+\nu\nabla_u\ell$, so $\alpha r=O(1)$.
If $\omega<1$ the band requires
$\alpha r^2\ge\mathcal C-B-\lambda\ge cP_0+V/2$. If $\omega=1$ and
$\nu>0$, then $U_p\ge\ell-T$ while $\ell-B\ge 4T-o(T)$.
Both are impossible. The remaining pure branch has $D_v F_0=-1$.
All these directions have uniformly bounded norm.

\paragraph{Crossing the front face.}
The stop is $P_f=(Y\theta_f,2R)$ and the outgoing link starts
axially. On the inner active part, $s_\lambda(U_p,\mathcal C)
\ge\min(U_p,\mathcal C-\lambda)$. Since
$\alpha r^2\le\mathcal C-B+\lambda$ and $\mathcal C-B\ge2\lambda$,
\[
 I\ge B+\alpha r^2/3 .
\]
Thus wherever this insertion still affects the exterior clip we
have $r\le C_6 H$ for a fixed large $C_6$, also chosen to bound the
ordinary tube modifications below. Increase $U$ after fixing $C_6$.
For $UH<z_{\rm tail}<2UH$, $r<2C_6H$ we then have
$V/2>\alpha(2C_6H)^2+2T$, so $I=U_p$ and the exterior clip agrees
exactly with the outgoing tube. In the rest of this front collar the
broad formula is already $\ell$, as it is near the lateral boundary
$r_P=2UH$ by \eqref{g:parent}. In the latter collar the private part
cannot change it, since $r\ge r_P$. At the rear the incoming link
continues the room formula on the overlap already described.

For definiteness cut the incoming link at $z=-5W/2$, the child exit
at $z=z_f-5l$ and the outgoing link at $z=2R+3UH/2$. Extend the
outgoing affine level through at least $2UH$ past $P_f$ before
altering its slope. These cuts are in the interiors of the three
overlaps. At $P_f$ itself we still use the room formula. This choice
does not require the outgoing tube and the room to agree everywhere
on the section through $P_f$.

\subsubsection{Links, collars and the root}

With $t$ the arc length of the foot and $r$ its normal distance, a
link of the node of height $T$ uses
\begin{equation}\label{g:link}
 U_c=a_0(t)+(1-\vartheta(t))(r-H)_+^2+\vartheta(t)\alpha r^2,
 \qquad F=s_T(U_c,\ell).
\end{equation}
Depart from $P_f$ on the axial line up to axial coordinate $5L$
in the actual gate frame. Then go through points $40L,80L,120L$
ahead of the nominal gate along the forward axis, all three with
one common new translation. Join the translated grid vertex at the
end of the stay edge. Continue as in Section~\ref{t3:geom}, approaching
the next gate by way of the point $120L$ behind it with its same shift.
The last $119L$ are straight after rounding. For the root cap, stop at the translated $120L$ point. The approach to the first
real stay from a child entrance uses the same straight arrival rule.

Give the ordinary polygonal segments unit time and round by the even
nonnegative kernel of radius $10^{-4}$ from Section~\ref{t3:geom},
with affine extension at the ends. All extra bends lie on plateaus.
The first transverse offset is $O(\eta R+\sigma L+W)$, so all velocities
on the short departure have a positive forward component comparable
to $L$ and make as small an angle with the forward axis as needed.
At grid corners the nominal directions are parallel or orthogonal.
The speed is comparable to $L$ and the next two time derivatives are
$O(L)$. The arc-length curvature and its derivative are therefore
$O(1/L)$ and $O(1/L^2)$. In the child the two rounding rules
on entry agree on the straight overlap before $v$. On exit
the unit-time rounding of the last turn is confined to the
short segments incident to it. The straight segment of length
$Al$ and its continuation share the turning vertex's translation
and coincide on an open straight interval after affine extension.
In all cases the tangent has uniformly positive projection on a fixed
axis locally through each bend, using the bisector at a grid corner.
The extra bends stay within $25L$ of the nominal edge, while nonincident
grid edges are at least $AL$ apart. Successive bends are separated by
a fixed multiple of $L$. These facts and the entrance separation exclude
distant competing feet, so Lemma~\ref{lem:normal} applies throughout the
$2C_6H$ charts, with the corresponding child scales on child links.

Set $\vartheta=1$ on departure and decrease it smoothly to zero
only before arrival at a real gate. Keep it one for a virtual end or
a cap. The level has slope $-1$ on the straight collars and agrees
there with $B$ on departure and $A_{\rm next}-z$ in the next gate
frame on arrival. At the root cap reserve budget $L$, giving end level
$A_{\rm end}=A_i-M_1L$. Between successive stays the length is
comparable to the increment of nominal budget, with constants
depending on $A$. The same upper comparison holds for the final
column with its extra budget $W$. Fix $M_1$ larger than ten times
these upper comparisons. The amount already spent in the departing
room is $O(S+R)<L/2$ by choosing $\delta$ small and then $C_L$ large
relative to $C_S$ and the level constants. Thus there is enough
decrease for the entire link. To attain the specified end level
subtract from slope $-1$ a nonnegative smooth bump in the middle of
the link of the requisite integral, as in \eqref{eq:link-profile}.
The length is bounded below by a constant times the corresponding
budget, also for the last column since it extends at least a fixed
multiple of $W$ past the grid. We can leave fixed positive fractions
of the straight portions at the ends unchanged. This gives
\[
 -C\le a_0'\le-1,\quad |a_0''|\lesssim1/L,\quad
 3T\le\ell-a_0\le CT,\quad |\vartheta^{(j)}|\lesssim L^{-j}
 \quad(j=1,2)
\]
on ordinary links. The entrance adjustment uses the separate slope
bounds above. The level bounds there follow by choosing $d_0$ and
then $M_0$ sufficiently large compared with the public field bound.

For clarity, in \eqref{g:link} the radial profile is convex and is
at least $(r-H)_+^2$ for $\alpha\ge1$. Hence the change from $\ell$
is confined to $r\le C_6H$. In that tube $\|\nabla U_c\|=O(H)$ and
\eqref{an:normal} bounds the Hessian by
$O(1+H/L+H^2/L^2)$. The negative of the tangential derivative is at
least $3/4$, since $\vartheta$ is nonincreasing, and at most
$O(1+H^2/L)=o(H)$. The same estimates hold with $h,l$ on child
links, allowing also the initial adjustment of size $O(1+S/W)=o(h)$
on the child straight. In the exterior mixing band the radial penalty
is at least $2T$, hence the radial derivative is at least $cH$ by
convexity. If the clipped gradient were small, its normal projection
would force the private weight to be $O(\|\nabla\ell\|/H)=o(1)$.
The tangential projection would then be at least
$c_\angle\|\nabla\ell\|/2$ by the angle estimate, a contradiction.
Equation~\eqref{g:grad} gives the uniform smoothness bound. In the
pure branches the directional estimates apply directly.

At the root use the translated Huber field and entrance of
Section~\ref{app:det-field}, with the first gate fixed. The estimates
there require $Nn^{d-2}=O(D)$, $D/N=o(\sqrt D)$ and $D/(NL)=O(1)$,
all consequences of \eqref{g:scales} and \eqref{g:powers}. The field
therefore has the stated boundary residual and smoothness bounds.
Use the entrance of Section~\ref{app:root-cap}, with arrival at
$z=-5W/2$. Replace $\Upsilon H$ by $5W/2$ both in the definition of
$T_{\rm in}$ and in the end-level correction in $a_0$. The affine end
then has level $-M_0D-z$ throughout the rear overlap $-3W<z<-2W$.
This uses $O(W)=o(L)$ of the final straight segment, whose length
remains of order $N$. At the terminal cap continue the affine level as
$A_{\rm end}-t$, with $t=0$ at the endpoint, and add $\alpha t_+^2$
to the transverse quadratic term. The change past the endpoint lies
in its $C_6H$ ball and the first derivatives match at $t=0$.
Thus only this final ball is exempt from the gradient estimate.
All artificial cuts use open overlaps, so the matching formulas
also determine the gradients at the joins.

\subsection{Protecting earlier replies}\label{g:masks}

A gate must respect two types of constraints. Queries made before
the gate opens must still receive the node's public value and
gradient wherever the new room could affect them. In addition, a
node inside a parent room may have to leave its public field
unchanged on cylinders parallel to the node's highest grid axis.
These cylinders will arise from the parent's earlier queries.
We show that the cylinders need to be handled only in the
immediate child. All tube and envelope tests below include fixed
extra margins, so that avoidance protects an open neighborhood
of the specified set.

\paragraph{Charges for queries.}
Use the local coordinates $(u,z)$ of a room at height $T$.
Let $Q$ be the finite list of earlier queries to the node.
Take the closed envelope
\[
 E=\{(u,z):-3W\le z\le 2R+C_E H,\quad r_P\le C_E H\},
\]
where $C_E$ covers the joins in Section~\ref{g:geometry}.
A point outside this envelope has weight zero. Inside it, assign
weight one if the half-width $a_q=a(z_q)$ at the point $q=(u_q,z_q)$
is below $K_0 H$, with $K_0$ sufficiently large compared with $C_E$.
In dimension five assign weight one throughout the initial part,
including the successive coordinate expansions and the child grid,
and up to half-width $4W$ in the second expansion. The remaining
points in $E$ have weights
\[
 w(q)=
 \begin{cases}
 (H/a_q)^{m-1}+n_c(H/a_q)^m & a_q\le4W,\\
 (H/a_q)^m & a_q>4W,
 \end{cases}
\]
where $n_c$ is the number of sites per axis of the child grid.
Write $w$ also for the preceding zero and unit charges.

The portion with $a\le4W$ has length $O(W)$, since after a
transition of length $W$ the second expansion has fixed positive
slope up to $R$, with $W=o(R)$. Each rejected cross section has volume
$O(H^m)$, using $W/H=O(1)$ in dimension five. Each remaining
cross section has volume $O(a^m)$. For $d=3,4$, the inequality
$sk>1/2$ gives $H=O(l)$ and hence $n_c H=O(W)$.
The first weight in the narrow part of the room thus costs
$O(W^2H^{m-1})$ after integration, and the second costs
$O(n_c WH^m)=O(W^2H^{m-1})$. In dimension five both terms are
absent. In the wide part each section costs $O(H^m)$.
By $W^2\lesssim LH$ in \eqref{g:powers} we obtain
\begin{equation}\label{g:charge}
 \int_{\R^d} w(q)\,dq
 \lesssim WH^m+W^2H^{m-1}+LH^m
 \lesssim LH^m=\frac{L^{m+1}}{M_T}.
\end{equation}
A uniform gate translation in the prescribed small cube has
density $O(L^{-(m+1)})$. Thus the expected charge of any fixed
point is $O(1/M_T)$. We require the total charge, including
the extra entrance test below, to be at most $\epsilon_o<1$.
In particular no point of weight one occurs at an accepted gate.

\paragraph{A mask for the room's own queries.}
For each dyadic $r$ collect in $A_r$ the angles $u_q/a_q$ of
the points in $Q\cap E$ with $r\le a_q<2r$. Choose a smooth
function $g_r$ valued in $[0,1]$, equal to one within distance
$H/(2r)$ of $A_r$ and zero at distance at least $2H/r$, with
$\|D^j g_r\|_\infty\le C_j(r/H)^j$ for $j=1,2$. For example,
convolve the indicator of the $H/r$ neighborhood with a smooth
probability density supported in the ball of radius $H/(4r)$.
The bounds do not depend on the number of points. Use zero for
an empty group. Let $\chi$ be a nondecreasing smooth function
equal to zero on $(-\infty,1/2]$ and one on $[1,\infty)$. Put
\begin{equation}\label{g:maskform}
 M_{\rm own}(u,z)
   =K_* T \sum_r \chi(a(z)/r)\,g_r(u/a(z)).
\end{equation}
Use zero where $a=0$ and, in dimension five, before the second
expansion. This prescription agrees on a neighborhood of the
join since the groups used there have $r>2W$.
At every point charged in $E$ a summand is one. The bound
$\ell-\mathcal C\le C T$ on the room allows us to fix $K_*$
so large that $\mathcal C+M_{\rm own}>\ell+T$ near each such
point. The masked broad formula is then exactly $\ell$ there.

The height of the mask may depend on the number of groups, but
its gradient is $O(H)$ and its second derivatives are $O(1)$.
Indeed every active group satisfies $r\le2a$ and
$\|u\|_\infty/a\le2$ by the choice of $K_0$. The first two
derivatives of $u/a$ have norms $O(1/a)$ and
$O(1/a^2+1/(Wa))$, respectively. For $j=1,2$ the sum of $r^j$
over the dyadic scales $r\le2a$ is $O(a^j)$. Consequently the
terms differentiating only the angular factors cost $O(T/H)$
in the gradient and
$O(T/H^2+T/(Ha)+T/(HW))$ in the Hessian. Here $a\gtrsim H$
on the support and $H\lesssim W$. Only a bounded number of
cutoffs can be in transition, with $r\asymp a$ there, giving
the same bounds for the other terms. Along
$v=(a'u/a,1)$ the angle stays fixed and $D_v M_{\rm own}\ge0$.
The directional lower bound for the broad formula in
Section~\ref{g:geometry} therefore persists under this addition.
Where the angular direction was not used, the mask vanishes.

Forbid return angles within $C_*H/r$ of $A_r$ for every $r$,
with $C_*$ fixed sufficiently large. The volume removed is
at most $C\sum_{q\in Q\cap E}(H/a_q)^m\le C\epsilon_o$.
By the support estimate for \eqref{g:priv}, on the return and
the front overlap every private change lies within $CH$ of
$u=a(z)\theta_f$. Whenever the cutoff for a group is active,
$a\ge r/2$. Thus every permitted return has a neighborhood of
its closed changes on which $M_{\rm own}=0$.

\paragraph{Cylinders on the child plateau.}
When $a=W$ only groups with $r<2W$ can act. Their supports,
with extra margins, are covered by cylinders parallel to $z$,
one for each charged point with $a_q\le4W$,
\[
 \mathcal Z_q=\{(u,z):\|u-Wu_q/a_q\|\le R_q\},\qquad
 R_q=C_* WH/a_q .
\]
Indeed $a_q<2r$ and we may increase $C_*$ by a fixed factor.
Their radii are at least $cH$, and the two charges in the first
case of $w$ give
\begin{equation}\label{g:cyl}
 \sum_q\big((R_q/W)^{m-1}+n_c(R_q/W)^m\big)
       \le C\epsilon_o .
\end{equation}
In particular every $R_q<W$ for small enough $\epsilon_o$.
There are no such cylinders in dimension five.

\paragraph{Extra entrance test.}
The entrance may cross many grid spacings before the first stay.
Test the full entrance up to the first midpoint. Choose an
entrance uniformly among all even entrances before filtering by
vertex weights. Independently draw the translations of $v$ and
$g$ with the laws in Section~\ref{g:setup} at scale $l$.
For each point producing a cylinder, charge the probability
that the cylinder meets the $Ch$ tube of this path on the
plateau, expressed in the parent gate frame. Include the straight
overlap, the rounded bends at $v$ and $g-120l e_1$ and the
arrival collar with exactly the repeated shifts used in
Section~\ref{g:geometry}. Also charge one if the point's angle is
within $C_*H/r$ of zero in its group. This last test protects
the initial axial tube while $a<W$, since the cutoff is zero
until $a\ge r/2$ and $h=o(H)$. No other group can act there.

To bound the added charges fix the entrance and both translations.
The transverse projection on the plateau has length $O(W)$,
including $O(l)$ for the short polygon. For
fixed $z_q$, a collision requires $u_q$ to lie within $O(H)$
of the projection multiplied by $a_q/W$. Indeed the enlarged
radius after this rescaling is
$(R_q+Ch)a_q/W=O(H)$. The scaled curve has length $O(a_q)$.
Cover it by $O(1+a_q/H)$ balls of radius $O(H)$, giving volume
$O(a_q H^{m-1})$ in the $u_q$ coordinates. The zero-angle
test costs at most the same volume. Integrate over the $O(W)$
range of $z_q$ and then average over entrances. The total
additional integral is $O(W^2H^{m-1})$, so \eqref{g:charge}
continues to hold. This calculation tests the actual rounded
tube, whose radius is $Ch$ even at the join. The averaging uses
the original entrance law. We discard inadmissible entrances
only when choosing the path.

\paragraph{Charging the cylinders in the child grid.}
At a vertex $v$ with transverse position $u(v)$ give cylinder $q$
the charge
\[
 \xi_q(v)=
 \begin{cases}
  \min\{1,(R_q/l)^{m-1}\} &
      \|u(v)-Wu_q/a_q\|\le C_A(l+R_q),\\
  0 & \text{otherwise},
 \end{cases}
\]
where $C_A>10A$ is a sufficiently large fixed constant.
A cylinder can charge at most $C n_c(1+R_q/l)^m$ vertices
by counting the transverse sites and then the levels. For
$R_q\le l$ its total charge is at most
$C n_c(R_q/l)^{m-1}$, and for $R_q>l$ at most $C n_c(R_q/l)^m$.
Since $n_c\asymp W/l$, summation gives
\begin{equation}\label{g:mass}
 \sum_v\sum_q\xi_q(v)
 \le C n_c^m\sum_q\big((R_q/W)^{m-1}+n_c(R_q/W)^m\big)
 \le C'\epsilon_o n_c^m .
\end{equation}
Use $\sum_q \xi_q(v)/\epsilon_z$ as the initial vertex weight.
For $\epsilon_o/\epsilon_z$ sufficiently small the hypothesis
of Lemma~\ref{g:route} holds. At every light vertex the sum
of charges is less than $\epsilon_z<1$. In particular a cylinder
of radius at least $l$ cannot approach the incident edges.
This is the reason for the term multiplied by $n_c$ in the
earlier charge.

On an ordinary new link the center at a fixed parameter time
is a deterministic offset plus a convex combination of a bounded
number of independent translations, with some multiplier bounded
below by a positive constant. Its transverse density is thus
$O(l^{-m})$. The $O(h)$ tube of a piece of length $O(l)$
can be tested against a cylinder by $O(l/R_q)$ balls of radius
$O(R_q)$, since $h=o(H)$ and $R_q\gtrsim H$. A union bound
gives $O((R_q/l)^{m-1})$. The first departure from a gate
whose position is already fixed uses its own child's terminal
position instead, as detailed in Section~\ref{g:online}.

\paragraph{A cylinder crossing a new room.}
In this paragraph the new room belongs to the child grid.
Write $x$ for its forward coordinate and $(y,t)$ for its
transverse coordinates, where $t$ is parallel to the cylinder
and $y\in\R^{m-1}$. In these coordinates the cylinder satisfies
$\|(x,y)-(x_q,y_q)\|\le R_q$. Write $a_c(x)$ for the room's
half-width. Through the first expansion and the grid region we have
$a_c(x)\le W_{\rm next}$. Over the first interval of length
$W_{\rm next}$ in the second expansion, the slope lies in $[0,\eta]$.
Thus $a_c(x)\le(1+\eta)W_{\rm next}=o(H)$ there
by \eqref{g:clear}. Recall that $H$ is
the width parameter of the \emph{parent} and the width parameter
at the new gate is $h$. We have $h=o(H)$ and $R_q\gtrsim H$.

Reject the translation if the cylinder meets the new room
envelope anywhere with $a_c(x)\le K_1 R_q$, for a sufficiently
large fixed $K_1$. Such an intersection requires
$\|y_q\|\le C R_q$. Conditional on the axial translation of
the gate, the other coordinates are independent uniform
translations on intervals of length comparable to $l$.
The rejection probability is therefore at most
$C(R_q/l)^{m-1}$.

All remaining intersections are in the second expansion or
beyond it. They satisfy $|x-x_q|\le R_q$. By the slope bound
on $a_c$ and the choice of $K_1$, the possible half-widths are
comparable and belong to a bounded number of adjacent dyadic
ranges $[r,2r)$. A list of these ranges can be fixed using
the axial translation alone, by looking at $a_c$ on
$[x_q-R_q,x_q+R_q]$ inside the chart. For each range take
the closure of the angular image of the intersections in it,
using the coordinates $(y,t)/a_c(x)$. Its $y$ projection lies
in a ball of radius $C R_q/r$. Indeed $\|y-y_q\|\le R_q$,
$\|y_q\|=O(r)$ at an intersection, and the width varies by
$O(R_q)$. Its $t$ projection is in a bounded interval.
The angular image enlarged by $C_*h/r$ therefore has volume at
most $C(R_q/r)^{m-1}$. For this image to be nonempty we must
have $\|y_q\|\le C r$, an event of conditional probability at
most $C\min\{1,(r/l)^{m-1}\}$. Multiplication and summation
over the bounded number of ranges bound the expected excluded
volume by $C(R_q/l)^{m-1}$.

Use the union of these angular images at each scale in
\eqref{g:maskform}, replacing $T,H,a$ by $S,h,a_c$ and
using a fixed safety enlargement. Call the resulting mask
$M_{\rm in}$ at the new gate. The images are within
$1+O(h/r)$ of zero in the maximum norm, so their enlarged
supports stay inside the angular box of radius two. The same
derivative and directional bounds hold at this scale. At each
intersection the masked broad field equals the public field
on a neighborhood. Exclude the corresponding enlarged images
from the new return angles as above. All groups used by
$M_{\rm in}$ have $r\gtrsim H$ and $W_{\rm next}=o(H)$. This mask
therefore vanishes on the next grid and its entrance, and it
creates no cylinders for that grid. Summing at a light endpoint
bounds both the rejection probability and the expected angular
volume lost to incoming cylinders by $C\epsilon_z$. Require the
volume loss to be at most a small constant $\epsilon_{\rm strip}$
at each accepted gate. The tests for a gate's own earlier queries
use \eqref{g:charge} separately.

\paragraph{Inserting both masks.}
Return to a general room of height $T$. Let $F_0$ denote its
formula with the child's modifications and any masks internal
to the child, but without this room's masks. Put
$M_\Sigma=M_{\rm own}+M_{\rm in}$, taking the incoming term
to be zero at the root, and set
\[
 F=F_0+
   s_T(\mathcal C+M_\Sigma,\ell)-s_T(\mathcal C,\ell).
\]
The child entrance test and the cylinder avoidance just proved
protect the child modifications. The enlarged angle exclusions
protect the return and the outgoing overlap. The incoming mask
vanishes near the initial portion, and both masks vanish near
the incoming join, where the half-width is zero. Thus the
masks vanish on a neighborhood of every actual private change.
Conversely, near their closed supports the internal formula
already gives $F_0=s_T(\mathcal C,\ell)$. These local identities
justify the insertion, by induction starting with links in a
leaf. At every point we use either the unaltered private formula
or the masked broad formula on a neighborhood. In particular
no sum of derivative bounds over successive generations occurs.
At every protected earlier query and every prescribed cylinder
intersection in the room, the resulting value and gradient are
exactly those of the public field.

\subsection{Online choices and terminal volume}\label{g:online}

We now choose the path while answering the queries. At each stay we
spend one child's budget. The child's last column will determine the
position of the return through the current room. We defer that choice
until the end of the block, when we know which points the return must
avoid. In particular, the argument needs many possible terminal
positions \emph{after} the child has answered its last query.

\paragraph{Budgets.}
At a node of height $T$ let $J_T\asymp n^m$ be the number of stays
in Lemma~\ref{g:route}. For a sufficiently large constant $T_0$ put
\[
 B_q(T)=
 \begin{cases}
  1 & T<T_0,\\
  J_T B_q(S) & T\ge T_0,
 \end{cases}
 \qquad S=C_S T^s .
\]
The root height $D$ is at least $T_0$. Thus even a leaf has height at
least $C_S T_0^s$, which we can take large enough for all the grid
and tube estimates. By \eqref{g:scales} and \eqref{g:powers},
$n^m\asymp T^{1-k}$ and $1-k+s\beta=\beta$. By decreasing $c_g$
and increasing $C_L$ if necessary, we obtain a fixed $c_1>0$ with
\[
 c_1\le J_T(S/T)^\beta\le 1/2
 \quad(T\ge T_0).
\]
Indeed the constant in the upper bound is at most a fixed multiple
of $(c_g/(A C_L))^m C_S^\beta$, and rounding reduces $n$ by at
most a factor of two for large $T_0$. Iterating the ratios
$B_q(T)/T^\beta$ gives
\begin{equation}\label{g:budget}
 B_q(D)\gtrsim_d D^\beta/\log^{C}(2D),
 \qquad B_q(T)\le\epsilon_b T^\beta
 \quad\text{at every actual node}.
\end{equation}
For the first inequality, $\log T-\log C_S/(1-s)$ is multiplied
by $s<1$ at each descent. There are $O(\log\log D)$ descents,
and the leaf ratio is at least $T_0^{-\beta}$. The second inequality
holds for any prescribed $\epsilon_b>0$ by increasing $T_0$, since
the leaf ratio is at most $(C_S T_0^s)^{-\beta}$.

\paragraph{Induction assertion.}
Fix admissible initial data. There is one online rule for answering
queries. For each history generated by the rule, if the queries stop
at that prefix, the child can complete its recorded replies with any
terminal position in a compact set $K_f$ of the volume specified below.
We construct $K_f$ using just the child's obligations, including the
cylinders imposed at entry. Later the parent tests a subset
$K_f^{\rm ret}\subseteq K_f$ for its own return. The set $K_f$ and the
witnesses of its positions may change with the prefix. Empty blocks
are used to complete a stopped history only. No reply depends on
whether the prefix will be the last one.

View a node of height $S$ as a child in a room of height $T$, with
the room's translations, levels and masks already fixed. Assume the
tests of Section~\ref{g:masks} for opening the room have passed.
In the frame of the gate fix the query region
\[
 \mathcal D_i=\bigl\{(u,z):-W/2\le z\le z_f,\,
       \|u\|_\infty\le W/2,\ r_P\le H/2\bigr\},
 \qquad z_f=(P+1)W .
\]
It is specified before the child's entrance or terminal position is
chosen. Distinguish the history at the opening of this stay from the
queries forwarded to the child during the stay. The opening tests,
masks and any prescribed cylinders protect the earlier history for
every admissible completion. Only the forwarded queries enter the
child's record and its final tube test. Within $\mathcal D_i$ we have
$V=0$ and the child's public field is $\mathcal C=A_i-KS+\Phi$.
The child's reply includes its own internal masks. The parent adds
the value and gradient of the fixed correction
\[
 \mathcal M_i^{\rm corr}=s_T(\mathcal C+M_\Sigma,\ell)-s_T(\mathcal C,\ell).
\]
Indeed, the child's field is at most $\mathcal C\le A_i-10S$ here,
so the outer clip on this field is inactive by \eqref{g:parent}.
The correction is exactly the one in Section~\ref{g:masks}.
The child can answer up to $B_q(S)$ successive queries in
$\mathcal D_i$, including any shorter list stopped adaptively.
On stopping, the set $K_f$ of retained transverse positions $u_f$
has $m$-dimensional volume at least $c_f W^m$. Every $u_f\in K_f$
admits a completion with the following properties.
\begin{enumerate}
\item The completion gives exactly the recorded values and gradients.
The closed region of actual changes on the child plateau avoids all
the prescribed cylinders, including the margins of Section~\ref{g:masks}.
Here a region restored to the public field on an open neighborhood
by the child's masks does not count as a change.
\item The last straight portion along $+z$ beyond the grid, including
its final overlap with the return, has a tube of radius $C h$ free
of queries forwarded during this stay. We take $C$ large enough
to enclose the support of both formulas there.
\end{enumerate}
The available terminal positions need not give the same terminal
level. We only use a common upper bound on the region affected by the
return. The constant $c_f>0$ will be fixed independently of the number
of generations. All random choices below are existence arguments for
a \emph{fixed} finite list of points. The next query is requested only
after we have made the choices needed to answer the current one.

\paragraph{Updating the path.}
Use $T,L,H$ for the node currently making a sequence of stays.
Give each vertex the initial cylinder weight in \eqref{g:mass} divided
by $\epsilon_z$, or zero at the root. Add the number of queries
addressed to this node within distance $4AL$ of that vertex, counted
with multiplicity, divided by $Q_*=\epsilon_q M_T$. This includes
queries passed on to a child. Each point contributes to only $O_d(1)$
vertices. A block of at most $B_q(S)$ queries increases the total
weight by at most
\[
 C B_q(S)/Q_*\le C'\epsilon_b/\epsilon_q ,
\]
by \eqref{g:powers} and \eqref{g:budget}. Thus Lemma~\ref{g:route}
applies for small enough initial mass and $\epsilon_b/\epsilon_q$.
In particular, both endpoints of the current stay edge are still
light when we choose the departure. Each new edge is light at both
ends when chosen. Consequently the local list for any one edge
contains at most $O(Q_*)$ points. The sum of local cylinder charges
at either endpoint is at most $\epsilon_z$.

\paragraph{Leaving a fixed gate.}
Fix the recorded prefix after the block, including the child's
history, and the discrete continuation under consideration.
Use the induction assertion for this child. In the product of
geometric choices, draw $u_f$ by normalized volume on $K_f$,
independently of the new translations. For any Borel set $A$,
\[
 \Pr(\theta_f\in A)=
 \frac{|A\cap(K_f/W)|}{|K_f/W|}\le |A|/c_f ,
 \qquad K_f/W=\{u/W:u\in K_f\}.
\]
This law is specified before testing the return or the link.
The probability that the angle
is forbidden by either mask is bounded by
$C(\epsilon_o+\epsilon_{\rm strip})/c_f$, where
$\epsilon_{\rm strip}$ bounds the total angular volume excluded by
the incoming strips. For the return at $z\ge z_f$, a fixed point
$(u,z)$ can be affected only if
\[
  \norm{u-a(z)\theta_f}
     \le C\big(\sqrt{S+z}+(z-2R)_+\big)
\]
by \eqref{g:priv} and its support estimate. Up to $C_P W$, with
$C_P$ a sufficiently large fixed constant, the right side is $O(h)$
and $a\ge W$. Thereafter $a\gtrsim z$ up to $2R$. The resulting
ratio is $O(h/W)$ up to $S$ and $O(1/\sqrt S)=O(h/W)$ from $S$
to $2R$. In the front collar $a=Y\asymp L$ and the right side
is $O(H)$. Thus the probability for each fixed point is at most
\begin{equation}\label{g:return-prob}
 \frac{C}{c_f}\left((h/W)^m+(H/L)^m\right)
 \le \frac{C'}{c_f M_T}.
\end{equation}
This test is uniform in the terminal level. Just before $z_f$, the
child's free final tube protects the queries forwarded during this
stay. Earlier queries there remain protected by the opening tests,
masks and prescribed cylinders.

Let $K_f^{\rm ret}$ consist of those positions in $K_f$ that
pass both mask exclusions and whose displayed return bound,
with the prescribed safety margin, misses all recorded points
from $z_f$ through the front collar. Only $O(Q_*)$ points can
be relevant, by the light endpoints. Hence
\[
 \frac{|K_f\setminus K_f^{\rm ret}|}{|K_f|}
 \le \frac{C}{c_f}
      \big(\epsilon_o+\epsilon_{\rm strip}+\epsilon_q\big).
\]
We treat failure of membership as one local event at departure.
All link estimates use the original draw on $K_f$. This keeps
the return test and the tests involving new translations in
one product space. After simultaneous success every witness for
the selected $u_f$ satisfies the parent's return tests.

In the initial straight departure the transverse position has
density at most $C/(c_f L^m)$. The next segment leads to the point
at $40L$. Conditional on the axial coordinates of the translations,
the transverse center at any fixed parameter time is a convex
combination of the starting position and an independent fresh
translation, up to a fixed offset. The same holds through the
adjacent roundings with the repeated translation. At least one
multiplier is at least $1/2$. The axial speed in the forward
direction is bounded below by a positive multiple of $L$ in the
rescaled time of each such piece. Thus only a time interval of
length $O(H/L)$ can matter for any given point. Testing at a
constant number of times in this interval with enlarged radii gives
a probability at most $C/(c_f M_T)$.

An incoming cylinder here is parallel to the current grid's highest
axis, perpendicular to the forward axis. Its radius $r_0$ dominates
$H$ by \eqref{g:clear} and the cylinder construction one generation
above. Cylinders with $r_0\ge L$ cannot be near a light endpoint.
For the others the corresponding time interval has length $O(r_0/L)$.
At a testing time the other $m-1$ transverse coordinates perpendicular
to the cylinder axis have marginal density $O(1/(c_f L^{m-1}))$,
by the bounded extent of the translations. Hence the cylinder
collision probability is $O((r_0/L)^{m-1}/c_f)$. This test concerns
the outgoing link. Inside the room itself, the incoming mask and
the forbidden angles already handle the cylinders.

\paragraph{A whole connecting path.}
Choose the discrete continuation supplied by Lemma~\ref{g:route}
before sampling the geometric parameters. Use independent translations
for the new vertices, the next gate and the departure auxiliary points,
retaining the repetitions specified in Section~\ref{g:geometry}.
Test each unit parameter interval together with its adjoining
roundings. The final long straight line of a child is tested
separately below. Its first segment after the last bend has length
comparable to $L$ and uses the same translation as the last vertex,
so the rounding involves only this short segment.

Except for the initial pieces just treated, the center at each
fixed time is a deterministic vector plus a convex combination
of a bounded number of independent translations. Convolution
preserves this description. Some multiplier is bounded below by
a positive constant, giving a density $O(L^{-d})$. With speed
$O(L)$, a cover by $O(L/H)$ balls of radius $O(H)$ gives the
single-point bound $O((H/L)^m)$. For a cylinder, project onto
the $m$ coordinates normal to its axis and use $O(L/r_0)$ balls
to get $O((r_0/L)^{m-1})$. The tests include the whole tube in
which a change of level might affect a reply, and the entire
exceptional ball if there is a terminal cap. Only queries and
cylinders charged to the adjacent light vertices need testing.
The union bound therefore costs $C(\epsilon_q+\epsilon_z)$ on an
ordinary interval and at most $C(\epsilon_q+\epsilon_z)/c_f$
for the first intervals, with the test of $K_f^{\rm ret}$ counted
separately.

For the target gate use \eqref{g:charge}, including the entrance
test, and the incoming strip estimate of Section~\ref{g:masks}.
By Markov's inequality the two failure probabilities are bounded by
$C\epsilon_q/\epsilon_o$ and $C\epsilon_z/\epsilon_{\rm strip}$,
respectively. A rejected narrow intersection counts as a failure
in these bounds. At this stage we test the \emph{average} entrance
cost at the target. Its actual entrance will be selected afterwards.
In particular, testing a candidate parent gate leaves the
translation of the child's first midpoint free.

\paragraph{Simultaneous choices.}
Group the point and cylinder tests of each interval into a single
event. Each event involves only a bounded number of neighboring
translations. The first intervals can also use the current child
position $u_f$, which is the sole variable of the test
$u_f\notin K_f^{\rm ret}$. The target test uses the target shift.
A simple path uses each grid vertex once. Each repeated translation
is used in a bounded number of consecutive short pieces.
Consequently the graph joining events with a common variable has
degree bounded by a constant $\Delta_*$, and each event is
independent of the family of its nonneighbors. We never include
the numerical levels, which could depend on distant choices, among
the test variables.

Take $x_*=(2+2\Delta_*)^{-1}$ and
$p_*=x_*(1-x_*)^{\Delta_*}$. If all failure probabilities are
at most $p_*$, simultaneous success has positive probability.
Indeed, condition a failure on avoidance of any subfamily of
the other events. Induct on the size of this subfamily. First
condition on avoidance of the nonneighbors, which leaves the
failure probability unchanged. Dividing by the conditional
probability of also avoiding the neighbors increases the bound
by at most $(1-x_*)^{-\Delta_*}$ by the chain rule and the
induction hypothesis. This gives the bound $x_*$ and proves
positivity of the conditioning probabilities by the same chain
rule. The empty subfamily starts the induction. This reasoning
costs no factor depending on the number of intervals.

\paragraph{Starting a nonleaf child.}
Suppose the child has height $S\ge T_0$. For $S<T_0$ the choice
of its entrance and first midpoint is deferred to the leaf rule below.
Return to the child notation $S,l,W,h,n_c$. Among the even-index
entrances, the proportion excluded by Lemma~\ref{g:route} can be
made less than $1/10$, since these entrances have positive density.
Use the unfiltered law of the entrance test, including both
translations of the joined path. The union bound for its collisions
with the parent mask is $C\epsilon_o$, including the axial part
protected by the zero-angle test. The discrete admissibility test
depends only on the entrance index and the initial weights.
For each admissible index the first stay is on the first edge,
so the gate has light endpoints. Under the original translation
law its incoming obstacle
test fails with probability at most $C\epsilon_z/\epsilon_{\rm strip}$.
We add these failure probabilities and the excluded fraction of
indices before fixing either translation. There are as yet no queries
addressed to this child. Thus we can fix an admissible entrance,
the first gate and their connecting path. At the root we instead
use the prescribed entrance and zero initial weights.

\paragraph{Retaining terminal volume.}
Consider a nonroot node of height $S$ at its final update.
Fix its recorded prefix and all earlier choices. By
Lemma~\ref{g:route} there is a set $\mathcal A$ of at least
$c n_c^m$ available columns. For each $a\in\mathcal A$ fix
one light discrete continuation to the last turn. Let $\nu_{\rm end}$
be the uniform law on $\mathcal A$ times normalized volume
on the small translation cube at scale $l$. Write $(a,\xi)$
for this pair, with $\xi$ the full translation of the last
vertex. The straight exit uses the same transverse translation
up to $z_f$. Its position $\mathsf{u}(a,\xi)$ is the nominal transverse
position of column $a$ plus the transverse part of $\xi$.
The transverse boxes of distinct columns are disjoint. Since
$n_c l\asymp W$, for every Borel set $B\subseteq\R^m$,
\[
 \nu_{\rm end}\{\mathsf{u}\in B\}\le C_f |B|/W^m ,
\]
where $C_f$ depends only on the grid and geometric constants.

Test the full line parallel to $+z$ through $\mathsf{u}(a,\xi)$, thickened
by $C h$, against all queries addressed to this node and all
prescribed cylinders. This test depends only on $(a,\xi)$ and
covers the final straight overlap. Its failure probability under
$\nu_{\rm end}$ is at most
\[
 C B_q(S)(h/W)^m + C\sum_q (R_q/W)^m
 \le C'(\epsilon_b+\epsilon_o)
\]
by \eqref{g:budget}, \eqref{g:powers} and \eqref{g:cyl}.
Here $R_q$ is bounded below by a constant times the parent's
$H$, and $h=o(H)$.

For a fixed column $a$, let $\omega$ denote the remaining
geometric variables, with their original product law $\mu_a$.
These include the terminal position for the last stay, drawn on the
retained set of its child before the return test. Let $E_{a,j}$ be the
local failure events. For the at most $K_{\rm end}$ events using
$\xi$, including the last rounding, put
\[
 p_{a,j}(\xi)=\int \mathbf 1_{E_{a,j}}(\xi,\omega)\,d\mu_a(\omega).
\]
This defines the probability on each section, even at an individual
translation of measure zero. By the interval estimates we can
require the mean of each $p_{a,j}$ over the translation cube
to be at most $p_*^2/(16(K_{\rm end}+1))$, uniformly in $a$.
Markov's inequality and a union bound give
\[
 \Pr_{\xi}\{\max_j p_{a,j}(\xi)>p_*\}
 \le \frac{K_{\rm end}p_*}{16(K_{\rm end}+1)}<1/4 ,
\]
where the maximum is over the affected events only. The line
test costs at most $1/4$ averaged over the columns. Thus the set
$G_{\rm end}$ of pairs passing both tests has $\nu_{\rm end}$-measure at
least $1/2$.

For each $(a,\xi)\in G_{\rm end}$ fix just this pair. With
the remaining variables under $\mu_a$, the affected events
have probabilities at most $p_*$ by construction. The others
retain their original bounds. Removing a fixed variable cannot
increase the degree of the dependency graph. The simultaneous
choice argument now gives a completion for this pair. In
particular, the product law used here precedes any conditioning
on success along the path.

We record the measurability needed to project these parameters.
The finite path and tube tests use continuous distances on
compact pieces, with fixed slack for the actual supports.
For the angular tests of Section~\ref{g:masks}, restrict the
points and translations to compact bounding boxes. For each
positive dyadic $r$, exhaust $r\le a_c(x)<2r$ by the closed
conditions $r\le a_c(x)\le2r-1/j$, $j\ge1$, and exhaust other
strict inequalities in the same way. The map $(y,t)/a_c(x)$
is continuous on each piece. The condition that a test angle
has distance strictly less than a given number from the image
is a countable union of compact projections, by using closed
distance margins. Taking the closure of the image preserves
this distance. Non-strict tests follow by countable intersection.
The discrete choices are finite. Integration therefore gives
measurable angular volumes and section probabilities, so
$G_{\rm end}$ is measurable.

By inner regularity take a compact $G_0\subseteq G_{\rm end}$
with $\nu_{\rm end}(G_0)\ge1/4$ \emph{before} projecting. Set
$K_f=\mathsf{u}(G_0)$ for this node. Continuity on each column makes
$K_f$ compact, and
\[
 \tfrac14\le\nu_{\rm end}(G_0)\le\nu_{\rm end}\{\mathsf{u}\in K_f\}
       \le C_f |K_f|/W^m .
\]
Every position in $K_f$ has a witnessing pair in $G_0$ and
hence a completion of the fixed prefix. Its parent can later
test $K_f^{\rm ret}$ and the outgoing link using positions alone,
since the return bound is uniform over their possible levels.
We select a witness only for the position actually used.
This avoids any measurable selection of completed paths.

\paragraph{Leaves.}
For $S<T_0$ the parent gate and masks are already fixed. Wait
until the child's only query arrives to choose its entrance and first
midpoint. If there is no query, make this choice only when completing
the empty history. All replies already made outside the child's
region are independent of these choices, by the common axial
entrance and the protection of the older history described below.
Thus the one query, if present, is known before any answer
is required. Use the same large grid and the path of
Lemma~\ref{g:route} with zero updates, traversing the stay edges
without installing rooms. At the first midpoint insert a straight
join with a fresh small translation $\xi_0$. Use the joined
entrance through the translated vertex and the $120l$ approach
of Section~\ref{g:geometry}, with $\xi_0$ as the gate translation.
Retain $\xi_0$ up to $120l$ beyond the midpoint, then join the
next independently translated vertex. Keep $\vartheta=1$
throughout this leaf, including both sides of the join.

We specify the levels to make the dependence on the prefix explicit.
The first midpoint has nominal budget zero in the child grid, so its
level is $A'_0=A_i-(K+M_0)S$. Let $b_{\rm pre}$ be the arc length
from the origin of the room to this midpoint after rounding. Since
$b_{\rm pre}=O(PW)=o(S)$, the entrance adjustment between $W/2$ and
$W$ subtracts a nonnegative bump of integral
$(M_0-d_0)S-b_{\rm pre}$ from slope $-1$. This gives precisely
$A'_0$ starting from $A_i-(K+d_0)S$. All data determining this
adjustment are fixed by the prefix.

For a continuation let $\bud_f$ be the nominal length traversed on the
grid from the midpoint to the last turn, divided by $A$, plus $W$ for
the final column. Let $b_{\rm post}$ be the actual arc length from
the midpoint to $z_f$. Each traversed grid edge has length comparable
to $Al$, and the last straight segment has length comparable to $W$.
Thus $b_{\rm post}\asymp\bud_f$ and
$M_1\bud_f>b_{\rm post}$ by the choice of $M_1$ in
Section~\ref{g:geometry}. Fix a nonnegative smooth function $\varphi$
of integral one supported in $(1/3,2/3)$. In arc length $t$ from the
midpoint set
\[
 a_0(t)=A'_0-t-(M_1\bud_f-b_{\rm post})
               \int_0^{t/b_{\rm post}}\varphi(v)\,dv .
\]
This gives $a_0(b_{\rm post})=A'_f$, $-C\le a_0'\le-1$ and
$|a_0''|=O(1/b_{\rm post})=O(1/l)$. Since $b_{\rm post}\gtrsim W\gg l$,
the level has slope $-1$ on the entire shared extension and on the
final overlap. In particular the value and gradient near the join
are independent of the choice of suffix, even when its length varies.

We must fix one prefix before replying, while keeping many possible
ends. Include the entrance and prefix tests against the parent
mask. Test the suffix against the single query, including a
straight overlap extending $10l$ back from the midpoint. Both
formulas have slope $-1$ and the same radial term throughout
that overlap. Before fixing $\xi_0$ the straight part has
transverse density $O(l^{-m})$, and the short pieces beyond it
have the ordinary
translated tube estimates. The query can be near only a bounded
number of grid edges by the spacing and simplicity of the path.
Thus its added failure probability is $O((h/l)^m)$, as small as
needed by increasing $T_0$.

Fix the query, if present. Draw an admissible even entrance
index and the two entrance translations, including $\xi_0$.
Write $\pi$ for their joint law and $p$ for a prefix so drawn.
Restricting to admissible indices increases the mean entrance
failure bound by at most $10/9$. For each such index fix the
discrete continuations in advance. Draw the column and terminal
translation with the preceding law $\nu_p$ on pairs $(a,\xi)$.
This law depends on the entrance index alone. All remaining translations have their original
product law for the chosen discrete continuation.

Discard pairs $(p,(a,\xi))$ that fail the prefix or line test.
For every local event using a prefix or terminal translation,
integrate its failure indicator over the remaining product law,
holding $p,a,\xi$ fixed. Discard the pair if any such integral
exceeds $p_*$. Only boundedly many events are affected. Their
mean probabilities can be made arbitrarily small uniformly in
the discrete continuation, by the first and last interval
bounds. Markov's inequality and the prefix and line estimates
therefore give, for the surviving sections $G(p)$,
\[
 \int \nu_p(G(p))\,d\pi(p)>\tfrac12 .
\]
Choose a single prefix $p$ with $\nu_p(G(p))\ge1/2$. For each
pair in this section the simultaneous choice argument applies
to the remaining product law. Compact restriction and projection
within this one section give $|K_f|\ge W^m/(4C_f)$ as before.

Answer from the fixed prefix wherever it changes the base
field and from the base field elsewhere. Every surviving suffix
misses the query with the safety margin, so this answer holds
for every retained end. With no query, omit the point test.
Completing that empty history commits no prefix for a later call.

\paragraph{Induction and consistency of the replies.}
At a nonleaf, the arrival path, gate position, reference level
and both masks are fixed when a stay opens. Process the next
block of at most $B_q(S)$ queries in that room. Use the fixed
formulas on completed portions and the child's online rule in
its region, inserting its answer by the prescribed parent formula.
Pass every query in $\mathcal D_i$ to the child, even where
the answer reduces to the base field. Apply the correction
$(\mathcal M_i^{\rm corr},\nabla\mathcal M_i^{\rm corr})$
of the induction assertion to its reply.
The region contains
all possible child changes through the exit overlap. Indeed the
entrance before the plateau stays on the axis up to its $O(h)$
tube, and the remaining grid and its collars stay within the
prescribed half-widths with room to spare. Use the child formula
through the cut $z_f-5l$ and the common continuation up to $z_f$. In the remaining
part of the room use the masked broad formula until the return
is chosen. Elsewhere beyond the fixed path use the public field.
The incoming collar has a common formula. At the other end,
reserve the last straight portion outside the grid up to $z_f$
for the child, and start the test for the return on the common
straight band there. The private formula on that band agrees
from either side by \eqref{g:priv}. The final line test protects the
forwarded queries against any change on this band.
Every point addressed to this node is recorded for its own
weight update, whether or not it was passed to the child.

To verify protection of the earlier history, fix any admissible
child completion. In the case with cylinders,
a charged point on the plateau $a=W$ has $a_q=W$, so its cylinder $\mathcal Z_q$
is centered at $u_q$ itself. The entrance test and the exclusions on
the child grid keep the thin changes away from this cylinder. On the
axial approach with $a<W$, whenever the cutoff can act, the zero-angle
test excludes the entire thin tube. The return is protected by the
forbidden angles of Section~\ref{g:masks}. Together with the unchanged
public formula off the support, these tests handle the older history
without replaying it to the child.

After the block apply the path update. Choose an admissible
child end, a witnessing completion, the new link and, if needed,
the next gate and its masks by the preceding tests. For the last
block of a nonroot node retain the whole set of admissible ends
just constructed. The child reproduces its own replies. The
return and the newly chosen links avoid the recorded points
where they could change those replies. At the target room the
masks restore the old public field near old queries. On incoming
cylinders every change is either avoided or removed on an open
neighborhood by the strip mask. Consequently both the values
and gradients agree with the entire list, including points
queried before the current gate opened. These arguments use
identities on overlaps and apply also to a query on an artificial
cut. If the list ends early, finish the block immediately and
use empty blocks for the remaining stays. This proves the
induction assertion and gives the same construction at the root
with the capped departure in place of a free terminal column.

Finally, the lower bound on the fraction of terminal columns
comes from Lemma~\ref{g:route}, so $C_f$ can be fixed before the
probability tolerances. Take $c_f$ no larger than the leaf and
nonleaf volume constants. In particular no density loss is
multiplied over the generations. Fix the geometric constants
and grid proportions, then choose the allowed strip volume small
compared with $c_f$. Next decrease $\epsilon_z$, then $\epsilon_o$
to meet the initial mass bound after division by $\epsilon_z$,
then $\epsilon_q$ for the local tests and finally $\epsilon_b$
for the weight increments and terminal test. Increase $T_0$
last. All local probabilities can thus meet the stricter bounds
used for freezing the ends. At no point do we integrate a
query or an output of the deterministic strategy as a function
of a random input.

\subsection{Completing the hard instance and changing the domain}\label{g:finish}
\paragraph{The last block at the root.}
There is no virtual gate at the root. After the final stay use the capped departure ending at $120L$. Test its entire exceptional ball of radius $C_6H$ against the recorded points. This is an end-ball test in the last block with the same local probability bound. If a putative strategy halts within $B_q(D)-1$ calls, record its output as one further point. Continue the construction with empty updates if necessary. A rule specified only on attainable histories may first be extended arbitrarily. If the strategy fails to halt at the claimed budget, complete its record there. The completed function reproduces all replies, so the record is attainable. In the first case even the output misses the exceptional ball. This proves a lower bound of $B_q(D)$ in physical units. The selections use only fixed finite lists of points. The argument never integrates a decision of the algorithm over a distribution of histories.

\paragraph{Uniform bounds.}
All local formulas agree on open overlaps, including the regions protected by the masks. On their respective neighborhoods the gradients are Lipschitz with one common bound. A finite subdivision of any segment in the cube subordinate to these neighborhoods gives the same global bound by the triangle inequality. The formulas extend to a neighborhood of the cube since all changes are separated from its boundary. The root field is $O(D)$ in absolute value, as $Nn^{d-2}=O(D)$. Within a node the total nominal budget is $O(T)$, and the field relative to its inherited level, its reference levels and the levels on its links are bounded by $O(T)$. A positive mask inside a smooth minimum cannot decrease the value, and the outer clip bounds the value above by the public field. For the private return the variable smoothing scale is $O(T)$ on the chart. Thus $s_\lambda(f,g)\ge\min(f,g)-\lambda/4$ bounds the additional loss by $O(T)$ per generation. These bounds sum to $O(D)$ since $S/T\le1/2$ uniformly. We obtain constants $M,C,c_*>0$ with
\[
 \Lip_{[0,N]^d}(\nabla F)\le M,\qquad |F|\le CD,\qquad
 \rho_F\ge c_*\quad\text{outside the terminal ball}.
\]
For the boundary assertion use the feasible directions of Appendix~\ref{app:det-field}.

\paragraph{The cube.}
Set $f(x)=F(Nx)/(MN^2)$ and $D=c_0 X^{1/b}$. Since $N\asymp D^b$, a sufficiently small fixed $c_0$ gives $MN\eps<c_*$. The residual rescales by $1/(MN)$ and each call costs one physical query. The preceding argument and \eqref{g:budget} give $\RDc(\eps)=\widetilde\Omega_d(X^{\beta/b})$. Here $\beta/b=5-\sqrt{17}$ for $d=3$, and $\beta/b=p_d$ for $d=4,5$.

\paragraph{Extension to the whole space.}
Put $K_{\rm in}=[H,N-H]^d$ with $H=\sqrt D$. All changes to the root field are in the interior of $K_{\rm in}$. A signed step of length $H$ is possible in each coordinate from every point of the cube. Applying the one-dimensional Taylor bound to this step and using $|F|\le CD$ gives $|\partial_j F|\le 2CD/H+MH/2=O(H)$.

Define a scalar map equal to the identity on $[H,N-H]$. At $H-t$ for $0\le t\le H$ set its value to $H-t+t^2/(2H)$ and farther left to $H/2$. Reflect about $N/2$ to define it to the right. Let $P$ apply this map coordinatewise and set
\[
 G(q)=F(P(q))+\tfrac12\dist(q,{K_{\rm in}})^2,\qquad q\in\R^d.
\]
The map $P$ is nonexpansive with $\Lip(DP)\le 1/H$. The gradient bound just proved and the Lipschitz continuity of $q-\Pi_{K_{\rm in}}q$ give $\Lip(\nabla G)=O(1)$.

For $q\notin {K_{\rm in}}$ put $y=P(q)$. Some $j$ and sign $\tau$ satisfy $\tau\partial_j F(y)\ge c_{\rm out}>0$ and $\tau(q_j-(\Pi_{K_{\rm in}}q)_j)\ge0$. Indeed, if a sign-changing coordinate has left its initial plateau, take the largest such index and $\tau=1$ as in Appendix~\ref{app:det-field}. It lies above the lower edge of ${K_{\rm in}}$. Otherwise use any coordinate outside the inner interval and its outward sign in the Huber field. The point $y$ is still outside ${K_{\rm in}}$ on the same side in every such coordinate. With $t=|q_j-(\Pi_{K_{\rm in}}q)_j|$, possibly zero, this gives
\[
 \tau\partial_jG(q)\ge c_{\rm out}(1-t/H)_++t\ge c_{\rm out} .
\]
On ${K_{\rm in}}$ the gradient is unchanged. In particular there are no extra stationary points at the joins. With $q_0$ the cube center, $G(q_0)-\inf G\le2CD$. Choose $A_*$ to dominate both $2C$ and the uniform gradient Lipschitz bound of $G$. For $0<c_2<\min(c_*,c_{\rm out})$ put
\[
 D=\left(\frac{c_2}{A_*\eps}\right)^2,\qquad
 f(x)=\frac{G(q_0+\sqrt D(x-x_{\rm in}))}{A_* D}.
\]
This is an admissible input. The map and penalty are known, so each query is simulated by one cube query at $P(q)$ with $q=q_0+\sqrt D(x-x_{\rm in})$. Any successful output maps into ${K_{\rm in}}$ with gradient norm at most $c_2$ and hence into the terminal ball. Recording the projected output as above proves $\RDs(\eps)=\widetilde\Omega_d(X^{2\beta})$ and completes both deterministic lower bounds.

\section{Sharper randomized lower bounds in small dimensions}\label{app:smallrandom}

We prove the low-dimensional lower bounds of Theorems~\ref{thm:cube}
and~\ref{thm:space}. On either domain the physical lower bound is
$\Omega_d(D^{\alpha_d})$, with no logarithmic loss. The construction
separates three lengths that were comparable in the original straight
array. These are the spacing of the gates, the distance to the stop
and the height of a child. In dimension three we also give the child
more space in the coordinate parallel to the wall than in the coordinate
normal to it. This lets a thin return remain hidden even as it approaches
the wall.

\subsection{Scales and layout}\label{h:scales}
In this appendix put
\[
 p=\alpha_d=\frac{\sqrt{4d+1}-1}{4},\quad
 \lambda=\frac d{d+2p},\quad \mu=\lambda p,\quad
 g=\frac12+\frac{2\mu}d,\quad r_0=\frac1{2\lambda}=\frac12+\frac pd .
\]
The identity $2p^2+p=d/2$ gives
\begin{equation}\label{h:id}
 p=1-g+\mu,\qquad
 2+(d-2)g=d/2+2p,\qquad
 \lambda(d/2+2p)=d/2+\mu .
\end{equation}
In particular $1/2<\lambda<g<1$, since
$g-\lambda=(3p-d/2)/(d+2p)>0$ for $3\le d\le5$.
For a constant $\delta\in(0,10^{-3})$ chosen below use, at every node,
\begin{equation}\label{h:heights}
 H=\sqrt D,\qquad L=\delta^2D^g,\qquad S=\delta D^\lambda,
 \qquad h=\sqrt S,\qquad K=D^\mu .
\end{equation}
Here $K$ measures the desired reciprocal hit probability at a single
exit. We have $S^p=\delta^pK$ and $(D/L)K=\delta^{-2}D^p$.
Once $\delta$ is fixed, $H\asymp_d S^{r_0}$ and $S=o(L)$.

In the coordinates $(x,y,z)$ of a room, let $W=S^w$ and $Z=S^{z_0}$ be
the available transverse scales for the child in each of the $d-2$
middle coordinates and in the last coordinate, respectively. Let $R$ be the scale
of the stop abscissa and $Y$ the final transverse half-width in a middle
coordinate. Take
\begin{equation}\label{h:widths}
\begin{array}{c|cccc}
 d & w & z_0 & R & Y\\ \hline
 3 & 1+p-r_0 & 4r_0-2 & S^{r_0+p/2} & \asymp_d R\\[2pt]
 4,5 & (d r_0+p-1)/(d-1) & w & S & S^{((d-1)r_0+p-1)/(d-2)} .
\end{array}
\end{equation}
The three-dimensional profile below specifies the constant in $Y$
up to a vanishing relative error. The resulting comparisons are
\begin{equation}\label{h:scalescheck}
 \begin{gathered}
 h\le\sqrt R\ll H\ll Z\le W\ll Y,\qquad
 L(S)\ll Z,\qquad W\ll S\le R\ll L\ll D,\\
 S W^{d-2}Z\asymp_d RY^{d-2}H
 \asymp_d H^d K\asymp_d L^d/K,\qquad
 H^{d-1}/(RY^{d-2})\asymp_d K^{-1},\\
 S^{(d-1)/2}/(W^{d-2}H)\lesssim_d K^{-1},
 \qquad (d-2)w+z_0=1+(d-2)g .
 \end{gathered}
\end{equation}
Here $L(S)=\delta^2 S^g$ is the child's spacing. To check the first
line for $d=3$, use $5/8<p<2/3$ and
\[
 \begin{gathered}
 g=2p-1/2,\qquad w=1/2+2p/3,\qquad z_0=4p/3,\\
 w-g=2(z_0-g)>0,\qquad 1<r_0+p/2<g/\lambda=1/2+p .
 \end{gathered}
\]
Moreover $w+r_0=1+p$, so the bound involving $S^{(d-1)/2}$ is
tight in powers. For $d=4,5$, $w-g=(1-g)/(d-1)>0$,
$w-r_0=(r_0+p-1)/(d-1)>0$ and the exponent of $Y$ exceeds $w$
by $(w-r_0)/(d-2)$. It is below one because
$p<d(d-1)/(2(2d-1))$. The excess of $(d-2)w+r_0$ over
$p+(d-1)/2$, multiplied by $d-1$, is
$p(d^2-2d-1)/d-(d-2)/2>0$. The volume identities follow from
\eqref{h:id} and \eqref{h:widths}. In particular the choice of $W,Z$
both accommodates the child and keeps the volume of a later room
small enough.

\paragraph{Layouts.}
Use the nominal gates, ordered grid, rounding and public levels in
Appendix~\ref{app:spec}, with \eqref{h:heights} at each height.
Use a child precisely when $S\ge D_*$. At a straight node of height
$D$ take transverse scales $D^w,D^{z_0}$, hence $W,Z$ for its child.
Replace the common transverse horizon by $D^w/L$ on each middle
axis and $D^{z_0}/L$ on the last axis. The first horizon is one.
The whole-space root is a straight node. For the cube root take
\[
 m=\lceil d/2\rceil,\qquad n=(D/L)^{2/d},\qquad v=n^{m-d/2},
 \qquad N=nL=\delta^{2-4/d}D^{1/2+2p/d}.
\]
Use \eqref{eq:grid} and the horizons in Section~\ref{sec:lower-cube},
namely $1$ on the first $m-1$ axes, $v$ on axis $m$ and $n$ on the
remaining $d-m$ axes. The shifts are given by \eqref{eq:tents}
and \eqref{eq:coef-grid}, without any change to their law or to the
prefix rule. Take the displacement multiplier $\sigma$ of
Appendix~\ref{app:constants} sufficiently small, independently of
$\delta$. In both layouts $J\asymp_d D/L$ with comparison constants
independent of $\delta$, after increasing $D_*$ depending on $\delta$.
The recursion is finite since $S\le D^\lambda$.

\paragraph{Room and return.}
We specify the replacements for the two profiles in Appendix~\ref{sec:room}.
Keep their original transition intervals in units of $S$ up to $x=S$.
The middle half-width $a(x)$ rises to $W$ and the last half-width
$b(x)$ rises to $Z$ and then falls to zero. For $d=4,5$, retain the
increase of $a$ from $W$ to $Y$ on $[S,1.25S]$. For $d=3$, fix a
smooth nondecreasing function $\psi_0$ equal to zero on $(-\infty,0]$
and one on $[1,\infty)$. Put
\[
 J_R(x)=\int_{-\infty}^x
 \psi_0((t-S)/S)\psi_0((1.4R-t)/(0.2R))\,dt .
\]
For $x\ge S$ set $a(x)=W+\eta J_R(x)$ with a fixed sufficiently
small $\eta>0$ and let $Y=a(1.4R)$. Thus $Y\asymp_d R$,
$a(x)\ge W$ on $[S,\infty)$ and $a(x)\gtrsim_d x$ on
$[4S,2R]$. For convenience set $J_R\equiv0$ if $d=4,5$.
In all cases the terminal plane of the room is now $x=2R$.

The virtual gate $(x_f,y_f,z_f)$ of the child satisfies
$x_f=0.40S+O_d(L(S))$, $\|y_f\|_\infty\le W/4$ and
$|z_f|\le Z/4$. Replace \eqref{eq:stop} by
\begin{equation}\label{h:return}
 \begin{aligned}
 b_+(x)&=b(x)+(1-b(x)/Z)H/8,\\
 y(x)&=a(x)y_f/W,\qquad z(x)=b_+(x)z_f/Z,\\
 x_f&\le x\le x_*=1.7R+0.4Rz_f/Z .
 \end{aligned}
\end{equation}
This is still a straight continuation through $x=0.52S$.
The last coordinate keeps a random displacement even when $b=0$.
Its excess over the section in absolute distance is at most $H/32$.
At the stop $P$, $1.6R\le x_*\le1.8R$, $P_y=Yy_f/W$ and
$|P_z|\le H/32$. At a leaf instead use the axial line up to $1.7R$.
In all cases use the turn of Appendix~\ref{app:private} with length
scale $h_R=\sqrt R$ in place of $h$. The outgoing reference link
starts at $P$ and follows the same vertices as before.

For clarity, the following substitutions apply whenever we use a chart from Appendix~\ref{app:analytic}. The widths are extended constantly past their end planes. Here $T(x)=S+J_R(x)/8$ is the base smoothing width of the inner minimum, as derived below.
\begin{center}
\small
\begin{tabular}{@{}lll@{}}
\toprule
Quantity & Section~\ref{sec:space-construction} & Present construction\\
\midrule
Spacing at height $S$ & $S^k$ & $\delta^2 S^g$\\
Child transverse scales & $W,W$ & $W,Z$\\
Front plane & $2S$ & $2R$\\
Last coordinate at the stop & $0$ & $P_z=Hz_f/(8Z)$ for a child\\
Base width of the inner minimum & $S$ & $T(x)$\\
Length scale of the turn & $h$ & $h_R=\sqrt R$\\
\bottomrule
\end{tabular}
\end{center}
Only the middle coordinates use the factor $a(x)/W$. In particular the last coordinate of the return retains randomness after $b(x)$ vanishes.

\subsection{Uniform smoothness and exact locality}\label{h:regularity}
We verify the changes to Proposition~\ref{prop:realization}. All
constants in the analytic estimates can be chosen before $D_*$.
In particular the same constants apply at every depth.

\paragraph{Clearance and exterior fields.}
The increment bound for the displacements is unchanged. In
\eqref{geo:interior} impose the bound $D^w/2$ in the middle
coordinates and $D^{z_0}/2$ in the last one. Indeed, the respective
displacements are at most $\sigma D^w$ and $\sigma D^{z_0}$, with
an additional $O_d(L)$ for links and their collars. Both widths
dominate $L$. Apart from the entrance and the extension beyond the virtual gate, the child array lies in $0.25S<x<0.45S$, with
clearance at least $Z/2$ in every transverse coordinate. All room
diameters are $O_d(R)=o(L)$, and $P_z=O(H)=o(L)$. Thus the two
forward and escape projections of the first direction still exceed
$\kappa=1/3$, by the bounds on $V_1$ in \eqref{eq:bend}.
The separation argument of Appendix~\ref{app:layout} uses shifts
of at most $L/10$ between neighbors, these projection bounds and
rooms of diameter small compared with $L$. The same projected
lattice and the same bound of three edges between consecutive gates
apply for $m=2,3$. In particular, the number of indices in (R3) is
bounded independently of $\delta$ in both layouts.

The whole-space Huber field and the child exterior $A_i+x$ satisfy
(X1)--(X3) by these clearances. On the cube the proof of
Lemma~\ref{lem:cube-field} uses $n/v\to\infty$, $Ln^m/v=D$
and $N\ge L\gg H$. In particular the sign profiles still give
gradient bound $O_d(D/N)=o(H)$ and gradient Lipschitz bound
$O_d(1+D/(NL))=O_d(1)$. The direction estimates are unchanged
since each gate and its room stay on the same sign plateaus and
the shifts on axis $m$ are bounded by $\sigma vL$. The root
entrance and terminal cap use the original formulas, with
$H=o(N)$ and $N=o(D)$ on the cube. All modifications on the
cube remain in its interior at distance $\gtrsim_d N$ from its
boundary. The argument for the normal-cone residual in
Section~\ref{sec:lower-cube} applies.

\paragraph{The public room.}
In \eqref{an:room}, \eqref{an:envelope} and \eqref{eq:room-support}
use $2R$ in place of $2S$ for the front plane, and take
$\mathcal M=0$. We have $\|\bar a'\|\le1/10$,
$\|\bar a''\|=O_d(1/S)$ and $\|\bar a'''\|=O_d(1/S^2)$ for
$\bar a=(a,\ldots,a,b)$. These follow from the fixed rescaled steps
and the integral defining $J_R$. For $d=3$ choose $\eta$ so small
that $\|\bar a(x)\|\le x/3$ for $x\ge0.10S$ and large $D$.
This holds also for $d=4,5$ since $Y=o(S)$. Hence $R_u<x$ there
on the room chart, using $H=o(S)$. The proof of
Lemma~\ref{lem:broad} now applies with the new front plane in
the derivatives of $V$.
In fact $\varphi=O_d(R)=o(D)$, $H\|\bar a''\|=o(1)$, and
\eqref{an:wall} holds with $(x-2R)_+$. The two portions of the
closed envelope with $x\le S$ and $x\ge S$ have enclosing boxes
of volumes $O_d(SW^{d-2}Z)$ and $O_d(RY^{d-2}H)$ respectively.
This counts the collars as well.

\paragraph{The inner minimum.}
A long return in dimension three calls for wider smoothing far from the
child. Put
\[
 T(x)=S+J_R(x)/8,\qquad
 I=s_{T(x)+V/2}(\mathcal L+\alpha r^2,\mathcal C).
\]
Here $\alpha$ is the fixed radial penalty from Appendix~\ref{app:constants}.
Thus $T=S$ through both child overlaps, $0\le T'\le1/8$,
$|T''|=O(1/S)$ and $T\asymp_d S+x_+$ up to the front plane.
On the outgoing cone $T$ has a constant value $T_*\asymp_d R$.
Keep the levels of Appendix~\ref{app:private}, including the
arc-length decrease on the entire return and turn. The slopes of
the transverse graph are bounded by $1/10$ and its next two
derivatives by $O_d(1/S),O_d(1/S^2)$. In particular $S\gg h_R$
by \eqref{h:scalescheck} and $H\ll S$. At the final turn
the two lines differ by $O_d(h_R)$ throughout the transition
interval of length $2h_R$. Thus after interpolation the first
three transverse derivatives are bounded by $O_d(1)$,
$O_d(1/h_R)$ and $O_d(1/h_R^2)$, respectively. This gives
a uniform positive forward projection $\kappa_1$ and, after
arc-length parametrization, the curvature bounds of
Lemma~\ref{lem:normal} with $b_1=h_R$. Hence the normal radius
is at least $\eta_1 h_R$ on the entire return with the turn and
its short straight extension.

Here is the replacement for \eqref{an:gap}. On a tube of radius
at most $\eta_1 h_R$ along the narrow portion, and on the outgoing
cone within $O(\Upsilon H)$ of the stop, we have, for some fixed $C$,
\begin{equation}\label{h:gap}
 3T(x)\le A_i+\varphi-\mathcal L\le C T(x).
\end{equation}
On the narrow tube $V=0$ since the center is within $H/32+O_d(h_R)$
of the prescribed sections, the widths have bounded derivatives
and the front is still at distance $\gtrsim R$ near the stop.
At the rear the assertion on $V$ uses the radial cap of the
entrance. Before the child the lower bound in \eqref{h:gap}
follows from $d_0S+\varphi+x\ge d_0S$. For a child return the
initial drop $A_i-A'_J$ lies between $M_0S$ and $(M_0+M_1)S$.
On this return and on the forward part of a leaf, $\varphi=x$
for $x\ge0.10S$ and $3T(x)\le3S+3x/8$. The drop from the
reference level is at least $\min(d_0,M_0)S-O_d(h_R)$ and at
most $C'(S+x_+)$ because the forward projection is bounded below.
The latter estimate includes the change from the foot to the query
point, which costs $O_d(h_R)$ in abscissa. In the cone the analogous
cost is $O(\Upsilon H)=o(S)$ and the level remains constant on
each normal section. These estimates prove \eqref{h:gap}.

On the narrow portion, the closed inner change is confined to
$r\le r_*(x)=\sqrt{(C+1)T(x)/\alpha}$.
Use the open chart $r<2r_*(x)$, taking $\alpha$ sufficiently large
that $2r_*(x)<\min(\gamma,\eta_1)h_R$ on it. The formula is already
$\mathcal C$ on the outer annulus. The exterior clip is inactive
on the narrow changes by \eqref{an:depth}. In the inner band
the Hessian remainder in \eqref{an:minimum} is bounded since
$r^2=O_d(T)$, $\|\nabla T\|\le1/8$ and the gradients of the
two inputs differ by $O_d(\sqrt T)$. The individual Hessians
are bounded by \eqref{an:normal} and the profile bounds. This
argument covers the variable-radius chart, since the radius is
used only to specify its open domain.

On the rear and entrance $T=S$, so the proof of
\eqref{an:entrancegrad} is unchanged. On the return, the turn
and the portion of a leaf with $x\ge0.10S$, write $b_*=\linw$.
With $t$ the tangent and $\nu$ the normal displacement, the
gradient is
\[
 b_*(-\tau t+2\alpha\nu)
 +(1-b_*)(1-b_*T'(x))e,\qquad 3/4\le\tau\le3/2.
\]
If $b_*=1$ its tangential component has absolute value at least
$3/4$. If $0<b_*<1$, \eqref{h:gap} implies
$\alpha r^2\ge2T\ge2S$. A gradient of norm at most one gives
$2\alpha b_*r\le2$ by the normal projection. Hence $b_*=o(1)$
uniformly, and the tangential projection is at least $\kappa_1/2$
for large $D$. The broad estimate applies when $b_*=0$.

\paragraph{Crossing the wall.}
Near the stop $\varphi=x$ and $V=(|z|-H)_+^2$ as before.
The new stop has $|P_z|\le H/32$. With $s$ measured from the end
of the turn as in Appendix~\ref{app:wall}, take the same cone
with $h_R$ in place of $h$. In the inner change,
\[
 \alpha r^2\le(C+1)T_*+3V/2,\qquad
 V\le(3h_R+s+r)^2 .
\]
Indeed the overshoot $H/32$ at the stop is absorbed by the
subtraction of $H$ in $V$. Thus $r\le\gamma(h_R+s)$ after
increasing $\alpha$. In this subcone
$z\ge-H/32-3h_R+\kappa s-\gamma(h_R+s)>-H$.
Consequently where $V>0$ its derivative has the sign required
in Lemma~\ref{lem:cone}. The gradient formula there is unchanged
because $T$ is constant. The two projections now give the same
contradiction to a small gradient, with $\alpha r^2\ge2T_*+V/2$
in the inner transition and $\alpha r^2\ge3D$ in a pure private
region meeting the exterior band. The Hessian estimate uses
$\alpha r^2=O(T_*+V)$ in the inner transition and
$T_*=O(R)=o(D)$ in the outer one.

For the support estimate $\mathcal C-\mathcal L\ge2(T_*+V/2)$,
so the computation of Lemma~\ref{lem:cone} again gives
$I\ge\mathcal L+\alpha r^2/3$ on the inner change. Since
$A_i-\mathcal L=O_d(R)=o(D)$, any such change surviving the
exterior clip has $r\le C_6H$. On $\Upsilon H\le s\le4\Upsilon H$
and $r\le2C_6H$ we have
$z\ge(\kappa\Upsilon-2C_6-1)H$. Thus for large fixed $\Upsilon$
the clipped expression there is exactly
$s_D(\mathcal L+\alpha r^2,\ell)$ on the overlap, by the same
wall inequality. At $s=4\Upsilon H$ the subcone is outside
$\Omega_i$ since $(4\kappa-4\gamma)\Upsilon-1>9\Upsilon/8$
for sufficiently large $\Upsilon$ and $\gamma<\kappa/8$.
For $s\le\Upsilon H$ the tube of radius $C_6H$ is inside the
room since $\Upsilon+C_6+1<9\Upsilon/8$. At the near join
$0<s<h_R$ the narrow and cone formulas have the same foot
by Lemma~\ref{lem:normal}, $V=0$ on their changes, and the
identical constant $T_*$ applies. The closure at $s=0$ has
$r\le r_*(x)$ and that of the narrow chart at $s=h_R$ lies in
$r<\gamma h_R$. This accounts for both end sections.

\paragraph{Assembly and the value budget.}
The overlaps of Appendix~\ref{app:match} at $0.10S<x<0.15S$
and $0.48S<x<0.52S$ are unchanged. There $T=S$, the
background is $A_i+x$ throughout the changes and the private
curve is straight. At the cut sections the closed changes have
$r\le r_*(x)<\min(2r_*(x),2C_6h)$, increasing $\alpha$ if
necessary. The outgoing overlap was checked above. At departure
the drop relative to $A_i$ is $O_d(R)=o(L)$, so the interpolation
\eqref{eq:link-profile} retains its slope and derivative bounds.
All subsequent level budgets are still nominal. For the outer
charts the proof of Lemma~\ref{lem:coverage} uses the new front
plane $2R$ and the stop interval $[1.6R,1.8R]$. The passage
through the lateral wall was verified above. All other chart ends
have the same straight collars. For clarity, the separation estimate
depends on incidence. Projected nonincident grid edges are at least
$1000L$ apart. The displaced, rounded links remain within $100L$
of their respective projected edges by Appendix~\ref{app:layout}.
The additional room enlargements are $O_d(R)=o(L)$.
At a common room the incoming link stops at the entrance collar,
whereas the departure starts at abscissa at least $1.6R$. Allowing
for the two link collars leaves clearance at least $1.6R-O_d(H)$,
positive by \eqref{h:scalescheck}. The intended joins with the room
have already been checked,
so these are all the joins required by Lemma~\ref{lem:patch}.

In Lemma~\ref{lem:assembly} use $A_i-K_FR$ for the lower bound
on $I_{\mathrm{room}}$. Indeed \eqref{h:gap} and
$\mathcal C-(T+V/2)\ge A_i-T$ give this bound locally with a fixed
constant. Child links are bounded below by $A_i-O_d(S)$.
For a room of the child the stop scale $R(S)$ at height $S$
is $o(S)$, in particular at most $S/2$. Its reference level is
at least $A_i-(M_0+M_1)S$. After the child's exterior clip the
inductive bound is therefore at least
\[
 A_i-(M_0+M_1+1/4)S-K_F S/2\ \ge\ A_i-K_F R
\]
for large fixed $K_F$. By \eqref{an:inactive} the parent clip
acts as the identity on the entire child. The local gradient bounds
combine by taking a minimum and the Lipschitz constants by taking
a maximum, independently of the number of generations. Thus the
assembly and the root argument of Appendix~\ref{app:analytic}
give \eqref{eq:step1-space} or \eqref{eq:step1-cube}, respectively,
with fixed $M,c_{\mathrm{res}}>0$.

Use \eqref{eq:hidden-decomp} with the new closed room envelopes,
the new link enclosures and the terminal ball at the root.
In a room with a child, let $\Gamma_{\rm ret}(x')$ parametrize the return by its axial coordinate from the virtual gate to the start of the turn, including the continuation through $0.52S$. Use the closed set
\[
 \bigcup_{x'}\Bball\bigl(\Gamma_{\rm ret}(x'),C_{\rm ret}\sqrt{T(x')}\bigr).
\]
It is compact by continuity on the closed parameter interval. A point $q$ of the modified return with axial coordinate $x$ lies within $A\sqrt{T(x)}$ of some such center, by the chart radius $2r_*(x)$ or the continuation radius $C_6h$. Since $|x-x'|\le A\sqrt{T(x)}$ and $|T'|\le1/8$,
\[
 T(x')\ge T(x)-A\sqrt{T(x)}/8\ge T(x)/2
\]
for sufficiently large $S$. Choose $C_{\rm ret}\ge\sqrt{2}A$. The reverse comparison, needed to estimate the probability of a hit, is proved below.
Enclose the turn and cone by the stop ball of radius
$8\Upsilon H$, and the reference link by its usual $O_d(H)$ tube.
Include the entire private route at a leaf.
The child contribution is confined to the fixed envelope of the
selected room. The functions $a,b,T$ depend only on the public
scales. The return depends on the virtual gate and the outgoing
link also on the next gate, with no other new data. In particular,
from $x_f$ through $0.52S$ we have $a=W$ and $b_+=b=Z$.
The child's final straight segment and the parent's return therefore
have the same transverse coordinates and affine level on their
overlap, even when $W\ne Z$. Thus the comparison in Lemma~\ref{lem:hidden} gives equality
of exact values and gradients outside the two hidden sets.
The sets remain Borel as finite unions of closed enclosures
restricted to the domain.

\subsection{Resampling and the number of queries}\label{h:hit}
At every visited node select the breakpoint uniformly over the
integer indices in $[J/8,J/4]$. Make fresh independent choices
down the tree. Keep the coefficients of the prefix and resample
all others as in Section~\ref{sec:space-random}. For each address
the retained index sets are deterministic, so the finite coupling
is exchangeable. We estimate the supremum \eqref{eq:hit-def},
holding the root height fixed. Constants denoted by $C_\delta$
may also depend on the fixed $\delta$.

\paragraph{Lag sum (R1).}
In a straight array the product is
$D^{(d-2)w+z_0}/L^{d-1}\ge D/L$ by \eqref{h:scalescheck}.
At the cube root it is exactly $D/L$. We check
$\sum_{\chi=1}^J P_\chi^{-1}=O_d(1)$ using \eqref{eq:lag-product}.
For $d=4,5$ each layout has at least two equal maximal horizons.
Up to this maximum the inverse product is at most $\chi^{-3/2}$.
Afterwards it is at most $L/D$. For $d=3$ there are two nonunit
horizons $b_1\le b_2$. On the cube they are $\sqrt n,n$, and in
a straight array they are $D^{z_0}/L,D^w/L$. In either case
$b_2\le b_1^2$, since $w-g=2(z_0-g)$ in the second. Up to $b_1$
the same power $3/2$ applies, and above $b_2$ we again use $L/D$.
In between, the sum is at most
$C b_2^{1/4}/b_1\le C$. This proves the claim in all cases.

\paragraph{Links and later rooms.}
For (R2a), $|P_z|\le H/32$ replaces the zero last coordinate.
The vertex $V_1$ is unchanged with $(V_1)_z\ge19L$ in the gate
frame. Replacing $P$ by $(P_x,P_y,0)$ in a test on the first half
of the reference segment moves it by at most $H/32$. Hence
Lemma~\ref{lem:segment} applies after enlarging the test radius
by $H/32$. For (R2b) the convex weights at fixed parameter times
are unchanged. Use the same mesh as in Section~\ref{sec:lower-cube},
with $v=1$ in a straight array. Its summed covering volume is
\[
 O_d(vLH^{d-1})=O_\delta(L^d/K).
\]
In fact $v\le (D/L)^{1/d}$ and
$1-g\le(d-2)\mu$ since $\mu>1/3$ and $g>2/3$ for
$3\le d\le5$. Thus $v=O_\delta(K^{(d-2)/d})$ while
$L/H=\delta^2K^{2/d}$. The same bound covers the terminal ball.
This proves the needed form of (R2b). Locality (R3) was proved
in Section~\ref{h:regularity}.

For a later index at lag $\chi$ the scale-one density at its gate
is at most $C_d/(L^d P_\chi)$ by Lemmas~\ref{lem:fresh}
and~\ref{lem:discrete}. This also holds at a fixed link time after
fixing the internal data relative to the later gate, by using the
endpoint with weight at least $1/2$ as in Lemma~\ref{lem:later}.
All multipliers are $O_d(N)$ at the cube root and $O_d(D^w)$
at a straight node, hence at most $D_{\rm root}$ for large $D_*$.
The two enclosing room boxes and the link cover therefore bound
the probability of a hit there by $C_\delta/(K P_\chi)$.

\paragraph{Exit of the selected room.}
If there is a child, its selected breakpoint is at a lag
$\asymp_d S/L(S)$ from its virtual gate, greater than both
transverse horizons. The coordinates of $y_f,z_f$ thus have
distinct fresh coefficients with multipliers at least $c_dW,c_d Z$,
respectively. At the stop the corresponding multipliers for
$(P_x,P_y)$ are at least $c'_d R,c'_dY$. They are all $o(D)$.
The turn and its short straight extension lie within $O_d(h_R)$ of $P$. Their modified tubes lie in the same enlarged $O_d(H)$ stop ball since $h_R=o(H)$. We charge these parts to the stop and apply the graph estimate below only up to the start of the turn. Thus a test of the stop ball, or the first half of the link with
$\Delta_{i+1}$ fixed, costs
\[
 O_d\big(H^{d-1}/(RY^{d-2})\big)=O_\delta(1/K).
\]
For the rest of the link fix the child instead. The fresh unit-scale
coefficient at the next gate has multiplier $\gtrsim_d L$ in each
coordinate after interpolation. The covering volume above and
Lemma~\ref{lem:discrete} give $O_\delta(1/K)$ again.

For a hit on the return before the turn, use the query's own
abscissa $x$. If a point on the graph at abscissa $x'$ covers
the query, then
\[
 |x-x'|\le C_{\rm ret}\sqrt{T(x')},\qquad
 |T(x)-T(x')|\le |x-x'|/8 .
\]
Since $T\ge S$, these inequalities give $T(x')\le2T(x)$ for a
sufficiently large threshold $D_*$. The bounded slope of
\eqref{h:return} now puts the transverse coordinates of the query
within $O_d(\sqrt{T(x)})$ of $(y(x),z(x))$. At the endpoints use the same graph extended
straight for $O_d(h_R)$, where its profiles are constant.
Since $b_+(x)\ge H/8$ there and throughout the return, the
fresh multipliers in these tests have magnitudes at least
$c_d a(x)$ in the middle coordinates and $c_dH$ in the last
one. Applying the finite grid estimate directly to the tested
coordinates gives probability at most
\begin{equation}\label{h:privateprob}
 C_d\,\frac{T(x)^{(d-1)/2}}{a(x)^{d-2}H} .
\end{equation}
When $x\le4S$ this is $O_\delta(1/K)$ by $a(x)\ge W$ on the
relevant interval and \eqref{h:scalescheck}. When $x>4S$ only
$d=3$ is possible. Then $T(x)=O(x)$ and $a(x)\gtrsim_d x$,
so \eqref{h:privateprob} is $O_d(1/H)=O_d(1/K)$ because
$\mu<1/2$ for $d=3$. This uses just one box test regardless of
the length of the return. Each box tested above has sides at
least one. The stop and return multipliers are $O_d(R+Y)=o(D)$,
and the gate and link multipliers satisfy the layout bounds above.
The finite grid is thus sufficient even at the smallest scales.
A leaf has $D<(D_*/\delta)^{1/\lambda}$ and admits the bound
$C_\delta/K$ by increasing the constant.

\paragraph{Contraction.}
Fix a query and the first realization. Sum over the bounded list
of possible indices from (R3). For each later index use the lag
sum, and for the current exit use its single $O_\delta(1/K)$
bound. For the child, fixing the current gate fixes the frame and
the position of the query within it. The remaining address is
independent and gives the bound $\Hit_S$. Each index is selected
with probability at most $C_d L/D$. Thus
\[
 \Hit_D\le C_\delta\frac{L}{DK}+ C_0\frac LD\,\Hit_S .
\]
The second constant $C_0$ is independent of $\delta$. It uses
only the number of nominal candidates and the lower bound on the
number of selectable indices. In particular it does not involve
a density or covering estimate. The child term is absent at a leaf.
By \eqref{h:id} and \eqref{h:heights},
\begin{equation}\label{h:rec}
 D^p\Hit_D\le C'_\delta+C_0\delta^{2-p}S^p\Hit_S .
\end{equation}
For clarity, multiplying the child term by $D^p$ gives the
coefficient
\[
 C_0 D^{p-1} L S^{-p}
 =C_0\delta^{2-p} D^{p-1+g-\lambda p}
 =C_0\delta^{2-p}.
\]
Fix the nominal layout constants determining $C_0$ first. Since
$2-p>0$, choose $\delta$ small enough that
$C_0\delta^{2-p}\le 1/2$ and that the fixed geometric requirements
hold. Next choose $D_*$ for all large-height estimates. Finally
enlarge $C'_\delta$ to cover the nonrecursive terms and the leaves,
where $D<(D_*/\delta)^{1/\lambda}$ and $\Hit_D\le1$.
If $S^p\Hit_S\le 2C'_\delta$, then \eqref{h:rec} gives
$D^p\Hit_D\le C'_\delta+\tfrac12(2C'_\delta)=2C'_\delta$.
Induction proves the bound at every node, uniformly in the root
height used to define the coefficient grid.

\paragraph{Transfer to the two domains.}
At physical tolerance $c_{\mathrm{res}}/2$ the success set is
contained in the terminal ball, which is always hidden. Exact
locality and \eqref{h:rec} give the remaining assumptions of
Lemma~\ref{lem:count}. With success probability $2/3$ it gives
worst-case expected cost at least $D^p/(6C'_\delta)-1$.
For the whole space use \eqref{eq:normalize-space}. On the cube
take $N=c_{\mathrm{res}}/(2M\eps)$ and choose $D$ by the
formula for $N$ in Section~\ref{h:scales}. Use
$f(x)=F(Nx)/(MN^2)$. In each case one physical query simulates
one normalized query, and the gradient norm or cube residual
test agrees exactly with the physical test for each seed.
Consequently
\[
 \RRs(\eps)\gtrsim_d X^{2p},\qquad
 \RRc(\eps)\gtrsim_d X^{\,p/(1/2+2p/d)}=X^{\sigma_d}.
\]
Only the cost and success indicator on each fixed input need
to be measurable, as in Section~\ref{sec:model}.

\section{Randomized search in dimensions three through five}\label{app:companion}
All searches in this appendix use the physical normalization of Section~\ref{sec:lowup}. The requested residual is one. The letter $D$ specifies a decrease in function value. We count queries on every attempt, including any work before a failed test. Each probability estimate is for a fixed input.

\paragraph{Proof structure.}
In dimension three we order visits by value and sample a tree of boxes to find a later part of a descent trajectory from an earlier point. The calculation gives both the decrease search and the cube bound. In dimensions four and five the algorithm sometimes needs to search a region selected by earlier queries. We first establish the weaker decrease estimates of Proposition~\ref{i:weak} using only smaller instances of the same task. These control the number of visits with similar values in Proposition~\ref{ic:volume}, the sharp cube upper bound. Finally, for the larger regions required in the whole space, we use the volume result to prove Propositions~\ref{iw:four} and~\ref{iw:five}. Thus the proof of the volume bound is independent of the two sharper whole-space estimates.

To run an algorithm, one guesses dyadic ranges for the quantities appearing in a search plan. To analyze the algorithm, one selects a plan that would have made progress on the observed trajectory. These two operations are distinct. In particular the selection in the proof requires no prediction by the algorithm. The simultaneous visit estimates in Sections~\ref{i3:search} and~\ref{i:common} justify this order of quantifiers.

The parameters depend on the task. The symbols $\alpha_d,\beta_d,\sigma_d$ retain their meanings in \eqref{eq:det-small}. The \emph{squared mesh} is the square of a grid spacing. Here are our conventions in dimensions four and five.
\begin{center}
\small
\begin{tabular}{@{}p{\dimexpr\linewidth*22/100\relax}p{\dimexpr\linewidth*70/100\relax}@{}}
\toprule
Notation & Meaning in the search arguments\\
\midrule
$p$, $p_0$ & $p$ is the current query exponent. In the final decrease searches $p_0=\alpha_d$ is the previously proved volume exponent.\\
$h,c$ & $d/2$ and $(d+1)/2$, respectively.\\
$\beta,\beta_{\rm dec}$ & In the final searches these are $2+h/p_0$ and $2+h/p$, respectively. The subscripted $\beta_d$ concerns a deterministic lower bound.\\
$D,E,L$ & $D$ is the requested decrease, $E$ the width used to localize visits, and $L=L(D)$ a logarithmic factor.\\
$t,x,m$ & Exponents of a box side, its visit mass and its active count. With screening, $m$ counts good positions and $m^+$ counts the enlarged set.\\
$V,\Gcell$ & Exponents of the squared mesh and cell volume. On one grid $\Gcell=hV$. In a two-grid comparison we specify the grid for each quantity.\\
\bottomrule
\end{tabular}
\end{center}
An exponent of $Z$ to base $E$ is $\log_E Z$. Changing the base to $E^s$ divides each such exponent, including an additive reserve, by $s$. Equality of limiting exponents allows a ratio $E^{o(1)}$, which can exceed every fixed power of $L$. We keep actual mass fractions whenever an argument needs a logarithmic bound.

A dyadic separation in value units is denoted by $s_{\rm pair}$
in the two-mesh and list arguments. Its power is $\xi$ for a fresh
pair and $s$ for a root pair. We write $D_{\rm loc}$ for a local
request and $\Dana$ for the analytical scale of
Lemma~\ref{iw:list-transfer}. From Section~\ref{ic:start} onward,
$\ell$ is the allowance for the excess of the enlarged count power
over the visit mass power. The complement of a fixed target exponent
$p$ is denoted by $\theta_0=1-p$ in the preliminary, volume and
four-dimensional proofs. In the five-dimensional proof $\theta$
denotes the motion allowance of the current state and begins at $1-p$.

\paragraph{Checking the exponent comparisons.}
Terminating decimals used as thresholds are exact rationals.
A strict comparison between limiting powers absorbs lower-order
terms only when it leaves a fixed margin. For $r=\alpha_d$,
the identity $(4r+1)^2=1+4d$ gives
\[
 2r^2+r=h,\qquad \beta=2+h/r=3+2r,\qquad
 (\beta-2)(\beta-3)=d .
\]
Make exact cancellations before bounding a radical. For instance,
in dimension four $K=2/(\beta-1)$ gives $\beta K=2+K$. Enclose $r$
by evaluating $2z^2+z-h$ at two positive rationals. Use the endpoint
giving the weaker bound, splitting at zero first if the multiplier
has unknown sign.

Split at each switch of a minimum, maximum or positive part. Assign
equality to the specified branch. After clearing denominators of
known sign, check each affine implication by adjoining the negation
of its conclusion. To eliminate a variable, compare each lower bound
with each upper bound, using a strict inequality if either endpoint
is excluded. These conditions say precisely that the interval is
nonempty. A missing lower or upper bound imposes no condition.
For a uniform margin at a jump, check the assigned value and both
one-sided limits. Section~\ref{iw:incoming5} works out an example.
The supplementary code checks numerical comparisons separately.
All comparisons used in the proofs are intended to be verifiable
from the displayed bounds.

\subsection{Prescribed decrease in dimension three}\label{i3:search}

In this subsection $p=\alpha_3=(\sqrt{13}-1)/4$, so that
$2p^2+p=3/2$. Let $F$ have $1$-Lipschitz gradient on
$C_N=[0,N]^3$. All normal cones refer to $C_N$, and all boundaries
are relative to that cube.

\begin{proposition}\label{i3:prescribed}
Suppose $D$ is sufficiently large and
$\sqrt D\le N\le D^2$. From any $x_0\in C_N$ one attempt returns,
with probability at least $1/2$, a point $y\in C_N$ satisfying either
\[
 \rho_F(y)\le1,\quad F(y)\le F(x_0),
 \qquad\text{or}\qquad F(y)\le F(x_0)-D .
\]
Otherwise it reports failure. Its unconditional expected query cost
is $O(D^p(\log D)^b)$ for an absolute constant $b$.
\end{proposition}

The procedure follows a decreasing sequence. If it spends many trials
in a small range of values, earlier trials can afford a search for the
locations of later ones. A random surface test bounds how many later
trials can share a component of low grid vertices. We use this bound
twice, first to locate promising spatial boxes and then to find a
useful point in a box. The cost issue is how to decide which
boxes to keep at many successive scales without guessing an entire
sequence of densities.

\subsubsection{Searching a region with a certified boundary}\label{i3:enclosed}

Two elementary estimates hold in any fixed dimension $d$.
For a function $G$ with $\Lip(\nabla G)\le2$, choose
$\widehat g$ within $\eta=1/64$ of $\nabla G(x)$ and put
$z=\Pi_{C_N}(x-\widehat g/4)$, $t=\|z-x\|$. Then
\begin{equation}\label{i3:step}
 G(x)-G(z)\ge 3t^2-\eta t,\qquad \rho_G(z)\le6t+\eta .
\end{equation}
Indeed $4(x-z)-\widehat g\in N_{C_N}(z)$. For $t\le1/16$
we certify $\rho_G(z)\le1/2$. In the proof of the proposition
we take the exact gradient, so every segment stays below $G(x)$.
For $t>1/16$ this is true even for the stated error, by applying
the smoothness bound along the segment. The decrease is then at
least $2t^2$. On a rectangular cell of side lengths at most
$h$, round each coordinate of $x$ independently to its endpoints
preserving its mean. For the resulting corner $V$,
\begin{equation}\label{i3:round}
 |\E G(V)-G(x)|\le \tfrac12\Lip(\nabla G)\E\|V-x\|^2
 \le (d/8)\Lip(\nabla G)h^2 .
\end{equation}
This bound applies to faces too, independently of the gradient size.

Consider a known union $\Omega$ of at most $C m$ closed cells of
mesh $h$, optionally intersected with a cube of radius at most
$2r$ in maximum norm, $r\ge h$. Suppose $x\in\Omega$ and
$G\ge G(x)+A_0$ on its relative boundary. In our applications
$1\le h\le\sqrt D$ and $A_0\asymp\min(h^2,r)$, with $r=\infty$
if there is no clipping. Set $a=c\min(A_0,D^p)$ for small fixed
$c>0$. Refine the clipped cells conformingly, subdividing each
coordinate interval identically wherever it occurs, to make the
error in \eqref{i3:round} at most $a/100$. A mesh of order
$\sqrt a$ suffices. The number of vertices satisfies
\[
 P\le C\min\{m,(1+r/h)^d\}(1+h^2/a)^{d/2}.
\]
Indeed only $O_d((1+r/h)^d)$ original cells meet the clipping
cube. Each interval needs at most $C_d(1+h/\sqrt a)$ pieces.

Draw $\lceil\sqrt P\rceil$ uniform vertices with replacement. The
expected number of vertices strictly better than the best of $k$
draws is at most $\sum_{j=1}^P(1-j/P)^k\le P/(k+1)$, by ranking
with arbitrary tie breaking. Starting at the better of $x$ and the
best sample, with value $b_*$, take steps \eqref{i3:step} until
$t\le1/16$ (certifying residual at most $1/2$) or the decrease
reaches $5a$. All segments stay in $\Omega$
by the boundary gap. In the decrease case one containing cell has
a corner of value at most $b_*-4.99a$. From it explore the
component of vertices of value at most $b_*-2a$, joining vertices
of any common refined cell. Bounded degree and the strict rank
estimate give expected exploration cost $O_d(\sqrt P)$, including
inactive neighbors. Restart from a lowest component vertex $v$.
In the union of cells incident to the component every corner has
value at least $G(v)$. On an internal boundary face all its corners
are inactive, since an active one belongs to the component and brings
all its incident cells into the union. This argument uses the minimal
face containing each boundary point and covers lower-dimensional
faces too. Thus by \eqref{i3:round} and the original boundary gap,
the boundary is strictly above $G(v)$, and throughout the union
$G\ge G(v)-a/100$. The restarted steps reach residual $1/2$
inside this union.

This solver returns a point with value at most $G(x)$ and costs
$O_d(1+a+\sqrt P)$ in expectation. In dimension three the cost
is $O(n)$ if $m\le n$ and $n\ge D^p$. For $a\asymp h^2$
we have $\sqrt P=O(\sqrt m)$. When clipping sets the scale
$a\asymp r$ with $r\le h^2,D^p$, we have
$\sqrt P=O(r^{3/4})$. Otherwise the cap $D^p$ gives
$\sqrt P\lesssim\sqrt n D^{3(1-p)/4}\lesssim n$, since $p>3/5$.

\subsubsection{Shared random surfaces}\label{i3:surface}

Use physical meshes $h=N2^{-j}$ between $1$ and $\sqrt D$.
In a specified spatial box $B_0$ keep physical grid vertices of
value at most $a_h$, called active, and join them at grid-index
distance at most six in maximum norm. The star of a component is
the union of all physical cells incident to its vertices.
Away from the boundary of $B_0$ by at least $2h$, its relative
boundary has $F\ge a_h-dh^2/8$ by the same face argument.
A component with $m$ vertices can be found from a member with
$O_d(m)$ queries. Use nested containing cells, resolving ties
consistently on all meshes.

A central box of side $r/128$ has center $u$, where $r\ge100h$
and $u+[-3r,3r]^d\subset B_0$. These boxes may extend outside
the physical cube. A source $x$ in the central box is eligible
at a component if its containing cell has a corner in the component
and $a_h\ge F(x)+2h^2$. Its active corners then all belong to
this one component. Explore it, abandoning the test if $m>n$.
Here and in this surface argument $3\le d\le5$.

Choose a cube surface about $u$ at a uniform radius from the
midpoints of $\lceil10r/h\rceil$ equal subintervals of
$[r,2r]$. Intersect its faces with all cells of the star. On
each resulting rectangle test a grid including the corners with
spacing at most $c_1\sqrt r$. Each cell has probability $O_d(h/r)$
of meeting the surface and then requires
$O_d(1+(h/\sqrt r)^{d-1})$ points.
Including exploration, the mean cost is at most
\begin{equation}\label{i3:surfacecost}
 C_d m \max\{1,h^d/r^{(d+1)/2}\}.
\end{equation}
Discard radii whose cost exceeds four times this estimate. This
decision only uses the component and grid geometry. At least
three quarters of the radii remain. Degenerate intersections can
be tested as lower-dimensional faces, with the same cost bound.

On a retained radius let $Z$ be the lowest sampled value, or
$+\infty$ for an empty intersection. If $Z<F(x)-c_2 r$, move
to a minimizing sample. Otherwise the intersection has
$F\ge F(x)-2c_2r$ by \eqref{i3:round}. Clip the star by the cube
and use the preceding solver with
\[
 G(y)=F(y)+\lambda\|y-x\|^2/r,\qquad
 0<\lambda\le 1/32,\quad 0<c_2\le \lambda/16,\quad
 0<c_1^2\le c_2/d.
\]
Fix the constants in this order. The face interpolation error is at most $dc_1^2r/8$, and every point of the clipped cube is at distance at most $5r$ from the source for $3\le d\le5$.
On the surface the penalty is at least $\lambda r/2$, and on
the other artificial boundary $F\ge F(x)+h^2$. This proves the
required gap with $A_0\asymp\min(h^2,r)$. The Lipschitz constant
of $\nabla G$ is at most two, and the penalty gradient has norm
at most $1/2$ throughout the clipped star. The solver therefore
returns a point with $\rho_F\le1$ and $F\le F(x)$.

Fix the level, component, central box and all geometric parameters.
The distribution of $Z$ on retained radii is common to all eligible
sources. Let $z_*$ be its median. For $F(x)>z_*+c_2r$, the event
$Z\le z_*$ gives a move to value at most $z_*$. For
$F(x)\le z_*+c_2r$, the event $Z\ge z_*$ gives an enclosure,
also for $z_*=\infty$. Each indicated event has probability at
least $3/8$ including retention. In a decreasing run
there can be at most one such move before the next indicated event
ends the run. The median is only used for the analysis.

\subsubsection{Trials and simultaneous bounds on the number of visits}\label{i3:trials}

Return to $d=3$. Let $\ell=\lceil\log_2 D\rceil$,
$\rho=1-1/\ell$ and $n=\lceil D^p\ell^b\rceil$. In each of at
most $n$ trials, with probability $1/2$ take step
\eqref{i3:step} for $F$, returning on $t\le1/16$.
With the remaining probability use a random probe as described
below. Stop after a total decrease of $D$ or upon solving an
enclosure. Report failure after $n$ unsuccessful trials. An
accepted change of source must satisfy
\begin{equation}\label{i3:move}
 F(x)-F(y)\ge c_0\max\{1,\|x-y\|^\rho\}.
\end{equation}
Take $c_0>0$ small enough that nonterminating projected steps and
surface moves always qualify, using \eqref{i3:step} and
$\|x-y\|\le 5r$ for the latter. Other completed probes use a
lowest qualifying queried point, if any. An abandoned probe can
leave the source unchanged. Consequently any two sources $x_i,x_j$
at trials $i<j$, with intervening drops $\Delta_k$, satisfy
\begin{equation}\label{i3:travel}
 \|x_i-x_j\|\le c_0^{-1/\rho}\sum_{k=i}^{j-1}\Delta_k^{1/\rho}
 \le ((F(x_i)-F(x_j))/c_0)^{1/\rho}.
\end{equation}
In particular an interval of values of width $s\in[1,D]$ gives
spatial diameter $O(s)$, since $D^{1/\rho-1}=O(1)$.

Use a finite menu with the following three types of probes.
\begin{enumerate}
\item Draw a uniform mesh point in a spatial box, counting points
on the extended grid outside $C_N$ as misses. Allow the box
containing the current source or a fixed enlargement of that box.
\item Run the shared surface test at the central lattice box
containing the source. Use as $B_0$ either a spatial partition
box containing the source or the box of side $8r$ about $u$.
Check all eligibility and containment conditions.
\item Run the tree search below in the partition box containing
the source. Specify two partition depths, two physical meshes,
one coarse level, a scale parameter $B$, three estimates for
the root and thinning rule, and four estimates for the final
search. No intermediate sequence of estimates is specified.
\end{enumerate}
Use dyadic lengths and guesses between $D^{-100}$ and $D^{100}$,
except for physical meshes as specified above. Use half-open
dyadic partitions, with the central boxes unshifted. For nested
partitions allow a common shift equal in each coordinate to the top
side times $j/M_0$, $0\le j<M_0$, where $M_0$ is the first
odd integer above $\ell^6$. Allow a separate choice of the
coarsest side, even if the tree search starts farther down. The
residues at every depth are equally spaced since $M_0$ is odd.
Levels lie on $F(x_0)+h^2\mathbb Z$, at offsets of at most
$\lceil\ell^{24}\rceil$ lattice spacings from the rounding down
of the current value. Include a dyadic query cap $Q$ between
one and $2n$. Invalid specifications abort. The menu has size
$J_D\le C\ell^c$ with $c$ independent of $b$, as $n\le D^2$
for large $D$. Choose a specification uniformly, execute it
with probability $1/Q$, and abort on exceeding $Q$. The
certified enclosure solver is charged separately, at most once.
Thus the expected cost, including failures, is $O(n)$.

Write $A\preceq B'$ when $A\le C\ell^c B'$ for constants
independent of both $b$ and a second reserve exponent $a_*$
chosen below. Write $A\succeq B'$ for $B'\preceq A$ and
$\asymp_{\ell}$ for the two inequalities together. The subscript refers to this local logarithmic scale.
The threshold on $D$ may depend on these exponents. Outside
an event of probability $o(1)$ a failed run obeys both bounds
below, counting repetitions as separate visits.
\begin{enumerate}
\item In an interval of width $2s$, dyadic $1\le s\le D$,
the visits admitting some capped probe of cost at most $Q$
and conditional probability at least $\pi$ of a drop at least
$s$ or termination number $\preceq Q/\pi$. In a unit interval
there are $\preceq1$ visits.
\item For each fixed shared surface test the number of eligible
visits at which its absolute level is available in the menu is
$\preceq m\max\{1,h^3/r^2\}$.
\end{enumerate}
Indeed at a visit of the first kind the conditional probability
of the stated outcome is at least $\pi/(2J_D Q)$. In an interval
of width $2s$ at most three such outcomes can occur. Use intervals
of width $s$ on a lattice anchored at $F(x_0)$ and cover an
arbitrary interval by at most four. In a unit interval only a
bounded number of nonterminating projected steps can start, by
\eqref{i3:step}. For the second bound use the median argument and
a cap covering four times \eqref{i3:surfacecost}. If $m>n$ or the
needed cap is too large, the bound follows from $n$.

More explicitly, at visits selected before their trials with success
chance at least $\theta$, the probability of reaching $k$ visits
with at most $j$ successes is at most
$\sum_{i=0}^j\binom{k}{i}(1-\theta)^{k-i}$, by conditioning
successively on the visited histories. For fixed $j$, take
$k\ge C\ell^3/\theta$. There are only polynomially many relevant
lattice intervals, boxes, absolute levels and components, because
all visited values are within $D$ of $F(x_0)$ and each grid
has polynomial size in the range used. Round $\pi$ down dyadically
until $Q/\pi\ge n$, when the bound is automatic. A union bound
gives the two assertions. In the first assertion the admitting
condition can use the maximum probability over the finite menu at
the current source. A probe exhibited later from the realized run
therefore certifies this condition for a fresh trial without any
assumption about future events.

\subsubsection{Extracting separated blocks of visits}\label{i3:blocks}

Suppose a failed run satisfies these two bounds. Assign a unit mass
to each of its $n$ visits. Among value intervals of length $B^{28}\le D$
with $B$ a nonnegative integer power of four, maximize mass
divided by length to the power $p$, and denote a maximizer by
$I$. The largest allowed scale covers the range in a bounded
number of intervals. Thus the maximum is at least $c\ell^b$
and is at most $C\ell^{c'}B^{28(1-p)}$ by the unit interval bound.
We will choose $a_*$ large, then $b$ large enough that
$B\ge\ell^{100a_*}$. Reduce the weights in $I$ proportionately,
ignoring the rest, to obtain
\begin{equation}\label{i3:mass}
 \omega(I)=B^{28p}\ell^{a_*},\qquad
 \omega(J)\le C\ell^{a_*}|J|^p\quad (1\le |J|\le |I|).
\end{equation}
For the second bound round $|J|$ up to the next allowed length.
Both visit bounds continue to hold for the reduced weights.
Put
\[
 \begin{gathered}
 G=B^{21/2},\quad U=B^{21},\quad \tau=28p-35/2,\quad
 X_0=B^\tau\ell^{a_*},\quad W=B^{3\tau}\ell^{2a_*},\\
 \omega(I)=GB^7 X_0,\qquad
 p(21-2\tau)=21/2+3\tau,\qquad
 W/X_0^3=\ell^{-a_*}.
 \end{gathered}
\]
Here $G$ now denotes a mass unit. The middle identity is equivalent
to $2p^2+p=3/2$, and $2/3<\tau<1$.

\begin{lemma}\label{i3:five}
From any collection of visits of mass $M\succeq GW$ in $I$,
one can select earlier and later groups of mass at least
$cM/\ell$ each, each lying in a value interval of width at most
$2s$, for the same dyadic $s\ge c(M/\ell^{a_*+1})^{1/p}$.
For every earlier $x$ and later $y$, any point $z$ with
$\|z-y\|\le s/\ell^2$ and $F(z)\le F(y)+s/\ell^2$
qualifies in \eqref{i3:move} from $x$ and gives a drop at least $s$.
\end{lemma}
\begin{proof}
Divide the weight in time order into $\lceil100\ell\rceil$
equal blocks, splitting endpoint weights. The unit interval
bound forces each span of values to exceed one. Five blocks
in order have spans in a common dyadic class $[s,2s]$.
Take the first and fifth, using \eqref{i3:mass} to bound $s$.
For $v=F(x)-F(y)$, the two disjoint strings of drops from the
second and fourth blocks each total at least $s$. Thus $v\ge2s$
and every individual drop is at most $v-s$. With
$\xi=1/\rho-1=1/(\ell-1)$, \eqref{i3:travel} gives
\[
 \|x-y\|\le(v/c_0)^{1/\rho}(1-s/v)^\xi
 \le(v/c_0)^{1/\rho}(1-\xi s/v).
\]
This saves at least $cs/\ell$ in distance. Replacing $v$ by
$v-s/\ell^2$ in $(v/c_0)^{1/\rho}$ costs at most $Cs/\ell^2$
since $D^\xi=O(1)$. The triangle inequality proves the claim.
\end{proof}

\subsubsection{Two scales of active components}

Apply Lemma~\ref{i3:five} to all visits in $I$, obtaining
$s_0\ge B^{28}/\ell^3$. Choose a physical mesh
$H^2\asymp B^{28}/\ell^{12}$. Retain a heaviest bin of width
$H^2/10$ among the later values and fix one lattice level
$a_H$ between $3H^2$ and $5H^2$ above those values.
It is available in the menu from every visit in $I$, since
$|I|/H^2=O(\ell^{12})$.

Use nested spatial partitions from side
$R_{\max}\asymp B^{28}/\ell^{12}$ down to $R_{\min}=B^{17}$,
at all successive dyadic levels. Some allowed shift keeps at least
half the retained weight at distance at least $R/\ell^3$ from
all partition faces at every side $R$. Indeed the average
excluded fraction is $O(\ell^{-3}+M_0^{-1})$ per level. Only
abstract partition faces matter, even outside $C_N$.
By \eqref{i3:travel} the retained sources have diameter $O(B^{28})$,
so they meet only $\ell^{O(1)}$ top boxes. Keep a heaviest one
$Q_0$, writing $\sigma$ for the resulting restriction of $\omega$.
Then $\sigma(Q_0)\asymp_{\ell}GB^7X_0$.

For a spatial box $Q$ of side $R_Q$, let $d_Q$ count its
active coarse vertices at level $a_H$. Define
\[
 w_Q=\sigma(Q)/G,\qquad \mu_Q=d_Q/G,\qquad r_Q=R_Q/U,\qquad V_Q=r_Q^3.
\]
The count $A_Q$ of all extended coarse grid positions in it
satisfies $A_Q\asymp R_Q^3/H^3\asymp G^2V_Q\ell^{18}$.
Every active vertex in $Q_0$ is acceptable from every earlier
source of the initial selection by Lemma~\ref{i3:five}, since
$R_{\max},H^2=o(s_0/\ell^2)$. A fixed enlargement of the side
$B^{28}$ lattice box containing that earlier source covers $Q_0$
by \eqref{i3:travel}. Sampling there has denominator at most
$CB^{42}\ell^{18}$. Applying the first visit bound to the
earlier group gives
\begin{equation}\label{i3:top}
 \mu_{Q_0}\preceq B^{42}/(G B^{28p}\ell^{a_*})=B^{14}/X_0 .
\end{equation}
At least half of $\sigma(Q_0)$ consists of visits satisfying
along their entire box chain
\begin{equation}\label{i3:good}
 w_Q\succeq X_0 r_Q,\qquad
 w_Q\ge\ell^{-3}w_{\mathrm{parent}(Q)}\quad(Q\ne Q_0).
\end{equation}
Indeed by splitting $I$ into intervals of width $R_Q$ and
using \eqref{i3:travel}, at most $CB^{28}/R_Q$ boxes are
occupied at that side. Discard boxes with less than $\ell^{-3}$
times the total weight divided by this upper bound, and children
failing the second inequality. At most $9\ell^{-3}$ of the
weight is lost per level, using the original weights throughout.

For a collection of $\sigma$-visits of mass $Gw$ in $Q$
choose a central box for a dyadic radius $r_c\asymp R_Q/\ell^7$
that retains the greatest weight. This loses a factor at most
$O(\ell^{21})$, and padding gives the required containment in
$Q$. Apply the second visit bound with $B_0=Q$, at mesh
$H$ and level $a_H$, summing over the components of the
retained source corners. If their total size is $Gz$, then
\begin{equation}\label{i3:coarse}
 z\succeq w\min(1,r_Q^2),\qquad
 \mu_Q\succeq w_Q\min(1,r_Q^2)
\end{equation}
because $H^3\asymp U^2/\ell^{18}$. The second inequality uses
all visits in $Q$. The first also holds for a further subset in
the central box, with its own mass and components.

After applying Lemma~\ref{i3:five} to $\sigma$-visits of mass
$M\succeq GW$, we have
\[
 s\succeq B^{21-2\tau}\ell^{a_*/p}.
\]
Choose a nested fine physical mesh
$\phi^2\asymp\min(s,H^2)/\ell^8$. As $s\le B^{28}$, we have
$s/\phi^2=O(\ell^{20})$. Retain a heaviest later value bin of
width $\phi^2/10$. Choose a level $a_\phi$ between $3\phi^2$
and $5\phi^2$ above its values, so
$a_\phi+2H^2\le a_H$. Only the later sources need this level
in the menu.

Consider such later visits in any one box $Q$ of total mass
$Gw$. After the coarse central selection make a second one
at dyadic radius $r_f\asymp\min(s,R_Q)/\ell^{10}$.
Because their diameter is $O(s)$, this loses only a fixed power
of $\ell$. Both radii exceed $100H$ for large $D$, since
$21-2\tau>17$. Use the fine graph in a box of side $8r_f$
about the second center, which still lies inside $Q$ after
enlargement by $2H$. All its active vertices qualify by
Lemma~\ref{i3:five} from every corresponding earlier source,
by their distance to a retained later source and the fine level.

Each active fine vertex has an active corner of a containing coarse
cell by \eqref{i3:round}. For adjacent fine vertices any two such
corners have grid-index distance at most $6\phi/H+2\le6$.
Hence a fine component maps into the star of a unique associated
coarse component, the one containing the relevant coarse source
corners by nestedness. For the total $n_\phi$ of distinct vertices
in the fine components of retained source corners, the second visit
bound yields
\begin{equation}\label{i3:fine}
 \nu=\frac{n_\phi\phi^3}{GH^3}
 \succeq w\,\frac{\min(r_f^2,\phi^3)}{H^3}.
\end{equation}
As in \eqref{i3:coarse}, this holds for any further subcollection
of contributing coarse components with its remaining mass. The
corresponding fine vertices are disjoint across coarse components.

For $w\succeq W$ this implies $\nu\succeq1/G$. Indeed
$GWr_f^2/H^3\succeq B^{21/2+3\tau-8}\ge1$. For the other term,
$\phi^2\asymp_{\ell}s$, so
\[
 \frac{GW\phi^3}{H^3}\succeq
 B^{21/2+3\tau+(3/2)(21-2\tau)-42}
 \ell^{2a_*+3a_*/(2p)}\ge1 .
\]
Here the exponent of $B$ is exactly zero.

\subsubsection{Selecting the depth range for the search}

No bottom box can have $w_Q\ge W$. Otherwise apply
Lemma~\ref{i3:five} in that box and make the fine bin and central
selections. The resulting later mass divided by $G$ is still
$\succeq W$. On sampling a fine vertex in $Q$ the reciprocal
probability of a useful hit is at most
\[
 C R_Q^3/(GH^3\nu)\preceq B^{51-42}=B^9 .
\]
The first visit bound for the earlier group would force
$GW\preceq B^9$, which contradicts $G=B^{21/2}$ and
$B\ge\ell^{100a_*}$ for sufficiently large $a_*$.
At the top $w_{Q_0}\asymp_{\ell} B^7X_0>W$. On a chain
satisfying \eqref{i3:good}, ascend from the bottom to the first
box $T$ with $w_T\ge W$. Then
\begin{equation}\label{i3:T}
 W\le w_T\le\ell^3 W,\qquad B^{-4}\le r_T\preceq W/X_0 .
\end{equation}
For each occupied box put $P_Q=\mu_Q^2/(V_Q w_Q)$. By
\eqref{i3:coarse} and \eqref{i3:T},
\[
 WP_T\succeq
 \begin{cases}
 W^2r_T\ge B^{6\tau-4}\ell^{4a_*}, & r_T\le1,\\
 W^2/r_T^3\succeq X_0^3/W=\ell^{a_*}, & r_T>1 .
 \end{cases}
\]
At the top \eqref{i3:top} gives
$WP_{Q_0}\preceq W/X_0^3=\ell^{-a_*}$. Choose the first box
$J$ above $T$ with $WP_J\le1$. For its strict descendants
on this chain down to and including $T$, and at $J$ itself,
respectively, we have
\begin{equation}\label{i3:price}
 W\mu_Q^2/V_Q>w_Q,\qquad
 \frac{W\mu_J}{w_J^2}\le\sqrt{W}(r_J/w_J)^{3/2}
 \preceq\ell^{-a_*/2}.
\end{equation}
Thus we can use the lower bounds on densities below $J$ to
design the search and pay its total cost with the upper bound at
$J$. A sudden change in density between levels causes no problem.

Group the visits satisfying \eqref{i3:good} by the two sides of
$J,T$. There are $O(\ell^2)$ pairs. At a pair carrying a
largest weight the possible $J$'s are disjoint. Thus some
one $J$ retains at least a $c/\ell^2$ fraction of its own
weight in this class. Write $\Lambda=w_J$. Apply
Lemma~\ref{i3:five} to that class in $J$ and make the common
fine value bin selection on its later group. The earlier group
and the retained later group both have mass
$\asymp_{\ell}G\Lambda$.

If the retained later mass is $M'$, discard terminal boxes with
less than $M'/(2G\Lambda)$ times their original mass remaining.
This loses at most half of $M'$, by disjointness. In each remaining
box perform the two central selections. Call these later visits
witnesses. Their mass is $\asymp_{\ell}GW$ per remaining box and
$\asymp_{\ell}G\Lambda$ overall. Each witness chain satisfies
\eqref{i3:price} at the selected depths. In particular all witnesses
use the same fine mesh, and their useful fine vertices can be
accepted from every visit in the earlier group.

\subsubsection{An adaptive search on the tree of boxes}\label{i3:tree}

A probe at an earlier visit can start from $J$ by specifying
its side and the shift, and can specify the final side, $H,\phi$,
$a_H$ and $B$. Its three initial dyadic estimates are
\[
 \widehat W\in[W/2,W],\qquad
 \widehat\Lambda\in[\Lambda,2\Lambda],\qquad
 \widehat d_J\in[d_J,2d_J].
\]
We exhibit a choice in the menu. Neither the masses nor the
location of a witness are available to the algorithm.

Keep the root with probability one. For each child $Q$ of a
reached box $Q'$, test dyadic counts $k$ in decreasing order
from $2k_{Q'}$ to one, using $k_J=\widehat d_J$.
Before each test lower the cumulative retention probability
$P_{\mathrm{old}}$, initially inherited from the parent, to
\begin{equation}\label{i3:retain}
 P_{\mathrm{new}}=\min\left\{P_{\mathrm{old}},
 \frac{16\widehat W(k/G)^2}{V_Q\widehat\Lambda}\right\}.
\end{equation}
Proceed with probability $P_{\mathrm{new}}/P_{\mathrm{old}}$
using an independent coin, abandoning that branch otherwise.
Counts $k>A_Q$ fail without queries. For $k\le A_Q$, take
$L=\lceil C\ell A_Q/k\rceil$ independent uniform samples of
extended grid points in $Q$. Pass if at least $Lk/(2A_Q)$ are
active. Stop testing at the first pass $k_Q$, and proceed to
the children or the terminal test. Abandon boxes with no pass.

For analysis draw the density samples in advance, independently
of retention. For each test the probability of rejection if
$d_Q\ge k$, or acceptance if $d_Q\le k/4$, is at most
$e^{-cC\ell}$ by the binomial Chernoff bounds. The whole tree
and all counts have polynomial size, so with probability at least
$1-D^{-c'}$, for arbitrarily large fixed $c'$, all these tests
are accurate. The expected cost on the exceptional event can be
made $o(1)$ since even the full unthinned probe, including the
terminal tests below, has a polynomial cost bound independent of
the reserve exponents. Condition on any accurate array. For every
nonempty descendant the hypothetical first pass in the absence
of thinning satisfies
\[
 d_Q/2\le k_Q\le4d_Q .
\]
Indeed the starting count is at least $d_Q$ by induction, and
the first power of two at or below $d_Q$ must pass. Empty boxes
have no pass.

The probability of reaching a count $k$ is at most the second
term in \eqref{i3:retain}, because the conditional probabilities
telescope. Multiplication by $O(\ell A_Q/k)$ gives expected
cost $\preceq Wk/\Lambda$. Summing geometrically up to
$2k_{Q'}$ costs $\preceq Wd_{Q'}/\Lambda$ per child, including
empty children. At each depth the parent counts sum to at most
$d_J$. Across $O(\ell)$ levels the cost is therefore
\begin{equation}\label{i3:treecost}
 \E[\mathrm{density\ queries}]\preceq Wd_J/\Lambda=GW\mu_J/\Lambda .
\end{equation}

On a witness chain all counts through the first pass are at least
$d_Q/2$, so the second term of \eqref{i3:retain} is at least
$w_Q/\Lambda$ by \eqref{i3:price}. Ancestors have at least
as much mass. Thus the cumulative survival probability at each
such box is at least $w_Q/\Lambda$. At terminal boxes lower it
once more, by a fresh coin, to the smaller of its current value
and $\gamma=\widehat W/\widehat\Lambda$. For every witness
terminal box the new probability equals $\gamma$.

To see why some useful box survives, take any further restriction
of witnesses with mass $\asymp_{\ell}G\Lambda$. Normalize those
weights to one, let $\pi(Q)\preceq w_Q/\Lambda$ be their mass
in $Q$, and let $Y$ be their surviving mass. Then
$\E Y=\gamma$. For two witnesses whose last shared box is $Q$,
their joint survival probability divided by $\gamma^2$ equals
the reciprocal of the cumulative survival probability at $Q$,
by independence after separation. For a common terminal box use
$1/\gamma$, also $\preceq\Lambda/w_Q$ by \eqref{i3:T}.
Grouping pairs by their last shared box, at any one depth the
contribution to $\E Y^2/\gamma^2$ is at most a fixed power of
$\ell$ times
$\sum_{Q:\pi(Q)>0}\pi(Q)^2\Lambda/w_Q\preceq1$.
Hence $\E Y^2\preceq\gamma^2$, and Cauchy--Schwarz gives
$\Pr(Y>0)\succeq1$. Only a sum over depths occurs here.

\subsubsection{Finding a useful point and closing the cost bound}

In each witness terminal box group its contributing coarse
components by dyadic ranges $[u,2u)$ for size and $[v,2v)$
for the number of their associated useful fine vertices multiplied
by $\phi^3/H^3$. Keep a class carrying a largest witness mass
in that box. Round its number of components and the total count
$d_T$ of all active coarse vertices in that box down to dyadic
numbers $l_*,d_*$. Group the boxes by $u,v,l_*,d_*$ and keep
the group of largest retained mass. These are the four final guesses
in the probe. The number of choices is $O(\ell^4)$, since all
positive counts and their scaled versions lie between fixed powers
of $D$. The remaining mass is still $\asymp_{\ell}G\Lambda$
overall and $\asymp_{\ell}GW$ in each retained box. Thus the
survival estimate applies.

Write $m=d_*/G$, $z=l_*u/G$, $\nu_*=l_*v/G$, $r=r_T$.
Equations \eqref{i3:coarse} and \eqref{i3:fine} applied to the
remaining components give
\[
 m\ge z/2,\qquad z\succeq W\min(1,r^2),\qquad
 \nu_*\succeq 1/G,\qquad v\lesssim u.
\]
The last inequality counts at most eight incident cells per coarse
vertex and $O((H/\phi)^3)$ fine vertices per cell. Also
$r^3\preceq z^2$. For $r\ge1$ use
$r^3\preceq(W/X_0)^3\le W^2$ by \eqref{i3:T}. For $r<1$
use $z^2/r^3\succeq W^2r\ge B^{6\tau-4}\ell^{4a_*}$.

In a surviving terminal box proceed only when
$d_*/2\le k_T\le8d_*$. On accuracy this includes all remaining
witness boxes, and every tested box has $d_T\ge d_*/8$.
Use independent samples as follows.
\begin{enumerate}
\item Draw $\lceil C A_T/(l_*u)\rceil$ uniform coarse positions.
This costs $O(1)+O(Gr^3\ell^{18}/z)\preceq Gm$.
\item For each active hit explore its coarse component restricted
to $T$, caching memberships and queried neighbors. Abort the
box if more than $2d_*$ distinct active vertices are found.
This costs $O(d_*)$ and causes no abort in a witness box.
\item On each hit of a component of size in $[u,2u)$, sample
$\lceil C u/v\rceil$ uniform pairs consisting of a cell in its
star and a fine vertex of that cell. Count hits with multiplicity
but process at most $\lceil C'd_*/(l_*u)\rceil$ active hits.
The cost, including rounding, is
\[
 O((1+d_*/(l_*u))(1+u/v))=O(d_*/(l_*v))\preceq Gm .
\]
\end{enumerate}
In a witness box there are at least $l_*u$ useful coarse vertices.
The first sample batch hits one with probability at least
$1-e^{-C}$. The expected number of active hits is
$O(Cd_*/(l_*u))$, so the cutoff costs only a small constant
in probability by taking $C'$ sufficiently large. On a useful
hit there are at most $C_3u(H/\phi)^3$ available pairs, of which
at least $v(H/\phi)^3$ are useful. Thus the last sampling succeeds
with probability bounded below by a positive constant. The first
surviving witness box in any fixed order suffices for this argument.
The probe need not recognize a useful hit. It tests the queried
points directly by \eqref{i3:move}.

On accuracy at most $8d_J/d_*$ boxes meet the count condition.
Each survives with probability at most $\gamma$, whether useful
or not. The expected terminal cost is
$\preceq(d_J/d_*)(W/\Lambda)Gm=GW\mu_J/\Lambda$.
Together with \eqref{i3:treecost}, \eqref{i3:price} and the
survival estimate, this proves for the uncapped probe
\[
 \E[\mathrm{cost}]\preceq G\Lambda\ell^{-a_*/2},
 \qquad \Pr(\mathrm{drop}\ge s)\succeq1 .
\]
Both statements include the density test error probability.

To make the reserves explicit, take bounds
$C G\Lambda\ell^{-a_*/2+c_3}$ for cost,
$c\ell^{-c_4}$ for probability and
$cG\Lambda\ell^{-c_5}$ for earlier mass. All $c_i$ here and
in the first visit bound are independent of $a_*,b$.
Indeed the selections lose fixed powers of $\ell$ a fixed number
of times. In the tree the sums have $O(\ell)$ levels and the
probabilities telescope. Round a sufficiently large constant times
$G\Lambda\ell^{-a_*/2+c_3+c_4}$ up to a dyadic cap.
It is at least one since $G\Lambda\ge GW$ and $B\ge\ell^{100a_*}$,
and at most $2n$ since $G\Lambda\le n$ and $a_*$ can be large.
Markov's inequality preserves probability at least
$c\ell^{-c_4}/2$. This specification is available from every
earlier visit, which lies in $J$ and can specify the common
coarse level. The first visit bound would imply
\[
 c G\Lambda\ell^{-c_5}\le
 C G\Lambda\ell^{-a_*/2+c_3+2c_4+c_6}.
\]
Choose $a_*$ larger than $2(c_3+2c_4+c_5+c_6+1)$ and large
enough for all preceding fixed losses, then choose $b$ as in
Section~\ref{i3:blocks}. This contradiction bounds failure by
$o(1)$. The source values decrease at every move. At an enclosure
the penalty is nonnegative and vanishes at the source, so solving
it also preserves the required value bound. This completes the
proof of Proposition~\ref{i3:prescribed}.

\subsubsection{The three-dimensional cube}\label{i3:cube}

For $N=\eps^{-1}$ use $F(x)=N^2f(x/N)$. Set
\[
 D=N^{3/(3/2+2p)},\qquad Q=D^p=N^{\sigma_3}.
\]
Then $\sqrt D\le N\le D^2$. A mesh
$\sqrt D/16<h\le\sqrt D/8$ has $O(Q^2)$ vertices.
Take $x_0$ to be the best of $\lceil Q\rceil$ uniform samples.
The expected number of vertices strictly below $F(x_0)$ is
$O(Q)$. Apply Proposition~\ref{i3:prescribed}. Accept a stationary
point immediately. On a decrease by $D$ to $y$, explore the
component at level $F(x_0)-D/2$ of an active corner in a cell
containing $y$, which exists by \eqref{i3:round}. Its star
contains $y$ and its relative boundary is above $F(y)+D/3$.
All active vertices count towards the strict rank. Abort at more
than $KQ$ vertices, which costs probability at most $1/4$
for sufficiently large fixed $K$ by Markov's inequality without
conditioning on the decrease. Otherwise use the enclosed solver,
whose expected cost is $O(Q)$ by Section~\ref{i3:enclosed}.
Each attempt succeeds with probability at least $1/4$ for
unconditional expected cost $O(Q(\log D)^b)$.

Group at most three independent attempts into a round as in Section~\ref{sec:lowup}. Each round fails with probability at most $(3/4)^3<1/2$. With the same finite cutoff and deterministic fallback, every run succeeds, and the expected cost is $\widetilde O(N^{\sigma_3})$.

The cube conclusion also holds with values alone. Use one-sided
feasible differences of length $\eta/\sqrt{3}$ in physical
coordinates to approximate $\nabla F$ within $\eta=1/64$,
and add any known penalty gradient exactly. The only gradient
calls in the search are \eqref{i3:step}. For $t>1/16$ the
same decrease and containment proofs hold. For $t\le1/16$
return $z$ before any further test. Even if this last step increases the
value, the cube only requires stationarity. Inside a penalized
enclosure $z$ is at most $1/16$ from the clipped cube, so the
penalty gradient there is still at most $1/2$ by the choice of
$\lambda$. All success tests thus use either exact values or the
step-length certificate. Use Section~\ref{sec:values} for the
fallback.

\subsection{Search operations on a union of cells}\label{i:common}

For $d=4,5$ a recursive call must be allowed to stop on a boundary created by a previous call. Put $C_N=[0,N]^d$, $N\ge\sqrt D$, $D\ge1$. A region $\Omega$ is a known union of closed cells of one of the meshes $N2^{-i}\ge\sqrt D$ of $C_N$. Boundary always means boundary relative to $C_N$. Unless otherwise specified, all residuals and projections use $C_N$. For a source $x_0\in\Omega$ a \emph{guarded search} asks for $y\in\Omega$ satisfying
\begin{equation}\label{i:guard}
 \bigl(F(y)\le F(x_0),\ \rho_F(y)\le1\bigr)
 \quad\text{or}\quad
 \bigl(y\in\partial_{C_N}\Omega,\ F(y)\le F(x_0)+D\bigr).
\end{equation}
A \emph{decrease search} also accepts $F(y)\le F(x_0)-D$. The objective has $1$-Lipschitz gradient on $C_N$. The following operations will be used for both tasks. In this subsection write $h=d/2$, $c=(d+1)/2$, and $L(r)=\max(2,\lceil\log_2 r\rceil)$ for $r\ge1$, with $L=L(D)$. A factor polynomial in $L$ may depend on the fixed polynomial bound on the diameter of the region. In the cost bounds below we use $b_{\rm log}$ for a logarithmic exponent, reserving $b$ here for a mesh spacing.

\paragraph{Enclosures and surface tests.}
A subproblem has a physical cube and a known region inside it. Projected steps refer to that cube. A point on a physical face need not lie on the relative boundary of the region. From the known cells compute the longest initial subsegment of a proposed step that lies in the region. If the segment would leave, test this first exit before using its endpoint, even for a short step. Oracle queries may lie outside the region but must remain inside the physical cube. For an unmodified objective an exit at or below the initial value satisfies \eqref{i:guard}.

When several faces meet, first check for a valid answer on the inherited relative boundary. At any remaining cut we must prove a qualifying decrease or exclude the point by a lower bound on the objective. Partition faces and edges of a sampling list never by themselves authorize an answer. A new physical face introduced by taking a subcube can change the normal cone. We treat that case separately in the local volume test below.

Use the corner rounding, step, and rank search of Section~\ref{i3:enclosed} with the following specifications. At spacing $b$ the interpolation error for a function with gradient Lipschitz constant $M$ is at most $Mdb^2/8$ on every cell and face, by the sum of the rounding variances. All physical meshes refine the defining mesh. Vertices outside the region are misses. For bounded $D$, projected descent until the first exit, a stationary point or the requested decrease costs $O(1+D)$.

At level $a$ the active vertices have value at most $a$. Join them at maximum index distance at most six within the specified partition box. A component's star consists of the closed cells of $\Omega$ incident to it. Away from the edge of the box, an internal wall of the star has only inactive corners. Otherwise an active corner would belong to the component and bring in every incident cell. At mesh $b'\le b/2$ with level at least $2b^2$ lower, every active vertex has an active coarse corner in each containing coarse cell, by rounding. For neighboring fine vertices the chosen indices differ by at most $6/2+2$ in maximum norm. Thus a fine component maps to one coarse component whenever these cells lie in the coarse box. The same wall argument works for adjacency by sharing a closed domain cell, used below for a face test.

On exploring a component at $b^2\le D/16$, check all corners of all faces of its star on the inherited boundary, including lower dimensional faces. A corner of value at most $F(x_0)+D$ solves the problem. Otherwise the value there exceeds $F(x_0)+D-db^2/8$ by interpolation. This adds $O(M_1)$ work for $M_1$ active vertices and supplies the wall margin needed in the common surface test. For a central box of side $r/128$ and $r\ge100b$ use radii in $[r,2r]$, with the cube of radius $3r$ inside the partition box up to clipping by the physical cube. For a component at level at least $2b^2$ above the source, the price of this test is
\begin{equation}\label{i:surface}
 O\bigl(M_1\max(1,b^d/r^c)\bigr).
\end{equation}
Indeed a cell meets the random surface with probability $O(b/r)$ and then costs $O(1+(b/\sqrt r)^{d-1})$ queries. The truncation by the index set of the cells and the median argument are unchanged, since boundary returns only add successes. The enclosed solve following a successful test has margin of order $\min(b^2,r)$ after the quadratic penalty. For $n\ge D^p$, $h(1-p)\le p$, commit only if the price in \eqref{i:surface} without its constant is at most $n$. At refinement parameter $A$ a sufficiently small constant times $\min(b^2,r,D^p)$, there are $P=O(M_1(1+b^2/A)^h)$ refined vertices. If $r$ limits $A$, then $P=O(nr^{1/2})$ by \eqref{i:surface}. If $D^p$ limits it, $P=O(nD^{h(1-p)})$. Otherwise $P=O(n)$. The rank procedure costs $O(1+A+\sqrt P)=O(n)$ in expectation and is used at most once as the final solve. This calculation applies also without a cut by omitting $r$.

\paragraph{Trials and simultaneous bounds.}
Use the decreasing trials of the three-dimensional proof, with the rule
\[
 F(x)-F(z)\ge c_0\max\{1,\|x-z\|^{1-1/L}\}
\]
for a move. Use a fixed sufficiently small $c_0$. The surface test has priority on its own trials. A projected step is used with probability $1/2$. Otherwise choose uniformly from a menu of $L^{O(1)}$ plans, including a dyadic cap $Q$ up to $2n$, then execute with probability $1/Q$. A capped search uses the best qualifying candidate found on completion. A specified expected-cost option uses its announced price in the execution probability and checks its output before moving. A failed option can keep the source unchanged. Both this convention and the cap on the other plans count unsuccessful work.

\paragraph{The gain required by a probe.}\label{par:gain-target}
Whenever success of a probe is counted at a specified gain, include a dyadic target $\widehat s$ in its plan. Fix the source throughout that probe. A terminal answer always suffices. A move counts as a hit, and can stop the probe early, only if it passes the distance test and its gain is at least $\widehat s$. A smaller gain neither stops the probe nor counts as a hit. On completion one may take the best such move. This convention applies also to the tree probes and walks below. Projected steps and the separate surface trials keep their own rules.

For a guaranteed gain $s\ge1$ take $\widehat s\le s<2\widehat s$, rounding the actual lower bound after any logarithmic losses. We need only $O(L)$ choices up to the largest relevant window, since larger gains suffice at its scale. Subunit windows use the unit count below. A window of width $s$ is covered by at most three consecutive lattice windows of width $\widehat s$ including endpoints. Thus rounding preserves the visit estimate up to constants. The matched choice is among the offers made before drawing any probe coins. A later group of visits will only certify the probability of a hit for one of these offers.

Use all dyadic box sides in a polynomial range, with a common shift of the largest lattice by fractions with odd denominator between $L^6$ and $2L^6$ in each coordinate. Central boxes use the unshifted lattice. At spacing $b$ use levels on the initial value plus $b^2\mathbb Z$, specified by an integer offset at most $L^{24}$ in absolute value from the lattice point just below the source value. In a value bin of width $b^2/10$ one can choose a common level between $3b^2$ and $5b^2$ above the values. All count, distance and probability estimates in a plan use a fixed number of dyadic guesses in $[D^{-C},D^C]$ for a sufficiently large fixed $C$. Physical spacings are dyadic multiples of $N$ in the required range. Boxes are half open for counts. Outside positions are misses and counts are additive over children. These rules have polynomially many absolute positions, levels and graph components when the diameter and visited value range are polynomial, irrespective of a translation of the region or the absolute value of $F$.

On a failed run, except on an event of probability $o(1)$, the following bounds hold simultaneously.
\begin{enumerate}
\item In any value interval of width $O(s)$, $s\ge1$, there are at most $L^{O(1)}Q/\pi$ visits at which an offered plan of price $Q$ has conditional probability at least $\pi$ on execution of terminating or making a drop of at least $s$. Unit intervals contain at most $L^{O(1)}$ visits by projected descent.
\item For each fixed level, component and central box, count eligible visits at which the level is in the menu of the current source. This count is bounded by \eqref{i:surface} times $L^{O(1)}$.
\end{enumerate}
Indeed at predictable eligible visits the conditional success probability is at least $\pi/(2QL^{O(1)})$. A bounded number of successes suffices in a window, or for the median events of a fixed surface. Iterated conditioning gives an exponentially small tail after a further logarithmic factor, by dividing the trials at eligible visits into a fixed number of blocks and bounding the probability of an empty block. Round $s,\pi$ down, cover by lattice intervals, and sum over polynomially many choices. Prices for which the count exceeds $n$ need no test. The first estimate can use the event that \emph{some} plan qualifies, determined by the input and the history before the next random choice. Later identification of a plan on a realized trajectory is legitimate for this reason.

\paragraph{Two meshes in one box.}
Write $E$ for a large value width and describe a positive quantity $U$ by its power $\log_E U$. Let a box of side $R=E^t$ contain a group of padded later visits of mass $E^x$, at a common coarse level on mesh $b$ with $b^2=E^v$. The two groups supplied by the five-block argument have separation $s_{\rm pair}=E^\xi$ and are each in windows of width $2s_{\rm pair}$. Use $s_{\rm pair}\le b^2$ up to logarithms, and a nested mesh $b'$ with square comparable to $\min(s_{\rm pair},b^2)/L^8$. Select a common finer bin and level at the later visits. Use successive central boxes at radii comparable to $R/L^7$ and $\min(R,s_{\rm pair})/L^{10}$. The travel bound on the later window shows that each choice costs only a logarithmic fraction. The finer graph can be restricted to a box of side eight times its radius about the selected center. When the visits have padding $R/L^3$ and the radii dominate the respective meshes, the fine graph and the coarse cells it needs are contained in the coarse box. All its active vertices pass the earlier move test by the distance and value margins of the two groups.

Let $E^z$ be the sum of the sizes of the carrying coarse components and $E^\nu$ the number of distinct associated active fine vertices times $(b'/b)^d$. Sum \eqref{i:surface} first on the coarse and then on the finer graph. Up to logarithmic factors in the quantities before taking powers,
\begin{equation}\label{i:two}
 z\ge x+\min(0,ct-hv),\qquad
 \nu\ge x+\min(ct,h\xi)-hv .
\end{equation}
Indeed $\min((b')^d,\min(R,s_{\rm pair})^c)$ has power $\min(h\xi,ct)$ when $\xi\le v$, as $c>h$. Keep a dyadic class of components by size and associated fine volume carrying at least an inverse logarithmic fraction. The bounds hold for this class using its retained mass.

Let $E^m$ count all active coarse vertices. A search with constant success for correct guesses has price of power at most
\begin{equation}\label{i:single}
 q=\max\{0,dt-hv-z,m+(-\nu)_+\}.
\end{equation}
For a class of $k$ components of sizes comparable to $U$ and normalized fine volumes comparable to $W$, sample a large constant times $1+(R/b)^d/(kU)$ uniform positions. With high constant probability some sample hits the class. The expected number of active hits is $O(1+E^m/(kU))$. Cap at a large multiple thereof. Explore the components with caching and a cap on the total number explored. For each hit of the guessed size sample $O(1+U/W)$ incident fine positions, counting hits with multiplicity. Every useful fine vertex is represented and multiplicity is bounded in terms of $d$. A class hit thus gives constant success probability. Multiplication of the caps proves \eqref{i:single} since $kU\asymp E^z$, $kW\asymp E^\nu$ and $W=O(U)$. Only actual values and distances are tested at the fine samples. In particular no fine level has to be guessed at a distant earlier source.

\paragraph{A tree price.}
For a root $J$ of mass $\Lambda=E^u$ write $d_Q$ for the active count in a descendant $Q$ and $A_Q$ for its possible positions. Suppose selected terminal boxes have mass $E^x$ and count $E^m$ up to subpower factors. Suppose their witnesses have total mass $\Lambda E^{-o(1)}$, with mass in each $Q$ at most its original $\sigma(Q)$. Write
\[
 f_Q=\log_E(A_Q\sigma(Q)/d_Q^2),\qquad B=\log_E(\Lambda^2/d_J).
\]
If $f_Q\le Y$ with slack on witness paths below $J$ and a capped terminal test of power $q$ succeeds with constant probability on any witness box, the tree can be searched at expected cost
\begin{equation}\label{i:treeprice}
 (d_J/\Lambda)\,E^{\max(Y,x+q-m)+o(1)}
\end{equation}
with success $E^{-o(1)}$. Here and in its applications $L^{O(1)}=E^{o(1)}$. To see this, at each child start with twice the parent's passing count, using an upper dyadic guess at the root. Halve the candidate $j$ until it passes or falls below one. Before each test lower the cumulative path probability to the minimum of its current value and $16E^Yj^2/(A_Q\Lambda)$ by an independent coin, rounding the numerator down and denominator up dyadically. Test $j\le A_Q$ with $\lceil C L A_Q/j\rceil$ uniform samples, passing at half the predicted hits. Larger counts fail automatically. By Chernoff bounds, simultaneous accuracy on the full unthinned tree fails with arbitrarily small inverse polynomial probability. On accuracy the passing count on a nonempty box is in $[d_Q/2,4d_Q]$. Summing $O(LE^Yj/\Lambda)$ over candidates, siblings and depths gives the first cost term. The probability along a witness path stays at least $\sigma(Q)/\Lambda$ before the final thinning. Thin at the end to a common probability $\gamma=E^{x-u-o(1)}$ no larger than the smallest witness mass ratio, by a dyadic guess. Only $O(d_J/E^m)$ boxes up to rounding can pass the terminal count check, giving the other cost term. Enlarge the check by a fixed factor for passing-count error. Given the count tapes, two witnesses' joint survival divided by $\gamma^2$ is the reciprocal of the survival probability at their last shared box. This is at most $E^{o(1)}\Lambda/\sigma(Q)$, including a shared terminal. Summing by depth against normalized witness weights gives second-moment ratio $E^{o(1)}$. Cauchy--Schwarz proves the probability claim. The full unthinned cost is polynomial, so the exceptional tapes are harmless.

If guessing the location of $J$ costs probability $E^{-a+o(1)}$, a strict inequality
\begin{equation}\label{i:budget}
 \max(Y,x+q-m)+a<B
\end{equation}
contradicts the first visit bound on earlier mass $\Lambda E^{-o(1)}$ in $E^{o(1)}$ windows of the required drop. Indeed cap every location at $E^{u-a-\eta}$ for a small fixed $\eta>0$ within the slack. Markov's inequality on the correct location preserves success $E^{-a-o(1)}$ including that guess. This argument uses no count from the unknown trajectory as advice.

\subsection{Two preliminary decrease bounds}\label{i:preliminary}
\begin{proposition}\label{i:weak}
Fix $A_{\rm diam}\ge2$ and assume $\operatorname{diam}(\Omega)\le4D^{A_{\rm diam}}$ in Section~\ref{i:common}. There is a decrease search of success probability at least $1/2$ and expected cost at most $\Gamma D^p L^{b_{\rm log}}$, with $p=0.829$ in dimension four and $p=0.9935$ in dimension five. The constants depend only on $A_{\rm diam},d$.
\end{proposition}
Here $p$ is local. Put $\theta_0=1-p$, $\beta=2+h/p$. Use $n=\lceil D^p L^{b_{\rm log}-1}\rceil$ trials and induction on dyadic ranges of $D$.

\subsubsection{A recursive component test}
Guess a dyadic width $E\le D$, box side $R=E^t$, mesh $b_1$ with $b_1^2=E^v\le D/16$ and common level $3b_1^2$ to $5b_1^2$ above the source $x$ in value. Require padding $R/L^3$. For a dyadic budget $E^j$ set $S=E^{j/p}$, $r\asymp R/L^7$. Require $r\ge C b_1$ and $1\le S\le\min(r,b_1^2)/C$, with $C$ fixed sufficiently large after the choice of $\lambda$ below, and $8S\le D/2$. Explore from a low corner at $x$ up to component size
\begin{equation}\label{i:small}
 \min(E^j,E^{\beta j}/b_1^d).
\end{equation}
On overflow abort. Otherwise clip the star at sup distance $r$ from $x$, rounding outward to $b_1$-grid planes and stopping at the faces of $C_N$. The union $P$ of the remaining closed cells contains $x$. Every point of $P$ lies within Euclidean distance $\sqrt d\,(r+b_1)\le3r$ of $x$. Every new cut is at distance at least $r$. The padding keeps the cut and its incident cells away from the partition faces.

Put $G(z)=F(z)+\lambda\|z-x\|^2/r$ with $0<6\lambda\le1/4$. Its gradient is $2$-Lipschitz and the penalty gradient has norm at most $1/4$ on $P$. Consider $z\in\partial_{C_N}P$ with $G(z)\le G(x)+S$. On the inherited boundary $F(z)\le F(x_0)+D$ since $F(x)\le F(x_0)$ and $S\le D$. Give this answer priority at intersections. On a new cut,
\[
 F(x)-F(z)\ge\lambda r-S\ge\lambda r/2
\]
by $S\le r/C$ and the choice of $C$. This gives the required gain over distance at most $3r$. Any remaining boundary point lies on an internal wall with $F(z)\ge F(x)+b_1^2>G(x)+S$ by interpolation, a contradiction. The physical cube here is still $C_N$.

A nested mesh in $[\sqrt S/16,\sqrt S/8]$ on $P$ has $O(E^{2j})$ vertices by \eqref{i:small}. Let $y$ minimize $G$ among $\lceil E^j\rceil$ uniform samples and $x$. Request decrease $8S$ from $4y$ on $4P\subset C_{4N}$ for $8G(z/4)$. This has $1$-Lipschitz gradient and $4b_1\ge\sqrt{8S}$. Check $\operatorname{diam}(4P)\le4(8S)^{A_{\rm diam}}$ before calling, automatic in our uses since $t<2j/p$. A stationary return gives residual $\le1/2$ for $G$, hence $\le1$ for $F$. Boundary returns transfer as above. On decrease we have $G\le G(y)-S$. Explore from a low fine corner at level $G(y)-S/2$. The expected strict rank below $G(y)$ is $O(E^j)$ before conditioning on a decrease. Capping exploration at a large multiple of $E^j$ thus loses probability at most $1/8$. Test the incident boundary faces of $P$ for a fine corner with $G\le G(x)+S$. Otherwise interpolation there and on the internal walls gives margin $S/4$ above the decrease point. The enclosed solve at parameter comparable to $S^p$ costs $O(E^j)$ since $h(1-p)\le p$. Thus whenever the component fits, success or a clipping drop has probability at least $3/8$.

At announced price $E^j L(8S)^{b_{\rm log}}$ the expected execution cost is at most $C(1+\Gamma)$ times the price, including recursion. The run costs $O((1+\Gamma)n)$ on average, with constant independent of $b_{\rm log},\Gamma$. This is within budget for large $D$ and $\Gamma\ge1$. Increase $\Gamma$ for the bounded range.

\paragraph{Powers and localization.}
If the success step fails for every sufficiently large $b_{\rm log}$ at arbitrarily large $D$, take such failures with $b_{\rm log}\to\infty$ and $D$ arbitrarily large after $b_{\rm log}$. Pass to a diagonal sequence with $L^{b_{\rm log}}=D^{o(1)}$ and $\log b_{\rm log}=o(\log L)$, possible because $D$ is arbitrarily large for each chosen $b_{\rm log}$. On a failed trajectory obeying the simultaneous counts maximize visits divided by $E^p$ over intervals of dyadic length $1\le E\le D$. The maximum is at least $L^{b_{\rm log}-1}/2$ and at most $L^{O(1)} E^{1-p}$ by the unit count. To see why logarithmic costs on smaller instances are negligible, put $y=\log E$. The preceding bounds imply
\[
 y\ge y_0=(b_{\rm log}-C)\log L/(1-p)
\]
for a constant $C$ independent of $b_{\rm log}$. In particular $\log_E L=o(1)$. Since $\log(cy)/y$ decreases for large $y$ and fixed $c>0$, for $1\le S\le E$ and a sufficiently large absolute $c$ we have
\[
 \log_E(L(8S)^{b_{\rm log}})\le b_{\rm log}\frac{\log(cy)}{y}
 \le b_{\rm log}\frac{\log(cy_0)}{y_0}=o(1).
\]
Here $D$ can be taken arbitrarily large after choosing $b_{\rm log}$. The argument also works with $b_{\rm log}-1$ replaced by $b_{\rm log}-b_{\rm res}$ for a fixed reserve $b_{\rm res}$, by increasing $C$. Downweight visits uniformly in this interval to mass $E^p$. Every subinterval of width $s\ge1$ has mass at most $2s^p$ by dyadic rounding. We use limiting powers to base $E$, suppressing $o(1)$ errors. All strict tests have fixed slack. Bounds at an endpoint follow by testing strictly inside then taking limits. This convention applies uniformly by taking subsequences of offending boxes.

For box side powers $t\le1$ and $j<t-\theta_0$ with fixed slack, discard visits where the source component fits \eqref{i:small}. The first count on $O(1+E/r)$ windows gives mass at most $E^{(1-t)_++j+o(1)}=E^{1-t+j+o(1)}=o(E^p)$. Sum over logarithmically many options per source. The slack may decrease to zero slowly enough to dominate all errors. These exclusions precede localization because no mass data are used.

Apply Lemma~\ref{i3:five} to the remaining mass, with the same equal-block proof using the unit count. Its separation is at least $E/L^3$. Retain a common later bin on mesh $H^2\asymp E/L^{12}$ and a level $3H^2$ to $5H^2$ above it. Choose nested dyadic partition boxes from top side comparable to $E/L^{12}$ to bottom side in $[E^{t_b},2E^{t_b})$, where $t_b=0.587$ or $0.54$ respectively. Retain visits padded at every depth by $R/L^3$. Averaging over shifts loses $O(L^{-3})$ per depth. Travel bounds the number of occupied top boxes by $L^{O(1)}$. Keep a heaviest one $Q_0$ and denote the resulting fixed measure by $\sigma$. Write $w,t,m$ for mass, side and total active $H$-count powers of a box. Put $a=dt-h$, $f=a+w-2m$. At the top $w=p$, $m\le h-p$ by a raw draw among $E^{h+o(1)}$ positions within $O(E)$ of each earlier source, since every active vertex in $Q_0$ qualifies. On chains carrying a fixed fraction of the mass,
\begin{equation}\label{i:chain}
 t\le w+\theta_0,\qquad \sigma(Q)\ge L^{-3}\sigma(\operatorname{par}Q).
\end{equation}
At most $O(1+E/R)$ boxes are occupied at a depth by travel on windows of width $R$. Discard boxes below $L^{-3}(R/E)\sigma(Q_0)$ and children violating the second bound. Bounded branching and $O(L)$ depths give the claim.

For any subcollection of power $x>0$, a five-block split has separation power $\xi\ge x/p$. In a common bin of mesh square power $v$ use \eqref{i:two}--\eqref{i:single}. If $dt-hv-z<x$, the earlier visit count gives
\begin{equation}\label{i:local}
 m_v\ge\min\{x,2x+\min(ct,h\xi)-hv\},
\end{equation}
where $m_v$ is the total active count power there. A uniform fine draw also gives $dt\ge2x+\min(ct,h\xi)$. At the bottom, restricting to mass power $0.5345$ or $0.627$ respectively contradicts this last bound. Thus first boxes reaching these or higher thresholds on ascent have the threshold powers by \eqref{i:chain}. Group selected trials by the fixed number of required depths. By disjointness at a depth some root retains an inverse logarithmic fraction of its mass. After selecting a fraction $\eta$ in it, keeping terminal boxes retaining fraction $\eta/2$ of their original mass loses at most half the selection. This also works after grouping by a fixed number of dyadic counts.

\subsubsection{An earlier block outside the selected box}\label{i:lag}
A concentration of visits can span much less value than the box side $R$. The following selection works with the preceding normalization for any fixed $p<1$. At one depth group boxes by mass in $[M,2M)$, with $M=E^{w+o(1)}$, $w$ in a compact subinterval of $(0,p)$. Except for an arbitrarily small inverse logarithmic fraction of total mass, each target has an earlier group of mass power $w$ at value distances in $[d_0,(1+P_{\rm lag})d_0]$ with
\[
 t\le s'=\log_E d_0\le w+\theta_0,\qquad P_{\rm lag}=E^{o(1)}.
\]
All earlier sources accept points within distance $d_0/E^{o(1)}$ of the target and at most that much higher in value, with drop at least $d_0/2$.

Indeed order the class by time and cut it into blocks of weight $8M$, splitting endpoint weights. Each full block spans at least $R/L^{50}$ in value by travel and padding, as otherwise all visits would be in one box. Group into windows of $L^k$ blocks for a large fixed $k$. Discard windows of span above $L^{2k}EM/\sigma(Q_0)$, costing $O(L^{-k}\sigma(Q_0))$ per list by summing spans. For a target in block $j$ seek $i<j-1$ in its window such that the drop $d_0$ from the start of $i+1$ to the target contains two disjoint strings each of drop at least $d_0/[P_{\rm lag}(2+L^k)]$, and the preceding start-to-start drop is at most $P_{\rm lag}d_0$. Include all intervening trials. Take
\[
 \nu_{\rm lag}=(\log L)^{-1/2}+(\log_E L)^{1/2},\qquad
 P_{\rm lag}=E^{\nu_{\rm lag}} .
\]
Then $\nu_{\rm lag}\to0$, $\nu_{\rm lag}/\log_E L\to\infty$, and $1/\nu_{\rm lag}=o(\log L)$. In particular $P_{\rm lag}/L^{10k+100}\to\infty$ and $2^{O(1/\nu_{\rm lag})}=L^{o(1)}$.

Only $2^{O(1/\nu_{\rm lag})}$ blocks per window can contain a failing target. Take the last such block, dropping it and later blocks after choosing its failing target. If more than two blocks precede it try the first as $i$. If its drop exceeds $P_{\rm lag}d_0$, discard it and the remaining span to the last block start shrinks by a factor at least $P_{\rm lag}$. Otherwise among the start-to-start drops forming $d_0$, including a possible last partial drop, all except the largest must be below $d_0/[P_{\rm lag}(2+L^k)]$. Discard the first block and the block of the largest drop if still present. Split on either side of that drop. Each surviving list has span including the drop to the next start at most $d_0/P_{\rm lag}$. Recurse, since failing targets still fail on sublists. Starting at span $\le E$ and stopping by span $R/L^{50}$ proves the binary tree bound. The loss is $O(L^{-k+o(1)}\sigma(Q_0)+L^{o(1)}M)$ per list. There are $O(L^2)$ lists and $M$ is polynomially smaller than $\sigma(Q_0)$. Take $k$ large enough to discard also boxes losing more than any prescribed inverse logarithmic fraction.

The earlier group is block $i$. The margins follow from Lemma~\ref{i3:five}'s distance argument with slack $d_0/[P_{\rm lag}(2+L^k)]$. For surviving targets of mass power $w$ in a window of width at most $R$, subdivide it at length $R/(P_{\rm lag}^4 L^{2k+100})$. Keep a heaviest part and choose a target in it. Travel puts this part well inside the margin. A fine mesh of square comparable to $d_0/(P_{\rm lag}^3 L^{2k+100})$ allows a common bin after bounded further selection. Central radii may also decrease by subpower factors. Guess the box uniformly within distance $O(P_{\rm lag}d_0+R)$ of the earlier source, at probability cost of power $d(s'-t)$. Only the range needs to be guessed, and the earlier span needs $O(P_{\rm lag})$ windows.

\subsubsection{Closing the induction in dimension four}\label{i:four}
Set
\[
 K=\frac2{\beta-1},\quad T_0=K+\theta_0,\quad
 \Delta=2K-4T_0+2,\qquad \eta=2(T_0-K/p),\quad \mathcal L(w)=\beta w-2.
\]
Here $0.5860<K<0.5861$, $0.1438<\Delta<0.1440$ and $0.1001<\eta<0.1004$. On the $H$-grid consider surviving visits of mass power $w$ in the box in a value interval of power $\xi$. For $0.587\le t\le 0.78$ their carrying size satisfies
\begin{equation}\label{i:carry}
 z\ge \mathcal L\big(\min\{pt,K,\max(t-\theta_0,w-(\xi-t)_+)\}\big).
\end{equation}
For $t-\theta_0$ this is the individual exclusion \eqref{i:small}. For the other term use a budget $j$ strictly below the proposed minimum. If the union were smaller than the cutoff, all the visits could use the recursive test. Cover the interval by $E^{(\xi-t)_++o(1)}$ clipping windows and use the visit bound. This contradicts the mass for $j<w-(\xi-t)_+$. Only positive right sides need testing, where $j$ can be chosen above $0.45$, below $pt$, and with $2j/p>t$.

\paragraph{Density before the first crossing.}
For $0.534\le w\le 0.589$ on a retained chain, let $e=w+\theta_0-t$. The seed in \eqref{i:single} at $H$ costs at most $1.5t-w<w$ since $w>3\theta_0$ and $t<0.8$. Also $2.5t>2w/p$. Thus $m\ge\min(w,\mathcal L(w))$. In addition
\begin{equation}\label{i:pred4}
 m\ge\min\{w,4w+2\theta_0-2\}-4e .
\end{equation}
For $w\ge K$ or $t\le w/p$ the preceding bound suffices, using $4w+2\theta_0-2-\mathcal L(w)=2(w+\theta_0-w/p)$. When the local separation power is at least $t$, \eqref{i:local} suffices. Otherwise apply Section~\ref{i:lag} to the later collection of weight at least a constant times $\sigma(Q)/L$ in a value interval of width $\le R$. We use the box exclusions there with lost fraction at most $L^{-10}$. Now $t\le s'\le w+\theta_0$. By \eqref{i:carry} applied to the concentrated witnesses, $z\ge \mathcal L(w)$, even after the component grouping. Including the location charge, the seed costs at most $4(w+\theta_0)-2-\mathcal L(w)<w$ since $(\beta-3)w>4\theta_0$. Also $2.5t\ge2(w+\theta_0)$. Applying \eqref{i:two}--\eqref{i:single} from the earlier block gives
\[
 m\ge\min(w,2w-2+2s')-4(s'-t)
 \ge\min(w,4w+2\theta_0-2)-4e .
\]
The finer level is needed only at the targets. The shared $H$-level is available throughout the maximizing interval.

Put $w_1=0.5345$, $w_2=2p/3$. For $w=K-y\in[w_1,K]$, average $m\ge K-\beta y$ and $m\ge K+\min(-y,\eta-4y)-4e$. Then
\[
 f-K\le-\Delta+\max\{(\beta-4)y,(\beta-1)y-\eta\}.
\]
Evaluating at $w_2$ and $w_1$ gives $f<0.457$ and $f<0.520$ respectively on the intervals from those thresholds to $K$. For $w\ge K$ we have $m\ge w$. Indeed at $t\ge0.8$ use \eqref{i:two}, and for $t\le0.8$ the same seed comparison and \eqref{i:local} apply since $2.5t\ge2K/p$, $w\ge K$ and $2.5t+w\ge2$ when $t\ge0.587$. Thus $f-K\le-\Delta+3(w-K)$.

On each chain let $T_1,T_2$ be the first boxes of masses at least $E^{w_1},E^{w_2}$ on ascent. Above $T_2$ take the first $J$ with $f_J\ge0.48695$, which exists since the top has $f\ge3p-2=0.487$. Its mass power $u$ exceeds $K$. Put $e_J=u+\theta_0-t_J$, $g=u-4e_J$. Then
\begin{equation}\label{i:b4}
 B=2u-m_J=(f_J+3u-4t_J+2)/2\ge C(g)=(1.80295-g)/2 .
\end{equation}
Group by the three depths as above. Split the retained mass at $J$ into earlier and later groups, and take fine square power $v\ge u/p$ from their separation as in \eqref{i:two}.

\paragraph{The first terminal.}
For $g<0.7337$ use $T_1$. We verify $4t-2-z\le m$ for the carrying union of any retained witness class of power $w=w_1$. Make a fresh local split of this class with separation power $\xi\ge w/p$. We have
\[
 m\ge\min(w,2w-2+2\xi),\qquad z\ge w+2.5t-2,
\]
by \eqref{i:local} and \eqref{i:two}, as $2.5t+w>2$. For $\xi\le t$, \eqref{i:carry} gives $z\ge \mathcal L(w)$ and \eqref{i:pred4} gives
$m+z-4t+2\ge\min((\beta-3)w-4\theta_0,\mathcal L(w)-2\theta_0)>0.015$.
For $\xi\ge1+0.75t-1.5w=:\xi_*$ we have $m\ge1.5t-w$ and are done. In the remaining range $\xi\ge t$ and $\xi<\xi_*$, $w+t-\xi\le pt$ by $\xi\ge\max(t,w/p)$. Thus the surplus is at least
\[
 2w+2\xi-4t+\mathcal L(t+\max(w-\xi,-\theta_0)).
\]
It is minimized at $\min(\xi_*,w+\theta_0)$ on enlarging the range to $\xi\le\xi_*$. As a function of $e=w+\theta_0-t$ this is $\mathcal L(w)-2\theta_0-(\beta-4)e$ until $e_*=(4-7w-\theta_0)/3$ and then increases with slope $2.5-\beta/4$. The two slopes have opposite signs. At the breakpoint the lower bound is
\[
 \mathcal L(w_1)-2\theta_0-(\beta-4)(4-7w_1-\theta_0)/3>0.00447.
\]

Apply \eqref{i:single} using the root pair on this class. We have
\[
 w_1+q-m\le\max(w_1,2-2.5t,2-2v)
 \le\max(0.5345,0.5325,2-2u/p).
\]
The first two terms are below $C(0.7337)=0.534625$ and the third is below $C(u)\le C(g)$ since $2-2K/p=K<C(K)$ and the left side decreases faster. Use $Y=0.525$ in \eqref{i:budget} with no location charge.

\paragraph{The second terminal.}
For $g\ge0.7337$ use $T_2$. Keep the root pair if
\begin{equation}\label{i:keep}
 2\theta_0+2-2u/p\le C(g)-0.0001.
\end{equation}
Otherwise $u\le0.4145(1.440625+0.5g)$, so $u<0.77$. If the separation power is below $t_J$, replace the pair by Section~\ref{i:lag} applied to the later group in $J$. The three depth choices retain a fraction $\gtrsim L^{-3}$ in some root before the split, so an exclusion of $L^{-10}$ there is harmless. In this case $t_J\le v=s'\le u+\theta_0$ with location charge $a'=4(v-t_J)\le u-g$. If the ordinary separation power is at least $t_J$, use it with $a'=0$. In all cases $v>0.903$ by \eqref{i:keep} or $v\ge t_J=g+\theta_0+3e_J$, and $t\le w_2+\theta_0<0.724$. Every active fine vertex in a witness terminal is therefore acceptable. A fresh local split on its fine bin gives $m_v\ge\min(w_2,\beta w_2-2v)$ by \eqref{i:local}, since the seed power is at most $\max(1.5t-w_2,4t-2v-w_2)<w_2$ and $2.5t>2w_2/p$. By \eqref{i:pred4}, $m\ge w_2-4(w_2+\theta_0-t)$. A raw fine sample search thus satisfies
\[
 w_2+q-m\le4(w_2+\theta_0)-2v-\min(w_2,\beta w_2-2v)
 =\max(2\theta_0+2-2v,8\theta_0/3).
\]
Take $Y=0.48696<C(p)$. Under \eqref{i:keep} the budget holds since $8\theta_0/3=0.456$. Otherwise $2\theta_0+2-2v+a'\le 2-2g<C(g)$ by substitution, and
\[
 0.48696+a'\le 0.48696+0.4145(1.440625+0.5g)-g<C(g).
\]
The last comparisons hold at $0.7337$ and improve thereafter. In both cases \eqref{i:budget} gives the contradiction, proving the four-dimensional assertion.

\subsubsection{Closing the induction in dimension five}\label{i:five}
Put $c_1=5-\beta$, $A_*=2\beta-6$, and $\mathcal L(x)=\beta x-2.5$. We first establish a face test. Unlike the full component search, this test can charge for an interface without paying for all the fine sites in a cell.

\paragraph{Local counts.}
Consider a group of surviving visits of mass power $0.627\le x\le0.681$, $0.54\le t\le x+\theta_0$, in one bin of mesh square power $v$, with $0.80\le v\le1$ and $v\ge t+0.005$. A fresh local pair and the uniform fine test imply $5t\ge2x+\min(3t,2.5x/p)$, hence $t\ge\beta x/5$ and $3t>2.5x/p$. The individual exclusion \eqref{i:small} at $j=t-\theta_0$ in the limit applies since $j/p<t$ and $2j/p>t$. If $(\beta-1)j\le2.5v$, the seed has power at most
\[
 5t-\beta j\le c_1 x+5\theta_0<0.37.
\]
This includes $H$. Thus \eqref{i:local} gives
\begin{equation}\label{i:m5}
 m_v\ge\min(x,\beta x-2.5v).
\end{equation}
In the other case each carrying component has size power at least $j$. If a component carries mass power $x_C>j$, split those visits locally. The associated fine volume in coarse units has power at least $(\beta-1)x_C-2.5v\ge0$. Each earlier source already knows a corner of that component. Explore it and sample its incident fine positions at cost at most its size times $E^{o(1)}$ by \eqref{i:single} without the seed term. The visit count bounds its mass by that cost. This holds uniformly, also for $x_C\le j$, and summing gives $m_v\ge x$.

\paragraph{Marking coarse cells.}
In a terminal box with $0.54\le t\le0.70$ take a finer mesh $\varphi$ of square power $v\ge t$, $\varphi^2\le H^2/L^8$, with the usual common levels. Consider the closed domain $H$-cells fully inside the box. Mark a cell when its boundary contains an active $\varphi$-vertex. Connect two distinct cells when their intersection contains such a vertex, including intersections of all dimensions. A marked cell has an active $H$-corner by rounding. Write $Z$ for the power of the number of marked cells, $r=2(1-v)$ for the power of one face test, and
\[
 \theta=0.00651,\qquad Z_c=\min(t-\theta-r,4.5(t-\theta)-2.5).
\]
Use the following individual exclusion before localization whenever $Z_c>0$ with fixed slack. From a padded source $y$ in the common finer bin explore the component of a containing cell by testing faces, aborting above $E^{Z_c}$ cells. The graph includes every candidate cell, even an unmarked one.
If several cells contain $y$, round $y$ on their common face using
the $\varphi$-mesh. The bin and the interpolation error
$5\varphi^2/8$ give an active vertex on that face, so all these
cells are connected. If just one cell contains $y$, start there
regardless of its mark. An unmarked cell has no incident edge,
so in that case the exploration ends after testing its faces.
On completion apply the outward rounding after \eqref{i:small} with coarse spacing $H$, clipping radius comparable to $E^t/L^7$ in the sup norm, and center $y$. Use the same quadratic penalty. Check the coarse corners of inherited faces, including faces of lower dimension. At a boundary contact satisfying $G\le G(y)$ give priority to an inherited answer. Otherwise a new cut gives a drop at least $\lambda$ times the clipping radius. On every other nonclipping interface all fine vertices are inactive, so $F\ge a_\varphi-5\varphi^2/8>F(y)$, where $a_\varphi$ is the fine level. Indeed an adjoining excluded cell would otherwise be connected. Thus the only possible nonterminal boundary intersection at penalized value $\le G(y)$ gives the clipping drop.

Put $A_1=E^{t-\theta}$. At conforming mesh between $\sqrt{A_1}/64$ and $\sqrt{A_1}/32$ the vertex count is $O(E^{Z_c}(H^2/A_1)^{5/2})=O(A_1^2)$. Apply the rank solver starting with $\lceil A_1\rceil$ samples and $y$, stopping also at first boundary contact at or below $G(y)$. This version needs no prescribed positive wall margin. Indeed after a drop of $5A_1$ from the best initial value $b_0$, explore from a low corner at threshold $b_0-2A_1$. Expected exploration costs $O(A_1)$ by strict rank. Test the corners on all incident boundary faces. Unless one is at or below $G(y)$, interpolation gives a lower bound $G(y)-A_1/100$ there. This and the internal wall bound $b_0-2A_1-A_1/100$ exceed the best explored value, at most $b_0-4.99A_1$. Descent from that vertex stays in the star with at most $A_1/100$ available decrease. The expected cost including face tests has power at most $t-\theta$. Cap at power $t-\theta_0-0.000005$ and use Markov's inequality. The visit count over clipping windows discards mass at most $E^{p-0.000005+o(1)}$. Consequently each remaining carrying component has more than
$E^{Z_c}>1$ cells. Each cell in such a component has an incident
edge, and the active vertex certifying that edge marks the cell.

\paragraph{The number of marks.}
Suppose the terminal contains a common fine bin of witnesses as in \eqref{i:m5}. Write $a=5t-2.5$, $m=m_1$ for the count power on $H$. We claim
\begin{equation}\label{i:marks}
 \max(a-Z_c,m+r-Z_c)<x\quad\Longrightarrow\quad
 Z\ge\min(x-r,\mathcal L(x)).
\end{equation}
Use a local split in the witness bin with separation $s'$ and nested mesh $b'^2\asymp s'/L^8$. For this split use fine adjacency by sharing a domain cell. The surface bound supplies acceptable fine vertices of physical volume at least $E^{(\beta-1)x-o(1)}$ by $3t>2.5x/p$. These vertices lie in the corresponding marked components. In fact connect a witness to its active corner and then follow fine edges inside cells. The value on each segment is at most the larger endpoint value plus $5(b')^2/8$, by one-dimensional smooth interpolation. Thus at crossings between $H$-cells the value is at most $F(y)+6(b')^2$. Rounding on the common face at spacing $\varphi$ gives a point below $a_\varphi$, also for simultaneous crossings. Padding keeps the entire local fine graph inside the terminal.

Sample $E^{a-Z_c+o(1)}$ raw cells with a sufficiently large logarithmic multiplier to hit all carrying components with high probability. Screen by coarse corners. Only passing draws need their faces inspected, at expected count $O(E^{m-Z_c+o(1)})$. Cap this count by a large multiple of its bound and cache exploration. Beyond the seeds only marked cells are reached. Sample uniformly among incident fine positions of discovered marked cells. Multiplicity is bounded by $2^5$. By the volume estimate the cost power for constant success is at most
\[
 \max(0,a-Z_c,m+r-Z_c,Z+r,Z+2.5-(\beta-1)x).
\]
The earlier visit count proves \eqref{i:marks}. From an earlier group for which all active $\varphi$-vertices in the terminal qualify, use the same screen without exploration to find one marked cell. Sampling a large constant times the ratio of raw to marked counts and capping passing draws gives price
\begin{equation}\label{i:faceprice}
 q\le\max(a-Z,m+r-Z).
\end{equation}
This last test uses the actual gains on the faces and needs no remote fine level.

\paragraph{Choice of the root and terminal.}
For the first boxes $T_x$ of mass at least $E^x$ on ascent, and intermediate boxes of that mass power, \eqref{i:m5} at $H$ gives
\[
 f\le P(x)=2.5325-A_*x,\qquad 0.627\le x\le 0.68 .
\]
Since $P(0.68)<0.471$ and the top gives $3p-2.5=0.4805$, take the first ancestor $J$ of $T_{0.68}$ with $f\ge0.4805-0.0000006$. Write $u$ for its mass power. Then
\[
 B=(3u-5t_J+2.5+f_J)/2\ge C(u)-0.0000003,\qquad C(u)=1.474-u.
\]
Set $x_*=0.6282$, $u_*=0.8458$, $u_0=u_*-0.00001$, $r_0(u)=2(1-u/p)$ and
\[
 \bar x=
 \begin{cases}
 \min(0.68,C(u)-0.00001), & u<0.84,\\
 x_*,&0.84\le u<u_0,\\
 x_*+(u-u_*)/A_*,&u\ge u_0 .
 \end{cases}
\]
Then $0.627<\bar x\le0.68$ and $P(\bar x)\le C(u)-0.0008$ by substitution at $u_*$ and the equal slopes on the final interval. For $u<u_0$ take $x=\bar x$. Otherwise use $x_i=\bar x+i10^{-12}$ for $0\le i\le10^6$. The side powers of $T_{x_i}$ are nondecreasing with total variation below one. Choose an adjacent pair of difference at most $10^{-6}$ and set $x=x_i$ at its upper end. These finitely many thresholds lie in $[0.627,0.677]$ on this branch. Group by the index and by depths of root and terminals. Along every selected path below $J$ through $T=T_x$, the first crossing and the bound on $P$ allow $Y=C(u)-0.00000045$ in \eqref{i:treeprice}. Numerical prices and terminal masses are dyadic guesses.

Split at the root and retain terminal witnesses in a common finer bin as before. The fine square power $v$ satisfies $v\ge u/p$. When $u\ge u_0$ we additionally have
\begin{equation}\label{i:adjacent}
 m\ge2x+2.5t-2.5-0.000003.
\end{equation}
In a fresh split of terminal witnesses, the later group has mass power $x$ in diameter $O(s')$. If $s'$ were smaller than the preceding threshold side divided by $L^3$, this group would meet at most $32$ boxes at that depth, each of mass at most $L^3 E^{x-10^{-12}}$ on the selected chains. This is impossible. Thus the separation power is at least $t-10^{-6}$. Use \eqref{i:local} at $H$ with seed below $0.37$ and $x+2.5t<2.39$ to obtain \eqref{i:adjacent}.

\paragraph{Three terminal tests.}
We seek $x+q-m\le C(u)-0.000001$. If $u<u_0$ and $3t\ge1.026+u+0.000006$, apply \eqref{i:single} to the root split within $T$. The seed is at most $c_1x+5\theta_0$ by \eqref{i:small}. The resulting coefficient is at most
\[
 \max(P(x),x,2.5-3t,2.5-2.5u/p).
\]
The second term is at most $C(u)-0.00001$, the third at most $C(u)-0.000006$, and the last lies below $C(u)-0.004$ already at $0.68$ and decreases faster.

In remaining cases $u>t+0.01$. Indeed when $u<u_0$, failure of the side test requires $u>0.80$ since otherwise $x\ge0.67399$ and $3\beta x/5>1.82601$. Then $t<0.6241$. For $u\ge u_0$ use $t\le0.687$. Every active finer vertex in $T$ is now acceptable from the earlier group. Its count power $n_\varphi$ satisfies \eqref{i:m5}. Use uniform fine draws if
\[
 5t+x-2.5v-n_\varphi-m\le C(u)-0.0000015 .
\]
Failure requires $u\ge0.84$. Indeed the left side is at most
$\max(5t-\mathcal L(x)-2.5u/p,P(x))$. For $u<0.84$ the first term minus $C(u)$ is bounded by
$5(1.026+u+0.000006)/3-\mathcal L(x)-2.5u/p-C(u)$,
increasing with $u$ and below $-0.0007$ at the left limit $x=0.63399$.

On failure let $r=2(1-v)\le r_0(u)<0.31$. Now $t>0.566$, so $Z_c>0$. To verify \eqref{i:marks}, write $\Delta_1=a-Z_c$. Then
\[
 \begin{aligned}
 \Delta_1&\le\max(4x-2.5+0.03251+r,\ 0.5x+0.032545)<x-0.10,\\
 m+r-Z_c-x&\le\Delta_1+r-C(u)+\max(2.5(1-v)-x,2.5-\beta x)+0.000002 .
 \end{aligned}
\]
The second line uses the failed draw bound and \eqref{i:m5}. Substitute $v=u/p$. All four affine branches decrease in $u$. Only the sum of the first alternatives in the two maxima increases in $x$. For clarity, number the alternatives in each maximum in their displayed order. The slopes in $x$ of the four sums, in order $(1,1),(1,2),(2,1),(2,2)$, are $3,4-\beta,-1/2,1/2-\beta$. The following table gives strict upper bounds including the final $0.000002$.
\[
\begin{array}{c|rrrr}
 \text{pair}&(1,1)&(1,2)&(2,1)&(2,2)\\ \hline
 u&0.84&0.84&0.84&0.84\\
 x&0.681&0.627&0.627&0.627\\
 \text{upper bound}&-0.0542&-0.3072&-0.2196&-0.3106
\end{array}
\]
Thus \eqref{i:marks} and \eqref{i:faceprice} apply. For $u<u_0$ we have $x=x_*$, $t<0.6241$, $\mathcal L(x)>0.336$ and $Z>0.3181$, giving
\[
 x+q-m\le\max(5(0.6241)-2.5+0.629-0.336-0.3181,0.629+0.31-0.3181)<0.621<C(u).
\]
Otherwise use \eqref{i:adjacent} on $a+r-m$ and $m\ge \mathcal L(x)$ elsewhere. The coefficient is at most
\[
 \max\{P(\bar x),\ 0.5\bar x+2.5\theta_0+r_0(u)+0.000004,\
 2r_0(u),\ \bar x+r_0(u)-\mathcal L(\bar x)\}.
\]
At $u_*$ the first two entries are below $C(u_*)-0.00049$ and the last two below $0.595$. After subtracting $C(u)$ all slopes are nonpositive by $\bar x'=1/A_*$ and $r_0'=-2/p$. Extending back to $u_0$ adds at most $0.00004$. This completes \eqref{i:budget} with no location charge. Hence the postulated failed trajectories cannot occur in either dimension. The expected-cost induction above proves Proposition~\ref{i:weak}.\hfill$\square$

\subsection{Finding a stationary point in a region of bounded volume}
\label{ic:start}

Throughout this proof $d=4$ or $5$. Write
\[
 h=d/2,\quad c=(d+1)/2,\quad p=\alpha_d,\quad
 \theta_0=1-p,\quad \beta=2+h/p=3+2p,\quad K=h/(\beta-1).
\]
Let $g$ be $0.829$ or $0.9935$, respectively, as in Proposition~\ref{i:weak},
and put $\beta_o=2+h/g$. Thus $h+2p=\beta p$ and $h(1-p)<p<g$.

\begin{proposition}\label{ic:volume}
Let $D\ge1$, $N\ge\sqrt D$, $C_N=[0,N]^d$, and let $\Omega$ be a known union
of closed cells of a grid of spacing $N2^{-j}\ge\sqrt D$ in $C_N$.
Suppose $\operatorname{vol}(\Omega)\le D^{h+2p}$ and $\Lip_{C_N}(\nabla F)\le1$.
Given $x_0\in\Omega$, one can find, with probability at least $1/2$,
a point $y\in\Omega$ satisfying one of
\[
 \begin{aligned}
  & F(y)\le F(x_0),\qquad \rho_F(y)\le1\quad\text{relative to } C_N,\\
  & F(y)\le F(x_0)+D,\qquad y\in\partial_{C_N}\Omega .
 \end{aligned}
\]
The expected number of queries, including failures, is at most
$\Gamma D^p L(D)^{b_{\rm log}}$ for constants $\Gamma,b_{\rm log}$, where
$L(D)=\max(2,\lceil\log_2 D\rceil)$.
\end{proposition}

The proof uses a recursive algorithm and a separate iteration in the
analysis of one run. A large drop ends the run because an initial rank
sample then makes the remaining search inexpensive. Otherwise, a long
sequence of trials must revisit small spatial boxes. If we can sample
a later part of the trajectory from earlier visits, this contradicts
a conditional count. When the later values are too concentrated for
that argument, we change the grid in the analysis. At this change we
have to exclude many vertices on the finer grid. We first prove a
search estimate that pays for detecting these exclusions.

\subsubsection{Trials and induction}\label{ic:trials}
Use induction on dyadic ranges of $D$ with recursive requests at most
$D/2$. Retain only the connected component of the defining cells
containing $x_0$, using all closed intersections. Its relative boundary
is contained in that of the union. There are at most $D^{2p}$ cells,
each of side at most $D^{(h+2p)/d}$. Thus the diameter is polynomial
in $D$ even for unbounded $N$. For bounded $D$ refine these cells to
spacing at most a small constant, query all vertices and start projected
descent from the best of these and $x_0$. The interpolation estimate in
Section~\ref{i:common} bounds the remaining decrease by a constant.
A first exit on a descent segment gives a boundary answer. This proves
the bounded base case.

Write $L=L(D)$ and take $n=\lceil D^p L^{b_{\rm log}-a}\rceil$ for a fixed
reserve $a>0$ and $b_{\rm log}>a$. Start at the best point $y$ among $x_0$ and
$n$ independent uniform samples from the vertices in $\Omega$ at a
nested spacing $H_0$ with $D/256\le H_0^2\le D/64$. The expected strict
rank below $F(y)$ is $O(D^{2p}/n)$. If a source $v$ reaches
$F(v)\le F(y)-D$, explore from a low corner of a containing cell at
level $F(y)-D/2$ on this grid. All active vertices count towards that
rank. For the component size $M$ (zero if this event never occurs)
we have $\E M=O(D^{2p}/n)$ without conditioning on reaching $v$.
On its star, test corners of all incident artificial boundary faces,
including lower-dimensional faces. A corner satisfying the boundary
alternative ends the run. Otherwise, face interpolation, with error at most
$dH_0^2/8$, gives a margin of order $D$ above $F(v)$ there and on
the internal wall. The enclosed search of Section~\ref{i:common} with
refinement parameter a small multiple of $D^p$ costs, with exploration,
\[
 O\big(1+D^p+\E M+\sqrt{\E M}\,D^{h(1-p)/2}\big)=O(D^p).
\]
It does not increase $F(v)$.

Run at most $n$ trials as in Section~\ref{i:common}, with the lattice of
levels based at $F(y)$ and the move condition
\begin{equation}\label{ic:move}
 F(x)-F(z)\ge c_1\max\{1,\|z-x\|^{1-1/L}\}.
\end{equation}
Take $c_1$ small enough for all the moves below. Use projected steps with
probability $1/2$, checking the first exit from $\Omega$. Other trials
select uniformly from $J_D=L^{O(1)}$ plans. A capped search with cap $Q$
runs with probability $1/Q$ and uses the target rule of Section~\ref{i:common}, unless a
terminal answer is found. Abort on overflow. Allow dyadic caps through
$2n$. Check all answers against the proposition. The shared surface
operation has its own priority rule. Use physical meshes $H$ refining
the defining grid with $1\le H$, $H^2\le D/16$. A component with $M$
vertices at radius $r\ge100H$ has surface price, up to constants,
\begin{equation}\label{ic:surf}
 M\max(1,H^d/r^c).
\end{equation}
Indeed a cell meets the surface with probability $O(H/r)$ and then
requires $O(1+H^{d-1}/r^{(d-1)/2})$ queries. Check incident boundary
corners as above. Commit only for prices at most $n$, using refinement
parameter comparable to $\min(H^2,r,D^p)$. The refined vertex count is
bounded by a constant times $n$, $nr^{1/2}$ or $nD^{h(1-p)}$ according
to the minimizing term, by \eqref{ic:surf}. In the middle case $r\le D^p$.
The square roots are $O(n)$, and only one enclosed search is needed. More explicitly, if $n=D^{p+\delta}$ up to rounding with $\delta\ge0$, the respective upper powers are $p+\delta$, $p+\delta+p/2$ and $p+\delta+h(1-p)$. All three are strictly below $2(p+\delta)$. This also accounts for the reserve in the surface price.

We use the finite shifted boxes, common bins of width at most $H^2/10$,
and levels between $3H^2$ and $5H^2$ above such bins as in
Section~\ref{i:common}. All ordinary parameters are drawn from fixed
polynomial ranges in $D$, with dyadic guesses, bounded shifts as there,
and level offsets through $L^{24}$ lattice steps. Fixed powers of $L$
in this proof are independent of $b_{\rm log}$. On a failed run, outside an event
of probability $o(1)$, the number of visits in a value window of width $s$
offering a plan of price $Q$ with conditional probability at least $\pi$
upon execution of terminating or dropping by $s$ is at most
\begin{equation}\label{ic:count}
 L^{O(1)}Q/\pi.
\end{equation}
Here and below an interval of comparable width or a power of $L$ times
that width costs only a further fixed power of $L$. The shared surface
count holds over all values for each component and center at price
\eqref{ic:surf}. The conditional arguments apply also with any fixed
independent calibration tapes used below in the filtration. The menu
includes raw samples, component searches, tree searches, and the
following two plans run with reciprocal price, without capping the
internal calls.

\paragraph{Control of short windows.}
For dyadic $1\le s\le D/32$ cut $\Omega$ at sup distance $C s$ from
the current source $x$, rounding outwards to nested grid planes of
spacing in $[\sqrt s,2\sqrt s]$, keeping original physical faces if
reached. Apply Proposition~\ref{i:weak} at height $8s$ on the fourfold
dilation of the cut region with objective $8G_1(\cdot/4)$, where
\[
 G_1(z)=F(z)+\eta\big(\sqrt{1+\|z-x\|^2}-1\big),\qquad 0<\eta<1/4.
\]
The gradient Lipschitz bound is at most one after dilation and the
defining mesh is at least $\sqrt{8s}$. The dilated diameter is $O(s)$,
so it is at most $4(8s)^{A_{\rm diam}}$ for all sufficiently large $s$.
At smaller widths use projected descent on the same dilated problem,
stopping at the first exit as in Section~\ref{i:common}. Its cost
is bounded since the requested decrease is bounded. This convention
also applies to the short windows in Sections~\ref{iw:4proof} and~\ref{iw:5proof}. A stationary return transfers by
the residual triangle inequality. An inherited artificial boundary
answer transfers since $F(x)+s\le F(x_0)+D$. On a new cut the penalty
is at least $2s$ for large fixed $C$, so this answer or a decrease
return gains at least $s$ over distance $O(s)$. The price is a constant
times $s^g L(s)^{b_g}$ for a fixed $b_g$. By \eqref{ic:count},
dyadic covering, and $p<g$ for the largest windows, we obtain
\begin{equation}\label{ic:short}
 \#\{\text{visits in any window of width }s\}\le L^{O(1)}s^g,\qquad s\ge1.
\end{equation}
For the last step take $D$ sufficiently large after $b_{\rm log}$ that $n\le D^g$.

\paragraph{Local use of the induction hypothesis.}
In a partition box of side $R$ with source padding $R/L^3$, explore
the raw active component of a low corner at a common level on mesh $H$,
aborting above a guessed size $M$. Intersect the raw graph with the
known spatial inset if one is in use, ignoring all membership screens.
Take $r\asymp R/L^7$ with $r/H$ sufficiently large. Intersect the star
with a physical subcube of side comparable to $r$, a power of two times
$H$, on $H$-planes. Use the full cube if smaller. Center up to rounding,
sliding against physical faces as necessary, so all new faces are at
distance $\gtrsim r$ from $x$. Require the cut and its incident cells
to avoid the partition and inset boundaries within the physical domain.
The cut star contains $x$. Set
\[
 G_2(z)=F(z)+\eta\|z-x\|^2/r,\qquad
 D_{\rm loc}=(C M H^d)^{1/(h+2p)}.
\]
Take $\eta>0$ small enough for the penalty gradient to have norm at
most $1/4$ on the subcube and $C$ large enough to cover the fourfold
dilated volume. Use the dilated subcube as physical domain and
$8G_2(\cdot/4)$ up to translation. Offer this plan only for
$D_{\rm loc}\le\min(D/2,H^2/16)$. The grid and smoothness hypotheses hold.
An internal wall has $F\ge F(x)+H^2$ by interpolation, so cannot give
a boundary answer within $D_{\rm loc}/8$ in original units. Inherited boundary
answers transfer since $D_{\rm loc}/8\le D$. For a stationary answer $z$
we have $G_2(z)\le G_2(x)$. If $z$ is on a new physical face then
$\|z-x\|\gtrsim r$ and $F(x)-F(z)\ge\eta\|z-x\|^2/r\gtrsim r$.
This also covers intersections with original physical faces. Elsewhere
the subcube and $C_N$ have the same normal cone, and dilation gives
$\rho_F(z)\le\rho_{G_2}(z)+1/4\le 1/2+1/4$. Thus the success probability is
at least $1/2$ when the component fits. The price
\begin{equation}\label{ic:localprice}
 Q=M+(MH^d)^{1/\beta}L(D_{\rm loc})^{b_{\rm log}}
\end{equation}
bounds the conditional expected execution cost up to a factor $C'\Gamma$.

The expected trial cost is $O(1+\Gamma)$, uniformly in $b_{\rm log},\Gamma$,
because \eqref{ic:localprice} includes the actual logarithmic factor.
Including initialization and one final search, the ratio to the claimed
bound is $O(L^{-a})$ for $\Gamma\ge1$. It suffices to prove the success
assertion uniformly given the induction hypotheses. Otherwise take
a sequence of failing induction steps with $b_{\rm log}\to\infty$ and $D$
arbitrarily large after $b_{\rm log}$, writing
\begin{equation}\label{ic:slack}
 \delta=(b_{\rm log}-a)\log_D L=o(1),\quad \tau=10^{-5}\delta,\quad
 \log_D L=o(\tau).
\end{equation}
In particular $n\le D^g$. Use powers to base $D$, allowing $o(\tau)$
errors for fixed logarithmic factors. In this proof the notation
$\widetilde O$ hides only such factors. A comparable part of a measure
has at least an inverse fixed power of $L$ of its mass. We will obtain
a contradiction on any failed trajectory satisfying the simultaneous
bounds, which together hold with probability $1-o(1)$.

\subsubsection{A search with shared verification}\label{ic:tree}

An active position is tested at constant cost. An additional rule
classifies whole components as good or rejected. Its answer can be
determined from any vertex, although this may require many queries.
The rule is static given the initialization, the grids and levels,
the integer parameters (together called its key), and independent
calibration tapes, one per key and completed component indexed by its
least vertex. Search samples are independent of these tapes.
Restricting to a box may split a component, preserving its classification.

Some keys have an initial size test costing $O(D^\zeta)$ per active
position. A larger set, denoted by a superscript $+$, consists of the
good positions and a specified subset of immediate rejections by this
test. Without the test take just the good set. A rejection outside
the larger set charges all its fresh verification steps, including any
size test, to an account. The account may specify a subset of the
components of one key by reference to earlier restrictions. We count
work there from \emph{every} invocation of the key. All such rejections
in the matched search must be covered.

Use one cache per key throughout the run. Expand previously unexpanded
vertices with their bounded neighbor lists, merging partial explorations
on discovery of an adjacency. A query starting at a known vertex joins
its current exploration. A size threshold is certified after at most
that many fresh expansions, or the component is exhausted. Store each
calibration result and all progress through its list. Thus the total
fresh work on a component is bounded by a constant times its size plus
the number of calibration samples used. Testing the starting position
costs a constant separately. We measure work in units each costing a
bounded number of queries.

\paragraph{Exceptional visits.}
Condition on initialization and the static calibration tapes. Index accounts in advance by all admissible sequences of earlier keys, including those that the actual run will never use. Each key has polynomially many descriptions and there are $O(L)$ strict refinements. Thus there are at most $D^{O(L)}$ candidate histories. For each such history the subset to be charged and its bound are fixed under this conditioning. The event below holds simultaneously for this family, so selecting a history after inspecting the trajectory requires no further conditioning.
Fix an account with pathwise bound $R_0\ge1$ on the charged work and
a large constant $C_0$. Call a visit exceptional if some offered capped
plan has expected fresh charge conditional on execution at least
$Q/L^{C_0}$. With probability $1-o(1)$ the number of these visits is
$\widetilde O(R_0)$ simultaneously for $D^{O(L)}$ possible accounts.
Indeed, nominate a qualifying plan predictably at each such visit.
Let $X_i$ be its actual charge, zero if not nominated or not run,
and $\mu_i$ its conditional mean before the trial. At a nomination
$\mu_i\ge1/(2J_D L^{C_0})$. The chord bound on $e^{-v}$ for $0\le v\le1$
shows that
\[
 \exp\!\left(\frac{(1-e^{-1})\sum_{i\le j}\mu_i-\sum_{i\le j}X_i}{R_0}\right)
\]
is a nonnegative supermartingale starting at one. Since $\sum X_i\le R_0$,
a tail bound $e^{-L^3}$ suffices, followed by a union bound. The case
of zero total charge needs no exclusions. At any remaining visit the
probability of spending more than $Q/L^{C_0/2}$ conditional on executing
any such plan is at most $L^{-C_0/2}$. The accounts are for analysis
only. Conditional on the initialization and static tapes, the subsets
and their bounds can be fixed before the trial randomness.

\paragraph{Search criterion.}
Consider a known root $J$ and its dyadic tree of bounded branching and
depth $O(L)$. Assign lattice positions disjointly to boxes at each
depth. In a box $Q$ let $a_Q,d_Q,d_Q^+$ count respectively raw positions
(including misses), good positions and positions in the larger set,
with static decisions throughout the tree. Take a measure on paths of
mass $\Lambda=D^u$, with mass $\sigma_Q$ through $Q$. Write
$A=\log_D a_Q$, $w=\log_D\sigma_Q$, $m=\log_D d_Q$ on paths in use.
Suppose at one depth there are target boxes $T$ carrying weights
$\omega_T\le\sigma_T$ with $\sum_T\omega_T\ge\Lambda/L^{O(1)}$,
$\sigma_T\asymp D^x$ up to fixed logarithmic factors, $0\le x\le u$.
Assume $D^{u-\tau/4}$ dominates fixed powers of $L$ and
\begin{equation}\label{ic:density}
 \begin{gathered}
 B=2u-\log_D d_J,\quad d_J^+\le D^{u+\ell+o(\tau)},\\
 f_Q=A+w-2m\le B-\tau,\qquad
 w+\zeta-m\le u-\ell-2\tau .
 \end{gathered}
\end{equation}
Here the path conditions apply only en route to the targets, including
the root for $f_Q$, and the last condition only at individual size
tests. As throughout, comparison of powers allows additive $o(\tau)$.

At targets let $k_*\le d_T<2k_*$ be common. In each target there is a
class of $r_*$ good components of sizes comparable to $U$, each with
at least $V_f$ units of useful fine volume. A unit represents
$(H/\psi)^d$ positions on a fine grid of spacing $\psi$ inside the
incident cells of the component on mesh $H$. A useful position gives
a gain meeting both tests, including $\widehat s$, or a final answer. It suffices to have common dyadic
guesses within constant factors. Put $D^z=r_*U$, $D^\nu=r_*V_f$.
Let $q_0\ge1$ cover the fixed cost of $O(1+a_T/D^z)$ raw seeds and
any preliminary enumeration at a terminal. We require
\begin{equation}\label{ic:terminal}
 x+\max\{\log_D(q_0/k_*),0,-\nu\}\le B-\tau,\qquad
 x+\zeta-z\le u-\ell-\tau ,
\end{equation}
the latter only when seeds require individual size tests.

We claim that outside the exceptional visits there is a plan of cap
$\asymp D^{u-\tau/4}$ with conditional probability $L^{-O(1)}$ of
success. Thus if a comparable part of $\Lambda$ visits in an interval
of width $D^s$ has these opportunities, with gains at least
$D^s/L^{O(1)}$, \eqref{ic:count} is violated. Target paths and weights
are used only to analyze a plan specified by a fixed number of guesses.

\paragraph{Construction of the plan.}
Use $W=D^{B-\tau/2-u}$, $W_+=D^{-\ell-\tau}$ and $\gamma=D^{x-u}$.
Start below the root with cumulative probability $P=1$. Each child
inherits the last $P$ of its parent. In a nonempty box try dyadic $k$
from the largest at most $a_Q$ down to one, except that a terminal tries
only $k_*$ and is skipped if this is impossible. Before each test
continue with probability $P'/P$, where
\[
 P'=\min\{P,W k^2/a_Q,W_+k/D^\zeta,\gamma\}.
\]
Omit the third entry without an individual size test and the fourth
except at the terminal. Discard the branch on failure and use $P=P'$
on continuation. Take $\lceil C_1 L a_Q/k\rceil$ fresh uniform raw draws
with replacement. On each active draw perform the size test if needed,
then, if still eligible, allow
\[
 R_k=1+\left\lceil\sqrt{a_Q W/P}\right\rceil
\]
fresh verification steps plus $\lceil q_0\rceil$ at a terminal.
A definitive rejection fails the draw. Count a good or unresolved
draw as a survivor, requiring the full fresh allowance on an unresolved
draw. Pass upon $\lceil C_1 L/2\rceil$ survivors, skip the remaining
tests and start the children or the terminal search. A pass is never
revoked. If no test passes, discard this branch.

At a passing terminal do the fixed preliminary work and draw
$\lceil C_2 a_T/D^z\rceil$ independent raw seeds, skipping boxes where
the guessed class cannot fit. At active seeds apply the size test if
needed. Explore the raw component up to the guessed size limit $O(U)$,
discarding oversize explorations. On a completed component of the
guessed size take $\lceil C_3 U/V_f\rceil$ independent fine samples.
A slot is a pair consisting of a coarse vertex $v$ in the component
and an offset in $\{-k_0,\ldots,2k_0-1\}^d$ in fine units, where
$k_0=H/\psi$. Sample uniformly from all such pairs. Fix one containing
domain cell for each fine position and, in that cell, the first
active coarse corner in a fixed order. If there is no active corner, the position has no owner. Otherwise
call the chosen corner its owner. Count
a slot only if its position lies in the prescribed region and its
owner is $v$, even when another corner belongs to the same component.
All other slots are misses. This test uses only the coarse level
and boundedly many corner values. During follow-up, advance
verification by one fresh step per unit of work,
stopping that seed on rejection. Check actual moves regardless of a
provisional decision. Use a single global cap, without a quota on
provisional hits in a box. The constants $C_1,C_2,C_3$ are large
and fixed.

\paragraph{Survival.}
Fix the target gain as in Section~\ref{i:common}. For the survival calculation ignore the cap and continue the probe virtually after its first hit, drawing the remaining coins as if no answer had been accepted. Use the same random draws and the same cache up to the first hit in both executions. If the virtual probe reaches a useful position before exceeding the cap, the actual probe has already returned a terminal answer or a move of gain at least $\widehat s$, or reaches that very position. Thus an early stop can only shorten the prefix needed to witness the same event. We account separately for the loss due to truncation below. Preassign raw lists to all candidate density
tests. Except with probability $D^{-c_2}$ for any chosen fixed $c_2$,
every list has at least the threshold number of good draws if $k\le d_Q$
and fewer if $k>4d_Q$, by binomial tails with $C_1$ large and a
polynomial union bound. Condition on such lists, leaving the seeds
and continuation coins fresh. On a target path no test uses $k<d_Q/2$
because a pass occurs by the first $k\le d_Q$ if the coins continue.
The criteria \eqref{ic:density} and the terminal masses imply that
$P\ge L^{-O(1)}\sigma_Q/\Lambda$ through each pass on that path.
Indeed each entry in the minimum has this bound, and ancestor masses
are no smaller.

Let $I_Q$ be the indicator that a fixed target path survives through the current test at $Q$, and $P_Q$ its cumulative continuation probability. Follow $M_Q=I_Q/P_Q$, starting at one, setting the ratio to zero upon failure and freezing it at a target pass. This is a martingale even though other
branches affect the cache. The denominator update is predictable and
the continuation probability is its ratio to the old denominator.
For two targets the product of their ratios is a martingale after the
last common node $Q$, since no subsequent coin updates both. At that
node the common factor, also for the diagonal, satisfies
\[
 \E[I_Q/P_Q^2]=\E[M_Q/P_Q]\le
 L^{O(1)}(\Lambda/\sigma_Q)\E M_Q
 = L^{O(1)}\Lambda/\sigma_Q,
\]
using the probability bound on surviving paths.
All lists and reciprocal probabilities are bounded for fixed $D$.
With $\pi_T=\omega_T/\sum\omega_T$, let $\pi(Q)$ be the sum below $Q$.
The weighted sum of the final ratios has mean one. Its second moment
from pairs diverging at one depth is at most
\[
 L^{O(1)}\sum_{Q:\pi(Q)>0}\pi(Q)^2\Lambda/\sigma_Q\le L^{O(1)}
\]
since $\pi(Q)\le L^{O(1)}\sigma_Q/\Lambda$. Summing over depths
and applying Cauchy--Schwarz gives a surviving target with probability
$L^{-O(1)}$. On reaching the first such terminal its independent seeds
hit the class with constant probability. A hit cannot be rejected and
its fine slots have useful fraction $\gtrsim V_f/U$. This proves the
uncapped success bound.

\paragraph{Cost.}
Now use the original unconditioned lists. Stop at completion, the cap
$Q_*= \lceil D^{u-\tau/4}\rceil$ up to dyadic rounding, or when actual
charges exceed $Q_*/L^{C_0/2}$, whichever comes first. The last stop
is for analysis only. Charged steps in this prefix cost
$O(1+Q_*/L^{C_0/2})$. At any candidate test with initiation indicator
$I$ after its coin, $\E[I/P]\le1$ by the preceding martingale argument,
since earlier passes and stops can only delete contributions. Given a
parent pass with parameter $P_0$ the conditional bound is $1/P_0$.
At initiation the expected good and enlarged draw counts are bounded
by $O(Ld_Q/k)$ and $O(Ld_Q^+/k)$ since the list can be drawn then.
As $P R_k\le 2P+\sqrt{P a_QW}\le3W k$ and $PD^\zeta\le W_+k$
where required, good verification and preliminary work on the
larger set cost $\widetilde O(Wd_J+W_+d_J^+)$ in expectation,
summing disjoint counts at each depth. The terminal increment is
accounted for separately.

After a pass in $Q$ with parameter $P$, the conditional expected raw
cost at any immediate child $Q'$ and test $j$ is bounded up to logarithms by
\[
 \min\{1,Wj^2/(a_{Q'}P)\}\,a_{Q'}/j
 \le \sqrt{a_QW/P}.
\]
At the root this is bounded by $Wd_J$ by \eqref{ic:density}.
At passes with $k\le4d_Q$ it costs $\widetilde O(Wd_Q)$ in expectation
per candidate by the bound on $P R_k$. If $k>4d_Q$, except for a
current list error, at least one unresolved survivor destined for
rejection has used $R_k$ fresh charged steps. These pay for the
conditional bound on immediate children. They are distinct at
different passes. This argument uses only the current list, so the
child bound remains conditional on the available information.
The probability of any list error times the total cap is negligible.

At terminal depth $P\le\gamma$. The extra verification allowance
on good hits costs $\widetilde O(\gamma q_0 d_J/k_*)$, also sufficient
for the fixed cost on passes with $k_*\le4d_T$, since there are at
most $4d_J/k_*$ such boxes. Other passes have already paid $q_0$
in fresh charges except on a list error. At the seed stage the expected
number of good hits given initiation is $O(d_T/D^z)$. The cost on
each is $O(U+U/V_f)$, with $U\le D^z$ and $U/V_f=D^{z-\nu}$.
Each unit of follow-up on a seed eventually rejected has a corresponding
fresh charge. Hence the remaining expected good and preliminary costs
are bounded by
\[
 \widetilde O\big(\gamma d_J\max\{1,D^{-\nu}\}
             +\gamma d_J^+D^{\zeta-z}\big)
\]
with the last term omitted without individual seed tests. Combining
\eqref{ic:density} and \eqref{ic:terminal}, the stopped expected cost is
$\widetilde O(D^{u-\tau/2+o(\tau)}+1+Q_*/L^{C_0/2})$.
Choose $C_0$ large relative to the fixed logarithmic exponents in
survival and cost. Markov's inequality and the nonexceptional source
bound make both early stops negligible compared with the uncapped
success probability. To see why the charge bound applies, couple the virtual and actual executions up to the first qualifying hit or the first truncation, whichever comes first. Any truncation that removes a success occurs on this common prefix. Its verification charges are actual charges at the source. This proves the criterion.

\paragraph{A fixed cost at the last tested box.}\label{ic:fixedcap}
There is a version of the criterion in which a pass at $T$ initiates a search of known total cap $Q_{\rm cap}\ge1$. For example, one may try all the children of $T$ when their number is bounded. Keep the target weights, the common dyadic count $k_*$ at $T$, the conditions in \eqref{ic:density} through $T$, and the assumptions on the verification accounts. Require that the capped search, on reaching a target, succeeds with probability at least $L^{-O(1)}$ conditionally on the preceding history. Its trials use fresh coins after any necessary preparation. Include in $Q_{\rm cap}$ all work after the pass, including preliminary inspections, on every guess. No seed or component-class hypothesis is needed after this pass. Replace \eqref{ic:terminal} by
\[
 x+\log_D(Q_{\rm cap}/k_*)\le B-\tau .
\]
Here $x$ and $k_*$ refer to the last \emph{tested} boxes. If a child carries the target and its mass differs from that of the parent by at most a fixed logarithmic factor, sum the selected child weights at the parent. Disjointness and the mass bounds give the same target hypotheses there, after grouping the parent counts. Trying all children includes the matched one unless an earlier trial already produced an acceptable answer.

To prove this version, put $q_0=\lceil Q_{\rm cap}\rceil$ in the extra verification allowance at $T$ and replace the seed stage by the capped search. The survival calculation through the first target pass is unchanged. Conditional success at that pass gives the required inverse logarithmic probability. In the stopped cost calculation $P\le\gamma=D^{x-u}$. The expected extra work on good draws and the cost of searches at passes with $k_*\le4d_T$ together are bounded by
\[
 \widetilde O(\gamma q_0d_J/k_*)
   =\widetilde O\bigl(D^{u+x-B}q_0/k_*\bigr)
   \le \widetilde O\bigl(D^{u-\tau+o(\tau)}\bigr).
\]
Indeed $\sum_T d_T\le d_J$ and at most $4d_J/k_*$ boxes meet this count condition. At every other pass, except on a list error, a survivor destined for rejection has already used at least $q_0$ fresh charged steps. Charge the fixed search there to those distinct steps. All costs before the terminal increment have the previous bounds. There are no further per-seed costs, so the terms $0$ and $-\nu$ inside the maximum in \eqref{ic:terminal} do not enter this calculation. The same two truncations finish the proof. The argument also holds in a different base, with the target mass, cap and slack measured in that base and the same $L$ in every logarithmic loss.

For one known box, omit all density tests and thinning coins and run
the seed stage directly. With $m^+=\log_D d_Q^+$ its price, up to
fixed logarithms, is
\begin{equation}\label{ic:single}
 D^{\max\{0,A-z,m+(-\nu)_+,m^++\zeta-z\}},
\end{equation}
omitting the last entry without individual size tests and adding any
fixed preliminary work. This follows by the same stopped calculation
with $\gamma=1$ and a sufficiently large logarithmic cap multiplier,
giving constant success probability. If the source gives a seed of
the desired component, exploration and fine tests alone cost
$O(U\max\{1,1/V_f\})$.

\subsubsection{Local estimates on a failed trajectory}
\label{ic:local}
Apply the equal-block argument of Lemma~\ref{i3:five} to $D^w$ visits,
with $L$ in place of the logarithm there and the window bound
\eqref{ic:short} in place of its mass estimate.
Here $w$ is bounded below by a positive constant times a scale power
$V$ with $\delta=o(V)$, justified uniformly below. By \eqref{ic:short}
the equal blocks in that selection have span at least one. We obtain
earlier and later groups, each of comparable mass in an interval of
width at most $2D^\xi$, with
\begin{equation}\label{ic:pair}
 \xi\ge w/g-o(\tau).
\end{equation}
From each earlier source a point within distance $D^\xi/L^2$ of any
later source and at most $D^\xi/L^2$ above its value gives an accepted
gain of at least $D^\xi$. The two intervening strings of drops provide
the margin in \eqref{ic:move}.

\paragraph{Individual components.}
Put $H^2=D^V$, $\Gcell=hV$. Consider a packet of mass $D^u$ up to fixed
logarithms in a window of width $O(D^s)$. For a source padded in its
side-$D^t$ box, let $z_i$ be the size power of its active component
on mesh $H$ at a common available level. Use the spatial inset if
present. The screening rule keeps the entire component through a
retained source, as shown below. Put
\[
 j=\min\{u-(s-t)_+,j_{\max}\},\qquad
 j_{\max}=\begin{cases}0.66V&d=4,\\ 0.84V&d=5.\end{cases}
\]
Except for any prescribed inverse logarithmic fraction of the packet,
simultaneously at the relevant depths,
\begin{equation}\label{ic:individual}
 z_i\ge\min\{j,\beta(j-\delta)-\Gcell\}-o(\tau).
\end{equation}
Indeed subtract a sufficiently large fixed multiple of $\log_D L$
on the right. Any violation with positive threshold permits
\eqref{ic:localprice} with $M$ rounded up from the true size. Then
$\log_D D_{\rm loc}\le(j-\delta)/p+O(\log_D L)<V$ with a fixed margin on
scale $V$, by the caps. Here $V\le1$ and $t\ge 0.5001V$ up to a
dyadic step, so the mesh, induction and padding conditions hold.
The price power is at most
$\max\{z_i,(z_i+\Gcell)/\beta+\delta\}+O(\log_D L)$,
smaller than $j$ by as many fixed logarithmic factors as needed.
Cover the packet window by $\widetilde O(D^{(s-t)_+})$ gain windows of
width comparable to $D^t/L^7$ and apply \eqref{ic:count}. This gives
the assertion including the sum over depths and guesses. The source
chooses its box, so there is no factor for their number. On a fresh
pair made in a comparable subcollection of mass power $w$, use
$u=w$, $s=\xi$ on its later group. In particular for $\xi\le t$
we may take $j=w$ if below the cap.

\paragraph{Volumes on two grids.}
In a padded side-$D^t$ box at a common level, take a collection of mass
power $w$ and a pair as above. Take a nested finer mesh with
$\psi^2\asymp\min(D^\xi,H^2)/L^8$, a heaviest later bin of width
$\psi^2/10$ and level three to five fine squares above that bin.
The common coarse bin gives $D^\xi\lesssim H^2$, so this restriction
costs a fixed power of $L$. The levels differ by at least $2H^2$.
Use the central selections of Section~\ref{i:common} at radii
$\asymp D^t/L^7$ and $\asymp\min(D^t,D^\xi)/L^{10}$, respectively.
Only polylogarithmically many central choices are needed, by the
side and travel bounds. The radii dominate their respective
meshes since $t\ge 0.5001V$ and $\xi\gtrsim V$. The fine graph in
the box of side eight fine radii about its center and its containing
coarse cells fit inside the coarse box by padding. All its active
vertices are acceptable from the earlier group. Each active fine
component maps to a single coarse component by interpolation and
index adjacency. At domain faces use cells in $\Omega$.

Group carrying coarse components by dyadic size and number of distinct
associated useful fine vertices. Keep a class of comparable visit mass,
with total size $D^z$ and total useful fine volume $D^\nu$ in coarse
units. Summing the shared surface counts \eqref{ic:surf}, first over
the coarse and then over the fine components, gives
\begin{equation}\label{ic:aggregate}
 z\ge w+\min(0,ct-\Gcell),\qquad
 \nu\ge w+\min(ct,h\xi)-\Gcell .
\end{equation}
Indeed the fine count is multiplied by $(\psi/H)^d$, and
$\min\{h\xi,c\min(t,\xi)\}=\min\{h\xi,ct\}$. The same inequalities
hold on any further comparable carrying class. They also hold for
witnesses of mass power $w$ in a terminal box selected from a pair
at a larger root, using the root separation instead of $\xi$. Only
the later visits enter these surface counts.

An earlier uniform fine draw in the box has reciprocal hit probability
$\widetilde O(D^{dt-\Gcell-\nu})$, so \eqref{ic:count} implies
$dt\ge2w+\min(ct,h\xi)$ and hence
\begin{equation}\label{ic:width}
 t\ge\beta_o w/d .
\end{equation}
The other branch $t\ge2w/(d-c)$ is stronger. In these boxes the raw
count power is $A=dt-\Gcell+o(\tau)$, allowing ambient lattice misses.
If $A-z<w$ and, when needed, $m^++\zeta-z<w$ with slack dominating
$\log_D L$, then \eqref{ic:single} and \eqref{ic:count} imply
\begin{equation}\label{ic:lower-m}
 m\ge\min\{w,2w+\min(ct,h\xi)-\Gcell\}.
\end{equation}
The earlier visits must be nonexceptional for this use. For visits
in one known component its size power replaces $m$ with neither
seed condition. A set of useful targets exhibited after the run
certifies a conditional probability at the earlier history for the
fixed objective without conditioning the plan on future visits.

\subsubsection{Selecting a root and a terminal}\label{ic:states}

\paragraph{Initialization.}
Select a pair from the $n$ visits with separation $D^{1-\lambda}$.
By \eqref{ic:short}, $0\le\lambda\le1-(p+\delta)/g+o(\tau)$.
Take $H^2\asymp D^{1-\lambda}/L^{12}$ and a common later bin.
Choose one finite shift padding at least half this mass by the side
divided by $L^3$ at every dyadic level down to unit side. This uses
the $O(L)$-level averaging argument of Section~\ref{i:common}.
Keep this shift throughout. A heaviest box of side comparable to
$D^{1-\lambda}/L^{12}$ retains comparable mass by travel.
This is the first top box. Put
\begin{equation}\label{ic:initial}
 V=1-\lambda+o(\tau),\quad \Gcell=hV,\quad N_0=p+\delta+o(\tau),
 \quad \theta=\theta_0-\lambda-\delta,\quad
 \ell=\max\{10\tau,h\lambda-2\delta\}.
\end{equation}
Here $V$ is the actual log mesh square and $N_0$ the log top mass.
All active sites there are useful from the earlier group.
A uniform sample on the entire region has denominator $O(D^{h+2p-\Gcell})$.
Thus by \eqref{ic:count} the active count power is at most
$h+2p-\Gcell-(p+\delta)+o(\tau)\le N_0+\ell+o(\tau)$.
Initially all active vertices are good.

\paragraph{State and paths.}
A state uses a top box, one mesh and level, a measure of visits in a
common bin and the parameters $V,\Gcell,N_0,\theta,\ell$. The enlarged count
power at the top is at most $N_0+\ell+o(\tau)$. Visits used for paths are
on components permanently retained by all older screens. For a subbox
use its side, mass, good and enlarged count powers $t,w,m,m^+$,
respectively. Down to a bottom side in $[D^{0.5001V},2D^{0.5001V})$
we retain a comparable measure on paths with
\begin{equation}\label{ic:paths}
 t\le w+\theta,\qquad m\le m^+\le w+\ell,\qquad
 \sigma_Q\ge L^{-C_4}\sigma_{\operatorname{par}(Q)}
 \quad\text{below the top}.
\end{equation}
Also \eqref{ic:individual} holds with $j=\min\{t-\theta,j_{\max}\}$.
For the initial state use the window $D^{1-\lambda}$ in the individual
test and the travel bound $O(1+D^{1-\lambda-t})$ on occupied boxes.
Delete boxes with mass below the resulting lower average times
$L^{-C_4}$, children of too small relative mass, and boxes with
enlarged count per visit above the top allowance by $L^{C_4}$.
Disjointness at each depth and bounded branching make the total loss
arbitrarily small with fixed large $C_4$. Keep the original measure
for all numerical tests. The update below reestablishes these
properties before the next path selection.

Define
\begin{equation}\label{ic:potential}
 \begin{gathered}
 \kappa=\frac{\Gcell-d\theta-(d-3)\ell}{d-2}-4\tau,\qquad
 \mathcal R=\rho_{\rm pot} \ell-\Gcell+(\beta-1)\kappa,\\
 \rho_{\rm pot}=-1\ \ (d=4),\qquad \rho_{\rm pot}=(\beta-4)/3\ \ (d=5).
 \end{gathered}
\end{equation}
Here $\rho_{\rm pot}$ is a dimension-dependent coefficient. We maintain
\begin{equation}\label{ic:invariant}
 \mathcal R\ge5\delta,\qquad \ell\ge9\tau,\qquad
 \theta\ge(1-g)V,\qquad N_0>\kappa+\ell,\qquad
 \Gcell-hN_0/g<N_0-\ell .
\end{equation}
The last two inequalities have fixed positive margins on scale $V$.
From \eqref{ic:initial} the initial potential is, up to $o(\tau)$,
\[
 \begin{cases}
  2\lambda-\ell+(\beta-1)(\lambda+2\delta-\ell/2-4\tau),& d=4,\\
  5\lambda/2+\rho_{\rm pot} \ell+(\beta-1)(5\lambda/6+5\delta/3-2\ell/3-4\tau),&d=5 .
 \end{cases}
\]
For $\ell=h\lambda-2\delta$ the $\lambda$ coefficient cancels. The expressions reduce to
\[
 -2\rho_{\rm pot}\delta+(\beta-1)(3\delta-4\tau).
\]
For $\ell=10\tau$ the minimum over $\lambda\ge0$ occurs at zero and equals
\[
 10\rho_{\rm pot}\tau+(\beta-1)
 \left(\frac{d\delta-10(d-3)\tau}{d-2}-4\tau\right).
\]
Both are greater than $5\delta$ since $\tau=10^{-5}\delta$. The bound on $\theta$ follows from the actual
mass in \eqref{ic:pair}. Initially $\kappa+\ell$ is at most
$K+2\lambda+o(1)$ or $K+5\lambda/3+o(1)$, respectively, both below $p$.
Also $\Gcell+\ell\le h+o(1)<(1+h/g)p$.

In dimension five additionally maintain $\ell\le 0.275V$, true initially
since $h(g/p-1)<0.275$. Substitution in \eqref{ic:potential} yields
\begin{equation}\label{ic:ranges}
 \begin{array}{c|cc}
  d&\text{range of }\kappa &\text{upper bound on }\theta\\ \hline
 4 & KV\le\kappa<0.659V & \theta_0 V\\
 5 & 0.640V<KV-0.0696\ell\le\kappa<0.823V&\theta_0 V-0.358\ell .
 \end{array}
\end{equation}
Indeed $\kappa\ge KV+(5\delta-\rho_{\rm pot} \ell)/(\beta-1)$ and
$\rho_{\rm pot}/(\beta-1)<0.0696$ in dimension five. For the upper endpoint use
$\theta\ge(1-g)V$. The following decimal comparisons can all be made
with
\[
 0.5615528<K_4<0.5615529,\qquad 0.6594065<K_5<0.6594066,
 \qquad \beta=1+h/K,\quad p=(\beta-3)/2,
\]
where $K_d$ denotes the corresponding value of $K$.

\paragraph{Crossing.}
Ascend each retained path from the bottom to the first box of mass at
least $D^\kappa$, the ordinary terminal. The bottom is excluded by
\eqref{ic:width} even on a subcollection of threshold mass, and
\eqref{ic:paths} gives $w=\kappa+o(\tau)$ there. Continue to the first
box $J$ with $f_J\ge Y(w)$, where
\[
 A=dt-\Gcell,\qquad f=A+w-2m,\qquad Y(w)=\max\{\kappa,w-\ell-\tau\}.
\]
Use the top if there is no crossing. We show below, before using any
pair in $J$, that the ordinary terminal has $f<\kappa$. Set
$u=\log_D\sigma_J$, $B=2u-m_J$. At a crossing
\[
 B\ge u-\ell,\qquad
 2B=3u+f_J-A_J\ge 2\kappa-(d-3)(u-\kappa-\ell)+4(d-2)\tau .
\]
Use the first inequality for $u-\kappa-\ell\ge\tau$, the second otherwise.
At a default top use \eqref{ic:invariant}. This gives
\begin{equation}\label{ic:pathcost}
 B\ge Y(u)+\tau,\qquad f_Q\le Y(u)\le B-\tau
\end{equation}
down to the ordinary terminal, including $J$ itself by one dyadic
step, the child ratio and $d_J\ge d_{\rm child}$.
Group paths by the two depths and choose a root retaining comparable
mass, by disjointness. Take a pair there on the selected paths of mass
power $u$, writing $s$ for the separation power. Thus $s\ge u/g$ to
the working precision. The earlier group knows $J$. We distinguish an
ordinary case $\Gcell-hs\le B-\tau$ and a compressed case $\Gcell-hs>B-\tau$.

\subsubsection{The ordinary case}\label{ic:ordinary}

The local estimates below are on paths with a comparable part of
the box mass available as witnesses. This can be imposed at all depths
by deleting boxes with fraction below a sufficiently small inverse
power of $L$ and summing the losses over depths. After a new selection
of comparable mass one can repeat this deletion. The earlier groups
are outside the exceptional visits for the incoming key. The only
additional size test occurs in dimension five. Section~\ref{ic:checks}
proves, using only incoming data, that where needed
$z_i\ge\zeta+\ell+0.001V$ on the paths, so the extra conditions in
\eqref{ic:single}, \eqref{ic:density} and \eqref{ic:terminal} hold
for classes containing a carrying component. Indeed
$m^++\zeta-z\le w-0.001V$ by \eqref{ic:paths} and
$w+\zeta-m\le u-\ell-0.001V$ since $m\ge z_i$.
For all local tests take a fresh pair within the indicated witnesses.
This may be done before choosing the pair in $J$.

\paragraph{Four dimensions.}
At $w=\kappa$, set $e=w+\theta-t\ge0$ up to $o(\tau)$. Then
\[
 A=2w-\ell-8\tau-4e,\qquad
 \eta_0=3w+2\theta-\Gcell\ge 0.219w,\qquad \beta(w-\delta)-\Gcell\ge w.
\]
Indeed $(\beta-1)w\ge \Gcell+\ell+5\delta$ and
$\eta_0=2w-(\Gcell+\ell)/2-4\tau$. Any class of components carrying
comparable visit mass has total size power
\begin{equation}\label{ic:fourcarry}
 z\ge w-(\beta-1)e,\qquad A-z\le w-\ell-8\tau-(5-\beta)e .
\end{equation}
To prove this, group by size and by visit mass per component, retaining
comparable mass. If the count power is $r$, each has size power
$z-r$ for this subclass and carries mass power $w-r$.
By \eqref{ic:individual} with $j=t-\theta$,
$z-r\ge w-\beta e$, sufficient when $r\ge e$.
Otherwise select a pair in one component (here $e<w$ with a fixed
margin on scale $V$ by \eqref{ic:ranges} and the bottom side).
For $\xi\le t$ use $j=w-r$ to get $z\ge w-(\beta-1)r$.
For $\xi>t$ the source is in the same component and
\eqref{ic:lower-m} gives
\[
 z\ge\min\{w,2w-r+2t-\Gcell\}
   =\min\{w,w+\eta_0-r-2e\}\ge w-3e.
\]
This proves \eqref{ic:fourcarry} since $\beta-1>3$.

The seed condition now holds in a fresh comparison in the box.
Use $j=w$ if $\xi\le t$ and \eqref{ic:lower-m} otherwise. This gives
\[
 m\ge\max\{w-(2e-\eta_0)_+,0.85w\}.
\]
For the second term use $ct\ge c\beta_o w/4>2w/g$ and
$\beta_o-2/K>0.85$. Hence
$f\le w-\ell-8\tau-4e+2(2e-\eta_0)_+<\kappa$.
For the actual witnesses of a tree search we also need $A-z\le m$.
Through $e=0.13w$ this follows from \eqref{ic:fourcarry}, since
$(\beta-3)0.13w<\eta_0$. For larger $e$ use \eqref{ic:aggregate}:
\[
 A-z\le\max\{w-4e,1.5t-w\}
       \le\max\{w-4e,1.086w-1.5e\}.
\]
Through $0.16w$ this is bounded by $\min\{w,w+\eta_0-2e\}$, and
thereafter by $0.85w$. Also $w+ct>\Gcell$ by $(1+c\beta_o/4)K>2$.

\paragraph{Five dimensions.}
For $\kappa\le w\le\kappa+\ell/2$ one has
$w\le (\Gcell-5\theta-\ell/2)/3\le 0.834V$, below the individual cap.
Set $e=w+\theta-t$ and $\Delta_w=(\Gcell-(\beta-1)w+\beta\delta)_+$.
By \eqref{ic:invariant},
$\Delta_w\le(\rho_{\rm pot} \ell-(\beta-1)(w-\kappa))_+$.
Thus
\[
 \begin{aligned}
 A&=2w+3(w-\kappa)-2\ell-12\tau-5e,\qquad
 z_i\ge w-\Delta_w-\beta e,\\
 A-z_i-w&\le3(w-\kappa)-2\ell-12\tau+\Delta_w-(5-\beta)e<0
 \end{aligned}
\]
since $\rho_{\rm pot}<0.264$. In a fresh pair use $j=w$ for $\xi\le t$
and \eqref{ic:lower-m} with $\min(3t,h\xi)\ge ht$ otherwise. Then
\[
 \begin{aligned}
 m&\ge\min\{w-\Delta_w,2w+ht-\Gcell\},\\
 f&\le\max\{\kappa+4(w-\kappa)-2\ell-12\tau+2\Delta_w,\Gcell-3w\}<\kappa .
 \end{aligned}
\]
The first entry is bounded by checking both endpoints by convexity.
The second uses $4\kappa>\Gcell$. The default top is also above this mass
range. Consequently
\begin{equation}\label{ic:root5}
 u\ge\kappa+\ell/2\qquad(d=5).
\end{equation}

At $w=\kappa$ take a fresh pair of actual witnesses and write
$a'=(\xi-t)_+$. By both individual tests we can retain a comparable
part of its later group with
\begin{equation}\label{ic:both}
 z_i\ge w-\Delta_w-\beta\min(e,a').
\end{equation}
We claim $A-z_i\le m$. For $m\ge w-\Delta_w$ this follows from
the expression for $A$ and $\Delta_w\le\rho_{\rm pot} \ell$. Otherwise $\xi>t$
and \eqref{ic:lower-m} gives the alternatives $2w+h(t+a')-\Gcell$
and $2w+3t-\Gcell$. For the former
\[
 A-z_i-m\le ht-3w+\Delta_w+\beta\min(e,a')-ha'
 \le -2w+\Gcell/2-\ell+\Delta_w-(5-\beta)e<0 .
\]
For the latter $A-z_i-m\le2(t-w)-z_i$. This suffices for $t\le w$.
For $t>w$ it is at most $-w+\Delta_w+\beta\theta<0$ by
\eqref{ic:ranges}.

\paragraph{Pricing the ordinary search.}
Now use the pair in $J$, assuming $\Gcell-hs\le B-\tau$. Take its common
later fine bin at $\psi^2\asymp D^s/L^8$, and terminal boxes retaining
comparable witness mass. At $x=w=\kappa$ keep classes as in
\eqref{ic:aggregate}, using the preceding restrictions before summing
their volumes. The seed cost has power at most $m$ by $A-z\le m$.
Consequently
\[
 x+\max\{\log_D(q_0/k_*),0,-\nu\}\le\max\{x,\Gcell-ct,\Gcell-hs\}.
\]
This is sufficient by \eqref{ic:pathcost} if $w+ct\ge \Gcell$.

The remaining case is $d=5$ and $w+3t<\Gcell$. Here
$t<(\Gcell-w)/3\le0.620V$, $t<w<s$ and $A<2t-w<w-0.03V$
since $4w-\Gcell>0.060V$. The entire $H$-grid in the terminal can be
inspected at cost power $A$, and all active sites have the same
preceding status as a retained source when a preceding screen exists
(Section~\ref{ic:checks}). Keep the $H$-components above the lower
threshold in \eqref{ic:both} with logarithmic slack, guessing that
threshold dyadically. Count active $\psi$-vertices in the inset by
$20H$ from the partition faces assigned to these components. Let
$n_\psi$ denote their count power. This test keeps whole fine
components by index adjacency. It preserves the witnesses just selected.
We have
\[
 n_\psi\ge\min\{w,\beta_o w-hs,2w+3t-hs\}.
\]
For $3t\ge hs$ use the surface estimate on mesh $\psi$. Otherwise the
same estimate gives carrying size power at least $w+3t-hs$, so the
fine seed price power is at most $2t-w<w$. Apply \eqref{ic:lower-m}
on this restricted mesh with a fresh pair of witnesses. The $H$-grid
enumeration is affordable and the sources are padded from the inset.
This proves the bound.

All counted sites are useful to the earlier root group since $t<s$
with a fixed margin on scale $V$. Group the retained $H$-components by
size and assigned fine volume. A class supplying comparable count has
$z$ at least the threshold in \eqref{ic:both} and $\nu=n_\psi+hs-\Gcell$
up to logarithms. In the actual tree use the ordinary $H$-seed plan
on this class, without enumerating the $H$-grid. The price is now
bounded in \eqref{ic:terminal} by
\[
 \max\{w,\Gcell-hs,\Gcell-(\beta_o-1)w,\Gcell-w-3t\}\le B-\tau,
\]
using $\beta_o w>\Gcell$, $2w+3t>\Gcell$ by \eqref{ic:width} and
\eqref{ic:ranges}. No individual preliminary test is needed at this side.

Finally group terminals by dyadic good count $k_*$, class multiplicity,
component size and volume per component. A heaviest group retains a
comparable total mass since the number of tuples is polynomial in $L$.
Use this mass as the witness weights, even when the useful class was
selected by fine count. Equations \eqref{ic:density} and
\eqref{ic:terminal} now hold. The search criterion contradicts
\eqref{ic:count} on the earlier group in $J$. This excludes every
ordinary root.

\subsubsection{A compressed packet}\label{ic:compressed}
Suppose $\Gcell-hs>B-\tau$. The default top would be ordinary by
\eqref{ic:invariant}, so $f_J\ge\kappa$. For its side power $t_J$,
\[
 dt_J=\Gcell+3u+f_J-2B,\qquad d(t_J-s)\ge4\kappa-\Gcell-2\tau>0
\]
with fixed relative margin. Apply \eqref{ic:individual} to the later
packet in $J$ with $j=u$, since $u/g\le s\le V-B/h+O(\tau)$
puts $u$ below the cap. In dimension four $(\beta-1)u-\Gcell\ge \ell+5\delta$.
In dimension five use \eqref{ic:root5} to bound this expression below
by $5\delta-\rho_{\rm pot} \ell+(\beta-1)\ell/2$. Thus $m_J\ge u$ and
\begin{equation}\label{ic:compress}
 \kappa+\tau\le B\le u,\qquad u/g\le s\le V-B/h+O(\tau).
\end{equation}
Retain the same root and earlier group. Put
\[
 \theta_c=s-u,\qquad x=B-c_*V,\qquad
 c_*=\begin{cases}0.015&d=4,\\ 0.028&d=5.\end{cases}
\]
Use the first box $T$ of mass at least $D^x$ on ascent as the new
terminal. The bounds below and \eqref{ic:width} exclude the bottom.
Its mass power is $x$ by the child ratio. Retain paths on which the
later packet contributes a comparable fraction at every relevant
depth. For $t\le s$ at most $\widetilde O(D^{s-t})$ boxes meet this
packet by travel. Deleting boxes of small mass as in \eqref{ic:paths}
gives $t\le w+\theta_c$ there. For $t>s$ only polylogarithmically many
boxes meet it, so $w=u$ to logarithmic accuracy on retained paths.
Such boxes precede the ordinary terminal on descent. Hence
\eqref{ic:pathcost} needs supplementing only for $x\le w\le\kappa$
when $x<\kappa$. At the new terminal in either order,
\begin{equation}\label{ic:tbound}
 t\le x+s-u\le s-c_* V .
\end{equation}
Apply \eqref{ic:individual} jointly to the packet before choosing
particular terminals, with $j=t-\theta_c$ in the new range and at $T$.

For the next calculations change the base from $D$ to $D^V$.
Thus $D^z=(D^V)^{z/V}$ and the reserves $\delta,\tau$ become
$\delta/V,\tau/V$. In these units fixed strict
margins absorb $O(\delta/V)=o(1)$. In dimension four, $\Gcell=2$,
$0.677<s<0.72$, $\theta_c\le1-1.5K$ and $x\ge K-0.015>0.5465$.
Since $ct<\Gcell$, \eqref{ic:aggregate} gives
$A-z\le1.5t-w\le 0.5w+1.5\theta_c<w$. Thus
$m\ge\min\{w,\beta_o w-\Gcell\}$ by \eqref{ic:lower-m} and
$ct\ge c\beta_o w/4>2w/g$. We obtain
\[
 f\le\max\{3u+4\theta_c-\Gcell,(5-2\beta_o)x+4\theta_c+\Gcell\}<0.55<B
\]
using $4s-u-\Gcell\le2-2B-u$ and the bounds on $x,\theta_c$.
At the terminal, \eqref{ic:individual} gives
\[
 A-z_i\le\max\{3x+4\theta_c-\Gcell,(4-\beta)t+\beta\theta_c\}
 <0.387,\qquad m_T>0.407 .
\]
Use $x\le u-0.015$ in the first term and
$t\ge\beta_o(K-0.015)/4$ in the second.

In dimension five, $\Gcell=2.5$, $u\ge K+0.4304\ell$ by \eqref{ic:root5}.
Then $(1+h/g)K+(0.4304h/g-0.0696)\ell\le h+o(1)$.
Consequently
\begin{equation}\label{ic:numerical}
 \begin{gathered}
 \ell<0.180,\quad B\ge K-0.0696\ell>0.64685,\quad
 x\ge K-0.0696\ell-0.028>0.61885,\\
 0.663<s<0.742,\qquad \theta_c\le1-1.4K-0.4025\ell .
 \end{gathered}
\end{equation}
By the packet test,
\[
 A-z_i\le\max\{4w+5\theta_c-\Gcell,(5-\beta)w+5\theta_c\}
 \le\max\{\Gcell-u-2B,5-\beta u-2B\}<0.523.
\]
The last upper bounds decrease with $\ell$ on inserting the lower bounds
for $u,B$. Thus the seed price fits. In a fresh pair use $j=w$ if
$\xi\le t$ and \eqref{ic:lower-m} otherwise, giving
$m\ge\min\{w-\Delta_w,2w+ht-\Gcell\}$ as before. Hence
\[
 f\le\max\{0.523,(6-2\beta)x+5\theta_c+\Gcell,\Gcell-3x\}+o(1)<B-0.003.
\]
Indeed the middle term is below $0.623$ by \eqref{ic:numerical} and
$B-(\Gcell-3x)=4B-\Gcell-0.084>0.003$. At $T$ retain comparable witnesses
satisfying \eqref{ic:both} with $w=x$, $e=x+\theta_c-t$. Then
$A-z_i\le m_T$. For $m_T\ge x$ this follows from the seed bound.
For $m_T\ge\beta(x-\delta/V)-\Gcell$ in these normalized units, the
difference $A-z_i-m_T$ is at most
\[
 \max\{(4-\beta)x+5\theta_c,(5-2\beta)x+5\theta_c+\Gcell\}
 +o(1)<-0.009
\]
by \eqref{ic:numerical}, with the maximum of the substituted bounds
at $\ell=0$. In the remaining case $\xi>t$ and the alternative
$2x+h(t+a')-\Gcell$ gives
\[
 A-z_i-m_T\le -x/2+2.5\theta_c+\Delta_x-(5-\beta)e<-0.017
\]
since $\Delta_x\le(\beta-1)(0.028+0.0696\ell)+o(1)$. For $2x+3t-\Gcell$
use $A-z_i-m_T\le2(t-x)-z_i$, nonpositive for $t\le x$ and bounded
by $-x+\Delta_x+\beta\theta_c<0$ otherwise.

These computations establish \eqref{ic:density} down to the new
terminal. Returning to the original powers, we have on the chosen
witness components
\begin{equation}\label{ic:seed}
 A-z_i\le m_T+o(\tau),\qquad
 A-z_i\le \begin{cases}0.387V&d=4,\\ 0.523V&d=5.\end{cases}
\end{equation}

\subsubsection{Passing to a finer grid}\label{ic:transfer}

Take $\psi^2\asymp D^s/L^8$ on a nested grid, a common later bin
of width $\psi^2/10$ and the corresponding fine level, at least
$2H^2$ below the coarse one. This bin selection can precede the local
witness tests in the preceding subsection. Keep a common terminal
depth with comparable witness mass. In each such $T$ take the screened
active $H$-components on the full box. Use for the next graph the
part of $T$ inset by $20H$ from its partition faces. Use the same
choice of containing cell and owner as in Section~\ref{ic:tree},
including at shared faces. Every active fine vertex there has such
an owner by interpolation.
The coarse index distance for adjacent fine sites is at most
$6\psi/H+2\le5$, so the assignment keeps or removes whole fine
components. Every counted fine vertex is useful from the earlier
group in $J$ by \eqref{ic:tbound} and the value margin of the pair.

For each eligible component $C$ write $b_C=|C|$, let $v_C$ be the
count of active fine vertices assigned to $C$ times $(\psi/H)^d$,
and put $p_C=v_C/b_C$. With $m_T$ the screened count power, set
\begin{equation}\label{ic:cut}
 Z=\begin{cases}
 (A-B+0.002V)_+,&m_T\ge x-0.001V,\\
 (A-m_T-c_*V+0.002V)_+,&m_T<x-0.001V,
 \end{cases}
 \qquad S_0=2^{\lceil Z\log_2 D\rceil}.
\end{equation}
By \eqref{ic:seed}, every carrying component selected above has at
least $S_0$ vertices, including the case $S_0=1$.

\paragraph{Excluding excessive fine volume.}
Group all components with $v_C>0$ by dyadic $b_C,v_C$, including
components carrying no witnesses. We can retain a comparable measure
on terminals such that every class there satisfies
\begin{equation}\label{ic:noexcess}
 \sum_C b_C\ge S_0\quad\Longrightarrow\quad
 \log_D\sum_C v_C<-c_*V+\tau .
\end{equation}
Indeed, if a comparable measure sees a violation, select one violating
class per terminal and pigeonhole by dyadic $k_*$, class multiplicity,
size and volume. In the notation of \eqref{ic:terminal} we have
$\nu\ge-c_*V+\tau$ and $A-z\le m_T+c_*V-0.001V$ by either line of
\eqref{ic:cut}. Thus with $x=B-c_*V$ the seed cost and fine volume
meet that criterion. In a component $C$ there are $b_C(3k_0)^d$
slots. Each assigned active fine vertex occurs in exactly one
counted slot, since its offset from its owner is at most $k_0$
in each coordinate. Thus the probability of such a hit is
\[
 \frac{k_0^d v_C}{b_C(3k_0)^d}=\frac{p_C}{3^d}.
\]
A calibration draw checks both ownership and activity at the
specified fine level. An earlier search checks ownership and the
actual gain and distance. It need not know the later fine level.

Since the violating class may carry no witnesses, the preliminary
size test cannot always be charged to its individual size. Where
needed in dimension five, enumerate the preceding mesh in and within
one mesh length of $T$, including an incident layer. Decide the
preliminary size status from each relevant active site by exploring
up to that cutoff, allowing exploration outside $T$. This only determines
the preliminary answers. Full verification remains deferred.
Let $V_1$ be the preceding mesh-square power and $r=V_1/V$. As shown
in Section~\ref{ic:checks}, this test costs $O(D^{0.166V_1})$ per site
and is needed only if $t/V\ge r/2-0.0005$. Thus the fixed enumeration
price has power
\[
 P_0=0.166V_1+(5t-2.5V_1)_++o(\tau).
\]
In units $V=1$ one has $r\ge1/0.742$, $t\le 0.714$,
$\theta_c\le 0.078$ and $P_0\le5t-2.334r+0.0025+o(1)$.
Subtract $m_T\ge\min\{t-\theta_c,\beta(t-\theta_c)-2.5\}-o(1)$
from the packet test. The two resulting upper bounds are at most
\[
 4(0.714)+0.078-2.334/0.742+0.0025,\qquad
 (5-\beta)(0.714)+\beta(0.078)+2.5-2.334/0.742+0.0025
\]
up to vanishing errors, both below $-0.10$. Thus the cost can be
included in $q_0$ with fixed margin, even for irrelevant terminals
using this cutoff. No individual seed tests remain.
The criterion of Section~\ref{ic:tree} now contradicts
\eqref{ic:count}. This proves \eqref{ic:noexcess} using only the
incoming screen.

\paragraph{Screen for the next state.}
Retain all components of size at least $S_0$ permanently. For
$m_T<x-0.001V$ reject every smaller component by size alone, with
no preliminary tests. Otherwise put $\zeta'=0$ for $d=4$ and
$\zeta'=0.166V$ for $d=5$, and set
$S_1=\min\{S_0,2^{\lceil\zeta'\log_2D\rceil}\}$.
Reject sizes below $S_1$ immediately. This is the preliminary test.
For $S_1\le b_C<S_0$ put
\[
 p_{\rm cut}=(S_0\,2^{\lceil c_*V\log_2D\rceil})^{-1}.
\]
Draw $\lceil C_5 L/p_{\rm cut}\rceil$ independent uniform slots, rejecting
when the fraction of slots with an active fine vertex assigned to
the sampled coarse vertex exceeds $2p_{\rm cut}/3^d$.
Use the calibration tape for the key and the completed component.
With probability $1-o(1)$ simultaneously, rejection by this test
implies $p_C>p_{\rm cut}$ and retention implies $p_C\le4p_{\rm cut}$, by binomial
tails and a polynomial union bound over individual keys and components.
Only the slots actually used are queried.

The new good sites are active fine vertices assigned to retained
components. Include additionally in the enlarged count those assigned
to immediate rejections with $p_C\le p_{\rm cut}$. This last distinction is
analytical only. For the smaller-$m_T$ branch the two counts agree.
By \eqref{ic:noexcess} the total normalized fine volume from classes
of size sum at least $S_0$ is at most $D^{-c_*V+\tau+o(\tau)}$.
The remaining classes have combined size at most $D^{Z+o(\tau)}$.
There each contributing component has $p_C\le4p_{\rm cut}$ in the larger-$m_T$
branch, and none contributes in the other branch. Consequently
\begin{equation}\label{ic:newcount}
 d^+_{T,\mathrm{new}}\le D^{\Gcell-hs-c_*V+3\tau}.
\end{equation}
In the larger-$m_T$ branch division of the first volume bound by $p_{\rm cut}$
also gives $\sum_{p_C>p_{\rm cut}} b_C\le D^{Z+2\tau}$, including the
smaller classes by their size sum.

Charge rejections outside the enlarged count to the current key
restricted to eligible components. The smaller-$m_T$ branch costs
$O(D^{m_T})$ in total by caching. Otherwise the charge is bounded by
\[
 O\big(D^{Z+2\tau}+ L D^{2Z+c_*V-\zeta'+2\tau}\big).
\]
Indeed each rejected sample test costs $O(LD^{Z+c_*V})$ on a component
of size at least $D^{\zeta'}$ when that test is present. For $Z=0$
there are no rejections on this branch. For $Z>0$ we are still in the branch $m_T\ge x-0.001V$, where $Z=A-B+0.002V$. In this branch
\eqref{ic:compress} and \eqref{ic:tbound} give
\[
 Z\le \Gcell-du+(d-3)B-dc_*V+0.002V+O(\tau).
\]
Using $B\le u$ and $u\ge KV$ to working accuracy yields
\[
 2Z+c_*V-x\le [d-7K-(2d-2)c_*+0.004]V+o(V).
\]
More precisely, substituting the lower bounds on $K$ from the ranges above gives coefficients below $-0.01686$ and $0.16416$, respectively. In the second case subtracting $0.166$ leaves less than $-0.00184$.
Also $Z\le \Gcell-3KV-dc_*V+0.002V+o(V)<x-0.01V$.
In either branch the total charge is therefore at most
\begin{equation}\label{ic:charge}
 D^{x-0.0005V}.
\end{equation}

\subsubsection{Information needed to implement the searches}
\label{ic:checks}

We verify the geometric and preliminary checks used above. For a
transition considered here the incoming states have already been
constructed. None of the following justifications of a search use
the outgoing count that the search is intended to prove.

\paragraph{Insets and preliminary tests.}
By \eqref{ic:width} the side power of the next top is at least
$\beta_o x/d-o(\tau)$, greater than $0.60V$ in dimension four and
$0.55V$ in dimension five. Its upper bound is $s-c_*V+o(\tau)$ by
\eqref{ic:tbound}. Thus the inset by $20H$ is negligible compared
with source padding. At the following transition the next box is
again smaller by a fixed power, since
$(0.72-0.015)0.72<0.60$ and $(0.742-0.028)0.742<0.55$. The initial top has
side power $V+o(\tau)$. Padding at a common visit now puts each new
top, with a halo of twenty preceding mesh lengths, within the preceding
top's permitted interior. In particular the inset is respected by
all matched local cuts, fine associations and central selections.
Physical faces impose no padding. Components on the finer graph
map into single preceding components by the index estimate, even
along edges of an exploration beyond a smaller search box.

Only in dimension five can there be a preliminary size test on entry
from the larger-$m_T$ branch. Write $H_1^2=D^{V_1}$ for the preceding
grid and $\zeta=0.166V_1$. For side below $H_1/8$, any two active
positions project to preceding corners at sup distance at most
$(2+1/8)H_1$. All therefore have the same preceding component.
Test through the first level below this side, inclusive. Any passed
box there has a survivor that cleared the size test, which certifies
its descendants, even away from target paths. At a smaller root or
single box the matched source provides the certificate.

Where the individual test is required on target paths we have
$t/V\ge r/2-0.0005$ with $r=V_1/V$ including the one dyadic step.
Then
\begin{equation}\label{ic:tiny}
 z_i\ge\zeta+\ell+0.001V .
\end{equation}
Indeed normalize temporarily to $V=1$. The incoming compressed
bounds give $1/0.742\le r\le1/0.663$ up to vanishing errors.
By \eqref{ic:ranges}, $j=t-\theta$ in \eqref{ic:individual} is at
least $j_0=r/2-0.0005-\theta_0+0.358\ell$ before small errors, and the
cap $0.84$ exceeds $j_0$. Both $j_0$ and $\beta j_0-2.5$ exceed
$0.166r+\ell+0.002$ for $\ell\le0.275$. The minimum differences are at the
smallest $r$ and respectively $\ell=0.275$ and $\ell=0$, since the
coefficients of $\ell$ in the differences are $-0.642$ and
$0.358\beta-1>0$. For the first difference use
$0.334/0.742-0.0005-\theta_0-0.642(0.275)>0.168$.
For the second, $(4p+1)^2=21$ gives $p>0.895643923$. The factor of
$\beta$ in the next expression is positive. Substituting this lower
endpoint for $p$ in both $\beta=3+2p$ and $\theta_0=1-p$ gives
\[
 (\beta/2-0.166)/0.742-\beta(0.0005+\theta_0)-2.5>0.0025>0.002 .
\]
This proves \eqref{ic:tiny} using the original path tests, which
persist when one also selects a fresh pair or a compressed packet.

\paragraph{Older restrictions.}
Suppose at least two transitions have occurred and write $V_0,V_1,V$
for the grandparent, preceding and current grid powers, with $\Gcell_i=hV_i$.
The incoming bound \eqref{ic:newcount} implies
$m\le \Gcell_1-\Gcell-c_*V_1+O(\tau)$. Hence for $t\ge 0.498V_0$,
\[
 f-w\ge dt+\Gcell-2\Gcell_1+2c_*V_1-O(\tau)>0.04V_0.
\]
Indeed use $V_1/V_0\le0.742$ and $V/V_1\ge b_1$ with
$b_1=0.677$ or $0.663$, so
$0.498d-(d-hb_1-2c_*)0.742>0.04$. The ordinary terminal and
the dimension-five tests through mass power $\kappa+\ell/2$
have side powers at most $0.834V+o(V)<0.46V_0$, by
\eqref{ic:potential} and $\theta\ge(1-g)V$.
The first crossing threshold is at most the mass power on ascent
from the terminal. Thus the root has side power below $0.499V_0$,
allowing one dyadic step. This uses only the incoming count.
Above this range the raw individual and surface tests do not use
any membership decision.

In such a root all active sites project to the same grandparent
component as the source. The total displacement per point in the
two projections is at most $H_1+D^{V_0/2}$ in sup norm. Including
the current corner at the source, the resulting grandparent indices
are within six since the root side is $o(D^{V_0/2})$. The level gaps
and insets justify both projections. If a preceding exploration
extends outside the root, each of its edges still maps to adjacent
or identical grandparent vertices. Its assigned fine samples also
have the same association. The source's grandparent was retained.
Repeating the argument along associations gives every older
restriction. The same reasoning applies to local checks below this
side threshold. Thus only the immediately preceding verification
key is ever executed by a matched search.

\paragraph{Number of keys.}
A key specifies the current top, partition, two meshes and levels,
branch, integer cutoffs and dyadic calibration parameter. The graph
on the preceding mesh is raw within this top, since any older inset
is redundant there. A source specifies each containing box at a
guessed depth. The levels are within a bounded number of steps of the
source value on the matched visits at the corresponding scales.
Fine levels used only to analyze a hit need no guess. All counts,
mesh ratios, coefficients and reciprocal probabilities have fixed
polynomial ranges, and the plans use a fixed number of dyadic
parameters. Use conservative constant-factor rounding in probability
and price guesses. Thus there are $L^{O(1)}$ plans at a source and
$D^{O(1)}$ individual keys on the region, conditional on initialization.
No ancestor list is supplied to the plans. A mismatched plan can
abort on inconsistent geometry and otherwise uses the same caps
and actual output checks.

For accounting, the history of earlier keys may specify the subset
of eligible components to which \eqref{ic:charge} applies. There are
at most $D^{O(L)}$ such histories, since the grids strictly refine
through $O(L)$ depths. Every charged rejection in a matched search
belongs to this subset by the geometric argument. All operations on
the subset by any plan share the same cache for that key. These are
precisely the hypotheses of the exceptional visit bound in
Section~\ref{ic:tree}.

\subsubsection{Iteration and termination}\label{ic:update}

\paragraph{Choosing the new measure.}
In the compressed case we have disjoint terminals at one depth obeying
\eqref{ic:noexcess}, with sets of permanently retained witnesses of
combined mass at least $D^u/L^{C_6}$ for fixed $C_6$.
Each terminal had original mass between $D^x$ and $L^{C_4}D^x$
by the first crossing of the literal threshold and the child ratio.
In particular there are at most $D^{u-x}$ terminals.

Apply \eqref{ic:individual} on the new grid to the joint packet in
the window of width $O(D^s)$ \emph{before} choosing one terminal.
At each finer side $D^t\le D^s$ there are $\widetilde O(D^{s-t})$
boxes meeting it by travel. Remove witnesses in boxes with fewer
than $D^{t+u-s-\tau}$ such witnesses, losing at most
$\widetilde O(D^{u-\tau})$ per depth. The individual test can cost
an arbitrarily small inverse logarithmic fraction of the original
packet over all these depths. Thus one can take a terminal with
at least $D^x/L^{C_7}$ witnesses, at least half of which survive
these exclusions. Indeed the smaller terminals cost at most
$D^u/L^{C_7}$ in total and those losing over half cost at most twice
the total exclusions. Choose $C_7>C_6+2$.

Use the witness set in this terminal as the new measure. Among
the survivors delete the exceptional visits for its incoming account,
at most $\widetilde O(D^{x-0.0005V})$ by \eqref{ic:charge}, and apply
the child and enlarged-count exclusions of \eqref{ic:paths}. All
tests use the measure before these deletions. The new parameters are
\begin{equation}\label{ic:updateformula}
 \begin{gathered}
 V'=s+o(\tau),\quad \Gcell'=hV',\quad N_0'=x+o(\tau)=B-c_*V+o(\tau),\\
 \theta'=s-u+\tau,\qquad \ell'=\Gcell-B-hs+10\tau .
 \end{gathered}
\end{equation}
Indeed the joint exclusions give $t\le w+\theta'$ and
\eqref{ic:individual} with $j=t-\theta'$ up to the cap.
By \eqref{ic:newcount}, $m^+_{\mathrm{top,new}}\le N_0'+\ell'-7\tau+o(\tau)$.
There is no product of logarithmic losses across states. Each $u$
and $B$ uses actual mass and count in its current root, and the literal
threshold is reset each time. Relative to the current measure there
are only a fixed number of selections, each losing at most a fixed
power of $L$ including sums over depths.

\paragraph{Invariants.}
Compression gives $\ell'\ge9\tau$ and $s\ge u/g-o(\tau)$ gives
$\theta'\ge(1-g)V'$ to working accuracy. Substitution gives
\[
 N_0'-\kappa'-\ell'=
 \begin{cases}
  3B/2-\Gcell/2+2(s-u)-0.015V+O(\tau),&d=4,\\
  (4B-\Gcell+5(s-u))/3-0.028V+O(\tau),&d=5 .
 \end{cases}
\]
The first exceeds $0.05V$ by $1.5K-1+2K(1/g-1)-0.015>0.05$.
The second exceeds $0.007V$ by
$(4(0.64685)-2.5+5K(1/g-1))/3-0.028>0.007$.
The remaining strict comparison reduces up to $O(\tau)$ to
$\Gcell-B<(1+h/g)(B-c_*V)$, with margin above $0.25V$ by $B\ge KV$
or $B>0.64685V$, respectively. For dimension five use
$B\ge KV-0.0696\ell$ and $s\ge(KV+0.4304\ell)/g$ up to vanishing errors.
The coefficient of $\ell$ in the resulting upper bound on $\Gcell-B-hs$
is negative, so
\[
 \ell'/V'\le \frac{h-(1+h/g)K}{K/g}+o(1)<0.275.
\]

Finally $(\beta-2)(\beta+d-3)=d(\beta-1)$ by $2p^2+p=h$.
Expanding \eqref{ic:potential} with \eqref{ic:updateformula}
cancels the coefficient of $s$, giving
\[
 \mathcal R'=c_{\rm pot,d}\big((\beta-2)u+B-\Gcell\big)+E_0,\qquad
 c_{\rm pot,4}=(\beta+1)/2,\quad c_{\rm pot,5}=(\beta+2)/3,\quad |E_0|\le100\tau .
\]
Indeed, the coefficient of $\tau$ in the error before the $o(\tau)$ measurement terms is
\[
 10\rho_{\rm pot}-(\beta-1)\left(4+\frac{d+10(d-3)}{d-2}\right),
\]
whose absolute value is less than $50$ in both dimensions. The remaining
measurement terms are $o(\tau)$. In dimension four $u,B\ge\kappa$ give a
parenthesis at least $\mathcal R+\ell$ to working accuracy. In dimension
five \eqref{ic:root5} gives at least
$\mathcal R+((\beta-2)/2-\rho_{\rm pot})\ell$. In each dimension $c_{\rm pot,d}>2$. Thus
\[
 \mathcal R'\ge1.5\mathcal R,\qquad V'\le 0.742V
\]
by $\mathcal R\ge5\delta$ and \eqref{ic:slack}.

\paragraph{Uniformity and conclusion.}
The invariant ranges imply $\mathcal R\le C V$ for fixed $C$.
After $j$ valid changes $5\delta(1.5)^j\le C V_j$ and
$V_j\le(0.742)^j V_{\rm initial}$. For bounded $j$ the scales have
a fixed positive lower bound since $V_{\rm initial}\ge p/g-o(1)$
and the ratios are bounded below. For unbounded $j$ the first inequality
gives $\delta/V_j\to0$. This also applies at a putative first failure
of a relative comparison, using the preceding state and the lower
bound on the new ratio. Hence all fixed margins apply uniformly and
$D^{\Omega(V_j)}$ dominates every fixed power of $L$.
An ordinary root was impossible, while compression would require a
new state indefinitely, contradicting the two bounds on $V_j$ for
fixed positive $\delta$. The failed trajectories required by
\eqref{ic:slack} cannot exist. A fixed $b_{\rm log}$ therefore suffices for all
large $D$. The cost bound in Section~\ref{ic:trials} and a sufficiently
large $\Gamma$ on the bounded base range prove
Proposition~\ref{ic:volume}.\hfill$\square$

\paragraph{Transfer to the unit cube.}
Take $N=X=1/\eps$, $F(z)=N^2 f(z/N)$ and $D=N^{d/(h+2p)}$.
The single cell $C_N$ has volume $D^{h+2p}$, side at least $\sqrt D$
and empty relative boundary. The physical residual is $N$ times
the original residual. Each query uses a single original query.
Use the verification and restart rule in Section~\ref{sec:lowup}. The probability of reaching attempt $j$ is at most $2^{1-j}$, and its fresh cost has the unconditional one-run expectation. The deterministic fallback is invoked with probability at most $(eX)^{-4}$. This gives success on every run at expected cost
$\widetilde O(D^p)=\widetilde O(X^{\sigma_d})$.

\paragraph{Implementation with exact values.}
In the preceding searches in dimensions four and five each use of a
gradient for a step can preserve monotonicity even at very short steps.
For the current objective $G$ with gradient Lipschitz constant at most
two, take one-sided feasible differences $b_j$ of length
$\lambda=1/(128\sqrt d)$ in its own physical cube. These approximate
the partials within $\lambda$. Use
$\widehat g_j=\operatorname{sign}(b_j)(|b_j|-\lambda)_+$.
Each nonzero component agrees in sign with the corresponding partial
and is no larger in magnitude. Thus
$\|\widehat g-\nabla G(x)\|\le1/64$ and for
$z=\Pi_{C_N}(x-\widehat g/4)$ coordinatewise projection gives
\[
 \ip{\nabla G(x)}{x-z}\ge\ip{\widehat g}{x-z}\ge4\|x-z\|^2 .
\]
Every segment has the same descent guarantee as with exact gradients.
Test for termination by $\|z-x\|\le1/16$, which certifies residual
at most $6/16+1/64$ by \eqref{i3:step}. Check first exits also on
these short segments. The transferred certificates remain valid by
the penalty and dilation bounds. All other tests are on exact values,
or can use these certificates in place of residual evaluations,
omitting optional residual tests. Each value of a modified objective
is evaluated exactly from one original value. With the value-only
fallback of Section~\ref{sec:values} the cube rates therefore persist.

\subsection{Search on a large domain. Finding a small region}\label{iw:graph}

The volume bound on its own would charge for the entire search domain. The next tests either find a useful fine point from an earlier visit or build a substantially smaller region for the later visits. We give the underlying graph arguments because the graph itself costs queries to discover.

Use the trials of Section~\ref{i:common} and the maximizing interval of Section~\ref{i:preliminary}. A source is offered all the tests described below, using the same dyadic guesses as before. The algorithm checks for a qualifying drop or an admissible answer using only the current query record. The future visits in a box, their mass and the probability of hitting a useful site enter only the analysis. The powers here and in both prescribed-decrease proofs below are to base $E$, its width, and allow $o(1)$ errors. All cost comparisons used to exclude visits have fixed positive slack. Write
\[
 p_0=\alpha_d,\quad h=d/2,\quad c=(d+1)/2,\quad
 \beta=2+h/p_0,\quad K=h/(\beta-1).
\]
Here $p$ is the prescribed-decrease exponent in the current
dimension. All volume calls still use $p_0$. In particular, $p$ and $p_0$ are distinct. A terminal has side, mass and active coarse count powers $t,x,m$ and coarse cell volume power $\Gcell$. Put
\[
 A=dt-\Gcell,\qquad \kappa_0=A-m,\qquad D_1=\Gcell-hV,\qquad r=(1-1/d)D_1.
\]
Here $\kappa_0$ is the walk horizon exponent. We keep $\kappa$ for the mass threshold of \eqref{ic:potential}. The walk charge exponent $\walkrho$ is distinct from the coefficient $\rho_{\rm pot}$ of \eqref{ic:potential} and the stationarity residual $\rho_F$. The squared fine spacing has power $V$. We always shrink the finer spacing by the logarithmic factors of the paired search, ensuring a nested mesh $\psi\mid H$, $6\psi<H$, even at equal limiting powers. Here $H$ is the coarse spacing. The levels at the two resolutions are separated by at least $2H^2$, and all active fine sites under consideration are useful to the earlier sources. In these applications $\Gcell/d<t<V$. Use the graph on active coarse vertices with the six-index adjacency rule. For each fine position in the union of domain $H$-cells inset by $20H$ from partition faces, fix a containing cell in that union. The first active corner of the cell owns its positions. Ownerless positions are inactive by interpolation. The same convention applies in separate tiles if specified, with no inset at physical or inherited faces. Owners of adjacent active fine points are equal or adjacent. With repetitions suppressed by testing the assignment, each vertex has $N_{\rm slot}=E^{D_1+o(1)}$ slots, padded by misses. At one edge between distinct owners there are $O(E^{r+o(1)})$ pairs to check for fine adjacency, since the incident cells are distinct and only a strip of bounded fine thickness along their intersection can contribute.

\paragraph{The search from an earlier source.}
Let $P$ be a symmetric stochastic transition matrix on the coarse graph,
with expected query cost $E^{o(1)}$ per step uniformly in the current
vertex. Use a dyadic horizon $k$ of power $\kappa_0$ unless otherwise
specified. At each visit test a fresh uniform slot and after a miss
continue with probability $\lambda=1-1/k$ by taking a step of $P$.
For the analysis fix a later common fine level. The target set consists
of \emph{all} fine positions active at that level in the specified insets.
Each gives the required move or a terminal answer from every matched
earlier source. Count padding and slots assigned elsewhere as misses.
Let $b_i$ be the fraction of slots of $i$ in this target set, $u_i$ the
eventual hit probability from $i$, $L_k=I-\lambda P$ and
$W=\sum_i(L_ku)_i$. Then
\[
 u_i=b_i+(1-b_i)\lambda(Pu)_i,\quad
 (L_ku)_i=b_i(1-\lambda(Pu)_i)\ge b_i(1-u_i),\quad
 \sum_i u_i=kW,\quad \ip{u}{L_ku}\le W.
\]
From a uniform raw coarse position, starting the walk only on activity, the hit probability is $kW$ divided by the number of raw positions. The expected cost is at most $E^{o(1)}(1+kE^{m-A})$. Thus $W\ge E^\walkrho$ permits a capped search of price power $m-\walkrho$, by independent repetitions followed by Markov truncation. For a different horizon power $\widehat\kappa$ the price is $\max(A-\widehat\kappa,m)-\walkrho$. Use the same walk, slot and stopping coins until the first hit. In the actual walk test the distance and the guessed target gain $\widehat s$ instead of membership at the unknown fine level. With the matched guess every theoretical hit is either accepted or preceded by an answer satisfying the same target. This gives a lower bound on actual success without changing $b_i,u_i$ or $W$ between earlier sources. The cost estimate can be taken for the full geometric clock, ignoring all hits. The owner and the coarse graph only use the common coarse level. Terminal prices refer to the last count test in \eqref{i:budget}. Stopping that test at the parent of count power $m_{\rm par}$ replaces $x+q-m$ by $x+q-m_{\rm par}$ for a fixed cap of power $q$, since the search can try all children for a constant factor. The retained mass powers of child and parent agree. For a search in a class of components carrying total size of power $z_c$ and useful fine volume of power $\nu$ in coarse units, the coefficient is $x+\max\{A-z_c-m,0,-\nu\}$ by the ordinary component search.

\paragraph{Paying once for many visits.}
A key consists of a partition box specified from the source, the grids, levels, dyadic parameters and a total cap $Q$. Count one offer for each such key at each eligible source before drawing the trial coins. Leave the key dormant for its first $Q$ offers, then run its preparation, with all progress saved. Disable it upon exceeding the cumulative cap. There are only logarithmically many choices to a fixed power at a visit, including the levels specified by offsets from that source. Charge a preparation to the first $Q$ eligible offers for that key. Over all keys this adds at most $nL^{O(1)}$ queries, since each source names at most $L^{O(1)}$ keys. This accounts even for incorrect guesses. Test the geometric and level requirements of the key before registering an offer. The extra logarithmic factor is fixed independently of the induction reserve. For a recursive search with final budget $\Gamma D^pL^{b_{\rm log}}$ use $n=\lceil D^p L^{b_{\rm log}-b_{\rm res}}\rceil$ with fixed $b_{\rm res}$ larger than this exponent plus two. This choice of $b_{\rm res}$ is local to the cost calculation. The power normalization of Section~\ref{i:preliminary} is unchanged. All nonpreparation requests with an induction constant are executed at the reciprocal of their announced price with the actual smaller logarithm included. Thus they contribute $O((1+\Gamma)n)$ in expectation. A preparation costing strictly less than power $x$ is thus available apart from a negligible initial fraction on a matched set of power $x$. In using a bound on the larger packet we first group by depths and numerical guesses. At the fixed depth the terminals are disjoint, and discarding $Q$ offers per matched terminal of comparable mass loses a vanishing fraction if the cap power is strictly below $x$. We apply this convention also to several successive preparations. For a matched key the inequality between the preparation cost and the cap is uniform over the relevant prefixes. A list used in subsequent probes is frozen when preparation ends and uses a separate random tape. A growing region, in contrast, is updated deterministically and is used only through its currently certified wall. Conditional on its preparation, fresh probe coins remain independent.

\paragraph{A growing region on a graph discovered during the run.}
Use the lazy local walk giving each edge the same fixed positive
weight, small enough to leave nonnegative diagonal entries. In the case
$W<E^\walkrho$ the following conditions suffice to exclude the matched
sources.
\begin{equation}\label{iw:prepay}
 \max\{\kappa_0,D_1,r+\kappa_0/2\}+\walkrho<x,\qquad
 \Gcell+\kappa_0+\walkrho<\beta j,\qquad j/p_0<V .
\end{equation}
Here $j$ is the mass power available per gain of order the side up to logarithms. It can be $t-(1-p)$ on the entire maximizing interval, $u-(s-t)_+$ on a packet of mass and span powers $u,s$, or $x-(\xi-t)_+$ on a new pair of span power $\xi$ in this terminal. Only the cost of a fresh call must be below $j$.

\textit{The history of one key.}
The later sources can name both absolute levels by offsets from their
current values. Identify the key by the resulting levels, the meshes,
the box and any subdivision, the insets, the tie rules for cells and
owners, the walk and its horizon, and the preparation parameters and
cap. Offers at different levels always have separate accounts. For fixed
input and key the whole coarse graph, $P$, the slot assignment and the
target set are fixed even where no queries have been made. In
particular $b,u,W$ are the same throughout this history. The earlier
walk still tests the actual gain and distance and needs no fine level.

Before registering an offer, check the prescribed geometry and
padding, nesting, level gap and availability. In particular require
the fine level to be between $3\psi^2$ and $5\psi^2$ above the source
value, and the containing fine cell with its required halo to fit in
the inset relative to the domain. By rounding, this cell has an
active corner. Once the account is live, submit such a corner at
each offer. All submissions, including those generated internally,
use the same rule. Check membership in the inset, activity at this
key's fine level and the fixed assignment to an owner. Only a
previously unrecorded active slot of an uncovered owner $i$ gives an
individual update. Record that slot permanently. Thus at every prefix,
including offers preceding the selected visits, the updates inject
into the target slots of this key. This holds also during the queue
operations described below.

Start with zero vectors $\mu,f$ and an empty cover. For each individual
update add $\eta e_i$ to $\mu$, where
$\eta=1/(32(N_{\rm slot}+k))$, and recompute
\[
 f=\arg\min_{v\ge0}\left(\tfrac12\ip{v}{L_kv}+k^{-1}\mathbf1^\top v-\mu^\top v\right).
\]
Enlarge the cover to contain all $f_i\ge1/2$, adding only vertices with $f_i>1/4$, by the rule below. Write $a=L_k f+k^{-1}\mathbf1-\mu$. Strict convexity and the optimality conditions give $a\ge0$ and $a_i f_i=0$. With primes for an update, $f'\ge f$ follows by testing $L_k(f-f')$ on $(f-f')_+$, using the nonpositive off-diagonals and $a=0$ on its support. Then $a'\le a$ at both positive and zero coordinates of $f'$. Hence
\[
 L_k\Delta=\eta e_i-(a-a'),\quad 0\le\Delta=f'-f\le\eta L_k^{-1}e_i,\quad
 \ip{\Delta}{L_k\Delta}\le\eta^2 k
\]
by the nonnegative inverse with row sums $k$.

\textit{Cumulative cost.}
Fix any prefix of updates, and write $M_{\rm low}$ and $M_{\rm high}$
for the numbers at owners with $u_i<3/4$ and $u_i\ge3/4$, respectively.
The injection just proved and the first-step inequality give
\[
 M_{\rm low}\le N_{\rm slot}\sum_{i:u_i<3/4} b_i
       \le 4N_{\rm slot}\sum_{i:u_i<3/4}(L_ku)_i
       \le 4N_{\rm slot}W .
\]
For $\mathcal E(f)=\ip{f-u}{L_k(f-u)}$ we have
\[
 \mathcal E(f')-\mathcal E(f)
 \le 2\eta(f_i-u_i)+\eta^2k+2\ip{u}{a-a'} .
\]
Indeed the omitted term $-2\ip{f}{a-a'}$ is nonpositive.
The last term in the display telescopes over this prefix to at most
$2k^{-1}\sum_i u_i=2W$, since $a$ starts at $k^{-1}\mathbf1$ and
stays nonnegative. Before each update $f_i<1/2$ since $i$ is
uncovered. As $\eta k\le1/32$, the first two terms together are at
most $-\eta/3$ at a high owner and at most $2\eta$ at a low owner.
Using $\mathcal E(0)\le W$ we obtain
\[
 0\le\mathcal E(f)\le 3W+2\eta M_{\rm low}-(\eta/3)M_{\rm high},
 \qquad \eta M=O(W),\quad M=M_{\rm low}+M_{\rm high}.
\]
This estimate includes every individual update through the prefix,
regardless of the visits subsequently selected as witnesses.

The positive support of $f$ grows and has size at most $k\eta M$.
Indeed the sum of $L_k f$ there is nonnegative, so sum the optimality
equalities on the support. To compute the solution, reveal the
requested vertices and their neighbors, solve with zero exterior,
and reveal the neighbors of each new positive vertex, repeating to
closure. The same comparison shows that each enlargement increases
the solution weakly. An exterior vertex has no request and no
positive neighbor, hence satisfies the optimality inequality. Since
the degree is bounded, these computations together use $O(M+kW)$
vertex queries.

To bound all interfaces simultaneously, let $n$ be a polynomial upper bound on the vertex count. For $k\ge2$, put $y=\Delta/\eta$. Then $L_k y\le e_i$, $\sum_v y_v\le k$. Test against $\log(1+n y)$ coordinatewise. Using symmetry and
$(a-b)(\log a-\log b)\ge(a-b)^2/(a+b)$ gives
\[
 \sum_{\{v,w\}}\frac{(y_v-y_w)^2}{y_v+y_w+2/n}
 \le C\log(1+nk).
\]
Cauchy--Schwarz and bounded degree give $\sum_{\{v,w\}}|\Delta_v-\Delta_w|
\le C\eta\sqrt{k\log(2+nk)}$, also immediate for $k=1$. For any fixed
prefix give edge $\{v,w\}$ the analytical length
$4\sum|\Delta_v-\Delta_w|$, summing over the prefix. Their total
is $\widetilde O(\sqrt{k}W)$ by the bound on $\eta M$. At every stage
up to that prefix any path from $f\ge1/2$ to $f\le1/4$ has analytical
length at least one, by telescoping from $f=0$ and along the path.

For the edge and ball construction put $L_{\rm graph}=2+n+k+N_{\rm slot}$ with $n$
bounding the number of raw coarse positions. Here $\log L_{\rm graph}=O(L(D))$. Initialize each edge
length at $L_{\rm graph}^{-3}$ upon discovery. In the uncovered graph, while
there is a simple path as above of current length less than one,
double the lengths along it. Stop each path at its first sink
$f\le1/4$, so the revealed neighbors suffice. Each doubling adds
less than one to the total current length and uses at least one
unit of analytical length. An edge doubles only $O(\log L_{\rm graph})$ times.
The initial lengths sum to $O(L_{\rm graph}^{-2})$, absorbed as soon as there
is a request, since then $kW\ge u_i\ge1/N_{\rm slot}$ at its owner.

From a remaining source $f\ge1/2$ remove a ball of radius less than
one in the current uncovered graph and add it to the cover. Repeat
until no source remains. Every removed vertex has $f>1/4$. One
can choose a radius cutting at most $O(\log L_{\rm graph})$ times the sum of
lengths of incident edges, including internal edges in that sum.
Indeed take an exponential radius of rate $10\log L_{\rm graph}$ conditioned
to be below one. For an edge of length $b_e$ with closer distance
$a<1$, integrating from $a$ to at most $a+b_e$ bounds its cut
probability by
\[
 10 b_e\log L_{\rm graph}\left(\Pr\{\text{incident}\}
                      +\frac{L_{\rm graph}^{-10}}{1-L_{\rm graph}^{-10}}\right).
\]
The additive errors are absorbed by the incident length, since all
lengths are at most two and any nonisolated source has incident
length at least $L_{\rm graph}^{-3}$. An isolated source costs nothing to cut.
Enumerate distance breakpoints to choose a suitable radius. Each
edge is charged at most once, when its first endpoint is removed.
Hence the total number cut through any prefix is
$\widetilde O(\sqrt{k}W)$.

\textit{Closing the region.}
Include all positions of covered owners without querying their
fine values. At each first cut inspect both endpoints of every
potential fine crossing of that edge and include them. Submit
every uncovered active endpoint even if its partner fails. Include
also the ownerless positions in cells incident or adjacent to the
cells of covered owners, allowing ties on faces. The coarse corners
certify their inactivity. This needs $O(kW)$ coarse tests and adds
$O(N_{\rm slot}kW)$ positions. For every individual update queue
the active position for expansion once. Include and test all its
geometric neighbors in the inset and submit the active ones.
Finish all these operations, including any new cuts, before using
the region. The queue terminates because each individual slot
and each cut is processed at most once on the finite grids.

The cumulative query cost through any prefix, apart from bounded
work per offer, is
\[
 \widetilde O\big((N_{\rm slot}+k+E^{r+o(1)}\sqrt k)W\big).
\]
Indeed individual expansions cost $O(M)$, and a cut has at most
$E^{r+o(1)}$ crossing pairs. These bounds also cover interrupted
work by considering the construction without a cap up to closure.
The first inequality of \eqref{iw:prepay} thus allows a dyadic
cumulative cap strictly below power $x$ and strictly above this
cost. No earlier eligible request can exhaust that cap on the
matched key. The initial dormant offers are removed by the summed
prepayment estimate.

After closure every included active position has all its geometric
neighbors in the inset included. At an uncovered owner this follows
from expansion. At a covered owner each neighbor is covered,
ownerless or across a scanned cut. There are at most
$E^{D_1+\kappa_0+\walkrho+o(1)}$ included positions by the support
and cost bounds, since $r\le D_1$. Keep the complete fine domain
cells in the inset all of whose corners are included. The active
corner submitted at this visit ensures that the source cell is
kept. At a common face with an omitted domain cell in the inset,
even a lower dimensional face, an active corner would force all
corners of the omitted cell to be included. Thus interpolation
gives a wall at least $\psi^2$ above the current source value.
The known union has volume power at most
$\Gcell+\kappa_0+\walkrho$, since $D_1+hV=\Gcell$.

\textit{Using the current union.}
For a terminal of side $R$ take a clip in the maximum norm at scale
$R/L^7$. As in \eqref{ic:localprice}, round outward to mesh faces,
using a side that is a power of two times $\psi$, and slide against
original physical faces when necessary. Keep the full physical
cube if smaller. Require the clip and its incident cells to stay
clear of the partition strips within the domain. This fits by the
padding and $t>\Gcell/d\ge V/2$. Intersect the known union with the
clip, keeping complete cells. Use the quadratic penalty and the
fourfold dilation of \eqref{ic:localprice}. For the dilated volume
$\mathcal V$ choose height $\max(1,\mathcal V^{1/(h+2p_0)})$
rounded up dyadically. Its power is at most
\[
 (\Gcell+\kappa_0+\walkrho)/(h+2p_0)<j/p_0<V .
\]
Thus the grid fits and Proposition~\ref{ic:volume} costs strictly
below power $j$. Test any inherited boundary answer first against
\eqref{i:guard}. The internal wall excludes a remaining relative
boundary answer. A stationary answer on a new physical face gives
the penalty drop, and elsewhere the physical normal cone is
unchanged. No partition or list face supplies an exit by itself.

Use the closed region available at this offer, before drawing the
fresh probe coins. A Markov cap within the slack leaves constant
conditional probability of an answer or a decrease at the fitted
scale. Cover the indicated value window by windows at that gain
scale and apply \eqref{ic:count}. This charges only fresh calls
after the initial offers have been removed. If the entire discovery
cost is strictly below power $j$, one may instead start from the
empty state at a single source, close its queue and include discovery
in the fresh cap. This version needs no dormant offers. Both versions
use the same wall and volume estimates.

\paragraph{A walk on known components.}
Another test is useful when $m<x$. In this paragraph let $n$ be the number of raw positions in the current box. Thus $n=E^{A+o(1)}$, and factors $n^{o(1)}$ are $E^{o(1)}$ even if $E$ is much smaller than $D$. For an undirected bounded-degree graph order the vertices from each vertex in breadth-first order with fixed ties. For each dyadic $b$ up to the first power of two covering the graph size bound $n$, select it with probability $1/(4b)$, staying on the unused probability. Propose a uniform one of the first $b$ ranks and accept the proposal only if the reverse rank is at most $b$. A missing rank gives a stay. This is symmetric and costs $O(\log(2n))$ in expectation per transition. The transition probability between distinct vertices at distance $a$ is at least $1/(16M^2)$, where $M$ is the larger of their two ball sizes at radius $a$.

On each component the oscillation squared of any function is at most $n^{o(1)}$ times its Dirichlet energy for this kernel. To verify this, normalize the energy to one, so each edge difference is bounded by a degree-dependent constant $C$. Let $U(m)$ bound the maximal oscillation in the central twentieth of a ball of cardinality at most $m$ in the original graph, taking $U(0)=0$. Fix $b_0\ge2$ and put $T=C'\log(2n)(U(\lfloor m/b_0\rfloor)+C)$. If two points in this central part of a ball of radius $R$ differ by more than $2T$, each has at least $m/b_0$ vertices within distance $R/10$ differing from its own value by at most $T$. Otherwise take a shortest path to a closest point differing by more than $T$. The starting ball of radius one less than this distance has at most $\lfloor m/b_0\rfloor$ vertices. With $a\ge80$ steps left, advance $\lfloor(a-1)/20\rfloor$ steps, using the ball of radius $a-1$ there, contained in that initial ball. This costs at most $U(\lfloor m/b_0\rfloor)$ per advance and takes $O(\log(2n))$ advances plus at most $80$ single steps, a contradiction for large $C'$. Across the two disjoint sets just obtained both distance balls are in the original ball. Summing the energy across them bounds the original difference by $2T+4b_0$. Iterating with $b_0=2+\exp\sqrt{\log(2n)\log(2\log(2n))}$ gives $U(n)=n^{o(1)}$. A sufficiently large ball has its entire component in the central part.

Use a constant-weight mixture of this walk on full components, its version restricted to tiles of side power $a_0$, and a uniform raw proposal in one's tile, moving only on activity. Use a common padded denominator of power $A_0=da_0-\Gcell$ for the latter. Take $k\ge2$. We claim for $d=4$ that, given a desired cap power $m-\walkrho$ with $\walkrho>0$, the search succeeds or the witnesses are excluded if
\begin{equation}\label{iw:mixed}
\begin{gathered}
 m<x,\qquad A-z_c\le m-\walkrho,\qquad
 \max\{\Gcell/4,0.85x/p_0\}<a_0<t,\qquad x/p_0<V,\\
 x+\min(ca_0,hV)-\Gcell>\walkrho,\qquad r+B_1+\walkrho<x,\\
 \max(\kappa_0,A_0-B_1)+\walkrho<\beta x-\Gcell
\end{gathered}
\end{equation}
for $B_1\ge0$, with the seed bound for each comparable portion. The price allows $o(1)$ errors. Take fine slots inset separately in the tiles. If the charge is large the earlier search applies. For witnesses on full components smaller than $k$, group by size and useful volume. The surface bound summed in the padded tiles gives $\nu\ge x+\min(ca_0,hV)-\Gcell>\walkrho$. Explore hits only up to $k$, then sample slots in matched-size components. The three prices are $A-z_c$, $m-z_c+\kappa_0$ and $m-\nu$, all at most $m-\walkrho$. Indeed raw sampling gives at most power $m-z_c$ active hits in expectation and a matched hit needs at most power $(z_c-\nu)_+$ slot samples.

For the remaining witnesses use $W<E^\walkrho$. A logarithmic multiple of the number of raw sites divided by $k$ independent samples and cached explorations finds all full components of size at least $k$ at cost power $m<x$, with arbitrarily high simultaneous probability. Replace uniform proposals leaving this known union by stays. Its charge is no greater than before. Indeed
\[
 W=\min_{a_i=1\ \text{if }b_i=1}
 \left\{\ip{a}{L_ka}+\sum_{i:b_i<1}\frac{b_i}{1-b_i}(1-a_i)^2\right\}
\]
by the first-step equations at the minimizer $u$. Restriction drops nonnegative terms in the sum and the killed Dirichlet form. Use the restricted walk and probabilities henceforth. Comparing a coordinate of a test function to a minimum absolute value in its full component gives $|a_i|^2\le E^{o(1)}\ip{a}{L_ka}$ by the oscillation estimate and size bound. Hence $(L_k^{-1})_{ii}\le E^{o(1)}$. For the walk killed only by the geometric clock this bounds the mean return count including the starting visit. This count has a geometric tail by the strong Markov property. Thus we can estimate every $u_i$ to $1/16$ simultaneously by independent replications at cost power $m$. Within a replication share a table of fresh slots indexed by vertex and visit number across starting vertices, resetting counters for each start. The known transitions cost no further queries. A table of length $E^{o(1)}$ per vertex suffices by the return bound with an additional logarithmic factor, and logarithmically many independent replications suffice by Hoeffding's inequality. The logarithms for simultaneous events are in the original scale $D$. They cost $E^{o(1)}$.

In tile $Q$ let $h_Q$ count estimates at least $1/2$ and $n_Q^-$ count true probabilities at most $1/4$. Uniform proposals give $\sum h_Q n_Q^-\le E^{A_0+o(1)}W$ by the energy bound. Mark all known vertices in tiles with $h_Q\ge E^{B_1}$, using dyadic rounding. Their count is $O(kW)+E^{A_0-B_1+o(1)}W$. In each remaining tile component mark all vertices if every estimate is at least $5/16$, and otherwise only estimates at least $1/2$. This adds at most $4kW$ marks. A partially marked component has oscillation at least $1/16$ and hence there are at most $E^{o(1)}W$ such components by the tile energy estimate. Each has at most $E^{B_1+o(1)}$ marks. Scan all fine adjacencies across these interfaces and explore the unmarked active fine parts reached, with one cache. At unmarked owners $u_i\le9/16$, hence $\sum b_i=O(W)$ there. The scan and exploration powers are at most $r+B_1+\walkrho$ and $D_1+\walkrho$, both below $x$. For the second inequality, use
$\walkrho<x+\min(ca_0,hV)-\Gcell\le x-D_1$
from \eqref{iw:mixed}.

Retain all active sites at marked owners and the recorded unmarked active sites. Within tile insets this is a union of fine components, with a fixed pointwise membership test. Any comparable omitted mass would give slot sum of power at least $x+\min(ca_0,hV)-\Gcell>\walkrho$ on unmarked owners by the same summed surface estimate. Take the known list of coarse cells incident to marks with a one-fine-cell halo, and incident fine cells of recorded sites, restricted to the insets. It contains the retained stars and its physical volume has power at most $\Gcell+\max(\kappa_0,A_0-B_1)+\walkrho<\beta x$.

\paragraph{Using the list without an artificial exit.}
The next transfer also applies in dimension five. It concerns the information available from a completed list. The procedure uses the list for sampling and membership tests. Admissible boundary answers are still those of the original problem. In particular, reaching a face of the list need not solve that problem.

\begin{lemma}\label{iw:list-transfer}
Fix $d\in\{4,5\}$. Consider a sequence of the decrease problems of
Section~\ref{i:common} with heights $D$, $1<E\le D$, $E\to\infty$
and $\log_E L=o(1)$, where $L=L(D)$. Write $p_0=\alpha_d$,
$\beta=2+h/p_0$ and let $g$ be the exponent of Proposition~\ref{i:weak}.
Powers in the hypotheses are to base $E$. The original region
$\Omega$ has diameter at most $4D^{A_{\rm diam}}$ for fixed $A_{\rm diam}\ge2$,
as in Proposition~\ref{i:weak}.
Use the trials of Sections~\ref{i:common} and~\ref{ic:trials}
with the additional plans below. Consider a failed trajectory on the
simultaneous visit, surface, preparation and verification events.
For this purpose index the static rules by the finite keys of
Section~\ref{ic:tree}. Preparations and calibrations have their own
tapes. Each probe uses fresh coins after the eligible plans have been
specified. Let $\sigma_{\rm w}$ be a submeasure of the counting measure on visits, of mass $E^{x+o(1)}$ with $x>0$. Call its supporting visits witnesses. They lie in a common value bin of width at most $\psi^2/10$, with $\psi^2=E^{V+o(1)}\le D/16$ and $x/p_0<V$. The grids are nested and one common activity level is between $3\psi^2$ and $5\psi^2$ above every witness value. All strict comparisons of limiting powers in the hypotheses have fixed slack.

No such family of witnesses exists under the following conditions.
\begin{enumerate}
\item One common list of distinct $\psi$-cells, with its decisions,
is completed and frozen before the witnesses using it. Its volume
has power at most $\omega<\beta x$. A source can name its key and
sample a cell uniformly from the stored list. The key and all
subsequent plans are available from the current record and the finite
menu, with at most $L^{O(1)}$ offers per visit. In particular the
key specifies the working boxes, inset strips and membership rule
from this menu. If two preparations are needed, the second uses an
independent tape and the pair in item~4 is selected after both finish.
Preparation is charged
by the preceding prepayment rule. Any discarded initial offers have
already been removed from the asserted mass. The information used to name a key includes no future visit. The sampling rule need only be offered for the correct key among the guesses. Unavailable or incomplete keys cannot be used for this purpose.
\item The working boxes are disjoint up to faces, with a fixed assignment on ties. In each box, after removing prescribed strips along artificial faces, a stored decision incorporating all earlier restrictions retains whole active $\psi$-components. It costs $O(1)$ queries to test an active site. Each witness has a retained active corner in a containing cell. The list includes the incident cells of every retained site within the working region. Nested positions can be enumerated without queries. In particular, for a tiled list the relevant graph is the disjoint union of the inset graphs. Its components need not be components of the graph obtained by restoring the deleted edges.
\item Use only complete $\psi$-cells in the inset. At an artificial face of a working box of side $R$, the witness distance is at least $R/L^3$ and $(\iota+10\psi)L^3/R=o(1)$, where $\iota$ is the original strip width ($20H$ for a tiled coarse grid). Physical and inherited faces are unchanged. Neither a list face nor a partition face constitutes a new admissible exit. Use the same padding at every required partition depth, as in the initialization of Section~\ref{ic:states}. The first top can be shortened if necessary with a loss of at most a fixed power of $L$ in mass. For each first local component test, including a concentrated
test on a descendant, and for the next top, require the box and the
cells used by the test to lie in the same working inset. Here is a
sufficient metric test. Let $R_{\rm loc}$ bound the sup distance from
the padded witness to the whole search box before adding the incident
cells. Require
\[
                 R_{\rm loc}+\iota+10\psi<R/L^3 .
\]
The term $10\psi$ covers a six-index step and the incident cells at
either resolution. Include any wider search collar in $R_{\rm loc}$.
Further tops are nested and obey the same condition by containment
or by applying it again at their own padded witnesses. Larger boxes
are used only for pointwise counts and tests on the original region.
\item Put $\Delta_{\rm vol}=\beta x-\omega$ and choose
\[
 0<\eta_0<\min\left\{\frac{x}{p_0},\frac{\Delta_{\rm vol}}h,
                \frac{2\Delta_{\rm vol}}{h+2p_0}\right\}.
\]
The post-preparation measure admits the five-block selection of Section~\ref{i3:blocks} with both groups of mass power $x$ and the stated gain, distance and window bounds. Write $s_{\rm pair}$ for their dyadic separation and $\xi$ for its limiting power. If $\xi\ge x/p_0-\eta_0$, require working boxes of side power $a$ with $\omega<2x+ca$. In these boxes the central surface tests at radius comparable to $\min(R,s_{\rm pair})/L^{10}$ must fit with their incident cells and have radii dominating the mesh of squared spacing comparable to $\min(s_{\rm pair},\psi^2)/L^8$.
\end{enumerate}
\end{lemma}
\begin{proof}
\textit{Choice of the probes.}
For each completed key include the uniform samples and filtered searches below, using the scales, shifts, levels, target gains and caps of Section~\ref{ic:trials}. All choices of scales are dyadic up to the prescribed grid rounding. A source specifies a bounded number of extra parameters and at most $L^{O(1)}$ plans. An inconsistent guess can abort. Count offers and finish each preparation as in the prepayment rule of this section.

Group by depth and dyadic parameters before choosing
a terminal. If the matched boxes $T$ have masses $M_T$ and preparation
caps $Q_T$ with $Q_T/M_T\le E^{-\zeta}$ for fixed $\zeta>0$, the loss
at that depth is at most
\[
 \sum_T Q_T\le E^{-\zeta}\sum_T M_T .
\]
One offer loses at most one unit of mass, and the matched boxes are
disjoint. A fixed number of successive preparations satisfies the same
estimate up to a constant, starting each count after its predecessor is
ready. Fixed powers of $L$ in the grouping are harmless. This estimate
uses the masses \emph{before} restriction to a later pair.

Use separate tapes for preparation, static calibration and fresh
probes. For each possible completed key fix the static decisions
from its data and calibration tapes. Include its earlier restrictions
in the histories of Section~\ref{ic:tree}. There are at most
$D^{O(L)}$ histories, by polynomially many descriptions per key and
$O(L)$ strict refinements. Apply the simultaneous account bound there.
Eligibility at a visit, including completion of the required keys,
is determined before the fresh trial coins are drawn. Thus
\eqref{ic:count} applies with the revealed record in the filtration.
On the resulting event we may select the witnesses and the pair
of item~4 retrospectively. In particular we never condition the
probe coins on occurrence of that pair. The actual probe checks
distance and the guessed gain, as in Section~\ref{par:gain-target}.

The number of visits paying for a key is measured before selecting the two groups. Once the list is frozen, every subsequent eligible visit has the same distribution for the uniform cell draw, regardless of the weight eventually assigned to that visit. Thus the thinning of the measure below never incurs a second preparation fee.

\textit{Large separation.}
Suppose $\xi\ge x/p_0-\eta_0$. Since the groups are in the common bin, $s_{\rm pair}\lesssim\psi^2$ and $\xi\le V$. Take the nested mesh and radii of item~4. A common later bin at this spacing retains an inverse logarithmic fraction. Within each working box the side bound and travel give only $L^{O(1)}$ central choices, as in \eqref{ic:aggregate}. Sum the fine surface counts over the disjoint boxes. Dividing by the price per site and multiplying by the fine cell volume gives useful volume of power at least
\[
 x+\min\{h\xi,c\min(a,\xi)\}=x+\min(ca,h\xi).
\]
The extra $10\psi$ clearance in item~3 absorbs the boundary cells. The level separation and the index bound of Section~\ref{i:common} map a carrying fine component into a retained $\psi$-component. Thus all these useful positions lie in listed cells. Draw a uniform cell and then one of its nested fine sites. Counting a site once per incident cell changes the bound by at most $2^d$. The reciprocal hit probability has power at most
\[
 \omega-x-\min(ca,h\xi)<x,
\]
because
\[
 2x+\min(ca,h\xi)-\omega
 \ge\min\{2x+ca-\omega,\Delta_{\rm vol}-h\eta_0\}>0 .
\]
The earlier group has mass of power $x$ in a window of width $O(s_{\rm pair})$, and each useful hit gives the matched gain. This contradicts the visit estimate.

\textit{Small separation.}
Suppose $\xi<x/p_0-\eta_0$. Write $r_0=x/p_0-\eta_0/2$ and take $\Dana\asymp E^{r_0}$ by dyadic rounding. The identity $\beta=2+h/p_0$ gives
\[
\begin{aligned}
 (h+2p_0)r_0-\omega&=\Delta_{\rm vol}-(h+2p_0)\eta_0/2>0,\\
 x-p_0r_0&=p_0\eta_0/2>0,\qquad
 \min\{r_0-\xi,V-r_0\}>\eta_0/2 .
\end{aligned}
\]
The list therefore has volume at most $(\Dana)^{h+2p_0}$. The later window is narrower than $\Dana$ and $\Dana$ is smaller than $\psi^2$, both by fixed powers. The later mass exceeds $(\Dana)^{p_0}$ by a fixed power. Since $\log_{\Dana}L=o(1)$, take $b'=\sqrt{\log_L \Dana}$, $\delta'=b'\log_{\Dana}L$ and $\tau'=10^{-5}\delta'$. Then $b'\to\infty$, $\delta'=o(1)$ and $\log_{\Dana}L=o(\tau')$. Downweight the later mass uniformly to $(\Dana)^{p_0}L^{b'}$. All visit upper bounds persist. This is an analytical change of measure only. Concretely, multiplying every weight of the later group by the ratio of this target mass to its actual mass multiplies it by a number at most one. Both the key and the conditional law of every offered trial stay fixed.

\textit{Prices on the original problem.}
In the remainder of this proof $\Dana$ is a scale for the analysis.
We check the hypotheses used in the iteration of
Proposition~\ref{ic:volume}. In that iteration set $p=p_0$,
$\delta=\delta'$ and $\tau=\tau'$. Keep $L=L(D)$ for every menu
and every padding factor. In particular $\Dana/\psi^2\le
E^{-\eta_0/3}$ for large $E$.

For dyadic $1\le b\le \Dana/32$ the short-window probe of
Section~\ref{ic:trials} clips the original region at distance $O(b)$
and uses Proposition~\ref{i:weak} at height $8b$. It is an offered
probe since $b\le D/32$. Its price is $b^g L^{O(1)}$ and the original
boundary and penalty tests apply. For $b>\Dana/32$ use the total new mass
$(\Dana)^{p_0+\delta'}\le (\Dana)^g$ for large $E$, since $p_0<g$.
Consequently \eqref{ic:short} holds for the new measure on every
window, with the same fixed logarithmic losses.

At a fitted component test let $b$ now denote its mesh and $M$ the
exploration cap. Explore the raw component inside the permitted
spatial inset, ignoring the membership screen. Use the clipped star,
penalty and dilation in \eqref{ic:localprice}. Its volume after dilation
is at most $CMb^d$. For
\[
 D_{\rm loc}=(CMb^d)^{1/(h+2p_0)}
       \le\min\{\Dana/2,b^2/16\}
\]
the grid and volume hypotheses of the already proved
Proposition~\ref{ic:volume} hold. Internal walls are high by interpolation,
new cut faces yield the penalty drop, and inherited answers transfer.
The price is at most $M+(Mb^d)^{1/\beta}L^{O(1)}$ up to a constant.
In deriving \eqref{ic:individual}, the same caps on $j$ as there give
$\log_{\Dana}D_{\rm loc}\le(j-\delta')/p_0+O(\log_{\Dana} L)$ with
the required margin below the squared mesh power. The fixed logarithmic
costs are absorbed since $\log_{\Dana}L=o(\tau')$. The window-covering
argument therefore gives \eqref{ic:individual} on the joint measure.
Neither probe calls a decrease algorithm on the list. All relevant
prices below the visit budget have dyadic offers.

\textit{Spatial fit on the first mesh.}
For clarity, here are sufficient bounds for item~3 in the two
applications. Since $\Dana\asymp E^{r_0}$, a bounded power $z$
in base $E$ becomes $z/r_0+O(1/\log E)$ in base $\Dana$.
The reserve $\tau'$ is chosen directly in the latter units.
Measure lengths by powers of $\Dana$ on the small-span
branch. Let $V_0$ be the power of the first squared spacing. The
entries bound the ordinary tests, the padded descendant used for a
concentrated test, and the first replacement top, respectively,
up to vanishing errors.
\[
\begin{array}{c|ccc}
d &\text{ordinary}&\text{concentrated}&\text{replacement}\\ \hline
4 &0.829V_0 &0.800V_0 &0.705V_0\\
5 &K+1-p_0 &0.745V_0 &0.714V_0
\end{array}
\]
The first top must accommodate these tests. Its larger parts may
intersect several tiles. For each entry, a strictly larger working
side power and the clearance for $\iota+10\psi$ imply the metric
test, since $\log_{\Dana}L=o(1)$. For a box that already fits, no
replacement by a descendant is needed. The calculations following
this proof and \eqref{iw:mix5} verify these bounds in the respective
dimensions. This table is only a sufficient way to check the geometry.

\textit{Initialization and iteration.}

Select a further pair on this measure as in Section~\ref{ic:states}. Keep the old insets fixed. The shift averaging of Section~\ref{ic:states} costs $O(L^{-3})$ of the mass per depth for a fresh partition, hence $o(1)$ over all depths. Select a shift retaining at least half of the later group with padding at every depth down to unit side. This selection leaves each old clearance unchanged. Write $H_0^2=(\Dana)^{V_0}$ for the first mesh, $V_0=1-\lambda+o(\tau')$. Use only the complete cells specified above. Project each active site to an active $\psi$-corner of a containing cell and use its stored decision. Delete edges across working boxes and exclude the specified strips. Comparing the two levels with the value of the same later witness gives a gap of at least $3\psi^2-5H_0^2>2\psi^2$ for large scales. By the index bound in Section~\ref{i:common}, different choices of a corner and adjacent active sites have the same decision. Witness corners pass. Count only retained sites at this first stage, so good and enlarged counts coincide. The list provides at most $O((\Dana)^{h+2p_0}/H_0^d)$ raw positions, since each listed cell contributes $O((\psi/H_0)^d)$. In detail, write $W_{\rm list}$ for the volume of the listed cells.
Each retained site belongs to a complete listed cell, by projection to
its retained $\psi$-corner and the incident-cell condition. Drawing a
listed cell uniformly and then a uniform nested site in its closure
therefore hits each retained site with probability at least
\[
 \frac{\psi^d}{W_{\rm list}}\frac{1}{(1+\psi/H_0)^d}
 \ge \frac{H_0^d}{2^d W_{\rm list}} .
\]
Shared faces only add chances of a hit. The draw requires no knowledge
of the eventual top or of later meshes. The test at any guessed mesh uses the corresponding nested sites. All retained active sites in the chosen top give useful moves from the earlier group. If their count power exceeded $h+2p_0-hV_0-(p_0+\delta')$ by more than a sufficiently large multiple of $\log_{\Dana}L$, uniform sampling would contradict the visit estimate. This proves the initial count in \eqref{ic:initial}. Shortening the top as in the hypotheses preserves comparable mass and only lowers the side bound in \eqref{ic:paths}.

Path selection uses disjoint counts, bounded branching and the travel estimate. Apply the individual estimate only at the fitted scales, removing the exceptional visits on the joint packet before selecting a terminal, as in Section~\ref{ic:update}. Each subsequent top lies in one old working inset, so the decision at a source holds on its entire associated component. Whole-component retention preserves local comparisons inside the insets. At the first level, boxes too large to fit in a tile are used only
for pointwise tests and counts on the original region. Component
comparisons and the next top must fit in a single padded inset.
At the first transition a test on the parent grid projects to the stored $\psi$-decision in one step. This uses a fixed key and constant work per parent site. Within each fitted top any connected exploration starting in a retained component maps into a single retained component, since every edge maps to equal or adjacent active corners. The new decision incorporates that restriction. The older-restriction argument of Section~\ref{ic:checks} applies at subsequent transitions. No list face is used for confinement or as an output. Thus the ordinary exclusion and update \eqref{ic:updateformula} apply to this measure. For uniformity, at bounded depth the mesh powers are bounded below. At unbounded depth the lower bound $5\delta'(1.5)^j\le C V_j$ forces $\delta'/V_j\to0$, also at a first possible failure by the lower bound on successive ratios. Thus the logarithmic errors stay negligible through the last comparison. The bounds $\mathcal R'\ge1.5\mathcal R$ and $V'\le0.742V$ contradict indefinite iteration as in Section~\ref{ic:update}. All trials have been on the original problem.
\end{proof}

\paragraph{Application in dimension four.}
For \eqref{iw:mixed} discovery costs strictly less than power $x$, including the interface scan. At a common depth discard at most the preparation cap in initial offers per matched box, a vanishing fraction by prepayment. For each matched terminal the preparation produces a single union over its tiles, with duplicate incident cells removed. The common levels and shifts are among the guesses at each eligible visit. Its volume power is at most $\Gcell+\max(\kappa_0,A_0-B_1)+\walkrho<\beta x$. The source determines the terminal from its location, the guessed shift and the depth. The tile layout and the levels complete the key. Subdivide the stored coarse cells into nested fine cells, take the union with the recorded fine cells and remove duplicates. The indices and a uniform draw from this union require no further oracle queries. At a fine site one tests activity, looks up its assigned owner and checks the stored marks or the cache. The interface scan makes this decision constant on each active component in its tile inset. These decisions and the incident cells verify the first two conditions of Lemma~\ref{iw:list-transfer} for the remaining witnesses. Use the common shifted hierarchy down to unit side, including every tile depth, by averaging before the path selections. There are $O(L)$ depths and each loses $O(L^{-3})$ in the average. In all tiled applications below $a_0\ge0.598>\Gcell/4$, so $R/L^3$ dominates $20H+10\psi$. More generally this clearance holds whenever $a_0>\Gcell/4$ with slack, as required in \eqref{iw:mixed}. Apply the five-block selection to the remaining mass in the same bin. With $a=a_0$, the large-span condition follows from $ca_0>hx/p_0$ and $\omega<\beta x$. Indeed $\xi\le V$, and $a_0>\Gcell/4\ge V/2$ ensures that the central radius dominates the finer spacing. It remains to verify spatial fit in the small-span case.

At the first mesh of squared spacing power $V_0$ in base $\Dana$, take the initial top of side the smaller of its usual side and the terminal side divided by a logarithmic factor. The central top fits by padding if it is cut down, and the terminal then needs only logarithmically many such boxes. Its side power is at least $0.85V_0-o(1)$. On the first mesh test membership by projecting to a $\psi$-corner in its tile and using the stored decision. Delete edges across tiles and exclude the strips. The decision is constant on each remaining active component since neighboring points project to equal or adjacent active corners. All witness corners pass by padding. At larger boxes the root and path prices require only counts, computed with this pointwise test. The ordinary terminal and smaller comparisons in dimension four have side power at most $0.829V_0+o(1)$ by \eqref{ic:ranges} and the bound on motion. Indeed $2\kappa\le 2V_0-4\theta-\ell+o(1)$ and $\theta\ge(1-0.829)V_0+o(1)$ imply $\kappa+\theta\le V_0-\theta+o(1)\le0.829V_0+o(1)$. For a compressed root the packet has span power below $0.72V_0+o(1)$, so use a descendant of side power $0.80V_0$ at a padded packet member for the concentrated component estimate if the root is larger. This still contains comparable packet mass. The next top has side power at most $0.705V_0+o(1)$. All component tests therefore fit inside individual tile insets where needed, since $a_0>0.85x/p_0$. Future tests stay inside these insets. The stored decision may always be applied at constant cost using the single initial key, and all boundary and clipping tests use the original domain. Lemma~\ref{iw:list-transfer} therefore proves the exclusion under \eqref{iw:mixed}.

\subsection{Prescribed decrease in dimension four}\label{iw:4proof}
\begin{proposition}\label{iw:four}
In dimension four the exponent in Proposition~\ref{i:weak} can be taken to be $0.80224$.
\end{proposition}
We use the searches of Section~\ref{iw:graph} with the volume
bound of Proposition~\ref{ic:volume} already proved. Throughout
this proof the base is the interval width $E$, including after
a change of grid, unless a local test explicitly uses its own
scale. Keep $p_0=\alpha_4$ and $\beta=2+2/p_0$ for volume calls. Set
\[
 \begin{gathered}
 p=0.80224,\quad \theta_0=1-p,\quad \beta_{\rm dec}=2+2/p,\\
 \epsilon_*=10^{-8},\quad F_*=0.4067198,\qquad C(\gamma_J)=0.8078399-\gamma_J/2,\\
 Y_x=3x+4\theta_0-2,\quad Y=Y_K\in(0.4756984,0.4756985),\\
 M_{\Gcell}(x)=\beta x-\Gcell,\quad M(x)=M_2(x).
 \end{gathered}
\]
All terminating decimals denote exact rationals. In dimension four, $K=\beta-4$ and $K(K+3)=2$. The polynomial $r(r+3)-2$ is increasing on the positive axis and changes sign between $0.5615528128$ and $0.5615528129$. We use these rational endpoints to bound $K$ and $\beta$, simplifying $\beta K=2+K$ exactly before rounding. We initially have $\Gcell=2$, later $\Gcell=2-\mu>1.8895$. Use the localization leading to \eqref{i:chain} with this $p$, bottom side power $0.56$ and chronological range $[0.51,0.78]$. The trial menu now includes the graph and list tests just proved. All prices except preparations are charged by reciprocal execution probabilities, with dyadic caps. For the subcalls one can use the established expected prices with Markov caps. The first count and all logarithmic menu bounds persist. The common preassigned tapes, when used, are simultaneous over polynomially many keys, since levels are lattice offsets from the run's initial value over a range of polynomial length. Use the conditional occupation event also for the menu with these tapes fixed. Our arguments seek a contradiction on the same sequence of failed runs with $\log_E L=o(1)$ as before.
The earlier probe tests the actual gain and distance. It need not predict the level of a later fine grid. The later witnesses specify that level when the list is prepared, as in Lemma~\ref{iw:list-transfer}. Include also the following location guess. Given a partition shift and two depths in nondecreasing order, identify the box at the first depth containing the current source and draw a uniform descendant at the second depth. Use a capped local search in the guessed box, with the usual convention that outside positions are misses. The depths cost $O(L^2)$ choices. The descendant is drawn inside the probe, so its index is not an additional menu parameter.

\paragraph{Available estimates.}
Write $x,t$ for mass and side powers at any depth, $f=A+x-2m$ and $e=x+\theta_0-t$. We have $4t\ge \beta_{\rm dec}x$ by \eqref{i:local} and the preceding raw comparison, since the other branch gives $t\ge4x/3$. Thus the bottom excludes $x\ge0.506575$. The clipped volume test replaces \eqref{i:small} by the count lower bound
\[
 z_i\ge\min(j,\beta j-\Gcell),\qquad j/p_0<\Gcell/2 ,
\]
on the source component, for $j=t-\theta_0$ on the whole interval or $j=u-(s-t)_+$ on a packet of mass power $u$ and span power $s$. One can reduce $j$ to meet the displayed restriction. This follows by the exact argument of \eqref{ic:individual}, using a constant exponent gap and then taking limits. For packet use remove exceptions on the packet before choosing a terminal. The bound $t\le x+\min(\theta_0,s-u)$ also holds on retained paths in that packet at $t<s$, by summing over $O(1+E^{s-t+o(1)})$ occupied boxes at each depth. For ordinary selections a comparable part means at least an inverse logarithmic fraction. A chronological subdivision in Section~\ref{i:lag} can instead retain a fraction $P_{\rm lag}^{-O(1)}L^{-O(1)}$ with the multiplier $P_{\rm lag}$ defined there. Make the padding and all-depth chronological exclusions before the subdivision, using only surviving targets thereafter. For subsequent disjoint-box selections use the actual fraction retained. For the threshold averaging below choose a distinct parameter $\eta=(\nu_{\rm lag}+\log_E L)^{1/4}$. Then $\log_E P_{\rm lag}+\log_E L=\eta^4=o(\eta^3)$. The fixed-slack tests then still apply after these subpower losses. If a terminal group or a collection of obstructed boxes must be retained, group by depth and dyadic counts first, then discard boxes carrying too small a fraction of their original mass. Disjointness bounds the total loss by that fraction times the original mass. Tests of a limiting inequality can be made by selecting a dyadic class and then taking a convergent subsequence. These conventions ensure that all subsequent applications of the visit estimates refer to actual sets of earlier sources.

\paragraph{Exclusions before localization to a terminal.}
We will also use the whole interval to pay for a probe that becomes
available only after some preparation. Fix a gain of power $t\le1$
and let $j=t-\theta_0>0$. Before choosing a root or a terminal, discard
every visit at which some eligible probe of price at most $E^{j-\gamma}$
has conditional probability at least $E^{-\gamma/2}$ on execution
of returning an answer or achieving that gain, for a fixed
$0<\gamma<j$. Eligibility is evaluated from the record at that
visit, including the current state of any required preparation.
Cover the maximizing interval by gain windows. By \eqref{ic:count},
the discarded mass is at most
\[
 E^{1-t+o(1)}E^{j-\gamma+\gamma/2+o(1)}
 = E^{p-\gamma/2+o(1)}=o(E^p).
\]
The bound also covers a fixed logarithmic loss in the gain and all
dyadic choices. It concerns the existence of a qualifying offer at a
visit, so there is no factor for the number of spatial boxes.
One may take $\gamma$ arbitrarily small compared with the fixed
price margins used below. The exclusion is made in the analysis
only and leaves the actual sequence of offers unchanged.

Visits before a preparation is ready need a separate estimate.
Group the matched terminals by depth and dyadic parameters before
selecting one. If a terminal $T$ has mass $M_T$ before thinning
and preparation cap $Q_T\le E^{-\zeta}M_T$ for fixed $\zeta>0$,
its initial offers lose at most $Q_T$ units of mass. Thus the loss
at this depth is at most $E^{-\zeta}\sum_T M_T$, by disjointness.
For a growing region use the same cap on cumulative discovery and
the wall certified at the current visit. These estimates also hold
after the subpower selection losses above. In particular, a later
choice of a terminal need not provide $E^p$ visits in that terminal.

\paragraph{Size of the carrying components.}
For $0.506575\le x\le K$ set
\[
 \theta_1=
 \begin{cases}
 \max\{0.159,\min(\theta_0,s-u)\},&
       \text{on a retained packet path with } t<s,\\
 \theta_0,&\text{otherwise},
 \end{cases}
 \qquad e_1=x+\theta_1-t.
\]
Thus $e_1\ge0$ in limiting powers. In the first case the packet and
whole-interval tests together permit $j=t-\theta_1$, since
$t-\theta_1\le\max\{t-\theta_0,u-(s-t)\}$. For $t\ge s$ the
whole-interval test alone gives the asserted motion bound, while
the individual packet test at $j=u$ is still available subject to
the mesh restriction. The coarse size of components carrying any
comparable part satisfies
\begin{equation}\label{iw:carry}
 z_c\ge \min\{x,M_{\Gcell}(x)-(\beta-1)e_1\},\qquad
 A-z_c\le\max\{A-x,4\theta_1-(\beta-4)x\}.
\end{equation}
Group components by size and by the mass they carry. If the number of components has power $a\ge e_1$, sum the individual bound at $j=x-e_1$. Otherwise take a fresh pair in one component of mass power $x-a>t-\theta_1>0.37$. If its span power is at most $t$, the packet estimate on its later part, summed over components of the class, gives $\min\{x,M_{\Gcell}(x)-(\beta-1)a\}$. Otherwise the earlier source knows the component. The fine test \eqref{i:local} inside that component gives total size power at least $\min(x,2x-a+2t-\Gcell)$. Indeed
\[
2x-a+2t-\Gcell-M_{\Gcell}(x)+(\beta-1)e_1
=2\theta_1-(\beta-4)x+(\beta-3)e_1-a>0,
\]
since $2\theta_1\ge0.318>(\beta-4)K$, $\beta-3>1$ and $a<e_1$. Here $x/p_0<\Gcell/2$. When $m<x$, the first alternative $A-x$ in the upper bound can be dropped.

On the initial grid, for $0.527\le x\le K$,
\begin{equation}\label{iw:profile}
 \begin{aligned}
 m&\ge \min(x,4x+2\theta_0-2)-4e,\\
 f&\le\max\{Y_x,2-3x,(4-\beta)x+4\theta_0,2+2\theta_0-(\beta-1)x\}.
 \end{aligned}
\end{equation}
The seed in \eqref{i:local} fits by \eqref{iw:carry}. When $t\le x/p$ use $m\ge\min(x,\beta_{\rm dec}x-2)$, and for fresh separation $\xi\ge t$ use $m\ge\min(x,2x+2t-2)$. In the remaining case use the chronological predecessor of Section~\ref{i:lag} at scale $V$ between $t$ and $x+\theta_0$, paying location power $4(V-t)$. A comparable later packet fits with $z_c\ge M(x)$, and the seed including that price is at most $4(x+\theta_0)-2-M(x)<x$ by $(\beta-3)(0.527)>4\theta_0$. Since $2.5t\ge2(x+\theta_0)$, the fine test with this location charge gives
$m\ge\min(x-4(V-t),2x+2V-2-4(V-t))$, proving the first line. Combine it once with $m\ge M(x)$ for a concentrated pair, and otherwise use the bound for $\xi\ge t$ twice. This gives the second line. From $K$ through $0.604$ a concentrated pair gives $m\ge x$, and $m<x$ implies $f\le2-3x$. To see this, the packet estimate gives $m\ge\min(x,\beta x-2)=x$ for a concentrated pair. In the other case we need a seed of price power below $x$ to use \eqref{i:local}. For $t\le0.670$ the surface bound gives $\max\{A-x,1.5t-x\}<x$, since $t\le x+\theta_0$, $x\le0.604<1-2\theta_0$ and $1.5(0.670)<2K$. For $t>0.670$ take $j=t-\theta_0\le x$ in the individual test. We have $j/p_0<1$ and
\[
 A-z_i\le\max\{A-j,A-\beta j+2\}
       =\max\{3t+\theta_0-2,(4-\beta)t+\beta\theta_0\}.
\]
For the first entry subtract $x$ and use $t\le x+\theta_0$ to get
$2x+4\theta_0-2\le2(0.604)+4(0.19776)-2=-0.00096$.
The second entry equals $4\theta_0-K(t-\theta_0)$, so it decreases with $t$ and is less than
$4\theta_0-0.5615528128(0.670-\theta_0)<0.526<K$. Hence for $\xi\ge t$ we have $m\ge\min(x,2x+2t-2)$. If $m<x$, substitution in $f=4t-2+x-2m$ gives $f\le2-3x$.

At the four masses $0.527,0.544,0.550,K$, if $m<x$ we also have
\begin{equation}\label{iw:strong}
 m+z_c-A\ge M(x)-\max(2\theta_0,Y_x).
\end{equation}
For a fresh separation at most $t$, use $z_c\ge M(x)$ and the first line of \eqref{iw:profile}. Otherwise the maximum can be replaced by $2\theta_0$. Indeed, putting $a'=\xi-t$, we have $z_c\ge M(x)-\min(\beta a',(\beta-1)e)$ by \eqref{iw:carry} and the packet test. In \eqref{i:local} the $2\xi$ branch suffices since $2e+2a'\ge\min(\beta a',(\beta-1)e)$ by $(\beta-1)(\beta-2)=2\beta$. In fact the difference between the two sides is minimized at $\beta a'=(\beta-1)e$, where it vanishes. In the radius branch use $z_c\ge x+2.5t-2$ and $3x+t-2\ge M(x)-2\theta_0$ by width.

\paragraph{Regular thresholds.}
On each path take the first box on ascent reaching mass $E^x$. At $x=0.544,0.550,K$ we can choose the threshold with a vanishing adjustment so that on retained paths every fresh pair drawn from a comparable retained portion of the threshold box has separation power at least $t$. Indeed write $T(a)$ for the log-side to base $E$ at threshold $E^a$ on that path. Use the parameter $\eta$ fixed above, so that even the chronological loss is $E^{o(\eta^3)}$. Integrating $T(a)-T(a-\eta^3)$ over $[x,x+\eta]$ gives $O(\eta^3)$ by monotonicity and boundedness. Averaging over typical paths gives a deterministic $a$ in this interval with mean difference $O(\eta^2)$. Discard paths with difference greater than $\eta$, a fraction $O(\eta)$. Do this for all three thresholds before any later selections. A comparable packet of strictly smaller span power than $t$ would fit by travel in a bounded number of boxes at any intermediate power. One such box would have mass at least $E^{a-\eta^3}$ on a retained path, a contradiction. More precisely, the argument applies whenever the mass retained in that box before the split is at least $E^{a-o(\eta^3)}$, including the losses specified above. It does not assert that a descendant of the same limiting mass exponent has this property.

\paragraph{Two stopping rules.}
In a root of mass power $u$ and count power $m_J$, write $B=2u-m_J$ and let $P$ be a lower bound on $B$ after subtracting any location power. Call a child $Q$ deficient if its active count satisfies
$d_Q<E^{-\epsilon_*}\sigma(Q)$. This test selects a witness
path in the analysis. The search guesses a depth and a dyadic
count without observing the mass $\sigma(Q)$. In limiting powers
a deficient child satisfies $m\le x-\epsilon_*$ and a passing
child satisfies $m\ge x-\epsilon_*$. If equality holds in the
limit, the finite test decides the case. Descend to the first
deficient child or to the threshold box of mass power $x_*$
defined on ascent, whichever comes first. Test this box as well
if it is reached. Begin with counts at least the starting mass in powers. Check $f<P$ through the last tested parent. Apply \eqref{i:treeprice} at the last tested parent, trying its bounded number of children on a pass. If $x_{\rm par},m_{\rm par}$ are its mass and count powers, the terminal term in \eqref{i:budget} before adding the location loss is at most
\[
 x_{\rm par}+P-2\epsilon_*-m_{\rm par}\le P-\epsilon_* .
\]
Here we used nondeficiency of the parent. We need no lower bound on the deficient child's count to charge this cap. We verify the density and the side requirement $t<V$ separately when using the rules. Only rule I uses a changed coarse grid.
\[
\begin{array}{c|cccccc}
 &x_*&\min P&\min(P-D_1)&\max\theta_1&a_*&B_1\\ \hline
 \mathrm{I}&0.506575&0.506577&0.0002&0.19776&0.598&0.1100\\
 \mathrm{II}&0.520100&0.470240&0.01119&0.17517&0.612&0.1255
\end{array}
\]
We have $V>x/p_0$ in each use. To check the short-side case $t\le a_*$, subtract $P$ from the two terms in the uniform fine price $\max(4t-2V-x,1.5t-x)$. Since $2V=\Gcell-D_1$, the resulting differences are at most
\[
 4a_*-\Gcell-x_*-(P-D_1),\qquad 1.5a_*-x_*-P .
\]
Both are below $-2\epsilon_*$ by the table, using $\Gcell\ge1.8895$ for I and $\Gcell=2$ for II.

For $t>a_*$ take $a_0=\max(a_*,1.09x)$. The inequalities
$0.85/p_0<1.09<\beta_{\rm dec}/4$ imply $0.85x/p_0<a_0<t$.
The surface volume power in coarse units is at least
\[
 x+\min(2.5a_0,2V)-\Gcell
 \ge x-\max\{2-2.5a_*,D_1\}\ge x-P+0.0002 .
\]
Indeed $2-2.5a_*$ equals $0.505$ in I and $0.470$ in II. At a deficiency the seed power in \eqref{iw:carry} is at most $4\theta_1-Kx$. Its upper bounds from the two rows are
\[
 4(0.19776)-K(0.506575)<0.5065714,\qquad
 4(0.17517)-K(0.5201)<0.409 .
\]
If $m<P-4\epsilon_*$ use \eqref{i:single}. Its last term is at most
$\max(m,m-x+P-0.0002)<P-2\epsilon_*$ since $m<x$.
Otherwise put $\walkrho=m-P+8\epsilon_*>0$. Then $m-\walkrho=P-8\epsilon_*$ covers the seed and $x-P+0.0002>\walkrho$.
To check the remaining conditions of \eqref{iw:mixed}, subtract $\beta x-\Gcell$ from both entries of $\max(\kappa_0,A_0-B_1)+\walkrho$ and subtract $x$ from $r+B_1+\walkrho$. Use $\kappa_0=4t-\Gcell-m$, $A_0=4a_0-\Gcell$, $r=0.75D_1$, $t\le x+\theta_1$ and $m<x$. The three residuals are at most
\[
 \begin{aligned}
 &4\theta_1-(\beta-4)x-P+8\epsilon_*,\\
 &4a_0-B_1-(\beta-1)x-P+8\epsilon_*,\\
 &B_1-P/4-0.75(P-D_1)+8\epsilon_* .
 \end{aligned}
\]
To bound the second residual, split at $1.09x=a_*$. The first residual and the constant-radius branch of the second are maximized at $x=x_*$. On the other branch the second has positive slope $4.36-(\beta-1)$, so use $x=K$. Substituting the lower bounds on $P$ and $P-D_1$ gives the following strict upper bounds, including $8\epsilon_*$ in each entry.
\[
\begin{array}{c|rrrr}
 &\text{first}&\text{second at }a_*&\text{second at }1.09x&\text{third}\\\hline
\mathrm{I}&-0.0000055&-0.02877&-0.16820&-0.01679\\
\mathrm{II}&-0.06162&-0.0001035&-0.14736&-0.0004524
\end{array}
\]
For example, in II the constant branch of the second residual and the third residual are bounded respectively by
\[
 \begin{aligned}
 4(0.612)-0.1255-(\beta-1)0.5201-0.47024+8\epsilon_*&<-0.0001035,\\
 0.1255-0.47024/4-0.75(0.01119)+8\epsilon_*&=-0.00045242 .
 \end{aligned}
\]
The first comparison uses the lower endpoint for $K$ in $\beta=4+K$.
At the nondeficient endpoint of I, $A-x\le3x+4\theta_0-\Gcell<x-\epsilon_*$ and the second seed bound in \eqref{iw:carry} is also below $x-\epsilon_*$. Thus the component coefficient is at most $\max(x,D_1,\Gcell-2.5a_0)<P$ with the density bound at the endpoint checked as for its parent. We handle the endpoint of II below.

\paragraph{The initial crossing.}
At a regular threshold $x_0$ with $m=x_0+z$, $z\ge0$, the following is impossible for a fresh pair drawn from such a retained portion of the threshold box, with separation exponent $\xi$:
\begin{equation}\label{iw:exclude}
 2-2\xi\le x_0-z-0.0002,\qquad
 z\le\begin{cases}0.034 & (x_0=0.544,0.550),\\ 0.054975 &(x_0=K).\end{cases}
\end{equation}
Suppose that both inequalities hold. Then $P=x_0-z$ is at least $0.510$, $0.516$ or $K-0.054975>0.506577$, respectively. With $V=\xi$ we have $P-D_1\ge0.0002$. Moreover $(1+2/p_0)K=(\beta-1)K=2$, so
\[
 2V-2x_0/p_0\ge 2-(1+2/p_0)x_0+z+0.0002>0 .
\]
Thus the price, slot and mesh conditions of rule I hold. The density on nondeficient boxes is at most $Y+2\epsilon_*<P$. We check the side condition before using the stopping rule.

\paragraph{A stop at the limiting separation scale.}\label{iw:tie}
We distinguish a strict side inequality from a tie before any restart. Let $J_0$ be the regular threshold box, with side exponent $T$, and keep the original earlier and later groups in $J_0$. Write $s_{\rm pair}$ for their actual separation, of power $\xi$. By nesting and regularity $t\le T\le\xi$ for a stop of side power $t$. If $t<\xi$, the stated side condition holds. It remains to exclude $t=T=\xi$ on a class carrying a comparable total mass. We cannot infer regularity of a stopping box from equality of the limiting exponents.

Group the stops by depth and dyadic data before passing to limiting powers. At one depth discard stops retaining too small a fraction of their own original mass. Explicitly, if the selected mass at that depth is a fraction $\lambda_0$ of the original mass of $J_0$, stops retaining less than $\lambda_0/2$ of their own mass cost at most half the selection in total. We keep the fractions allowed just before \eqref{iw:carry}. At equality the number of descendants of $J_0$ at the selected depth is at most $E^{4(T-t)+o(1)}=E^{o(1)}$. Hence some remaining stop $Q$ carries later mass of power $x=x_0$, and its own mass has the same power. In particular this stop is above the final mass of rule I and must be deficient, with count power $m_Q\le x-\epsilon_*$. This argument only uses comparability within $Q$ for \eqref{iw:carry}.

From each original earlier visit, guess the two depths and the common shift as in the location plan. The correct ancestor is $J_0$. The reciprocal probability of drawing $Q$ has power $4(T-t)=0$. Apply \eqref{i:two} to the original later visits retained in $Q$ using the original separation. If $R_Q$ is the actual side of $Q$, use the finer central regions of radius comparable to $\min(R_Q,s_{\rm pair})/L^{10}$. They fit by padding and dominate the finer spacing, whose power is $\xi/2$. When $R_Q\le s_{\rm pair}$ cover $Q$ by $L^{O(1)}$ such regions. Otherwise use travel on the later window. Only the useful positions in the selected regions need pass the move test. The original common bin makes the coarse level available to the earlier group, which tests gain and distance directly on fine samples.

Since $c=5/2$, $h=2$, $\Gcell=2$ and $t=\xi$, \eqref{i:two}, the first inequality in \eqref{iw:exclude} and the deficient case of \eqref{iw:carry} with $\theta_1=\theta_0$ yield
\[
 \nu\ge x+2\xi-2\ge z+0.0002>0,\qquad
 A-z_c\le4\theta_0-(\beta-4)x<x-0.05.
\]
Indeed $\min(2.5t,2\xi)=2\xi$, while $A=4t-2$ and the seed margin satisfies
$(1+K)x-4\theta_0\ge (1+K)0.544-4\theta_0>0.05$. The component-class selection in \eqref{i:two} costs at most a fixed power of $L$ in mass. Consequently the price in \eqref{i:single} at the correct location has power
\[
 \max\{0,A-z_c,m_Q+(-\nu)_+\}\le x-\epsilon_* .
\]
Here the pair is still the one in $J_0$. In particular no bound
by a fixed power of $L$ on the number of descendants is needed. Choose a dyadic cap of power $x-\epsilon_*/2$ on every location guess. The fixed saving absorbs rounding and all subpower losses. Conditional success from an original earlier visit is at least $E^{-o(1)}$ on execution, including the location draw. The visit bound on the original earlier group in a window of width $2s_{\rm pair}$ now gives mass at most $E^{x-\epsilon_*/2+o(1)}$, contradicting its mass $E^{x+o(1)}$. Thus a limiting tie is excluded without taking a new pair inside $Q$. Together with rule I for $t<\xi$, this excludes the simultaneous inequalities in \eqref{iw:exclude}.

\paragraph{Locating the crossing.}

In particular $f<F_*$ at $K$. For $m<K$ use $2-3K<F_*$. Otherwise $f\ge F_*$ implies $2z+4e\le Y-F_*<0.068979$, forcing \eqref{iw:exclude} by $3K-2p>0.08017$ and $\xi\ge t$. At the top $f\ge3p-2=0.40672$ by rank. Ascend from $K$ to the first crossing $J$ of $F_*$. The child ratio and monotonicity of counts give $f_J\le F_*+o(1)$. Through $K$ one can therefore use density $0.40671985$. Write $u=x_J$, $\gamma_J=u-4(u+\theta_0-t_J)$. The crossing implies
\[
 B\ge C(\gamma_J),\qquad 2u+\gamma_J\ge1.6156798\quad (u\le0.604),
\]
the second by $m_J\ge u$. Select the pair of separation $s\ge u/p$ in $J$.

\paragraph{The range $\gamma_J\le 0.60245$.}
If $2-2s<C(\gamma_J)-0.0005$, take $P=C(\gamma_J)$, $V=s$. For $\gamma_J\le0.56$ use the ordinary component search at $0.527$. The extra density is below $0.520$ by \eqref{iw:profile}, and $P>0.52783$. The seed fits since $M(0.527)>2\theta_0>Y_{0.527}$ for $m<x$ and by \eqref{iw:carry} otherwise. The useful volume price is covered by $2-2.5t<P$ by width and $2-2s<P$. For $0.56<\gamma_J\le0.60245$ we have $P>0.50661$, $s>0.736$. Indeed $s>(2-C(\gamma_J)+0.0005)/2$. Start I at $K$ if its count power is at least $K$. The density fits by $Y+2\epsilon_*<P$, and $t\ge s$ at a stop would give $x=u=K$ and $m\ge K$ by travel and the packet test.

If $2-2s\ge C(\gamma_J)-0.0005$, then $s\le0.59633005+\gamma_J/4$. Since $t_J=(3u+\gamma_J)/4+\theta_0$ and $u\ge K$,
\[
 t_J-s\ge 0.75u-0.39857005>0.0225 .
\]
Thus the later packet fits inside the value window of width $E^{t_J}$, and we use its chronological predecessor. Here $u\le ps<0.60$ by $\gamma_J\le0.60245$, so the required mass is in $[0.51,0.78]$. We have $t_J\le V\le u+\theta_0$ and the location power is $a=4(V-t_J)\le u-\gamma_J$. With $P=C(\gamma_J)-a$, $\theta=\min(\theta_0,s-u)$ we get
\[
\begin{aligned}
&s\le0.59633005+0.25\gamma_J,\qquad u\le ps<0.60,\qquad
  \theta\le0.59633005-0.75u<0.17517,\\
&P\ge\max\{1.6156798-2u,\,-0.3848202+(2/p-1)u\}>0.47025,\\
&D_1+a\le2p-u-\gamma_J\le C(\gamma_J)-0.0111998,\qquad
 V\ge (u+1.6156798)/4+\theta_0>0.742 .
\end{aligned}
\]
Indeed $P\ge0.8078399+\gamma_J/2-u$. The bounds $\gamma_J\ge1.6156798-2u$ and $\gamma_J\ge4u/p-2.3853202$ give the two affine terms. Also $D_1+a=2+2V-4t_J\le2p-u-\gamma_J$. The affine terms meet at $u=2.0005/(1+2/p)$. Use II starting at a nondeficient $K$ in the sense $m\ge K$. Before stopping, on packet boxes at $t<s$ use $3K+4(0.17517)-2+2\epsilon_*<P$ for density. At $t\ge s$ below the starting mass we must have $x=u=K$, where $P\ge1.6156798-2K>Y+2\epsilon_*$. As before the packet bound rules out a stop there.

In either use at $K$ a smaller count instead has $\kappa_0\le2\theta_0$ and $m+z_c-A\ge K-2\theta_0>0.166$ since the separation power $\xi$ of a fresh pair is at least $t$. Indeed $m<K$ and $m\ge\min(K,2K+2t-2)$ give $\kappa_0\le 2(t-K)\le2\theta_0$. For $\xi>t$ use the strengthened estimate following \eqref{iw:strong}, with $M(K)=K$. At $\xi=t$ the packet bound would already give $z_c\ge M(K)=K$, contradicting $z_c\le m<K$. Use \eqref{iw:mixed} with $a_0=0.616$, $B_1=0$, $P'=\min(P,0.54)$, $\walkrho=K-P'+0.0001<0.092$. Indeed $D_1\le P'-0.0002$, $t>0.630$, $K+2.5(0.616)-2>0.1015$ and $0.464+0.092<K$.

At a nondeficient endpoint $x=0.5201$ of II the seed is below $m$. For $t\le0.612$ the uniform fine sample already suffices by the uniform price bound for rule II. Now suppose $t>0.612$. Use the ordinary component search if $P\ge x+0.00005$. Otherwise use \eqref{iw:prepay} with $\walkrho=x-P+0.0001$, $e'=x+\theta-t$, $j=x-e'$, and $Y_\theta=3x+4\theta-2$. The earlier search if $W\ge E^\walkrho$ has coefficient $x-\walkrho$. For smaller charge,
\[
 e'<0.08327,\quad \walkrho\le0.04996,\quad
 \kappa_0\le Y_\theta-4e'+\epsilon_*,\quad
 Y_\theta+0.562e'+\walkrho+\epsilon_*<0.358<M(x).
\]
For the interface condition, the lower bounds on $P$ and upper bounds on $Y_\theta$ on the intervals cut by $0.563,0.566,0.570$ are respectively
\[
 (0.4896798,0.4836798,0.4756798,0.47024),\qquad
 (0.260962,0.256621,0.247621,0.235621).
\]
For the first three price bounds evaluate $1.6156798-2u$ at the right endpoint. For the last use the uniform lower bound on $P$. For the four bounds on $Y_\theta$ substitute $\theta\le0.59633005-0.75u$ at the left endpoints, using the lower enclosure for $K$ on the first interval. On each interval
$r+\kappa_0/2-P\le(Y_\theta+\epsilon_*)/2-P/4-0.75(0.01119)<-0.0003$. The four upper bounds, rounded upwards, are $-0.0003314,-0.0010019,-0.0035019,-0.0081419$ respectively.
Also $\max(\kappa_0,D_1)+\walkrho<x$ and $j/p_0<V$. This settles the lower range.

\paragraph{The three remaining ranges.}
Use the ordinary pair $V=s$, $P=C(\gamma_J)$ and set
\[
 z=m-x,\quad \theta=\min(\theta_0,V-u),\quad q=\theta_0-\theta,\quad
 e'=e-q,\quad \mu=2-2V,\quad \walkrho=x-P+\Delta .
\]
Take the following regular terminal masses.
\[
\begin{array}{c|ccc}
\gamma_J&x&\Delta&\min P\\ \hline
{[0.60245,0.612]}&0.544&0.0002&0.5018399\\
{[0.612,0.636]}&0.550&0.0002&0.4898399\\
{[0.636,p]}&K&10^{-7}&0.4067199
\end{array}
\]
Here $u>x$, so $t<V$, $e'\ge0$, $x/p_0<V$ and $\mu-P<-0.008$ by $V\ge \gamma_J/p$. Also $\kappa_0=Y_x-4e-z$. The extra density through $0.544$ is below $0.487$ by \eqref{iw:profile}. At charge at least $E^\walkrho$ the terminal coefficient $x-\walkrho$ suffices. For smaller charge we verify the appropriate alternative.

In the first two rows, $d_x=M(x)-Y_x-\walkrho$ exceeds $0.016084,0.007453$, respectively. Suppose $m<x$. Take a fresh pair in the retained portion
of the regular terminal. Its separation power is $\xi\ge t$.
By \eqref{iw:carry}, the seed fits since
$A-z_c\le 4\theta_0-Kx<x$. Hence \eqref{i:local} gives
\[
 m\ge 2x+\min(2.5t,2\xi)-2\ge 2x+2t-2,\qquad
 \kappa_0=4t-2-m\le 2(t-x)\le 2\theta_0<Y_x .
\]
Apply \eqref{iw:mixed} with $B_1=0$ and $a_0=0.602,0.606$,
respectively. Indeed $0.85x/p_0<a_0<\beta_{\rm dec}x/4$ and
$x+2.5a_0-2>\walkrho$. Also $A_0=4a_0-2<Y_x$, so
$\max(\kappa_0,A_0)+\walkrho\le Y_x+\walkrho=M(x)-d_x<M(x)$.
The seed margin in \eqref{iw:strong} is at least $\walkrho+d_x$.
The remaining slot and interface bounds follow from
$D_1=\mu<P-0.008$, $r=0.75D_1$ and $\Delta=0.0002$.

For $m\ge x$ use \eqref{iw:prepay}. We have $\kappa_0\le Y_x<P-\Delta$. Failure of the interface inequality gives
\[
 z+e\le 2(0.5+0.5\theta_0+1.5x-0.8078399-\gamma_J+\Delta)<0.00959
\]
by $V\ge \gamma_J+\theta_0-q$. This forces \eqref{iw:exclude} since $3x-2p\ge0.02752$. Failure of the direct raw fine sample at coefficient $P-0.0001$ implies
\[
 e'\le\max\left\{\frac{3x+2\theta_0-2\gamma_J-P+0.0001}{4},
 \frac{0.5x+1.5\theta_0-P+0.0001}{1.5}\right\}.
\]
Indeed its price in the terminal is at most $\max(4t-2V-x,1.5t-x)$ and $m\ge x$. After multiplying by $0.562$ and subtracting $d_x$, the slopes in $\gamma_J$ are $1/2-0.562(1.5)/4$ and $1/2+0.562(0.5)/1.5$, both positive. At the right endpoints the bounds for $e'$ are below $0.07545,0.07095$, respectively, so $0.562 e'-d_x<0.0264,0.0325$. Failure at $j=x-e'$ gives $z+4q\le(\beta-4)e'-d_x$. On a fresh pair of separation $\xi\ge t$, \eqref{iw:exclude} now gives $\xi-t\le e+p-1.5x+0.0001+z/2$. Use $j=x-(\xi-t)$, or $j=x$ at equality. Write $R=(\beta-4)e'-d_x$. We have $z+4q\le R$, so
\[
(\beta-4)q+(\beta/2-1)z\le(\beta/2-1)R .
\]
Expanding the residual using $e=e'+q$ and the bound on $\xi-t$ gives
\[
 2+\kappa_0+\walkrho-\beta j
 \le \tfrac{\beta}2((\beta-4)e'-d_x)+\beta(p-1.5x+0.0001)<0,
\]
since $0.0264/2<0.01366$ and $0.0325/2<0.02276$. This proves both rows.

\paragraph{The last row and a second grid.}
Here $V>0.792$, $\walkrho<0.15484$. For $t\le0.6375$ the surface seed on either mesh fits since $\max(1.5t-K,4t-2V-K)<K$. Hence the two counts by \eqref{i:local} have powers at least $\beta_{\rm dec}K-2>0.523$ and $\min(K,\beta_{\rm dec}K-2V)$. The raw coefficient $4t-m+\max(-2V,K-\beta_{\rm dec}K)$ is below $0.444$ through $\gamma_J=0.651$, and below $0.406$ thereafter by $V\ge \gamma_J/p$. For $t>0.6375$, $m<K$, apply \eqref{iw:mixed} using $\kappa_0\le2\theta_0$ and the seed slack $K-2\theta_0>0.166$. Through $0.651$ take $a_0=0.616$, $B_1=0$ as above since $\walkrho<0.080$. Thereafter take $a_0=0.6375$, $B_1=0.15$. Indeed $K+2.5a_0-2>0.155$, $\max(2\theta_0,0.55-0.15)+\walkrho<K$ and $1.5(1-\gamma_J/p)+0.15<P-\Delta$ by slopes from $0.651$.

It remains to consider $t>0.6375$ and $m\ge K$. In particular $0\le e=K+\theta_0-t<0.122$. Before selecting the terminal, retain a common later value bin for this fine grid. Indeed the later window has width at most twice the actual pair separation, and the squared fine spacing is comparable to that separation divided by $L^8$. Bins of width one tenth of the squared spacing therefore cost at most a fixed power of $L$ in mass. Use a heaviest bin, keep the same fine activity level on its retained visits, and apply the disjoint-box selection before \eqref{iw:carry}. These losses are $E^{o(\eta^3)}$, so the retained portion of the regular threshold box still qualifies for the regularity argument. Write the fine count power as $K+z'$ on the entire terminal and put $y=p-\gamma_J$. All these active fine points are useful. Failure of the direct sample with coefficient $P-10^{-7}$ implies
\begin{equation}\label{iw:raw}
 z'\le\delta+\mu-z-4e,\qquad
 \delta=Y-P+10^{-7}<0.068979-y/2,\qquad
 \mu\le\min(2y+2q,2y/p).
\end{equation}
If $Y+\mu-3e<K$, the individual fine seed fits, since the other term $(4-\beta)t+\beta\theta_0<0.545$ and $(K-e)/p_0<V$. By \eqref{i:local} and regularity the fine count has power at least $\min(K,2K+2t-2V)$. Its second branch gives raw coefficient at most $2\theta_0<P-10^{-7}$. Thus $z'\ge0$. Otherwise $(\beta-1)(K-e)-2V\ge(\beta-3)K-4\theta_0-(\beta-4)e>0$ since $e<0.122$, so the individual estimate gives $z'\ge-e$. Consequently
\[
 z+3e\le\delta+\mu,\qquad \mu-3e\le0.056016\ \Longrightarrow\ z'\ge0 .
\]

We require a second search only in the range
\[
 0.054975<z\le\delta+(\beta-4)e'-4q .
\]
In that range $y\le0.028008+1.124e'-8q$. Using $\mu\le2y+2q$ gives the first upper bound below. In particular $\mu-3e\le0.056016$ because $e=e'+q$, so $z'\ge0$ by the preceding implication. Also \eqref{iw:raw} gives $z'\le0.014004+1.5y-2q-4e'$. Thus
\[
 0\le\mu\le0.056016+2.248e'-14q,\qquad
 0\le z'\le0.056016-2.314e'-14q .
\]
Thus $\mu+z'\le0.112032$ and $\mu<0.11044$. Use the fine grid just counted as the new coarse grid with $\Gcell=2-\mu$. We exclude any fresh pair on this retained part satisfying
\begin{equation}\label{iw:exclude2}
 \xi>K/p_0,\qquad \Gcell-2\xi\le K-z'-0.0002 .
\end{equation}
Set the new fine square power to $\xi$ and allow $K-z'$ for the search. If $z'\le0.054975$, rule I applies. A stop with side power at least $\xi$ is impossible by travel and the packet test at mass $K$. We address the possibility of a failed density check below.

For $z'>0.054975$ put
\[
 E_0=(0.056016-z')/2.314,\quad M_0=4(0.054975+z'-0.068979)/3 .
\]
Then $e\le E_0$, $\mu\ge M_0$ by $y\ge\mu/2-q$ in \eqref{iw:raw}. The starting side exceeds $0.7588$. Stop at the first deficiency or the first side of power $t_0=0.706215$ on descent. Write $j=t_0-\theta_0=0.508455$ and take $P'=K-z'-10^{-6}$. At any stop $K\ge x_T\ge j$ by the side bound $t\le x_T+\theta_0$. A stop at or above $\xi$ would retain the full mass $K$, whose packet forces count at least $K$. Such a stop cannot be deficient, and the endpoint $t_0$ lies strictly below $\xi$. The fine slot power is $D_1=\Gcell-2\xi<0.42765$ by $\xi\ge K+\theta_0-e$, and $P'>0.505535$. At deficiency use I with this reduced price and the lower mass $j$. Indeed $4\theta_0-(\beta-4)j<0.505516$, the second residual at $0.598$ is below $-0.032$, the other branch below $-0.13$, and $0.75(0.42765)+0.11-P'+8\epsilon_*<0$. Also $\Gcell-2.5(0.598)\le0.505<P'-0.0002$. At a nondeficient endpoint set $\walkrho_T=x_T-P'+10^{-6}$ and $\kappa_T=4t_0-\Gcell-m_T\le3j+4\theta_0-2+\mu+\epsilon_*<0.428$, using $z'>0.054975$. Then
\[
 \begin{aligned}
 0.75D_1+\kappa_T/2-P'
 &\le1.5(p-K+E_0)+(3j+4\theta_0-2)/2-M_0/4-P'+\epsilon_*\\
 &<-0.00030 .
 \end{aligned}
\]
The bound is affine in $z'$ with endpoint values below $-0.000325,-0.000306$. Further $\Gcell+\kappa_T+\walkrho_T\le4t_0-P'+10^{-6}+\epsilon_*<\beta j$, and $j/p_0<\xi$. At larger charge the coefficient is $x_T-\walkrho_T<P'$.
At smaller charge the preceding interface bound and
$\max(\kappa_T,D_1)<0.428$ give
\[
 \max\{\kappa_T,D_1,0.75D_1+\kappa_T/2\}+\walkrho_T
 <x_T-0.00029 .
\]
Thus the cumulative discovery in \eqref{iw:prepay} costs strictly
less than power $x_T$, uniformly over matched prefixes. The
volume inequality gives a fresh call of price strictly below
power $j$, with constant conditional success probability at gain
of power $t_0$. Apply the whole-interval exclusion above with
$1-t_0+j=p$, before choosing $J$ and the terminal. For this
application one can use all sufficiently small fixed $\gamma$
since $4t_0-0.505535+10^{-6}+\epsilon_*<\beta j$.
The initial offers cost a vanishing fraction by the summed
preparation bound at the selected depth. Every remaining matched
visit would already have been excluded. This rules out a
comparable mass of such endpoints.

For both searches test density through the last parent against the actual allowance $K-z'$. Before any deficiency a descendant of mass $K-a$, excess $z_Q=m_Q-(K-a)\ge-\epsilon_*$ and side deficit $e_Q$ has
\[
 f_Q\le Y+\mu-3a-4(e-a)_++2\epsilon_*
 \le Y+\mu-3e+2\epsilon_*<0.53172
\]
by containment. This also holds in the restarted search. A first obstruction $f_Q\ge K-z'$ gives
\[
 3a+2z_Q+4e_Q\le z'+\mu+Y-K .
\]
Thus $3a<\mu-0.02983$, $a<0.02688$, $a+z_Q+4e_Q<0.05602$ and $a\le\mu/(\beta-1)$ using $\mu<0.11044$. We first restore the starting count required by rule~I. Write $x=K-a$ and $t_Q=x+\theta_0-e_Q$. Since $(\beta-1)K=2$,
\[
 M_{\Gcell}(x)-x=\mu-(\beta-1)a\ge0 .
\]
Take a fresh pair in this box and denote its separation power by $\xi_Q$. If $\xi_Q\le t_Q$, the packet estimate at $j=x$ on the later group gives $m_Q\ge x$. If $\xi_Q>t_Q$ and $m_Q<x$, the deficient case of \eqref{iw:carry} gives
$A-z_c\le4\theta_0-(\beta-4)x<x$ since $x>0.53467$.
Hence \eqref{i:local} yields $m_Q\ge\min(x,2x+2t_Q-\Gcell)=x$, a contradiction. Indeed $e_Q<0.0141$ by the obstruction bound and
\[
 x+2t_Q-\Gcell=3K-2p+\mu-3a-2e_Q>0.08017+0.02983-0.0282=0.08180 .
\]
\textit{Restart on the second grid.}
We now have $m_Q\ge x$, the starting count for rule~I. Keep this
second grid as the coarse grid, with spacing $H$ and
$H^2=E^{\Gcell/2+o(1)}$. Write $V'$ for the power of the next squared
fine spacing. There are two ways to obtain the earlier sources.

If $\xi_Q\ge t_Q$, use the fresh pair itself. Each earlier source belongs to the
same partition box $Q$ as the later packet. Thus the location loss
is zero and $V'=\xi_Q$. Both groups are in the same second-grid value
bin, so for every matched earlier source $y$ and later witness $z$,
\[
  0\le F(y)-F(z)\le H^2/10,\qquad t_Q\le V'\le \Gcell/2 .
\]
This allows equality of the limiting powers $V'$ and $\Gcell/2$.

If $\xi_Q<t_Q$, keep the later packet and use its chronological
predecessor from Section~\ref{i:lag}. Its mass power $x=K-a$ lies
in $[0.51,0.78]$. At separation $d_0$ the location loss is
$4(V'-t_Q)\le4e_Q$, with $t_Q\le V'\le x+\theta_0$. The bound
$(1+P_{\rm lag})d_0$ on the difference to the target, even enlarged
by the width of the retained packet, is at most
$E^{x+\theta_0+o(1)}=o(H^2)$ since $K+\theta_0<\Gcell/2$.

In both cases let $b_H\in F_{\rm init}+H^2\mathbb Z$ be the common
activity level, between $3H^2$ and $5H^2$ above every later value,
where $F_{\rm init}$ is the initial value. Since
$0\le F(y)-F(z)<H^2$ for large scales, $2H^2<b_H-F(y)\le5H^2$.
The integer offset at $y$ satisfies
\[
 0\le\frac{b_H-F_{\rm init}}{H^2}
      -\left\lfloor\frac{F(y)-F_{\rm init}}{H^2}\right\rfloor\le6 .
\]
In fact the offset equals $\lceil(b_H-F(y))/H^2\rceil\in\{3,4,5\}$ and is offered. The earlier source tests the guessed gain
and distance without knowing the eventual fine level. The logarithmic
shrinkage ensures nesting even at equality of powers.

More precisely, let $\lambda_Q=0$ for the fresh pair and
$\lambda_Q=4(V'-t_Q)$ for the predecessor. Since $m_Q=x+z_Q$, the
allowance from \eqref{i:budget} is
$P_{\rm new}=2x-m_Q-\lambda_Q=x-z_Q-\lambda_Q$. In both cases $V'\ge t_Q=K-a+\theta_0-e_Q>(K-a)/p_0$ since
$e_Q<0.0141$. After the location loss the available power satisfies
\[
 P_{\rm new}\ge K-a-z_Q-4e_Q
 \ge2K-Y-0.112032-\epsilon_*>0.53537 .
\]
Moreover $P_{\rm new}-(\Gcell-2V')\ge3K-2p+\mu-2a-(a+z_Q+4e_Q)>0.024$. Indeed in the predecessor case the net contribution $2V'-4(V'-t_Q)$ is at least $2(K-a+\theta_0)-4e_Q$, while in the ordinary case $2V'\ge2t_Q$. For the density comparison use $Y=3K+4\theta_0-2$ to eliminate $Y$ before rounding. Since $K<0.5615528129$,
\[
 \begin{aligned}
  2K-Y-0.112032-10^{-8}&=2-4\theta_0-K-0.112032-10^{-8}\\
    &>2-4(0.19776)-0.5615528129-0.112032-10^{-8}\\
    &=0.5353751771 .
 \end{aligned}
\]
In particular $P_{\rm new}>0.5353751>0.53172$. The uniform density bound above thus holds through every tested nondeficient parent in the restarted descent. There can be no second density obstruction. The starting count, the slot margin and the lower bound on $V'$ now give the hypotheses of rule~I. 

\textit{Side condition after the restart.} To verify the side condition, a stop of side power at
least $V'$ can occur on a comparable class only at the full
starting mass power $x$. Indeed the later packet occupies only
$E^{o(1)}$ such boxes by travel, including at equality, and
one can group by depth and mass before selection. In the
predecessor case the later packet has span power at most $V'$.
In either case the packet test at $j=x$ and the
volume threshold $M_{\Gcell}(x)\ge x$ from the obstruction calculation
give count power at least $x$. This excludes a deficiency, and
$x>0.53467$ excludes the final mass of rule~I. This finishes
\eqref{iw:exclude2}.

In fact this rules out the entire range $0.054975<z\le\delta+(\beta-4)e'-4q$. The bounds on $z'$ in that range imply
\[
 e=e'+q\le0.056016/2.314<0.0243,\qquad
 z'+2e\le0.056016-0.314e'-12q\le0.056016 .
\]
A fresh pair in the retained portion has $\xi\ge t=K+\theta_0-e>K/p_0$ by regularity. Consequently
\[
 \Gcell-2\xi-K+z'+0.0002
 \le 2p-3K-\mu+z'+2e+0.0002<0
\]
by $3K-2p>0.08017$. This contradicts \eqref{iw:exclude2}.

To conclude, if $z+4e\le\delta$, then $z\le\delta+(\beta-4)e'-4q$, since $e=e'+q$. The previous paragraph forces $z\le0.054975$. But $2e+z\le\delta<0.068979$ and $\xi\ge t$ would give $2-2\xi\le K-z-0.0002$, contrary to \eqref{iw:exclude}. Hence $\kappa_0+\walkrho<K$. The interface price satisfies $r+\kappa_0/2\le0.5+0.5\theta_0+1.5K-1.5\gamma_J<P-0.0001$. If \eqref{iw:prepay} fails at $j=K-e'$, we must have $z\le\delta+(\beta-4)e'-4q$, again implying $z\le0.054975$. Combining $z\le\delta+0.562e$ with $z+3e\le\delta+\mu$ gives
\[
 z\le Z:=\delta+0.562\mu/3.562\le0.068979 .
\]
At $\xi=t$ use $j=K$ and $\kappa_0+\walkrho<K$. Otherwise \eqref{iw:exclude} implies $\xi-t\le e+p-1.5K+0.0001+z/2$. At $j=K-(\xi-t)$ use $\beta K=2+K$ and $e\le(\delta+\mu-z)/3$. The volume residual satisfies
\[
 \begin{aligned}
 2+\kappa_0+\walkrho-\beta j
 &\le \frac{3.562}{3}(Z-z)+\beta(p-1.5K+0.0001+z/2)\\
 &\le\beta(p-1.5K+0.0001+0.068979/2)<-0.025.
 \end{aligned}
\]
The last comparison uses the positive slope $\beta/2-3.562/3$ in $z$ and $z\le Z\le0.068979$. This completes the comparison in every range. All extra selections require a fixed number of depth and dyadic guesses. The two restart cases above give a bounded integer offset on the second grid directly in value units. The charging and thinning arguments thus prove Proposition~\ref{iw:four}.

\subsection{Prescribed decrease in dimension five}\label{iw:5proof}
\begin{proposition}\label{iw:five}
In dimension five the exponent in Proposition~\ref{i:weak} can be taken to be $0.94646$.
\end{proposition}
Keep $p_0=\alpha_5$ and $\beta=2+h/p_0$ for volume calls. For the prescribed decrease problem put
\[
\begin{gathered}
 p=0.94646,\quad\theta=1-p=0.05354,\quad h=\Gcell=2.5,\quad a=2\beta-6,\\
 K_* =0.64289,\quad f_* =0.33937,\quad \epsilon_*=10^{-6},\quad g=0.9935,\\
 g_1=0.9518,\quad g_2=0.9475,\quad b_1=2+h/g_1,\quad \beta_{\rm dec}=2+h/p.
\end{gathered}
\]
Here $K=h/(\beta-1)$ is the threshold inherited from the volume
argument. The lower starting threshold $K_*<K$ uses the improved
registration estimate proved below. In particular $4.79128784<\beta<4.79128785$, $4.64142<\beta_{\rm dec}<4.64143$ and $0.65940<K<0.65941$. Again use \eqref{i:chain} with bottom side power $0.5001$. We write $s$ for the span power of a root pair, $v=s+o(\tau)$ for the square power of the finer mesh, $D_0=\Gcell-hv$ and $q=\min(\theta,s-u)$ for the packet motion allowance at mass $u$. Here and below $\theta$ is local to each normalized state. We distinguish
the top mass $N_0$, root mass $u$, mass $w$ on a path and stopping
mass $x$. In units in which the coarse squared spacing has power one
the raw count power at side power $t$ is $A=5t-\Gcell$. We write $m$ for
the power of the eligible count at this resolution and $z_i$ for that
of the eligible component containing a witness corner. The walk uses
$\walkrho$ for its charge exponent. We write out the coefficient of $\ell$ in
the potential when needed, to distinguish $\rho_{\rm pot}$ from $\walkrho$. We use $\kappa_0=A-m$ for the walk horizon power, reserving $\kappa$ for the threshold in \eqref{ic:potential}. In comparisons between strictly separated exponents $\tau$ may tend to zero arbitrarily slowly, with all discrepancies of logarithmic order $o(\tau)$. Use the measured scales and counts, enlarging upper bounds by vanishing errors before fixing $\tau$ when necessary. The volume comparisons after a transition use the slack convention of \eqref{ic:slack}.

For reference, the rational enclosure used below is
\[
 0.8956439237389600<p_0<0.8956439237389601,\qquad
 \beta=3+2p_0,\qquad K=h/(\beta-1).
\]
Squaring $4p_0+1$ at the endpoints brackets $21$. We use the
comparison rules at the beginning of Appendix~\ref{app:companion}.

When the base changes from $E$ to $E^s$, a power $z$ in the original units becomes $z/s$. In particular an existing additive reserve $\tau$ becomes $\tau/s$. A new application of \eqref{ic:slack} chooses its own reserve in the new base. A normalized argument uses $E$ locally for its base, so that all powers
in an inequality are in the same units. We specify the original units
again at each return to the outer problem.
\paragraph{Smaller requests.}\label{iw:setup} In addition to Proposition~\ref{i:weak} at width exponent $g$, the proof uses width exponents $g_1,g_2$ only within smaller problems. For these tests use the induction on the decrease parameter with target $p$ and reserve $L^{b_{\rm log}}$. Namely a clipped request at height $8S\le D/2$ has expected price at most $\Gamma(8S)^p L(8S)^{b_{\rm log}}$ by induction. Announce the price without $\Gamma$ and execute reciprocally. At scales $S\le E$ this has power at most $p\log_E S+o(1)$ by the maximizing interval convention. For $S=E^\xi$ with $\xi$ bounded below by a positive constant, the difference $(g_i-p)\xi$ absorbs the smaller logarithmic cost for $i=1,2$. This step uses the induction hypothesis at height $8S$ only. In particular we do not assume a bound at exponent $g_i$ for the current problem. All uses below in smaller problems have width powers bounded strictly below one in the original units. For the primary pair we use maximality itself. For later stages of the ordinary volume argument the weaker, already proved $g$ suffices.

\paragraph{Order of the argument.}
The height $D$ orders the induction. Selecting a maximizing interval
of width $E$ and changing the unit of a power are operations on the
analysis of the same trajectory. Neither operation initiates a
recursive request. Keep the following dependencies in mind.
\begin{enumerate}
\item The mixed search uses Lemma~\ref{iw:list-transfer}. Basic
registration \eqref{iw:regbase} uses this same lemma with the original
volume exponent. Both are available before any improved estimate.
\item The elementary screen on page~\pageref{iw:basic-screen} uses
the search criterion of Section~\ref{ic:tree} on the incoming grid.
Together with basic registration it supplies the auxiliary state.
Its inputs are a seed estimate, path bounds, and the cost of reading
earlier decisions. No improvement to \eqref{iw:regbase} is needed.
\item Apply the auxiliary state separately to a smaller decrease
request and to a fresh pair from a completed list. This proves
\eqref{iw:individual} and \eqref{iw:registered}. Only then do we locate
the initial crossing \eqref{iw:cross}, treat ordinary roots and transfer
compressed roots to the next mesh.
\end{enumerate}
In particular the volume iteration used to exclude a failed trajectory
is available from Proposition~\ref{ic:volume} throughout.

\subsubsection{Two forms of the component test}
In dimension five a set of witnesses of mass power $x$ inside the common fine bin can be partitioned by the fine components carrying it in the insets of tiles of side power $d_0>1/2$. Let $j\le d_0-q$ be an available individual parameter on this mesh, $j/p_0<v$. Use a width exponent $g'\ge p_0$ and put $b'=2+h/g'\le\beta$.
We use $g'=g_1$ in the auxiliary state and $g'=p$ in the original
problem. In the applications below
\begin{equation}\label{iw:nu5}
 \nu\ge x+\min(hv,(b'-1)j)-\Gcell .
\end{equation}
Indeed group components by size and visit mass of power $w$. At $w\le j$ their size power is at least $\min(j,\beta j-hv)\ge w+\min(0,(b'-1)j-hv)$. For $w>j$ use \eqref{i:local} from a known seed in the component at a fresh pair. The resulting size power is at least $\min(w,b'w-hv,2w+3d_0-hv)$ since its span power is at least $w/g'$. The radius bound suffices since $w+3d_0\ge4j>(b'-1)j$. The pair radii exceed the relevant spacings since $d_0>1/2$ and $j/g'>1/2$ in the uses of this estimate. Sum the sizes and multiply by $(\psi/H)^5$. The calculation applies to any comparable carrying portion. For the full box take $d_0=t$.

Use \eqref{iw:mixed} also in dimension five for $m\le x-\epsilon_*$, $m\ge B-4\epsilon_*$, with $\walkrho=m-B+8\epsilon_*$, $D_1=D_0$, $V=v$. Require $5t\ge b_1x$ by the width bound, $v>\max(t,x/p_0)$, seed price below $B-8\epsilon_*$, and the following volume bound. Every collection of fine components
carrying a comparable part of the witness mass in the chosen insets
must have volume power at least $x-B+0.00004$ in coarse units.
We use this hypothesis both for a class of coarse components and
for the fine components omitted by recovery. The auxiliary state
in Section~\ref{iw:aux} verifies this hypothesis directly from
\eqref{iw:nu5}. For the original problem, Section~\ref{iw:ordinary}
uses the sharper \eqref{iw:volordinary}. For the tiled version take $\max(0.853x,0.5)<d_0<t$ with $B_1\ge0$. For the full version use $d_0=t$ and no tiling. The additional sufficient conditions are
\begin{equation}\label{iw:mix5}
\begin{aligned}
 &D_0+\walkrho<x,\quad 0.8D_0+b_*+\walkrho<x,\quad \Gcell+k_{\rm vol}+\walkrho<\min(\beta x,2x+3d_0),\\
 &(b_*,k_{\rm vol})=
 \begin{cases}
 (B_1,\max(\kappa_0,5d_0-\Gcell-B_1))&\text{with tiles},\\
 (\kappa_0/2,\kappa_0)&\text{on the full box}.
 \end{cases}
\end{aligned}
\end{equation}
In the mixed case $m\ge B-4\epsilon_*$ the walk has cap power $m-\walkrho=B-8\epsilon_*$. If $m<B-4\epsilon_*$ use the direct component test instead. For a class of component size power $b_c$ and total size power $z_c$, the three direct prices are
\[
 A-z_c,\qquad m-z_c+b_c,\qquad m-\nu .
\]
The first is below $B-8\epsilon_*$ by the seed bound. The second is at most $m$ since $b_c\le z_c$, and the last is at most $B-0.00004-\epsilon_*$ by the useful volume bound. Thus the direct cap $B-4\epsilon_*$ suffices. Even in the mixed case one can handle $b_c\le\kappa_0$ directly, since then $m-z_c+b_c\le A-z_c$. Both prices, including the rounding and fixed multiplicities
of child boxes, fit a common cap of power $B-2\epsilon_*$ at the
parent. Here $k_{\rm vol}$ in \eqref{iw:mix5} is a volume parameter. We use
$k_{\rm par}$ for the dyadic count guess at a passing parent.

In the small-charge case use the discovery and prepayment rules
of Section~\ref{iw:graph}. Restrict the walk to the recovered full
coarse components as there. Its charge can only decrease.
In the tiled version use the same marking rule as in dimension four. The bounds $m\le x-\epsilon_*$ and \eqref{iw:mix5} ensure that, at a fixed depth, completion discards a vanishing fraction of offers before the new pair is chosen. In the full version use the breadth-first kernel alone and a minimum edge cut in the known full components separating estimates at least $3/4$ from estimates at most $1/4$. True thresholds in $[0.4,0.6]$ all give admissible cuts. Averaging over these thresholds gives $O(\sqrt k W)$ edges, since $O(kW)$ edges have an endpoint with $u_i\ge0.4$, their squared differences sum to $O(W)$ by the local conductances, and each edge contributes at most five times its absolute difference. The high side has $O(kW)$ vertices and $\sum b_i=O(W)$ on the low side. In both versions scan the fine adjacencies across the cut and
explore the unmarked active parts reached by this scan. Retain all
active sites at marked owners and all the unmarked active sites
reached. Among fine components projecting to recovered coarse
components, every omitted component lies entirely on the unmarked
side. By unique ownership their combined volume in coarse units is
at most $E^{o(1)}$ times the unmarked slot sum, hence at most
$E^{\walkrho+o(1)}$. Since $\walkrho\le x-B+7\epsilon_*<x-B+0.00004$,
the volume hypothesis excludes comparable omitted mass. This
argument uses only that hypothesis and the first-step inequality
of Section~\ref{iw:graph}. We give the detailed comparison for both
cuts in Section~\ref{iw:ordinary}. For Lemma~\ref{iw:list-transfer} the retained components and their incident cells provide the membership test and cover. For the uniform estimate replace $2.5a_0$ by $3d_0$ and use both volume bounds in \eqref{iw:mix5}.

In either construction there is one list per matched terminal, with
a common fine level specified by the later sources. The union over
tiles is sampled with duplicate cells removed. The preparation powers
are bounded by $m$, $D_0+\walkrho$ and $0.8D_0+b_*+\walkrho$, all strictly
below $x$. The physical volume power is at most $\Gcell+k_{\rm vol}+\walkrho$.
Thus both margins required for item~4 of Lemma~\ref{iw:list-transfer}
follow from \eqref{iw:mix5} with $a=d_0$. Select the two groups only
from the remaining visits after completion. A source attempting the
original walk needs the coarse level and the target gain. The fine
level used to analyze its hits is not an input to that walk.

For the spatial conditions in Lemma~\ref{iw:list-transfer}, use the common padded hierarchy through the tile depths, as in dimension four. The tile side power $d_0>1/2$ exceeds the old spacing power $\Gcell/5=1/2$. In the full case only the outer box needs this clearance. Since the separation in item~4 of that lemma has power $\xi\le v\le1$, $\min(d_0,\xi)>\xi/2$ on the large-separation branch.

For small separation compare side powers in base $\Dana$. Write $r_0=x/p_0-\eta_0/2$ as in the lemma, so the terminal side has power $t/r_0+o(1)$. On the first mesh $V_0=1-\lambda+o(1)$ and $V_0\ge p_0/g-o(1)$ by the short-window estimate. Take the smaller of the usual top side and the terminal side divided by $L^7$. In the latter case a cover of the terminal by $L^{O(1)}$ boxes suffices. Since $5t\ge b_1x$, the resulting side power is at least
\[
 \min\{V_0,t/r_0\}-o(1)
 \ge \min\{p_0/g,b_1p_0/5\}-o(1)>0.815 .
\]
The first component comparisons through mass $\kappa+\ell/2$ in \eqref{ic:root5} use side powers at most
\[
 \kappa+\ell/2+\theta
 \le(h-2(1-p_0)-0.5\lambda-0.5\ell)/3+o(1)\le K+1-p_0+o(1).
\]
Here $K+1-p_0<0.815$ and $K+1-p_0<0.853p_0$. Hence the comparisons fit the shortened top and, on multiplication by $r_0$, their side powers in the original units are strictly below $0.853x$. A compressed root has span power below $0.745V_0$ before the concentrated test, so use a descendant a logarithmic factor wider than the packet for that test if necessary. The replacement terminal has side power at most $0.714V_0+o(1)$. This proves the tile fit throughout. All previous decisions are enforced by the new list itself.

\paragraph{Counting all components on a completed list.}
We record an implication used below, in units in which the coarse squared mesh power is one. Suppose $w\le0.740$ and $t>0.5$ by a fixed margin, $5t\ge b_1 w$, and every carrying component has size power at least $z_0$ with $A-z_0<w$ by a fixed margin. The active count power obeys
\begin{equation}\label{iw:regbase}
 m\ge\min(w,\beta w-\Gcell).
\end{equation}
The assertion applies within a fixed earlier list if membership costs
a bounded number of queries and is constant on active components in
the box. When a previous decision must first be recovered, we include
the inspection cost in the preparation and require its power to be
strictly below $w$. We verify this separately at the only application
with an incoming size test. On a violation by a fixed amount, sample a logarithmic multiple of $1+E^{A-z_0}$ raw positions and explore the active hits with a common cache. Use dyadic guesses rounding the cutoff down and count bound up. Both powers $A-z_0$ and $m$ are below $w$, so prepayment gives the union of all eligible components of at least the cutoff size after negligible initial losses. This is simultaneous by the exponential miss bound for each component. For two lists use the independent tapes for the second key after the first is available. The new membership already includes the old one. In particular we
store the incident cells once and charge no recursive chain of
membership tests. At this common key the discovery price has power
at most $\max(A-z_0,m)<w$, so the sum of the initial losses over a
matched depth is negligible by Lemma~\ref{iw:list-transfer}. Use the padded inset of the box and the containing cells of retained
sites. The complete cells incident to the retained sites are known,
so the key provides uniform sampling after duplicates are removed.
For a witness the incident halo fits by $t>1/2$. Projection and the
rule for inherited faces are as in Lemma~\ref{iw:list-transfer}.
Take a pair after completion. Suppose its span power satisfies $\xi\ge w/p_0-\eta$. We justify this case directly on the frozen list, even in the presence of an earlier restriction. In the padded box the useful fine volume has physical power at least $w+\min(3t,h\xi)$ by \eqref{i:two}. All contributing positions project to the retained components. A uniform draw from the list of incident cells followed by a uniform nested point therefore gives a reciprocal hit probability of power at most $m+\Gcell-w-\min(3t,h\xi)$. The earlier group and the visit estimate imply
\[
 2w+\min(3t,h\xi)\le m+\Gcell.
\]
A violation of \eqref{iw:regbase} gives $m+\Gcell<\beta w$ by a fixed margin. If $3t$ is minimal, then $3t<(\beta-2)w<3w$ and $m\ge2w+3t-\Gcell>5t-\Gcell$, impossible. The other branch gives $m\ge\beta w-\Gcell-h\eta$, again impossible for $\eta$ sufficiently small compared with the margin. For $\xi<w/p_0-\eta$ the registered stars have volume power $m+\Gcell<\beta w$ with fixed slack. Apply the small-span case of Lemma~\ref{iw:list-transfer} at height power $w/p_0-\eta/2$ without tiles. Here the registered mesh itself plays the role of $\psi$, with $V=1$, $w/p_0<1$ and no extra coarse strip. The side bound $t>1/2$ gives the required clearance. Choose $\eta$ also to satisfy item~4 of the lemma for $x=w$ and $\omega=m+\Gcell$. The preceding top calculation applies with $w$ in place of $x$. This proves \eqref{iw:regbase} without invoking the next improvement.

\paragraph{An elementary screen on passage to a finer grid.}\label{iw:basic-screen}
We give the calculation once, before selecting the auxiliary state.
Use $E$ for the current base and let $\chi=10^{-4}$. Suppose that
the selected terminals have mass power $x=B-c_0$, with $c_0>0$
bounded away from zero. Their side powers are strictly below $s$
with fixed slack. The incoming decisions and path estimates must
support \eqref{ic:density} through the terminal. Use a common level
in the later bin and a nested fine grid as in Section~\ref{ic:transfer}.
Assume that any necessary inspection of an older decision is already
paid for in the fixed part of \eqref{ic:terminal}. Specifically its
power must be below $m+c_0$ by fixed slack, where $m$ is the
eligible coarse count power at the terminal. This includes inspecting
sites for components that carry no witness.

For $m\ge x-\chi$ assume $A-z_i<B-2\chi$ with fixed slack on the
carrying components and put $Z=(A-B+2\chi)_+$. For $m<x-\chi$
assume instead $A-z_i<m+c_0-2\chi$ with fixed slack and put
$Z=(A-m-c_0+2\chi)_+$. The two branches may be applied separately.
Set $S_0=2^{\lfloor Z\log_2 E\rfloor}$. Every carrying component
has at least $S_0$ vertices, including when $S_0=1$. In both cases
\[
 A-Z\le m+c_0-\chi .
\]
This last bound follows on the first branch from
$B=x+c_0\le m+\chi+c_0$, and on the second directly from $Z$.

To see how this pays for the search, group the eligible components by
size and assigned volume as in \eqref{ic:noexcess}. If a class of
total size at least $S_0$ has normalized fine volume power
$\nu\ge-c_0+\tau$ on a comparable set of terminals, select one such
class per terminal and group the guesses by dyadic ranges. Write $z$
for its total size power. The raw seed cost has power at most
$A-z\le m+c_0-\chi+o(\tau)$, and $x+(-\nu)_+\le B-\tau$ for small
$\tau$. These bounds give \eqref{ic:terminal}, with the preceding
inspection included and no residual individual seed test. Hence the
search criterion contradicts the earlier visit count. This argument
uses only the incoming decisions, the bound on $A-Z$, the path estimates and the paid inspection. The assumption on the sizes of carrying components is needed to keep witnesses after screening. It plays no role in excluding excess volume, which applies even to a class without a witness. We may therefore retain comparable
mass on terminals where every such class satisfies the strict upper
bound in \eqref{ic:noexcess} with $c_0$ in place of $c_*V$.

On the smaller-count branch, reject components below $S_0$ by size
alone. The charge for these rejections has power at most $m<x-\chi$,
by caching. On the larger-count branch, use the two cutoffs of
Section~\ref{ic:transfer} with powers $Z$ and $\min(Z,\zeta)$ and
reciprocal calibration density of power $Z+c_0$. Use the size test
alone when $Z\le\zeta$. The calculation of \eqref{ic:newcount}
bounds the enlarged fine count power on either branch by
\[
 \Gcell-hs-c_0+3\tau .
\]
Indeed, classes of total size below $S_0$ have combined size at most
$E^{Z+o(\tau)}$. On the larger-count branch write
$p_{\rm cut}=E^{-Z-c_0+o(\tau)}$ for the calibration density.
When $Z>\zeta$, only components with $p_C\le4p_{\rm cut}$
contribute from these classes. When $Z\le\zeta$, every component
in these classes fails the size test and is excluded from the good
sites. Those with $p_C\le p_{\rm cut}$ still enter the enlarged
count, but their combined normalized volume is at most
$E^{Z+o(\tau)}p_{\rm cut}=E^{-c_0+o(\tau)}$.
If $Z=0$ then $S_0=1$ and there are no such small classes.
On the smaller-count branch the small classes contribute nothing.
Dividing the volume bound for the other classes by the
calibration density gives a bound $E^{Z+2\tau}$ on the total size of
components above that density, including the small classes. As in
\eqref{ic:charge}, the larger-count branch therefore requires
\[
 Z+2\tau+o(\tau)<x,\qquad
 2Z+c_0-\zeta+2\tau+o(\tau)<x
\]
for the verification charge, with the second inequality required only
when $Z>\zeta$. The first pays for the cached inspections and the
second for calibration on components of size at least the preliminary
cutoff. Whenever the inequalities hold with fixed slack, the exceptional
visits excluded for this account have negligible mass. The elementary
screen needs neither a strengthened count nor any estimate from the
outgoing grid.

\subsubsection{A first state with a larger active count}\label{iw:aux}
We need one exception to the potential requirement in \eqref{ic:invariant}. Normalize by the first mesh-square power and retain the rank, motion, individual and typical path hypotheses in \eqref{ic:paths}, as well as both strict top inequalities of \eqref{ic:invariant}. Allow a completed list or a preceding size test. In the latter case we
require the individual path test in \eqref{ic:density} wherever needed.
At boxes to be inspected before registration, inspection must cost
strictly less than the mass power. At a terminal it must fit the cap
used there, including the seed allowance for the elementary screen.
These inspection bounds are inputs to this argument. We check them
in the original units or their specified rescaling in
Section~\ref{iw:incoming5}. Write $N_0$ for the top mass power. In this paragraph assume
\begin{equation}\label{iw:auxrange}
\begin{gathered}
 0.044<\theta<0.0953,\qquad 0.070<\ell<0.335,\qquad
 \kappa=(\Gcell-5\theta-2\ell)/3-4\tau,\qquad U=\kappa+\ell/2,\\
 0.531<\kappa<0.656,\qquad 0.66004<U<0.740 .
\end{gathered}
\end{equation}
The required component tests fit if the available top and any old tiles have side powers greater than $\max(U+\theta,0.7622)$, with the stated padding. For larger boxes delete edges crossing old tile faces and use only pointwise membership for rank and density. When a root is wider than these scales, its concentrated component test below uses a heaviest padded descendant containing the packet up to logarithmic factors, of side power at most $0.7622$. Use width exponent $g_1$ or smaller in this state. The top can have negative potential. We show that any failed trajectory in these ranges is impossible.

Start ascending at mass threshold $K$. For $K\le w\le U$ the individual estimate and motion give
\[
 A-z_i\le\max\{4w+5\theta-\Gcell,(5-\beta)w+5\theta\}\le \kappa+o(1)<w-0.003
\]
since $4U+5\theta-\Gcell=\kappa-12\tau$ and $(\beta-1)U>\Gcell$. Thus \eqref{iw:regbase} gives $m\ge w-o(1)$ and hence $f<\kappa$ up to $U-0.00001$. Use the first crossing of $\max(\kappa,w-\ell-\tau)$ or the top as in \eqref{ic:pathcost}. Then
\begin{equation}\label{iw:auxroot}
 u\ge U-0.00001,\quad B\ge 2U-u-o(\tau),\quad B\ge\kappa+\tau-o(\tau),
 \qquad f_Q\le B-\tau+o(\tau).
\end{equation}
Indeed at a crossing $2B\ge4U-2u+12\tau-o(\tau)$ and $B\ge u-\ell-o(\tau)$. Taking the larger of $2U-u+6\tau$ and $u-\ell$ gives at least $\kappa+3\tau$ before the $o(\tau)$ errors. At a default top $B\ge u-\ell-o(\tau)$ and $u>\kappa+\ell$ by a fixed margin, which give both required lower bounds. At margins of order $\tau$ use the shared verification search of
Section~\ref{ic:tree}. For component searches at a passing terminal
use \eqref{ic:terminal}. For a capped search over its children use
the fixed-cap argument on page~\pageref{ic:fixedcap}. All extra costs of subpower size in this proof, including the graph estimates, occur only at fixed margins in terminal prices or preparation costs. Select the root pair with $s\ge u/g_1$ in limiting powers, $q=\min(\theta,s-u)$.

\paragraph{Ordinary root of the auxiliary state.}
Suppose $D_0\le B-0.00005$ in limiting powers. From $K$ descend to the first child $Q$ with
$d_Q<E^{-\epsilon_*}\sigma(Q)$ or to the box of mass power
$0.545$ if earlier. Test the endpoint if reached and resolve
equality in limiting powers by the actual counts. Write $x$ for the mass at the stop. The bottom is excluded since $5t\ge b_1x$ gives $t>0.504$. The last parent has count power at least $x-\epsilon_*$ up to logarithmic errors. The additional parent densities and the coarse seed price at the stop are bounded by
\[
 4K+5\theta-\Gcell+2\epsilon_*<\kappa-0.0024,
\]
using $4(U-K)>0.00252$. To charge the stopped child at its parent, group by the parent depth
and dyadic eligible count $k_{\rm par}$. The child ratio makes the
parent mass power $x$ up to $o(\tau)$. Take $Q_{\rm cap}$ of power
$B-2\epsilon_*$ for the bounded set of children together. The parent
count gives
\[
 x+\log_E(Q_{\rm cap}/k_{\rm par})
 \le B-\epsilon_*+o(\tau)<B-\tau .
\]
The fixed-cap argument applies with this last parent as target.
The child test has fresh coins, and its cap includes the necessary
inspection even on wrong guesses. Only searches with a fixed
positive success probability on the matched child are needed here.
If the parent is the root, perform the same bounded set of tests
directly. Here $t\le x+q<v$ with fixed slack since $u>K+0.0006$ and at sides at least $s$ a typical packet box has mass power $u$. All active fine sites found inside the inset are useful.

Use the direct fine sample if $4t+q-hv\le B-0.0001$ and $t-q\le0.55$. The individual estimate at $t-q$ fits since $0.55<0.84v$ and the other raw price $(5-\beta)(t-q)+5q$ is bounded by the same coarse seed estimate. Otherwise put
\[
 j_0=\max\{0.500,(2.5004-B)/(b_1-1)\}<0.544 .
\]
Then $t>q+j_0+0.001$. Indeed when $t-q\le0.55$, the failed price gives $4(t-q)>B+hv-5q-0.0001$. Before subtracting $0.0001$ the right side is at least $2U+1.5u-2.5q>2.0718$. Multiplying by $(b_1-1)/4$ and adding $B$ gives at least $(1+0.875(b_1-1))U-0.625(b_1-1)q-0.0001>2.53$. This handles both branches. For the full box and for tiles at side powers at least $q+j_0$, \eqref{iw:nu5} yields
\[
 \nu\ge x+\min(hv,(b_1-1)j_0)-\Gcell\ge x-B+0.00004 .
\]
This holds for any comparable subcollection, including those
omitted by the cut, since the size and mass grouping for
\eqref{iw:nu5} applies to that subcollection itself. Thus recovery
in the auxiliary state uses neither \eqref{iw:individual} nor
\eqref{iw:volordinary}. Here $j_0<0.84v$, $j_0/g_1>0.525$ and $q>0.03$. At $x=0.545$ with $B\le0.546$ the raw test already works since $4x+2.5q-2.5u-B\le 2.18+0.23825-5U+1.5B<-0.06$. For $B>0.546$ at this endpoint and $m\ge x-\epsilon_*$ apply the density
test at the child itself. The seed price is below $B-0.0024$, so
$x+A-z-m<B-0.0024+\epsilon_*$ for the carrying class of total
size power $z$. Also $x<B$ with fixed slack and
$x-\nu\le B-0.00004$ by the preceding volume bound. Thus this
particular child uses \eqref{ic:terminal} directly. It remains to handle deficient stops. After the direct tests preceding \eqref{iw:mix5},
\[
 m\le x-\epsilon_*,\quad B\le x+4\epsilon_*,\quad v>x/p_0+0.00001,\quad
 \Gcell+\kappa_0+\walkrho=5t-B+8\epsilon_*<\beta x-0.002 .
\]
Indeed $\Gcell-hx/p_0\ge K\ge x$. Together with $D_0\le B-0.00005$ and $B\le x+4\epsilon_*$ this gives $h(v-x/p_0)\ge 0.00005-4\epsilon_*$. Also $(5-\beta)x+5q\le4K+5\theta-\Gcell$.

Use the full version of \eqref{iw:mix5} when $0.8D_0+(A-x)/2\le B-0.0001$. This pays the interface since $(m-x)/2<0$, and $2t<2x+B-0.001$ gives the remaining volume inequality. Otherwise $t>0.94x$, since $(3.7x-\Gcell)/2<-0.029$. Indeed, $t\le 0.94x$ would give
$0.8D_0+(A-x)/2\le 0.8B+(3.7x-\Gcell)/2$. On the remaining branch,
\[
 B-0.0001<0.8D_0+(A-x)/2
       \le 0.75-2u+q/2+2x .
\]
Substituting $v\ge u+q$ and $u\ge2U-B$ into the failed comparison gives
\[
 2x\ge4U-B-0.75-0.5q-0.0001,\qquad 2B-0.8D_0\ge4U-2+2q .
\]
Set $d_0=\max(0.94x,q+j_0)$ and $B_1=B-0.8D_0-0.001>0$. Here $3d_0>hx/p_0$ and
\[
 5d_0<(\beta-1)x+2B-0.8D_0-0.002 .
\]
For $0.94x$ use $(5.7-\beta)K<0.600<1.2B-0.002$. For the other branch the difference before subtracting $0.002$ is at least
\[
 1.89564(4U-B-0.75-0.5q-0.0001)+4U-2-3q-5j_0>0.04 ,
\]
evaluated at $U=0.66004$, $q=0.0953$, $B=0.660$. This expression uses the lower bounds on $2x$ and $2B-0.8D_0$ above. It increases with $U$ and decreases with $q$. Its slopes in $B$ are $-1.89564$ and $-1.89564+5/(b_1-1)$, both negative, and $B\le x+4\epsilon_*\le K+4\epsilon_*<0.660$. Indeed $3d_0>hx/p_0$ makes $\beta x$ the smaller volume ceiling.
For the second entry of $k_{\rm vol}$ use $m\le x-\epsilon_*$ to obtain
\[
 \Gcell+(5d_0-\Gcell-B_1)+\walkrho
 \le5d_0+x-2B+0.8D_0+0.001+7\epsilon_*<\beta x .
\]
For an explicit endpoint check in the last comparison, at
$B=0.660$ the larger entry in $j_0$ is
$1.8404/(b_1-1)<0.508$. Thus even after replacing $j_0$ by $0.508$
the lower bound on the difference exceeds
\[
 1.89564(2.64016-0.660-0.75-0.04765-0.0001)
        +2.64016-2-0.2859-2.540>0.04 .
\]
The other entry was checked above. These are the tiled inequalities of \eqref{iw:mix5}, which exclude the ordinary root.

\paragraph{Compression in the auxiliary state.}
Suppose $\Gcell-hs>B-0.00005$. At a default top $B\ge u-\ell-o(\tau)>\Gcell-hu/g$ by the strict top comparison. Since $s\ge u/g_1$ in limiting powers and $hu(1/g_1-1/g)>0.00005$, this contradicts compression. By \eqref{iw:auxroot},
\[
 \begin{gathered}
 5(t_J-s)\ge3u+\kappa-\Gcell-0.0001>0,\qquad
 u\le\frac{2.50005-2U}{h/g_1-1}<0.7255,\\
 B>0.59458,\qquad 0.693<s<0.7622.
 \end{gathered}
\]
Concentration as in Section~\ref{ic:compressed} gives $m_J\ge u$, since $u>K$ and the cap $0.84$ fits. Hence $B\le u$. Put
\[
 c_0=0.0005+((4.836-7u)/8)_+,\qquad x=B-c_0 .
\]
On each piece $x>0.594$ by $B\ge2U-u$, and $\theta_c=s-u\le1.00002-0.8U-0.6u<0.076$. Use packet travel on the additional path below $K$, if needed, and at the terminal. At the relevant masses $w\le u$ with $t\le w+\theta_c$ the individual seed satisfies
\[
 A-z_i\le\max(\Gcell-4U+u,5-4U-(\beta-2)u)+0.0001<0.586 .
\]
This follows by substituting $s\le1-0.4B+0.00002$. Therefore \eqref{iw:regbase} applies from $0.594$ with $t\ge b_1(0.594)/5>0.549$. The increasing density term is below $0.586$, while the other term satisfies
\[
 \Gcell+5\theta_c-ax-B\le7.5001+(a-2)u-2(3+a)U+ac_0<-0.025 .
\]
To check the last inequality, set $U=0.66004$ and use
$c_0=0.0005+\max(0,(4.836-7u)/8)$. The right-hand side is
the maximum of two affine functions, of slopes $a-2$ and
$a/8-2$. Their maxima occur at $0.7255$ and $0.66003$,
respectively. Substitution gives the two upper bounds
\[
\begin{aligned}
 7.5001+(a-2)0.7255-2(3+a)0.66004+0.0005a&<-0.025,\\
 7.5001+(a-2)0.66003-2(3+a)0.66004+0.02747375a&<-0.025 .
\end{aligned}
\]
Here $a=2\beta-6$, so the lower endpoint for $\beta$ gives the
larger expression in each line. If $m_T<x$, the seed price minus $m_T+c_0$ is at most
$\max\{(4-\beta)x+5\theta_c-c_0,\Gcell+5\theta_c-ax-B\}<-0.02$.

Apply the elementary screen on page~\pageref{iw:basic-screen} with
$2\chi=0.0002$, split at $m_T=x-0.0001$, and preliminary power
$\zeta=0.166$. Indeed $t\le x+s-u\le s-c_0$,
$A-z_i<0.586<B-2\chi$ and, on the smaller-count branch, the
last display gives $A-z_i<m_T+c_0-2\chi$ with slack. The density
bounds hold through the terminal, and the inspection condition is
the one specified at the start of this auxiliary argument. For a positive cutoff on the large-count branch,
\[
 Z\le \Gcell-5u+2B-5c_0+0.0003<0.43,\qquad
 2Z+c_0-x\le5-7u-8c_0+0.0006<0.162 ,
\]
using $B\le u$ on the two pieces. Thus both verification costs fit since $Z<x$ with fixed slack
and $0.162<\zeta$. The smaller-count branch is covered by the
cache estimate of the elementary screen. This proves the count
transfer from \eqref{iw:regbase} without using the improved
registration below.

Pass to mesh-square power $s$ with top mass $x$, motion $s-u+\tau$ and $\ell'=0.00005+(\Gcell-B-hs)_+$. The enlarged count bound $\Gcell-hs-c_0+3\tau$ fits. In the update of Section~\ref{ic:update}, the potential is at least
\[
 \frac{\beta+2}{3}\big((\beta-2)u+B-\Gcell\big)-0.0003 ,
\]
by substitution, since $0\le \ell'-(\Gcell-B-hs)\le0.0001$ up to vanishing errors. The parenthesis is at least $(\beta-1)U-\Gcell-0.00002>0.0023$. Further $\ell'/s<0.16$, since $\ell'\le \Gcell-2U+u-hs+0.0001$, and $(1-g)s<s-u$. Both strict top inequalities follow from
\[
 (4B-\Gcell+5(s-u))/3-c_0>0.01,\qquad \Gcell-B+0.0001<(1+h/g)x.
\]
For the first use $B\ge2U-u$, $s\ge u/g_1$ at the upper endpoint of each piece. For the second use $B>0.59458$, $x>0.594$.

We check the exceptional initial mesh ratio in the history argument of Section~\ref{ic:transfer}. If this next ordinary state compresses, its normalized parameters satisfy $\bar u\ge\bar U=\bar\kappa+\bar \ell/2$ by \eqref{ic:root5} and $\bar B\ge2\bar U-\bar u$ by the same crossing identity as in \eqref{iw:auxroot}. Include the $g_1$ width comparison at this root. Thus $(1+h/g_1)\bar U\le h$ and $\bar U<0.690$. But
\[
 3s\bar U\ge3.75s-1.25-5(s-u)+B/2-0.0001\ge10s+10U-12.5004 ,
\]
using $u\ge2U-B$, $B\le \Gcell-hs+0.00005$. Hence $s<0.745$ if a further compression occurs. The top side power exceeds $0.549>0.714(0.745)$. Both preliminary price differences
\[
 4(0.714)+0.078-2.334/0.745+0.0025,\qquad
 (5-\beta)(0.714)+\beta(0.078)+2.5-2.334/0.745+0.0025
\]
are below $-0.08$. For the older grid use
$5(0.498)-(5-2.5(0.663)-0.056)(0.745)>0.04$ and $0.834(0.745)(0.742)<0.498$.
Even without a further compression, the comparison at small sides has available individual parameter at least $j=0.5-0.0005s-\max(s-u,0.078s)$, within cap $0.84s$. Here $j-0.166-\ell'>0.01$ and $\beta j+B-2.6661>0.01$. For the $s-u$ term substitute $s\le1-0.4B+0.00002$ and $B\ge2U-u$ into the last expression, which then increases in $u$ from $0.66003$. Use $s<0.7622$, $B>0.59458$ for the other term. This verifies the initial history checks. If there is an incoming size test the additional checks are given in Section~\ref{iw:incoming5}. All further comparisons are those of the terminating induction of Section~\ref{ic:update}.

\subsubsection{Improvements for an individual source and a completed list}\label{iw:individ}

In the original interval use $q=\theta$ or the packet allowance $q=\min(\theta,s-u)$, made simultaneous by the exclusions in Section~\ref{ic:local}. Set
\[
 \begin{aligned}
 d_{\rm ind}(j,q)&=\min(0.092,0.74625j-6.4625q), && 0.512\le j\le0.670,\\
 d_{\rm reg}(w,q)&=\min(0.099,0.74846w-6.46026q), && 0.546\le w\le K .
 \end{aligned}
\]
The individual bounds below are simultaneous on the surviving visits. More precisely, on each relevant packet first remove the exceptional visits at all the required depths as in \eqref{ic:individual}, before choosing terminal boxes. The window argument below makes this loss smaller than any prescribed inverse logarithmic fraction. When both the original and packet bounds are needed, use the common survivors, applying the exclusions on the joint measure as in Section~\ref{ic:update}.

For the first comparison take the side used by the individual test to have power $j+q$ up to logarithms, with a mesh of square power $v>j+q$ by fixed slack. For a smaller padded test box of side power $t\le j+q$ require
the same clearance for the fitted clip as in \eqref{ic:localprice}
and $j\le u-(s-t)_+$ for the available packet. The whole interval
corresponds to $(u,s)=(p,1)$. We claim
\begin{equation}\label{iw:individual}
 z_i\ge\min(j,\beta j+d_{\rm ind}(j,q)-hv).
\end{equation}
Also the two volume and spacing conditions in \eqref{iw:prepay} may be replaced by
$\Gcell+\kappa_0+\walkrho<\beta j+d_{\rm ind}(j,q)$ and $v>j+q$ in this test, keeping the cumulative discovery bound.

For registration, consider the padded boxes on the retained paths
in the original interval. A box of mass power $w$ in the indicated
range has side power $t$ satisfying the width comparison and
$t\le w+q$. The witnesses are in the common original mesh bin.
On this mesh take $q=\theta$, or take $u\ge0.6429175$, $w\le u$ and $s\ge u/p$ for the packet choice. Thus $q>0.036$ and $w/(w+q)\le p$. We claim
\begin{equation}\label{iw:registered}
 m\ge\min(w,\beta w+d_{\rm reg}(w,q)-\Gcell).
\end{equation}
This conclusion also holds for the count power $m$ of a completed
list carrying a comparable part of the box mass, under the following
conditions. The key, sampling, membership, padding and availability
requirements are those in items 1--3 of Lemma~\ref{iw:list-transfer}
on the original mesh $H$, with the volume comparison replaced as
specified below.
\begin{itemize}
\item A common key names the box, grid, level, all earlier decisions
and the prescribed preparation. Every source using the key can
specify it from its record and the finite menu. The preparation costs
strictly less than power $w$. Remove its initial offers before
selecting the pair. For successive preparations use separate tapes
and start the next account after the previous one is ready.
\item The frozen list retains whole active components in the permitted
box. It incorporates all earlier restrictions. A pointwise test costs
a bounded number of queries. Each witness has an eligible corner,
and the complete incident $H$-cells of eligible vertices are stored
without duplicates. They admit uniform sampling and enumeration of
nested positions without further queries. Their volume power is at
most $m+\Gcell$.
\item Use the prescribed padding on every depth, with the clearance
for the original mesh and incident halo. All local component tests
must fit with their halos inside the working region. We check this
fit below at the new scale. No list or partition face supplies an
admissible exit.
\end{itemize}
In particular we do not impose the smaller volume ceiling $\beta w$
of Lemma~\ref{iw:list-transfer} in this strengthened comparison.
We prove the new ceiling by a fresh pair and the auxiliary state.

\paragraph{Numerical conditions for the first state.}\label{iw:first-check}
We check two sets of inputs to Section~\ref{iw:aux} before giving
the two constructions. In this calculation $V$ is the power of a
new squared mesh in the original units. Normalize by $V$. The top
mass is $N_0=r$, the motion allowance is $\theta'=1-R$, and the
excess count allowance is $\ell=(\beta-2)R-h+\eta$. In both cases
the top count minus the mass, in powers, is bounded by
$(\beta-2)r-h+d_*/V$. The choices below increase this bound when
$R>r$ and leave the mass unchanged.
\begin{enumerate}
\item For the individual test let $0\le q\le0.05354$,
$d_*=d_{\rm ind}(j,q)$, $j'=j-\gamma$ with
$0\le\gamma\le10^{-7}$, and $j'/g_1\le V\le j+q$.
Take $R=r=j'/V$ and $\eta=d_*/V$. Thus the perturbation of the
trial count leaves $d_*$ fixed.
\item For registration let $j=w$, $d_*=d_{\rm reg}(j,q)$,
$j/p\le V\le((\beta-2)j+d_*)/h$, with $q$ as in
\eqref{iw:registered}. Take $r=j/V$,
$R=\max\{r,j/(j+q)\}\le p$ and $\eta=d_*R/j$.
\end{enumerate}
Allow vanishing errors in the following comparisons. We have
\[
 0.905<R\le0.9518,\qquad 0.0637<\eta<0.1752,\qquad 0.085<\ell<0.333 .
\]
Indeed $R\ge0.5119999/0.56554>0.905$ in either case. Both
improvements satisfy
\[
 \frac{d_*}{j}\ge
 \min\{0.092/0.670,\ 0.74625-6.4625(0.05354)/0.512\}.
\]
The second entry is smaller and its product with $0.905$ exceeds
$0.0637$. For the upper bound use the larger of
$0.092(0.9518)/0.5119999$ and $0.099p/0.546$. Substitution gives
\[
 3\kappa=2.5-(2\beta-9)R-2\eta,\qquad
 3U=(6-\beta/2)R-1.25-\eta/2
\]
up to vanishing errors. The two corners with $R,\eta$ both maximal
or both minimal give $0.531<\kappa<0.620$. Use the upper endpoint
of $R$ and lower endpoint of $\eta$ for $U<0.720$ and
$U+\theta'<0.765$, since $3(U+\theta')=(3-\beta/2)R+1.75-\eta/2$.

The lower bound on $U$ needs the relation between $R$ and $\eta$.
Both formulas give $d_*\le0.74846j-6.46026q$. With $a_U=6-\beta/2$
we have $a_U-0.74846/2>3.2301260$, whence
\[
                 a_U j-d_*/2\ge3.230125j+3.23013q .
\]
For registration multiply by $R/j\ge1/(j+q)$. For the individual
test subtract $a_U\gamma$ first and divide by $V\le j+q$. The
numerator remains positive. Thus in both cases
\[
 3U\ge 3.230125-1.25-\frac{3.605(10^{-7})}{0.512}>3(0.66004)
\]
in the limit. In particular this comparison survives the full
declared perturbation, including at the endpoints of the interval for $j$.

For the top comparison $\Gcell-hr/g<r-\ell$ use $\Gcell=h$ and
$r\ge h/(\beta-2+0.099/0.546)>0.841$ for registration, or
$r>0.905$ otherwise. Indeed $h+0.333<(1+h/g)0.841$.
Finally $3(\kappa+\ell)=(\beta+3)R+\eta-5$ to working accuracy.
At $r=R$ use
\[
 (\beta+0.092/0.5119999)0.9518<5,\qquad
 (\beta+0.099/0.546)p<5 .
\]
For $r<R$ and $w\le0.600$ use $R\le0.600/(0.600+0.036)$
and $\eta/R\le0.099/0.546$, giving $\kappa+\ell<0.841$.
Above $0.600$ use $R\le p$ and $\eta/R\le0.099/0.600$ to get
$\kappa+\ell<0.845<h/(\beta-2+0.099/0.600)$. This proves
$r>\kappa+\ell$ and completes the check of \eqref{iw:auxrange}.

\paragraph{A decrease search with a larger volume allowance.}
We first prove the algorithmic statement needed for \eqref{iw:individual}.
The trial count will be smaller than the price allowed at an individual
visit. The region may be too large for the initial rank argument of
Proposition~\ref{ic:volume}.

\begin{lemma}\label{iw:small-request}
Work in dimension five under the induction hypothesis for heights at most
$D/2$ in Section~\ref{iw:5proof}. Use the scales $E\le D$ of
Section~\ref{i:preliminary}, with $\log_E L=o(1)$ and
$L(8E)^{b_{\rm log}}=E^{o(1)}$. Suppose
\[
 0.512\le j\le0.670,\quad 0\le q\le0.05354,\quad
 d_*=d_{\rm ind}(j,q),\quad \sigma>0 .
\]
Let $T=E^{j+q+o(1)}$ and $8T\le D/2$. Consider a decrease search
of Section~\ref{i:common} at height $T$ with a given source and a
$1$-smooth objective on the physical cube. The known region is a union
of cells of a defining mesh of spacing at least $\sqrt T$, has diameter
at most $4T^{A_{\rm diam}}$ for fixed $A_{\rm diam}\ge2$, and satisfies
\[
             \operatorname{vol}(\Omega')\le E^{\beta j+d_*-\sigma}.
\]
For fixed $0<\gamma\le\min(10^{-7},\sigma/5)$ put $j'=j-\gamma$.
For all sufficiently large scales, an attempt with
$\lceil E^{j'}\rceil$ trials succeeds with probability at least $1/2$
at unconditional expected cost $O((1+\Gamma)E^{j'+o(1)})$.
The conclusion holds uniformly for fixed slack, allowing dyadic
rounding of the height and trial count.
\end{lemma}
\begin{proof}
Write $n'=\lceil E^{j'}\rceil$. Initialize with the better of the
source and the best of $n'$ uniform grid samples as in
Section~\ref{ic:trials}, with $T$ in place of $D$. Check for the
requested decrease from the given source at initialization and after
each move. Stop on any valid answer, including this decrease. Thus
on failure every visit lies in one value interval of width $T$.
We never need an enclosure based on the rank of the initial sample.
The usual small-rank calculation at volume power $\beta j+d_*$ would
require $(\beta-2)j+d_*\le h(j+q)$ even before the reduction of $j$.
Here $j/(j+q)>0.905>p_0$ and $d_*>0$.

Use the remaining plans of Sections~\ref{ic:trials}--\ref{ic:update}
and the auxiliary tests of Sections~\ref{iw:graph} and~\ref{iw:aux}.
At this stage individual components use \eqref{ic:individual},
and completed lists use \eqref{iw:regbase}. Neither
\eqref{iw:individual} nor \eqref{iw:registered} is used.
A short-window test at scale $S\le T/32$ uses height $8S\le D/2$
and the price in Section~\ref{iw:setup}, with the bounded-width
convention preceding \eqref{ic:short}. Local volume calls use
Proposition~\ref{ic:volume}. Check the region, mesh and diameter
requirements before calling a subroutine.

For a surface test use the refinement parameter of
Section~\ref{ic:trials} with cap $T^{p_0}$. Since
\[
 \frac{j'}{j+q}\ge\frac{0.5119999}{0.56554}>0.905>p_0,
\]
we have $T^{p_0}\le n'$ for large scales. The three bounds for the
number of refined vertices are $O(n')$, $O(n'T^{p_0/2})$ and
$O(n'T^{h(1-p_0)})$. Each has square root $O(n')$, since
$h(1-p_0)<p_0$. There is at most one final enclosure.
Reciprocal execution pays for each ordinary trial, including failed
subcalls. The first offers pay for preparations as in
Section~\ref{iw:graph}, with $n'L^{O(1)}$ total work. Including
initialization gives the asserted expected price before any
selection of witnesses.

Suppose the success bound fails along a subsequence. Take a failed
run satisfying the simultaneous estimates, which hold with probability
$1-o(1)$. For widths of positive limiting power, the smaller-height
logarithms are absorbed by $g_1-p>0$. For smaller widths one may
keep the common factor $E^{o(1)}$. Cover widths above $T/32$ up to
$T$ by a bounded number of windows of a dyadic width between $T/64$
and $T/32$. The five-block argument now gives a pair of mass power
$j'$ on each side, with separation power
\[
                       j'/g_1\le V\le j+q .
\]
No upper bound on $j'/(j+q)$ was assumed to obtain this inequality.
Choose the first mesh, bin, padded shift and top as in
\eqref{ic:initial}. The top side has power $V$, and the selection
costs only fixed logarithmic factors. More precisely the first
mesh has $H^2\asymp s_{\rm pair}/L^{12}\le T/16$. Use $H^2$
as the base for basic registration and Lemma~\ref{iw:list-transfer},
with physical height $T$. Thus the normalized squared spacing is
one, and the level and nesting requirements concern this actual mesh.

Since $\sigma-\beta\gamma>0$, the volume is strictly below power
$\beta j'+d_*$. At the resolution selected by the pair, a separate
uniform probe has at most power $\beta j'+d_*-hV$ possible positions.
All active sites in the selected top give the prescribed gain from
the earlier group. By \eqref{ic:count} the top count has power at
most $\beta j'+d_*-hV-j'$. In base $E^V$ this gives
\[
 r=j'/V,\qquad N_0=r,\qquad \theta'=1-r,\qquad
 \eta=d_*/V,\qquad \ell=(\beta-2)r-h+\eta .
\]
Travel and the individual exclusions on the joint later group give
\eqref{ic:paths}. There is no preceding membership test. The numerical
comparison just proved for $R=r$ verifies \eqref{iw:auxrange} and both
strict top inequalities. The top has normalized side power one,
so it contains all required smaller tests. Section~\ref{iw:aux}
excludes this failed trajectory. All margins are uniform over the
stated ranges for fixed $\sigma,\gamma$. An offending sequence of
rounded parameters would have a convergent subsequence satisfying the
same comparisons.
\end{proof}

\paragraph{Implementing the offer and proving \eqref{iw:individual}.}
The outer algorithm guesses the mesh, the component cutoff, the
height, the trial count and a dyadic price $Q$ before the probe.
It need not know $j,q,\sigma$ or the maximizing interval. For each
guess execute with probability $1/Q$ and stop the fresh computation
after $\lceil C(1+\Gamma)Q\rceil$ queries. Geometry checks and all
failed work count against this cap. Even an incorrect guess therefore
costs $O(1+\Gamma)$ in expectation conditional on its selection.
Check the actual output, distance and gain before accepting it.

To see that some offer works, suppose \eqref{iw:individual} fails
by fixed slack. Both the exploration power and the volume power of
the clipped star, including dilation, are then strictly below $j$
and $\beta j+d_*$ respectively. In \eqref{iw:prepay} use the
currently certified union in place of the star. With a persistent
key the cumulative discovery cost is prepaid. In the individual
version start from an empty record for this probe and charge all
discovery to its fresh cap. In that case we require the discovery
power to be strictly below $j$, as verified for $u\ge0.883$ in
Section~\ref{iw:ordinary}. In either case the strict volume bound
gives a fixed $\sigma>0$ after decreasing it if necessary.

Use the physical subcube, penalty and fourfold dilation of
\eqref{ic:localprice}. Write $b$ for the mesh and $r_c$ for the
clipping side. Choose $T$ of power $j+q$, enlarged by a constant
or a subpower factor if needed so that $T\ge8r_c$. The fitted side
has power at most $j+q$, and $b^2$ has power $v>j+q$ with fixed
slack. Thus $T\le b^2/16$ and $8T\le D/2$ eventually, since
$j+q\le0.72354$. The dilated cells have spacing $4b$, the region
has diameter $O(r_c)$, and the objective $8G_2(\cdot/4)$ has
gradient Lipschitz constant at most one. An internal wall lies
more than $T/8$ above the source in the original units. A relative
boundary answer must therefore transfer to the inherited boundary.
A stationary answer away from the new physical faces transfers by
the penalty gradient bound. On a new physical face the penalty gives
a drop of order $r_c$. A decrease answer gives at least $T/8$ in
original units, since the penalty is nonnegative and vanishes at the
source. These drops cover the required distance at the fitted scale.

Apply Lemma~\ref{iw:small-request}, choosing $\gamma$ also smaller
than the slack in every exploration or discovery cost charged to this probe. Some offered dyadic price has power
$(j+j')/2$. The expected cost of the correctly specified probe,
including exploration, is $o((1+\Gamma)Q)$. Markov's inequality
therefore leaves success probability at least $1/3$ on execution
for large scales. For a packet of mass power $u$ in a window of
power $s$ and a gain of power $t$, availability of $j$ means
$j\le u-(s-t)_+$. Cover the packet before localization by
$E^{(s-t)_++o(1)}$ gain windows. By \eqref{ic:count} the mass
removed is at most $E^{u-\gamma/2+o(1)}$, even after summation over
the dyadic guesses. This proves \eqref{iw:individual} and the stated
extension of \eqref{iw:prepay}.

\paragraph{Registration and a fresh pair.}
On the original mesh for $0.546\le w\le0.73974$ we have $t\ge\beta_{\rm dec} w/5>0.506$ and
\[
 A-z_i\le\max(4w+0.2677-\Gcell,(5-\beta)w+0.2677)<w-0.013
\]
by the individual cap $0.74$. Thus \eqref{iw:regbase} holds there. Suppose \eqref{iw:registered} fails by a fixed amount. If $m$ counts
all active sites, the just proved seed bound and $m<w$ permit the
preparation used in \eqref{iw:regbase}. The resulting list has count
power at most $m$. Otherwise use the stipulated completed list.
In both cases first group by depth and dyadic guesses. At that
depth disjointness and the prepayment estimate of
Lemma~\ref{iw:list-transfer} bound the total mass lost before
completion by a vanishing fraction of the matched mass. Select the
pair on the remaining mass with fresh probe coins available at both
groups, and thin the later group to a common finer bin. The selection
is made in the proof on the simultaneous events. At each eligible
source the list and its calibration are already fixed before its
trial. We claim that the separation power $V$ satisfies
\[
 w/p\le V\le ((\beta-2)w+d_{\rm reg}(w,q))/h<0.777 .
\]
The lower bound follows from maximality in the original interval.
For the upper bound take a nested grid with squared spacing
comparable to the separation divided by $L^{12}$. The later bin
selection costs only a fixed power of $L$. By \eqref{i:two}, the
associated useful fine sites have physical volume power at least
$w+\min(3t,hV)$. Their cells are covered by the list. Indeed the
level gap maps the witness component into the retained coarse
component and the padded central tests stay within the box, as in
the large-separation argument of Lemma~\ref{iw:list-transfer}.
Each earlier source samples a stored cell and then a uniform
nested position at the guessed resolution, testing its actual gain
and distance. A vertex has bounded multiplicity under this sampling.
The reciprocal hit probability has power at most
$m+\Gcell-w-\min(3t,hV)$. The earlier group has mass power $w$ in a
window of the matched gain scale, so the simultaneous visit bound gives
\[
 2w+\min(3t,hV)\le m+\Gcell<\beta w+d_{\rm reg}(w,q).
\]
If $3t$ attained the minimum, we would have
$3t<(\beta-2)w+0.099<3w$, whence $m\ge 2w+3t-\Gcell>5t-\Gcell=A$.
This is impossible even for the entire raw grid. The other term
gives the claimed upper bound on $V$.

Use the same uniform probe for the rank estimate in a padded top
containing later witnesses. Take the smaller of the old box side
and the separation divided by $L^{12}$, up to dyadic rounding.
The old box and the travel estimate give a cover by $L^{O(1)}$
such tops, so one retains comparable mass even at equal limiting
side powers. At that top every eligible active site qualifies from
the original earlier group of this pair. Only sites whose containing
cells and projected decisions are covered by the list are eligible.
By the level and adjacent-index argument in
Lemma~\ref{iw:list-transfer}, this test is constant on fine
components and includes the witness corners. The list has at most
power $m+\Gcell-hV$ raw positions at the new resolution. Its availability
at the earlier group therefore gives the top count bound
\[
 m+\Gcell-hV-w\le\beta w+d_{\rm reg}(w,q)-hV-w .
\]
Here we use the visit bound for a uniform probe on the whole list,
so the earlier source need not name the eventual top.
The top side power in units of $V$ is at least
$\min\{1,\beta_{\rm dec} h/[5(\beta-2+0.099/0.546)]\}>0.780$.
This exceeds the bounds on $U+\theta'$ and the required packet
scale proved below. Hence the first local tests and the subsequent
tops fit. The motion bound in these units is at most $1-R$, where
\[
 r=w/V,\qquad R=\max\{r,w/(w+q)\}\le p .
\]
Indeed, put $V_*=\min(V,w+q)$, so that $R=w/V_*$.
Fresh travel and inherited travel bound the motion in original units
by $\min(V-w,q)=V_*-w$. In normalized units the allowance is at most
$(V_*-w)/V\le(V_*-w)/V_*=1-R$. For the inherited estimate apply
the fixed-depth discards of \eqref{ic:paths} to the original and packet
measures before selecting a registered terminal. Apply them to the
fresh pair after completion. The same two window covers give the
individual estimate on the common survivors. The argument is valid
also for a list calibrated on its own tape.

Apply the registration case of the numerical comparison on
page~\pageref{iw:first-check}, with $j=w$ and $d_*=d_{\rm reg}(w,q)$.
The count in \eqref{iw:registered} concerns the original resolution.
At the new resolution, subtracting $r$ from the normalized count
upper bound gives at most $(\beta-2)r-h+d_*/V$, as required there.
One projection to the frozen list implements eligibility. This test
is constant on each component in the working inset. Disjoint counts,
travel and the individual estimates on the joint measure give the
remaining hypotheses of \eqref{ic:paths}. The available top has side
power above $0.780>\max\{0.765,0.7622\}$. Section~\ref{iw:aux}
therefore gives a contradiction and proves \eqref{iw:registered}.

\paragraph{The initial crossing in dimension five.}
Use the initial top of \eqref{i:chain}. Ascend from $K_*$ to the first $J$ with $f_J\ge f_*$. The width excludes the bottom, and $m\ge w$ on $[K_*,0.73974]$ by \eqref{iw:registered} through $K$ and \eqref{iw:regbase} thereafter. Thus the starting density is at most $4K_*+0.2677-\Gcell=0.33926$. At the top it is at least $3p-\Gcell=0.33938$. As before group by depths and choose a representative root before taking the pair. Put $u=w_J$, $B=2u-m_J$. Since $2B=3u+f_J-A_J\ge3u+f_*-5(u+\theta)+\Gcell$, we have
\begin{equation}\label{iw:cross}
 C=1.28584-u,\quad B\ge C-0.000005\ge0.339375,\quad
 u\ge0.6429175,\quad s\ge u/p,\quad q=\min(\theta,s-u).
\end{equation}
For $u\le 0.73974$ the lower bound on $u$ follows from $B\le u$. For larger $u$ that lower bound holds directly. Whenever $\Gcell-hs>B-0.00005$ these inequalities also give
\[
 u\le\frac{1.214215}{h/p-1}<0.73974,\;
 0.54610<B\le u,\quad 0.679<s<0.78158,\quad q\le\min(\theta,0.6B-0.285815).
\]
Indeed $1.285835-u\le B<\Gcell-hs+0.00005$ and $s\ge u/p$
give $(h/p-1)u<1.214215$. The denominator is positive, and
$1.214215p<0.7397338(h-p)$ by direct multiplication. Consequently
$B>1.285835-0.7397338>0.54610$.
For the two bounds on $s$ use $u\ge0.6429175$ and
$s<1-0.4B+0.00002$. The latter and $u\ge1.285835-B$ also give
$s-u<0.6B-0.285815$. We now treat the two cases of the root.

\subsubsection{Ordinary roots in dimension five}\label{iw:ordinary}

We first treat $D_0=\Gcell-hv\le B-0.00005$ in limiting powers. Here $v=s\ge u/p$ is the squared spacing power of $\psi$ for the root pair. In the notation of Section~\ref{iw:graph}, $V=v$, $D_1=D_0$, $r=0.8D_0$. We use
\[
 C=1.28584-u,\qquad B\ge C-0.000005,\qquad
 \beta_{\rm dec}=2+h/p,\qquad \epsilon_*=10^{-6}.
\]
In a terminal of mass power $x$ keep the later witnesses, at their common $\psi$-level. On the selected chains
\[
 \beta_{\rm dec} x/5\le t\le x+\min(\theta,v-u),\qquad A=5t-\Gcell.
\]
The choices below have $t<v$ with fixed slack. Thus every active fine position in the terminal qualifies from the earlier group. Only the later tests need the common fine level. The earlier searches verify the gain itself.

\paragraph{Volume carried by a group of components.}
Use the whole terminal or its tiles of side power $d_0$, putting $d_0=t$ in the former case. Work in the partition insets of Section~\ref{iw:graph}. Suppose a collection of fine components carries a comparable part of the terminal mass, possibly spread over many tiles. For $0.52726\le j\le\min(K_*,d_0-\theta)$ and $0\le\Delta\le0.013$, in the uses below its total fine volume in coarse units has power
\begin{equation}\label{iw:volordinary}
 \nu\ge x-\Gcell+\min\{hv-\Delta,(\beta-1)j-\Delta,
                                      (\beta_{\rm dec}-1)(j+\Delta)\}.
\end{equation}
This is \eqref{iw:nu5} at $\Delta=0$. For a nonzero shift use its grouping by size and mass per component $w$, so the component count in a comparable class has power $x-w$. For both zero and positive shifts, if $j>0.84v$ we use \eqref{iw:individual} in place of the capped test in \eqref{ic:individual}. Indeed $0.52726\le j\le K_*<0.670$, $j+\theta\le d_0\le t<v$ with fixed slack in the last inequality, and $d_{\rm ind}(j,\theta)>0$. Dropping this positive improvement gives the required size bound. For $w\le j+\Delta$ the individual bound at $j$ gives size power at least $\min(j,\beta j-hv)$. The bound may be applied in a padded smaller box of side power $j+\theta$ about the witness, inside the inset, reducing by logarithms when necessary. For clarity, the inequality $j/p_0<v$ also holds in both ranges where this estimate is applied. For $u<0.7035$ we use $j=0.52726$, so $j/p_0<0.589<0.679<0.6429175/p$. For $u\ge0.7035$ we have $j/p_0\le0.64289/p_0<0.718<0.743<0.7035/p$. In each case use $v\ge u/p$ in the limit.  For $w>j+\Delta$ take a fresh pair within the component. Each earlier visit knows an active corner in that component. Thus \eqref{i:local} with no seed cost gives size power at least
\[
 \min\{w,\beta_{\rm dec} w-hv,2w+3d_0-hv\}
 \ \ge\ w+\min\{0,(\beta_{\rm dec}-1)(j+\Delta)-hv\}.
\]
Indeed $3d_0>(\beta_{\rm dec}-2)(j+\Delta)$ and the smaller radius has power at least $\min(d_0,j/p)>0.557$, exceeding the mesh powers. Add $x-w$ for the number of components and $hv-\Gcell$ to
convert site counts to volume in coarse units. For $w\le j+\Delta$
use $x-w\ge x-j-\Delta$. The resulting lower bounds on
$\nu-(x-\Gcell)$ in the two cases are
\[
 \begin{cases}
  \min\{hv-\Delta,(\beta-1)j-\Delta\}, & w\le j+\Delta,\\
  \min\{hv,(\beta_{\rm dec}-1)(j+\Delta)\}, & w>j+\Delta.
 \end{cases}
\]
Taking the smaller bound gives \eqref{iw:volordinary} since
$\Delta\ge0$. The individual exclusions were made on the joint
measure before localization, and the paired estimates hold
simultaneously. We may therefore select the collection after the
trajectory and the recovery decisions have been fixed. The estimate
applies in particular to all fine components projecting to a given
class of full coarse components, and also to any subcollection that
still carries comparable mass.

\paragraph{Roots with $u<0.7035$.}
Take the first box of mass power $x=0.5818$ on ascent. Then $B>0.582335$ and $t\le0.63534<v$ since $u\ge0.6429175$. Put $d_w=d_{\rm reg}(w,\theta)$. On the additional part of the chain, $x\le w\le K_*$, the registered bound gives
\[
 f\le\max\{4w+0.2677-\Gcell,\ \Gcell+0.2677-aw-2d_w\}<0.51
\]
by evaluation at the respective endpoints, using $d_x>0.089$. In particular $m\ge\beta x+d_x-\Gcell$ and $A\ge m$, so $j'=t-\theta>0.521$. For each carrying coarse component of size power $z_i$ the individual bound gives
\[
 A-z_i-m\le
 \max\{(4-\beta)x+0.2677-d_x,\
 \Gcell+0.2677-(1+a)x-d_x-d_{\rm ind}(j',\theta)\}<-0.025 .
\]
If $t\ge x-0.001$, use \eqref{iw:volordinary} at $j=0.52726$ and $\Delta=0$. Then
\[
 x-\nu\le\max\{D_0,\Gcell-(\beta_{\rm dec}-1)(0.52726)\}<B,
\]
since the second term is below $0.581$.

For $t<x-0.001$, enumerate the coarse graph for a local count comparison only. This has price power $A<0.405<x$. Retain the components above a dyadic lower cutoff for the individual size bound just used, with arbitrarily small slack. On $\psi$ retain the components projecting to them. This restriction is testable using the enumeration and retains all witnesses. Take a fresh pair in the witnesses. If $3t\ge hv$, the first bound in \eqref{i:two} gives at least power $x$ retained sites. Otherwise the same bound gives seed price at most $5t-hv-(x+3t-hv)=2t-x<x$, so \eqref{i:local} gives count power at least
\[
 \min\{x,\beta_{\rm dec} x-hv,2x+3t-hv\}.
\]
Hence $x-\nu\le\max(D_0,\Gcell-(\beta_{\rm dec}-1)x,\Gcell-x-3t)<B$, the last two terms being below $0.40$ by width. In either case group by coarse component size and useful volume and retain a class supplying comparable volume. For its total size power $z$, the coefficient in \eqref{i:budget} is at most
$\max(x+A-z-m,x,x-\nu)<B$ by \eqref{i:single}. The earlier search pays no enumeration cost.

\paragraph{Stopping for $u\ge0.7035$.}
Now $v>0.743$ and $x\le K_*$ implies $t\le0.69643<v$. Descend from the $K_*$-box, stopping at the first child $Q$ with $d_Q<E^{-\epsilon_*}\sigma(Q)$
or at mass power $0.551$, whichever comes first. Apply the same
test at the endpoint if reached. As before, the finite test
determines the branch in a limiting tie. The registered comparison at $K_*$ gives count power at least $K_*$. The endpoint exists by width and the child ratios. Use the count test through the last parent. On this additional path
\[
 f\le4K_*+0.2677-\Gcell+2\epsilon_*=0.33926+2\epsilon_*.
\]
The parent has count power at least $x-\epsilon_*$, so a fixed price cap of power $B-2\epsilon_*$ in the child suffices by \eqref{i:budget}. As in the auxiliary search, we group by
the last parent and try its bounded number of children under the
common cap. The last parent mass agrees in power with the stopped
mass by the child ratio. The resulting coefficient is at most
$B-\epsilon_*+o(1)$. In fact $B\ge0.339375$.

Write $j=t-\theta$. For $j\ge0.512$ we have $j\le x\le K_*$
and $j+\theta=t<v$. Thus for mesh square power $V'=1$ or $v$,
\eqref{iw:individual} bounds the uniform price to hit a carrying
component by
\begin{equation}\label{iw:ordseed}
 \max\{4t+\theta-hV',\ (5-\beta)j+0.2677-d_{\rm ind}(j,\theta)\}.
\end{equation}
For $j\ge0.512$ the second term is below $0.339$, by convexity and the endpoints $0.512,K_*$. The first coarse term is at most $0.33926$. For $j<0.512$ use \eqref{ic:individual} with no improvement, since
$j<0.512<0.84v$. The whole coarse count has power $A<0.328$, and the second fine term without improvement is below $0.375$. This suffices for $u\le0.910$ since $B\ge0.375835$ there. For $u>0.910$ and $j<0.512$ we have
\[
 5t-hv<5(0.56554)-2.5(0.910)/p<0.425<x.
\]
Use this raw count as the local seed price in a fresh pair on $\psi$. Both radii fit since $t\ge\beta_{\rm dec} x/5>0.511$ and the new span power is at least $x/p$. The resulting count from \eqref{i:local} bounds the earlier uniform fine price by
\[
 \max\{5t-hv-x,\ 5t-\beta_{\rm dec} x,\ 2t-2x\}<0.272 .
\]

Apply the uniform fine search whenever its price bound is at most $B-0.0001$. This includes the endpoint $0.551$, since there
\[
 4t+\theta-hv\le4x+0.13385-2.5u<C-0.003,
\]
by maximizing over $v$ at $u+\theta$. In fact $4t+\theta-hv\le4x+\theta+4\min(\theta,v-u)-hv$ has slopes $4-h$ and $-h$ as a bound in $v$. At $v=u+\theta$ its difference from $C$ decreases with $u$, so it suffices to set $u=0.7035$. In the remaining cases the second term of \eqref{iw:ordseed} (or its unimproved counterpart) already fits the direct budget, except in the case just settled by a fresh pair. Consequently failure of the direct test forces the first term to exceed $B-0.0001$.
We can thus assume
\begin{equation}\label{iw:ordstop}
 \begin{gathered}
 m\le x-\epsilon_*,\qquad t\ge(B+hv-\theta-0.0001)/4>0.596,\\
 j>0.5425,\qquad (\beta_{\rm dec}-1)j>\Gcell-C+0.055 .
 \end{gathered}
\end{equation}
For the last two bounds substitute $v\ge u/p$, $B\ge C-0.000005$ and evaluate at $0.7035$. The slope of the resulting lower bound on $(\beta_{\rm dec}-1)j$ is $(\beta_{\rm dec}-1)(h/p-1)/4>1$. Use \eqref{iw:volordinary} on the full terminal with $j=t-\theta$
and $\Delta=0$. Indeed $0.52726<j\le x\le K_*$,
$(\beta-1)j\ge(\beta_{\rm dec}-1)j$ and
$hv=\Gcell-D_0\ge\Gcell-B+0.00005$.
Since $C\le B+0.000005$, the last inequality of
\eqref{iw:ordstop} bounds the remaining term from below by
$\Gcell-B+0.054995$. Thus $\nu\ge x-B+0.00004$ for each
comparable collection.

\paragraph{Direct searches.}
In a comparable class of carrying coarse components let $b$ be the individual size power, $z$ the total size power and $\nu$ the useful volume power. A search of constant success has price power at most
\[
 \max\{A-z,m-z+b,m-\nu\}.
\]
Indeed sample a large constant times the ratio of raw positions to class size. Explore active hits up to the guessed size and, upon completion at the matched size, use the guessed ratio of size to useful volume for the number of slot tests. The expected number of active hits has power $m-z$, and a class hit needs at most power $z-\nu$ slot tests. A large multiple of the expectation as a cap preserves constant success. The seed term $A-z$ is at most $0.33926$. Thus $m<B-4\epsilon_*$ is settled by $b\le z$. Otherwise choose the dyadic horizon $k$ of Section~\ref{iw:graph},
taking $k\ge2$ and using $k=2$ if the rounded value is smaller.
This does not change its power. Put
\[
 \kappa_0=A-m,\qquad \walkrho=m-B+8\epsilon_*>0 .
\]
Full coarse components smaller than the dyadic horizon of power $\kappa_0$ are settled by the same search since $m-z+b\le A-z$. For the remaining comparisons any walk of Section~\ref{iw:graph} with $W\ge E^\walkrho$ gives price power $B-8\epsilon_*$. We verify the exclusions for smaller charge.

\paragraph{The range $0.7035\le u<0.883$.}
Here $B>0.402835$, $v>x/p_0$ and
\[
 \begin{aligned}
 D_0+\walkrho&<x-0.00003,\\
 \Gcell+\kappa_0+\walkrho=5t-B+8\epsilon_*&<\beta x-0.0009,\\
 2t&<2x+B-0.29.
 \end{aligned}
\]
These follow from $D_0\le B-0.00005$, $m\le x-\epsilon_*$, $t\le x+\theta$ and $(5-\beta)K_*+0.2677<0.40188$. Use the full version of \eqref{iw:mix5} when
\[
 0.8D_0+2x-1.11615\le B-0.0001.
\]
Indeed $\kappa_0/2+\walkrho=(A+m)/2-B+8\epsilon_*\le3x-1.11615-B+8\epsilon_*$.

On failure, $D_0\le \Gcell-hu/p$ gives
\[
 2x\ge0.401885+(2/p-1)u,\qquad u<0.795,\qquad
 x>0.5924,\qquad B>0.490835 .
\]
Use the tiled version with $B_1=0.197B$ and take $d_0=0.588$ for $B\ge0.554$, $d_0=0.593$ otherwise. In both cases $\max(0.853x,0.5)<d_0<t$ and
\[
 \begin{aligned}
 5d_0&<(\beta-1)x+1.197B-0.001,\\
 2d_0&<x+1.197B-0.005,\\
 5t-B+8\epsilon_*&<2x+3d_0-0.05.
 \end{aligned}
\]
For the first line substitute the affine lower bounds on $x$ and $B$. Their weighted sum increases and exceeds $2.943$ at $0.7035$ and $2.969$ at $0.73183$, respectively, with $u>0.73183$ when $B<0.554$. For the second line the affine lower bound decreases and exceeds $1.230$ at $0.795$. For the third, $3K_*+0.2677-0.490835+8\epsilon_*<1.706$. These verify the two volume conditions, and $0.8D_0+B_1+\walkrho<x-0.001$ since $D_0\le B-0.00005$.

It remains to check the useful volume on the tiles. Take $j=d_0-\theta$. For $B\ge0.554$ use $(\beta_{\rm dec}-1)(0.53446)>1.94619$. For $0.537\le B<0.554$ use $(\beta_{\rm dec}-1)(0.53946)>1.964$. For $B<0.537$ we have $u>0.74883$ and
\[
 B-D_0\ge(h/p-1)u-1.214165>0.0149 .
\]
Apply \eqref{iw:volordinary} with $\Delta=0.013$ since
$(\beta_{\rm dec}-1)(0.55246)>2.011$ and
$(\beta-1)(0.53946)-0.013>2.032$. In the first two ranges use
$\Delta=0$, so the middle term of the minimum in
\eqref{iw:volordinary} is at least the last term. In all three
ranges $B-D_0-\Delta\ge0.00005$, and each of the other two
terms exceeds $\Gcell-B+0.00004$. Thus $\nu\ge x-B+0.00004$
for every comparable collection in the chosen tiles, just as
for the full terminal.

\paragraph{Fine components omitted by recovery.}
We now verify that the list used in \eqref{iw:mix5} retains
the required mass. Work in the full terminal or in the disjoint
tile insets, according to the choice just made. Keep the same fine
level and ownership rule throughout. The direct search above
excludes comparable mass on full coarse components smaller than
$k$. All components of size at least $k$ have been recovered on
the simultaneous discovery event. Each active fine component projects
to a single full coarse component, since adjacent fine sites have
equal or adjacent owners. We may thus restrict attention to the
recovered coarse components. Write $u_i,b_i,L_k,W$ for the probabilities,
operator and charge on this restricted graph. In particular,
$W<E^{\walkrho}$.

Let $\mathcal O$ consist of the active fine components in these
insets that project to recovered components but are absent from
the retained set. We use the fixed membership decisions here,
since a listed cell may also contain sites that were not retained.
Every active fine site with a marked owner is retained.
If an active fine path leaves the marked side, its first crossing
is inspected, and the search explores the entire unmarked active
part reached there. Thus retention is constant on each fine
component and all sites of $\mathcal O$ have unmarked owners.
This argument uses no edges across deleted tile strips.

Write $\mathcal U$ for the set of unmarked owners. On the simultaneous estimation
event the error in every estimate is at most $1/16$. In the tiled
case an unmarked estimate is below $1/2$, so $u_i\le9/16$ on $\mathcal U$.
For the full terminal the cut puts every estimate of at least
$3/4$ on the marked side, giving $u_i\le13/16$ on $\mathcal U$. In either
case the first-step inequality of Section~\ref{iw:graph} gives
\[
 \frac{3}{16}\sum_{i\in\mathcal U} b_i
 \le \sum_{i\in\mathcal U} b_i(1-u_i)
 \le \sum_{i\in\mathcal U}(L_k u)_i\le W .
\]
The last inequality uses coordinatewise nonnegativity. With
$M_{\mathcal O}$ the number of distinct fine sites in $\mathcal O$,
unique ownership and the padded slot count give
\[
 M_{\mathcal O}(\psi/H)^5
 \le N_{\rm slot}(\psi/H)^5\sum_{i\in\mathcal U} b_i
 \le E^{\walkrho+o(1)} ,
\]
since $N_{\rm slot}=E^{D_0+o(1)}$ and
$(\psi/H)^5=E^{-D_0+o(1)}$. If $\mathcal O$ carried comparable
mass, write $\nu_{\mathcal O}$ for the limiting power of the
left-hand side, passing to a subsequence if necessary. Applying
\eqref{iw:volordinary} to $\mathcal O$ itself would give
\[
 x-B+0.00004
 \le \nu_{\mathcal O}
 \le \walkrho=m-B+8\epsilon_*
 \le x-B+7\epsilon_*=x-B+0.000007 .
\]
The gap of $0.000033$ is fixed. Hence the omitted components cannot
carry comparable mass. All preparation costs are strictly below
power $x$ by \eqref{iw:mix5} and $m\le x-\epsilon_*$. Discard the
initial offers at the common depth, freeze the list and only then
select the new pair from the retained visits, as required by
Lemma~\ref{iw:list-transfer}. The omitted collection is used solely
in this argument and need never be enumerated by the algorithm.

\paragraph{The range $u\ge0.883$.}
Use the individual version of the growing-region test of Section~\ref{iw:graph}, with the improved volume bound of Section~\ref{iw:individ}. The individual exclusions for all dyadic choices are made before the root and edge selections. Now \eqref{iw:ordstop} gives
\[
 j\ge(B+hv-0.2677-0.0001)/4>0.616,\qquad
 v>0.932,\qquad D_0<0.168,\qquad d_{\rm ind}(j,\theta)=0.092 .
\]
The first three estimates use $B\ge1.285835-u$, $v\ge u/p$. In particular $j/p_0<v$. Using $B\ge0.339375$, $j\le x\le K_*$ we obtain
\[
 \begin{aligned}
 \kappa_0+\walkrho-j
 &\le 4K_*+0.2677-\Gcell-B+8\epsilon_*<-0.0001,\\
 \Gcell+\kappa_0+\walkrho-\beta j
 &\le(5-\beta)K_*+0.2677-B+8\epsilon_*<0.063,\\
 \max(D_0,0.8D_0+\kappa_0/2)+\walkrho
 &\le\max(0.168+x,0.1344+3x-1.11615)-B+8\epsilon_*<0.608 .
 \end{aligned}
\]
Thus the entire preparation from a single source costs strictly below power $j$, and the resulting volume is strictly below power $\beta j+0.092$. This excludes small charge. Large charge gives the earlier search at the required cap as before.

\subsubsection{The first change of mesh in dimension five}\label{iw:screen5}
We now complete the compressed case of Proposition~\ref{iw:five}. The root has mass power $u$, allowance $B$, separation power $s$, and $\Gcell-hs>B-0.00005$. We use $p=0.94646$, $\theta=0.05354$, $\Gcell=h=2.5$, $q=\min(\theta,s-u)$, $a=2\beta-6$, $\epsilon_*=10^{-6}$. For $x\ge 0.546$ put $d_x=\min\{0.099,0.74846x-6.46026q\}$. This agrees with $d_{\rm reg}(x,q)$ on $[0.546,K]$. For $x>K$ we use the formula only in algebraic comparisons and rely on \eqref{iw:regbase} for the count. All constants given as terminating decimals are exact. For logarithmic tests choose $\tau\downarrow0$ so slowly that $\log_E L=o(\tau)$ and the recursive and walk overheads in the first finitely many changes are $E^{o(\tau)}$. Such a choice is possible by the power convention of Section~\ref{i:preliminary}. Powers in this argument refer to $E$ unless explicitly renormalized.

\paragraph{The two ranges of $B$.}
On the paired paths apply the simultaneous exclusions for both the whole interval and the later packet before selecting terminal depths, as in Section~\ref{ic:compressed}. In particular $t\le x+q$ at a new terminal of mass power $x<u$ separated from $u$ by a fixed margin. Use the following choices.
\begin{enumerate}
\item For $B\le0.575$ designate the two boxes of mass powers
$x_0=B+0.030$ and $x_-=B-0.00001$ by first crossings on ascent,
as in Section~\ref{ic:states}. The width test excludes the bottom
and the child ratios in \eqref{i:chain} give both threshold powers.
On the path from the designated $x_0$-box down to the $x_-$-box,
test the $x_0$-box itself first. At a tested box $Q$ compare its
actual count with $E^{-\epsilon_*}\sigma(Q)$, using the root
measure $\sigma$. Stop at the first count strictly below this
threshold, including at either endpoint. Only if all counts pass
do we take the $x_-$-box as a nondeficient stop. These tests select
witness paths in the proof. The algorithm guesses depths and
dyadic counts and needs no access to $\sigma$.

A deficiency at the designated $x_0$-box uses the first row of
the horizon table below. Every deficient proper descendant uses
the second row, since its parent has passed, even if the limiting
mass power is still $x_0$. In limiting powers a deficient stop
has $m\le x-\epsilon_*$ and a passing box has $m\ge x-\epsilon_*$
at its own mass power $x$. At equality in the limit the actual test determines
the branch.

We have $x_-\le x\le x_0$ and $t<s-0.10$ by $u\ge1.285835-B$.
Here $0.54610<B\le0.575$ and
$q\le Q(B)=\min(0.05354,0.6B-0.285815)$. Above $K_*$ the first
crossing bounds the tested density by $f_*+o(1)$ with
$f_*=0.33937$. On $[x_0,K_*]$, including the designated box,
the registered count bounds the density by
\[
 \max\{0.33926,\Gcell+5q-ax_0-2d_{x_0}\}.
\]
Indeed $d_{x_0}=0.099$ and
$\Gcell+5q-(1+a)x_0-0.099<-0.025$. Both density bounds are
below $B-0.09$. Below $x_0$ each passing parent has density at
most $4x_0+0.2677-\Gcell+2\epsilon_*<B-0.30$. At the stopping
cell the individual seed satisfies
\[
 A-z_i\le\max\{4x+0.2677-\Gcell,(5-\beta)x+0.2677\}<0.395 .
\]
The affine comparisons use $B=0.54610,0.339355/0.6,0.575$
with $q=Q(B)$.
\item For $B>0.575$ use the terminal of mass power $x=B-c_0$ with
\[
 c_0=\begin{cases}
 0.8B-0.4794,&u\le 0.680,\\
 0.0002+((4.836-7u)/8)_+,&0.680<u\le 0.712,\\
 0.00001,&u>0.712 .
 \end{cases}
\]
In these pieces $x>0.6005,0.57479,0.57498$, respectively. Here $t\le s-c_0$. Through the extra path below $0.64289$, if present, the increasing density bound is $0.33926$ and for the decreasing one
\[
 d_x>0.084,\qquad F_*=\Gcell+5q-ax-B<0.134<2d_x-0.03.
\]
Use $q\le 0.05354$ and $x>0.57479$ in these tests. The count gives $5t\ge\min(\Gcell+x,\beta x+d_x)$ below $0.64289$ and $5t\ge \Gcell+x$ above, so $t>0.567$. Also $A-z_i<x-0.013$ by the seed test. All thresholds and counts can be grouped by fixed depths and dyadic classes. There is no sequence of mass guesses in a plan.
\end{enumerate}

At a count-based stop group terminals by depth and dyadic mass
$M\le\sigma(T)<2M$ and set $x=\log_E M$ up to vanishing errors.
The terminals at a depth are disjoint and number at most
$E^{u+o(1)}/M$. This gives the summed prepayment bound without
a first-crossing assumption at the observed mass. When charging
a proper descendant at its parent, group also by dyadic parent
count. The parent mass lies between $\sigma(T)$ and $L^3\sigma(T)$
by \eqref{i:chain}, so has the same power. A bounded number of
children share that parent.

\paragraph{Which screen applies.}
Use the elementary screen on page~\pageref{iw:basic-screen}
with $\chi=0.0001$, so the seed margin there is $2\chi=0.0002$.
We use its large-count branch at the prescribed-mass terminal.
Here the primary grid has no older inspection. In the auxiliary
calculation, where $c_0=0.0005+((4.836-7u)/8)_+$ and
$\zeta=0.166$, both branches have already been proved applicable
subject to the indicated inspection costs. For the primary grid the
two deficient cases below instead use the improved registration or
the two walks, respectively.

\paragraph{A large coarse count.}
In the first range with no deficient stop take $c_0=0.00001$. In both ranges with $m\ge x-0.0001$ and $x=B-c_0$ use
\[
 Z=(A-B+0.0002)_+,\qquad
 \zeta=\begin{cases}0.130,& B\le0.575\ \text{or}\ u>0.712,\\ 0.166,&\text{otherwise}.\end{cases}
\]
In the first range a genuinely deficient stop, even if $m\ge x-0.0001$, always uses the two walks below. The individual seed bounds above give $A-z_i<B-2\chi$ with
fixed slack. The density estimates hold through the terminal
since its count has power at least $x-\chi$. In particular
$A-Z\le m+c_0-0.0001$. Thus the elementary screen gives enlarged
fine count power at most $\Gcell-hs-c_0+3\tau$. It remains to check that
the verification charge outside the enlarged count fits, namely
\[
 \max(Z,2Z+c_0-\zeta)+2\tau+o(\tau)<x
\]
by fixed slack when the second test is present. If $Z\le\zeta$, use only the first term. To bound $Z$ one must use both motion estimates. For $Z>0$, substituting $t\le x+\min(\theta,s-u)$ and $x=B-c_0$ gives
\[
 Z\le 4B-5c_0-\Gcell+0.0002+5\min(\theta,s-u).
\]
For $u\le0.680$ use $\theta=0.05354$ and $c_0=0.8B-0.4794$ to obtain $Z\le0.1649$. Otherwise use $s\le1-0.4B+0.00002$ in the second entry to obtain, for $Z>0$,
\[
 Z\le \Gcell-5u+2B-5c_0+0.0003<0.43,\qquad
 2Z+c_0-x\le5-7u-8c_0+0.0006 .
\]
Here $B\le u$. For high $B$ and $0.680<u\le0.712$ substitute $8c_0=
0.0016+(4.836-7u)_+$. The second bound becomes
$5.0006-0.0016-\max(7u,4.836)\le0.163$.
For $u>0.712$ the right limit with $c_0=0.00001$ is
$5.0006-7(0.712)-0.00008<0.017$. For low $B$ the same affine
expression starts at $u=0.710835$ and is below $0.025$.
For the first bound, replacing $B$ by $u$ gives
$2.5003-3u-5c_0$. On the two sides of $4.836/7$ its slopes
for high $B$ through $0.712$ are $11/8$ and $-3$. Its maximum
there is below $0.43$. For the other branches use their lower
endpoints and $c_0=0.00001$.

\paragraph{A deficient count for $B>0.575$.}
Now $m<x-0.0001$ implies $x<0.64289$ and $m\ge\beta x+d_x-\Gcell$. Put $Z=(A-m-c_0+0.0002)_+$ and $b_0=(A-x+0.005)_+$. First recover all components of size at least $E^{b_0}$ up to rounding by uniform seeds and cached exploration. This costs power at most $\max(x-0.005,m)$ and includes all carrying components. At $Z=0$ keep this list. Otherwise use a fresh calibration tape for the recovered components
below the cutoff $E^Z$, with reciprocal density of power $Z+c_0$, with cost power at most $m-b_0+Z+c_0\le x-0.0048$. Indeed $m-b_0+Z+c_0=A-b_0+0.0002$, and $A-b_0\le x-0.005$. Here the class exclusion in the elementary screen uses only
$A-Z\le m+c_0-2\chi$ and the incoming density estimates, regardless
of which components carry witnesses. The volume bound for the large
classes and the calibration density then show that the rejected
components have total size power at most $Z+2\tau$. For $Z>0$, substitute $m\ge\beta x+d_x-\Gcell$ into $Z$ and use $A\le5(x+q)-\Gcell$. Since $c_0=B-x$ and $a=2\beta-6$, this gives
\[
 Z-(\beta x+d_x-\Gcell)\le F_*-2d_x+0.0002<-0.029 .
\]
For $Z>0$ use the rejected components as a separate completed list.
They are whole components of the terminal graph. The common key
records the original terminal, grid, both levels, cutoffs and caps.
Each later source can specify both levels by offsets from its bin.
Exploration has already enumerated the recovered components, so
membership is read from the frozen decision and the incident cells
are stored without duplicates. Use the padded hierarchy of the
original search. At a fixed depth the prepayment rule of
Section~\ref{iw:graph} removes only a negligible total mass, first
for recovery and then for calibration. A comparable mass remaining
on this rejected list would meet the hypotheses of
\eqref{iw:registered} with $w=x$ and the packet allowance $q$.
Indeed $x<u$ with slack and $\beta x+d_x-\Gcell\le m<x-\chi$.
The lower bound on the rejected count would therefore be
$\beta x+d_x-\Gcell$, contradicting the preceding strict bound on $Z$
for sufficiently small $\tau$.

Keep the complementary recovered components. For $Z=0$ there are
no calibration rejections, and the same class exclusion applies
with cutoff one. In either case the classes of total size at least
the cutoff contribute normalized volume power at most
$-c_0+\tau+o(\tau)$. The remaining retained classes have total size
power at most $Z+o(\tau)$ and assigned density at most four times
the calibration density. Thus the fine count power is at most
$\Gcell-hs-c_0+3\tau$. This is a completed decision with no incoming
size charge.

\paragraph{A deficient count for $B\le 0.575$.}
Partition further at dyadic side power $d_1=0.7B+0.160$, put $A_1=5d_1-\Gcell$ and use the walk of Section~\ref{iw:graph} with just the two breadth-first kernels (full and within tiles). The following table specifies the horizon power and the threshold for the charge $W$.
\[
 \begin{array}{c|cc}
 &\kappa_0=\log_E k&\walkrho\\ \hline
 T\text{ the designated }x_0\text{-box}&A-m&0.03004\\
 T\text{ a proper descendant}&(A-B+0.00004)_+&(x-B)_++0.00004
 \end{array}
\]
Use $k\ge2$, rounding the horizon down dyadically. For bounded
horizons take $k=2$ and recover all components, including
singletons, at raw cost power $A$. The clock alone then gives
the diagonal bound. In the first row $x=x_0$ and deficiency with
\eqref{iw:registered} gives $m\ge\beta x_0+0.099-\Gcell$.
Consequently
\[
 A-z_i\le(5-\beta)x_0+5q<m-0.025
\]
by the comparison at $x_0$. In the second row
$A-z_i<0.395<B-0.00004$. Thus for positive horizon power each
carrying component has size power strictly larger than $\kappa_0$.
The same seed bounds suffice at zero horizon power, with the
bounded horizon convention if necessary.

For $W\ge E^\walkrho$ put
$q_{\rm walk}=\max(A-\kappa_0,m)-\walkrho$.
In the first row test the count through $T$ itself. The terminal
coefficient of \eqref{i:budget} is
\[
 x_0+q_{\rm walk}-m=x_0-0.03004=B-0.00004 .
\]
In the second row test only through the parent and try its bounded
set of children with the same cap up to constant factors. We have
\[
 \max(A-\kappa_0,m)\le\max(B-0.00004,x-\epsilon_*),
 \qquad q_{\rm walk}\le B-0.00004 .
\]
The passing parent has count power $m_{\rm par}\ge x-\epsilon_*$
by the stopping rule and the child ratio. Hence
\[
 x+q_{\rm walk}-m_{\rm par}\le B-0.00004+\epsilon_*<B .
\]
Together with the density bounds this excludes comparable mass
with large charge in either row.

For smaller charge the full-component discovery, return bound
and shared tables of Section~\ref{iw:graph} cost power
$\max(A-\kappa_0,m)$. In the first row this equals $m\le x-\epsilon_*$.
In the second it is at most $\max(B-0.00004,x-\epsilon_*)<x$
since $x\ge B-0.00001$. Thus prepayment applies in both cases.

In a tile put the entire known tile component on the high list if any estimate is at least $1/2$ and on the low list otherwise. Uniformly high components have total size $O(kW)$ when all their probabilities exceed $1/4$. Every other high component has oscillation at least $3/16$, hence their number is at most $E^{o(1)}W$ by the energy estimate for the tile kernel. The high list has count power at most $\max(\kappa_0,A_1)+\walkrho$. The low list has $\sum b_i=O(W)$ by $u_i\le9/16$, giving fine count power at most $\Gcell-hs+\walkrho$. Use the insets of $20H$ on each tile. On the inset all candidate owners agree in tile component. This is a test of whole fine components and all classification decisions are now fixed.

We record the inequalities needed to exclude the high list. With $L_x=\min(\beta x+d_x,2x+3d_1)$,
\[
 \Gcell+\max(\kappa_0,A_1)+\walkrho<L_x-0.001,\qquad
 d_1>0.765((\beta-2)x+0.099)/h+0.015 .
\]
For reproducibility substitute $q=Q(B)$ at the three endpoints used above. The lower bounds on $L_x-\Gcell-\walkrho$ minus the indicated powers are
\[
 \begin{array}{c|ccc}
  &A_1&A-m\text{ (designated box)}&(A-B+0.00004)_+\text{ (proper descendant)}\\ \hline
 \text{margin}&0.0040&0.0184&0.1486
 \end{array}
\]
For $A_1$ on the second row test $x=B-0.00001,B,B+0.030$ with $\walkrho=(x-B)_++ 0.00004$. In the first row take $x=x_0$. For the middle entry substitute $m\ge\beta x_0+0.099-\Gcell$ and $5t\le5(x_0+q)$. For the last use $5t\le5(x+q)$ and the same three $x$ endpoints. To see why these substitutions suffice, split at $x=B$ and the breakpoint of $Q(B)$. On each resulting polygon, $L_x$ with $q$ replaced by $Q(B)$ is a minimum of affine functions. The subtracted powers are affine or convex. The difference is therefore concave and bounded below by its smallest value at a vertex. For example the first column uses exactly the three affine
expressions in the minimum
\[
 \min\{\beta x+0.099-5d_1,\,
       (\beta+0.74846)x-6.46026Q(B)-5d_1,\,2x-2d_1\}-\walkrho .
\]
All slopes in $x$ are positive on either side of $B$, even after
subtracting $\walkrho$. The second row therefore needs only
$x=B-0.00001$ in this column. In the middle column add
$5d_1-5(x_0+Q(B))+\beta x_0+0.099-\Gcell$ to the first-column
expression at $x_0$. For the last column add
$5d_1-\Gcell-(5(x+Q(B))-\Gcell-B+0.00004)_+$ instead. These formulas
include the zero branch of the horizon. For the side inequality
use $x=B+0.030$ and the two outer endpoints of $B$, since the
difference is affine. Also $t>d_1$ by the count bound and the comparison with $A_1$.

The high list is a union of whole components \emph{within tiles}.
It may cut full-box components. We therefore give the volume and
fit arguments separately before applying the auxiliary state.
The discovery key includes the tile depth and the common levels.
All later visits in the selected bin can specify it from the menu.
Freeze the classification on a separate tape, store the incident
coarse cells in each tile with duplicates removed, and keep only
complete cells in the prescribed inset. Use fixed ownership on
faces. Every witness retains its incident halo by the original
padding and $d_1>1/2$. A lookup on the stored vertices suffices
for membership. The count and hence the volume upper bounds remain
valid after the restriction.

If a comparable total mass remains on the high list after the
initial offers have been discarded, group by depth and dyadic
data, and take a fresh pair on that mass in a matched terminal.
Write $V$ for its separation power. At the later group take a
common finer bin. In each tile use central regions of radius
comparable to $\min(R_{\rm tile},s_{\rm fresh})/L^{10}$,
where $R_{\rm tile}$ is the tile side and $s_{\rm fresh}$ the
actual fresh separation, as in \eqref{i:two}. They and their incident
cells fit by padding, and a family of $L^{O(1)}$ such regions covers the relevant visits per tile by travel.
The useful physical volume power is at least $x+\min(3d_1,hV)$
after summing the disjoint counts over tiles. In particular the
earlier group can use a single uniform draw from the union,
without guessing which tile contains a later witness. This implies
\[
 x/p\le V\le ((\beta-2)x+d_x)/h .
\]
Indeed let $\omega<L_x$ be the physical volume power of the listed
stars. The reciprocal hit probability has power at most
$\omega-x-\min(3d_1,hV)$ since all useful sites project into the list.
The earlier group requires this power to be at least $x$. Together
with $\omega<2x+3d_1$ and $\omega<\beta x+d_x$ this forces the upper
bound on $V$. The lower bound follows from maximality on the original
interval. Sampling uses the frozen list and tests the actual gain.

For the rank bound take a top at the smaller of the original terminal
side and the fresh separation divided by $L^{12}$, as in
Section~\ref{iw:individ}. Every eligible active fine site there
projects to the high list in its own tile. Thus uniform sampling
of the same union bounds the eligible count power by
$\omega-hV-x<\beta x+d_x-hV-x$. The old terminal has width
$5t\ge\beta_{\rm dec}x$, so the top calculation of
Section~\ref{iw:individ} applies. Its motion and individual estimates
use the same original, packet and fresh-pair measures with $w=x$.
At larger boxes delete intertile edges and test membership
pointwise for rank and density. The displayed side comparison gives
$d_1>0.765V$ with slack. The tests through $U$ fit since their
side power is below $0.765V$. At a compressed auxiliary root
take a heaviest padded descendant covering a comparable part of
the packet, of side power at most $0.7622V$. The replacement
terminal is strictly smaller than this upper bound and fits with
its halo in one tile. All subsequent component tests use the
corresponding inset. No tile face is an admissible boundary
answer. These are precisely the hypotheses used to exclude the
first state of Section~\ref{iw:individ}. Thus the high list cannot
carry comparable mass. The low list gives the claimed incoming
count without an additional verification charge.

\subsubsection{The incoming state and termination}\label{iw:incoming5}
Select a single terminal as in Section~\ref{ic:update}, after the individual exclusions on the joint packet. Use the nested spacing $\psi^2$ comparable to the separation divided by $L^8$ and retain the selected visits in a common bin. Verification charges and loss of initial offers were bounded above. Thus the new grid has square power $s$, volume power $hs$, and initial mass power $x$. We spell out the application of the volume argument since the incoming count is an estimate on eligible sites only. Visits on the selected paths have side power at most their mass power plus $q$ up to vanishing errors by the two travel bounds. This remains true within the chosen terminal by discarding the light portions globally at each fixed depth before selection. The same procedure keeps the individual tests with this motion allowance and cap $0.84s$. In every use below $\tau$ is taken smaller than the fixed margins. After reaching a state with a fixed positive potential, the uniform estimates of Section~\ref{ic:update} apply with a sufficiently small reserve.

For this first incoming state use the width test with exponent
$g_2$ throughout, including the default top and the test for another
compression. Indeed $s<0.78158$ by \eqref{iw:cross} and the compression
inequality. The requested widths are at most $E^{s+o(1)}$, so
$8S\le D/2$ at every relevant scale for large $E$. Section~\ref{iw:setup}
therefore applies. Also $u\le ps$ and $s\le1$ imply
$q=\min(1-p,s-u)\ge(1-p)s>(1-g_2)s$.

\paragraph{Case $B\le 0.575$.}
Take
\[
 \ell=0.00025+(\Gcell-B-hs)_+,\quad \kappa=0.661s,\quad
 5\vartheta=hs-2\ell-3\kappa-12\tau .
\]
The enlarged count has power at most $x+\ell-0.0001$, by $\Gcell-hs+\walkrho$ in the deficient case and $\Gcell-hs-0.00001+3\tau$ otherwise. To check this for either walk, use $\walkrho\le(x-B)_++0.00004$ and write
\[
 \Gcell-hs+\walkrho-x\le (\Gcell-B-hs)_++(B-x)_++0.00004 .
\]
Here $(B-x)_+\le0.00001$. The term $(B-x)_+$ is essential for a stop below $B$. From $s\ge(1.285835-B)/p$ and $hs+\ell\le2.50030-B$,
\[
 \begin{gathered}
 \ell<0.04769,\qquad 5\vartheta\ge5.517s+2B-5.00060-12\tau>0.2928,\\
 x-\kappa-\ell\ge2B+1.839s-2.50031>0.0292 .
 \end{gathered}
\]
In particular $\vartheta>q$ and $hs-hx/g_2<x-\ell$. The potential is positive since $(\beta-1)(0.661)>h$. For a preliminary size check when needed, the actual motion allows $j\ge 0.5-0.0005s-0.05354$ at the smallest relevant side, or the cap $0.84s$ if smaller. Then $j-0.130-\ell>0.01$ and $\beta j+B-2.50030-0.130>0.04$. These are precisely the two alternatives of \eqref{ic:individual} ensuring $z_i\ge \ell+0.130$ with slack for \eqref{ic:density} and \eqref{ic:terminal}.

Use Section~\ref{ic:ordinary} inside a tile at sides smaller by a factor $L^6$ than its side. The visits have the original padding on the fixed partition. For larger boxes delete intertile edges. One can use the same tile division on the screened list. In such a box containing a retained visit its carrying component has size power at least
\[
 z_0=\min\{d_1-q,\beta(d_1-q)-hs\}
\]
up to vanishing errors, by taking an inset descendant of the tile of side divided by $L^7$ at the visit and using the packet individual bound. This descendant is nested in the box and misses the strips. The following two inequalities suffice:
\begin{align*}
 5(\kappa+\ell/2+q)-hs+\ell/2 &<2z_0-0.01,\\
 hs+5q-\frac{2h/g_2-2}{2+h/g_2}(hs+z_0)&<\kappa-0.003 .
\end{align*}
For the first, subtract $2z_0$ and bound by $1.071725+2B-1.695s-2z_0$ using $q\le s-u$. In the second the fraction exceeds $0.706$, so after subtraction of $\kappa$ the bound is $0.074s+5q-0.706z_0$. Use $s\ge(1.285835-B)/p$ in the first and $s\le1.00002-0.4B$ in the second. In $z_0$ use $hs\le2.50005-B$, $q\le Q(B)$. The three endpoints specified above give upper bounds $-0.032$ and $-0.0086$ respectively by taking both branches of the minimum.

Here $m\ge z_i\ge z_0$ and $A\le5(w+q)-hs$ at mass $w$. Substituting $w\le\kappa+\ell/2$ in $A+w-2m$ and $A-z_i-m$ gives $f<\kappa$ throughout $[\kappa,\kappa+\ell/2]$ and
$A-z_i\le m$ at the ordinary terminal by the first inequality. The fine volumes add over the tiles by the surface test since $\kappa+3d_1>hs$. Hence the ordinary test works. A default top is ordinary by the top comparison. A further compression at a crossing with mass $u'$, price $B'$ and side power $t'$ would give $B'\le hs-hu'/g_2$ up to vanishing errors. In a larger box $B'\le2u'-z_0$, hence
\[
 \kappa\le f\le\min\{6u'+5q-hs-2z_0,\ hs+5q-(2h/g_2-2)u'\}.
\]
At the intersection of these two affine bounds the second displayed comparison gives a contradiction. In a smaller box $B'\le u'$ by the concentrated test of Section~\ref{ic:compressed} since $4\kappa>hs$. But then $5t'\ge hs+u'+\kappa\ge3.822s>5d_1+0.057$ using the same endpoints. This excludes every further compression.

\paragraph{Case $B>0.575$.}
Write
\begin{align*}
 \ell'&=0.00005+(\Gcell-B-hs)_+,\qquad
 \theta'=\begin{cases}q+\tau,&u\le 0.712,\\ 0.0615+\tau,&u>0.712,\end{cases}\\
 \kappa'&=(hs-5\theta'-2\ell')/3-4\tau,\qquad
 \mathcal R'=(\beta-4)\ell'/3-hs+(\beta-1)\kappa'.
\end{align*}
The incoming count fits $x+\ell'$ with fixed slack.
Indeed, subtracting $x=B-c_0$ from the count bound gives
$\Gcell-B-hs+3\tau$, which is at most $\ell'-0.00005+3\tau$. We have $\ell'\le1.214265+u-hs<0.159$, $\theta'\ge (1-g_2)s$ and
\[
 \Gcell-B+0.0001<(1+h/g_2)x,\qquad
 x-\kappa'-\ell'\ge(4B-\Gcell+5\theta')/3-c_0-0.0001>0.00005 .
\]
The first inequality follows from $B>0.575$ and $x>0.57479$.
For the second, compression gives $hs<\Gcell-B+0.00005$, hence
$hs+\ell'\le \Gcell-B+0.0001$. Substitute this into
$x-\kappa'-\ell'=B-c_0-(hs+\ell'-5\theta')/3+4\tau$.

\paragraph{The open endpoint.}\label{iw:open-endpoint}
We verify the final strict margin, keeping the branch $B>0.575$
throughout. Put $p=0.94646$, $m_*=1/p-1=2677/47323$ and
$b(u)=\max\{0.575,1.285835-u\}$. We have $B\ge b(u)$ by
\eqref{iw:cross}. For $u\le0.712$, both terms of
$q=\min(1-p,s-u)$ are at least $m_*u$, since $u\le p$ and $s\ge u/p$.
Above that threshold $\theta'\ge0.0615$.
Using these lower bounds, the expression on the right increases in
$B$ with slope $4/3-0.8$ on the first piece of $c_0$ in
Section~\ref{iw:screen5} and $4/3$ on the other two. We can thus use
$B=b(u)$, taking a right limit if $b(u)=0.575$ and retaining the
high-$B$ formula for $c_0$. The resulting lower bound is
\[
 H_*(u)=\frac{4b(u)-2.5+5q_*(u)}{3}-c_0(b(u),u)-0.0001,\qquad
 q_*(u)=
 \begin{cases}
 m_*u,&u\le0.712,\\
 0.0615,&u>0.712.
 \end{cases}
\]
Starting at $u=0.6429175$, split at $0.680$, $4.836/7$,
$0.710835=1.285835-0.575$ and $0.712$. The first three pieces
have $b'(u)=-1$ and the last two have $b'(u)=0$ in their interiors.
With $s_0=(5m_*-4)/3$, the five slopes of $H_*$ are therefore
\[
 s_0+0.8,\qquad s_0+7/8,\qquad s_0,\qquad 5m_*/3,\qquad 0 .
\]
The first three are negative and the fourth is positive.
At $0.680$ the assigned value is the left limit. The right limit
is lower by
\[
 \bigl(0.0002+(4.836-7(0.680))/8\bigr)
 -\bigl(0.8(1.285835-0.680)-0.4794\bigr)=0.004432 .
\]
At $0.712$ the assigned value is again the left limit. The right
limit is higher by $5(0.0615-0.712m_*)/3+0.0002-0.00001>0$.
At the two other breakpoints the adjacent formulas agree.
Thus the minimum of this lower bound is
\[
 H_*(0.710835)=\frac{4(0.575)-\Gcell+5(1/p-1)(0.710835)}{3}-0.0002-0.0001
\]
or, in lowest terms, $293431/5678760000$. In particular
$0.0000516<H_*(0.710835)<0.0000518$. The excess over $0.00005$ is exactly
$9493/5678760000>0$, which absorbs the vanishing errors. The value $B=0.575$
itself was handled in the preceding low-$B$ case.

\paragraph{The potential after the change of mesh.}

To see how the potential separates the cases, put $q_1=0$ through $0.712$ and $q_1=0.0615-q$ thereafter. Thus $\theta'=q+q_1+\tau$. The definition of $\kappa'$ gives
\[
 3\mathcal R'=(\beta-4)hs-5(\beta-1)\theta'
             -(\beta+2)\ell'-12(\beta-1)\tau .
\]
The compression condition $\Gcell-B-hs>-0.00005$ implies
$\ell'\le \Gcell-B-hs+0.0001$ on both branches of the positive part.
Use $2h=5$, $5(\beta-1)=(\beta+2)(\beta-2)$ and
$s-q=u+(s-u-0.05354)_+$. The error after division by three
is bounded by $((\beta+2)0.0001+17(\beta-1)\tau)/3<0.0003$
for sufficiently small $\tau$. This yields
\[
 \mathcal R'\ge
 \frac{\beta+2}{3}
 \left((\beta-2)\big[u+(s-u-0.05354)_+\big]+B-\Gcell\right)
 -\frac{5(\beta-1)}3 q_1-0.0003 .
\]
This exceeds $0.004$ for $u\ge 0.680$ by evaluation at $0.680$ and $0.712$ from above, using $q_1\le 0.0615-(1/p-1)(0.712)$ on the last piece. More explicitly, drop the positive part and substitute $B\ge1.285835-u$. With the indicated constant upper bound on $q_1$ on the last piece, each lower bound has positive slope $(\beta+2)(\beta-3)/3$.

For $\mathcal R'\ge 0.0005$ use the volume invariant with $V=s$ and $\ell'/s<0.235$. The ordinary top comparison with $g$ also follows from $hs+\ell'\le \Gcell-B+0.0001<(1+h/g)x$, using $B>0.575$ and $x>0.57479$. If there is another compression, its crossing has mass at least $s\bar U$, where $\bar U=(\kappa'+\ell'/2)/s$, and price at least $\kappa'$. More precisely $B_{\rm next}\ge 2s\bar U-u_{\rm next}$ by the crossing calculation. Since $s_{\rm next}\ge u_{\rm next}/g_2$, compression implies $(1+h/g_2)\bar U\le h+o(1)$, so $\bar U<0.6875$. But
\[
 3s\bar U\ge3.75s-1.25-5(0.0615)+B/2-0.0001-o(1)
 \ge3.27677s-0.91469-o(1)
\]
by $u\le ps$. Thus $s<0.754$ on that branch. The next top fits by $0.714(0.754)<0.567$. For the first incoming size comparisons $s<0.7701$ and $j\ge 0.5-0.0005s-0.0615$ suffice, since $0.078(0.754)<0.0615$. In particular $j-0.166-\ell'>0.01$ and $\beta j+B-2.6661>0.007$. For a further compression we also have to pay for enumerating the preceding grid near the replacement terminal. In the calculation of Section~\ref{ic:transfer} the preceding squared mesh power divided by the current one is now $1/s>1/0.754$. Subtracting the two alternatives of the packet count from the enumeration price gives, up to vanishing terms,
\[
 \begin{aligned}
  4(0.714)+0.078-2.334/0.754+0.0025&<-0.06,\\
  (5-\beta)(0.714)+\beta(0.078)+2.5-2.334/0.754+0.0025&<-0.06 .
 \end{aligned}
\]
Thus enumeration fits even when the violating class within a selected terminal carries no witnesses. The older decision is redundant as in Section~\ref{ic:checks} since
\[
 5(0.498)-(5-2.5(0.663)-0.056)(0.754)>0.01,\qquad
 0.834(0.754)(0.742)<0.498.
\]
Here the first comparison excludes a further crossing above side power $0.498$ by the incoming top count, and the second covers the terminal side. Every later change uses the original volume estimates.

\paragraph{When the first potential is small.}
If $\mathcal R'<0.0005$, then $u<0.680$ and
\[
 B<\Gcell-(\beta-2)\big[u+(s-u-0.05354)_+\big]+0.0004.
\]
Combine with $B\ge1.285835-u$ to get $u<1.214565/(\beta-3)<0.67805$, $s<0.7316$, $B>0.60778$. Indeed $(\beta-2)\max(u,s-0.05354)<1.214565+u$ bounds $u$ first and then $s$. To bound $\ell'$ from below, use
\[
 \ell'\ge \Gcell-B-hs>
    (\beta-2)\max(u,s-0.05354)-hs-0.0004 .
\]
At fixed $u$ this last expression is minimized at $s=u+0.05354$, since $\beta-2>h$.
Thus $\ell'>0.29128u-0.13385-0.0004>0.053$. In units of $s$ put $\vartheta=\theta'/s$, $\bar\ell=\ell'/s$, $k=\kappa'/s$, $U=k+\bar\ell/2$. The resulting ranges are
\[
 0.048<\vartheta<0.078,\quad 0.072<\bar\ell<0.235,\quad
 0.587<k<0.656,\qquad 0.67742<U<0.740 .
\]
The bounds for $\vartheta$ and $\bar\ell$ follow from
$1-p\le q/s\le0.05354/(u+0.05354)$, $0.053<\ell'<0.159$ and $0.679<s<0.7316$. Indeed $q/s=\min(1-u/s,0.05354/s)$ is largest at $s=u+0.05354$.
For $k$ use $q\le s-u$, $\ell'\le \Gcell-B-hs+0.0001$ and $B\ge1.285835-u$ in the definition of $\kappa'$. Together with the potential identity they give
\[
 \begin{aligned}
 3k &\ge h+\frac{3u+2(1.285835)-5-0.0002}{s}-o(1),\\
 (\beta-1)k &< h+0.0005/s-(\beta-4)\bar\ell/3 .
 \end{aligned}
\]
The numerator in the first fraction is negative throughout this range. Use $u\ge0.6429175$ and $s\ge u/p$ there, and $s>0.679$, $\bar\ell>0.072$ in the second line. For $U$ use
\[
 U=1.25-\frac{1.25+5q-B/2}{3s}+e_0,\qquad -0.00004<e_0\le o(1).
\]
To check the lower bound, fix $u$ and set $B=1.285835-u$. On $s\le u+0.05354$ the fraction subtracted from $1.25$ is
$5/3+(1.25-5u-B/2)/(3s)$, increasing in $s$. On the other piece it decreases in $s$. At the join, substitution of $B$ gives a fraction decreasing in $u$. Thus the minimum of the lower comparison occurs at $s=u+0.05354$, $B=1.285835-u$, $u=0.6429175$. For the upper bound put $B=u$ and use $s=u/p$ or $0.7316$ on the two pieces. At both indicated endpoints the upper comparison increases with $u$, so $u=0.67805$ suffices. The auxiliary side fits since
\[
 \beta(0.2B+0.4794)/5>
 \max\{0.7622s,\ 1.25s-(1.25+2q-B/2)/3\}.
\]
The left side exceeds $0.57586$ and the right is below $0.57516$ by $s<0.7316$ and $B\le u<0.67805$. For the second right-hand term, substitute $B\le u$. Its slopes in $s$ are $1.25-2/3$ and $1.25$, so use $s=0.7316$. There $u<0.67805$ gives $q=0.05354$. On the left use $B>0.60778$.

The order of the next three estimates matters. First pay for
the earlier decision from the local mass budget, using only motion
and the incoming parameters. Apply basic registration with the
resulting constant-cost lookups. Only then compare the inspection
price with the count required by the screen. In particular no
estimate on the grid being constructed enters this order.

We check the inspection hypotheses of Section~\ref{iw:aux} before
invoking it. In the next two paragraphs powers for the auxiliary
state are in base $E^s$ unless specified otherwise. A completed list has fixed eligibility tests. In the screened case $u<0.680$ gives $Z\le0.1649<0.166$, so the preceding decision is an exact size test. Enumeration below pays for this decision alone. Subsequent probes use the usual caps and fresh trial coins. Use the preliminary charge $0.166/s$ in the density tree. At relevant sides $j\ge 0.5-0.0005s-0.05354$ in original units, giving $\beta j+B-2.6661>0.07$ and $j>0.166+\ell'+0.01$. Use the fixed-cap argument on page~\pageref{ic:fixedcap} for the
last parent. Include the inspection in the child's total price
before testing that inequality. To obtain constant-cost membership within a box of normalized side power $t$ inspect all preceding grid sites in the box and a one-cell halo, testing each to the cutoff. The price power is at most $0.166/s+(5t-2.5/s)_+$. At mass $w\in[K,U]$, subtracting $w$ gives at most
\[
 \max(0.166/s-K,k+2.5-2.334/s)<-0.03 .
\]
At a stopped child $w\le K$ the second term still suffices for the growing branch and the constant term fits by the lower endpoint of the stopping range. Subtracting the auxiliary allowance instead on that branch gives at most $5K-4U+2.5-2.334/s<-0.10$. In detail, the growing cost is at most $5w+5\vartheta-2.334/s$. At $w\le U$ subtract $w$ and use $4U+5\vartheta\le k+2.5$ for the mass comparison. At $w\le K$ subtract the auxiliary allowance, which is at least $k$ in these units, and use the same relation. Include inspection in the cap even on wrong guesses.

Use $g_2$ also for this auxiliary state, whose widths are still bounded by $E^{s+o(1)}$. If it compresses, $B_{\rm aux}\ge 2U-u_{\rm aux}$ and the $g_2$ width test give
\[
 u_{\rm aux}\le(2.50005-2U)/(h/g_2-1)<0.698929,\quad
 B_{\rm aux}>0.65591,\quad s_{\rm aux}<0.7377,\quad x_{\rm aux}>0.6554 .
\]
The last bound follows by subtracting $0.0005+((4.836-7u_{\rm aux})/8)_+$ on both pieces. If $x_{\rm aux}<K$, the same bound on $B_{\rm aux}$ gives $u_{\rm aux}>0.6949>K$. Include inspection on all additional depths from $K$ down to the replacement terminal and on that terminal in either case. Their sides have power at most $s_{\rm aux}$ by the packet comparison. The price is below $\max(0.166/s,5(0.7377)-2.334/s)<0.50$, while the count power is at least $\min(w,\beta w-\Gcell)>0.63$ up to vanishing errors. For the order of these comparisons, first bound the inspection
price by the mass power $w$ with strict slack. This allows
inspection before registration, with the subsequent table lookups
at constant cost. Then \eqref{iw:regbase} gives the stated count
bound, so inspection fits the fixed seed allowance of the elementary
screen even for candidate classes with no witnesses. Neither step
uses the outgoing count. Finally
\[
 \begin{gathered}
 0.7377(0.7316)<0.567,\qquad
 0.834(0.7316)(0.7377)<0.498,\\
 5(0.498)-(5-2.5(0.663)-0.001)(0.7316)>0.04.
 \end{gathered}
\]
These are the same side and two history checks, with twice the minimum auxiliary reduction in the last one. The preceding decision then drops out, so no new chain of verification keys is needed. Thus all inspection and history conditions for
Section~\ref{iw:aux} hold also in the small-potential case.

\paragraph{Changes of units.}
Each row below uses its own base. When the base changes from $E$ to $E^s$, a mass of power $x$ has new power $x/s$ and a reserve $\tau$ becomes $\tau/s$. Thus the third column is the entering mass exponent and the fourth bounds the cost exponent of one size test on the preceding grid. Reading a stored decision takes constant time. Enumeration is charged separately. The high-$B$ row uses a uniform upper bound, also valid when $u>0.712$ gives the cheaper cutoff or a list already records the decision. We omit vanishing errors.
\begin{center}
\small
\setlength{\tabcolsep}{4pt}
\begin{tabular}{@{}lllll@{}}
\toprule
State entered & Base & Mass & Size test & Width test\\
\midrule
Individual request & $E^V$ & $j'/V$ & none & $g_1$\\
After its first compression & $(E^V)^s$ & $x/s$ & $0.166/s$ & $g$, also $g_1$ at the root\\
Primary, $B\le 0.575$ & $E^s$ & $x/s$ & $0.130/s$ & $g_2$\\
Primary, $B>0.575$ & $E^s$ & $x/s$ & $0.166/s$ & $g_2$\\
Small potential, same grid & $E^s$ & $x/s$ & $0.166/s$ & $g_2$\\
After auxiliary compression & $(E^s)^{s_{\rm aux}}$ & $x_{\rm aux}/s_{\rm aux}$ & $0.166/s_{\rm aux}$ & $g$\\
\bottomrule
\end{tabular}
\end{center}
In row one $j'=j-\gamma$ is the trial exponent of
Lemma~\ref{iw:small-request}. In row two $s,x$ refer to the
individual request. The last row charges only the
new decision, since the history bounds remove the
older one. On a direct return to the
ordinary iteration, a further compression with squared
mesh and mass powers $s_{\rm next},x_{\rm next}$ in
the original units gives base $E^{s_{\rm next}}$, mass
exponent $x_{\rm next}/s_{\rm next}$ and width exponent $g$.

At each return to the ordinary volume argument choose a new
$\delta_{\rm vol}$ in its current base, small enough that
$5\delta_{\rm vol}$ is below the positive potential, and put
$\tau_{\rm vol}=10^{-5}\delta_{\rm vol}$. Take these reserves to zero
slowly enough to dominate the logarithmic errors. If the entering
comparisons use an earlier vanishing reserve, take the new reserve
smaller than that rescaled reserve while still dominating the errors.
There are only finitely many such changes before the ordinary
iteration starts. Within that iteration keep the base and reserves
fixed as in Section~\ref{ic:update}.

The low-$B$ state cannot compress again.
At high $B$ a sufficiently large
reserve permits ordinary iteration. A small
potential requires at most one auxiliary
state, based on \eqref{iw:regbase} and the
elementary screen independently of \eqref{iw:registered}. Together
with Section~\ref{iw:ordinary} this rules out failure on
the simultaneous events. All recursive heights
are at most $D/2$. The reserve
in Section~\ref{iw:graph} absorbs the trial and
preparation costs $O((1+\Gamma)n)+nL^{O(1)}$ into $\Gamma D^p
L^{b_{\rm log}}$. Enlarging $\Gamma$ at bounded
heights closes the induction and proves Proposition~\ref{iw:five}.\hfill$\square$

\end{document}